\documentclass[11pt,reqno]{amsart}
\usepackage[T1]{fontenc}
\usepackage{lmodern,amsmath,amssymb,booktabs,microtype,longtable,array,calc,mathtools}
\usepackage[margin=1.08in]{geometry}
\usepackage[hidelinks]{hyperref}
\hypersetup{pdftitle={An index-one property of integers},pdfauthor={Chao Liu},pdfkeywords={prime powers, least positive residues, subset sums, index one}}
\newtheorem{theorem}{Theorem}[section]
\newtheorem{lemma}[theorem]{Lemma}
\newtheorem{proposition}[theorem]{Proposition}
\newtheorem{corollary}[theorem]{Corollary}
\numberwithin{equation}{section}
\newcommand{\Fp}{\mathbb F_p}
\newcommand{\Z}{\mathbb Z}
\newcommand{\rep}[1]{[#1]_p}

\newcommand{\ep}{\mathrm e_p}

\newcommand{\lcm}{\operatorname{lcm}}
\newcommand{\ind}{\operatorname{ind}}
\newcommand{\floor}[1]{\lfloor #1\rfloor}
\newcommand{\ceil}[1]{\lceil #1\rceil}

\newcommand{\U}{(\Z/N\Z)^\times}
\newcommand{\Ia}{I_1}

\providecommand{\F}{\mathbb F}
\providecommand{\FF}{\mathbb F}
\providecommand{\fl}[1]{\lfloor #1\rfloor}
\providecommand{\ce}[1]{\lceil #1\rceil}
\providecommand{\modu}[1]{\pmod{#1}}

\providecommand{\bigO}{\mathrm{O}}
\allowdisplaybreaks[2]
\title{An index-one property of integers}
\author{Chao Liu}
\address{Department of Mathematics, University of Mississippi, University, MS 38677, USA}
\email{chaoliuac@gmail.com}
\date{}
\providecommand{\tightlist}{\setlength{\itemsep}{0pt}\setlength{\parskip}{0pt}}
\begin{document}
\begin{abstract}
For which integers $n$ can every sequence of $n$ integers be multiplied by a unit modulo $n$ so that some of the resulting least positive residues sum to $n$? We prove that every sufficiently large prime has this property and determine exactly which sufficiently large composite integers have it. For such primes, we confirm the 1989 conjecture of Lemke and Kleitman.
\end{abstract}
\maketitle

\section{Introduction}
Among any $n$ integers, some nonempty subsequence has sum divisible by $n$. Indeed, two of the $n+1$ partial sums, including the initial zero, agree modulo $n$. The least positive residues of the terms between them therefore sum to a positive multiple of $n$. Can we choose a subsequence and a common unit multiplier modulo $n$ so that the least positive residues of the multiplied terms sum to exactly $n$?

In 1989, Lemke and Kleitman \cite{LK} proved that among any $n$ positive divisors of $n$, some nonempty subsequence sums to exactly $n$, as conjectured by Erd\H{o}s and Lemke. Lemke and Kleitman further conjectured that among any $n$ integers one can choose a nonempty subsequence whose least positive residues sum to $n$ after multiplication by a common unit modulo $n$ \cite[p.~344]{LK}.

Write $C_n=\Z/n\Z$ and let $[x]_n\in\{1,\ldots,n\}$ represent $x$ modulo $n$. The \emph{index} of a nonempty sequence $T$ is
\[
             \ind(T)=\min_{u\in(\Z/n\Z)^\times}
                          \frac{1}{n}\sum_{x\in T}[ux]_n .
\]
For a zero-sum sequence, the index is the least positive integer $k$ for which the sum of representatives is $kn$. Our question asks for a subsequence of index one. An index-one sequence is necessarily a minimal zero sum: for a unit multiplier attaining the minimum, every proper nonempty subsequence has positive weight strictly less than $n$. The converse can fail. For integers $n\ge2$ and $r\ge1$, let $I_r(n)$, defined in \cite[Definition~1.2]{Liu2018}, denote the least integer $\ell$ such that every sequence of length $\ell$ in $C_n$ contains a nonempty zero-sum subsequence of index at most $r$. The problem is to determine $I_1(n)$. In this notation, the Lemke--Kleitman conjecture asserts that $I_1(n)=n$ for every $n\ge2$. The lower bound follows from $n-1$ copies of a generator.

In 2011, Gao, Li, Peng, Plyley and Wang \cite{GLPPW} constructed counterexamples for $n\equiv2\pmod4$, $n\ge22$. Zeng, Li and Yuan \cite{ZLY} extended the composite-order constructions. A 2018 construction \cite[Theorem~1.5]{Liu2018} gives, for fixed $d>1$ and $r\ge1$ and all sufficiently large multiples $n$ of $d$, sequences of length at least $n+n/d-O_{d,r}(\sqrt n)$ avoiding every zero sum of index at most $r$. Thus a fixed prime divisor can force a gap of linear size between $I_1(n)$ and $n$. Examples from 2026 show that $I_1(n)/n$ is unbounded as $n$ varies \cite{Liu}.

Nevertheless, it is conjectured that $I_1(p)=p$ for every prime $p$ \cite{GLLQ,PYL}. Gao et al.\ proved that length $p$ suffices if $p\ge24318$ and some residue occurs at least $(p-2)/10$ times \cite[Theorem~1.4]{GLPPW}.

The pigeonhole principle gives the trivial bound $I_1(p)\le (p-1)^2+1$. To our knowledge, no nontrivial upper bound for $I_1(p)$ had been recorded before 2026. The first such result gave the near-linear bound $I_1(p)\ll p\log p$ \cite[Theorem~1.2(1)]{Liu}. We now show that length $p$ itself suffices for every sufficiently large prime.

\begin{theorem}\label{th:main}
For every sufficiently large prime $p$, we have $I_1(p)=p$.
\end{theorem}

The prime case is the starting point for a complete classification of the sufficiently large integers $n$ for which $I_1(n)=n$.
\begin{theorem}\label{th:classification}\label{main}\label{sem:main}
Let $n$ be a sufficiently large integer, and let $p$ be its least prime factor. Then $I_1(n)=n$ if and only if
\[
 n<
 \begin{cases}
 p^4+p^2, & p^2\nmid n,\\[3pt]
 p^4+\dfrac{p+3}{2}\,p^2, & p^2\mid n.
 \end{cases}
\]
\end{theorem}

Thus every sufficiently large $n<p^4+p^2$ has the index-one property. At or above this threshold, equality requires the least prime factor to occur at least twice.

Whenever $I_1(n)=n$, we also have $I_r(n)=n$ for every integer $r\ge1$. Indeed, $n-1$ copies of a generator give $n\le I_r(n)$, and $I_r(n)\le I_1(n)$ follows from the definition.

Call a sequence in $C_N$ \emph{rectifiable} if, after multiplication by a single unit, the least positive representatives of all its terms have sum less than $N$. Such a sequence has no nonempty zero sum. In the four ranges of the next theorem, every sequence containing a nonempty zero-sum subsequence also contains one of index one.

\begin{theorem}\label{half}
Let $p$ be a sufficiently large prime, $1\le k\le4$, and $N=p^k$. Put
\[
\begin{array}{c|cccc}
 k & 1 & 2 & 3 & 4\\ \hline
 L_k & (p+3)/2 & (p^2+3)/2 & p^3-\lfloor p^2/16\rfloor & p^4-p .
\end{array}
\]
A sequence of length at least $L_k$ in $C_N$ has no index-one subsequence if and only if it is rectifiable.
\end{theorem}

The thresholds $(p+3)/2$ and $(p^2+3)/2$ are both sharp. For $N=p$ or $p^2$, the example of Savchev and Chen \cite[Section~5]{SC} is a minimal zero sum of length $(N+1)/2$ and index two.

\begin{corollary}\label{extremal}
Let $N=p^k$ with $p$ and $k$ as in Theorem~\ref{half}. The only sequences of length $N-1$ in $C_N$ having no index-one subsequence consist of $N-1$ copies of one generator.
\end{corollary}
\begin{proof}
After multiplication by a rectifying unit, the $N-1$ least positive representatives with sum less than $N$ must all equal one. Conversely, $N-1$ copies of a generator have no nonempty zero sum.
\end{proof}

In 2007, Savchev and Chen \cite{SC} proved that for every $N$ a zero-sum-free sequence in $C_N$ of length greater than $N/2$ is rectifiable. At prime and prime-square order, Theorem~\ref{half} gives the same structure under the weaker hypothesis that the sequence avoids index one, as soon as its length is at least $(N+3)/2$. Equivalently, in this range the presence of any nonempty zero sum already forces one of index one.

Savchev and Chen \cite{SC} and, independently, Yuan \cite{Yuan} determined the sharp threshold when the given sequence is itself a minimal zero sum. The length condition in Theorem~\ref{half} applies to the ambient sequence even when each of its minimal zero sums is short.

Theorem~\ref{half} also gives a subsequence-sum inequality. After multiplication by a rectifying unit, the successive partial sums of a free sequence $S$ are strictly increasing positive integers below $N$. Thus at least $|S|$ distinct residues are sums of nonempty subsequences of index less than one. This gives the inequality in \cite[Conjecture~1.4]{PYL} throughout the four ranges of Theorem~\ref{half}.

The arithmetic meaning of index one can also be seen in character sums. Let $n\ge2$ satisfy $I_1(n)=n$ and let $\ell\equiv1\pmod n$ be prime. Fix a character $\chi$ of order $n$ on $\mathbb F_\ell^\times$. For a zero-sum tuple $T=(a_1,\ldots,a_m)$ of nonzero residues modulo $n$, form the Jacobi sum $J(T)$ of $\chi^{a_1},\ldots,\chi^{a_m}$ in the homogeneous normalization of \cite[\S2.3]{Ulmer}. For two inverse characters this normalization gives a root of unity. Stickelberger's formula gives
\[
        \min_{\mathfrak l\mid\ell} v_{\mathfrak l}(J(T))=\ind(T)-1,
        \qquad v_{\mathfrak l}(\ell)=1 .
\]
Indeed, as $\mathfrak l$ varies over the primes of $\mathbb Q(\zeta_n)$ above $\ell$, the valuations are $\sum_i[ua_i]_n/n-1$ with $u$ ranging over the units modulo $n$. Thus among any $n$ nontrivial characters in $\langle\chi\rangle$ one can select a nonempty tuple with trivial product whose Jacobi sum is a unit at some prime above $\ell$. The length is sharp by taking $n-1$ copies of $\chi$. Ulmer uses these valuations to study Fermat Jacobians \cite{Ulmer}.

The prime result applies to finite groups beyond the cyclic case. For a finite group $G$, let $I_1(G)$ denote the least integer $\ell$ such that every sequence of length $\ell$ in $G$ contains a nonempty subsequence lying in a cyclic subgroup and having index one in that subgroup. This invariant is denoted by $t(G)$ in \cite{GLLQ}. The following is the large-prime case of \cite[Conjecture~5.4]{GLLQ}; the reduction to prime order was already observed there.
\begin{corollary}\label{cor:groups}
For every sufficiently large prime $p$ and every finite group $G$ of exponent $p$, we have $I_1(G)=|G|$.
\end{corollary}
\begin{proof}
The subgroups of order $p$ partition the nonidentity elements into classes of size $p-1$. An identity term suffices by itself. In its absence, among $|G|$ terms at least $p$ belong to one class, so Theorem~\ref{th:main} applies in that subgroup. For sharpness choose a generator of each subgroup and take $p-1$ copies of it. This gives $|G|-1$ terms, and within each cyclic subgroup every nonempty product of the chosen terms is a nonidentity power of its generator.
\end{proof}

The main difficulty is that a common multiplication preserves a congruence but can change the integer sum by several multiples of $p$. We keep track of intervals of integer sums with their contributing positions. An interval gives two kinds of information. A Farey approximation confines frequently repeated residues to a small number of directions. Conversely, several distinct residues in one such direction give a longer interval. Iterating these two observations puts almost all the terms into disjoint classes. A class with label $b$ can supply any coefficient of $b$ in an interval $[f_b,M_b]$, with a small initial gap.

The last step counts residues of the form $\pm i b$. A coincidence of opposite signs usually gives the required integer sum by a two-variable B\'ezout identity. A coincidence of equal signs gives a positive rational relation between two labels. We prove a bound for such relations with one label fixed. The factor saved in this bound is enough to make the number of distinct nonzero residues exceed $p-1$.

At square order a multiplier divisible by $p$ is unavailable. Section~\ref{square} treats this obstruction both in the rational approximations and in the Fourier estimate. At cube order, two units may satisfy a short relation modulo $p^2$ without satisfying a relation of the same size modulo $p^3$. Section~\ref{cube} bounds the number of lifts of these relations and uses this bound in the count of signed multiples. At fourth-power order, Section~\ref{fourth} uses two reference components to control the relations that survive modulo $p^3$. Sections~\ref{halfproof}--\ref{ifour} prove the inverse theorem. At square order we count relations both modulo $p^2$ and after reduction modulo $p$. At cube and fourth-power order we keep track of the missing positions in the counting argument.

Section~\ref{sem:proof} proves the semiprime classification. Below the cubic cutoff, the proof uses both the multiplicities of individual residues modulo $pq$ and the number of terms in a single residue class modulo $q$. Above the cutoff, an explicit sequence of length at least $pq$ avoids index one. Section~\ref{sec:classification} completes the classification. The estimates for the mixed three-factor orders are proved in Section~\ref{sec:three-details}.

AI tools developed by OpenAI were used in this work.

\section{Intervals of integer sums}\label{sec:interval}
Fix a prime in the range of the theorem. Call a sequence \emph{free} if it has no nonempty selection as in Theorem~\ref{th:main}. Under this assumption every term is nonzero. A \emph{type} is a distinct residue, and its multiplicity is its number of positions. A subsequence \emph{represents} $[F,U]$ in multiplier $u$ if each integer in the interval is a sum of positive representatives of some of its positions in that multiplier. Different sums can use different positions of the same subsequence. All intervals of coefficients, heights and indices below are integer intervals.

We use the following lifting observation throughout. Suppose that a selection represents $i$ as a sum of positive heights $w$ in one multiplier. If a subsequent construction uses $di$ as part of an integer sum at most $p$, with $d$ a positive integer prime to $p$, then each $dw\le di\le p$ is the positive representative after multiplication by $d$. This applies separately to disjoint subsequences. We may therefore construct intervals with formal positive weights. Whenever the target $p$ belongs to such an interval, its representation lifts term by term.

\begin{lemma}[Residue classes and intervals]\label{lem:padding}
Let $C$ be a set of $m$ distinct positive integers of gcd one and maximum $v$. Every residue modulo $v$ is a sum of at most $k=\ceil{2v/m}$ elements of $C$, allowing repetition. With $k+1$ copies of each element one can represent $[kv,kv+v-1]$. Each further copy of any element extends the right endpoint by its value.

If $B\subseteq[0,W]$ has gcd one, contains $0,W$, and has $s\ge2$ elements, put $d=\ceil{2W/(s-1)}$. Given $h$ copies of each element, every integer in $[dW,(h-d)W]$ is a sum of exactly $h$ terms.
\end{lemma}
\begin{proof}
The image of $C$ modulo $v$ contains zero and generates $\Z/v\Z$. For any proper subgroup $K$ it meets at least two $K$-cosets, so $|C+K|-|K|\ge m/2$. If the $k$-fold sumset had a proper stabilizer $K$, Kneser's addition theorem \cite{Kneser} would give size at least $|K|+km/2\ge v$. Thus all residues occur. The case $v=1$ is immediate. Omit pivots of weight $v$ from a residue representation. Its remaining weight is at most $kv$. Add copies of $v$ to reach any prescribed integer in the indicated interval. An interval of $v$ consecutive integers overlaps or abuts its translate by any weight at most $v$.

For the second assertion the image of $B$ modulo $W$ has $s-1$ elements. For a target $a$ in the stated range choose a representative of its residue with at most $d$ terms and total at most $dW$. Add at most $h-d$ copies of $W$ to reach $a$, and then fill the unused places with zeros.
\end{proof}

\begin{lemma}[One exterior type]\label{lem:farey}
Suppose a subsequence represents $[F,U]$ in some multiplier, with $1\le F\le U/2$ and $U<p$. Write $D_0=\ceil{4p/U}<p$. If a type of height $x$ has at least $H\ge4D_0$ further copies, freeness gives one of the following for some $1\le s\le D_0$:
\[
              \rep{-sx}<F
       \qquad\text{or}\qquad
              \rep{sx}\le 2p/H .
\]
\end{lemma}
\begin{proof}
Let $a/d<x/p<b/e$ be its neighbors in the Farey sequence of order $D_0$. The positive integers $z=dx-ap$ and $y=bp-ex$ satisfy
\begin{equation}\label{eq:farey}
                    ez+dy=p,\qquad d+e>D_0 .
\end{equation}
If $y<F$ we are done. If $F\le y\le U$, take $e$ exterior copies of height $z$ in the new multiplier $d$ and a representation of $y$ in the old multiplier. The lifting observation gives sum $p$. Otherwise $y>U$, so $d<p/U$, $e>3p/U$ and $z<U/3$. If $z>2p/H$, let $i=\ceil{(y-U)/z}$. Then $y-iz\in[F,U]$ and $(e+id)z+d(y-iz)=p$. There are enough exterior copies since $e+id<2D_0+p/z\le H$. This proves the claim.
\end{proof}

Write $L=\log(2p)$ and let $\tau(n)$ count the positive divisors of $n$. For a fraction modulo $p$ its \emph{height} will mean the maximum of the absolute numerator and positive denominator in the specified reduced expression. Dyadic upper endpoints $P$ refer to $(P/2,P]$, beginning with $P=1$. At most $2L$ bands cover any range up to $p$.

\begin{lemma}[Grouping by denominator]\label{lem:group}
Suppose $[F,U]$ is represented as in Lemma~\ref{lem:farey}. Each exterior type being tested has $H$ disjoint copies outside the representing subsequence. Put $D=10p/U$, $R=10p/H$ and $T_D=\max_{n\le D}\tau(n)$. Assume $H\ge100D$ and $U\ge100R$. Assign each type a reduced signed fraction using Lemma~\ref{lem:farey}, in the original multiplier. At most
\begin{equation}\label{eq:exception}
                  10^8 L^3\big(T_D R^{1/2}D^{1/4}+D^2R/p\big)
\end{equation}
assignments have absolute numerator greater than $F$. For $F=1$ the same bound counts all types. If $F\ge R$, there are no assignments with absolute numerator greater than $F$.
\end{lemma}
\begin{proof}
The negative alternative in Lemma~\ref{lem:farey} has absolute numerator less than $F$, and is impossible when $F=1$. It suffices to count positive fractions with numerator $v\ge F$ and denominator at most $D$. Their numerators are at most $R$, since reduction can only decrease the coordinates. Fix dyadic upper endpoints $P,Q$ for the two coordinates. Group the denominators with between $m$ and $2m-1$ numerators, where $m$ runs over powers of two. Let $n$ be the number of denominators in this group.

Fix one denominator $q$. Multiply by $q$, reserve $q-1$ copies of one numerator $v$ coprime to $q$, and use the original interval as weights $q[F,U]$. For every integer between $q(F+v)$ and $qU$ choose the required residue with $0,\ldots,q-1$ copies of $v$ and fill the quotient from $[F,U]$. The start is at most $2QP$ and at most $2DR<p$. The width exceeds $P$, since $U\ge100R$ and $P\le2R$. Append available copies from all numerators of this denominator. The new right endpoint $U'$ is at least $qU+HmP/16$ and the start $F'=q(F+v)$ is at most $U'/2$. If $U'\ge p$ we have the target. All formal interval manipulations here and below use the lifting observation.

Now fix one type $x/y$ of the same group, in reduced terms. For each $q\ne y$ its $H$ copies are disjoint from that new subsequence. Apply Lemma~\ref{lem:farey} in multiplier $q$. We get an integer $s$ with
\[
 1\le s\le S=16\min(D/Q,R/(mP)),\qquad
 sqx\equiv hp\pmod y,\qquad |h|\le 3+2yQP/p .
\]
To verify the bounds, write the integer relation as $sqx\pm yz=hp$. We have $sqx\le5pR/U$ and $z\le\max(F',2p/H)$. The test applies because $U'\ge qU$. When $q=y$ use $s=1$ and $h=0$. The inequalities $qU+HmP/16\le U'<p$ imply $S\ge1$.

For fixed $s$, put $g=\gcd(s,y)$. Solubility requires $g\mid h$, and each soluble $h$ gives $g$ residue classes for $q$ modulo $y$. At most $6+4yQP/p+g$ classes occur. The interval $(Q/2,Q]$ contains at most two integers from each class, and $\sum_{s\le S}\gcd(s,y)\le S\tau(y)$. Thus, using $n\le Q$, $m\le P$ and $Q\le2D$, we obtain
\[
 mn\le 10^4\big[D^2R/p+T_D\min(mQ,mD/Q,R/m)\big].
\]
For the first term use $mS\le16R/P$. In the minimum the first two entries have geometric mean $m\sqrt D$. Taking the geometric mean of this and $R/m$ gives $R^{1/2}D^{1/4}$. There are fewer than $2mn$ types per group and at most $(2L)^3$ groups, proving \eqref{eq:exception}.
\end{proof}

\section{Frequent residues and their rational relations}\label{sec:classes}
Suppose henceforth that $S$ is a free sequence of length $p$. Write $c_x$ for the multiplicity of $x$ and $X=\sqrt p$. We call a type frequent when its multiplicity reaches $J$, and reserve $J_0$ copies of each frequent type for later use. With the exponents fixed in Section~\ref{sec:prime-parameters}, put
\begin{equation}
 J=\floor{Xp^{-j}},\qquad J_0=\floor{J/1000},\qquad A=\{x:c_x\ge J\}.
\end{equation}
The first estimate measures both the mass carried by $A$ and the largest possible multiplicity. We use natural logarithms. Throughout we take $p$ sufficiently large. Thus for each fixed $C>0$ and $d>0$,
\begin{equation}\label{eq:logs}
                   C(\log(2p))^d=p^{o(1)}.
\end{equation}
\begin{lemma}\label{lem:mass}
The frequent residues satisfy
\begin{equation}\label{eq:mass}
 \max_x c_x\le Xp^a,\qquad
 .999Xp^{-a}\le |A|\le 2Xp^j,\qquad
 \sum_{x\in A} c_x>.999p .
\end{equation}
\end{lemma}
\begin{proof}
For any free subsequence with multiplicities $c'_x$ and integer $1\le T\le X$ we first show
\begin{equation}\label{eq:capped}
                 \sum_x\min(c'_x,T)\le 10^5 L^{5/2}(pT)^{2/3}.
\end{equation}
For $1\le H\le T$, put $M=\ceil{(p^2/H)^{1/3}}$ and $m=\ceil{10^4 L^{3/2}M^2/p}$. Suppose some multiplier puts $m$ distinct types of multiplicity at least $H$ at prime heights in $(M/2,M]$. Take $H$ copies of each. Their number is $n=Hm$, their total weight $W$ is between $nM/2$ and $nM$, and their maximum multiplicity is $H$. Every integer divisor $d\ge2$ misses at least half the positions. We apply the dense subset sums theorem of Bringmann and Wellnitz \cite[Theorem~4.2 of the full version]{BW}. In its notation it suffices that $n^2\ge C_\delta HM$, that more than $C_\alpha HW/n^2$ positions escape each $d\ge2$, and that both $p$ and $W-p$ are at least $C_\lambda HMW/n^2$. Here one may take
\[
 C_\delta\le1699200(1.45L)^3,\qquad
 C_\alpha\le42480(1.45L),\qquad C_\lambda\le169920(1.45L).
\]
Indeed $n\le p$. By construction $Hm^2/M\ge10^8 L^3$, $M^2/m\le p/(10^4 L^{3/2})$ and $HmM\ge10^4 L^{3/2}p$. These inequalities verify the three conditions, with $C_\lambda HMW/n^2<p/2$ and $W>2p$. Thus $p$ occurs, a contradiction.

By the prime-counting bounds of Rosser and Schoenfeld \cite[(3.5)--(3.6)]{RS}, the interval $(M/2,M]$ contains at least $M/(4L)$ primes. Average its occupancy over the $p-1$ multipliers. Fewer than $m$ eligible types occur in any one multiplier, so at most $4pLm/M$ types have multiplicity at least $H$. Since $m\le10001 L^{3/2}M^2/p$ and $M\le1.001(p^2/H)^{1/3}$, summation over $H\le T$ gives \eqref{eq:capped}, using $\sum_{H\le T}H^{-1/3}\le(3/2)T^{2/3}$. At $T=J$ these estimates give a total less than $.001p$, by \eqref{eq:logs}.

Write $h=\max_x c_x$. Lemma~\ref{lem:coarse}, proved in the appendix, gives $h<11p^{2/3}$. If $h>Xp^a$, make these $h$ copies ones. More than $.99p$ positions remain. By \eqref{eq:capped} a multiplicity band $[H,2H)$ in the remainder, formed by doubling from $J$, contains at least $p/(3L)$ positions. It contains at least $R/(60L)$ types for $R=10p/H$. Use Lemma~\ref{lem:group} with $F=1$, $U=h$ and $D=10p/h$. Its hypotheses follow from $hJ>1000p$. Here $D\le R$, $D\le10Xp^{-a}$ and $R\ge(10/11)p^{1/3}$. The elementary estimate $\tau(n)\ll n^{1/10}$ follows from the prime factorization of $n$. For each prime $q\ge 2^{10}$ and $u\ge0$, one has $u+1\le 2^u\le q^{u/10}$. Each of the finitely many smaller primes contributes at most the constant $\sup_{u\ge0}(u+1)q^{-u/10}$. After division by $R$, the exceptional proportion in \eqref{eq:exception} is
\[
 O\bigl(L^3(R^{-.15}+p^{-2a})\bigr)=o(1/L).
\]
This contradiction proves the bound on $h$. The mass estimate and the two cardinality estimates follow from \eqref{eq:capped}, $h\le Xp^a$, and $J|A|\le p$.
\end{proof}

\begin{lemma}[A longer interval]\label{lem:reset}
Let a subsequence using at most $\floor{J/2}$ copies of each type represent $[F,U]$, where $1\le F\le U/2$ and $U<p$. Put $w=U/X$. If $w\ge p^{.035}$, some multiplier puts at least $wp^{-e}$ types of $A$ in a single dyadic band of positive heights at most $F$. Without the condition on $w$, the same assertion with upper bound $\max(F,10p/J)$ holds whenever Lemma~\ref{lem:farey} applies to $\floor{J/2}$ remaining copies.
\end{lemma}
\begin{proof}
Put $H=\floor{J/2}$, $D=10X/w$, $R=10p/H\le50Xp^j$. In the first case the hypotheses of Lemma~\ref{lem:group} hold. If $F<R$, substituting $T_D\ll D^{1/10}$ in \eqref{eq:exception} bounds the exception count by
\[
   O\bigl(L^3(p^{.425+j/2}+X p^j/w^2)\bigr)=o(|A|).
\]
If $F\ge R$ there are no exceptions. Distribute the remaining types among the two signs, at most $D$ denominators and at most $2L$ bands. By \eqref{eq:mass} and $100Lp^a<p^e$, some class has the asserted size. In the second case apply the same count directly to the output of Lemma~\ref{lem:farey}.
\end{proof}

Here and below a dyadic band cut off at an upper bound uses only its occupied heights. If it contains $m$ types, divide their heights by their gcd, a change of multiplier. Write $v$ for the maximum new height. Then $m\le v$ and all heights exceed $v/2$. With $k=\ceil{2v/m}$, Lemma~\ref{lem:padding} and extension using up to $\floor{J/2}$ copies per type give a represented interval with
\begin{equation}\label{eq:pad}
             F'\le3v^2/m,\qquad U'/X\ge mv p^{-b_0},
             \qquad\text{provided } k+1\le J/4 .
\end{equation}
Indeed after the reserved copies there are at least $\floor{J/2}-\floor{J/4}$ further copies per type, and $p^{b_0-j}>20$. For the first band of Lemma~\ref{lem:reset}, write $w'=U'/X$ and $g=2e+b_0=.0343$. Using $v\le F$ and $v\ge m\ge wp^{-e}$ gives
\begin{equation}\label{eq:iterate}
 F'\le 3p^e F^2/w,\qquad w'\ge w^2p^{-g},\qquad
             F'/w'\le3p^g F/w^2 .
\end{equation}
We construct the next subsequence anew from the original positions. The old interval is used only to locate the band.

\begin{lemma}\label{lem:forbid}
No subset of $A$ has, in a common multiplier, positive heights of gcd one and maximum $W$ with $p^B\le W\le p^{.325}$.
\end{lemma}
\begin{proof}
A shortest path from zero in the directed graph of residues modulo $W$ visits no vertex twice. Since the heights generate, every residue is reachable in at most $W-1$ summands. Pad with copies of $W$ and extend with the remaining copies, using at most $\floor{J/2}$ per type. This gives $F_0\le2W^2$, $w_0=U_0/X\ge Wp^{-b_0}$, $F_0<p$ and $F_0\le U_0/2$. It suffices to append the unused copies of $W$ for the lower bound on $U_0$.

We have $w_0\ge p^{.0355}>6p^g$. If $U_0<p$, Lemma~\ref{lem:reset} and \eqref{eq:pad} apply because the reserve is at most $8p^{e+b_0}W+2<J/4$ and $F_1\le12p^{e+b_0}W^3<p$. If $U_1<p$, \eqref{eq:iterate} gives
\[
                 F_1/w_1\le 6p^{g+2b_0}<p^{.054}.
\]
At every later step $w$ at least doubles and $F/w$ does not increase, by \eqref{eq:iterate}. In particular $F\le U/2$. The required reserve is at most $4p^{e+.054}+2<J/4$, and $F'\le3X p^{e+.108}<p$ since $w<X$ while the interval survives. Doubling cannot continue with $w<X$. The first endpoint to reach $p$ gives the desired sum.
\end{proof}

Join $x,y\in A$ if $x/y$ has a positive reduced expression of height at most $p^B$. Inductively, all ratios along a path have height less than $p^B$. Indeed, multiplying two fractions of height at most $p^B$ gives height at most $p^{2B}$, and Lemma~\ref{lem:forbid} excludes the intervening range by applying it to the two coprime coordinates. All these ratios are consistent as ordinary rational numbers, since cross multiplication in a triangle involves positive integers at most $p^{3B}<p$. Within a component scale the largest rational coordinate to $1$. Include this coordinate first and take successive least common multiples of the reduced denominators. A first crossing of $p^B$ would give an initial subset with primitive positive integer heights of maximum $W\in[p^B,p^{2B}]$. Indeed the coordinate $1$ gives height $W$, and minimality of the common denominator gives gcd one. Lemma~\ref{lem:forbid} rules this out.

Thus each component has a label $b\in\Fp^\times$ and distinct positive integers $\lambda_x\le p^B$ of gcd one such that $x=\lambda_x b$. Write $\mathcal B$ for the labels and $n_b=\sum_{x\text{ in }b}c_x$ for the original number of positions of the component.
\begin{proposition}\label{prop:labels}
Distinct components have labels whose ratio has no signed fraction of height at most $p^{.279}$. After setting aside $J_0$ copies of each type in $A$, component $b$ can supply every integer coefficient of $b$ in some interval $[f_b,M_b]$, where
\begin{equation}\label{eq:capacities}
       f_b\le 2p^{2B},\quad M_b\ge .998n_b,\quad
       M_b\ge J/2,\quad n_b\le Xp^{a+B}.
\end{equation}
\end{proposition}
\begin{proof}
A signed fraction between labels gives one between any selected pair of types with height at most $p^{.279+B}<p^{.325}$. For a positive fraction, Lemma~\ref{lem:forbid} forces height less than $p^B$, joining the two components. For a negative reduced fraction $y/x=-v/q$, choose $1\le k\le q$ with $vk\equiv p\pmod q$ and put $l=(p-vk)/q>0$. In multiplier $k/x$, the heights of $x,y$ are $k,l$. There are enough copies to use $v$ of the first and $q$ of the second, giving $vk+ql=p$. This also shows that labels from different components are distinct.

For the coefficient interval use the shortest-path padding from the proof of Lemma~\ref{lem:forbid}, with $W=\max\lambda_x$. This requires at most $W+1$ copies of each type, starts at most at $2W^2$, and supplies at least $W$ consecutive integers. Append all copies outside this buffer and the $J_0$ reserved copies. Less than $.002c_x$ copies of each type were set aside in these two steps, and each appended position has coefficient at least one. This proves the lower bounds on $M_b$. The last bound follows from $c_x\le Xp^a$ and at most $p^B$ distinct heights. A coefficient $i$ used at positive height $z$ with $iz\le p$ lifts to actual positions, since each contributing $z\lambda_x\le iz$. Coefficients from the same component are combined before lifting.
\end{proof}

\section{How many residues can lie in a short interval?}\label{sec:local}
We need different estimates for intervals starting at $1$ and intervals with arbitrary left endpoint. The estimates hold after any common multiplication.

\begin{lemma}\label{lem:positivewindow}
In every multiplier, $[1,2X]$ contains at most $p^{.141}$ members of $A$ and at most $p^{.141}$ labels. The interval $[1,2Xp^{a+B}]$ contains at most $p^{.30}$ labels.
\end{lemma}
\begin{proof}
A violation of either of the first two bounds gives more than $p^{.141}$ distinct types at heights at most $2Xp^B$, by choosing one type in each component when counting labels. There are at most $2+\log(2Xp^B)/\log 2<L$ bands, so one contains $m\ge p^{.141}/L>p^{.1396}$ types. Divide by their gcd and write $v$ for the largest new height. Then $m\le v\le2Xp^B$. The reserve in \eqref{eq:pad} fits since $2v/m+2<J/4$, and it gives $F\le3v^2/m<p$, $w\ge mvp^{-b_0}$. Also $F/U\le3vp^{b_0}/(Xm^2)<1/2$. Under freeness $U<p$, so $v<Xp^{b_0}/m$.

The second assertion of Lemma~\ref{lem:reset} applies since $\floor{J/2}\ge4\ceil{4p/U}$. It provides a band of $m'\ge mv p^{-(b_0+e)}$ types up to $Z=\max(3v^2/m,10p/J)$. Its reserve is at most $4Z/m'+2<J/4$. Indeed the two alternatives for $Z/m'$ are bounded by $3p^{b_0+e}v/m^2$ and $11Xp^{j+b_0+e}/(mv)$. The next start is bounded by
\[
 \frac{3Z^2}{m'}\le
 \max\left(\frac{27p^{4b_0+e}X^3}{m^6},
           \frac{363p^{2j+b_0+e}p}{m^2}\right)<p .
\]
The endpoint is at least $X(m')^2p^{-b_0}\ge Xm^4p^{-(3b_0+2e)}>p$. This contradiction proves both bounds.

For the wider interval the selected types have heights at most $2Xp^{a+2B}$. A violation gives a band with $m\ge p^{.30}/(2L)$. Now the first application of \eqref{eq:pad} already yields an interval containing $p$, since $2v/m+2<J/4$, $3v^2/m<p$ and $Xm^2p^{-b_0}>p$.
\end{proof}

\begin{lemma}\label{lem:translated}
Every interval of span at most $2X$ in $\Fp$, in every multiplier, contains at most $p^{.337}$ elements of $A$.
\end{lemma}
\begin{proof}
Suppose $s>p^{.337}$ types lie in such an interval. Put
\[
             N_0=\ceil{100L},\qquad
             r=\ceil{s/(100N_0)},\qquad Y=\sqrt{pr}/100 .
\]
First, $r$ such types in $[1,Y]$ force the target. Divide the heights by their gcd and use Lemma~\ref{lem:padding} with maximum $v\le Y$. The start is at most $2Y^2/r+Y<p$ and the reserve at most $\ceil{2Y/r}+1<J/2$. The remaining copies have total weight at least $(J/2)r(r+1)/2>p$. These inequalities follow from $r\ge s/(10100L)$ and \eqref{eq:logs}.

Follow the types in an ordinary interval of positive heights. If their circular interval crosses zero, a choice of sign puts at least half of them in $[1,2X]\subseteq[1,Y]$. At any stage we can divide the coordinate differences by their gcd $g$ by multiplying all residues by $g^{-1}$ modulo $p$. The resulting containing interval has span divided by $g$. A wrap again finishes the proof. The surviving interval can thus be taken to have primitive differences.

Suppose its current span is $W\le2X$ and its endpoints are $x_1,x_2=x_1+W$. We maintain at least $s/2$ types. For $s'$ types in this interval write $d_0=\ceil{2W/(s'-1)}$. Uniformly for all such stages,
\begin{equation}\label{eq:affinemargins}
 d_0\le6W/s+1,\qquad d_0 W\le30p/s<Y/100,\qquad
 D=\floor{(6/5)\sqrt{p/W}}\le2\sqrt{p/s}<J.
\end{equation}
For the middle inequality use $3\cdot10^5\sqrt{10100L}<p^{1.5(.337)-.5}$. The last follows from $W\ge s/2-1$.

Consider any reduced Farey fraction $a/d$ of order $D$ strictly between $x_1/p$ and $x_2/p$. If $dW\le Y$, the two signs of $dx-ap$ give at least $r$ types in $[1,Y]$ in one multiplier, which suffices. Otherwise, if
\[
          x_1+d_0W/d\le ap/d\le x_2-d_0W/d ,
\]
Lemma~\ref{lem:padding} applied to the offsets $x-x_1$ represents $ap-dx_1$ with exactly $d$ terms. The chosen heights thus have total $ap$. Here $d\ge2$. Take $v$ with $0<|v|\le d/2$ and $va\equiv1\pmod d$, and set $h=(va-1)/d$. Each new height $vx-hp=p/d+v(x-ap/d)$ is positive since $d^2W\le36p/25<2p$. Their total is $p$, giving the target.

Every crossing is therefore within $d_0W/d<W/100$ of an endpoint. On the left trim the types up to the last left crossing, and on the right trim back to the first right crossing. Each trimmed block has fewer than $r$ types, because at its defining crossing the signed distances $|dx-ap|$ are at most $d_0W\le Y$. Endpoints of the retained interval cannot equal a Farey fraction in the scaled coordinates, since their denominator is $p>D$. Hence the survivors lie in a single Farey gap. Restart if their span $W'$ is below $.9W$. If their differences have gcd greater than one, divide and restart. Each restart shrinks the span by at least a factor $.9$. There are at most $N_0$ stages, since $p(.9)^{N_0}<1$. Each discards at most $2(r-1)$ types, so at least $s/2$ remain throughout.

It remains to treat a gap $a/d<b/e$ with $W'\ge .9W$ and primitive surviving differences. Its two possible sets of positive heights are $dx-ap$ and $bp-ex$. At the midpoint of the surviving interval the values $u_0,v_0$ satisfy $eu_0+dv_0=p$. Choose the set with smaller midpoint value, at most $p/(d+e)\le p/(D+1)$. If $u,v$ are its least and greatest heights, and $t=d$ or $e$ is its step, then
\[
 v-u=tW',\quad \gcd(u,t)=1,\quad
 uv\le ((u+v)/2)^2\le (25/36)pW.
\]
The gcd assertion follows from the reduced Farey endpoint and $p\nmid t$. If $v\le Y$ the positive interval already suffices. Otherwise write $d'=\ceil{2W'/(s''-1)}$, with $s''$ the number of survivors. Lemma~\ref{lem:padding} on the primitive offsets $(x-u)/t$ in the new heights shows that $k$ terms make $p$ whenever $ku\equiv p\pmod t$, $k\le J$ and
\begin{equation}\label{eq:kinterval}
             (p+td'W')/v\le k\le(p-td'W')/u .
\end{equation}
The width equals $tW'(p-d'(u+v))/(uv)$. Since $u+v\le2\sqrt{pW}$, $W\le2X$ and $d'\le6W/s+1$, we have $d'(u+v)<p/20$. The width is at least $(36/25)(.9)(.95)t>t$. The first integer in the required residue class is at most $p/Y+d'+2\sqrt{p/s}+1<J$, by \eqref{eq:affinemargins}, $v>Y$ and $tW'\le v$. Thus \eqref{eq:kinterval} gives the target in the chosen multiplier.
\end{proof}

\section{Positive rational relations between labels}\label{sec:count}
Orient a positive reduced relation between distinct labels as
\begin{equation}\label{eq:relation}
        c/b=v/q\quad\text{in }\Fp,\qquad
        1\le q\le v\le X,\quad q\le .9M_c,\quad v\le .9M_b .
\end{equation}
For a given ratio the positive reduced fraction in this box is unique, by cross multiplication. Denote by $P,Q$ the dyadic upper endpoints for $v,q$, respectively, and put $V=X/P$. By Proposition~\ref{prop:labels}, $p^{.279}<P\le 2X$, and $Q\le P$.

When the signed multiples of the labels are counted, a relation with numerator $v$ accounts for a proportion $O(1/v)$ of the multiples at a given label. Thus the factor $P$ in the next bound will cancel within each dyadic range. The remaining power saving pays for summing over the ranges.

\begin{proposition}\label{prop:positive}
There is an absolute $\eta>0$ such that, for each fixed $b$ and dyadic pair $P,Q$, the number of partners $c$ in \eqref{eq:relation} is at most $Pp^{-\eta}$.
\end{proposition}

We split at $V=p^\delta$. The Fourier estimate below becomes weaker as $V$ increases; beyond the splitting point we count divisors at lattice points instead. Section~\ref{sec:prime-parameters} chooses $\delta$ and $\eta$ to meet both estimates.

\subsection{Large numerators}
Assume $V<p^\delta$. For $q\le p^{.01}$, all possible partners for each $q$ have heights at most $X$ in multiplier $q/b$. By Lemma~\ref{lem:positivewindow} these denominators contribute at most $p^{.151}$ partners. Fix a remaining $q$ and one of its partners. In multiplier $q/b$ the two labels have heights $q,v$. We can represent the interval $[F,U]$ with endpoints
\begin{equation}\label{eq:twocomponent}
        F=q f_b+v(f_c+q),\qquad U=qM_b+v(M_c-q).
\end{equation}
To see this, choose a coefficient among $f_c,\ldots,f_c+q-1$ to meet the congruence modulo $q$, and fill the remainder with a coefficient of $b$. This covers from $F$ through $qM_b+vf_c$. Its width $q(M_b-v-f_b)$ exceeds $v$, since $v\le .9M_b$, $q>p^{.01}$ and $f_b\le2p^{2B}<.01M_b$. Extend by increments of $v$ through the remaining capacity of $c$. The resulting width is at least $vM_c/20$ by the two inequalities with factor $.9$ in \eqref{eq:relation} and $f_c<.01M_c$. If $F>p$, then $qv>p-4Xp^{2B}$, so $q,v\ge X-4p^{2B}$. This discards at most $(4p^{2B}+1)^2$ partners per fixed $b$. Equality $F=p$ is impossible under freeness.

Group the surviving denominators with between $m$ and $2m-1$ partners, for a dyadic $m$. At one such denominator start with \eqref{eq:twocomponent}. The current width is at least $PJ/80$. For every other partner of the same denominator, of height $v_i$, we can use zero or any coefficient in $[f_i,M_i]$. Since $v_i f_i\le2Pp^{2B}<PJ/80$, these translated intervals overlap or abut all the way up to the new endpoint. Each extension adds $v_i M_i\ge PJ/4$. Disjoint components are used, and the left endpoint stays below $p$. Freeness forces the final endpoint below $p$. For every $x\in A$ an actual reserved copy remains, so the reflection of this interval under $y\mapsto p-y$ is disjoint from the heights of $A$ in multiplier $q/b$. It is an empty arc of length at least $mPJ/80\ge mp/(100Vp^j)$.

Define $\ep(t)=\exp(2\pi i t/p)$ and $S_b(y)=\sum_{x\in A}\ep(yx/b)$. Put $n=\floor{mp/(400Vp^j)}$. On $\Fp$ use the triangular function
\[
 f=n^{-1}1_{\{0,\ldots,n-1\}}*1_{\{0,-1,\ldots,-n+1\}},
\]
where convolution uses counting measure. With the $1/p$ normalization the Fourier coefficients are nonnegative, sum to $f(0)=1$, and satisfy $\widehat f(0)=n/p\ge m/(500Vp^j)$. A translate of its support fits in the empty arc for every $q$ in the group. Fourier inversion followed by weighted Cauchy--Schwarz gives
\begin{equation}\label{eq:triangle}
     (n/p)^2 |A|^2\le \sum_{k\ne0}\widehat f(k)|S_b(kq)|^2 .
\end{equation}
The phase from the center of the arc disappears on taking absolute values.

For $k\ne0$ we have
\begin{equation}\label{eq:sieve}
          \sum_{1\le q\le X}|S_b(kq)|^2\le 200X |A|p^{.337}.
\end{equation}
Indeed take $H=2\ceil X+2$ and the Fej\'er kernel $K_H(t)=H^{-1}|\sum_{j=0}^{H-1}\exp(2\pi ijt)|^2$. Its Fourier weights are at least $1/2$ on $|q|\le X$. After expanding the square, fix one point of $(k/b)A$ on the circle of circumference one. Each one-sided distance interval of width $1/\ceil X$ contains at most $p^{.337}$ points by Lemma~\ref{lem:translated}. On the first such interval use $K_H\le H$. On interval number $i\ge1$, starting at $i/\ceil X$, it is at most $(\ceil X)^2/(4H i^2)$ for distances up to $1/2$. Summing on both sides proves \eqref{eq:sieve}.

Sum \eqref{eq:triangle} over denominators, use \eqref{eq:sieve}, and multiply by $2m$ to count partners. By \eqref{eq:mass} this gives at most $1.1\cdot10^8p^{.337+a+2j}V^2/m$ partners in the group. Summing $1/m$ over powers of two costs at most two. The ratio of this main bound to $P$ is at most
\[
                   2.2\cdot10^8p^{.337+a+2j-.5}V^3 .
\]
Since $P>Xp^{-\delta}$, the three contributions after division by $P$ are bounded by $p^{E+o(1)}$, where
\[
 E=\max\bigl\{.337+a+2j-\tfrac12+3\delta,\quad
               .151-\tfrac12+\delta,\quad 4B-\tfrac12+\delta\bigr\}.
\]
The first entry comes from the Fourier estimate, the second from small denominators, and the third from pairs with $F>p$. We require $E<-\eta$.

\subsection{Intermediate numerators}
Now $p^\delta\le V\le p^{.221}$. Group the denominators in the rectangle according to the same dyadic multiplicity $m$. In multiplier $q/b$ their numerators are heights of distinct labels, so $m\le p^{.141}$ by Lemma~\ref{lem:positivewindow}.

For a single denominator $q$ use at the outset the coefficient $f_b$ and all the coefficients $f_c$ in its group of partners at $q$. Above that initial weight all coefficient increments up to the remaining capacities are available. For $q\ge2$, the numerators give at least $m/(1+P/q)$ distinct unit classes modulo $q$. Chowla's addition theorem \cite{Chowla}, applied repeatedly after adjoining zero, covers the entire group in at most $h\le\min(q-1,3P/m)$ summands. For $q=1$ take $h=0$. Use these numerators for a residue at cost at most $hP$, then add pivots of weight $q$ to cover $[hP,hP+P]$ above the initial weight. This costs at most $2P+1$ pivot increments and at most $h$ increments per numerator. Since $2P+1<J/100$ and $M_c-f_c>.49J$ (also for $b$), we may append at least $J/4$ increments per label, with floors absorbed in the following bounds. We obtain an interval with
\begin{equation}\label{eq:mediuminterval}
 \begin{split}
 F&\le 2p^{2B}(q+2mP)+\min(qP,3P^2/m),\\
 U&\ge J(q+mP)/16 .
 \end{split}
\end{equation}
These inequalities give $F<p$, $F\le U/2$. For the latter use the $qP$ bound, $P\le Xp^{-\delta}$ and $J\ge .99Xp^{-j}$. As usual $U<p$ under freeness.

For each $x\in A$ the $J_0$ copies reserved in Proposition~\ref{prop:labels} remain disjoint from this interval. Since $P>p^{.279}$, \eqref{eq:mediuminterval} gives $J_0\ge4\ceil{4p/U}$. Lemma~\ref{lem:farey} supplies an integer $s\ne0$ with
\begin{align}
 |sq|&\le R=160Xp^j Q/(mP),\label{eq:box}\\
 |\langle sqx/b\rangle_p|&\le Z=5000Xp^j+6p^{2B}mP+5P^2/m ,\notag
\end{align}
where $\langle\,\cdot\,\rangle_p$ is the centered representative. The same $R,Z$ apply to every $q$ of the group.

Set $B_1=\min(V^{.85},p^{.103})$ and $K=\min(V^{.59},p^{.08})$. We choose a single $x\in A$ such that the lattice
\[
              \Lambda_x=\{(r,z)\in\Z^2:z\equiv rx/b\pmod p\}
\]
has no nonzero point in the centered rectangle of half-sides $RmB_1/P, ZmB_1/P$. The first half-side is at most $160p^jVB_1$. The second is at most
\[
             5000Xp^j mB_1/P+6p^{2B}m^2 B_1+5X/V^{.15}<X .
\]
For the three terms divide by $X$ and use, respectively, $P>p^{.279}$, $2B+2(.141)+.103=.475$, and $V\ge p^\delta$. Each quotient is less than $1/3$. The first half-side is below $p$, so there are no nonzero axis points. For each possible nonzero $r$, the positive and negative intervals of numerator heights contain at most $2p^{.141}$ types in the multiplier $r/b$, by Lemma~\ref{lem:positivewindow}. Thus at most $640p^{j+.221+.103+.141}<|A|$ types can have such a lattice point. This proves the existence of $x$.

In the larger rectangle of half-sides $R,Z$ the number of lattice points is at most
\begin{equation}\label{eq:lattice}
             50\big(1+RZ/p+P/(mB_1)\big).
\end{equation}
For completeness scale this rectangle to $[-1,1]^2$. The lattice determinant is $\Delta=p/(RZ)$. Let $d$ be the length of a shortest nonzero vector. The choice of $x$ gives $d>mB_1/P$. Adjacent lattice lines parallel to the primitive shortest vector are spaced $\Delta/d$ apart. Hence there are at most $(1+3d/\Delta)(1+3/d)$ points. If $d>3$ only the origin occurs. For $d\le3$ the product is at most $1+3/d+18/\Delta$, giving \eqref{eq:lattice}.

Each eligible $q$ divides $|r|=|sq|$ at some lattice point in \eqref{eq:box}. If $\tau(|r|)\le K$, count at most $K$ denominators per point and at most $2m$ partners per denominator. Upon dividing by $P$, \eqref{eq:lattice} bounds their contribution by
\begin{equation}\label{eq:regular}
 \frac{100mK}{P}+\frac{8\cdot10^7p^{2j}K}{P}
 +\frac{96000p^{j+2B}mK}{X}+\frac{80000p^jK}{V}
 +\frac{100K}{B_1}.
\end{equation}
For the other points discard the constraint on $z$. For any integer $k\ge2$, $d=2^k-1$, we have
\begin{equation}\label{eq:moment}
       \sum_{n\le R}\tau(n)^k\le R\{\mathrm e(1+\log R/d)\}^{d}
       \qquad (R>1).
\end{equation}
Indeed a tuple of $k$ divisors of $n$ determines an ordered factorization of $n$ into $2^k$ factors. At each prime power place the $i$th copy of the prime in the factor indexed by those divisors containing at least $i$ copies. The tuple is recovered from the factors. Sum over the last factor trivially. The reciprocal sum over the products of the first $d$ factors up to $R$ is at most $R^u\zeta(1+u)^d$ for $u=d/\log R$. The bound $\zeta(1+u)\le1+1/u$ proves \eqref{eq:moment}. The case $R\le1$ gives no large divisors.

With $t=\log p$, we have $mR/P\le160p^j V$ and $\log R\le.52t$. By \eqref{eq:moment}, the remaining contribution, still divided by $P$, is at most
\begin{equation}\label{eq:irregular}
      640p^j V\{\mathrm e(1+.52t/d)\}^{d}/K^{k-1}.
\end{equation}
Here we counted both signs and used $\tau(n)1_{\tau(n)>K}\le\tau(n)^k/K^{k-1}$. Choose $k=4$ when $K=V^{.59}$ and $k=5$ when $K=p^{.08}$. The bounds \eqref{eq:regular} and \eqref{eq:irregular}, summed over at most $2L$ groups, total less than $p^{-\eta}$. The exponent comparisons are given in Section~\ref{sec:prime-parameters}. This completes the proof of Proposition~\ref{prop:positive}.

\section{Counting the signed multiples}\label{sec:finish}
For a negative reduced relation $c/b=-v/q$ with $qv<p$, the identity $vk+ql=p$ used in Proposition~\ref{prop:labels} has an additional consequence. If $v\in[f_b,M_b]$ and $q\in[f_c,M_c]$, then component $b$ supplies coefficient $v$ at height $k$, and component $c$ supplies coefficient $q$ at height $l$. The two selections are disjoint and lift to actual terms. Thus, whenever the upper capacities fit, freeness requires at least one coefficient to fall below its component's initial endpoint.

\begin{lemma}\label{lem:heavy}
The components with $n_b\ge1.5X$ together contain fewer than $.002p$ positions.
\end{lemma}
\begin{proof}
Fix a band $T\le n_b<2T$, obtained by doubling from $1.5X$. For two labels in it, order the $\floor X+1$ residues $0,c/b,\ldots,\floor{X}\,c/b$ around the circle. A least gap has size at most $p/(\floor X+1)<X$. It gives a reduced expression $c/b=\pm v/q$ with $q,v\le X$ and $qv<p$. Both coordinates are below $.9M_b$ and $.9M_c$, by \eqref{eq:capacities}. A negative expression therefore forces the desired sum unless one of its coordinates is less than the corresponding $f$.

For a positive expression retain the relation if $q,v\le2p/T$. Otherwise there is a complementary negative expression. If $v>2p/T$, choose $1\le v'\le v$ with $qv'\equiv p\pmod v$ and let $q'=(p-qv')/v$. Then $0<q'<T/2$, and
\begin{equation}\label{eq:complement}
                     q'v+qv'=p,\qquad c/b=-v'/q' .
\end{equation}
Here $q'v'<p$ since $v'\le v$. If $q>2p/T$, instead choose $1\le q'\le q$ with $q'v\equiv p\pmod q$ and put $v'=(p-q'v)/q<T/2$. Again $q'v'<p$. Both coordinates are at most $.99T$ since $X<.99T$, and they are coprime by \eqref{eq:complement}. Hence these negative expressions too give the target unless a coordinate is below an initial endpoint.

Every remaining pair is now accounted for in one of two ways. Orient a negative expression with its small coordinate in the denominator. This denominator is at most $2p^{2B}$ and the numerator at most $T$. For each denominator and fixed first label, Lemma~\ref{lem:positivewindow} in the negative multiplier gives at most $p^{.30}$ other labels, since $T\le Xp^{a+B}$. For positive relations orient the larger coordinate as numerator and apply Proposition~\ref{prop:positive}. We have $P\le4p/T$, so the sum of the possible $P$ is at most $8p/T$, with at most $2L$ values of $Q$. Counting all unordered pairs of the labels in the band, its cardinality is therefore at most
\[
              1+32L(p/T)p^{-\eta}+4p^{2B+.30}.
\]
Indeed if the per-label count in the chosen orientations is $C$, then $N(N-1)/2\le NC$ for $N$ labels. Multiplying by $2T$ and summing over at most $2L$ bands gives total mass at most
\begin{equation}\label{eq:largemass}
      128L^2p^{1-\eta}+4LX p^{a+B}(1+4p^{2B+.30})<.002p .
\end{equation}
For the first term use $128000L^2<p^{\eta}$. The second is less than $.001p$ by \eqref{eq:logs}.
\end{proof}

\subsection{Choice of exponents and completion of the proof}\label{sec:prime-parameters}
The parameters in Sections~\ref{sec:classes}--\ref{sec:count} are fixed once throughout. One admissible choice for the multiplicity and component estimates is
\begin{equation}\label{eq:parameters}
 (j,a,e,b_0,B)=(.009,.0103,.0124,.0095,.045).
\end{equation}
Here $j$ sets the multiplicity cutoff, $a$ controls the maximum multiplicity, and $B$ bounds the coefficients within a component. The estimates leading to the component decomposition use $e$ and $b_0$ for losses when passing to a new interval. All decimal values are exact.

For the sum in Section~\ref{sec:count}, let $\rho=.279$ be the separation exponent and $\beta=.141$ the short-interval exponent. Thus $V\le p^{v_*}$ with $v_*=\tfrac12-\rho$. After dividing by $P$, the upper exponents of the seven terms in \eqref{eq:regular} and \eqref{eq:irregular}, up to $o(1)$, are
\begin{gather*}
 \beta+.08-\rho,\quad 2j+.08-\rho,\quad j+2B+\beta+.08-.5,\quad j-.41\delta,\\
 \max(-.26\delta,-.023),\quad j-(3\cdot .59-1)\delta,\quad j+v_*-4\cdot .08 .
\end{gather*}
The Fourier range requires the exponent $E$ of Section~\ref{sec:count} to be below $-\eta$ as well. Take
\[
                  \delta=.041,\qquad \eta=\frac1{200}.
\]
Then $E=-.0117$. The largest of the seven exponents above is $j-.41\delta=-.00781$. Both are strictly below $-1/200$, which leaves a fixed power saving in both ranges. Since $k\in\{4,5\}$ is fixed in the divisor moment bound, its logarithmic factor and the number of dyadic intervals are both $p^{o(1)}$.

\begin{proof}[Proof of Theorem~\ref{th:main}]
The components with $n_b<1.5X$ retain more than $.997p$ original positions. From each take the two formal lists
\[
          b,2b,\ldots,K_b b\qquad\text{and}\qquad
          -b,-2b,\ldots,-K_b b,\qquad K_b=\floor{.9\min(M_b,X)}.
\]
They have total length $N=2\sum_b K_b>1.18p$. Indeed $K_b\ge .6(.998)n_b-1$ and the number of labels is at most $|A|\le2Xp^j$. The count includes entries with $i<f_b$.

A coincidence of equal signs between distinct labels gives, after cancellation, a positive relation \eqref{eq:relation}. For a fixed orientation and rectangle, a pair of labels contributes at most $K_b/v\le2K_b/P$ coincidences per sign. Sum Proposition~\ref{prop:positive} over the two signs, at most $(2L)^2$ rectangles, and all first labels. The number of equal-sign coincidences is at most
\[
                  8L^2p^{-\eta}N<.005N .
\]
For opposite signs, the reduced negative fraction has both coordinates within the respective upper capacities and product below $p$. Freeness requires a coordinate below $f_b$ or $f_c$. Orient that coordinate as denominator. It is at most $2p^{2B}$, while the numerator is at most $X$. Lemma~\ref{lem:positivewindow} gives at most $2p^{2B+.141}$ partners per first label. The greater of the two coordinates exceeds $p^{.279}$ by Proposition~\ref{prop:labels}, so at most $X/p^{.279}$ multiples are possible for each sign. The number of opposite-sign coincidences is at most
\[
             8p^{1+j+2B+.141-.279}<.005p .
\]
There are no coincidences within a single label, since $2K_b<p$. Counting unordered coincident pairs bounds the loss in passing from a list to its set of distinct entries. Thus the lists contain at least $.995N-.005p>p-1$ different elements of $\Fp^\times$. This contradiction proves existence. The sequence of $p-1$ ones proves sharpness.
\end{proof}

For instance, tracking the constants with $\eta=11/2500$ gives $I_1(p)=p$ for every prime $p\ge 10^{2900}$.

\section{Prime-square order}\label{square}
We prove that $I_1(p^2)=p^2$ for every sufficiently large prime $p$. Set $N=p^2$, $X=\sqrt N=p$, $L=\log(2N)$, $J=\lfloor XN^{-j}\rfloor$ and $J_0=\lfloor J/1000\rfloor$, using the exponents in \eqref{eq:parameters}. Assume a sequence of length $N$ has no index-one subsequence. Every term is nonzero.
\subsection{Nonunits and the initial complete interval}

Nonzero nonunits have the form $p b$, $1\le b<p$. For every $v=1,\ldots,p-1$
one has $[v p b]_N=p[v b]_p$. Thus the nonunit positions of a free sequence,
divided by $p$, form a free sequence at modulus $p$. The prime result itself
bounds their number by $p-1$ for sufficiently large $p$.

Keep the nonunit positions in the proof of Appendix~\ref{app:coarse}: its exterior
position and closing weight count use the full length $N$. We need its
conclusion $h<11N^{2/3}$ for the maximum multiplicity of a unit type.
Such a type can be made one. If the maximal complete interval of the appendix
has weight $M\ge 11 N^{2/3}$, its order parameter is
$k=\lfloor N/M\rfloor<p$. Its argument shows $M<N/2$ using at least one
exterior position. In addition $kM<N$, since the only positive proper divisors
of $p^2$ are $1,p$. Every nonzero height $x$, unit or otherwise, has reduced
denominator $p$ or $p^2$ in $x/N$; neither can be a Farey endpoint of order
$k$. For an endpoint $a/d$, the label $y=|dx-aN|$ satisfies $(y,d)=1$
because $(a,d)=(N,d)=1$. All changes at integers $1\le l,d\le k$ are legal.
The successive least common multiples $D$ in that proof are units as well:
all their prime factors are at most $k$, even when $D>p$. Thus the
residue-class selection, packet additions, and final contradiction between
the retained weight bounds in Appendix~\ref{app:coarse} apply to the full sequence.
Formal lifts of sums are valid: if $d$ is a unit and a total $di\le N$
is used, each participating positive height $w$ gives $dw\le N$,
with $dw<N$ for a nonzero term.

From this point restrict the frequent set $A=\{x\in\U:c_x\ge J\}$ to units.
The capped-copy estimate of Section~\ref{sec:classes} for unit positions is
\[
 \sum_{x\in\U}\min(c_x,T)\ll L^{5/2}(NT)^{2/3},\qquad 1\le T\le X.
\]
Indeed, unit multipliers act transitively on $\U$. In the averaging
over prime heights in $(M/2,M]$ at most one height, $p$, must be removed.
There are still $\gg M/L$ eligible heights uniformly for the indicated
$M=\lceil(N^2/H)^{1/3}\rceil$. The integer dense-subset-sum argument
is applied with target $N$ and has the same hypotheses. At $T=J$ the
right hand side is $o(N)$. Together with the bound on the nonunit positions this leaves
$N-o(N)$ frequent unit positions.

\subsection{Intervals, changes of coordinates and local estimates}

Here are the size and coprimality checks for the input to the counting
argument. In Lemma~\ref{lem:farey} use Farey order $D_0=\lceil4N/U\rceil<p$.
Its consecutive denominators are then units and its integer identity is
$ez+dy=N$. In Lemma~\ref{lem:group} use $D=10N/U<p$. All denominators $q,y\le D$
are units; reducing signed fractions is legal. In the nested use of the
one-type test the interval extends to $U'\ge U$. The congruence
$s q x\equiv hN\pmod y$ used to count denominators has the same gcd test
because $(N,y)=1$ and the numerator $x$ is coprime to $y$.

These additional order bounds hold at every application. In the sharpening
of the maximum unit multiplicity the only case to exclude is
$U=h>XN^a$. The initial bound above and the $o(N)$ discarded positions leave
more than $.99N$ exterior unit positions when this test is needed.
Consequently the dyadic multiplicity argument and grouped count of
Lemma~\ref{lem:mass} give
\[
 h\le XN^a,\qquad |A|\ge .999 XN^{-a},\qquad |A|\le2XN^j,\qquad
 \sum_{x\in A}c_x>.999N.
\]
In the grouped reset of Lemma~\ref{lem:reset}, $U\ge XN^{.035}$. In its raw version
the one-type test requires $4D_0\le\lfloor J/2\rfloor<p$.
The later medium-numerator test uses $U\ge J(q+mP)/16$ with $P>N^{.279}$,
again $U/X\to\infty$. These are all first uses of the grouped or one-type
tests. For the reset take $1\le F\le U/2$. The primitive seed can start
at $W^2>0$ by the shortest-path construction. The other uses start at
a positive padded endpoint.

Every gcd of actual unit heights is a unit modulo $N$. Hence the positive
band normalization, iterated interval growth and primitive-prefix exclusion
in Section~\ref{sec:classes} go through. The positive component edges have rational
coordinates of size at most $N^{2B}<p$ when composing two edges.
The least common denominators of the primitive prefixes are units.
Within each component $x=\lambda_x b$ with $b$ a unit and
$1\le\lambda_x\le N^B$. Distinct labels have no signed unit fraction
of height $\le N^{.279}$. For the negative fractions tested there both
coordinates of the associated type relation are $<N^{.325}<p$;
the legal negative certificate is given in Section~\ref{rational} below.
Thus the disjoint coefficient intervals of Section~\ref{sec:classes} satisfy
\[
 f_b\le2N^{2B},\qquad M_b\ge.998 n_b,\qquad M_b\ge J/2,\qquad
 n_b\le XN^{a+B}.
\]
Here $n_b$ counts original unit positions of the component.

The positive-window estimate of Lemma~\ref{lem:positivewindow} uses only gcds of the heights
and the preceding interval reset. In the translated-window estimate there
is an additional gcd $g$ of \emph{differences}. At a restart the surviving
interval has span at most $2X=2p$ and contains at least
$s/2$ distinct types, with $s>N^{.337}$. If $p\mid g$ that interval
could contain at most three distinct types in the common residue class
modulo $p$. Thus $g$ is invertible. Division by $g$ places the types in
a translated interval of the divided span. In this argument the Farey
denominators are $\le D\le2\sqrt{N/s}<p$ and the signed integer used
to invert the numerator modulo a denominator $d$ has absolute value in
$[1,d/2]$. These multipliers are units, and the actual endpoints have
denominator $N$ in scaled coordinates. These facts verify the applications
of the exact-cardinality padding argument in Lemma~\ref{lem:translated}. In any unit
direction the positive window $[1,2X]$ therefore contains at most $N^{.141}$
types or labels, the wider positive window $[1,2XN^{a+B}]$ contains at
most $N^{.30}$ labels, and every translated interval of span $2X$ contains
at most $N^{.337}$ types.

\subsection{A Fourier window that annihilates the nonunit frequencies}
Count positive relations $qc=vb$ between distinct unit labels, with
$1\le q\le v\le X$, $(q,v)=1$ and the upper capacity bounds of Section~\ref{sec:count}.
In fact $q,v<p$: if either were $p$, both would be divisible by $p$.
Positive fractions in this box are unique by cross multiplication since
the absolute determinant is $<N$.

Use $P,Q$ for the dyadic upper endpoints of $v,q$, $V=X/P$, and $m$ for
the dyadic number of partners per denominator. If $V<N^\delta$ the
two-component construction at prime order uses the legal chart $q/b$. It gives
an empty arc for the reserved types, of length at least $mN/(100VN^j)$,
for each eligible denominator in a group. Choose
\[
 h=p\left\lfloor\frac{mN}{400pVN^j}\right\rfloor,\qquad
 f=h^{-1}1_{[0,h-1]}*1_{[-h+1,0]}
\]
on $\Z/N\Z$, with counting convolution. The unrounded length is at
least $N^{.95}/400$, so a translate fits and
$h/N\ge m/(500VN^j)$ for sufficiently large $N$. Its normalized
Fourier coefficients are nonnegative, sum to one, and satisfy
\[
 \widehat f(k)=\frac1{Nh}\left|\sum_{t=0}^{h-1}e^{2\pi i k t/N}\right|^2.
\]
For $k=pj'$, $1\le j'<p$, the sum splits into full periods of length $p$.
Thus $\widehat f(k)=0$ at every nonzero nonunit frequency.
With $S_b(y)=\sum_{x\in A}e^{2\pi i y(x/b)/N}$, the empty-arc inequality
for each eligible $q$ becomes
\[
  (h/N)^2|A|^2\le\sum_{k\in\U}\widehat f(k)|S_b(kq)|^2.
\]
For every remaining $k$, $k/b$ is a unit, so the translated-window bound
on $(k/b)A$ proves, by the identical Fej\'er-kernel estimate,
$\sum_{1\le q\le X}|S_b(kq)|^2\le200X|A|N^{.337}$. The sum over
the integer indices $q$ may include $q=p$ as an upper bound; this is
not a change of generator. The coefficient at frequency $0$ and the
large-numerator partner estimate have the same bounds as at prime order.

For $N^\delta\le V\le N^{.221}$, the medium-numerator argument uses
ordinary integers coprime modulo their denominator $q$ and the lattice
$\{(r,z): z\equiv rx/b\pmod N\}$ of determinant $N$. Its small-rectangle
selection ranges over $0<|r|\le160N^{.009+.221+.103}<p$, so $r/b$
is invertible when the positive-window estimate is invoked. In the large
rectangle $r=sq$ only enters a lattice-point and divisor count. This part
uses the determinant and the integer divisor estimates, with no inversion
of $r$. Thus both numerator ranges give Proposition~\ref{prop:positive}:
for each label and oriented rectangle there are at most $P N^{-\eta}$
partners. All parameters in the scalar comparisons of Section~\ref{sec:prime-parameters}
are powers or logarithms of $N$; the numerical margins are strict.

\subsection{Short rational relations at a square modulus}\label{rational}
\begin{lemma}
For any unit $r$ modulo $N=p^2$ there are coprime integers
$1\le v,q<p$ with $qr\equiv\pm v\pmod N$.
\end{lemma}
\begin{proof}
Order $0,r,\ldots,(p-1)r$ on the circle of circumference $p^2$.
Their $p$ gaps have average $p$. Equality in every gap would make all the
points multiples of $p$, since the set contains $0$. It also contains the
unit $r$. Some gap therefore has length $v<p$; its index difference has
absolute value $q\in[1,p-1]$. Dividing by their gcd is legal modulo $N$.
\end{proof}

Suppose $qc=-vb$ with $(q,v)=1$, unit coordinates and $qv<N$.
The smaller of $q,v$ is $<p$. Interchange the labels and the coordinates
if necessary so that $q\le v$. Solve $vk\equiv N\pmod q$ with
$1\le k\le q$, and set $l=(N-vk)/q$. Then $l>0$ and $k$ is a unit.
Also $ql\equiv-vk\not\equiv0\pmod p$, so $l$ is a unit.
In the legal chart $k/b$, the two labels have heights $k,l$ and
$vk+ql=N$. When $v,q$ lie in their respective coefficient intervals,
disjointness gives an actual certificate. Swapping the labels preserves
the assignment of their capacities.

In Lemma~\ref{lem:heavy}, use the preceding short-relation lemma on each pair
of heavy labels. For a short positive fraction requiring a complementary
negative fraction, the construction at prime order gives
\[
                      q'v+qv'=N.
\]
One coordinate of $(q',v')$ is at most $q$ or $v$ respectively, hence is
strictly below $p$. Since $q,v$ are units, $p\mid q'$ if and only if
$p\mid v'$, so neither is divisible by $p$. Their gcd divides $p^2$ and
is therefore one. Both coordinates are positive, their product is $<N$,
and the negative certificate just proved applies. This takes care of the
case in which the other coordinate exceeds $p$. The numerical capacities
and estimates at prime order give fewer than $.002N$ heavy positions.

The signed-list count at the end of Section~\ref{sec:finish} now applies with modulus $N$. Indeed $K_b=\lfloor .9\min(M_b,X)\rfloor<p$, so every index in the lists is a unit. A collision reduces by its common gcd, and its reduced coordinates have product less than $N$. For opposite signs the negative-relation argument above applies; for equal signs we have the bound $PN^{-\eta}$. The estimates of Section~\ref{sec:finish} therefore give more than $N$ distinct entries, all in the unit group of size $N-p$. This proves $I_1(p^2)=p^2$, since $N-1$ copies of a generator are zero-sum-free.

\section{Prime-cube order}\label{cube}
We prove that $I_1(p^3)=p^3$ for every sufficiently large prime $p$. The estimates on the multiplicities of individual residues are proved in Appendices~\ref{ci} and~\ref{mc}.

\subsection{Frequent units and integer sums}
Put $n=p^3$, $m=p^2$, $X=\sqrt n$, $L=\log(2n)$ and $\mathcal U=(\Z/n\Z)^\times$. Suppose that a sequence of length $n$ has no index-one selection as in Theorem~\ref{main}. We call it free. A chart is multiplication by a unit. A type is a residue and its stock is its multiplicity $c_x$. Least positive representatives lie in $[1,n]$ and a zero type gives a witness by itself. Write $n^{o(1)}$ for uniform subpower factors as $p\to\infty$; the notation in an upper or lower bound allows powers of $L$. Fix
\[
             J=\floor{X/L^6},\qquad J_0=\floor{J/1000},
             \qquad A=\{x\in\mathcal U:c_x\ge J\}.
\]
By the equality $I_1(p^2)=p^2$ proved in Section~\ref{square}, the nonunits account for at most $p^2-1$ positions. We use the capped bound $\sum_{x\in\mathcal U}\min(c_x,V)\ll(nV)^{2/3}L^{5/2}$ for $1\le V\le X$ from \eqref{ci:trim}, and the maximum $\max_{x\in\mathcal U} c_x\ll XL^{15/4}$ from Proposition~\ref{mc:th:main}. Thus
\begin{equation}\label{cube:mass}
           \sum_{x\in A}c_x=(1-o(1))n,\qquad |A|=Xn^{o(1)}.
\end{equation}
An interval $[F,U]$ is represented if every integer in it is a sum of actual positive heights of some of its assigned positions in one chart. If a coefficient $i$ represented in this chart is used at positive height $k$ with $ki\le n$, each contributing positive height scales without wraparound. This allows subsequent changes of chart whenever the final target is $n$.

We use both parts of Lemma~\ref{lem:padding} for intervals of ordinary integer sums.

\subsection{When a Farey denominator is a nonunit}
\begin{lemma}\label{cube:project}
Let $H\asymp J$. Fix a unit $z\bmod m$, a sign and bounds $a\le A_0$, $b\le D_0$ for positive fractions, with
\[
           A_0 D_0\le .55p,\qquad (m/H)D_0=o(p).
\]
In a free sequence the number of full unit types of stock at least $H$ with projection $\pm z a/b\bmod m$ in this box is at most
$O(A_0 D_0)+p^{1+o(1)}\sqrt{m/H}$.
\end{lemma}
\begin{proof}
Absorb the sign in $z$. Fractions are taken in reduced form and are unique over the rationals for each projected value by cross multiplication. Classes with one eligible lift cost at most $A_0D_0$. For each of the $p$ lifts $z'$ of $z$ collect the eligible types equal to $z'a/b\bmod n$. Each eligible type belongs to exactly one collection. Each remaining occupied class has an alternative lift of stock at least $H$.

We first record a lifting test. Suppose distinct classes have actual heights $w_i$ of gcd one and maximum $w\le .55p$ in one chart. Their stocks are at least $H$ and a different lift of one participating class is available at least $p$ times. If $H\sum w_i\ge4m$, the low types represent $[w^2,m]$. Shortest paths modulo $w$ and padding with $w$ first give $[w^2,w^2+w-1]$ with at most $w+1$ copies per type. The remaining copies extend this interval beyond $m$ since $H\gg p$. If the alternative lift has height $w_i+jm$, put $u=[j^{-1}]_p\in[1,p-1]$ and $l=p-u$. Then $m-lw_i\ge .45m>w^2$. After the additional chart $u$, take the low representation and $l$ copies of the alternative. The actual total is
\[
                 u(m-lw_i)+l(uw_i+m)=n .
\]
This contradiction proves $H\sum w_i<4m$ in the indicated range.

In one collection split the fractions dyadically in both coordinates. In each part their positive rational values have ratio at most four. Choose one $a_0/b_0$ as fraction. Partition the others by $g=(a_i,a_0)$, retaining the fraction for each argument. Divide all numerators by $g$. The first two resulting numerators are coprime. For any growing list beginning with these two, if $d$ is the lcm of its denominators, the weights $w_i=d(a_i/g)/b_i$ are primitive. At a prime dividing $d$ take a denominator of maximal valuation. A prime outside $d$ cannot divide the first two numerators. These weights are actual heights in chart $d/(gz')$ whenever their maximum is at most $.55p$. The first two weights are at most $A_0D_0$. By the lifting test their maximum is below $4m/H$. Appending a member increases the maximum by at most $4D_0$, since the lcm increases by at most $D_0$. A first crossing of $4m/H$ would therefore still have maximum at most $16D_0m/H<.55p$, a contradiction. At exhaustion the sum is below $4m/H$. Distinct positive weights then number at most $\sqrt{8m/H}$. There are only $p^{o(1)}$ dyadic parts and divisor classes since $\max_{t\le n^2}\tau(t)=n^{o(1)}$. This proves the bound, including singleton parts.
\end{proof}

\begin{lemma}\label{cube:reset}
Suppose $[F,U]$, $U<n$, is represented using at most $\lfloor J/2\rfloor$ positions of each type, with $1\le F\le U/100$. Write $w=U/X$. If $w\ge n^{.005}$, some unit chart puts at least $w n^{-o(1)}$ types of $A$ in one dyadic band of positive heights at most $F$.
\end{lemma}
\begin{proof}
Set $H=\lfloor J/2\rfloor$, $D=\lceil 10n/U\rceil$, $R=2n/H$. Every tested type has $H$ positions outside the represented interval. For a unit of height $x$ in its chart, take the two neighbors of $x/n$ in the Farey sequence of order $D<n$. Their positive remainders $z=dx-an$ and $y=bn-ex$ satisfy $ez+dy=n$, $d+e>D$. The smaller of $z,y$ is at most $n/(d+e)$. The products $dz$ and $ey$ have product at most $n^2/4$. If the smaller remainder is $z$ and $dz>n/2$, then $ey<n/2$ and $y<n/d<2z$; the reversed case is identical. We obtain a signed relation $q x=\pm v\bmod n$ with
\[
                     q\le D,\qquad v\le 2n/D\le U/5,
                     \qquad qv\le n/2 .
\]
If $p\mid q$, then $p\mid v$, and $q<p^2$. Divide by $p$ and reduce modulo $m$. The resulting unit coordinates satisfy $ab\le p/2$, $b\le D/p$. Divide the positive coordinates into geometric ranges of ratio $1.03$. Each occupied rectangle has upper side product at most $(1.03)^2p/2<.55p$, and $(m/H)(1.03D/p)=O(pL^6/w)=o(p)$. Lemma~\ref{cube:project} over $O(L^2)$ rectangles and two signs costs $n^{5/12+o(1)}=o(|A|)$ types.

Otherwise reduce the full relation in unit coordinates. For a negative fraction with $v\ge F$ choose $1\le k\le q$ with $vk=n\bmod q$, $l=(n-vk)/q$. Then $kx=l\bmod n$. If $p\mid k$, replace $(k,l)$ by $(k+q,l-v)$; $l>v$ since $qv<n/2$ (the modulus is odd). Now $k$ is a unit. The coefficient $v$ belongs to $[F,U]$, $q\le H$, and $vk+ql=n$, a contradiction. For a positive fraction with $v\ge n/H$ choose $i\in[F,F+v-1]$ with $qi=n\bmod v$. We have $i\le U$ and $qi\le DF+qv<n$. Use coefficient $i$ at height $q$ and $(n-qi)/v\le H$ exterior copies at height $v$. Thus each remaining full type has a signed fraction with numerator below $F$ in the negative case and below $n/H$ in the positive case.

We count the positive assignments with numerator greater than $F$. Take dyadic upper bounds $P,Q$ and group denominators with between $t$ and $2t-1$ numerators, $t$ a power of two. In chart $q$ times the interval chart, use $q[F,U]$ and $q-1$ copies of one numerator $v$ with $(v,q)=1$. These represent $[q(F+v),qU]$ by first filling the residue modulo $q$. Here $U\gg R$, $H\gg D$ with power margins, so the width exceeds $P$. Append remaining copies of all group numerators of that denominator, obtaining $F'\le 2QP$, $F'\le U'/2$, $U'\gg QU+tPH$. We have $F'<n$ since $DR=o(n)$; hence $U'<n$. If $QU+tPH\le 1000m$, the entire group costs $O((m/U)(m/H))$ types (if nonempty both upper bounds are positive constant multiples of at least one). Otherwise one may take $U'\ge(QU+tPH)/8>100m$.

For these latter groups the one-exterior-type argument of Section~\ref{sec:interval} applies at $n$ since all denominators up to $D'=\lceil4n/U'\rceil$ are below $p$. Explicitly, for an exterior height $x'$ let $z'=d'x'-a'n>0$, $y'=b'n-e'x'>0$ at its two Farey neighbors of order $D'$. If $y'<F'$ there is a small negative remainder. If $F'\le y'\le U'$ the identity $e'z'+d'y'=n$ gives a witness. Otherwise $d'<n/U'$, $e'>3n/U'$, $z'<U'/3$. For $z'>2n/H$ put $i=\lceil(y'-U')/z'\rceil$ and use $(e'+id')z'+d'(y'-iz')=n$. Here $y'-iz'\in[F',U']$ and $e'+id'<2D'+n/z'\le H$. Thus some $1\le s\le D'$ gives a signed remainder of size at most $\max(F',2n/H)$.

Fix a type $a/b$ in the group. For each $q\ne b$ its exterior copies are disjoint from the new interval. The test gives $sqa\pm bz''=kn$, with
\[
 s\le S=C\min(D/Q,R/(tP)),\qquad |k|\ll 1+bQP/n .
\]
Indeed $sqa\ll DR$, $bR\ll DR$ and $|z''|\le\max(2QP,R)$. For $q=b$ use $s=1,k=0$ in the congruence modulo $b$. For fixed $s$, $(s,b)$ divides $k$ and each such $k$ gives at most $(s,b)$ residue classes for $q\bmod b$. Each class occurs at most twice in the dyadic interval. Since $\sum_{s\le S}(s,b)\le S\tau(b)$, the number of types in the group is
\[
 \ll D^2R/n+\tau(b)\min(tQ,tD/Q,R/t)
 \ll D^2R/n+\tau(b)R^{1/2}D^{1/4}.
\]
Use $tS\ll R/P$, $bQ\ll D^2$, $t\le P$, and the trivial bound of $Q$ denominators. The last inequality follows by two geometric means. The sum over $O(L^3)$ groups is $o(|A|)$: the first term is $Xn^{o(1)}/w^2$, the second at most $n^{3/8+o(1)}$, and the small groups cost $n^{1/3+o(1)}$. The remaining $\gg |A|$ types have numerator at most $F$ in absolute value. Group by signed denominator and dyadic numerator. There are $O(DL)$ possibilities, yielding the claimed number in one unit chart.
\end{proof}

\subsection{Components and short intervals}
\begin{lemma}\label{cube:forbid}
No subset of $A$ has, in one unit chart, primitive positive heights of maximum $W$ in $[n^{.01},n^{.32}]$.
\end{lemma}
\begin{proof}
The padding argument, even using shortest paths of length at most $W-1$, gives an interval with $F_0\le 2W^2$, $w_0=U_0/X\ge W n^{-o(1)}$, using at most $\lfloor J/2\rfloor$ copies per type. Use only the unused copies of $W$ if desired for the latter bound. Then $F_0/U_0=o(1)$ and $F_0<n$. In general take the band supplied by Lemma~\ref{cube:reset}, of size $b\ge w n^{-o(1)}$. Divide its heights by their gcd (a unit). The new maximum $v$ satisfies $b\le v\le F$, and all heights exceed $v/2$. Using at most $\lfloor J/2\rfloor$ copies per type, padding gives $F'\le 3v^2/b$ and $w'=U'/X\ge b v n^{-o(1)}$ whenever $\lceil2v/b\rceil+1\le J/4$. The new interval is built afresh. In particular
\[
 F'\le n^{o(1)}F^2/w,\qquad w'\ge w^2 n^{-o(1)},\qquad
 F'/w'\le n^{o(1)}F/w^2 .
\]
On the first pass the reserve is $O(Wn^{o(1)})$, $F_1\le W^3 n^{o(1)}<n$, and $F_1/w_1\le n^{o(1)}$. On later passes the reserve is $n^{o(1)}$, $F'/w'\le n^{o(1)}$, and while $U<n$ we have $F'\le Xn^{o(1)}<n$. All finite passes have $F/U<1/100$ and $w\ge n^{.005}$. The exponent of $w$ starts at least $.01-o(1)$ and at least doubles up to $o(1)$ errors, so within seven passes $U\ge n$. This gives the target.
\end{proof}

Join two types of $A$ when their ratio has a positive rational expression of height at most $n^{.01}$ (height is the maximum of its two coordinates, with unit denominator). All pairs along a path have such a ratio. Multiplying two consecutive short expressions gives height at most $n^{.02}$, and Lemma~\ref{cube:forbid} forces its reduced height below $n^{.01}$. The short ratios are consistent as ordinary rationals since both cross products in a triangle are at most $n^{.03}<n$. In one component divide every rational coordinate by the largest, obtaining positive fractions at most one with denominators at most $n^{.01}$. Starting with the coordinate one, increase the common denominator by successive lcms. A first crossing of $n^{.01}$ gives primitive integer heights of maximum between $n^{.01}$ and $n^{.02}$, excluded by the lemma. Thus a component has a unit label $b$ with its types of the form $b\lambda_x$, with distinct positive $\lambda_x\le n^{.01}$ of gcd one.

Two distinct labels have no signed unit fraction of height at most $n^{.29}$. Such a fraction gives a ratio between chosen types of height at most $n^{.30}$. A positive ratio is ruled out by Lemma~\ref{cube:forbid} or joins the components. For a negative coprime ratio $-v/q$, the identity $vk+ql=n$, $1\le k\le q<p$, $l>0$ gives a legal chart and sufficient stocks $v,q<J$. In particular labels are distinct. Put $n_b=\sum_{x\text{ in }b}c_x$; then $n_b\le Xn^{.01+o(1)}$. Reserve $J_0$ copies of each member. Padding the positive $\lambda_x$ with at most $n^{.01}+1$ additional copies per type and then appending the rest gives component $b$ every coefficient in an integer interval $[f_b,M_b]$ with
\begin{equation}\label{cube:cap}
      f_b\le 2n^{.02},\qquad M_b\ge .998n_b,\qquad M_b\ge J/2 .
\end{equation}
Every coefficient used at a positive label height with product at most $n$ lifts to its physical positions. Components use disjoint positions.

\begin{lemma}\label{cube:windows}
In every unit chart $[1,2X]$ contains at most $n^{.14}$ members of $A$ and at most $n^{.14}$ labels. The interval $[1,X n^{.012}]$ contains at most $n^{.26}$ labels. Every translated interval of span $2X$ contains at most $n^{.34}$ members of $A$.
\end{lemma}
\begin{proof}
If the first assertion fails, take one type per counted label if necessary. Some dyadic band has $b\ge n^{.14-o(1)}$ types of heights $\le 2Xn^{.01}$. Divide by their gcd and write $v$ for the new maximum. The reserve $O(v/b+1)$ fits. With half the stock per type we obtain $F\le3v^2/b<n$, $w=U/X\ge bv n^{-o(1)}$, and $F/U\ll v n^{o(1)}/(X b^2)=o(1)$. Under freeness $U<n$, so $v\le X n^{o(1)}/b$. Lemma~\ref{cube:reset} gives a band of $b'\ge bv n^{-o(1)}$ types up to $F$. Its required reserve is $O(v n^{o(1)}/b^2+1)\ll J/4$. The new start is at most $O(v^3n^{o(1)}/b^3)\le X^3n^{o(1)}/b^6<n$, while the endpoint is at least $X(b')^2n^{-o(1)}\ge X b^4n^{-o(1)}>n$. For the wider interval, a violation gives $b\ge n^{.26-o(1)}$ types of maximum $v\le X n^{.022}$ in a dyadic band after normalization. Already $3v^2/b<n$, $2v/b+2<J/4$, and $X b^2n^{-o(1)}>n$.

For the translated bound we give the affine argument of Section~\ref{sec:local} with its unit checks. Suppose $s>n^{.34}$ types lie in an interval of span $2X$. Put $B_0=\lceil100L\rceil$, $r=\lceil s/(100B_0)\rceil$ and $Y=\sqrt{nr}/100$. Any $r$ types in $[1,Y]$ suffice: after dividing their gcd, padding with maximum $v\le Y$ starts at most at $2Y^2/r+Y<n$, its reserve is $O(Y/r+1)=o(J)$, and the unused total exceeds $Jr(r+1)/4>n$.

If an interval crosses zero, choose a sign to put at least half its elements in $[1,2X]$. Otherwise divide the gcd of the ordinary coordinate differences whenever it exceeds one, shrinking the span. This divisor is a unit: if divisible by $p$, an interval of span $2X$ could hold at most $1+2X/p<s/2$ such types. After this change a wrap again finishes the proof. At a stage with primitive differences, endpoints $x_1,x_2$, span $W$ and $s'\ge s/2$ types, put
\[
 d_0=\lceil2W/(s'-1)\rceil,\qquad D=\lfloor(6/5)\sqrt{n/W}\rfloor .
\]
We have $d_0W\le 30n/s<Y/100$, $D\le2\sqrt{n/s}<p$, since $.34>1/3$. All positive Farey denominators here are units.

For a reduced $a/d$ of order $D$ strictly between $x_1/n$ and $x_2/n$, if $dW\le Y$, the signed distances $dx-an$ put at least $r$ types in $[1,Y]$ in one chart. If $an/d$ is at least $d_0W/d$ from both endpoints, the exact-length offset padding represents $an-dx_1$ by exactly $d$ offsets. The selected heights sum to $an$. Here $d\ge2$; choose $v$ with $0<|v|\le d/2$ and $va=1\bmod d$. The new heights $n/d+v(x-an/d)$ are positive because $d^2W<2n$, and sum to $n$. The multiplier $v$ is a unit. In the central case $d\ge 2d_0$ follows from the two margins.

All crossings are therefore close to an endpoint. Trim through the last left crossing and back to the first right crossing. The trimmed sets each have fewer than $r$ types since their distances in the corresponding signed unit chart are at most $d_0W<Y$. The endpoint neighborhoods have width less than $W/100$ by $dW>Y$. The remaining interval lies in a single Farey gap; its endpoints have denominator $n$ when scaled by $n$. Restart if its span $W'$ is less than $.9W$ or if its differences permit gcd division. Such a restart shrinks the span by at least a factor $.9$, so at most $B_0$ stages occur and at least $s/2$ types are retained.

In a surviving gap $a/d<b/e$, take the smaller of the midpoint heights $dx-an$ and $bn-ex$. It is at most $n/(d+e)\le n/(D+1)$ by the Farey identity. In that chart let $u,v$ be the least and greatest remaining height, $t=d$ or $e$ the step. Then $v-u=t W'$, $(u,t)=1$, and $uv\le((u+v)/2)^2\le25nW/36$. If $v\le Y$ we are done. Otherwise for the $s''\ge s/2$ retained types put $d'=\lceil2W'/(s''-1)\rceil$. The offsets $(x-u)/t$ have primitive differences, so exact-length padding attains $n$ whenever
\[
 ku=n\bmod t,\qquad (n+td'W')/v\le k\le(n-td'W')/u,\qquad k\le J.
\]
These two endpoints ensure $k\ge2d'$ whenever an integer between them is used. The interval width is $tW'(n-d'(u+v))/(uv)>t$ because $W'\ge .9W$, $d'(u+v)<n/20$ (use $d'\ll W/s+1$, $u+v\le2\sqrt{nW}$ and $W\le2X$). Its first integer of the required residue class is at most $n/Y+d'+t+1<J$ since $v>Y$, $tW'\le v$ and $t\le 2\sqrt{n/s}$. This proves the translated bound.
\end{proof}

\subsection{Counting full positive relations}
\begin{proposition}\label{cube:partners}
Fix a label $b$. Consider reduced positive unit relations $c/b=v/q\bmod n$ between distinct labels, oriented with
\[
           q\le v\le X,\qquad q\le .9M_c,\qquad v\le .9M_b .
\]
In dyadic bands $v\in(P/2,P]$, $q\in(Q/2,Q]$ there are at most $P n^{-.004}$ such $c$ for large $p$.
\end{proposition}
\begin{proof}
The reduced fraction for a ratio in this square is unique by cross multiplication. Write $V=X/P$. We have $P>n^{.29}$ by label separation. Group denominators with $t$ through $2t-1$ numerators as before, $t$ dyadic.

First suppose $P\ge n^{.46}$. Denominators $q\le n^{.01}$ cost at most $O(n^{.15})$ partners by the first window of Lemma~\ref{cube:windows}. For a larger $q$, multiply by $q/b$ and start with one partner $v$. In this chart the two labels have heights $q,v$. An interval starts at $F=q f_b+v(f_c+q)$ and ends at $U=qM_b+v(M_c-q)$. To see this, choose a coefficient of $c$ among $f_c,\ldots,f_c+q-1$ to meet the residue modulo $q$; this covers from $F$ to $qM_b+vf_c$. Its width $q(M_b-v-f_b)$ exceeds $v$. Extend by increments of $v$. The final width is $\gg vM_c$ since $q\le .9M_c$, $v\le .9M_b$ and $f_i=o(M_i)$. If $F\ge n$, then $qv\ge n-4Xn^{.02}$, hence both coordinates are $\ge X-4n^{.02}$. Discard all such pairs at a cost $O(n^{.04})$ per label. Group the rest anew. For each denominator append all other partners in its group: their initial costs $v_i f_i\ll Pn^{.02}$ fit inside the existing width $\gg PJ$. The width attained is $\gg tPJ$, with start $<n$ and end $<n$ by freeness. A reserved copy remains of each type of $A$. Consequently in chart $q/b$ the reflection of this interval is an empty arc of length $\gg tPJ$ for $A$.

Choose an integer $h\asymp tPJ$, with a sufficiently small fixed constant so that a translate of the triangular function $f=h^{-1}1_{[0,h-1]}*1_{[-h+1,0]}$ fits in each empty arc of the group. Necessarily $h<n/2$. Put $\alpha=h/n$, so $\alpha\gg t/(V L^6)$. Use normalized Fourier coefficients of $f$ and $S(k)=\sum_{x\in A}\exp(2\pi i k[xb^{-1}]_n/n)$. The coefficients $\widehat f(k)$ are nonnegative of sum one and $\widehat f(0)=\alpha$. Translation, inversion and Cauchy--Schwarz give
\[
          \alpha^2 |A|^2\le\sum_{k\ne0}\widehat f(k)|S(kq)|^2 .
\]
For centered $k\ne0$, $\widehat f(k)\ll1/(\alpha k^2)$. The nonzero multiples of $p$ cost $O(|A|^2/(\alpha p^2))=o(\alpha^2|A|^2)$ since $V\le n^{.04}$.
For unit $k$ the Fej\'er estimate gives
\[
                 \sum_{1\le q\le X}|S(kq)|^2\ll X |A| n^{.34}.
\]
Indeed majorize the $q$ range by twice the Fej\'er weights of length $2\lceil X\rceil+2$. On expanding the square, divide the distances from each point of $kA/b$ into one-sided intervals of width $1/\lceil X\rceil$ on the unit circle. Each contains at most $n^{.34}$ points by Lemma~\ref{cube:windows}; the kernel is $O(X/(1+i^2))$ on the $i$th such interval. Summing first over group denominators yields $O(n^{.34+o(1)}V^2/t)$ partners. Relative to $P$ this is $O(n^{-.16+o(1)}V^3/t)$. Summing in $t$ and including the discarded pairs proves the assertion throughout this range.

Now $n^{.29}<P<n^{.46}$. We have $t\le n^{.14}$ by the positive window. In chart $q/b$, pay the initial coefficients of $b$ and every partner of denominator $q$ in the group. Above these fixed terms all increments through the remaining capacities are allowed. For $q>1$ the numerators give at least $t/(1+P/q)$ distinct units modulo $q$. With zero adjoined these fill the group in at most $h\le\min(q-1,\lceil 3P/t\rceil)$ summands by the Cauchy--Davenport--Chowla addition theorem (each addition grows a proper sumset by at least the number of distinct nonzero units in this set). For $q=1$ take $h=0$. At cost at most $hP$ choose a residue; adding pivots of height $q$ gives $[hP,hP+P]$ above the initial costs. At most $2P+1$ pivot increments and $h$ increments per numerator suffice. They cost $o(J)$ per label. Append further increments to obtain
\[
 F\ll n^{.02}(q+tP)+\min(qP,3P^2/t),\qquad U\gg J(q+tP).
\]
Here $F<n$, $F/U=o(1)$ by the $qP$ bound and $P=o(J)$, and $U<n$ under freeness. Since $U\gg JP\gg m$, every Farey denominator in the one-exterior test of Lemma~\ref{cube:reset} is below $p$. Its $J_0$ reserved copies yield for each $x\in A$ a nonzero $s$ with
\[
 |sq|\le R=CXL^6Q/(tP),\qquad
 |\langle sqx/b\rangle_n|\le Z=C(XL^6+n^{.02}tP+P^2/t).
\]
Brackets here indicate the centered remainder. Take $B_1=n^{.01}$. There exists $x\in A$ for which the lattice $\{(r,z):z=rx/b\bmod n\}$ has no nonzero point in the centered rectangle of half-sides $RtB_1/P,ZtB_1/P$. The first side is $\ll n^{.22+o(1)}<p$, the second is $o(X)$: bound its three terms by $n^{.5+.14+.01-.29+o(1)}$, $O(n^{.02+.28+.01})$, and $O(n^{.46+.01})$. Nonzero first coordinates in this rectangle are units and each rules out at most $2n^{.14}$ choices by the positive window. Their total is $o(|A|)$. There are no nonzero axis points.

For that $x$ the larger rectangle of half-sides $R,Z$ contains $O(1+RZ/n+P/(tB_1))$ lattice points. Scale it to the unit square. Its lattice determinant becomes $n/(RZ)$; its minimum length is greater than $tB_1/P$. Lines parallel to a primitive shortest vector of length $l$ have spacing $n/(RZl)$, and points on any line have spacing $l$. This proves the count by multiplying the two line and point bounds (if $l>3$ only the origin occurs). Each eligible $q$ divides a nonzero $|r|=|sq|$ at a counted point, with at most $n^{o(1)}$ divisors. The partner count divided by $P$ is therefore
\[
 \ll n^{o(1)}\{t/P+tRZ/(nP)+1/B_1\}
 \ll n^{o(1)}\{t/P+1/P+n^{.02}t/X+P/X+1/B_1\}.
\]
Summing over $O(L)$ groups preserves a saving of at least $n^{-.004}$. This completes the proof.
\end{proof}

\subsection{Fractions between heavy labels modulo the square}
\begin{lemma}\label{cube:heavybox}
Fix $1.3X\le T\le X n^{.011}$, a sign and a unit label $b$. Among labels with $n_c\ge T$, at most $p^{1+o(1)}$ satisfy
\[
       c/b=\pm a/d\pmod m,\qquad
       1\le d\le a\le T/p,\qquad ad\le p,
\]
with reduced unit coordinates.
\end{lemma}
\begin{proof}
Split both coordinates into geometric intervals of ratio $\rho=1.01$ with upper endpoints $A_0,D$. In an occupied box $D\le\rho\sqrt p$, $A_0D\le\rho^2p$, and $A_0\le \rho T/p<n^{.19}$. The sign is absorbed into the label. For every lift $z$ of the signed distinguished class modulo $m$, collect the full labels $c=z a_i/d_i\bmod n$ assigned to this box. Any eligible label can be assigned a representation and appears in just one row for that representation. Fractions in each box have product bounds guaranteeing uniqueness modulo $m$ by cross multiplication. In a single row no two fractions have the same denominator: their ratio would have full height at most $A_0<n^{.29}$, contrary to label separation.

Fix a fraction in the row, denote its numerator by $a_0$, and group the other fractions by $g=(a_i,a_0)$. Include the fixed fraction in each nonempty group, write $a'_i=a_i/g$, $A'=A_0/g$, and start the list with the fixed fraction and one other member. Its first two numerators are coprime. Let $d_* $ be the lcm of all denominators so far, and set
\[
           w_i=d_* a'_i/d_i,qquad W=\sum_i w_i .
\]
The weights are primitive by the valuation argument in Lemma~\ref{cube:project}. They are full label heights in chart $d_* /(gz)$ whenever $W<n$. The first pair has $W\le2A_0D=o(X)$.

Suppose that appending a $k$th member gives the first $W\ge .82X$, $k\ge3$. Before this step the lcm was $d_{\rm old}$ and each rational value $a'_i/d_i$ was at least $A'/(\rho D)$. Thus
\[
 d_*\le Dd_{\rm old}< \frac{.82\rho X D^2}{(k-1) A'},\qquad
 \frac{d_*(A')^2}{n}<\frac{.82\rho^4}{k-1}<.44 .
\]
Here $D^2 A'\le\rho^3p^{3/2}$. Also $W\ll DX$: when the new member is added the lcm grows by at most $D$, and the largest and smallest rational values in the box differ by at most $\rho^2$. All these label heights are therefore actual positive representatives.

Start each component at $f_i$. Choose further counts $0\le h_i<d_i$ so that $\sum_i (f_i+h_i)w_i=n\bmod d_*$. Every residue is attainable since the weights generate modulo $d_*$, and each has additive order dividing $d_i$. The total initial weight is at most $(2n^{.02}+D)W=o(n)$. For each $i$ we may add up to $K_i=\lfloor(M_i-f_i-h_i)/d_i\rfloor$ packets of $d_i$ label units; their weights after division by $d_*$ are $a'_i$. We have $M_i\ge.998 T\ge1.297X$ and $D A'\ll p=o(X)$, so $K_i\gg A'+1$ uniformly with a factor tending to infinity. Padding these coprime-together weights with the elementary shortest-path argument gives an interval starting at $v^2$, $v=\max a'_i\le A'$, using at most $v+1$ packets of each type for the initial interval of width $v$. Repeated weights can be pooled or the initial stock taken from one representative. The starting weight in full units is below $.44n$. Appending the unused packets gives a full-weight endpoint at least
\[
      \sum_i (M_i-f_i-h_i-d_i(v+2))w_i
      \ \ge\ (1-o(1))(.998)(1.3) X W>1.05n .
\]
Thus the divided target $(n-\sum(f_i+h_i)w_i)/d_*$ lies in the interval. The realized coefficients belong to $[f_i,M_i]$ and lift using disjoint components to a witness. This contradiction rules out the first crossing.

On exhausting the list, $W<.82X$ implies $d_*\le X D<n$, since even one rational value is at least $1/D$. Every distinct denominator divides this one integer. Hence a group has only $n^{o(1)}$ members. The divisor classes and geometric boxes likewise cost $n^{o(1)}$. Summing over $p$ rows proves the estimate.
\end{proof}

\subsection{Large components and signed multiples}
\begin{lemma}\label{cube:heavy}
The components of mass $n_b\ge1.3X$ carry $o(n)$ positions.
\end{lemma}
\begin{proof}
Fix one dyadic band $T\le n_b<2T$ beginning at $1.3X$. We have $T\le X n^{.011}$ for large $p$. For every pair of its labels let $r=c/b$. The smallest circular gap among $0,r,\dots,\lfloor X\rfloor r$ has length $<X$. It gives $qr=\pm v\bmod n$, $q,v\le X$, $qv<n$. If $p\mid q$ then $p\mid v$, and division by $p$ gives a projected fraction of product $\le p$, both coordinates $\le T/p$. They are units at $m$ since $q,v<p^2$, and common ordinary factors can be canceled. Orient the smaller projected coordinate as denominator and apply Lemma~\ref{cube:heavybox}. Otherwise we may reduce the full fraction.

Here is the complete negative-fraction test. If $qr=-v\bmod n$ with $(q,v)=1$, both units, $qv<n$, and the stocks permit coefficients $v$ for $b$ and $q$ for $c$, choose $1\le k\le q$ with $vk=n\bmod q$ and $l=(n-vk)/q>0$. Then $kr=l\bmod n$. For unit $k$ the identity $vk+ql=n$ gives a witness. If $p\mid k,l$ and $l>v$, the pair $(k+q,l-v)$ gives the witness. In the only remaining case $k\le q$, $l\le v$ and $(k/p)r=l/p\bmod m$. In all applications here $q,v\le T<p^2$, so both divided coordinates are units, and their product is at most $qv/p^2<p$. Thus this last case again falls under Lemma~\ref{cube:heavybox} after orientation. When $qv<n/2$ one always has $l>v$, so this last case disappears.

For a positive reduced fraction whose coordinates are both $\le 2n/T$, retain the full positive relation. If $v>2n/T$, choose $1\le v'\le v$ with $qv'=n\bmod v$ and set $q'=(n-qv')/v\in(0,T/2)$. Then $q'r=-v'\bmod n$ and $q'v'<n$ since $v'\le v$. When $q>2n/T$, instead choose $1\le q'\le q$ with $q'v=n\bmod q$ and put $v'=(n-q'v)/q<T/2$. Again $q'r=-v'\bmod n$ and $q'v'<n$. These congruences use only that the original $q,v$ are units. If $p$ divides one of $q',v'$, divide both by $p$ and apply Lemma~\ref{cube:heavybox}; otherwise reduce and use the negative test.

All initial or complementary negative coordinates fit the upper capacities, since $\max(X,T/2)\le .9(.998)T$. If a coefficient falls below its $f_i$, orient that small coordinate as denominator. It is at most $2n^{.02}$, and the numerator is at most $T$. The wider window of Lemma~\ref{cube:windows} in the corresponding negative chart bounds the number of these partners per label by $O(n^{.02+.26})$. For retained positive fractions orient with larger coordinate as numerator; the capacities satisfy the $.9$ conditions above. Proposition~\ref{cube:partners}, summed over dyadic boxes with $P\le4n/T$, gives at most $O(L(n/T)n^{-.004})$ such partners per label. The other pairs have been assigned, in one orientation, to the $p^{1+o(1)}$ projected partners per label. If there are $s$ labels in the band, counting its $s(s-1)/2$ unordered pairs implies
\[
        s\ll 1+L(n/T)n^{-.004}+n^{.28}+p^{1+o(1)} .
\]
Multiplying by $2T$ and summing over $O(L)$ bands costs $o(n)$ since $T\le X n^{.011}$. This proves the claim.
\end{proof}

\begin{proof}[Proof of $I_1(p^3)=p^3$]
For each light component, form the two lists $\pm i b$ for $1\le i\le K_b=\lfloor\min(.9M_b,.68X)\rfloor$. Their total length before deletion is $S_0=2\sum_b K_b$, with the sum over the light components. These components carry $(1-o(1))n$ positions. Since $K_b\ge(.68/1.3)n_b-1$ and there are at most $|A|=Xn^{o(1)}$ labels,
\[
 S_0\ge \left(\frac{2(.68)}{1.3}-o(1)\right)n.
\]
Deleting indices divisible by $p$ removes $2\sum_b\lfloor K_b/p\rfloor\le S_0/p=o(n)$ entries, since $S_0\le2X|A|=n^{1+o(1)}$. The remaining lists of units therefore have total length $S>1.04n$ for all sufficiently large $p$.

A same-sign coincidence between labels yields a full positive relation by canceling an ordinary gcd which is a unit modulo $n$. Orient it as in Proposition~\ref{cube:partners}. At fixed $P,Q$ each partner costs at most $2K_b/P$ coincidences per sign. Thus the total of such pairs is $O(L^2 n^{-.004}\sum_b K_b)=o(n)$. For an opposite-sign coincidence the reduced coordinates are within their upper capacities and their product is at most $.68^2n<n/2$. By the negative test one coefficient must be below its component start. Orient it as denominator. There are $O(n^{.02+.14})$ such partners per label by the first positive window, since the numerator is at most $X$. The greater coordinate exceeds $n^{.29}$ by separation, so at most $O(X/n^{.29})$ multiples occur per pair. Over all labels this costs $O(|A|n^{.16}X/n^{.29})=o(n)$. Within one label there are no coincidences since $2K_b<n$. Passing from the lists to their union loses at most the number of unordered coincident pairs. This yields more than $n$ distinct residues, a contradiction.

Finally $n-1$ copies of $1$ have no nonempty zero sum even before choosing a chart, since a unit has additive order $n$. This proves sharpness.
\end{proof}

\section{Prime-fourth-power order}\label{fourth}
We prove that $I_1(p^4)=p^4$ for every sufficiently large prime $p$.

\subsection{Frequent units and integer sums}\label{four:s1}
Put $n=p^4$, $m=p^3$, $X=\sqrt n$, $L=\log(2n)$ and $\mathcal U=(\Z/n\Z)^\times$. Assume that a sequence of length $n$ is free, that is, has no index-one subsequence. A chart is multiplication by a unit. A type is a residue and its stock is its multiplicity $c_x$. Least positive representatives lie in $[1,n]$ and a zero type gives a witness by itself. Write $n^{o(1)}$ for uniform subpower factors as $p\to\infty$; the notation in an upper or lower bound allows powers of $L$. Fix
\[
             J=\floor{X/L^8},\qquad J_0=\floor{J/1000},
             \qquad A=\{x\in\mathcal U:J\le c_x\le \lceil X L^8\rceil\}.
\]
Proposition~\ref{fstock:main} shows that the discarded positions, including all nonunits, number $O(n/L^2)$. Only positions on the retained types will be used. In particular

\begin{equation}\label{four:mass}
           \sum_{x\in A}c_x=(1-o(1))n,\qquad |A|=Xn^{o(1)}.
\end{equation}
An interval $[F,U]$ is represented if every integer in it is a sum of actual positive heights of some of its assigned positions in one chart. If a coefficient $i$ represented in this chart is used at positive height $k$ with $ki\le n$, each contributing positive height scales without wraparound. This allows subsequent changes of chart whenever the final target is $n$.

The interval constructions below use Lemma~\ref{lem:padding}.

\subsection{Farey denominators divisible by \texorpdfstring{$p$}{p}}\label{four:s2}

\begin{lemma}\label{four:reset}
Suppose $[F,U]$, $U<n$, is represented using at most $\lfloor J/2\rfloor$ positions of each type, with $1\le F\le U/100$. Write $w=U/X$. If $w\ge n^{.005}$, some unit chart puts at least $w n^{-o(1)}$ types of $A$ in one dyadic band of positive heights at most $Z=\max(F,2m/H)$, where $H=\lfloor J/2\rfloor$.
\end{lemma}
\begin{proof}
Set $H=\lfloor J/2\rfloor$, $D=\lceil 10n/U\rceil$, $R=2n/H$. Every tested type has $H$ positions outside the represented interval. For a unit of height $x$ in its chart, take the two neighbors of $x/n$ in the Farey sequence of order $D<n$. Their positive remainders $z=dx-an$ and $y=bn-ex$ satisfy $ez+dy=n$, $d+e>D$. The smaller of $z,y$ is at most $n/(d+e)$. The products $dz$ and $ey$ have product at most $n^2/4$. If the smaller remainder is $z$ and $dz>n/2$, then $ey<n/2$ and $y<n/d<2z$; the reversed case is identical. We obtain a signed relation $q x=\pm v\bmod n$ with
\[
                     q\le D,\qquad v\le 2n/D\le U/5,
                     \qquad qv\le n/2 .
\]
Suppose $p\mid q$, hence $p\mid v$. As $D=O(X/w)<p^2$, division by $p$ and ordinary reduction give
\[
            b x=\pm a+t m\pmod n,\qquad b\le D/p,\quad
            pa\le U/5,\quad ab\le p^2/2
\]
with $(a,b)=1$, both units, and $t\bmod p$. If $t=0$ this is already a full relation and is handled below. If $a\le Z$, assign this type to its small height $a$ in one of $p$ charts for each signed denominator: in the charts $\pm(b+im)$ the $p$ lifts of its signed projected height are permuted. Across all denominators there are $O(D)$ charts.

It remains to handle $a>Z$ and $t\ne0$. In the negative case choose $1\le k<pb$ with $ak\equiv m\pmod b$, $tk\equiv1\pmod p$. Then $kx=l=(m-ak)/b\bmod n$, a positive height since $ak<pab\le m/2$. The coefficient $pa$ is in $[F,U]$, and there are $pb\le D\le H$ exterior copies. They give $k(pa)+l(pb)=n$ in a unit chart.

In the positive case choose $1\le v'<pa$ with $bv'\equiv m\pmod a$ and $btv'\equiv a\pmod p$. Put $d'=(m-bv')/a$. Then $0<d'<m/a<H$, $td'\equiv-1\pmod p$, and $d'x=-v'\bmod n$. Both coordinates are units and coprime since a common divisor divides $m$. If $v'\ge F$, try $1\le k\le d'$ with $v'k\equiv n\pmod {d'}$, and $l=(n-v'k)/d'>0$. We have $v'd'<n$ and $kx=l\bmod n$. A unit $k$ gives a witness using coefficient $v'\le pa\le U$ and $d'$ exterior copies. If $p\mid k,l$ and $l>v'$, replace $(k,l)$ by $(k+d',l-v')$. In the remaining case $k_0=k/p\le d'/p$ and $l_0=l/p\le v'/p<a$ give $k_0x=l_0\bmod m$. Thus $ak_0=bl_0$ as ordinary integers since $ak_0< m/p$ and $bl_0<ab<m$. This contradicts $a\mid l_0$.

The only leftover from this positive case has $v'<F<a$. Fixing $b,v'$ allows $n^{o(1)}$ choices for $a$, as $a\mid m-bv'$ and $0<m-bv'<m$. Each determines $t$ from $btv'\equiv a\pmod p$, and hence determines $x$. If this case accounts for $\gg |A|$ types, it follows that $|A|\ll (D/p)F n^{o(1)}$, so $F\ge p w n^{-o(1)}$. Its full negative relations then have $d'<m/F$. Group by $d'$ and dyadic $v'$ to find a chart with $\gg |A|F/(mL)\ge w n^{-o(1)}$ types at heights below $F$. The same pigeonhole argument with $O(DL)$ groups works if the directly assigned projected types with $a\le Z$ account for $\gg|A|$.

For full relations reduce in unit coordinates; include the exact projected case above. For a negative fraction with $v\ge F$ choose $1\le k\le q$ with $vk=n\bmod q$, $l=(n-vk)/q$. Then $kx=l\bmod n$. If $p\mid k$, replace $(k,l)$ by $(k+q,l-v)$; $l>v$ since $qv<n/2$ (the modulus is odd). Now $k$ is a unit. The coefficient $v$ belongs to $[F,U]$, $q\le H$, and $vk+ql=n$, a contradiction. For a positive fraction with $v\ge n/H$ choose $i\in[F,F+v-1]$ with $qi=n\bmod v$. We have $i\le U$ and $qi\le DF+qv<n$. Use coefficient $i$ at height $q$ and $(n-qi)/v\le H$ exterior copies at height $v$. Thus each remaining full type has a signed fraction with numerator below $F$ in the negative case and below $n/H$ in the positive case.

We count the positive assignments with numerator greater than $F$. Take dyadic upper bounds $P,Q$ and group denominators with between $t$ and $2t-1$ numerators, $t$ a power of two. In chart $q$ times the interval chart, use $q[F,U]$ and $q-1$ copies of one numerator $v$ with $(v,q)=1$. These represent $[q(F+v),qU]$ by first filling the residue modulo $q$. Here $U\gg R$, $H\gg D$ with power margins, so the width exceeds $P$. Append remaining copies of all group numerators of that denominator, obtaining $F'\le 2QP$, $F'\le U'/2$, $U'\gg QU+tPH$. We have $F'<n$ since $DR=o(n)$; hence $U'<n$. If $QU+tPH\le 1000m$, the entire group costs $O((m/U)(m/H))$ types (if nonempty both upper bounds are positive constant multiples of at least one). Otherwise one may take $U'\ge(QU+tPH)/8>100m$.

For these latter groups the one-exterior-type argument of Section~\ref{sec:interval} applies at $n$ since all denominators up to $D'=\lceil4n/U'\rceil$ are below $p$. Explicitly, for an exterior height $x'$ let $z'=d'x'-a'n>0$, $y'=b'n-e'x'>0$ at its two Farey neighbors of order $D'$. If $y'<F'$ there is a small negative remainder. If $F'\le y'\le U'$ the identity $e'z'+d'y'=n$ gives a witness. Otherwise $d'<n/U'$, $e'>3n/U'$, $z'<U'/3$. For $z'>2n/H$ put $i=\lceil(y'-U')/z'\rceil$ and use $(e'+id')z'+d'(y'-iz')=n$. Here $y'-iz'\in[F',U']$ and $e'+id'<2D'+n/z'\le H$. Thus some $1\le s\le D'$ gives a signed remainder of size at most $\max(F',2n/H)$.

Fix a type $a/b$ in the group. For each $q\ne b$ its exterior copies are disjoint from the new interval. The test gives $sqa\pm bz''=kn$, with
\[
 s\le S=C\min(D/Q,R/(tP)),\qquad |k|\ll 1+bQP/n .
\]
Indeed $sqa\ll DR$, $bR\ll DR$ and $|z''|\le\max(2QP,R)$. For $q=b$ use $s=1,k=0$ in the congruence modulo $b$. For fixed $s$, $(s,b)$ divides $k$ and each such $k$ gives at most $(s,b)$ residue classes for $q\bmod b$. Each class occurs at most twice in the dyadic interval. Since $\sum_{s\le S}(s,b)\le S\tau(b)$, the number of types in the group is
\[
 \ll D^2R/n+\tau(b)\min(tQ,tD/Q,R/t)
 \ll D^2R/n+\tau(b)R^{1/2}D^{1/4}.
\]
Use $tS\ll R/P$, $bQ\ll D^2$, $t\le P$, and the trivial bound of $Q$ denominators. The last inequality follows by two geometric means. The sum over $O(L^3)$ groups is $o(|A|)$: the first term is $Xn^{o(1)}/w^2$, the second at most $n^{3/8+o(1)}$, and the small groups cost $O(L^3 (m/U)(m/H))=Xn^{o(1)}/w$. If neither projected assignment already supplied the conclusion, a fixed positive fraction of all types have full numerator at most $F$ in absolute value (partition into the three cases). Group by signed denominator and dyadic numerator. There are $O(DL)$ possibilities, yielding the claimed number in one unit chart.
\end{proof}

\subsection{Components and short intervals}\label{four:s3}
\begin{lemma}\label{four:forbid}
No subset of $A$ has, in one unit chart, primitive positive heights of maximum $W$ in $[n^{.01},n^{.32}]$.
\end{lemma}
\begin{proof}
The padding argument, even using shortest paths of length at most $W-1$, gives an interval with $F_0\le 2W^2$, $w_0=U_0/X\ge W n^{-o(1)}$, using at most $\lfloor J/2\rfloor$ copies per type. Use only the unused copies of $W$ if desired for the latter bound. Then $F_0/U_0=o(1)$ and $F_0<n$. In general take the band supplied by Lemma~\ref{four:reset}, of size $b\ge w n^{-o(1)}$. Divide its heights by their gcd (a unit). The new maximum $v$ satisfies $b\le v\le Z$, and all heights exceed $v/2$. Using at most $\lfloor J/2\rfloor$ copies per type, padding gives $F'\le 3v^2/b$ and $w'=U'/X\ge b v n^{-o(1)}$ whenever $\lceil2v/b\rceil+1\le J/4$. The new interval is built afresh. In particular
\[
 F'\le n^{o(1)}Z^2/w,\qquad w'\ge w^2 n^{-o(1)},\qquad
 F'/w'\le n^{o(1)}Z/w^2 .
\]
We verify the iteration with the floor $2m/H=p n^{o(1)}$ in $Z$. Initially $Z_0/w_0\le n^{.321}$, since $F_0\le2W^2$, $w_0\ge Wn^{-o(1)}$, and $n^{.01}\le W\le n^{.32}$. The first new start satisfies $F_1\le n^{o(1)}\max(W^3,p^2/W)<n$. At all later stages $Z_j/w_j\le n^{.325}$: the recurrence for $F'/w'$ saves a further factor $w\ge n^{.009}$, while $2m/(Hw')\le n^{.251}$. In particular the reserves fit and $F_j/U_j<1/100$. For the start two stages later use $F'\ll v^2/b$, $w'\ge bv n^{-o(1)}$, obtaining
\[
    F''\le n^{o(1)}\big((Z/w)^3+p^2\big)<n .
\]
These estimates apply until an endpoint reaches $n$. Within seven steps the exponent of $w$ doubles from at least $.01-o(1)$ past $.5$, giving that endpoint.

\end{proof}

Join two types of $A$ when their ratio has a positive rational expression of height at most $n^{.01}$ (height is the maximum of its two coordinates, with unit denominator). All pairs along a path have such a ratio. Multiplying two consecutive short expressions gives height at most $n^{.02}$, and Lemma~\ref{four:forbid} forces its reduced height below $n^{.01}$. The short ratios are consistent as ordinary rationals since both cross products in a triangle are at most $n^{.03}<n$. In one component divide every rational coordinate by the largest, obtaining positive fractions at most one with denominators at most $n^{.01}$. Starting with the coordinate one, increase the common denominator by successive lcms. A first crossing of $n^{.01}$ gives primitive integer heights of maximum between $n^{.01}$ and $n^{.02}$, excluded by the lemma. Thus a component has a unit label $b$ with its types of the form $b\lambda_x$, with distinct positive $\lambda_x\le n^{.01}$ of gcd one.

Two distinct labels have no signed unit fraction of height at most $n^{.29}$. Such a fraction gives a ratio between chosen types of height at most $n^{.30}$. A positive ratio is ruled out by Lemma~\ref{four:forbid} or joins the components. For a negative coprime ratio $-v/q$, the identity $vk+ql=n$, $1\le k\le q$, $l>0$ gives a legal chart and sufficient stocks $v,q<J$: if $p\mid k$ use $k+q,l-v$, both positive since $2qv<n$. In particular labels are distinct. Put $n_b=\sum_{x\text{ in }b}c_x$; then $n_b\le Xn^{.01+o(1)}$. Reserve $J_0$ copies of each member. Padding the positive $\lambda_x$ with at most $n^{.01}+1$ additional copies per type and then appending the rest gives component $b$ every coefficient in an integer interval $[f_b,M_b]$ with
\begin{equation}\label{four:cap}
      f_b\le 2n^{.02},\qquad M_b\ge .998n_b,\qquad M_b\ge J/2 .
\end{equation}
Every coefficient used at a positive label height with product at most $n$ lifts to its physical positions. Components use disjoint positions.

\begin{lemma}\label{four:windows}
In every unit chart $[1,CX]$, for any fixed $C>0$, contains at most $n^{.14}$ members of $A$ and at most $n^{.14}$ labels. The interval $[1,X n^{.012}]$ contains at most $n^{.26}$ labels. Every translated interval of span $2X$ contains at most $n^{.40}$ members of $A$.
\end{lemma}
\begin{proof}
If the first assertion fails, take one type per counted label if necessary. Some dyadic band has $b\ge n^{.14-o(1)}$ types of heights $\le CXn^{.01}$. Divide by their gcd and write $v$ for the new maximum. The reserve $O(v/b+1)$ fits. With half the stock per type we obtain $F\le3v^2/b<n$, $w=U/X\ge bv n^{-o(1)}$, and $F/U\ll v n^{o(1)}/(X b^2)=o(1)$. Under freeness $U<n$, so $v\le X n^{o(1)}/b$. Lemma~\ref{four:reset} gives a band of $b'\ge bv n^{-o(1)}$ types up to $Z=\max(F,2m/H)$. Its required reserve is $O(n^{o(1)}(v/b^2+p/(bv)+1))\ll J/4$. The new start is at most $n^{o(1)}(v^3/b^3+p^2/(bv))\le n^{o(1)}(X^3/b^6+p^2)<n$, while the endpoint is at least $X(b')^2n^{-o(1)}\ge X b^4n^{-o(1)}>n$. For the wider interval, a violation gives $b\ge n^{.26-o(1)}$ types of maximum $v\le X n^{.022}$ in a dyadic band after normalization. Already $3v^2/b<n$, $2v/b+2<J/4$, and $X b^2n^{-o(1)}>n$.

For the translated bound we give the affine argument of Section~\ref{sec:local} with its unit checks. Suppose $s>n^{.40}$ types lie in an interval of span $2X$. Put $B_0=\lceil100L\rceil$, $r=\lceil s/(100B_0)\rceil$ and $Y=\sqrt{nr}/100$. Any $r$ types in $[1,Y]$ suffice: after dividing their gcd, padding with maximum $v\le Y$ starts at most at $2Y^2/r+Y<n$, its reserve is $O(Y/r+1)=o(J)$, and the unused total exceeds $Jr(r+1)/4>n$.

If an interval crosses zero, choose a sign to put at least half its elements in $[1,2X]$. Otherwise divide the gcd of the ordinary coordinate differences whenever it exceeds one, shrinking the span. This divisor is a unit: if divisible by $p$, an interval of span $2X$ could hold at most $1+2X/p<s/2$ such types. After this change a wrap again finishes the proof. At a stage with primitive differences, endpoints $x_1,x_2$, span $W$ and $s'\ge s/2$ types, put
\[
 d_0=\lceil2W/(s'-1)\rceil,\qquad D=\lfloor(6/5)\sqrt{n/W}\rfloor .
\]
We have $d_0W\le 30n/s<Y/100$, $D\le2\sqrt{n/s}<p^2$. For a nonunit denominator $d$ in this range, dividing a small signed remainder $dx-an$ by $p$ gives a small signed unit residue modulo $m$. The $p$ charts lifting the signed $d/p$ send every such position to its small height in exactly one chart. If $r$ or more types have remainders of absolute value at most $Y$, a chart after choosing a sign contains at least $r/(2p)>n^{.14}$ distinct types of height at most $Y/p=O(X)$, impossible by the first window bound.

For a reduced $a/d$ of order $D$ strictly between $x_1/n$ and $x_2/n$, if $dW\le Y$ the signed distances $dx-an$ give the preceding contradiction for $p\mid d$, or put at least $r$ types in $[1,Y]$ in a signed unit chart for $p\nmid d$. If $an/d$ is at least $d_0W/d$ from both endpoints, the exact-length offset padding represents $an-dx_1$ by exactly $d$ offsets. The selected heights sum to $an$. Here $d\ge2$; choose $v$ with $0<|v|\le d/2$ and $va=1\bmod d$. The new heights $n/d+v(x-an/d)$ are positive because $d^2W<2n$, and sum to $n$. If this $v$ is a nonunit, $d$ is a unit. Try instead $v+d>0$ and $v-d<0$, both units and in the same prescribed class. If positivity failed for both, the endpoint distances to $an/d$ on the two sides would sum to at least $\frac n d(1/(d+v)+1/(d-v))\ge2n/d^2>W$. Thus one choice works. The $d$ selected positions are available since $d\le D\ll J$. In the central case $d\ge 2d_0$ follows from the two margins.

All crossings are therefore close to an endpoint. Trim through the last left crossing and back to the first right crossing. Each trimmed set has fewer than $r$ types by the signed-remainder argument, now with absolute remainders at most $d_0W<Y$. The endpoint neighborhoods have width less than $W/100$ by $dW>Y$. The remaining interval lies in a single Farey gap; its endpoints have denominator $n$ when scaled by $n$. Restart if its span $W'$ is less than $.9W$ or if its differences permit gcd division. Such a restart shrinks the span by at least a factor $.9$, so at most $B_0$ stages occur and at least $s/2$ types are retained.

In a surviving gap $a/d<b/e$, take the smaller of the midpoint heights $dx-an$ and $bn-ex$. It is at most $n/(d+e)\le n/(D+1)$ by the Farey identity. For the selected denominator $t=d$ or $e$ all signed remainders in the gap have one sign, and their maximum is at most $2n/(D+1)=O(\sqrt{nW})$. If $p\mid t$, divide by $p$ and group among $p$ charts as above: one has at least $s/(2p)>n^{.14}$ types at positive heights $O(\sqrt{nW}/p)=O(X)$. Thus $t$ is a unit. In its signed chart let $u,v$ be the least and greatest remaining height. Then $v-u=t W'$, $(u,t)=1$, and $uv\le((u+v)/2)^2\le25nW/36$. If $v\le Y$ we are done. Otherwise for the $s''\ge s/2$ retained types put $d'=\lceil2W'/(s''-1)\rceil$. The offsets $(x-u)/t$ have primitive differences, so exact-length padding attains $n$ whenever
\[
 ku=n\bmod t,\qquad (n+td'W')/v\le k\le(n-td'W')/u,\qquad k\le J.
\]
These two endpoints ensure $k\ge2d'$ whenever an integer between them is used. The interval width is $tW'(n-d'(u+v))/(uv)>t$ because $W'\ge .9W$, $d'(u+v)<n/20$ (use $d'\ll W/s+1$, $u+v\le2\sqrt{nW}$ and $W\le2X$). Its first integer of the required residue class is at most $n/Y+d'+t+1<J$ since $v>Y$, $tW'\le v$ and $t\le 2\sqrt{n/s}$. This proves the translated bound.
\end{proof}

\subsection{Counting full positive relations}\label{four:s4}
\begin{proposition}\label{four:partners}
Fix a label $b$. Consider reduced positive unit relations $c/b=v/q\bmod n$ between distinct labels, oriented with
\[
           q\le v\le X,\qquad q\le .9M_c,\qquad v\le .9M_b .
\]
In dyadic bands $v\in(P/2,P]$, $q\in(Q/2,Q]$ there are at most $P n^{-.004}$ such $c$ for large $p$.
\end{proposition}
\begin{proof}
The reduced fraction for a ratio in this square is unique by cross multiplication. Write $V=X/P$. We have $P>n^{.29}$ by label separation. Group denominators with $t$ through $2t-1$ numerators as before, $t$ dyadic.

First suppose $P\ge n^{.48}$. Denominators $q\le n^{.01}$ cost at most $O(n^{.15})$ partners by the first window of Lemma~\ref{four:windows}. For a larger $q$, multiply by $q/b$ and start with one partner $v$. In this chart the two labels have heights $q,v$. An interval starts at $F=q f_b+v(f_c+q)$ and ends at $U=qM_b+v(M_c-q)$. To see this, choose a coefficient of $c$ among $f_c,\ldots,f_c+q-1$ to meet the residue modulo $q$; this covers from $F$ to $qM_b+vf_c$. Its width $q(M_b-v-f_b)$ exceeds $v$. Extend by increments of $v$. The final width is $\gg vM_c$ since $q\le .9M_c$, $v\le .9M_b$ and $f_i=o(M_i)$. If $F\ge n$, then $qv\ge n-4Xn^{.02}$, hence both coordinates are $\ge X-4n^{.02}$. Discard all such pairs at a cost $O(n^{.04})$ per label. Group the rest anew. For each denominator append all other partners in its group: their initial costs $v_i f_i\ll Pn^{.02}$ fit inside the existing width $\gg PJ$. The width attained is $\gg tPJ$, with start $<n$ and end $<n$ by freeness. A reserved copy remains of each type of $A$. Consequently in chart $q/b$ the reflection of this interval is an empty arc of length $\gg tPJ$ for $A$.

Choose an integer $h\asymp tPJ$, with a sufficiently small fixed constant so that a translate of the triangular function $f=h^{-1}1_{[0,h-1]}*1_{[-h+1,0]}$ fits in each empty arc of the group. Necessarily $h<n/2$. Put $\alpha=h/n$, so $\alpha\gg t/(V L^8)$. Use normalized Fourier coefficients of $f$ and $S(k)=\sum_{x\in A}\exp(2\pi i k[xb^{-1}]_n/n)$. The coefficients $\widehat f(k)$ are nonnegative of sum one and $\widehat f(0)=\alpha$. Translation, inversion and Cauchy--Schwarz give
\[
          \alpha^2 |A|^2\le\sum_{k\ne0}\widehat f(k)|S(kq)|^2 .
\]
For centered $k\ne0$, $\widehat f(k)\ll1/(\alpha k^2)$. The nonzero multiples of $p$ cost $O(|A|^2/(\alpha p^2))=o(\alpha^2|A|^2)$ since $V\le n^{.02}$.
For unit $k$ the Fej\'er estimate gives
\[
                 \sum_{1\le q\le X}|S(kq)|^2\ll X |A| n^{.40}.
\]
Indeed majorize the $q$ range by twice the Fej\'er weights of length $2\lceil X\rceil+2$. On expanding the square, divide the distances from each point of $kA/b$ into one-sided intervals of width $1/\lceil X\rceil$ on the unit circle. Each contains at most $n^{.40}$ points by Lemma~\ref{four:windows}; the kernel is $O(X/(1+i^2))$ on the $i$th such interval. Summing first over group denominators yields $O(n^{.40+o(1)}V^2/t)$ partners. Relative to $P$ this is $O(n^{-.10+o(1)}V^3/t)$. Summing in $t$ and including the discarded pairs proves the assertion throughout this range.

Now $n^{.29}<P<n^{.48}$. We have $t\le n^{.14}$ by the positive window. In chart $q/b$, pay the initial coefficients of $b$ and every partner of denominator $q$ in the group. Above these fixed terms all increments through the remaining capacities are allowed. For $q>1$ the numerators give at least $t/(1+P/q)$ distinct units modulo $q$. With zero adjoined these fill the group in at most $h\le\min(q-1,\lceil 2P/t\rceil)$ summands by the Cauchy--Davenport--Chowla addition theorem (each addition grows a proper sumset by at least the number of distinct nonzero units in this set). For $q=1$ take $h=0$. At cost at most $hP$ choose a residue; adding pivots of height $q$ gives $[hP,hP+P]$ above the initial costs. At most $2P+1$ pivot increments and $h$ increments per numerator suffice. They cost $o(J)$ per label. Append further increments to obtain
\[
 F\ll n^{.02}(q+tP)+\min(qP,3P^2/t),\qquad U\gg J(q+tP).
\]
Here $F<n$, $F/U=o(1)$ by the $qP$ bound and $P=o(J)$, and $U<n$ under freeness. Since $U\gg JP\gg m$, every Farey denominator in the one-exterior test of Lemma~\ref{four:reset} is below $p$. Its $J_0$ reserved copies yield for each $x\in A$ a nonzero $s$ with
\[
 |sq|\le R=CXL^8Q/(tP),\qquad
 |\langle sqx/b\rangle_n|\le Z=C(XL^8+n^{.02}tP+P^2/t).
\]
Brackets here indicate the centered remainder. Take $B_1=n^{.01}$. There exists $x\in A$ for which the lattice $\{(r,z):z=rx/b\bmod n\}$ has no nonzero point in the centered rectangle of half-sides $RtB_1/P,ZtB_1/P$. The first side is $\ll n^{.22+o(1)}<p$, the second is $o(X)$: bound its three terms by $n^{.5+.14+.01-.29+o(1)}$, $O(n^{.02+.28+.01})$, and $O(n^{.48+.01})$. Nonzero first coordinates in this rectangle are units and each rules out at most $2n^{.14}$ choices by the positive window. Their total is $o(|A|)$. There are no nonzero axis points.

For that $x$ the larger rectangle of half-sides $R,Z$ contains $O(1+RZ/n+P/(tB_1))$ lattice points. Scale it to the unit square. Its lattice determinant becomes $n/(RZ)$; its minimum length is greater than $tB_1/P$. Lines parallel to a primitive shortest vector of length $l$ have spacing $n/(RZl)$, and points on any line have spacing $l$. This proves the count by multiplying the two line and point bounds (if $l>3$ only the origin occurs). Each eligible $q$ divides a nonzero $|r|=|sq|$ at a counted point, with at most $n^{o(1)}$ divisors. The partner count divided by $P$ is therefore
\[
 \ll n^{o(1)}\{t/P+tRZ/(nP)+1/B_1\}
 \ll n^{o(1)}\{t/P+1/P+n^{.02}t/X+P/X+1/B_1\}.
\]
Summing over $O(L)$ groups preserves a saving of at least $n^{-.004}$. This completes the proof.
\end{proof}

\subsection{Large components and two projected references}\label{four:s5}
Fix a dyadic band $T\le n_b<2T$ of component masses starting at $1.3X$. Thus $T\le X n^{.011}$ for large $p$. Put $C_T=.9(.998)T$ and $B=m/C_T$. We have
\[
       \max(X,T/2)\le C_T,\qquad B<.857p,\qquad B^3<m.
\]
Call a pair projected if its ratio is a reduced positive fraction modulo $m$ with both coordinates $<B$. The definition is symmetric.
\begin{lemma}\label{four:edges}
In any subset of $s_0$ labels in the band there are at most $O(s_0 E)$ unordered nonprojected pairs, where
\[
 E=L^2(n/T)n^{-.004}+O(n^{.28}).
\]
\end{lemma}
\begin{proof}
Write $r=c/b$ for a label ratio. The least circular gap among $0,r,\ldots,Xr$ gives $qr=\pm v\bmod n$ with $q\le X$, $v<X$, $qv<n$. If full coordinates are units, reduce them. For a full positive relation retain it if $q,v\le2n/T$. Otherwise if $v>2n/T$ choose $1\le v'\le v$ with $qv'\equiv n\pmod v$ and set $q'=(n-qv')/v$. Then $q'r=-v'\bmod n$, $0<q'<T/2$, and $q'v'<n$. If $q>2n/T$ instead choose $1\le q'\le q$ with $q'v\equiv n\pmod q$ and use $v'=(n-q'v)/q<T/2$. Again $q'r=-v'\bmod n$ and $q'v'<n$. The retained full positive pairs have both coordinates $\le X$, fit the $.9M_i$ caps, and after orienting with larger numerator, Proposition~\ref{four:partners} bounds their outgoing count per label by $O(L^2(n/T)n^{-.004})$.

For a full negative relation with unit coprime coordinates within $C_T$ and product $<n$, the construction $vk+ql=n$, $1\le k\le q$, gives the witness if $k$ is a unit and the two coefficients $v,q$ meet their respective starts. If $p\mid k$ and $l>v$, use $k+q,l-v$. A missing lower coefficient assigns the edge to its small coordinate as denominator: it is at most $2n^{.02}$ and the other coordinate is $\le C_T$ or $\max(X,T/2)$, both $\le Xn^{.012}$. The wider positive window, using a sign, costs $O(n^{.28})$ edges per label in this orientation. The only remaining obstruction has $p\mid k,l$, $k\le q$, $l\le v$, and gives a positive relation modulo $m$ by division by $p$.

Nonunit coordinates in the initial or complementary relation can both be divided by $p$. This and the preceding obstruction yield signed projected relations of coprime unit coordinates $a,d$ with $pa,pd\le C_T$, $ad<X$, and at least one coordinate below $p$. Indeed in the initial pair one coordinate is $<X=p^2$; in either complementary pair the coordinate bounded by the original unit $v$ or $q$ is also $<X$. The same bound passes to the obstruction. Neither coordinate can be divisible by $p^2$ before division, as divisibilities agree modulo $n$. Reduction by ordinary common factors is legitimate.

For the projected negative case orient $d<p$ and write $dr=-a+tm$. If $t=0\bmod p$ it is a full negative ratio of height at most $C_T/p<n^{.29}$, excluded by separation. Otherwise choose $1\le k<pd$ with $ak\equiv m\pmod d$, $tk\equiv1\pmod p$. Then $kr=(m-ak)/d\bmod n$ in positive heights. The counts $pa,pd$ reach $n$ and both belong to the appropriate component intervals since they lie between $p$ and $C_T$.

For a projected positive relation $dr=a+tm$ the exact case is again excluded by separation. If $d\ge B$ choose $1\le k<pd$ with $ak\equiv m\pmod d$, $tk\equiv-1\pmod p$. Then $kr=-w\bmod n$, $w=(m-ak)/d>0$, $w\le C_T$, $k\le C_T$, and $kw<n$. The two coordinates are units and coprime. Apply the full negative test. A coefficient below its start has already been counted by the small-coordinate rule. The putative nonunit obstruction would give $k_0r=l_0\bmod m$ with $0<k_0\le k/p<d$, $0<l_0\le w/p<m/(pd)$. Both $ak_0<ad<X$ and $dl_0<m/p$ are below $m$, so $ak_0=dl_0$ over the integers. Coprimality gives $d\mid k_0$, contradicting $0<k_0<d$. Interchange roles if $a\ge B$. This proves the asserted edge count; each oriented count is valid also in every induced subset.
\end{proof}

\begin{lemma}\label{four:shared}
Let $\rho=1.005$. Fix a reference $z\bmod m$. Consider projected fractions $a/d$ with positive reduced unit coordinates in a box
\[
 A/\rho<a\le A,\quad D/\rho<d\le D,\quad AD\le\rho^2 B,\quad D\le\rho B .
\]
At most $p^{1+o(1)}$ labels of mass at least $T$ in the band project to $z a/d\bmod m$.
\end{lemma}
\begin{proof}
Each projected fraction is unique by cross multiplication. Assign a label to the unique lift $z'$ of $z$ for which it equals $z'a/d\bmod n$. Within one of these $p$ rows no two labels have the same denominator: their ratio would be a full positive ratio of height at most $A\le\rho^2 B<n^{.29}$, contrary to separation. Here a nonempty denominator interval has $D\ge1$.

Fix a fraction in the row and denote its numerator by $a_0$. Partition the other fractions by $g=(a_i,a_0)$, include the fixed fraction in each nonempty part, and divide the numerators by $g$, writing $a'_i=a_i/g$ and $A'=A/g$. Start with the fixed fraction and one other member, then adjoin the remaining members one at a time. For $d_*=\operatorname{lcm}(d_i)$ of a prefix, let $w_i=d_*a'_i/d_i$ and $W=\sum w_i$. The first two reduced numerators are coprime. The weights have gcd one. For each prime dividing $d_*$, a denominator having maximal valuation gives a weight coprime to that prime. Any other prime common to all weights would divide the first two reduced numerators. Their chart is $d_* /(g z')$. Initially $W\le2AD=o(X)$. Suppose there is a first crossing $W\ge .82 X$ at the $k$th member, $k\ge3$. Since the lcm grows by a factor at most $D$ and the ratio between any two weights is at most $\rho^2$,
\[
 W<.82 X D\big(1+\rho^2/(k-1)\big)<1.24 XD,
 \qquad d_*<\frac{.82\rho X D^2}{(k-1)A'}.
\]
All weights are actual positive heights. Start each coefficient at $f_i$ and add $0\le h_i<d_i$ so that $S=\sum(f_i+h_i)w_i\equiv n\pmod {d_*}$. The weights generate the group modulo $d_*$, and $d_i w_i$ is divisible by $d_*$. Their generated subgroup is therefore reached using these coefficient bounds.

We check the lower endpoint quantitatively. We have $D<.862p$, $A'D\le\rho^2B<.866p$ and
\[
 S\le (2n^{.02}+D)W\le 1.24 XD^2+o(n),\qquad
 d_*(A')^2<.82\rho X D^2 A'/2 .
\]
If $D\le .65p$, the two displayed upper bounds sum to less than $.78n$ for large $p$. If $D>.65p$, all the positive integers $a'_i$ equal $1$, since $A'<.866/.65<2$. In this case $S<.93n$ and the divided packet sums start at zero.

Indeed the remaining coefficients yield packets of $d_i$ copies with weight $a'_i$ after division by $d_*$. The capacities in packets exceed $2(A'+1)$ for large $p$, since $M_i\ge .998T$ and $D(A'+1)=O(p)$. In the first case, reserve at most $v+1$ packets per type with $v=\max a'_i$. Shortest paths modulo $v$ and padding by $v$ give the interval $[v^2,v^2+v-1]$, then all unreserved packets extend it. The numerators have gcd one; coincident weights can use one representative for the reserve. In the second case every packet has weight one. In either case the original upper endpoint exceeds $n$, since even the packets left after those reserves have total full weight at least
\[
   \sum_i\big(M_i-f_i-h_i-d_i(v+2)\big)w_i
       \ge (1-o(1))(.998)(1.3)XW>1.05n .
\]
The integer $(n-S)/d_*$ consequently lies in the represented interval. All coefficients lift using disjoint components. This excludes a first crossing. Finally $W<.82X$ implies $d_*<XD<n$, so the distinct denominators divide one integer $<n$. A part has at most $n^{o(1)}$ members. Summation over divisor parts and rows proves the claim.
\end{proof}

\begin{lemma}\label{four:heavy}
The components with $n_b\ge1.3X$ carry $o(n)$ positions.
\end{lemma}
\begin{proof}
In our band choose a label with at most $O(E)$ nonprojected neighbors by Lemma~\ref{four:edges}. All remaining labels have reduced positive fractions $a/d$ to it modulo $m$ with coordinates $<B$. Partition them into geometric boxes of ratio $\rho$ for each coordinate. In each box choose a second label $a_0/d_0$ with at most $O(E)$ nonprojected neighbors inside that box, by the induced edge count. For every other projected neighbor there, the reduced rational $ad_0/(d a_0)$ agrees as a rational number with the second small fraction: the two cross-products before cancellation are $<B^3<m$. Write $g=(a,a_0)$, $h=(d,d_0)$. Cancellation is exactly by $gh$. If $A_0,D_0$ are the box endpoints, the new box for $a/g,d/h$ satisfies $(A_0/g)(D_0/h)\le\rho^2 B$ and $D_0/h\le\rho B$. The reference changes by the unit $g/h$. Lemma~\ref{four:shared} now applies. There are $O(L^2)$ boxes and $n^{o(1)}$ divisor parts per box. Thus the entire band has
\[
                 O\big(L^2(E+1)\big)+p^{1+o(1)}
\]
labels. Multiplying by $2T$ and summing $O(L)$ bands gives $o(n)$ since $T\le Xn^{.011}$.
\end{proof}

\begin{proof}[Proof of $I_1(p^4)=p^4$]
For each light component, form the two lists $\pm i b$ for $1\le i\le K_b=\lfloor\min(.9M_b,.68X)\rfloor$. Their total length before deletion is $S_0=2\sum_b K_b$, with the sum over the light components. These components carry $(1-o(1))n$ positions. Since $K_b\ge(.68/1.3)n_b-1$ and there are at most $|A|=Xn^{o(1)}$ labels,
\[
 S_0\ge \left(\frac{2(.68)}{1.3}-o(1)\right)n.
\]
Deleting indices divisible by $p$ removes $2\sum_b\lfloor K_b/p\rfloor\le S_0/p=o(n)$ entries, since $S_0\le2X|A|=n^{1+o(1)}$. The remaining lists of units therefore have total length $S>1.04n$ for all sufficiently large $p$.

A same-sign coincidence between labels yields a full positive relation by canceling an ordinary gcd which is a unit modulo $n$. Orient it as in Proposition~\ref{four:partners}. At fixed $P,Q$ each partner costs at most $2K_b/P$ coincidences per sign. Thus the total of such pairs is $O(L^2 n^{-.004}\sum_b K_b)=o(n)$. For an opposite-sign coincidence the reduced coordinates are within their upper capacities and their product is at most $.68^2n<n/2$. By the negative test one coefficient must be below its component start. Orient it as denominator. There are $O(n^{.02+.14})$ such partners per label by the first positive window, since the numerator is at most $X$. The greater coordinate exceeds $n^{.29}$ by separation, so at most $O(X/n^{.29})$ multiples occur per pair. Over all labels this costs $O(|A|n^{.16}X/n^{.29})=o(n)$. Within one label there are no coincidences since $2K_b<n$. Passing from the lists to their union loses at most the number of unordered coincident pairs. This yields more than $n$ distinct residues, a contradiction.

Finally $n-1$ copies of $1$ have no nonempty zero sum even before choosing a chart, since a unit has additive order $n$. This proves sharpness.
\end{proof}

\section{The inverse theorem at prime order}\label{halfproof}
Let $Q$ be a sufficiently large prime, and let $S$ be a sequence of length $t\ge(Q+1)/2$ in $C_Q$ with no index-one subsequence. By Theorem~\ref{th:main}, $t<Q$. Call $S$ \emph{rectifiable} if in some unit multiplier its positive representatives have total less than $Q$. Such a sequence has no nonempty zero sum. We shall classify all nonrectifiable possibilities when $t\ge(Q+1)/2$.
\subsection{A complete interval}
Put \(X=\sqrt Q,\ L=\log(2Q),\ J=\lfloor X Q^{-.009}\rfloor\). A complete block has total \(M\) in a choice of multiplier and represents all ordinary integers from zero through \(M\). Maximize \(M\) over blocks and charts. Always \(M<Q\). We first show that \(M\ge 11Q^{2/3}\).

Suppose \(M<11Q^{2/3}\). Let \(h\) be the maximum multiplicity and \(A\) the types of multiplicity at least \(J\). Then \(h\le M\). The capped multiplicity estimate of Section~\ref{sec:classes} loses \(O(L^{5/2}Q^{.994})=o(t)\) positions outside \(A\). We claim that $h\le XQ^a/4$. Otherwise set aside all $h$ copies of a most frequent type as ones. Since $h\le M=O(Q^{2/3})$ and $t>Q/2$, the remaining frequent types have a multiplicity band $[H,2H)$ carrying $\gg Q/L$ positions. With $R=10Q/H$ this gives $\gg R/L$ types. Apply Lemma~\ref{lem:group} with $F=1$, $U=h$ and $D=10Q/h$. Its size conditions hold since $hJ/Q\gg Q^{a-j}$. Here $D\le R$, $R\gg Q^{1/3}$ and $D^2/Q\ll Q^{-2a}$. As in Lemma~\ref{lem:mass}, the exceptional proportion is $O(L^3(R^{-.15}+Q^{-2a}))=o(1/L)$, a contradiction. Consequently
\[
 .999X Q^{-a}\le |A|\le 2XQ^j,\qquad \sum_{x\in A}c_x=t-o(t),
\]
using $h|A|\ge t-o(t)$ for the lower bound.

We use the following outputs of Sections~\ref{sec:classes}--\ref{sec:finish}. The reset lemma uses the displayed lower cardinality of \(A\) after discarding its exceptional types. The positive-pair sieve uses this same cardinality in its Fourier denominator. The other size inputs there are the upper cardinality, multiplicity bounds and per-component reserves, all as at length $Q$. No lower bound near \(Q\) on the \emph{total} mass is used until the final signed-list count at length $Q$, which we replace.

\begin{itemize}
\item The frequent types split into disjoint components with labels \(b\). Each type in the component is \(\lambda b\) with \(1\le\lambda\le Q^{.045}\). Its mass \(n_b\) is the total multiplicity of its types. With reserved copies of every frequent type kept separate, it supplies all coefficients in \([f_b,M_b]\), where \(f_b\le2Q^{.09}\), \(M_b\ge .998 n_b\) and \(M_b\ge J/2\). A coefficient at a positive height lifts whenever its contribution is less than \(Q\). Distinct labels have no signed reduced ratio of height at most \(Q^{.279}\).
\item In every multiplier \([1,2X]\) contains at most \(Q^{.141}\) labels and at most \(Q^{.141}\) types of \(A\). If a reduced positive relation \(c/b=v/d\) has \(1\le d\le v\le X,\ d\le .9M_c,\ v\le .9M_b\), then at given dyadic upper endpoints \(P,D\) for \(v,d\), there are at most \(P Q^{-\eta}\) partners per label in that orientation. These are the positive-window lemma and positive-pair proposition at length $Q$.
\item Components with \(n_b\ge1.5X\) have total mass \(o(t)\). The proof of Lemma~\ref{lem:heavy}, up to the estimate for their total mass, bounds it by \(O(L^2 Q^{1-\eta}+L X Q^{a+B}(1+Q^{2B+.30}))=o(Q)\). Here \(t>Q/2\).
\end{itemize}

Choose a dyadic band \(H\le n_b<2H\) among the surviving components, starting the bands at \(J\). Its \(n\) labels carry \(\gg t/L\) positions. Set \(K=\lfloor H/1000\rfloor\). Then \(nK\gg t/L,\ K\gg Q^{.491},\ K\le .0015X\). The use of \(H\) hereafter refers to this component band.

For the Fourier estimate we also need that at most $Q^{.18}$ labels have height at most $Q^{.52}$ in any multiplier. To check this variation of Lemma~\ref{lem:positivewindow}, a violation would give a dyadic band of $m\ge Q^{.179}$ frequent types of heights at most $Q^{.52+B}$. After division by their gcd let $v$ be their maximum. Then $2v/m+2<J/4$, $3v^2/m<Q$, and $3vQ^{b_0}/(Xm^2)<1/2$. These are the three initial inequalities in that proof. From \eqref{eq:pad} onward the proof uses only $m>Q^{.1396}$ and, under freeness, $v<XQ^{b_0}/m$. Both hold here, so the second interval contains $Q$, a contradiction.

\subsection{A positive sum of two component coefficients with a reserved third type}

Let \(w_i\ge0\) be supported on \([K,2K]\), with \(\sum w_i=K\) and \(\max w_i\le 101\) for large \(Q\). Specifically use \(K\) times the law of \(K\) plus the sum of 100 independent uniform integers from \(0\) through \(\lfloor K/100\rfloor-1\). Let \(P(z)=\sum_{b,i:ib=z}w_i\) on \(\mathbb F_Q\), where \(b\) runs through the \(n\) labels in the chosen band. Use the unnormalized additive Fourier transform. Two bounds are
\[
         \sum_z P(z)^2\ll nK,\qquad
         \max_{r\ne0}|\widehat P(r)|\ll K Q^{.18}.
\]

For the first, the diagonal labels cost \(O(nK)\). A collision \(ib=jc\) between distinct labels gives a reduced positive relation of height at most \(2K\) fitting the capacities in both orientations. In a rectangle of dyadic upper numerator \(V\) and upper denominator \(D\), ordered with the numerator larger, at most \(2nVQ^{-\eta}\) ordered pairs occur. Each contributes \(O(K/V)\) coincidences, with bounded weights. Summing \(O(L^2)\) rectangles proves the claim. For the second bound let \(\|rb\|_Q\) denote distance to the nearest multiple of \(Q\). At distance at most \(Q^{.52}\) the wider window, applied with both signs, costs \(O(KQ^{.18})\). For every other label the geometric sum bound on each uniform factor gives at most \(K(CQ/(KQ^{.52}))^{100}=K Q^{-1.1+o(1)}\). There are at most \(2XQ^{.009}\) labels.

Count with weights \(w_i w_j\) the representations
\[
                     ib+jc+x=0\pmod Q,\qquad x\in A .
\]
Only a single reserved copy of \(x\) is needed. Fourier inversion gives main term \((nK)^2|A|/Q\). By Cauchy--Schwarz and Parseval the absolute error is at most \(O(K Q^{.18}\sqrt{nK\,|A|})\). Its ratio to the main term is \(O((Q^{.18}/n)Q/\sqrt{nK|A|})=o(1)\): use \(nK\gg Q/L,\ n\gg X/L,\ |A|\gg Q^{.4897}\). Thus the main term counts actual positive representations up to relative \(o(1)\).

Discard the diagonal \(b=c\). For fixed \(b\), the target \(x\) has height \(i+j\le4K\) in multiplier \(-1/b\), so at most \(Q^{.141}\) choices of \(x\) and \(O(K)\) choices of \((i,j)\) per target are possible. Its total cost \(O(nKQ^{.141})\) is negligible.

Next discard distinct \(b,c\) having a nonzero relation \(r b+s c=0\bmod Q\) with Euclidean norm at most \(100K\). Remove the common gcd. The absolute coordinates are positive and at most \(100K< X\), well inside both capacities. In a dyadic rectangle with maximum coordinate in \((V/2,V]\), each fixed target \(x\) contributes \(O(K/V)\) choices of \((i,j)\) for that pair. Indeed the differences of two solutions have determinant divisible by \(Q\) with \((r,s)\); its absolute value is at most \(200K^2<Q\). All differences are therefore integral multiples of the primitive relation. The additive 1 in the fiber bound is absorbed since \(V\le200K\).

If the ratio of the two labels is positive in this primitive representation, the positive-pair bound gives cost \(O(nK|A|L^2Q^{-\eta})\). If the ratio is negative, write \(u b=-v c\) with \(u,v>0\), coprime. Were \(u\ge f_b,\ v\ge f_c\), choose \(1\le h\le v\) with \(uh\equiv Q\bmod v\), and \(h'=(Q-uh)/v>0\). In the chart sending \(b\) to \(h\), \(c\) has height \(h'\). Using coefficients \(u,v\) gives \(Q\), impossible. Thus one coordinate is at most \(2Q^{.09}\). For fixed label and fixed small coordinate one can put the partner at the other coordinate in a suitable multiplier or use the reciprocal orientation: for \(u b=-v c\) with \(v\) small and fixed \(b\), the chart \(-v/b\) sends \(c\) to \(u\). Interchange the labels when \(u\) is small. The positive window bounds the number of partners per label by \(O(Q^{.09+.141})\). The signed separation gives \(V>Q^{.279}\). Consequently these pairs cost \(O(nK |A| Q^{-.048})\), allowing a fixed orientation factor. Both costs are \(o((nK)^2|A|/Q)\) by \(nK\gg Q/L\).

There remains a representation in which \(b,c\) have no such short relation. Consider the lattice of integer pairs \((z,w)\) satisfying \(zc=wb\bmod Q\). Its determinant is \(Q\); its shortest vector length \(s_0\) equals that of the relation lattice by rotation, so \(s_0>100K\). \(s_0\le2\sqrt Q\) by taking a least circular gap among \(0,c/b,\ldots,\lfloor\sqrt Q\rfloor c/b\). Extend a shortest vector to a lattice basis and reduce the other basis vector parallel to the first, so its parallel component is at most \(s_0/2\) in absolute value and its normal component has length \(Q/s_0\). Rounding in this basis gives covering radius at most \(3s_0/4+Q/(2s_0)\le3.5 Q/s_0\). Near \((Q/(8K),Q/(8K))\) there is therefore a lattice point with both coordinates positive and each smaller than \(.17Q/K\). They are the heights of \(b,c\) in a common multiplier. We have \(S=iz+jw<Q\), so \(x\) has height exactly \(Q-S\). The two distinct components supply \(i,j\) in their allowed intervals, since \(K>f_b,f_c\) and \(2K<M_b,M_c\). Their positive representations lift without wrap, and the reserved copy of \(x\) is disjoint. This gives \(Q\). It contradicts freeness and finishes the proof of \(M\ge 11Q^{2/3}\).

\subsection{A block containing all but boundedly many terms}
We may assume that the maximizing block has an exterior term. As in Appendix~\ref{app:coarse}, put $k=\lfloor Q/M\rfloor$. Then $2\le k$, $kM<Q$ and $1024k^3\le Q$. Use the same cutoff $Y=32k$ as in that appendix. Equation~\eqref{eq:discard} discards fewer than $2k^3+Q/32$ positions. In the final multiplier $D\le k$, also discard the fewer than $D$ terms left after the last packet. The selected exterior terms have weight below $Q-DM$, so together with the original block their weight is less than $Q$. The same conclusion holds if no exterior group survives. Since $t>Q/2$, the number $l$ of retained terms exceeds $Q/3$ for large $Q$.

If $h$ is the maximum multiplicity, their $i$th smallest height is at least $i/h$. Hence $l(l+1)/(2h)<Q$, which gives $M\ge h\gg Q$ and $k=O(1)$. Repeat the grouping on the original sequence with $Y=\lfloor Q/(4k^2)\rfloor$. Both size conditions hold, and \eqref{eq:discard} now costs only $O(1)$ positions, including the final incomplete packet. We have obtained a subsequence of length $t-O(1)$ with total positive weight less than $Q$ in one multiplier.

\subsection{The extremal sequence}
The example attaining the threshold minus one is due to Savchev and Chen \cite[Section~5]{SC}. Xia and Yuan \cite{XY} classified unsplittable minimal zero sums at this length. We obtain uniqueness among all sequences containing a nonempty zero sum.

\begin{proposition}\label{prop:halfendpoint}
Let $Q$ be a sufficiently large prime, and let $S$ be a sequence of length $(Q+1)/2$ in $C_Q$ containing a nonempty zero-sum subsequence. Then $S$ has no index-one subsequence if and only if, up to multiplication by a unit,
\[
                      S=2^{(Q-5)/2}\,3^2\,(-1),
\]
where exponents denote multiplicities.
\end{proposition}

\begin{proof}[Proof of the prime case of Theorem~\ref{half} and of Proposition~\ref{prop:halfendpoint}]

Write \(Q=2m+1\). Suppose the free sequence is nonrectifiable and has length \(t\ge m+1\). The preceding result gives a rectifiable block of at least \(m-O(1)\) positions. Keep \(l=m-O(1)\) of them with \(l\le m\), so their positive total is less than \(Q\) and at most \(2l+O(1)\). Sort their heights, starting with covered interval \([0,0]\). If they all extend the complete prefix then \(M\ge l\). Otherwise let \(k<l\) be the length of the complete prefix before the first gap. Every later height is at least \(k+2\), so the total is at least \(2l+k(l-k-1)\). For large \(l\), this forces \(k=0\) or \(k=l-1\). In the latter case \(M\ge l-1\). In the former case all weights are at least two, so at least \(l-O(1)\) copies are twos and become ones in a new chart. Hence \(M\ge m-O(1)\).

Take a maximizing complete block in its chart. All outside positions have heights in \([M+2,Q-M-1]\): a lower height extends the complete block or reaches \(Q\), and an upper height completes \(Q\). There is at least one exterior position by nonrectifiability. Write \(M=m-d\) with \(1\le d=O(1)\). There are at least \(d+1\) exterior positions since the block has at most \(M\) positions. Every pair of exterior positions has sum \(>Q\), as its sum is at least \(2M+4\ge Q-M\) and a sum at most \(Q\) would be completed by the block. Thus at most one exterior position is below \(Q/2\). In the doubled chart an upper position acquires an odd weight \(u=2x-Q\in[1,2d-1]\). The block represents all even sums from zero through \(2M\). Every odd subsum of these upper odd weights must be at most \(2d-1\). Indeed, if an odd-cardinality selection reaches \(2d+1=Q-2M\), start with one term and append pairs until the first crossing. The resulting odd sum is \(O(d)<Q\) and completes \(Q\) with the doubled block.

If every exterior position is upper, let \(T\) be their doubled weight. For odd cardinality \(T\le2d-1\). For even cardinality \(T-\min u\le2d-1\), and \(\min u\ge3\) would give \(T-\min u\ge3d>2d-1\). Thus \(T\le2d\) also in this case, making the entire doubled sequence rectifiable. There is therefore exactly one lower position, of height \((Q-r)/2\) with \(r\ge1\) odd. Every upper weight \(u\) exceeds \(r\) because every exterior pair sums above \(Q\). There are at least \(d\) upper weights, all at least three. If \(d=3\), three of them exceed \(2d-1\); if \(d\ge4\), the largest odd integer at most \(d\) is at least \(d-1\) and \(3(d-1)>2d-1\). For \(d=1\) the exterior interval has no lower position. Hence \(d=2\). Its only lower position is \((Q-1)/2\), and its upper weights are all three. There are exactly two upper positions by the odd-sum bound. Since \(t\ge m+1\), all \(M=m-2\) block positions have height one. Thus $t=m+1$, and doubling gives exactly the sequence in Proposition~\ref{prop:halfendpoint}.

For completeness, in this example the twos and threes have positive total \(Q+1\) and cannot represent 1, so the full sequence is its only nonempty zero sum. In a chart of full sum \(Q\) the height of 2 would have to be 1 or 2 for large \(Q\). If it is 2 the full sum is \(2Q\); if it is 1 the two threes each have height \((Q+3)/2\). Thus the example contains a nonempty zero sum and has no index-one subsequence. This proves sharpness and the converse in the proposition.
\end{proof}

\section{The inverse theorem at square order}\label{isquare}
Put $N=p^2$ and $L=\log(2N)$. Suppose $S$ is free and $|S|\ge(N+3)/2$. A complete block in a unit chart has total \(M<N\) and ordinary subset sums containing \([0,M]\). Maximize \(M\) over blocks and charts. In the branch \(M<N^{.68}\) we will use the following estimates.

\par\noindent\textit{(1)} The reduction in Appendix~\ref{irat} discards \(o(N)\) positions outside frequent unit components of physical mass \(n_b<1.5p\). Within each such component the distinct physical types are \(x=\lambda_x b\), where the distinct \(\lambda_x\) are positive integers at most \(N^{.045}\). The component supplies coefficients in \([f_b,M_b]\) with \(f_b\le2N^{.09}\). The prefix construction in Proposition~\ref{prop:labels} reserves fewer than \(.002v_x\) copies of each type (including the buffer) and appends all the other copies with their \emph{actual} coefficient \(\lambda_x\). Its upper endpoint therefore satisfies
\begin{equation}\label{sqh:1}
M_b\ge .998\sum_{x\text{ in }b} v_x\lambda_x .
\end{equation}
In fact the prefix supplies a consecutive interval of length at least \(\max\lambda_x\); appending each remaining copy extends the right endpoint by exactly its coefficient. Thus \eqref{sqh:1} uses no change in the represented interval or in the pair sieve.

\par\noindent\textit{(2)} In a unit chart, \([1,2p]\) contains at most \(N^{.141}\) labels. For a fixed label and dyadic rectangle of oriented positive reduced relations \(c/b=v/q\bmod N\), \(q\le v<p\), the number of partners is \(O(VN^{-.0044})\) if the coefficients fit the two capacities with factor .9; \(V\) is the upper numerator endpoint. These are Lemma~\ref{lem:positivewindow} and Proposition~\ref{prop:positive} with the density and square-order checks in Appendix~\ref{irat}. The same partner estimate holds for a set of \(n\ge p\) physical representatives chosen one per distinct component, each carrying exactly \(H\) copies, when \(p/(2L^2)\le H\le p\), \(nH\le N\), and both coordinates are at most \(H/2\). Indeed the resampled sequence has length at least \(N/(2L^2)>N^{.999}\); its component graph consists of singletons. This is precisely the representative estimate proved in Appendix~\ref{irat}.

\par\noindent\textit{(3)} The capped-stock bound \eqref{sqr:2} is \(\sum_{x\ {\rm unit}}\min(v_x,T)\ll (NT)^{2/3}L\) for \(1\le T\le p\). Thus stocks below \(\lceil p/L^2\rceil\) contribute \(O(N/L^{1/3})\). Also for each fixed \(0<\delta<1\), Appendix~\ref{irat} bounds the full mass on units of stock at least \(\delta p\) in the small-\(M\) branch by \((1/3+o_\delta(1))N\). This high-stock bound uses the projected Fourier estimate of Appendix~\ref{irat} and the estimate in Appendix~\ref{icl}. Kernel positions number at most \(p-1\) for large \(p\), by Theorem~\ref{th:main} applied after division by \(p\).

\subsection{Removing components with large coefficient sums}

Within the physically light components of input 1 we discard another \(o(N)\) positions, after which every surviving component satisfies
\begin{equation}\label{sqh:2}
\sum_{x\text{ in }b} v_x\lambda_x\le2p .
\end{equation}
To see this, call a label large here when \(M_b\ge1.5p\), and let \(n\) be their number. For any pair the least circular gap among \(0,c/b,\ldots,(p-1)c/b\) gives a reduced signed relation with both coordinates strictly below \(p\). The gaps cannot all be \(p\), since \(c/b\) is a unit. Cancel the gcd, a unit.

For a positive ratio the coordinates fit both upper capacities, including factor .9. Summing the partner bound of input 2 gives \(O(npL^2N^{-.0044})\) pairs. For a negative relation \(v b=-q c\), both coefficients cannot be in their represented intervals. Indeed choose \(1\le z\le q\) with \(vz\equiv N\bmod q\); then \(w=(N-vz)/q>0\), and the unit chart \(z/b\) gives heights \(z,w\) for the labels. Using coefficients \(v,q\) would give \(N\), and the positive component sums lift without wrap. Thus some coordinate is below \(2N^{.09}\). Orient the pair so this is the denominator. For each first label and denominator, in the chart sending the first label to the negative denominator the other label has positive height equal to the numerator, at most \(p\). There are \(O(nN^{.09+.141})\) such oriented pairs. Hence \(n=O(1+pL^2 N^{-.0044}+N^{.231})=o(p)\). Since each discarded component has fewer than \(1.5p\) positions, their total is \(o(N)\). Equation \eqref{sqh:1} proves \eqref{sqh:2} for the survivors. All component losses in this step are taken once, before splitting stocks into bands.

\subsection{An integer completion lemma for pairwise coprime heights}

Take integer \(H\) with \(p/(2L^2)\le H\le p\), and set
\[
 d=p/H,\qquad X=\lceil p d^{1/3}\rceil,\qquad
 b_0=\lceil 10^4 d^{2/3}\rceil .
\]
For sufficiently large \(p\), a free sequence cannot have \(b_0\) distinct pairwise coprime positive heights in \((X/2,X]\) in a single chart, all with stock at least \(H\).

Use \(b_1=\lfloor b_0/2\rfloor\) of them for the integer progression in Lemma~\ref{ivsq:prog}. We have \(b_1\ge10\) and \(H b_1^2\ge440X\). Their subset sums contain
\[
          a,\ a+s,\ldots,a+Xs,\qquad
          1\le s\le5X/(2b_1),\qquad a+Xs\le45X^2/b_1<N .
\]
The remaining \(k=b_0-b_1\) heights are pairwise coprime. Reserve \(e=\lceil(s-1)/(k-1)\rceil\) copies of each; \(e\le H/2\) uniformly for large \(p\). Indeed \(e\le 1+5X/(2b_1(k-1))\), and \(X/b_0^2\le 2H/10^8\).

The subset sums of the reserve cover \(C_s\). For \(s=1\) this is immediate. Otherwise, if their stabilizer were proper of index \(t>1\), at most one of the distinct reserved heights could vanish modulo \(t\). In the quotient, the subset sums have trivial stabilizer. Kneser's addition theorem applied to the individual two-point choices gives at least \(1+(k-1)e\ge s\) residues there. If this reaches \(t\), the whole quotient is covered, which contradicts a proper stabilizer of the original subsum set. This proves the claim. For each required residue one can moreover use at most \(s-1\) reserve positions: remove nonempty zero-mod-\(s\) subsequences as long as the length is at least \(s\). The ordinary weight of that representative is at most \((s-1)X\).

For any target in \([a+(s-1)X,a+sX]\), use the reserve to achieve the correct residue relative to \(a\) and fill the rest from the progression. This gives a consecutive interval of width \(X\) wholly below \(N\). At least \(H/2\) copies of each of the \(k\) heights remain outside both reserves. Their total weight exceeds \(kHX/4>N\), and each step has size at most \(X\). Extending the interval by these disjoint positions reaches \(N\), proving the lemma.

\subsection{Counting representatives in a stock band}

Fix \(H,d,X\) as above, and keep only stock sizes \([H,2H)\) in the components satisfying \eqref{sqh:2}. If a component contains \(j\) types from the band, then its distinct positive coefficients give \(Hj(j+1)/2\le2p\). In particular \(j\le2\sqrt d\). Choose one actual representative from each occupied component and let \(n\) be their number. We claim that
\begin{equation}\label{sqh:3}
n\ll p d^{1/3}\log(2d).
\end{equation}
For \(n<p\) this already holds. Otherwise the singleton partner bound of input 2 applies with these \(n\) representatives and \(H\) physical copies each.

Put \(Y=\lceil 8X/H\rceil\). In the integer window \((X/2,X]\) retain unit heights with no prime divisor at most \(Y\). There are \(\gg X/\log(2Y)\) such heights, uniformly in this range. Here \(Y\ll L^{8/3}\) and \(X\ge p\). For detail, apply the lower Bonferroni bound to the divisibility conditions for primes up to \(Y\), truncating after an odd number \(r=O(1+\log\log(3Y))\) of factors. Choose the implied constant sufficiently large: by Mertens' theorem the full product is \(\gg1/\log(2Y)\), while the tail of the formal reciprocal sum is at most \(\sum_{j>r}(\sum_{q\le Y,\ q\ {\rm prime}}1/q)^j/j!\), less than half the product. The accumulated integer endpoint errors are \(O((Y+1)^{r+1})=p^{o(1)}\). Removing multiples of \(p\) costs \(O(1+X/p)\), which is negligible.

Average over all unit multipliers modulo \(N\). The expected number of representatives at the retained heights is \(\gg nX/(N\log(2Y))\) by transitivity. Join two such hits if their integer heights have a common prime factor. We bound the \emph{expected number of edges} by
\[
                    O(n X L^2 N^{-.0044}/N).
\]
Indeed a common prime must exceed \(Y\). Reducing the fraction of the two actual heights cancels that prime and leaves coprime positive coordinates of maximum at most \(X/Y\le H/8\). They give a legal ratio of the two representatives modulo \(N\). In a dyadic rectangle of larger-coordinate endpoint \(V\), the partner bound gives \(O(VN^{-.0044})\) choices per oriented label. For a fixed ordered pair there is at most one reduced fraction in this box across all charts, since its coordinates are below \(p\) and its cross determinant with a second such fraction would have to be divisible by \(N\). In every contributing chart the actual heights are a \emph{common integer multiple} of these two coordinates; the multiple has \(O(X/V)\) possibilities. Each fixes the multiplier uniquely, as the label is a unit. There are \(O(L^2)\) rectangles and either orientation is allowed. Dividing the total chart count by \(\varphi(N)=N-p\) proves the expectation bound.

Deleting at most one vertex per edge leaves pairwise coprime hits. Since \(L^2N^{-.0044}\log(2Y)=o(1)\), some chart has \(\gg nX/(N\log(2Y))\) pairwise coprime hits. The integer completion lemma bounds their number by \(b_0-1\). Thus
\[
               n\ll \frac{N b_0\log(2Y)}{X}
                 \ll p d^{1/3}\log(2d),
\]
as claimed. This use of the partner bound concerns different components only. The previous \(2\sqrt d\) bound accounts for every type suppressed in selecting representatives.

Multiply \eqref{sqh:3} by at most \(2\sqrt d\) types per component and fewer than \(2H\) positions per type. The full retained band mass is
\begin{equation}\label{sqh:4}
\boxed{\displaystyle
                     \sum_{H\le v_x<2H}^{\rm retained}v_x
                         \ll N\,\frac{\log(2d)}{d^{1/6}} .}
\end{equation}
In particular the logarithm here depends on \(p/H\), which allows dyadic summation.

\subsection{Closing the gap}

Fix \(0<\delta<1/4\). Cover the stocks from \(\lceil p/L^2\rceil\) to \(\delta p\) by doubling the integral lower endpoint until it exceeds \(\delta p\). The corresponding \(d=p/H\) are geometric with ratio 2 in reverse order; their smallest is at least \(1/\delta\). Thus \eqref{sqh:4} bounds the mass in these bands by \(O(N\delta^{1/6}\log(2/\delta))\). Restore the once-discarded \(o(N)\) components and the smaller stocks from input 3. In the small-\(M\) branch this proves
\[
 \lim_{\delta\downarrow0}\limsup_{p\to\infty}
       \frac1N\sum_{x\ {\rm unit}:v_x<\delta p}v_x=0
\]
uniformly for the sequences of length at least \(N/4\) under consideration. By the high-stock estimate in input 3 and the negligible kernel, it follows that
\begin{equation}\label{sqh:5}
|S|\le (1/3+o(1))N
               \qquad\text{when }M<N^{.68}.
\end{equation}
This contradicts $|S|\ge(N+3)/2$. Thus $M\ge N^{.68}$. If the maximizing block is the whole sequence, it already rectifies $S$. Otherwise apply Appendix~\ref{app:coarse} with $k=\lfloor N/M\rfloor$ and $Y=\lfloor N/(4k^2)\rfloor$. Here $k<p$, $kM<N$, and $1024k^3<N$. As in Section~\ref{halfproof}, the discarded groups and the incomplete final packet have $O(k^3+kN/(Y+1)+k^2)=O(N^{.96})$ positions. The surviving block has total less than $N$ in one multiplier and still contains $l\gg N$ unit positions. If $h$ is the largest unit multiplicity, their weight is at least $l(l+1)/(2h)$, so $h\gg N$. Section~\ref{ivsq:frequent} then gives the claimed rectification.

\section{The inverse theorem at cube order}\label{icube}
\subsection{Complete intervals at cube order}\label{ivc:s1}

Put \(N=p^3\), \(m=p^2\), and let \(S\) be a free sequence of length \(N-K\) with \(0\le K\le\lfloor m/16\rfloor\). The prime-square and prime forcing results imply that at most \(m-1\) positions are divisible by \(p\), and at most \(p-1\) are divisible by \(m\). These bounds follow by dividing out the common factor and lifting the smaller modulus multiplier. In particular \(S\) contains units. A zero term would itself give the target.

Maximize \(A\) over subsequences whose positive total is \(A\) in some unit chart and whose subset sums contain \([0,A]\) there. Then \(A<N\), and \(A\) dominates every unit multiplicity, since a unit can be sent to one. Suppose \(A\ge 11m\). If no term lies outside a maximizing subsequence, the sequence is rectified. If there is an exterior term, its height lies in \([A+2,N-A-1]\), since a term of height at most \(A+1\) extends the interval or reaches \(N\), and a term of height at least \(N-A\) completes to \(N\). Hence \(A<N/2\).

Set \(k=\lfloor N/A\rfloor\). Then \(k<p\), \(1024k^3\le N\), and \(kA<N\), since \(N\) has no positive proper divisor greater than \(m\). These are the parameters for Appendix~\ref{app:coarse}. Every nonzero numerator \(x\) of a fraction \(x/N\) has reduced denominator at least \(p\), so it does not occur at Farey order \(k\). All denominators and their least common multiples in the packet argument are units modulo \(N\). The packet construction discards fewer than \(E=2k^3+N/32\) positions and gives total weight at most \(N+32k^3\) for those retained in its final chart. At most \(A\) of the retained heights are one by maximality. The lower bound for their weight is at least
\[
  2(N-K-E)-A>3N/2-2K-2E>N+32k^3
\]
for large \(p\), using \(k^3\le N/1024\) and \(K=O(m)\). Thus the large-\(A\) case always rectifies. In the remaining case all unit multiplicities are \(O(m)\).

\subsection{The deficit in a nearly full class}\label{ivc:s2}

We adapt the one-class step of Appendix~\ref{ci} with the physical length \(N-K\). Suppose along a family of primes that one class modulo \(m\) contains \(N-o(N)\) positions. It is a unit class, since there are only \(O(m)\) nonunits. Normalize its lifts to \(A_s=1+sm\) for \(s\bmod p\), and let \(a_s\) be their multiplicities. The two-lift certificate of Appendix~\ref{ci} gives \(a_s<m\) for all \(s\): if a lift has stock at least \(m\), take another of stock at least \(p\), put the heights at \(v,v+m\) with \(1\le v<p\), and use \(m-p+v,p-v\) copies. There are at least three lifts of stock at least \(p\) because the class has \(N-o(N)\) terms and each stock is \(O(m)\). Thus all but \(o(p)\) lifts have stock \((1-o(1))m\), uniformly on the retained lifts. Call these rich.

Write \(P\) for the number of nonunits. Assign each exterior unit to the unique chart \(1/A_s\) in which it lies at its least positive residue \(r\) modulo \(m\), and let \(t_s\) count the assigned positions. The exterior-unit estimates in Appendix~\ref{ci} use only freeness, the stock bounds, and the rich lifts. An exterior unit with \(r=m-1\) is a singleton assigned to a missing pivot. All other assigned units have heights \(2\le r=o(m)\), and there are fewer than \(5m/6\) such units in each chart. In a chart with \(a_s\ge m/20\), the ones and assigned units represent every weight through their total \(W_s\), since all the appended weights are \(o(m)\). The two-rich-lift certificate gives \(W_s\le m-3\). Because \(W_s\ge a_s+2t_s\) in this chart, its deficit \(m-a_s-t_s\) is at least \((m-a_s)/2\). In a chart with \(a_s<m/20\), the bound \(t_s<5m/6+1\) gives \(m-a_s-t_s\ge m/12\) for large \(p\). Therefore, with \(\Delta=\sum_s(m-a_s)\), the exact count is
\begin{equation}\label{ivc:def}
 P+K=\sum_s(m-a_s-t_s)\ge\Delta/12 .
\end{equation}
In particular \(\Delta\le12(m-1+K)\). Fewer than \(p/4\) indices have \(a_s<m-64p\), since \(12(1+1/16)<16\).

Let \(1\le v<m\) be prime to \(p\). In the chart \(v/A_s\), the height \(v+jm\) belongs to \(A_{s+j/v}\), with the index read modulo \(p\). For any prescribed \(j\), one can choose \(s\) so that both this lift and \(A_s\) have stock at least \(m-64p\). The nonunit heights are independent of \(s\), since each \(A_s^{-1}\) acts trivially on multiples of \(p\). This is the input to the nonunit certificates in Appendix~\ref{ci}. We record why they still give \(P=O(p)\).

A nonunit outside the multiples of \(m\) has the form \(pt+im\), \(1\le t\le p-1\), \(0\le i<p\). In base chart \(v=1\) it can be completed using \(m-pt\) pivots, raising one pivot by the digit \(p-1-i\) when that digit is positive. If \(t\ge128\), all counts fit the two available stocks and yield the target. Thus \(t<128\). Each such type has stock strictly less than \(p\). To see this, take \(v=(t+ip)^{-1}\bmod m\) in \([1,m-1]\) and write \(v=kp+h\) with \(1\le h<p\). The type then has height \(p\). Use \(p\) pivots at base height \(v\), raising one by the digit \(p-k-1\) when positive, together with \(p-h\) terms of height \(p\). This reaches \(N\).

For each \(i\ne0\), let \(z\in[1,p-1]\) satisfy \(zi\equiv-1\bmod p\). In base chart \(v=p-z\) every type with that \(i\) has height \(vpt+m\) for large \(p\). If \(z\ge128\) and there are 128 or more positions in the group, take a shortest prefix having \(T=\sum t\ge128\) among 128 of them. It has \(j\le128\) terms and \(128\le T\le254\). Use \(m-pT\) pivots, increasing one by digit \(z-j\) when positive. The total is
\[
                     v(m-pT)+vpT+jm+(z-j)m=N .
\]
The required pivot count is positive and at most \(m-64p\). Thus each such group has fewer than 128 positions. The remaining \(O(1)\) groups, including \(i=0\), have \(O(p)\) positions altogether by the individual stock bound and \(t<128\). The multiples of \(m\) contribute at most \(p-1\). This proves \(P=O(p)\).

By \eqref{ivc:def} we now have \(\Delta\le 12K+O(p)\le 3m/4+O(p)\). Each pivot stock is consequently greater than \(p\) for large \(p\). In every chart \(1/A_s\), take \(p-1\) copies of \(A_{s+1}\), which has height \(1+m\). The target left to complete with ones is \(m-p+1\). Hence \(a_s\le m-p\) for each \(s\), forcing \(\Delta\ge p^2=m\). This contradicts the upper bound and excludes a nearly full class.

\subsection{Using the cubic dispersion and stock bounds}\label{ivc:s3}

The many-class argument in Appendix~\ref{ci} starts from \(N-o(N)\) units in a union of \(\lfloor p^{1/3}/\log^2(2p)\rfloor\) classes. For the same row weights it produces a single class containing \(N-o(N)\) positions, which Section~\ref{ivc:s2} excludes. The proofs of the two-stock ratio estimates and of the row bounds use the modulus and the \(O(m)\) unit stock bound. The one-class power estimate in Appendix~\ref{ci} then applies with the same \(N-o(N)\) accounting. In particular each class modulo \(m\) contains \(O(Np^{-1/9}\log^3(2p))\) positions.

These inputs, the bound of \(m-1\) nonunits, and \(N-K=N-o(N)\) give the maximum unit multiplicity \(O(\sqrt N\log^{15/4}(2p))\) by Proposition~\ref{mc:th:main}. In its final proof the first dyadic band is obtained after discarding at most \(N/8+O(m)\) positions, so the same band bound holds. The capped-stock estimate does not change at the shorter length. It follows that the frequent unit types carry \((1-o(1))N\) positions and number \(N^{1/2+o(1)}\), with the same thresholds as equation~\ref{cube:mass}. This is the input to the interval and signed-multiple contradiction in Section~\ref{cube}. In particular the signed lists have more than \(1.04N\) entries and only \(o(N)\) pairs of colliding entries. This exceeds the \(N\) residues available. The remaining small-\(A\) case is impossible, which proves the cubic case of Theorem~\ref{half}.

\section{The inverse theorem at fourth-power order}\label{ifour}
\subsection{Reduction to bounded unit multiplicities}\label{ivf:s1}

Put $N=p^4$, $M=p^3$ and $m=p^2$.

It suffices to consider lengths $N-K$ with $0\le K\le p$. Lengths at least $N$ are excluded by Theorem~\ref{main} applied to $N$ positions. Assume the sequence is free. As in Appendix~\ref{fclass}, the cubic and prime equalities imply
\[
 P\le M-1,\qquad Z\le p-1,
\]
where $P$ counts all nonunits and $Z$ counts positions divisible by $M$. A unit on the quotient lifts to a unit modulo $N$.

Maximize $A$ over stocks with actual positive total $A$ representing $[0,A]$ in one chart. Such a stock exists, since $P\le M-1$ implies there are units. It dominates every unit multiplicity. Suppose $A>M$ and take a maximizing stock. If there is an exterior position, its height lies between $A+2$ and $N-A-1$. Indeed a smaller height would extend the interval or reach the target, and a larger height completes to $N$. Thus $A<N/2$. Set $k=\lfloor N/A\rfloor<p$. Here $kA<N$ because no proper divisor of $N$ exceeds $M$, and $1024k^3\le N$ for large $p$.

Apply the Farey packet argument in Section~\ref{fclass:s1}, which adapts Appendix~\ref{app:coarse} precisely to these parameters. The argument up through the last packet uses the conditions just checked, including that every reduced exterior fraction has denominator at least $p$ and every multiplier used has prime factors below $p$. It discards fewer than $E=2k^3+N/32$ positions and bounds the remaining weight by $N+32k^3$. Its lower bound at length $N-K$ is
\[
              2(N-K-E)-A> 3N/2-2K-2E .
\]
This exceeds the upper bound for large $p$, since $K\le p$ and $k^3<p^3=o(N)$. Hence the maximizing stock is the whole sequence. In its chart the total weight is $A<N$, as asserted.

We may now assume all unit multiplicities are at most $M$. We claim that for some absolute $c>0$ there are at least $cN$ unit positions outside any $c\sqrt p$ classes modulo $M$. The argument in Appendix~\ref{fclass} first rules out a single class holding $N-o(N)$ positions. Its reduction from a class modulo $m$ still works at length $N-K$. The count of exterior positions, denoted there by $T$, has one weakened inequality, $T\ge k(M-m)-B-K$, with $k$ the number of small pivots and $B$ the count of lifts outside the fine class but inside the coarse class. This still gives $k=o(p)$ when $T=o(N)$.

Section~\ref{ivf:s2} rules out a class modulo $M$ holding $N-o(N)$ positions. To rule out $N-o(N)$ positions in $o(\sqrt p)$ classes, use Section~\ref{fclass:s3}. That part uses the unit stock cap $M$, the two-stock ratio lemma, and a union with $N-o(N)$ positions. In detail, its row bound $M+o(M)$ and the retained count $N-o(N)$ force all but $o(p)$ of the $p$ rows to have a stock $(1-o(1))M$. These stocks must lie in one class by the two-stock lemma. Neither the reduction nor the row bound requires exact length $N$. An asymptotic contradiction for $o(\sqrt p)$ classes implies the stated fixed positive $c$, as in Appendix~\ref{fclass}.

Proposition~\ref{fstock:main} uses length only through the two inputs of Appendix~\ref{fclass} just extended (the stock cap and positive mass outside a small union of classes) and the upper bound $P<M$. Its capped-stock averaging, two-stock ratio arguments, and sums over dyadic bands therefore give the same bound $O(N/\log^2(2p))$ for positions outside the retained unit types. In particular the retained types carry $(1-o(1))N$ positions. This is the length input in \eqref{four:mass}. The remainder of Section~\ref{fourth} uses only the retained multiplicities, their total, and freeness. The signed lists from light components still have more than $1.04N$ entries and $o(N)$ pairs of coincident entries. This contradicts the modulus $N$ as before. Thus the only possible case was the maximizing stock containing the whole sequence.

\subsection{Ruling out a nearly full class modulo \texorpdfstring{$M$}{M}}\label{ivf:s2}

Suppose that a class modulo $M$ holds $N-o(N)$ positions with unit stocks at most $M$. Normalize its lifts to $1+iM$, $i\bmod p$, and let $A_i$ be their stocks. Use the exterior-unit estimates and the per-row count in Section~\ref{fclass:s2}. The derivations of these estimates use only the stock cap and the hypothesis $N-o(N)$ in the class. In particular, almost all rows are rich, and pairs of positive rich digits with prescribed sum in $[p/5,p-1]$ exist in every chart. An exterior unit with remainder $M-1$ is an opposite singleton assigned to a missing pivot. Every other exterior unit has remainder $2\le r=o(M)$ and is assigned to the unique row $i$ in whose chart $1/(1+iM)$ its actual height equals $r$. The count of the latter positions in any row is below $5M/6$.

Call a row good if $A_i\ge M/20$, and let $b$ be the number of other rows. Write $R_i$ for the sum of the ordinary exterior heights assigned to row $i$. In a good row the pivot and its ordinary exterior units represent all of $[0,A_i+R_i]$, since $r=o(M)$. Two rich digits of sum $p-1$ complete weight $M-2$ to $N$. Consequently $A_i+R_i\le M-3$ in each good row. Put
\[
 D=\sum_{i\text{ good}}(M-A_i-R_i-1)\ge 2(p-b).
\]
If $t_i$ is the number of all exterior units assigned to row $i$, a bad row has $M-A_i-t_i\ge M/10$ for large $p$. In a good row $R_i\ge t_i$, since any opposite singleton belongs to a missing pivot. Now the exact identity $P+K=\sum_i(M-A_i-t_i)$ gives
\begin{equation}\label{ivf:lower}
 P+K\ge D+(p-b)+bM/10 .
\end{equation}
In particular $b=O(1)$. Set $J=\lfloor D/(p(p-2b))\rfloor$. Then $0\le J\le p-1$. For $b=0$ this follows from $D\le P+K-p\le M-1$. For $b>0$ use $D\le M-1+K-(p-b)-bM/10<p^2(p-2b)$ for large $p$.

Every one of the $Y=P-Z$ positions outside the multiples of $M$ among the nonunits has a unique description
\[
          pq-jM\pmod N,\qquad 1\le q<m,\quad 0\le j<p .
\]
Write $[\,\cdot\,]_p$ for the residue in $[0,p-1]$. For a single term use $a=1$. For a packet with all $q\le p-1$ and $Q=\sum q\le2p$ one may use any $1\le a<p$ with $D_0=\sum[-aj]_p\le p-a$. In the chart $a/(1+iM)$ its height sum is $apQ+D_0M$. The assigned heights in a good row still supply the interval scaled by $a$. To reach $N$, require lower weight $M-pQ$ and additional digit $p-a-D_0$. If the digit is positive, use one lift of that digit and reduce the lower weight by one. At most $b$ good rows lack that lift. In particular $D\ge p(p-2b)Q$. Single terms force $q\le J$, and no packet with $J<Q\le2J$ can have the digit condition.

The nonunit count in Lemma~\ref{fdisp:count} now applies, including its requirement of a pivot with stock at least $M/2$, which holds in a rich row. Thus $Y\le Jm-J$. By \eqref{ivf:lower},
\[
  Y\ge D+1-K+b(M/10-1)
     \ge Jm+1-K+b(M/10-1-2pJ).
\]
If $b>0$ this contradicts $Y\le Jm-J$ for large $p$. Hence $b=0$. We have
\begin{equation}\label{ivf:slack}
   Y\ge D+1-K,\qquad 0\le D-Jm\le K-J-1.
\end{equation}
If $J=0$, then $Y=0$ and $D\le K-1$, contradicting $D\ge2p$. So $J\ge1$.

\paragraph{An extra digit of at least two.}
With $b=0$ all $p$ pivot lifts are stocked. If a packet with $Q=J$ has $p-a-D_0\ge2$, use two positive lifts of digits $1$ and $p-a-D_0-1$, with two copies if the digits agree. They are disjoint from the lower interval stock. The lower weight required is only $M-pJ-2\ge0$. Avoidance forces $A_i+R_i\le M-pJ-3$ in every row, hence $D\ge Jm+2p$. This contradicts \eqref{ivf:slack}. Thus such a packet is forbidden.

In the proof of Lemma~\ref{fdisp:count}, digit zero contributes at most $J$ positions, as does each nonzero digit with $d=[j^{-1}]_p>J$. In fact each of these parts has total $q$-weight at most $J$. A part attains the bound of $J$ positions only when all its positions have $q=1$. Digit zero cannot attain it: take those $J$ positions with $a=1$. Nor can any part with $d\ge J+2$: take its $J$ positions with $a=p-d$. Each contributes digit one and the extra digit is $d-J\ge2$. These improvements are in disjoint parts of the count. The rest of the bounds in Lemma~\ref{fdisp:count} apply as before. We obtain
\begin{equation}\label{ivf:tight}
       Y\le Jm-J-1-\max(0,p-J-2).
\end{equation}
If $J=p-1$ this is $Y\le Jm-p$, contradicting \eqref{ivf:slack} for $K\le p$. Otherwise the upper bound is $Jm-p+1$. With \eqref{ivf:slack} this already rules out $K<p$.

\paragraph{The endpoint $K=p$.}
Equality in \eqref{ivf:tight} is necessary, and $D=Jm$. Every constituent bound used in \eqref{ivf:tight} is then attained. If $J=1$, the part $d=2$ contains one position with $q=1$ and $j=(p+1)/2$. With $a=1$ its digit is $(p-1)/2$, leaving extra digit $(p-1)/2\ge2$ for large $p$. This is the forbidden packet.

Suppose $J\ge2$. Digit zero has $J-1$ positions. Their total $q$-weight is at most $J$, and it cannot be $J$ by the two-lift test with $a=1$. Thus all these positions have $q=1$. The block $s=qd=2$ of Lemma~\ref{fdisp:count} also attains its bound $m-p+1$. It must contain at least two copies of the base type $c_2=p-[2^{-1}]_pM$: the low-base-stock case in the proof of that lemma bounds the block by $m/2+p+2p^{3/2}<m-p+1$ for large $p$. In the chart $a=p-2$ these two copies contribute digit one each. Together with the $J-1$ positions of digit zero they give $Q=J+1$ and $D_0=2=p-a$. Since $J+1\le2J$, this is the already forbidden packet above $J$. This completes the exclusion of a nearly full class modulo $M$.

\section{The cubic cutoff at semiprime order}\label{sem:proof}
We prove the semiprime case of Theorem~\ref{sem:main}. Write $N=pq$ with primes $p\le q$. The lower bound $I_1(N)\ge N$ follows from $N-1$ copies of a generator. For sufficiently large $p$, the square case follows from Section~\ref{square}, and the range $p<q\le p^{1.04}$ follows from the near-diagonal estimate in Part E below. Parts A--D prove equality uniformly for $p^{1.04}\le q<p^3+p$. These assertions imply equality for every sufficiently large subcritical $N$: if $P_0$ is a common threshold for these estimates, $p<P_0$ and $q<p^3+p$, then $N<P_0^4+P_0^2$.

For distinct primes $p<q$ with $q\ge p^3+p$, the coprime case of Lemma~\ref{lem:generaldiv}, applied with $d=p$ and $m=q$, gives $I_1(pq)>pq$.

For the proof of equality let $X=\sqrt N$, $s=\sqrt{q/p}$ and $L=\log(2N)$. Parts A--E have local subsection numbers and equation tags prefixed by S.

\subsection*{Part A. Uniform square-root stock concentration}\label{sem:partA}

\subsubsection*{1. Purpose}

We prove concentration uniformly below the cubic cutoff, using the established single-class and arbitrary-class deletion theorems. The first deletion makes the largest retained stock small relative to the larger prime; only then is the arbitrary-class lemma applied.

\subsubsection*{2. Uniform stock theorem}

Fix \(\varepsilon>0\). Let \(p<q\) be sufficiently large primes satisfying

\[
 p^{1+\varepsilon}\le q<p^3+p,
 \qquad N=pq,\quad X=\sqrt N,\quad L=\log(2N).
\]

Suppose that \(S\) is a free sequence of length \(N\): no nonempty selection has positive height sum \(N\) in a unit chart. Let \(m_x\) denote the original physical stock of a unit type \(x\).

\textbf{Theorem.} For every fixed \(\nu>0\),

\[
 \sum_{m_x\ge Xp^\nu}m_x=o_{\varepsilon,\nu}(N).
 \tag{S.A.2.1}
\]

All but \(o(N)\) positions lie on unit types of stock at least \(X/L^4\). More quantitatively, set

\[
 \kappa_0=1/1500,\qquad
 0<\delta<\min\{\varepsilon/4,\kappa_0/4,1/10\}.
 \tag{S.A.2.2}
\]

One may delete whole physical types of total mass \(O(Np^{-c_0+o(1)})\), for a positive \(c_0=c_0(\varepsilon,\delta)\), so that the surviving stocks are below \(qp^{-\delta}\). A further deletion of \(O(Np^{-\delta/2})\) whole-type mass makes every class modulo \(q\) have mass \(O(pX)\). In that surviving sequence, the mass at stock at least \(Xp^\nu\) is

\[
 O\bigl(Np^{-\min(\nu,1/4)+o(1)}\bigr).
 \tag{S.A.2.3}
\]

In the eventual classification we fix \(\varepsilon=1/25\) and, for example, \(\delta=1/10000\). All constants are then absolute apart from their dependence on \(\nu\). Estimates are uniform in the allowed primes.

\subsubsection*{Inputs used}

\begin{enumerate}
\def\labelenumi{\arabic{enumi}.}
\item
  Lemma~\ref{gen:unitcap} gives

  \[
  h:=\max_{x\text{ unit}}m_x<11\max\{q,N^{2/3}\}.
  \tag{S.A.2.4}
  \]

  Consequently \(h/N=O(p^{-2/3})\), since \(N\ge p^2\). Only this coarse, power-saving estimate is used below.
\item
  Theorem~\ref{aux:D:main} gives, uniformly for \(p<q<p^3+p\), the single-class mass estimate

  \[
  \max_{a\bmod q}\sum_{x\equiv a\pmod q}m_x
  \ll Np^{-\kappa_0}\log^2(2p).
  \tag{S.A.2.5}
  \]

  The uniform exponent uses the near-diagonal estimate of Section~\ref{aux:Aff} for $q/p\le p^{1/25}$.
\item
  Lemma~\ref{aux:Del:tail} applies to free sequences of any length whenever $p<q\le p^\sigma$ with fixed $\sigma$. If its largest unit stock is \(h'<q/2\), it permits a deletion of whole physical types of mass

  \[
  O_\sigma(p\sqrt{qh'})
  \]

  after which each class modulo \(q\) has unit mass

  \[
  O\bigl(p\max\{\sqrt N,q^{2/3}\}+h'\bigr).
  \tag{S.A.2.6}
  \]

  For \(q<p^3+p\), \(q^{2/3}=O(X)\) and \(q=O(pX)\). Thus (S.A.2.6) is \(O(pX)\) whenever \(h'\le q\). It need not be \(O(q)\); the larger uniform bound \(O(pX)\) is precisely sufficient here.
\item
  \hyperref[aux:pairmain]{Part E, Lemma D.1} gives the two-stock alternatives. For distinct units with stocks at least \(T\), if \(T^2>N\) and \(2T<q\), either their ratio is a full positive reduced fraction of height less than \(N/T\), with unit coordinates modulo \(N\), or it is a positive reduced fraction modulo \(q\) of height less than \(q/T\).
\item
  \hyperref[aux:capmain]{Part E, Lemma B.1} gives the clipped-copy estimate

  \[
  \sum_{x\text{ unit}}\min(m_x,J)
  \ll (NJ)^{2/3}L^{5/2},\qquad 1\le J\le X.
  \tag{S.A.2.7}
  \]
\end{enumerate}

\subsubsection*{3. Physical full-positive exceptions at an arbitrary stock scale}

\textbf{Lemma 3.1.} Let \(Y^2/N\) grow as a fixed positive power of \(p\), and let \(\mathcal B\) be any set of physical unit types, each of original stock at least \(Y\). Put \(D=N/Y\). Fix a type \(x\in\mathcal B\). Among the other types, the number admitting a reduced positive full-modulus relation

\[
 dy=vx\pmod N,\qquad 1\le d,v<D,
\]

with both coordinates units is at most

\[
 E(Y)\ll p^{o(1)}\left(1+(q/Y)^2+D^3/N+D^{3/4}\right).
 \tag{S.A.3.1}
\]

The result is uniform for \(N\le 2p^4\) and does not require \(2Y<q\).

\textbf{Proof.} A represented physical type has a unique primitive rational fraction in the indicated square, since \(D^2=o(N)\). Group fractions dyadically by \(d\asymp Q\), \(v\asymp P\), and group denominators by having between \(t\) and \(2t-1\) partners.

For one denominator \(d\), work in chart \(d/x\). The type has actual height \(d\), and the partners have their actual positive heights \(v\). First use at most \(d-1\) copies of one partner to meet residues modulo \(d\), padding with copies of the chosen type. Then append the unused partner copies and all other partners from this denominator. Because \(D=o(Y)\), this constructs an interval \([F,U]\) with

\[
 F\ll QP,\quad F=o(U),\quad U\gg Y(Q+tP),\quad U-F\gg U.
\]

Its start is below \(N\); freeness gives \(U<N\). The groups with \(Y(Q+tP)\le Cq\), for a sufficiently large absolute \(C\), have both coordinates \(O(q/Y)\), contributing \(O(1+(q/Y)^2)\) fractions in all.

In any other group, \(U>100q\). The standard one-exterior-type Farey test is legal at order \(B=\lceil4N/U\rceil<p\), since all its multipliers are units. For an exterior type with stock \(Y\), it gives a multiplier \(s\le B\) taking it to a signed remainder of magnitude \(O(\max(F,N/Y))\). Briefly, for adjacent Farey remainders \(z,z'>0\),

\[
 ez+bz'=N,\qquad b+e>B.
\]

If \(z'\in[F,U]\), its interval representation completes to \(N\). If \(z'>U\) and \(z>2N/Y\), subtract a suitable multiple of \(z\) to move \(z'\) into the interval, using at most \(2B+N/z\le Y\) exterior copies. Otherwise one of the asserted small signed remainders is available. Every scaled positive summand in a witness has total at most \(N\), so it is its actual representative.

Choose one reference fraction \(a_0/b_0\) in the dyadic group. For each denominator \(d\ne b_0\), its physical type is exterior to that denominator's interval. The test, after clearing \(b_0\), gives

\[
 sd a_0\equiv kN\pmod {b_0},\quad
 1\le s\ll\min\{D/Q,D/(tP)\},\quad
 |k|\ll1+b_0QP/N.
\]

For the denominator \(d=b_0\), use \(s=1,k=0\). For fixed \(s\), solubility forces \((s,b_0)\mid k\), and each soluble \(k\) contributes at most \((s,b_0)\) residue classes of denominators. Since the denominator interval has length \(O(b_0)\), and

\[
 \sum_{s\le S}(s,b_0)\le S\tau(b_0),
\]

the number of partners is at most

\[
 p^{o(1)}\left(DQ^2/N+
      \min\{tQ,tD/Q,D/P\}\right).
\]

There are at most \(O(P)\) partners per denominator, so \(t\ll P\). The minimum is \(O(D^{3/4})\): the geometric mean of its first two entries is \(t\sqrt D\), while its third entry is \(O(D/t)\). Summing the logarithmically many groups proves (S.A.3.1). The exterior reference retains its entire stock because it is a different physical type from the type and all types used for the current denominator. No global reserve is being assumed. \(\square\)

\subsubsection*{Larger virtual caps cause no loss of precision}

Suppose the two-stock lemma is applied with \(T\le Y\), giving a full positive fraction of height \(<N/T\). In the applications below \((N/T)^2<N\) and \(N/T<T\le Y\). Such a relation must in fact have both coordinates \(<N/Y\).

To see this, in the chart with heights \(d,v\), if \(v\ge N/Y\), choose \(1\le k\le v\) with \(dk\equiv N\pmod v\). Then \(dv<N\) implies

\[
 0<\ell=(N-dk)/v\le N/v\le Y,
\]

and \(k\le v<N/T<Y\). Thus the original physical stocks realize \(kd+\ell v=N\), a contradiction. Reverse the roles for \(d\). Therefore (S.A.3.1), with the actual stock scale \(Y\), controls every full positive alternative arising from the smaller virtual cap.

\subsubsection*{4. Two types and rational classes}

We record the exact finite reduction used twice below. Let \(\mathcal B\) be a stock band \(Y\le m_x<2Y\), and choose \(T\le Y\) with

\[
 T^2>N,\quad 2T<q,\quad R=q/T,\quad R^3<q.
\]

Every pair is either a full-positive exception, with at most \(E(Y)\) neighbours at each type by Lemma 3.1 and the preceding observation, or has a positive quotient ratio of height at most \(R\).

Choose a type, discard its full-positive neighbours, and assign to every remaining projected class a reduced fraction \(f_x\) of height at most \(R\), normalized against that type. Fractions are unique modulo \(q\), because \(R^2<q\). Choose a represented fraction of maximum height and an actual type representing it; discard its full-positive neighbours as well. For every surviving fraction, its quotient by this maximal one is an ordinary rational fraction of height at most \(R\): the quotient pair lemma supplies it modulo \(q\), and the two cross-products are less than \(R^3<q\).

If \(a/b\) is a reduced fraction of maximal height, the number of reduced fractions \(c/d\) of no larger height for which the reduced quotient \((c/d)/(a/b)\) has height at most \(R\) is at most

\[
 R\tau(a)\tau(b)=Rp^{o(1)}.
 \tag{S.A.4.1}
\]

Indeed fix \(g=(a,c)\), \(h=(b,d)\). If \(a\) is the maximal coordinate, the bounds give \((a/g)(d/h)\le R\) and \(c/g\le a/g\), allowing at most \(R\) pairs for fixed \(g,h\). The case of maximal coordinate \(b\) is the reversed argument. These gcds account for the possible choices.

Consequently all but at most \(2E(Y)+2\) physical types of the band occupy at most \(Rp^{o(1)}\) projected classes. If each projected class has mass at most \(M\), the band's original mass is therefore at most

\[
 O(YE(Y)+Y)+Rp^{o(1)}M.
 \tag{S.A.4.2}
\]

The construction chooses two types and at each step deletes all copies of every excluded type. It does not need a graph regularization, a lower bound on the number of types, or a bound on the largest fibre in advance.

\subsubsection*{\texorpdfstring{5. First deletion: make the largest retained stock small relative to \(q\)}{5. First deletion: make the largest retained stock small relative to q}}

Partition all unit types of stock at least \(qp^{-\delta}\) into dyadic bands \([Y,2Y)\). The generic cap (S.A.2.4) bounds the largest band and the number of bands is \(O(L)\). In each band take

\[
 T=\min\{\lfloor Y\rfloor,\lfloor q/4\rfloor\}.
\]

For large \(p\),

\[
 T^2/N\gg p^{\varepsilon-2\delta},\qquad
 R=q/T\ll1+p^\delta,\qquad R^3<q.
\]

Also \(N/T<T\) and \(2T<q\). Thus Section 4 applies. Use the single-class bound (S.A.2.5) for \(M\). Its class contribution in (S.A.4.2), divided by \(N\), is

\[
 \ll p^{\delta-\kappa_0+o(1)}.
\]

The full-positive exceptions satisfy

\[
 \frac{YE(Y)}N\ll p^{o(1)}\left(
 \frac YN+\frac q{pY}+\frac N{Y^2}+
                   (Y/N)^{1/4}\right).
\]

Uniformly over these bands, their four terms are bounded by

\[
 O(p^{-2/3}),\quad p^{\delta-1},\quad
 p^{-\varepsilon+2\delta},\quad O(p^{-1/6}),
\]

respectively. Every exponent is negative. Summing (S.A.4.2) over the bands shows that all original positions on stocks at least \(qp^{-\delta}\) have total mass \(Np^{-c_0+o(1)}\) for some \(c_0>0\).

Delete these whole types. The remaining sequence is free and its maximum stock \(h'\) is below \(qp^{-\delta}<q/2\). Apply Lemma~\ref{aux:Del:tail}. The deletion costs

\[
 O(p\sqrt{qh'})=O(Np^{-\delta/2}),
\]

and the surviving mass in each \(q\)-class is \(O(pX)\), by (S.A.2.6). This is a deletion from the original stock assignment; all stocks of types kept are unchanged.

\subsubsection*{\texorpdfstring{6. Second deletion: all stock above \(Xp^\nu\) has negligible mass}{6. Second deletion: all stock above X p to the power nu has negligible mass}}

Work in the sequence retained after Section 5 and partition stocks at least \(Xp^\nu\) into dyadic bands \([Y,2Y)\). Every nonempty band has

\[
 Xp^\nu\le Y<qp^{-\delta}.
\]

Use \(T=\lfloor Y\rfloor\). For large \(p\), \(T^2>N\), \(2T<q\), and

\[
 \frac{(q/T)^3}{q}\ll\frac{q^2}{X^3p^{3\nu}}
 =\frac{\sqrt q}{p^{3/2}}p^{-3\nu}
 =O(p^{-3\nu}).
\]

Thus \(R^3<q\), and Section 4 applies. Since the class cap is now \(M=O(pX)\), its class contribution is

\[
 Rp^{o(1)}M\ll\frac qY\,pX\,p^{o(1)}
   =N\frac XY\,p^{o(1)}\ll Np^{-\nu+o(1)}.
\]

The exception contribution from (S.A.3.1), divided by \(N\), is bounded by

\[
 p^{o(1)}\left(
 p^{-1-\delta}+O(p^{-\nu})+p^{-2\nu}
                   +p^{-(1+\delta)/4}\right).
\]

Here the second term uses \(q/(pY)\le (\sqrt q/p^{3/2})p^{-\nu}=O(p^{-\nu})\). Summing the bands gives (S.A.2.3), and restoring the negligible earlier deletions proves (S.A.2.1).

Finally put \(J=\lfloor X/L^4\rfloor\) in (S.A.2.7). Stocks below \(J\) have total mass \(O(NL^{-1/6})\). Nonunit positions number at most \(p+q-2=O(N/p)\), by Theorem~\ref{th:main} in the two proper subgroups. This proves the stated lower-stock concentration.

\subsection*{Part B. Uniform interval reset and short neighbourhoods}\label{sem:partB}

Fix \(\varepsilon>0\). Let \(p<q<p^3+p\) be primes with \(q\ge p^{1+\varepsilon}\), put \(N=pq\), \(X=\sqrt N\), and \(L=\log(2N)\). Suppose a free sequence of length \(N\) exists. Use Part A's uniform stock-concentration theorem to obtain a family \(A\) of distinct unit types with \[
|A|=Xp^{o(1)},\qquad J=\lfloor X/L^4\rfloor\le m_x.
\] The lower bound implicit in the displayed subpower notation is also intended. Reserve \(H=\lfloor J/L\rfloor\) occurrences of every type; changing \(H\) by a fixed factor does not change any argument below. All statements are uniform in the allowed primes, for fixed positive parameters.

\subsubsection*{1. Reset lemma}

\textbf{Lemma.} Fix \(\theta>0\). Suppose that in a unit chart the integer interval \([F,U]\) is represented without using the reserve, where \[
1\le F\le U/100,\qquad qp^\theta\le U<N.
\] Then some unit chart contains at least \[
 (U/X)p^{-o(1)}
\] distinct reserve types in a positive dyadic band with heights at most \(F\).

\textbf{Proof.} Put \(D=\lceil10N/U\rceil\), \(R=2N/H\), and \(w=U/X\). For sufficiently large \(p\), \(D<p\), \(D=o(H)\), \(R=Xp^{o(1)}\), and \(w\ge\sqrt{q/p}\,p^\theta\) grows as a fixed power of \(p\).

The two Farey neighbours of a type height divided by \(N\), at order \(D\), give a signed relation \[
 d x=\pm v\pmod N,\qquad d\le D,\qquad v\le2N/D\le U/5,
 \qquad dv\le N/2,
\] in positive coprime coordinates. One obtains the product bound by taking the smaller of the two denominator--remainder products; if the other remainder has to be selected, it is less than twice the smaller remainder. Every \(d\) is a full unit since \(d<p\), and hence so is \(v\).

For a negative relation with \(v\ge F\), solve \(vk+dl=N\), \(1\le k\le d<p\), \(l>0\). The multiplier \(k\) is a unit. A representation of coefficient \(v\), together with \(d\) reserve copies of \(x\), gives total \(N\). Thus negative numerators are below \(F\).

For a positive relation with \(v\ge N/H\), choose \(i\in[F,F+v-1]\) with \(di\equiv N\pmod v\). Then \(i\le U\), \(di\le DF+dv<N\), and \((N-di)/v\le H\). Multiplication by \(d\), the represented coefficient \(i\), and this many exterior copies give \(N\). Thus every remaining positive numerator lies below \(R\).

We bound the assignments with \(F<v\le R\). Split into dyadic scales \(v\asymp P_1\), \(d\asymp Q\), and group denominators with between \(t\) and \(2t-1\) partners. In chart \(d\) times the original chart, the interval and \(d-1\) copies of one partner give a consecutive interval starting at \(d(F+v)\). The other supplies of this denominator extend it, producing \([F',U']\) with \[
 F'\le 2QP_1,\qquad F'\le U'/2,\qquad
 U'\gg QU+tP_1H.
\] Here \(D=o(H)\), \(R=o(U)\), and \(DR=o(N)\), so the copies suffice, the start is below \(N\), and all actual heights and disjointness requirements hold. Freeness gives \(U'<N\).

Groups with \(QU+tP_1H\le Cq\), for a sufficiently large fixed \(C\), have at most \(O(q^2/(UH))\) assignments, up to logarithmic factors. For the other groups \(U'>100q\), so the one-exterior Farey test has order \(O(N/U')<p\). Its proof is elementary: from adjacent remainders \(ez+dz'=N\), an entry of \(z'\) into \([F',U']\), or the first entry of \(z'-iz\), supplies a witness unless one remainder has magnitude \(O(\max(F',N/H))\). The available exterior stock is \(H\).

Fix a reference fraction \(a/b\) in the dyadic group. For every denominator \(d\ne b\), that reference type's reserve is disjoint from the corresponding construction. The test gives \[
 sda\equiv kN\pmod b,\quad
 s\ll\min\{D/Q,R/(tP_1)\},\quad
 |k|\ll1+bQP_1/N.
\] The denominator \(d=b\) is included by the congruence \(s=1,k=0\). For a fixed \(s\), the soluble values of \(k\) are divisible by \((s,b)\), and each contributes \((s,b)\) residue classes for \(d\). Since \((a,b)=1\), \((b,N)=1\), and a dyadic interval of denominator length \(O(b)\) meets each such class a bounded number of times, the bound \(\sum_{s\le S}(s,b)\le S\tau(b)\) gives \[
 \#\text{assignments in a group}
 \ll D^2R/N+\tau(b)\min(tQ,tD/Q,R/t)
 \ll D^2R/N+\tau(b)R^{1/2}D^{1/4}.
\] The last estimate follows by geometric means, using \(t\ll P_1\). After summing the logarithmically many groups, the total exception count is \[
 p^{o(1)}\left(\frac{q^2}{UH}+\frac{D^2R}{N}+R^{1/2}D^{1/4}\right)=o(|A|).
\] Indeed the three terms, relative to \(X\), are at most \(p^{-1-\theta+o(1)}\), \(p^{-\varepsilon-2\theta+o(1)}\), and \(p^{-1/4-\varepsilon/4+o(1)}\). At least a fixed positive proportion of \(A\) therefore have a signed numerator of magnitude at most \(F\). Pigeonhole over sign, denominator and dyadic band, at most \(O(DL)\) choices, to obtain the lemma. Reversing the chart for a negative sign is legal. \(\square\)

\subsubsection*{2. A targeted interval exclusion}

The unrestricted cubic-boundary statement \(F^2/U\ge p^{2-o(1)}\) must not be transferred blindly to smaller \(q\). The following criterion is sufficient for the constructions used here and has its own proof.

\textbf{Theorem.} Fix \(\theta,\gamma>0\). There is no represented interval as in the reset lemma, with the required reserve, satisfying in addition \[
 w=U/X,\qquad
 \frac{F^2}{w}\le Np^{-\gamma},\qquad
 \frac F{w^2}\le p^{o(1)}.
\tag{S.B.2.1}
\]

\textbf{Proof.} The reset supplies \(b\ge wp^{-o(1)}\) types in a positive band of heights at most \(F\). Divide their heights by their ordinary gcd, which is a unit modulo \(N\), and let \(v\le F\) be their maximum. The resulting heights are distinct, primitive, and between \(v/2\) and \(v\). In particular \(v\ge b/2\).

Kneser's growth bound modulo \(v\) gives representatives of all residues using \(O(v/b)\) summands. Padding with copies of height \(v\), then appending unused positions, gives a represented interval with \[
 F_1\ll v^2/b,\qquad U_1\gg Hbv,
\] using at most a fixed fraction of the reserve at each type. The first seed lies below \(N\), because \(F_1\le(F^2/w)p^{o(1)}\le Np^{-\gamma+o(1)}\). The residue reserve is \(O(v/b)=o(H)\), as \[
 v/b\le (F/w)p^{o(1)}
 \le Xw^{-1/2}p^{-\gamma/2+o(1)}=o(H).
\] The seed width is negligible relative to its endpoint, since \(v/(Hb^2)\le(F/w^2)p^{o(1)}/X=o(1)\).

If \(U_1\ge N\), its interval already gives a witness. Otherwise write \(w_1=U_1/X\). Then \[
 w_1\ge w^2p^{-o(1)},\qquad
 \frac{F_1}{w_1}\ll\frac XH\frac v{b^2}
 \le \frac F{w^2}p^{o(1)}=p^{o(1)}.
\tag{S.B.2.2}
\] The new interval uses only a fixed fraction of each reserve stock. For every later reset there remain at least a fixed fraction of \(H\) exterior copies per type. Different iterations are alternative constructions; positions used to define an earlier interval are not cumulatively consumed.

At all subsequent stages, as long as the endpoint is below \(N\), (S.B.2.2) gives \(F_i\le w_i p^{o(1)}<Xp^{o(1)}\). Consequently the next seed is at most \(F_i^2/w_i\,p^{o(1)}\le Xp^{o(1)}<N\), and the next residue reserve is \(p^{o(1)}=o(H)\). The relation \(F_i/w_i\le p^{o(1)}\) is preserved, while \(w_{i+1}\ge w_i^2p^{-o(1)}\). All intervals retain \(F_i\le U_i/100\) and \(U_i\ge qp^\theta\).

Initially \(w\ge p^{\varepsilon/2+\theta}\). After a bounded number of iterations, depending only on the fixed parameters, repeated doubling of this positive exponent forces \(w_i>X\). The corresponding interval reaches \(N\), a contradiction. \(\square\)

\subsubsection*{3. Uniform short neighbourhoods}

Write \(s=X/p=\sqrt{q/p}\). Fix \(\xi>0\), and let all reduced positive unit fractions of the neighbours of a type have coordinates at most \(P_1\le s p^{-\xi}\). Their denominators divide one integer of size at most \(s p^{o(1)}\). In fact there is a common primitive unit chart in which the total of their distinct positive heights, including the type, is at most \(s p^{o(1)}\).

To prove this, for a prefix put \(D=\operatorname{lcm}d_i\) and \(W=1+\sum_i a_i/d_i\). Fix any \(0<\theta<\xi\) and suppose \(DW\) first crosses \(s p^\theta\). It is then at most \(2P_1s p^\theta\). All heights \(D,Da_i/d_i\) are actual and primitive. Use \(O(\log D)\) denominators generating the lcm to represent residues modulo \(D\) with fewer than \(d_i\) copies. The residue cost is at most \(DP_1\log(2D)\). Packets of \(d_i\) further copies have divided weight \(a_i\); the type has divided weight one. This gives an interval \[
 F\ll DP_1L,\qquad U\gg JDW,
\] with reserve intact. It begins below \(N\). If it reaches \(N\), it is a witness; otherwise \(U\ge qp^{\theta/2}\).

For \(w=U/X\gg DW/L^4\), \[
 \frac F{w^2}\ll\frac{P_1L^9}{DW^2}
 \le p^{-\xi-\theta+o(1)},
\] and \[
 \frac{F^2}{w}\ll\frac{DP_1^2L^6}{W}
 \le 2P_1^3s p^{\theta+o(1)}
 \le s^4p^{-3\xi+\theta+o(1)}
 \le Np^{-3\xi+\theta+o(1)}.
\] The last inequality uses \(s\le(1+o(1))p\), so \(s^4\le(1+o(1))p^2s^2=(1+o(1))N\). The targeted exclusion contradicts the crossing. Since \(\theta\) can be chosen arbitrarily small, the claimed subpower bound follows.

\subsection*{Part C. Uniform positive-ratio counts}\label{sem:partC}

\subsubsection*{1. Parameters and ranges}

Assume

\[
 p^{1.04}\le q<p^3+p,\quad N=pq,\quad X=\sqrt N,
 \quad s=X/p=\sqrt{q/p},\quad s=p^\delta.
\]

Thus \(.02\le\delta\le1+o(1)\), \(X=p^{1+\delta}=ps\), and \(s\le(1+o(1))\sqrt X\), \(\sqrt X\le(1+o(1))p\). The harmless \(o(1)\) at the upper endpoint only records \(q<p^3+p\); all power inequalities below have fixed margins.

Let \(A\) be a family of distinct frequent physical unit types with original stocks at least

\[
 J=\lfloor X/\log^4(2N)\rfloor,
 \qquad |A|=Xp^{o(1)},
\]

and reserve \(H=\lfloor J/\log(2N)\rfloor\) occurrences per type. The lower bound implicit in the subpower notation follows from the uniform stock-concentration theorem. Equivalently one can choose a sufficiently small fixed stock-cap loss exponent after all fixed parameters below are chosen.

Fix \(0<a\le10^{-5}\). Choose a block-weight exponent \(\eta>0\) sufficiently small compared with \(a\), for example \(\eta<a/100\). The statements concern either physical types themselves, or any disjoint blocks with the following properties:

\begin{itemize}
\tightlist
\item
  A block has a distinct unit label \(z_i\), distinct primitive positive physical weights at most \(p^\eta\), and original types in \(A\).
\item
  Keeping the physical reserve intact, it represents all coefficients in \([f_i,M_i]\), with \(f_i\le C p^{2\eta}\), \(M_i\ge J/2\).
\item
  The lists use unit coefficients bounded by \(K_i\le\min(\beta M_i,\gamma X)\), for fixed \(\beta,\gamma<1\).
\end{itemize}

Physical types are the special case of one weight 1, with a starting endpoint 1. In all counts, fractions are full positive reduced relations between distinct labels, with unit coordinates. Orient

\[
 d y=v x\pmod N,\qquad d\le v,
\]

so \(v\) fits the coefficient cap at label \(x\), while \(d\) fits the cap at partner \(y\). Use dyadic upper endpoints \(P,Q\) for \(v,d\), with \(Q\le2P\).

\subsubsection*{Positive relations in three ranges}

\begin{enumerate}
\def\labelenumi{\arabic{enumi}.}
\item
  \textbf{Absent interval:} no such positive relation can have dyadic numerator endpoint \[
  s p^a\le P\le\sqrt X\,p^{4a}.
  \tag{S.C.1.1}
  \]
\item
  \textbf{Medium range:} for \(\sqrt X p^{4a}\le P\le Xp^{-.001}\), every label, dyadic box and multiplicity group has \(O(Pp^{-c})\) partners, for some fixed \(c>0\).
\item
  \textbf{Largest range:} for \(P\ge Xp^{-.001}\), the same conclusion holds, for every fixed \(\gamma<1\).
\item
  \textbf{Both coordinates near \(s\):} among ratios whose two coordinates lie in \[
  [s p^{-4a},\,s p^{4a}],
  \tag{S.C.1.2}
  \] every label has at most \(s p^{-12a+o(1)}\) partners. Relative to their numerator size this is a saving of \(p^{-8a+o(1)}\).
\end{enumerate}

Consequently these regions contribute \(O(Np^{-c'})\) same-sign coincident pairs for some fixed \(c'>0\), after logarithmic grouping. For blocks, \(\sum_i K_i\ll (N/J)X=Np^{o(1)}\) suffices; for physical types one has the stronger \(\sum_i K_i\le N\).

The remaining low region is assigned to Part D: \(P<s p^a\) with a denominator below \(s p^{-3a}\), together with the very shortest ratios. Section 8 partitions these ranges and bounds the number of denominators uniformly.

\subsubsection*{2. A represented interval for one denominator}

Fix a label and a denominator \(d\), with \(t_d\) partners in the box. In chart \(d/x\), the chosen label has height \(d\) and the partner labels have heights \(v_i\). All physical heights in these blocks are their actual positive representatives, since they are at most \(O(Xp^\eta)=o(N)\).

For the label and one partner, offset by their lower interval endpoints. Use at most \(d-1\) partner steps to meet residues modulo \(d\), and at most \(v_i\) copies of the chosen label to pad to a consecutive interval. Restoring the offsets gives a lower endpoint at most

\[
 dv_i+O(Pp^{2\eta})<N.
\]

The strict inequality follows from \(dv_i\le\gamma^2N\), with fixed \(\gamma<1\). The independent cap \(\beta<1\) leaves a fixed positive fraction of both coefficient budgets after padding. Append those budgets. Each further partner then has shifts 0 and \(v_if_i,v_i(f_i+1),\ldots,v_iM_i\); the first positive shift is \(o(JP)\), and the later gaps are at most \(v_i\). Therefore the union remains an interval and extends by \(v_iM_i\gg JP\).

Writing \(F_0=Cp^{2\eta}\), the resulting interval \([F,U]\) has

\[
 F\ll QP+PF_0,\qquad
 U\gg J(Q+t_dP),\qquad U-F\gg U,\qquad U<N.
 \tag{S.C.2.1}
\]

The last bound is freeness. The width proportion depends only on the fixed caps. For the low and near-\(s\) constructions below, \(F/U=o(1)\); for medium and largest heights only the displayed fixed width fraction is needed. The interval uses none of the physical reserve.

\subsubsection*{\texorpdfstring{3. The absent interval between \(s\) and \(\sqrt X\)}{3. The absent interval between s and sqrt(X)}}

Suppose (S.C.1.1) holds and use just one partner in (S.C.2.1). Since \(F_0=o(P)\),

\[
 F\ll P^2,\qquad w=U/X\gg P/\log^4(2N).
\]

In particular \(w\ge s p^{a/2}\), and \(U\ge q p^{a/2}\), for large \(p\). Also

\[
 F/U=o(1),\qquad
 F/w^2\le p^{o(1)},
\]

and

\[
 F^2/w\ll P^3p^{o(1)}
 \le X^{3/2}p^{12a+o(1)}
 \le Np^{-.4}
\]

for large \(p\). Here \(X\ge p^{1.02}\) and \(a\le10^{-5}\). If the interval had reached \(N\) there would already be a witness; otherwise the targeted reset exclusion, with any \(\theta<a/2\), contradicts these bounds. This proves (S.C.1.1).

\subsubsection*{4. Uniform medium-height lattice count}

Assume

\[
 \sqrt X\,p^{4a}\le P\le Xp^{-.001}.
\]

Group denominators with \(t\le t_d<2t\), where \(t\) is dyadic. Equation (S.C.2.1) implies \(tP\ll N/J=Xp^{o(1)}\), and \(U\gg JP\ge q p^{3a}\) for large \(p\). The elementary one-exterior-type Farey test is therefore legal at order \(O(N/U)<p\). Applied to every physical reserve type \(w\in A\), it supplies

\[
 sdw/x\equiv z\pmod N,\quad
 1\le s\ll N/(JtP),\quad
 |z|\ll\max(N/H,QP,PF_0).
\]

Set

\[
 R_0\asymp\frac{NQ}{JtP},\qquad
 Z_0\asymp\max(N/H,QP,PF_0),\qquad
 \rho=\frac{t p^a}{P},
\]

with sufficiently large absolute constants in the first two quantities. For a fixed reserve type, its relation lattice

\[
 \Lambda_w=\{(r,z)\in\mathbb Z^2:z\equiv rw/x\pmod N\}
\]

has determinant \(N\).

Some reserve type has no nonzero lattice point in the smaller rectangle with half-sides \(\rho R_0,\rho Z_0\). Indeed

\[
 \rho R_0\ll\frac{XQp^{a+o(1)}}{P^2}
 \ll\sqrt X\,p^{-3a+o(1)}<p,
\]

so every nonzero integer first coordinate in that rectangle is a full unit. Moreover

\[
 \rho Z_0
 \ll p^{a+o(1)}\max(Xt/P,tQ,tF_0)
 \le Xp^{a+o(1)}.
\]

Here use \(tP\ll Xp^{o(1)}\), \(P^2\ge Xp^{8a}\), \(Q\le2P\), and \(F_0=o(P)\). For each fixed nonzero first coordinate, the short-height estimate, on both signs, excludes at most

\[
 O\left(1+\sqrt{N/J}+\rho Z_0/J+(\rho Z_0)^2/N\right)
 =\sqrt X\,p^{o(1)}
\]

reserve types. The total excluded count is at most \(Xp^{-3a+o(1)}=o(|A|)\). There are no nonzero axis points: both half-sides are below \(N\), and all reserve types are units. This proves the claim.

Scale the chosen lattice by \((R_0^{-1},Z_0^{-1})\). Its first minimum in the unit square is at least \(\rho\). The full rectangle therefore contains

\[
 O(1+R_0Z_0/N+\rho^{-1})
\]

lattice points. One proof takes a shortest primitive vector: its parallel lattice lines have spacing equal to the determinant divided by its length, while points along a line have that length as spacing. Multiplying these two counts gives the assertion, since a vector meeting the unit square has bounded length.

Every relevant denominator divides a positive first coordinate \(r=sd\) of one of these points. The divisor bound and at most \(2t\) partners per denominator give

\[
 \frac{\#\text{partners}}P
 \ll p^{o(1)}\left(
 \frac tP+\frac1P+\frac QX+\frac{F_0}X+p^{-a}\right).
 \tag{S.C.4.1}
\]

For the middle term before simplification, use \(tR_0Z_0/(NP)\ll p^{o(1)}QZ_0/(XP^2)\). The three choices in \(Z_0\) give respectively \(O(1/P)\), \(O(Q/X)\), and \(O(F_0/X)\).

Now \(t/P\ll X/P^2\,p^{o(1)}\le p^{-8a+o(1)}\), \(Q/X\ll p^{-.001}\), and all the other terms also save a fixed power. This proves the medium count. No cubic-comparability barrier was used.

\subsubsection*{5. Translated windows, uniformly in the whole subcritical range}

\textbf{Lemma 5.1.} For every fixed \(C>0\), in every unit chart each translated interval of width at most \(CX\) contains fewer than \(Xp^{-.01}\) distinct frequent physical types, for sufficiently large \(p\).

We need the following uniform translated-window estimate. We give the full argument because it is the only largest-height input not already present in Part B.

\subsubsection*{Exact-length padding}

Let distinct integer offsets in \([0,W]\) include both endpoints and have ordinary gcd 1. If there are \(b\) offsets, put \(h_0=\lceil2W/(b-1)\rceil\). Every integer in

\[
 [h_0W,(k-h_0)W]
\]

is a sum of exactly \(k\) offsets, for \(k\ge2h_0\). Modulo \(W\), the offsets generate and include zero; their \(h_0\)-fold sumset is the full group by Kneser's theorem. Represent the residue in at most \(h_0\) terms, add copies of \(W\), and fill to exactly \(k\) terms with zero. At most \(k\) copies of any physical type are needed.

\subsubsection*{Initial reduction and Farey crossings}

Suppose a translated interval contains \(b\ge Xp^{-.01}\) frequent types. If it wraps at zero, one sign puts at least half in a positive interval of width \(CX\), contradicting the short-height bound \(O(\sqrt Xp^{o(1)})\). Otherwise work in their actual span \(W\), maintaining at least half the initial types.

If their differences have gcd \(g>1\), then \(g\) is a unit. If \(p\mid g\), the span has only \(O(X/p)=O(s)\) positions, much less than the maintained count; if \(q\mid g\), it has at most one because \(q>X\) by a fixed power. Divide the chart by \(g\); the support lies in a translated interval of span \(W/g\). A wrap is again impossible by the positive short-height bound. Restart at the smaller span.

Set

\[
 \omega=.01,\qquad \Delta=p^{-.05},\qquad
 D=\left\lfloor(1+\Delta)\sqrt{N/W}\right\rfloor,
 \quad h_0=\left\lceil\frac{2W}{b-1}\right\rceil.
\]

At a stage with primitive differences,

\[
 W\gg Xp^{-\omega},\quad D\ll\sqrt X p^{\omega/2},
 \quad h_0\ll p^\omega,
 \quad D^2W/N<1+3\Delta<2.
\]

There are at most two reduced Farey fractions of order \(D\) crossing the normalized support interval: distinct fractions have spacing at least \(D^{-2}\). Support endpoints have reduced denominator \(N\), so none equals such a fraction.

If a crossing \(a/d\) lies at distance at least \(h_0W/d\) from each end of the unscaled support, exact-length padding supplies \(d\) selected heights whose sum is \(aN\). Choose the signed inverse \(v\) of \(a\) modulo \(d\) with \(|v|\le d/2\). If \(v\) is a unit, the candidate heights

\[
 N/d+v(x-aN/d)
\]

are positive, since \(d|v|W/N<1\), and sum to \(N\). They are integers congruent to the selected heights multiplied by \(v\), and hence give a witness.

If \(v\) is nonunit, its only possible prime divisor from \(N\) is \(p\), since \(|v|<q\). Then \(d\) is prime to \(p\), and \(v'=v-\operatorname{sgn}(v)d\) is a unit with \(|v'|\le d-p\). If \(d^2W\le N\), positivity is immediate. Otherwise

\[
 dpW/N>p/D\gg p^{-\omega/2}\gg\Delta,
\]

using \(p\ge(1-o(1))\sqrt X\). Therefore \(d|v'|W/N\le d^2W/N-dpW/N<1\), and this inverse also gives a witness. The case \(d=1\) has no interior crossing.

Every remaining crossing is close to an endpoint. Trim the tail from that endpoint through the crossing. For unit \(d\), its types have heights at most \(h_0W\ll Xp^\omega\) in signed chart \(d\), so the short-height bound loses at most \(\sqrt Xp^{o(1)}\) types. If \(p\mid d\), the unscaled tail has length at most

\[
 h_0W/d\ll (X/p)p^\omega=s p^\omega
 \ll\sqrt X p^\omega,
\]

which bounds its count directly. Trim through the last left crossing and from the first right crossing. The survivors lie in one Farey gap. Restart whenever the span shrinks by a factor at least \(1-\Delta/100\), or their differences acquire a nontrivial gcd.

\subsubsection*{Replacing a nonunit endpoint}

Suppose the current Farey gap has left endpoint \(a/d\) with \(p\mid d\), and right endpoint \(b/e\). Consecutivity gives \(bd-ae=1\), so \(e\) is a unit. Reverse the sign for the other orientation. Consider the decreasing fractions

\[
 b_j/e_j=(b+ja)/(e+jd),\qquad j\ge0.
\]

Every \(e_j\) is prime to \(p\). The relevant denominators are below \(q\), as the bounds below show, hence are full units. Consecutive fractions have determinant one.

At the rightmost support point the left remainder is at least \(dW'\), where \(W'\) is the current span, whereas the right remainder is at most \(N/d\). Hence the first mediant crossing the rightmost point has

\[
 j\le1+N/(d^2W')\ll1+Xp^\omega/p^2\ll p^\omega,
\]

while

\[
 e_j\ll D+N/(pW')
 \ll\sqrt X p^{\omega/2}+s p^\omega
 \ll\sqrt X p^\omega\ll q.
 \tag{S.C.5.1}
\]

These same bounds apply while the span remains comparable to its value at the start of the stage. No mediant can equal a support endpoint, whose reduced denominator is \(N\).

If the first crossing passes the whole interval, it and the previous mediant form unit endpoints for the support. If it crosses centrally, exact-length padding supplies \(e_j\) old heights summing to \(b_jN\). Multiply by the negative unit \(-e_{j-1}\). The actual candidate heights are

\[
 b_{j-1}N-e_{j-1}x>0,
\]

because the previous fraction lies to the right of the entire support. Their sum is \(N\) by the determinant identity. The stock budget is valid since \(e_j=o(J)\) by (S.C.5.1).

An endpoint crossing is trimmed as above with unit denominator \(e_j\). If the remaining support lies on its right, unit endpoints have been obtained; otherwise continue the same mediants, restarting if necessary. There are at most \(O(p^\omega)\) such trims in a stage. At the end of a stage without restart the unit endpoints have determinant one, and their denominator sum is larger than the original \(D\): this held for the original Farey gap, and consecutive replacement denominators satisfy \(e_j+e_{j-1}\ge d+e\).

The number of restarts is \(O(L/\Delta)\), because each restart decreases the span geometrically, or by at least a factor two at a gcd division. Each stage loses at most \(\sqrt X p^{2\omega+o(1)}\) types. Total loss is at most

\[
 \sqrt X p^{.05+2\omega+o(1)}
 =\sqrt X p^{.07+o(1)}
 =o(Xp^{-\omega}).
\]

Thus the maintained lower count and span bounds are justified throughout, and the process reaches a gap with two unit endpoints.

\subsubsection*{Finishing inside a unit gap}

Let \(W'\ge(1-\Delta/100)W\) be the current span. At its midpoint one of the two positive Farey remainders is at most \(N/(D+1)\). Use that signed unit chart, whose denominator is \(t\), and write its smallest and largest positive heights as \(u,v\). Then

\[
 v-u=tW',\quad (u,t)=1,\quad
 uv\le\left(\frac{u+v}{2}\right)^2
 \le\frac{NW}{(1+\Delta)^2}.
\]

The heights are below \(N\), since \(v\le2N/(D+1)\), and \(t\ll\sqrt Xp^\omega\) by the ordinary-gap bound or (S.C.5.1). Their normalized offsets are primitive. With \(h'_0=\lceil2W'/(b-1)\rceil\), exact-length padding makes \(N\) if

\[
 ku\equiv N\pmod t,
 \qquad
 \frac{N+th'_0W'}v\le k\le
 \frac{N-th'_0W'}u,
 \qquad k\le J.
 \tag{S.C.5.2}
\]

The interval for \(k\) has width

\[
 \frac{tW'(N-h'_0(u+v))}{uv}>t.
\]

Indeed \(h'_0(u+v)/N\ll p^\omega/\sqrt X=o(\Delta)\), while the span shrinkage is at most \(\Delta W/100\). Since \((u,t)=1\), a required residue class for \(k\) exists.

The first such integer is at most \(N/v+h'_0+t+1\). We have \(v>Xp^{.2}\): otherwise the short-height estimate would bound the maintained count by

\[
 O(\sqrt Xp^{o(1)}+p^{.4+o(1)})=o(Xp^{-.01}).
\]

Therefore \(N/v=o(J)\), and also \(h'_0+t=o(J)\). The integer in (S.C.5.2) is within the available stock. The two inequalities in (S.C.5.2) also imply \(k\ge2h'_0\), so the exact-length padding is applicable. Its selected positive actual heights sum to \(N\), a contradiction. This proves Lemma 5.1. \(\square\)

\subsubsection*{6. Largest-height collisions from the translated window}

Take a dyadic box with \(P\ge Xp^{-.001}\), and a group with \(t\le t_d<2t\). The reflection of the represented interval in (S.C.2.1) is empty of all physical reserve types: one at a reflected height, together with the interval representation, would sum to \(N\).

Inside this empty interval put a translate of the triangular kernel with length parameter \(h\asymp tPJ\), choosing the proportionality constant small enough depending on the fixed caps. Let \(g(k)\) be the normalized Fourier coefficients of the \textbf{untranslated} triangle; translating it adds only unit complex phases to these coefficients. The \(g(k)\) are nonnegative, sum to one, and satisfy

\[
 g(0)=\alpha=h/N,\qquad
 g(k)\ll1/(\alpha k^2)
\]

for nonzero centered frequencies. For \(S(r)=\sum_{w\in A}e^{2\pi i r(w/x)/N}\), emptiness and Cauchy--Schwarz give

\[
 \alpha^2|A|^2\le\sum_{k\ne0}g(k)|S(kd)|^2.
 \tag{S.C.6.1}
\]

The total nonunit-frequency weight is \(O(1/(\alpha p^2))\), which is \(o(\alpha^2)\), since \(\alpha\gg tp^{-.001-o(1)}\). For every unit \(k\), a positive Fejér majorant of the denominator range \(1\le d\le X\), combined with Lemma 5.1, gives

\[
 \sum_{1\le d\le X}|S(kd)|^2
 \ll X|A|\,(Xp^{-.01}).
 \tag{S.C.6.2}
\]

To verify (S.C.6.2), split distances from each support point of the dilated physical support into intervals of width \(\asymp X\). Each contains at most \(Xp^{-.01}\) points. The Fejér kernel in the \(j\)-th distance interval is \(O(X/(1+j^2))\), and these weights are summable. The support is in a unit chart because \(k\) and the chosen label are units.

Sum (S.C.6.1) over the group's denominators, use (S.C.6.2), and multiply by at most \(2t\) partners per denominator. Since \(|A|=Xp^{o(1)}\), the partner count is

\[
 \ll Xp^{-.01+.002+o(1)}/t.
\]

Relative to \(P\ge Xp^{-.001}\), this is a factor \(p^{-.007+o(1)}/t\). Thus the largest-height bound is uniform. It holds for every fixed \(\gamma<1\), since the initial padding in Section 2 only needs \(dv\le\gamma^2N<N\), and the separate stock cap supplies its fixed budget margin.

\subsubsection*{\texorpdfstring{7. Both coordinates near \(s\): one or two denominator charts}{7. Both coordinates near s: one or two denominator charts}}

Put \(b=4a\) and \(g=40a\). Fix a label, and restrict to the full band (S.C.1.2). Thus both coordinates lie in \([s p^{-b},s p^b]\).

\subsubsection*{\texorpdfstring{At most \(p^{2b}\) partners per denominator}{At most p\^{}\{2b\} partners per denominator}}

For a fixed denominator, use (S.C.2.1) across this whole band. If it has at least \(p^{2b}\) partners, then

\[
 F\ll s^2p^{2b},\qquad
 w=U/X\gg s p^b/\log^4(2N).
\]

The seed satisfies \(F/U=o(1)\), \(w\ge s p^{b/2}\),

\[
 F/w^2\le p^{o(1)},\qquad
 F^2/w\ll s^3p^{3b+o(1)}\ll Np^{-.9},
\]

because \(s\le p^{1+o(1)}\) and \(N=p^2s^2\). The targeted reset excludes this interval. Thus there are fewer than \(p^{2b}=p^{8a}\) partners per denominator.

\subsubsection*{Choosing well-separated denominators}

Suppose the denominator set has more than \(s p^{-g/2}=s p^{-20a}\) members. Choose three denominators \(b_0,b_1,b_2\) with all pairwise gcds at most \(p^g\). This is possible because, for any fixed chosen denominator, those sharing a divisor larger than \(p^g\) number at most

\[
 \tau(b_j)s p^{b-g}=s p^{-36a+o(1)}.
\]

Choose one partner numerator \(a_j\) at each denominator. Put

\[
 D_i=\operatorname{lcm}(b_0,b_i),\quad i=1,2.
\]

Then

\[
 s^2p^{-2b-g}\le D_i\le s^2p^{2b},
 \qquad \operatorname{ht}(D_1/D_2)\ge s p^{-b-2g}.
 \tag{S.C.7.1}
\]

The second inequality follows by writing \(D_i=b_0u_i\), where \(u_i\ge s p^{-b-g}\) and \((u_1,u_2)\le p^g\).

\subsubsection*{The represented chart}

In chart \(D_i/x\), the three labels have heights \(D_i,D_ia_0/b_0,D_ia_i/b_i\). Their residues modulo \(D_i\) generate, and fewer than \(b_0\), respectively \(b_i\), steps from the two partners meet any residue. Their combined cost is at most \(D_i(a_0+a_i)\). Pay the three lower interval endpoints, then pad with the label using at most \(J/10\) further coefficient steps. All budgets fit because \(b_j,a_j\ll s p^b=o(J)\), and the lower endpoints are smaller still.

This constructs

\[
 F_i\ll D_i s p^b,\quad
 U_i\asymp D_iJ,\quad U_i-F_i\gg U_i,
\tag{S.C.7.2}
\]

with the original physical reserve intact. The offset divided by \(D_i\) is at most \(O(p^{2\eta+2b})=o(s p^{-b})\). Every physical height is actual: its bound \(O(s^2p^{4b+\eta})\) is \(o(N)\). The initial interval lies below \(N\); if it reaches \(N\) it is already a witness. Otherwise \(U_i<N\).

\subsubsection*{\texorpdfstring{When \(\delta\le.9\), one chart is impossible}{When delta at most 0.9, one chart is impossible}}

Here \(w_i=U_i/X=D_i p^{o(1)}\). From (S.C.7.1)--(S.C.7.2),

\[
 w_i\ge s p^{\delta-2b-g-o(1)}\ge s p^{.019-o(1)},
\]

and

\[
 F_i/w_i^2\ll s^{-1}p^{3b+g+o(1)}=o(1),
\]

while

\[
 F_i^2/w_i\ll s^4p^{4b+o(1)}
 =Np^{2\delta-2+4b+o(1)}\le Np^{-.19}.
\]

Also \(F_i/U_i=o(1)\). The targeted reset excludes this single chart. Thus the assumed number of denominators is impossible in this range.

\subsubsection*{\texorpdfstring{When \(\delta>.9\), two congruences count the denominators}{When delta exceeds 0.9, two congruences count the denominators}}

Take any further partner of reduced ratio \(a'/b'\), and select one physical type from its block of weight \(w'\le p^\eta\). Use that physical type's reserve in both charts (S.C.7.2), using the same \(w'\). The exterior Farey test is legal since \(U_i/q\gg D_i/s\) grows as a power of \(p\). It gives

\[
 r_iD_iw'a'-b'z_i=k_iN,\qquad i=1,2,
\]

with

\[
 r_i\ll N/(D_iJ)\le p^{1-\delta+2b+g+o(1)},
 \quad |z_i|\ll D_i s p^b,
 \quad |k_i|\le p^{4b+o(1)}.
\tag{S.C.7.3}
\]

For the last bound, the first term of the identity is at most \(Xp^{o(1)}p^\eta s p^b=o(N)\). The other term is at most \(s^4p^{4b}\), whose ratio to \(N\) is \(p^{2\delta-2+4b}\le p^{4b+o(1)}\). At \(\delta>.9\), \(D_i s p^b\gg N/H\), so the displayed remainder bound includes the full exterior-test maximum.

If \(k_i=0\), coprimality gives \(b'\mid r_iD_iw'\). Counting \(r_i\), the possible integer \(w'\), and the divisors yields at most

\[
 p^{1-\delta+2b+g+\eta+o(1)}
\]

possible denominators. This is a power below \(s p^{-g/2}\).

If both \(k_i\ne0\), eliminate \(w'a'\) modulo \(b'\):

\[
 b'\mid k_2r_1D_1-k_1r_2D_2.
\]

If the integer on the right vanished, the height of \(D_1/D_2\) would be at most \(p^{1-\delta+6b+g+o(1)}\), whereas (S.C.7.1) gives at least \(p^{\delta-b-2g}\). The exponents differ by \(2\delta-1-7b-3g>0\) for \(\delta>.9\), so the integer is nonzero.

The total number of parameter tuples in (S.C.7.3) is at most

\[
 p^{2-2\delta+12b+2g+o(1)}.
\]

Each gives only \(p^{o(1)}\) divisors, since its nonzero integer has polynomial size. This too is a power below \(s p^{-g/2}\): the exponent gap is \(3\delta-2-12b-(5/2)g>.69\) for the chosen constants. The three initially selected denominators cost only a constant.

Both cases contradict the assumed number of denominators. Hence in all \(\delta\)-ranges there are at most \(s p^{-20a}\) denominators. Multiplying by \(p^{8a}\) partners per denominator proves the claimed \(s p^{-12a+o(1)}\) bound.

\subsubsection*{8. Partition by numerator and denominator size}

The following partition is exhaustive, allowing dyadic endpoint factors of two by the displayed slack in the near-\(s\) band:

\begin{itemize}
\tightlist
\item
  \(P\ge Xp^{-.001}\) --- Every \(d\le v\) --- Section 6, translated-window Fejér count --- Every \(.02\le\delta\le1+o(1)\)
\item
  \(\sqrt Xp^{4a}\le P<Xp^{-.001}\) --- Every \(d\le v\) --- Section 4, lattice count --- Every \(\delta\)
\item
  \(s p^a\le P<\sqrt Xp^{4a}\) --- Every \(d\le v\) --- Section 3, interval impossible --- Every \(\delta\)
\item
  \(P<s p^a\) --- \(d\ge s p^{-3a}\) --- Section 7, near-\(s\) count --- One chart for \(\delta\le.9\), two charts for \(\delta>.9\)
\item
  \(s^{1/2}p^\zeta\le P<s p^a\) --- \(d<s p^{-3a}\) --- The denominator lemma and reset below --- Every \(\delta\)
\item
  \(p^{\tau/2}\le P\le s^{1/2}p^{2\zeta}\) --- Every \(d\le v\) --- Part D, Section 2 --- Every \(\delta\), \(\tau\ll.02\), \(\zeta\ll\tau\)
\item
  \(P<p^{\tau/2}\) --- Every \(d\le v\) --- The retained-block construction merges all label ratios through \(p^\tau\) --- Exact merge input
\end{itemize}

The two ranges meeting at the short-height threshold overlap because \(\zeta<2\zeta\). For the near-\(s\) range, the dyadic factor two is absorbed by the wider interval (S.C.1.2). Thus the first six ranges cover \textbf{every physical positive ratio of height at least \(p^{\tau/2}\)}, without requiring any assumption on where its numerator or denominator falls after a change of physical representative. Here take \(0<\zeta\ll\min(a,\tau)\).

\subsubsection*{Uniform denominator lemma for the unbalanced range}

For a physical label, fix a dyadic box with \(Q\le s p^{-3a}\) and \(P\le s p^a\). All reduced denominators divide one integer of size \(O(N/J)=Xp^{o(1)}\), and hence there are \(p^{o(1)}\) possible denominators.

We give the packet argument. For an arbitrary prefix put \(D=\operatorname{lcm}d_i\) and \(W=1+\sum_i v_i/d_i\), with \(D=W=1\) for the empty prefix. Suppose \(DJW\) first reaches \(2N\) after adding partner \(r\). A one-partner prefix has \(DJW=J(d_1+v_1)=o(N)\), so \(r\ge2\). Write \(D_-,W_-\) for the preceding prefix. Dyadic comparability gives

\[
 D_-JW_-<2N,\quad D\le QD_-,\quad
 W_-\ge\frac{(r-1)P}{2Q}.
\]

In chart \(D/x\), the proposed heights are \(D\) and \(Dv_i/d_i\). Every height is its actual positive representative. Indeed

\[
 D\ll NQ/J=o(N),\quad
 Dv_i/d_i\le2D_-P\ll\frac{NQ}{J(r-1)}=o(N).
\]

All factors of \(D\) are units. The partner heights generate the residue group modulo \(D\), because at each prime dividing \(D\) a denominator with maximal valuation supplies a height prime to that prime. Meet \(N\bmod D\) with \(0\le h_i<d_i\) copies of each partner, reducing the coefficients in any integer representation. The resulting total \(T_0\) satisfies

\[
 0\le T_0\le DrP
 \ll \frac{NQ^2}{J}\frac r{r-1}=o(N).
\]

After reserving those \(h_i\) copies, there are at least \(\lfloor(J-d_i)/d_i\rfloor\) disjoint packets of \(d_i\) copies of type \(i\). After division by \(D\), each packet has weight \(v_i\). The label contributes \(J\) copies of divided weight one, initially filling \([0,J]\). Append the packets: their weights \(v_i\le P=o(J)\) never exceed the current interval length plus one. At most \(2d_i=o(J)\) copies per partner are lost to the initial residue representation and packet rounding. Therefore the full-weight interval endpoint is at least

\[
 (1-o(1))DJW>N.
\]

It fills the integer target \((N-T_0)/D\); adjoining the reserved representation gives the actual total \(N\). This contradicts freeness and excludes the first crossing. At the end, \(D\le DW<2N/J\), proving the denominator claim. This is an alternative witness argument on the original positions; it does not consume positions used by any later interval construction.

The uniform checks are

\[
 Q^2/J\ll (s/p)p^{-6a+o(1)}\le p^{-6a+o(1)},
 \qquad P/J\le p^{-1+a+o(1)}.
\]

With this denominator count, the one-denominator interval (S.C.2.1), now for physical types, also yields for any fixed \(\gamma_0>0\)

\[
 t_dP<s p^{\gamma_0}
\]

for large \(p\). Otherwise \(w\gg s p^{\gamma_0-o(1)}\), \(F/w^2\ll p^{-2a-2\gamma_0+o(1)}\), and \(F^2/w\ll s^3p^{-4a-\gamma_0+o(1)}\ll Np^{-c}\), contradicting the targeted reset. Thus the box has at most \(s p^{\gamma_0+o(1)}/P\) partners. Taking \(\gamma_0=\zeta\) gives a factor \(p^{-\zeta+o(1)}\) relative to \(P\) as soon as \(P\ge s^{1/2}p^\zeta\). This avoids a gap between the short physical range and the present estimates.

\subsubsection*{Passing from residues to component labels}

Combine the first six ranges of the table with Part D's physical-short theorem. For physical signed lists capped at \(\min(4m_x/5,2X/3)\), there are \(O(Np^{-c_*})\) same-sign coincident pairs whose reduced ratio has height at least \(p^{\tau/2}\), for some fixed \(c_*>0\).

For the retained blocks suppose no two labels have a positive ratio of height at most \(p^\tau\). Fix one physical representative \(x_i=w_i z_i\) per block, with \(1\le w_i\le p^\eta\). For label-ratio heights

\[
 p^\tau<h\le s p^{\tau/2},
\]

the corresponding reduced physical ratio has height \(h'\) satisfying

\[
 h/p^\eta\le h'\le hp^\eta.
\]

Thus \(h'>p^{\tau/2}\) when \(\eta<\tau/2\), and \(h'\le s p^{\tau/2+\eta}=o(J)\). The physical pair supplies \(\gg J/h'\) same-sign collisions in the physical lists, whereas its label pair supplies at most \(O(X/h)\). Removing nonunit multiples affects this lower bound only by a constant factor, since the coordinate bounds are units and the multiple interval has length tending to infinity. The loss in transferring the count is therefore at most

\[
 O\bigl((X/J)(h'/h)\bigr)\le p^{\eta+o(1)}.
\]

Different label pairs correspond to different physical pairs, because blocks are disjoint and representatives were fixed once. Fractions in this low range are unique by cross multiplication below \(N\). The whole interval of low-to-intermediate label heights consequently has \(O(Np^{-c_*+\eta+o(1)})\) collisions, irrespective of which row of the physical table contains \(h'\).

For all label heights \(h\ge s p^{\tau/2}\), apply Sections 3, 4 and 6 directly to the blocks with parameter \(a=\tau/2\). These are high-label estimates independent of sufficiently small \(\eta\), and they need no physical transfer. Choose \(\eta\ll\min(c_*,\tau)\). Together with the exact merge exclusion below \(p^\tau\), this proves a power-saving same-sign collision bound for \textbf{all} retained-label heights. The parameter \(a\) may be run once as \(a=\tau\) for the physical table, and again as \(a=\tau/2\) for this direct high-label application.

\subsection*{Part D. Block completion and the forcing theorem}\label{sem:partD}

\subsubsection*{Forcing theorem and its inputs}

Let \(p<q<p^3+p\) be primes, with \(q\ge p^{1.04}\), and let \(p\) be sufficiently large. Put \[
 N=pq,\qquad  X=\sqrt N,\qquad  s=X/p=\sqrt{q/p},\qquad  L=\log(2N).
\] Then \(I_1(N)=N\).

The lower bound comes from \(N-1\) copies of a generator, so suppose for contradiction that a free sequence of length \(N\) exists.

The following estimates apply to that sequence.

\textbf{Stock and local-height input.} With \(J=\lfloor X/L^4\rfloor\), the family \(A\) of unit types of stock at least \(J\) carries \(N-o(N)\) positions and satisfies \(|A|=Xp^{o(1)}\), including the lower subpower bound. For every fixed \(\nu>0\), capping stocks at \(Xp^\nu\) loses \(o(N)\) positions. In every unit chart, \[
 \#\{x\in A:[ux]_N\le V\}
 \ll1+\sqrt{N/J}+V/J+V^2/N,\qquad  V\le N/2.          \tag{S.D.1}
\] These are the uniform results in Part A and the local-height estimate in Part E. Reserve \(H=\lfloor J/L\rfloor\) occurrences of each type.

\textbf{Interval-reset input.} The proved reset in Part B says that a represented interval \([F,U]\), disjoint from the reserve, with \(F\le U/100\) and \(U\ge qp^\theta\), gives at least \((U/X)p^{-o(1)}\) distinct physical heights at most \(F\) in one unit chart. Its targeted exclusion applies when, for \(w=U/X\), \[
 F^2/w\le Np^{-\gamma},\qquad  F/w^2\le p^{o(1)}.     \tag{S.D.2}
\] All \(\theta,\gamma\) here are fixed and positive. Part B, Section 3 proves that ratios at one label whose two coordinates are at most \(s p^{-\xi}\) have denominators dividing one integer at most \(sp^{o(1)}\), for every fixed \(\xi>0\).

\textbf{Positive-ratio input.} Part C, Sections 2--8, supplies power-saving same-sign collision bounds for physical ratios outside the short and unbalanced ranges treated in Sections 2--3 below. Physical lists have caps \(\min(.8m_x,\gamma X)\), for fixed \(\gamma<1\). Its near-\(s\) bound covers both coordinates in \([sp^{-4a},sp^{4a}]\); its other estimates cover all heights at least \(sp^a\). It also supplies the following block version: for fixed \(0<a\le10^{-5}\), sufficiently small \(\eta>0\), primitive blocks of physical weight sum at most \(p^\eta\), represented intervals \([f_i,M_i]\) with \(f_i=O(p^{2\eta})\), and intact physical reserve, ratios of label height at least \(sp^a\) contribute \(O(Np^{-c(a)})\) same-sign coincident pairs to lists with coefficient caps \(\min(\beta M_i,\gamma X)\), where \(\beta,\gamma<1\) are fixed. The saving is independent of sufficiently small \(\eta\). This input concerns the remaining coordinate ranges; the short-coordinate part is proved here. We run the near-\(s\) physical estimate with \(a=\tau\), and the direct large-coordinate block estimate with \(a=\tau/2\).

\textbf{Two-stock input.} For \(T^2>N\) and \(2T<q\), a free virtual pair consisting of \(T\) copies of each of two distinct unit labels has either a reduced positive full ratio of height \(<N/T\), with unit coordinates, or a reduced positive quotient ratio modulo \(q\) of height \(<q/T\). This is the project's exact two-stock lemma.

Choose a fixed \(0<\tau<10^{-6}\) sufficiently small for the positive-ratio input, and then \(0<\zeta<\tau/10^4\). After the collision savings below have been obtained, choose \(\eta>0\) smaller than every one of those savings divided by 1000, and smaller than \(\zeta/1000\). The stock-cap parameter \(\nu>0\) is chosen last, with \(\nu<\eta/100\) and the additional displayed mass inequalities below. All estimates are uniform in the allowed primes for these fixed parameters.

Write \(s=p^\delta\). Then \[
 .02\le\delta\le1+o(1),\qquad  X=p^{1+\delta},\qquad  N=p^{2+2\delta}.
\] The harmless \(o(1)\) above 1 is \(O(1/(p^2\log p))\) and can be absorbed in every fixed power margin.

\subsubsection*{1. Intervals and a pair count}

A block is a disjoint family of physical types with a unit label \(z\), distinct primitive positive weights \(w_x\), and identities \(x=w_xz\pmod N\). All coefficients represented below are ordinary positive sums in the chart \(z^{-1}\), with the reserve intact.

If a block has \(k\) distinct weights of maximum \(V=o(J)\), its subset sums include an interval whose two losses from the endpoints of \([0,\text{total available weight}]\) are \[
 O(V^2/k+V).                                         \tag{S.D.3}
\] For completeness, the weights modulo \(V\), including zero, generate the cyclic group. Kneser gives all residues in \(t=O(V/k+1)\) summands. Representatives cost at most \(tV\); copies of the largest weight supply a seed \([tV,m_VV]\). Append every other weight beyond \(t\) copies per type. The resulting interval ends at least at total weight minus \(t\sum_{w\ne V}w\). The reflected seed obtained by taking complements begins at total weight minus \(m_VV\). These two intervals overlap because \(t\sum w=O(V^2)=o(m_VV)\). Their union proves (S.D.3). The singleton case is immediate.

We use the following pair count. Let disjoint blocks have distinct labels, maximum physical weight at most \(V_0\), interval starts at most \(F_0\), and endpoints at least \(T_0\). Choose integer \(T\le T_0\) with \(T^2>N\), \(2T<q\), and put \[
 D=N/T,\quad  D_0=N/T_0,\quad  R=q/T,\quad 
 R_0=1+qp^\theta/T_0,\quad 
 E_0=1+(D_0DV_0+D^2F_0)/N+D/H.
\] Suppose \(D=o(T_0)\), \(F_0=o(T_0)\), \(DV_0<N\), and \(D^2+DF_0=o(N)\). At a fixed label the number of full positive partners of height at most \(D\) is \[
 p^{o(1)}\{R_0^2+D_0D^2/N+E_0(V_0D_0)^{3/4}\}.       \tag{S.D.4}
\]

Here is the counting argument, to record its uniformity. In scales \(d\asymp Q,v\asymp P_1\), group denominators with \(t\) through \(2t-1\) partners. The scaled intervals represent a new interval with \[
 F\ll QP_1+(Q+P_1)F_0,\qquad  U\gg T_0(Q+tP_1),\qquad  U-F\gg U.
\] The initial coprime pair fills residues modulo \(d\); further partner intervals append because their initial shifts are negligible relative to the existing width. All physical heights are actual, and the displayed start lies below \(N\). Groups with \(Q+tP_1\ll R_0\) cost \(O(R_0^2)\). In the other groups \(U\ge qp^\theta\), so the elementary exterior Farey test has all denominators below \(p\).

Fix a reference fraction \(a_0/b_0\) and a physical weight \(w_0\le V_0\) in its block. For each different denominator the reference reserve is disjoint from that interval. The exterior test gives \[
 s_0 d a_0w_0\equiv kN\pmod{b_0},\quad 
 s_0\ll D_0/(Q+tP_1),\quad 
 |k|\ll E_0+Q^2P_1/N.
\] The case \(d=b_0\) is included by \(s_0=1,k=0\). Since \((b_0,N)=1\), the gcd \((s_0a_0w_0,b_0)\) divides soluble \(k\). Summing residue classes, using \((a_0,b_0)=1\), \(\sum_{s_0\le S}(s_0,b_0)\le S\tau(b_0)\), and the trivial count \(tQ\), gives \[
 p^{o(1)}\{D_0Q^2/N+E_0\min(tQ,V_0tD_0/Q,V_0D_0/P_1)\}.
\] Because \(t\ll P_1\), the minimum is \(O((V_0D_0)^{3/4})\). Summing boxes and groups proves (S.D.4). No cubic-comparability barrier was used.

Mark a pair of blocks exceptional if its virtual pair of \(T\) copies has a witness with one coefficient below the corresponding interval start, or if it has a full positive ratio of height at most \(D\). A virtual witness whose coefficients meet both starts transfers to the physical blocks: every selected positive scaled summand is below \(N\). Thus every nonexceptional pair has a positive quotient ratio of height at most \(R\).

When \(F_0<p\), orient a small-coefficient witness as \(kx=-\ell y\), where \(\ell<F_0\), \(k\le T\). The coefficient \(\ell\) is a unit, hence so is \(k\). In chart \(-\ell/x\), all physical types of the target block have heights at most \(TV_0\), so (S.D.1) counts them. If \(TF_0<q\), at most two target labels in one projected class can be bad-virtual neighbours of a fixed label: for either orientation, the two cross-products of candidate fractions lie below \(q\), forcing rational equality. Full positive ratios add at most \(1+2D^2/q\) targets in one class, by the lattice area count. Thus the combined per-class exception bound is \[
 3+2D^2/q.                                             \tag{S.D.5}
\]

Finally, positive rational coordinates of height at most \(R\), each having a ratio of height at most \(R\) to one coordinate of maximal height, number at most \(Rp^{o(1)}\). Fix the gcds of their numerators and denominators with those of the maximal fraction; the quotient-height condition leaves at most \(R\) choices for each pair of gcds. In all uses \(R^3<q\), so a proposed short quotient modulo \(q\) agrees rationally after cross multiplication.

\subsubsection*{2. Counting positive ratios in dyadic height ranges}

For every dyadic physical ratio height \(P=p^\sigma\), \[
 p^{\tau/2}\le P\le s^{1/2}p^{2\zeta},
\] the total number of positive reduced ratios among the physical types is \[
 O(XPp^{-\zeta}).                                      \tag{S.D.6}
\]

Apply the short-neighbourhood denominator theorem with a fixed \(\xi=.002\). It covers these coordinates since \(\delta\ge.02\). The incident degree in the height band is at most \(Pp^{o(1)}\), in either orientation. If (S.D.6) fails, orient each edge with its larger coordinate as numerator. While half the assumed edges remain, some label has at least \(Pp^{-\zeta-o(1)}\) outgoing partners, and at least \(Pp^{-2\zeta}\) share one denominator. Select this label and those partners and remove their physical types. Before half the original edges disappear, at least \(Xp^{-\zeta-o(1)}\) types have been selected.

Each selected group has primitive weights consisting of the corresponding denominator and the numerators of the partners in \([P/2,P]\). Pool equal labels. The weights are still distinct and at most \(P\), so the pooled blocks have distinct labels and number \[
 m\ge p^{1+\delta-\sigma-2\zeta}.
\] Each has at least \(Pp^{-2\zeta}\) weights in \([P/2,P]\). Formula (S.D.3), with stocks at least \(J-H\), gives \[
 F_0\le p^{\sigma+3\zeta},\qquad  T_0\ge Xp^{2\sigma-3\zeta},\qquad  V_0=P.
\] If \(\sigma>\delta/2+2\zeta\), the reset itself gives a contradiction: \(w=T_0/X\ge sp^\zeta\) while \(F_0/w\le p^{-\sigma+6\zeta}\), so there cannot be \(wp^{-o(1)}\) distinct heights at most \(F_0\). Thus the calculation may also be used to stop any slightly larger dyadic endpoint at this boundary.

Choose \(T=\lfloor Xp^\rho\rfloor\), where \[
 \rho=1.02\sigma\quad(\sigma\le.37\delta),\qquad 
 \rho=.4\sigma\quad(\sigma>.37\delta).
\] All hypotheses of (S.D.4) hold, as do \(TF_0<q\) and \(R^3<q\). With \(\theta=\zeta\), its three exponents are, up to \(O(\zeta)+o(1)\), \[
 2\delta-4\sigma,\qquad 
 1+\delta-2\sigma-2\rho,\qquad 
 \tfrac34(1+\delta-\sigma)+(\sigma-2\rho)_+.
\] Each is strictly below \(1+\delta-\sigma\), with a uniform power margin. Bad virtual witnesses have outgoing degree at most \[
 p^{\max((1+\delta)/2,2(\rho+\sigma))+5\zeta+o(1)}.
\] Indeed (S.D.1) counts target physical types at height \(TP\), each target block supplies at least \(Pp^{-2\zeta}\) such types, and there are at most \(F_0\) small coefficients. The required comparison is \(2\rho+3\sigma<1+\delta\); it holds because the left side is at most \(1.8648\delta\) in the first range and \(1.9\delta+O(\zeta)\) in the second. Thus the exceptional graph has power-saving edge density.

Delete vertices of unusually large exceptional degree, losing \(o(m)\) vertices. Choose a label and delete its exceptional neighbours, then choose a maximal-height projected fraction and delete the exceptional neighbours of a representative. At least \(m-o(m)\) blocks remain, in at most \(Rp^{o(1)}\) fraction classes.

In the first range each class has at most \(p\) labels, so the total is at most \(pR p^{o(1)}=p^{1+\delta-1.02\sigma+o(1)}<m\), a contradiction.

In the second range discard classes of size below \(p^{1-\sigma+\rho-10\zeta}\), losing \(o(m)\). This size exceeds (S.D.5), because \(3\rho-\sigma=.2\sigma\). Every two surviving fraction classes therefore have a nonexceptional cross-pair, so all their rational coordinates are pairwise compatible. Put labels in CRT rows \(z/f_z\bmod p\). Coordinates are below \(R<p\). In one row, a compatible pair has its rational ratio at the full modulus.

Such a ratio cannot have height \(h\ge(s/P^2)p^{10\zeta}\). Combining the block intervals gives \[
 F\ll R^2+RF_0,\qquad  w=U/X\ge sp^{7\zeta}.
\] It satisfies the targeted exclusion (S.D.2), since \[
 F/w^2\ll p^{-2\rho-14\zeta}+p^{\sigma-\delta-\rho-11\zeta},
\] and \[
 F^2/w\ll p^{\max(3\delta-4\rho-7\zeta,
                      \delta-2\rho+2\sigma-\zeta)+o(1)}
           \le Np^{-1+o(1)}.
\] Fixing one label in each row now bounds the total number of labels by \[
 O(p+p^{1+2\delta-4\sigma+20\zeta}),
\] which is below \(m\), since \(\sigma>.37\delta\). This contradiction proves (S.D.6).

\subsubsection*{3. Unbalanced physical ratios}

Fix a dyadic box with larger coordinate \(P\) and smaller coordinate \(Q\), where \[
 Q\le sp^{-3\tau},\qquad  P\le sp^\tau.
\] At one label the denominators of the positive reduced ratios in the box divide one integer of size \(Xp^{o(1)}\). To prove this, write \(D=\operatorname{lcm}d_i\), \(W=1+\sum v_i/d_i\), and use a fixed fraction \(J_0\asymp J\) of each stock, leaving the reserve untouched. Suppose \(DJ_0W\) first reaches \(2N\) at entry \(r\ge2\). With previous variables \(D_-,W_-\), \[
 D\le QD_-,\quad  D_-J_0W_-<2N,\quad 
 W_-\ge(r-1)P/(2Q).
\] In chart \(D/x\), the heights \(D,Dv_i/d_i\) are actual because \(Q/J_0=o(1)\) and \(P/J_0=o(1)\). The partner heights generate modulo \(D\); choose \(0\le h_i<d_i\) representing \(N\bmod D\). Their total is at most \(DrP=O(NQ^2/J_0)=o(N)\), since \[
 Q^2/J_0\ll(s/p)p^{-6\tau}L^4=o(1).
\] The remaining packets of \(d_i\) copies have divided weights \(v_i\le P=o(J_0)\), while the label gives divided weight one. They fill the integer target \((N-\sum h_iDv_i/d_i)/D\), because their endpoint is at least \((1-o(1))DJ_0W>N\) before division by \(D\). This is a witness, a contradiction. Hence \(D=O(N/J_0)=Xp^{o(1)}\), giving \(p^{o(1)}\) possible denominators.

For a fixed denominator with \(t\) numerators, the multiplicities of the label and its partner give an interval \[
 F\ll dP,\qquad  U\gg JtP,\qquad  w=U/X\gg tPp^{-o(1)}.
\] If \(tP\ge sp^\zeta\), then \(U\ge qp^{\zeta/2}\). Moreover \[
 F/w^2\ll p^{-2\tau-2\zeta+o(1)},\qquad 
 F^2/w\ll s^3p^{-5\tau+o(1)}\le Np^{-1+o(1)}.
\] The targeted exclusion is a contradiction. Therefore the number of partners at this label is at most \((s/P)p^{\zeta+o(1)}\). For \(P\ge s^{1/2}p^\zeta\), this is \(Pp^{-\zeta+o(1)}\). Multiplying by \(|A|\le Xp^{o(1)}\) and \(O(X/P)\) collisions per ratio proves a power-saving collision bound. This range overlaps Section 2; there is no gap at \(s^{1/2}\).

Combining Sections 2--3 with the positive-ratio input gives, for some fixed \(c_*>0\), an \(O(Np^{-c_*})\) same-sign collision bound for physical lists at all reduced heights at least \(p^{\tau/2}\), with caps \(\min(.8m_x,\gamma X)\) for any fixed \(\gamma<1\). The coverage is exhaustive: Section 2 reaches \(s^{1/2}p^{2\zeta}\); Section 3 begins at \(s^{1/2}p^\zeta\) whenever the smaller coordinate is at most \(sp^{-3\tau}\); every other pair below \(sp^\tau\) lies in the near-\(s\) box \([sp^{-4\tau},sp^{4\tau}]^2\); and larger heights are covered directly by the positive-ratio input.

\subsubsection*{4. Intermediate blocks have negligible mass}

Fix \(b=1/1000\) and any fixed \(0<a<b\). Every disjoint family of primitive blocks with distinct labels and \[
 p^a\le W_i=\sum_xw_x\le p^b
\] carries \(o(N)\) original positions. No separation of its labels is assumed.

Cap stocks at \(Xp^\nu\), with \(\nu<a/100\), and use the intervals from (S.D.3), retaining the reserve. Divide into dyadic endpoint bands \(T\le M_i<2T\), with \(T=Xp^r\). Uniformly in a nonempty band, \[
 a/2\le r\le b+\nu<.02\le\delta,\quad 
 V_0\le p^{r+o(1)},\quad  F_0\le p^{2r+o(1)},\quad 
 \mu_i\le Xp^{\nu+r/2+o(1)}.                        \tag{S.D.7}
\] The last bound follows from \(k_i(k_i+1)/2\le W_i\). All hypotheses of (S.D.4) hold with \(T_0=T\). Here \(E_0=p^{o(1)}\). Taking \(\theta=a/100\), multiplying (S.D.4) by the maximum mass in (S.D.7), and dividing by \(N\), gives three terms with exponents \[
 \delta-1-\tfrac32r+2\theta+\nu,\qquad 
 -\tfrac52r+\nu,\qquad 
 -\tfrac14(1+\delta)+\tfrac12r+\nu.
\] All have fixed negative margins. For a bad virtual witness with a fixed label and fixed small coefficient, every physical type of each target block has actual height at most \(TV_0\), and different target blocks have disjoint physical types. Apply (S.D.1) to count all these types and multiply by the per-type cap \(Xp^\nu\); one does not multiply this count by a whole-block mass. Summing the at most \(p^{2r+o(1)}\) small coefficients gives outgoing capped mass divided by \(N\) bounded by \[
 p^{\nu+2r-(1+\delta)/2+o(1)}+
 p^{\nu+4r-(1+\delta)+o(1)}+
 p^{\nu+6r-(1+\delta)+o(1)}.
\] These also have fixed negative margins. Thus every vertex has outgoing exceptional mass at most \(Np^{-c}\), for some fixed \(c>0\).

If \(B_i\) is the full exceptional-neighbour mass, weighted double counting gives \(\sum_i\mu_iB_i\le2Np^{-c}\sum_i\mu_i\). Delete vertices with \(B_i>Np^{-c/2}\), losing \(o(N)\) mass. Two successive label removals cost \(o(N)\) more and put the survivors in at most \(Rp^{o(1)}\) rational classes. Each has at most \(p\) full labels. The remaining mass is at most \[
 pR p^{o(1)}\max_i\mu_i\le Np^{-r/2+\nu+o(1)}=o(N).
\] Sum the logarithmically many bands and restore the \(o(N)\) capping loss. This proves the assertion.

\subsubsection*{5. Low-threshold partition and its signed lists}

Begin with singleton blocks at the physical types of \(A\). When two active labels satisfy \(dy=vx\pmod N\) in reduced positive unit coordinates of height at most \(p^\tau\), merge them at label \(x/d\), scaling their weights by \(d,v\). The new weights remain primitive. Set the block aside as soon as its weight sum reaches \(p^\eta\). All its weights have sum at most \(2p^{\eta+\tau}<N\), so distinct physical types still have distinct actual positive weights.

Pool set-aside blocks of equal label. Their weights are distinct and at most \(2p^{\eta+\tau}\), and their total weight is between \(p^\eta\) and \(4p^{2(\eta+\tau)}\). Choose \(\eta\) so that \(2(\eta+\tau)<b\). Section 4, with \(a=\eta\), removes only \(o(N)\) positions in these blocks. The remaining active blocks carry \(N-o(N)\) positions, have distinct labels, weight sums below \(p^\eta\), and no positive full ratio of height at most \(p^\tau\).

Using original stocks, pad their intervals to \([f_i,M_i]\), with \[
 f_i=O(p^{2\eta}),\qquad  M_i\gg J,\qquad 
 \sum_iM_i\ge N-o(N).                              \tag{S.D.8}
\] The original mass of any subfamily is at most the sum of its endpoints plus a total \(o(N)\) error. Indeed weights are at least one, reserve losses sum to at most \(H|A|=o(N)\), and the endpoint deficits are at most \(O(p^{2\eta}|A|)=o(N)\).

For arbitrary fixed \(\beta,\gamma<1\), consider its two-sign lists at unit coefficient caps \(K_i\le\min(\beta M_i,\gamma X)\). Their same-sign collision count is \(O(Np^{-c_1})\), for some fixed \(c_1>0\) independent of sufficiently small \(\eta\). For label ratios of height \(h\le sp^{\tau/2}\), choose one physical type of each block. The resulting physical ratio has height \(h'\) between \(h/p^\eta\) and \(hp^\eta\), and hence above \(p^{\tau/2}\) because label heights at most \(p^\tau\) are absent. Also \(h'\le sp^\tau=o(J)\). The physical lists supply \(\gg J/h'\) coincident pairs, while the virtual pair contributes at most \(O(X/h)\). The transfer cost is at most \(O(p^\eta L^4)\), absorbed by \(c_*\). Physical pairs chosen from different label pairs are distinct. Larger label heights are covered directly by the block positive-ratio input, with \(a=\tau/2\).

For negative collisions assume \(\gamma<1/\sqrt2\). If the two reduced coefficients meet the represented starts, their product is below \(N/2\); the first two positive solutions give a unit chart because their first coordinates are below \(2\gamma X<q\). At most one can be divisible by \(p\). This gives a witness, so one coefficient is below \(O(p^{2\eta})\).

Put \(h_0=Xp^{-1/10}\). A negative label ratio of height at most \(h_0\) gives a negative physical ratio of height at most \(h_0p^\eta=o(J)\) between the two fixed physical types. The same positive-solution test gives a witness. Thus every remaining negative collision has height above \(h_0\). At a fixed label and fixed small coefficient, (S.D.1) at height \(Xp^\eta\) counts at most \(\sqrt Xp^{o(1)}\) target physical types. Each pair contributes at most \(O(X/h_0)=O(p^{1/10})\) coincidences. The total is \[
 O(X^{3/2}p^{2\eta+1/10+o(1)})=o(N).
\] There are no within-label collisions since \(2K_i<N\). Therefore, whenever \(\gamma<1/\sqrt2\), the combined two-sign lists have only \(o(N)\) coincident pairs.

\subsubsection*{6. Uniform truncation of heavy endpoints}

Fix \(C_0=6/5\). The retained blocks with \(M_i\ge C_0X\) carry \(o(N)\) original positions.

Put \(\chi=.005\) and \(T_*=\lfloor qp^{-\chi}\rfloor\). Use dyadic endpoint bands beginning at \(\lceil C_0X\rceil\), stopping at \(T_*\); put every block above \(T_*\) in one last band. In each band let \(T\) be its integer lower endpoint, and in the last use \(T=T_*\). Then \[
 C_0X\le T\le T_*,\quad  T\le M_i,\quad  T^2>N,\quad 2T<q.
\] There are \(O(\log N)\) bands. Set \(D=N/T\), \(R=q/T\). We have \[
 D=pR,\quad  R\le X/(C_0p)<p,\quad 
 R^3/q\le C_0^{-3}\sqrt{q/p^3}<1.                  \tag{S.D.9}
\]

The full positive exceptional edges number \(O(Np^{-c_1})\), because caps \(\lfloor D\rfloor\) satisfy \(D\le X/C_0\) and \(D/M_i\le C_0^{-2}\), and each edge contributes a same-sign collision. For a bad virtual witness, fixing the small coefficient puts a target physical type at height at most \(Tp^\eta\le qp^{\eta-\chi}<N/2\). Formula (S.D.1) bounds its outgoing degree by \[
 O\left(p^{2\eta}\left[1+\sqrt XL^2+
   (X/p)p^{\eta-\chi}L^4+(X/p)^2p^{2\eta-2\chi}\right]\right).
\] For \(\eta<\chi/32\), this is at most \(Xp^{-\chi}\) for large \(p\), since \(X\le p^2(1+o(1))\). The number of labels is at most \(XL^4\), so the full exceptional graph has at most \[
 O(Np^{-\kappa})                                   \tag{S.D.10}
\] edges, for a fixed \(\kappa>0\) independent of sufficiently small \(\eta\). Take \(\eta<\kappa/1000\).

Suppose one band has \(m\ge Xp^{-\kappa/10}\) labels. Delete vertices with exceptional degree above \(Xp^{-\kappa/2}\), losing \(o(m)\). Two label removals then assign short projected fractions and leave at least \(m-o(m)\) labels in \(Rp^{o(1)}\le(X/p)p^{o(1)}\) rational classes. Delete classes with fewer than \(p^{1-\kappa/4}\) labels, losing \(o(m)\). Let \(m'\ge m/2\) be the remaining number.

CRT rows \(z/f_z\bmod p\) contain at most one label of each rational class, and have at least \((m'^2/p-m')/2\) common-row pairs. Here \(m'/p\to\infty\), since \(X/p\ge p^{.02}\) and \(\kappa\) may be decreased below .01. A compatible pair in one row gives a full ratio of height at most \(R\), and hence at least \(p-1\) same-sign collisions at cap \(\lfloor D\rfloor\), by (S.D.9). The number of these pairs is \(O(Np^{-1-c_1})=o(m'^2/p)\), after decreasing \(\kappa\) if needed. There remain at least \(m'^2/(4p)\) incompatible common-row pairs.

Between incompatible rational classes every pair of full labels is exceptional: otherwise the short quotient ratio would imply compatibility by \(R^3<q\). Class sizes \(l_f,l_g\) contribute at most \(\min(l_f,l_g)\) common-row pairs but \(l_fl_g\) exceptional edges. Since each size is at least \(p^{1-\kappa/4}\), (S.D.10) is contradicted by \[
 E\ge p^{1-\kappa/4}m'^2/(4p)\gg Np^{-9\kappa/20}.
\] Therefore every band has fewer than \(Xp^{-\kappa/10}\) labels.

Each block has at most \(\sqrt{2p^\eta}\) physical types. Cap stocks at \(Xp^\nu\), choosing \(\nu+\eta/2<\kappa/20\). Its capped mass is at most \(\sqrt2 Xp^{\nu+\eta/2}\). Summing bands gives \(o(N)\) mass; restoring the \(o(N)\) stock-tail loss proves the heavy-endpoint assertion. In particular no individual-stock estimate such as \(p^{5/2+o(1)}\) was needed.

\subsubsection*{7. Final packing}

Remove the heavy-endpoint blocks. The remaining blocks have original mass \(N-o(N)\), because the removed original mass is \(o(N)\). Apply the subfamily mass-to-endpoint comparison following (S.D.8) to this remaining family: it gives \(\sum_iM_i\ge N-o(N)\), with \(M_i<C_0X\). No bound on the sum of the removed endpoints is needed. Take both signs of all unit multiples with coefficient at most \[
 K_i=\left\lfloor\min\{.9M_i,\,2X/3\}\right\rfloor.
\] Since \(C_0=6/5\), we have \(K_i\ge(5/9)M_i-1\). There are at most \(N/J=Xp^{o(1)}\) blocks; floors cost \(o(N)\), and nonunit indices cost at most \((1/p+1/q)\sum_iK_i=o(N)\). Thus the signed lists have at least \((10/9-o(1))N\) entries.

Section 5 gives \(o(N)\) coincident pairs because \(2/3<1/\sqrt2\). Passing to the union loses at most the number of unordered coincident pairs, so the union would contain more than \(N\) residues. This contradiction proves the forcing assertion, and hence \(I_1(pq)=pq\), throughout the stated fixed-power-gap range.

\subsection*{Part E. Auxiliary estimates}\label{sem:partE}

We collect the estimates used in Parts A--D.

Write \([x]_N\in\{1,\ldots,N\}\) for the least positive representative. A sequence is \textbf{free} if no common unit multiplication makes the positive representatives of a nonempty selection sum to \(N\). A physical type means a residue together with its original multiplicity, or \textbf{stock}. All choices in the proofs use actual positions.

\subsubsection*{A. Uniform short-height bound}

\textbf{Lemma A.1.} Let \(N\ge2\) be any integer, and let \(S\) be a free sequence in \(C_N\), of any length. Let \(J\ge1\) be an integer and \(A\) a set of distinct unit types, each of stock at least \(J\). In every unit chart, and for \(1\le V\le N/2\),

\[
 \#\{x\in A:[ux]_N\le V\}
 \ll 1+\sqrt{N/J}+V/J+V^2/N.
 \tag{S.E.A.1}
\]

The implicit constant is absolute. The estimate does not require a length-\(N\) sequence, a bound on the other types, or a relation between prime factors of \(N\).

\textbf{Proof.} Let \(b\) be the count on the left. The cases \(b\le1\) or \(J\le16\) are immediate, the latter from \(b\le V\). Otherwise divide the displayed positive heights by their ordinary gcd. This gcd is a unit modulo \(N\), because every displayed height is a unit. The division is therefore another legal unit chart, and its displayed positive integers are still the actual representatives. Write the resulting distinct primitive weights as

\[
 1\le w_1<\cdots<w_b=v\le V.
\]

Their residues modulo \(v\) are distinct, contain zero, and generate \(C_v\). Put \(k=\lceil2v/b\rceil\). Their \(k\)-fold sumset is the full group. Indeed, if its stabilizer had order \(d<v\), the weights would occupy \(t\ge2\) cosets, with \(dt\ge b\). Kneser's theorem would give at least

\[
 d\bigl(k(t-1)+1\bigr)>kdt/2\ge kb/2\ge v
\]

elements, a contradiction.

Represent each residue using at most \(k\) weights, omitting zero-residue terms, and pad with copies of the maximum weight \(v\). This represents every integer in

\[
 [kv,kv+v-1]
\]

using at most \(k+1\) copies of any type. To see the budget explicitly, a representative for residue \(r\) has positive weight between \(r\) and \(kv\); the difference from \(kv+r\) is filled by at most \(k\) copies of \(v\). Zero-residue steps in the residue representation need not use any copies of the maximum type.

If \(k+1>J/2\), then \(b\ll v/J\le V/J\), proving the bound. Assume henceforth that \(k+1\le J/2\), so at least \(J/2\) copies per type remain after the seed.

If \(kv\ge N\), then \(kv\le2v^2/b+v\). Since \(v\le N/2\), this gives \(b\le4v^2/N\le4V^2/N\).

Otherwise the seed starts below \(N\). If it reaches \(N\), it is already a witness. If it does not, append the remaining copies, each of weight at most \(v\), to this represented interval. Each append extends it consecutively, because its present width is at least \(v-1\). Freeness says that the final endpoint remains below \(N\). But its endpoint is at least

\[
 \frac J2\sum_{i=1}^b w_i
 \ge \frac J4 b(b+1),
\]

because the weights are distinct positive integers. Hence \(b\ll\sqrt{N/J}\). The three alternatives give (S.E.A.1). \(\square\)

\subsubsection*{B. The clipped-copy estimate}

\phantomsection\label{aux:capmain}\textbf{Lemma B.1.} Let \(N=pq\) with distinct primes \(p<q\), and let \(S\) be free of length \(N\). If \(m_x\) are the unit stocks, then uniformly for integers \(1\le J\le\sqrt N\),

\[
 \sum_{x\text{ unit}}\min(m_x,J)
 \ll (NJ)^{2/3}\log^{5/2}(2N).
 \tag{S.E.B.1}
\]

This proof has no restriction \(q\asymp p^3\), or indeed \(q<p^3+p\). The constants are absolute for sufficiently large \(N\).

\textbf{Proof from the established dense subset-sum theorem.} Put \(L=\log(2N)\). Fix an integer \(1\le h\le J\), and let

\[
 M=\left\lceil(N^2/h)^{1/3}\right\rceil,
 \qquad m=\left\lceil K L^{3/2}M^2/N\right\rceil,
\]

where \(K\) is a sufficiently large absolute constant. Suppose a unit chart contains \(m\) distinct prime heights in \((M/2,M]\), each with stock at least \(h\). Take \(h\) copies of each. This multiset has count \(n=hm\le N\), maximum multiplicity \(h\), and weight \(W\in[nM/2,nM]\). Every integer divisor \(d\ge2\) misses at least \(n-h\ge n/2\) positions, because among these distinct prime heights it divides at most one.

The dense subset-sum interval theorem \cite[Theorem~4.2]{BW} applies. Its density condition follows from

\[
 hm^2/M\gg K^2L^3,
\]

and the preceding divisor observation supplies its almost-divisor condition. It gives all subset sums between its endpoint \(\lambda\) and \(W-\lambda\), where

\[
 \lambda\ll \frac{LhMW}{n^2}
 \ll \frac{LM^2}{m}=O(N/\sqrt L)=o(N).
\]

Also \(W\gg L^{3/2}N\), so this interval contains \(N\), a contradiction. Therefore no chart has \(m\) such prime heights.

There are \(\gg M/L\) primes in \((M/2,M]\), even after deleting the at most two primes \(p,q\). Each of the remaining primes is a unit modulo \(N\). Unit multiplication is transitive on unit residues. Averaging the preceding chart bound therefore gives, for \(T(h)=\#\{x\text{ unit}:m_x\ge h\}\),

\[
 T(h)\ll NLm/M
 \ll L^{5/2}(N^2/h)^{1/3}.
\]

Finally \(\sum_x\min(m_x,J)=\sum_{h=1}^J T(h)\), and summing \(h^{-1/3}\) proves (S.E.B.1). \(\square\)

At \(J=\lfloor\sqrt N/L^4\rfloor\), the mass on stocks below \(J\) is \(O(NL^{-1/6})\). This is the precise lower-stock input used in the uniform proof.

\subsubsection*{C. A multiplicity bound at general order}
\begin{lemma}\label{gen:unitcap}
Let $p$ be the least prime divisor of $N$. Every unit in a free sequence of length $N$ has multiplicity $h<11\max\{N/p,N^{2/3}\}$. In particular, for $N=pq$ with $p\le q$ prime,
\[
 h<11\max\{q,N^{2/3}\},\qquad h/N=O(p^{-2/3}). \tag{S.E.C.2}
\]
\end{lemma}
\begin{proof}
Maximize the weight $M$ of a complete block in a unit chart. Then $h\le M<N$. Suppose $M\ge11\max\{N/p,N^{2/3}\}$. There is an exterior position, since a complete block of $N$ terms would have weight at least $N$. Each exterior height is in $[M+2,N-M-1]$, as in Appendix~\ref{app:coarse}, so $M<N/2$. For $k=\lfloor N/M\rfloor$ we have $2\le k<p$ and $1024k^3\le N$. Also $kM<N$, since every proper divisor of $N$ is at most $N/p<M$.

The reduced denominator of $x/N$ for a nonzero residue $x$ is at least $p$, so the Farey neighbors of order $k$ strictly enclose it. For a neighbor $a/d$, the remainder $dx-aN$ is coprime to $d$ since $(a,d)=(N,d)=1$. All denominators, their least common multiples, and the multipliers $1\le l<d$ are units modulo $N$. The positive and negative groups and the disjoint packets in the proof of Lemma~\ref{lem:coarse} therefore work in the same charts with target $N$. They discard fewer than $E=2k^3+N/32$ positions and give retained weight below $N+32k^3$. At most $M$ retained heights are one, so the retained weight exceeds $2(N-E)-M>3N/2-2E>N+32k^3$. This proves the bound. For $N=pq$, use $q/N=1/p$ and $N^{-1/3}\le p^{-2/3}$.
\end{proof}

\subsubsection*{D. The exact two-stock alternatives}

\phantomsection\label{aux:pairmain}\textbf{Lemma D.1.} Let \(N=pq\), with primes \(p<q\). Suppose two distinct unit types \(x,y\) in a free sequence have stocks at least the positive integers \(A,B\), respectively. If

\[
 AB>N,\qquad 2A<q,\qquad 2B<q,
\]

then, for \(r=y/x\pmod N\), one of the following holds:

\begin{enumerate}
\def\labelenumi{\arabic{enumi}.}
\tightlist
\item
  A full positive relation \[
  dr=v\pmod N,
  \quad (d,v)=1,\quad (dv,N)=1,
  \quad 1\le d<N/A,\quad 1\le v<N/B;
  \tag{S.E.D.1}
  \]
\item
  A positive quotient relation \[
  br=a\pmod q,
  \quad (a,b)=1,
  \quad 1\le b<q/A,\quad 1\le a<q/B.
  \tag{S.E.D.2}
  \]
\end{enumerate}

The second pair is a unit pair modulo \(q\), but its coordinates are \textbf{not} asserted to be units modulo \(N\). There is no length hypothesis beyond freeness, and no asymptotic or cubic-comparability hypothesis.

\textbf{Proof.} Among the \(B+1\) points \(0,r,\ldots,Br\) modulo \(N\), the least circular gap gives

\[
 dr=\pm v\pmod N,
 \quad 1\le d\le B,\quad
 1\le v\le N/(B+1)<A,\quad dv<N.
 \tag{S.E.D.3}
\]

Both coordinates have the same gcd with \(N\), since \(r\) is a unit. If they are units, cancel their ordinary gcd to make the relation primitive; that gcd is itself a unit modulo \(N\). Otherwise both coordinates are divisible by \(p\), since they are below \(q\). Divide by \(p\), pass to modulus \(q\), and cancel the ordinary gcd there. This gives a primitive signed quotient relation with

\[
 1\le b\le B/p,\quad 1\le a\le A/p,
 \quad ab<q/p.
 \tag{S.E.D.4}
\]

We analyze these alternatives.

\subsubsection*{Full positive relations}

For a primitive positive relation in the bounds (S.E.D.3), the chart \(d/x\) has heights \(d,v\). If \(v\ge N/B\), choose \(1\le k\le v\) with \(dk\equiv N\pmod v\). Then

\[
 \ell=(N-dk)/v>0,\qquad \ell\le N/v\le B,
\]

because \(dv<N\), while \(k\le v\le A\). These copies give the actual sum \(N\), a contradiction. Reverse the roles to obtain \(d<N/A\). Thus every surviving full positive relation already satisfies (S.E.D.1).

\subsubsection*{Full negative relations}

For a primitive full negative relation \(dr=-v\), choose \(1\le k\le d\) with \(vk\equiv N\pmod d\), and put \(\ell=(N-vk)/d>0\). Then \(kr=\ell\pmod N\), since \(d\) is a unit. If \(k\) is a unit, the chart \(k/x\), with \(v\) copies of \(x\) and \(d\) of \(y\), gives \(vk+d\ell=N\).

Otherwise \(p\mid k,\ell\). If \(\ell>v\), replace \((k,\ell)\) by \((k+d,\ell-v)\). Both coordinates remain positive and the first becomes a unit: it is prime to \(p\), and \(k+d\le2B<q\). This gives the same witness. Failure therefore forces \(\ell\le v\). Dividing \(k,\ell\) by \(p\) and reducing the resulting positive quotient fraction gives the bounds (S.E.D.4).

\subsubsection*{Negative quotient relations always give a witness}

Write a primitive negative relation from (S.E.D.4) as \(a+br=tq\), using an integer representative of \(r\). If \(p\mid t\), this is a full negative relation; coprimality forces both coordinates to be units modulo \(N\). Its negative test succeeds, because \(N>2ab\) ensures that the second positive solution described above remains positive.

If \(p\nmid t\), then \((t,pb)=1\), since \((a,b)=1\) and \(b<q\). Choose \(1\le k<pb\) with \(tk\equiv1\pmod{pb}\). Define

\[
 \ell=(q-ak)/b>0.
\]

This is an integer; positivity follows from \(ak<pab<q\). The identity gives \(kr=\ell\pmod N\), and \(k\) is a full unit because it is prime to \(p\) and is below \(pb\le B<q\). In chart \(k/x\), use \(pa\le A\) copies of \(x\) and \(pb\le B\) of \(y\). Their positive height sum is \(p(ak+b\ell)=pq=N\). Hence the negative quotient case is impossible.

\subsubsection*{Positive quotient relations acquire both sharp bounds}

Write \(br=a+tq\), still with (S.E.D.4). If \(p\mid t\), this is a full positive relation with unit coordinates and reduces to the earlier case. Suppose \(p\nmid t\).

Assume for a contradiction that \(b\ge q/A\). Choose \(1\le k<pb\) with \(tk\equiv-1\pmod{pb}\), and set

\[
 v'=(q-ak)/b.
\]

Then \(kr=-v'\pmod N\), with

\[
 k<B,\qquad 0<v'<q/b\le A,\qquad kv'<N.
\]

The two coordinates are units; they are coprime since any common divisor divides \(q=ak+bv'\) and \(k<q\). If their full negative test fails, its exceptional positive quotient from the previous negative analysis gives integers \(b_1,a_1>0\) with

\[
 b_1<b,\quad a_1<q/(pb),\quad b_1r=a_1\pmod q.
\]

Together with \(br=a\pmod q\), this yields \(ab_1=ba_1\) as an equality of positive integers: both sides are below \(q\). Since \((a,b)=1\), it forces \(b\mid b_1\), a contradiction. Thus \(b<q/A\).

Apply the same argument to the reversed pair to get \(a<q/B\). Reversal preserves whether the quotient relation is full modulo \(N\), so the non-full case is still the one just treated. This proves (S.E.D.2) and the lemma. \(\square\)

\subsubsection*{E. Two estimates for projected classes}

The uniform stock bound uses the following estimates on positions in a class modulo the larger prime.

\textbf{Single-class bound} (Theorem~\ref{aux:D:main}). For sufficiently large primes \(p<q<p^3+p\), every free length-\(N=pq\) sequence satisfies

\[
 \max_{a\bmod q}\#\{\text{positions above }a\}
 \ll Np^{-1/1500}\log^2(2p).
 \tag{S.E.E.1}
\]

The statement includes unit and nonunit positions. Its displayed more precise bound uses \(D_0=\lfloor\min(p^{1/14},(q/p)^{1/20})\rfloor\) and is \(O(N\log^2(2p)D_0^{-1/3})\). The uniform exponent uses the already established unrestricted window \(q/p\le p^{1/25}\); it does not assume unrestricted equality in the middle range.

\textbf{Whole-type class deletion} (Lemma~\ref{aux:Del:tail}). Fix \(\sigma>1\), let \(p<q\le p^\sigma\), and let \(S\) be any free sequence, with largest unit stock \(1\le h<q/2\). Deleting whole unit types of total mass

\[
 O_\sigma(p\sqrt{qh})
\]

leaves mass at most

\[
 O\bigl(p\max\{\sqrt{pq},q^{2/3}\}+h\bigr)
 \tag{S.E.E.2}
\]

in each projected class modulo \(q\). Its proof deletes entire types from active stock bands, so all stocks of surviving types remain their original stocks. There is \textbf{no} assumption that the surviving or original sequence has length exactly \(pq\).

For \(q<p^3+p\) and \(h\le q\), the right side of (S.E.E.2) is \(O(p\sqrt{pq})\). This is the class cap needed in the uniform square-root concentration proof; \(O(q)\) is neither asserted nor needed away from the cubic boundary.

\subsubsection*{F. Total nonunit positions and prime-order inputs}

For sufficiently large primes, Theorem~\ref{th:main} gives \(I_1(p)=p\) and \(I_1(q)=q\). A free sequence in \(C_{pq}\) consequently has at most \(p+q-2\) nonunit positions. A zero is already a witness. The nonzero multiples of \(p\), divided by \(p\), form a free sequence in \(C_q\): any index-one chart modulo \(q\) lifts by CRT to a full unit chart modulo \(pq\), and its sum scales to \(pq\). They therefore number at most \(q-1\). The multiples of \(q\) number at most \(p-1\) by the same argument. These two nonzero families are disjoint.

\subsubsection*{G. The near-diagonal window and prime squares}

Section~\ref{aux:Aff} shows that, for sufficiently large primes \(p<q\), \[
 q/p\le(pq)^{.021}/\log^4(2pq)
 \quad\Longrightarrow\quad I_1(pq)=pq.
\] This includes \(q\le p^{1.04}\). Indeed \(q^{.979}/p^{1.021}\) increases with \(q\), and at \(q=p^{1.04}\) it is \(p^{-.00284}\), which absorbs the logarithm.

Section~\ref{square} gives \(I_1(p^2)=p^2\) for all sufficiently large primes \(p\). It supplies exactly the repeated-prime case in the eventual two-factor classification.

\section{The remaining composite orders}\label{sec:classification}
We finish the proof of Theorem~\ref{th:classification}. The least prime factor of $n$ is denoted by $p$. As before, a sequence is free if it contains no subsequence of index one. Since $n-1$ copies of $1$ are free, it suffices to decide whether a free sequence of length $n$ exists.

\subsection{A divisor construction}\label{sec:divisor}
The following construction applies to an arbitrary cofactor $m$. When $d$ and $m$ are coprime, one residue can be used more often, giving the lower cutoff.

\begin{lemma}\label{lem:generaldiv}
Suppose $n=dm$ with $d>1$. If $n\ge d^2(d^2+d+1)$, then $I_1(n)>n$. If $\gcd(d,m)=1$, the same conclusion holds for $n\ge d^2(d^2+1)$.
\end{lemma}
\begin{proof}
In either range $m>d^2$. Take $\alpha=m-d(d-1)-1$ copies of each residue $1+im$ for $0\le i<d$, and $\beta=\lfloor m/d\rfloor-d$ copies of each residue $d+im$ for $1\le i<d$. Adjoin $d-1$ copies of $m$. For a unit $u$ modulo $n$, put $s=[u]_m$. The first family has heights $s+jm$, $0\le j<d$. The second family has all lifts of $ds\bmod m$ except the height $ds$.

Consider a nonempty selection from the first two families of total height at most $dm$. Write $x,y$ for the numbers selected from each. Divisibility of its sum by $m$ would require $m\mid x+dy$. At most $d-1$ selected terms have height greater than $m$. If all selected terms of the second family have height greater than $m$, then $0<x+dy\le\alpha+d(d-1)=m-1$. Otherwise $ds>m$, since the lift $ds$ was omitted. Each group of $d$ first-family terms of height $s$ now weighs more than $m$. The number of such disjoint groups, together with the number of terms of height greater than $m$, is at most $d-1$. Counting the ungrouped terms gives
\[
 0<x+dy\le (d-1)+d(d-1)+d\beta=d\lfloor m/d\rfloor-1<m.
\]
Thus neither case allows divisibility. The added copies of $m$ preserve this obstruction. Taken alone, $t$ of them could sum to $n$ only if $t[u]_d=d$, which is impossible for $1\le t<d$.

The length is $n+(d-1)\lfloor m/d\rfloor-d^3+d-1$, at least $n$ under the first bound. If $(d,m)=1$, exactly one first-family residue is divisible by $d$. Raise its multiplicity to $m-1$. Only the case in which this residue has height $s$ and the selection uses no second-family term of height below $m$ needs another bound. Then $s\ge d$, and every term of height greater than $m$ weighs more than $d^2$. If one occurs, the total height is strictly greater than $d(x+dy)$, whence $x+dy<m$. Otherwise $x+dy\le m-1$ by the enlarged multiplicity. The new length is $n+(d-1)\lfloor m/d\rfloor-d^3+d^2-1$, at least $n$ under the second bound.
\end{proof}

\subsection{Three prime factors}\label{sec:three-factor-split}
We count prime factors with multiplicity. The prime cube has already been treated in Section~\ref{cube}. For the three remaining shapes we use the multiplicity and coincidence estimates proved in Section~\ref{sec:three-details}. We indicate separately how the estimates give the two directions of the classification.

\emph{The least prime occurs once.}
Write $N=pqr$ with $p<q\le r$. For $qr\ge p^3+p$, Lemma~\ref{lem:generaldiv} applies with $d=p$ and $m=qr$, since $(p,qr)=1$. This proves strict inequality throughout that range, including when $q=r$.

Suppose $qr<p^3+p$ and $p$ is sufficiently large. If a sequence of length $N$ were free, then for each prime $\ell\mid N$ its terms divisible by $\ell$, after division by $\ell$, would form a free sequence modulo $N/\ell$. Indeed a unit modulo $N/\ell$ lifts to a unit modulo $N$, and the corresponding positive representatives scale by $\ell$. The semiprime and square cases give $I_1(N/\ell)=N/\ell$ for each such quotient: in particular $r<(p^3+p)/(p+1)<p^2$. Hence the nonunits occupy at most $\sum_{\ell\mid N,\ \ell\ {\rm prime}}(N/\ell-1)=O(N/p)$ positions.

If $q=r$ and $p<q<2p$, Theorem~\ref{three:bal:main} gives $I_1(pq^2)=pq^2$ directly. For $q=r>2p$, the relevant quotients are $q^2$ and $pq$. Sections~\ref{three:C} and~\ref{three:D} bound concentration in their residue classes and give the multiplicity estimates at scale $\sqrt N$. Section~\ref{three:J} controls the short relations among the remaining unit residues. The final estimate of Section~\ref{three:K}, \S6 produces signed lists with at least $(68/65-o(1))N$ entries. The losses from nonunit coefficients and coincident pairs are $o(N)$. Their union would therefore contain more than $N$ residues modulo $N$.

If $q<r$, the three quotients are $qr,pr,pq$. Section~\ref{three:W} gives the required unit multiplicities uniformly for $qr<p^3+p$. Section~\ref{three:X} bounds the pairs of residues whose projected relations can contribute coincidences in two quotients. With those bounds the two signed lists of Section~\ref{three:Y}, \S6 together have at least $N+Np^{-2a}/40$ entries for a fixed $a>0$, after nonunit coefficients are removed. Removing duplicate entries costs $o(Np^{-2a})$ entries. This again gives more than $N$ residues modulo $N$. Thus $I_1(pqr)=pqr$ in both cases.

\emph{The least prime occurs twice.}
Let $N=p^2q$ with $p<q$. For $q<p^2+(p+3)/2$ and sufficiently large $p$, Sections~\ref{three:A} and~\ref{three:B} bound concentration in classes modulo $pq$ and $p^2$. The resulting signed lists satisfy Section~\ref{three:I}, \S7: for some fixed $a>0$ they contain at least $N+Np^{-2a}/40$ admissible entries, and the number of coincident pairs is $o(Np^{-2a})$. Freeness again contradicts the fact that there are only $N$ residues.

For $q\ge p^2+p+1$, the first bound in Lemma~\ref{lem:generaldiv} applies. Between $p^2+(p+3)/2$ and $p^2+p$, the sharper construction in Section~\ref{sec:sharp-three} applies for $p\ge11$. Writing $q=p^2+b$, it gives a free sequence of length $N$ for $(p+5)/2\le b<p$, and of length $N+1$ at $b=(p+3)/2$ when $q$ is prime. The integer $p^2+p$ is composite. This includes the endpoint on the strict side.

The lower bound on $p$ in the equality proofs can be replaced by one on $N$. Indeed the two subcritical inequalities bound $N$ by $p^4+p^2$ and $p^4+(p^3+3p^2)/2$, respectively. For bounded $p$ these give only finitely many $N$. On the strict side the coprime construction has no lower restriction on $p$, and for bounded $p$ at order $p^2q$ the general construction applies as soon as $q\ge p^2+p+1$.

\subsection{The strict boundary when the least prime is repeated}\label{sec:sharp-three}
In this construction brackets modulo $p$ denote least nonnegative residues; positive representatives modulo $m$ retain their usual meaning.
Put \(m=pq\), \(n=p^2q\), and
\(a=[q]_p\in\{0,\ldots,p-1\}\). For \(1\le h<p\), use all \(p\) types
\(1+im\), each with stock \(\alpha=m-ph-1\). For \(1\le z\le h\), put
\(i_z=[-z^{-1}]_p\), and use the type \(p+i_zm\) with stock \(q-1-M_z\),
where \[
M_z=\max\left(
\{[a-z]_p\}\cup
\left\{\left[\frac{(a-z)w}{w-z}\right]_p:
1\le w\le h,\ w\ne z\right\}
\right).
\tag{SC.4}\label{mix:SC.4}
\] Adjoin \(p-1\) copies of \(m\). Its length is \[
n-1+h(q-p^2-1)-\sum_{z=1}^h M_z.
\tag{SC.5}\label{mix:SC.5}
\]

To check freeness, fix a unit multiplier \(u\). A nonempty selection
from the first two families of weight \(W\le n\), divisible by \(m\),
would have counts \(x,y_z\) satisfying \[
x+p\sum_z y_z=\ell m,\qquad
x=pZ,\qquad Z+\sum_z y_z=\ell q,\qquad\ell\ge1.
\] Write \(r=[u]_m=kq+s\), \(0\le k<p\), \(1\le s<q\). The first-family
heights are \(r+jm\), with selected counts \(x_j\). The other heights
are \(ps+j_zm\), where \(j_z=[k-r/z]_p\). Hence \[
W/m=s\ell+kZ+\sum_zj_zy_z+\sum_{j=0}^{p-1}jx_j\le p.
\tag{SC.6}\label{mix:SC.6}
\] If \(k=0\), then \(1\le s<p\), every \(j_z>0\), and \(zj_z\ge p-s\).
Write \(Y=\sum_z y_z\). Since \(z\le h\), we have
\((p-s)Y/h\le\sum_z j_z y_z\le p-s\ell\le p-s\), so \(Y\le h\).
If \(Y=h\), equality holds throughout and \eqref{mix:SC.6} gives
\(\sum_j jx_j=0\). Hence all selected first-family terms are low and
\(x+pY\le\alpha+ph=m-1\). If \(Y<h\), there are at most \(p-1\) nonlow
first-family terms and \(x+pY\le\alpha+(p-1)+p(h-1)<m\). Both contradict
the projected equation.

If \(k>0\) and no exterior index is zero, \eqref{mix:SC.6} gives \(Z+Y\le p-s<q\).
Otherwise exactly one \(z\) has \(j_z=0\). Then \[
s\equiv(z-a)k,\qquad
j_w\equiv k(w-z)/w\pmod p.
\] Let \(B=p-s\), \(0\le B<p\). Its residue is both \((a-z)k\) and
\((a-z)w j_w/(w-z)\), so \(B\le M_z k\) and \(B\le M_zj_w\). Equation
\eqref{mix:SC.6} implies \(kZ+\sum_{w\ne z}j_wy_w\le B\). For \(B>0\) this gives
\(Z+\sum_{w\ne z}y_w\le M_z\); for \(B=0\) those counts are zero. Adding
\(y_z\le q-1-M_z\) contradicts \(Z+Y\ge q\). The copies of \(m\) cannot
change this divisibility argument and cannot give \(n\) alone. This
proves freeness.

Suppose now \(q=p^2+a\), \(0<a<p\), and set \(c=p-a\). If \(h(c+h)<p\),
then \(M_z=a-z\). Indeed, if an alternative residue exceeded it, it would
equal \(p-j\), with \(1\le j<c+z\), and \((w-z)j\equiv(c+z)w\pmod p\).
The positive integer \(w(c+z-j)+zj\) is at most \(h(c+h)<p\), an
impossibility. Formula \eqref{mix:SC.5} therefore becomes \[
n-1+\binom h2.
\tag{SC.7}\label{mix:SC.7}
\] For \(a\ge(p+5)/2\), choose \(h=2\), giving a free sequence of length
\(n\).

At \(a=(p+3)/2\), primality of \(q\) forces \(a\) even and
\(p\equiv1\pmod4\). Choose \(h=3\). For \(p\ge11\), direct evaluation of
\eqref{mix:SC.4} gives \[
M_1=M_2=(p+1)/2,\qquad M_3=(p-3)/2.
\] Formula \eqref{mix:SC.5} gives length \(n+1\). Together with Lemma~\ref{lem:generaldiv} for \(q\ge p^2+p+1\), and the fact that \(p^2+p\) is
composite, this proves \[
p\ge11,\quad q\ge p^2+(p+3)/2
\quad\Longrightarrow\quad I_1(p^2q)>p^2q.
\tag{SC.8}\label{mix:SC.8}
\]

\subsection{Four or more prime factors}
If $n$ has at least five prime factors counted with multiplicity, then $n\ge p^5\ge p^2(p^2+p+1)$. Lemma~\ref{lem:generaldiv} with $d=p$ gives $I_1(n)>n$. Suppose $n$ has four prime factors. If all four equal $p$, the fourth-power theorem applies. Otherwise, for odd $p$, at least one factor is at least $p+2$, so
\[
 n\ge p^3(p+2)\ge p^2(p^2+p+1).
\]
For $p=2$ the same divisor bound applies as soon as $n\ge28$. To express the classification in terms of $p$, first suppose $p^2\nmid n$. The condition $n/p<p^3+p$ allows at most two prime factors in $n/p$, counted with multiplicity, since $(p+1)^3>p^3+p$. It gives exactly the prime case and the cutoffs above for $pq$ and $pqr$ with $p<q\le r$. If $p^2\mid n$, put $m=n/p^2$. For odd $p$, a composite $m$ other than $p^2$ is at least $p(p+1)\ge p^2+(p+3)/2$. Thus $m<p^2+(p+3)/2$ gives exactly $p^2,p^3,p^4$ and the stated range for $p^2q$. These two inequalities are the bounds in Theorem~\ref{th:classification}.

\section{Proofs for the three-factor classification}\label{sec:three-details}
The estimates for $p^2q$ culminate in \hyperref[three:I]{Part I}. For $pq^2$ the two ranges are treated in \hyperref[three:K]{Part K} and \hyperref[three:balanced]{Part AB}, the latter covering $p<q<2p$. Parts E--H establish the interval estimates common to the three factorizations. For $p<q<r$ the multiplicity bounds culminate in \hyperref[three:W]{Part W}, and the final count is in \hyperref[three:Y]{Part Y}. Parts Z and AA prove the auxiliary local estimates used above. Within each part, numbered paragraphs and equations are referred to by their local numbers.
\begingroup
\renewcommand{\thesubsection}{\thesection.A}
\subsection{Exact primary-class dispersion at order
\texorpdfstring{$p^2q$}{p²q}}\label{three:A}
In this part, brackets modulo \(p\) denote residues in
\(\{0,\ldots,p-1\}\). Positive heights modulo \(N\) and \(M\) keep the
global convention.

Let \(p<q<p^2+(p+3)/2\) be primes, with \(p\) sufficiently large.
Suppose that a free sequence has length \(N=p^2q\). Sections 1--7
treat \(q=p^2+a\) with \(4\le a\le(p+1)/2\), and Section 8 treats
\(p<q<p^2\). These ranges exhaust the possibilities: for \(p>3\),
\(p^2+1\) and \(p^2+3\) are even, and \(3\mid p^2+2\).

Put \(M=pq\). Since \(q<p^3+p\), the semiprime theorem gives
\(I_1(M)=M\). Thus there are at most \(M-1\) positions divisible by
\(p\) and at most \(p-1\) positions divisible by \(M\). We call positions \textbf{ordinary} when
they are not divisible by \(p\). This includes possible multiples of
\(q\): they must not be charged to the \(p\)-nonunit budget.

\subsubsection*{1. The single-class reduction and exact
variables}

Assume along a family of increasing primes that a class modulo \(M\)
contains \((N-o(N))\) positions. It is an ordinary class; normalize it
to \((1\pmod M)\). Its \(p\) lifts are \[
 g_i=1+iM,\qquad i\in\mathbb F_p,
\] with stocks \(A_i\). The general stock cap gives every unit stock at
most \(11M\), uniformly for \(q>p\). Since the class has \(N-o(N)\)
positions, it has \(\gg p\) lifts of stock at least \(p\). At any lift
of stock at least \(M\), choose another such lift and invert its nonzero
offset modulo \(p\). The inverse \(u<p<q\) is a full unit, and counts
\(M-(p-u),p-u\) at heights \(u,u+M\) give \(N\). Thus every multiplicity of the lift
is actually \(<M\), and in particular \(A_i\le M\). Hence all but
\(o(p)\) lifts have \(A_i=(1-o(1))M\). Call these lifts rich.

The ordinary-row proof of Section~\ref{aux:G:sub2} works with
\((M=pq)\) after making the following literal changes.

\begin{itemize}
\tightlist
\item
  Ordinary exterior positions are the positions not divisible by
  \(p\), rather than necessarily units modulo \(N\). Their
  projections \((r\pmod M)\) have \((p\nmid r)\), so the row map is a
  permutation.
\item
  A multiplier chosen from an interval of \(p\) integers must avoid
  both \(p\) and \(q\). The latter forbids at most one further
  choice, since \((q>p)\). The rich-row choices lose only \((o(p))\)
  values and therefore survive.
\item
  All dense-subset-sum divisors are \((O(\log^2 M)<p)\), and are
  consequently full units.
\item
  The nonunit budget uses just multiples of \(p\), so remains
  \((M-1)\), rather than a sum of two subgroup budgets.
\end{itemize}

Apart from an opposite singleton, every ordinary exterior
position has a unique row \(i\) in which its height is its positive
projection \((r\in[2,M-2])\); uniformly \((r=o(M))\), and its stock
\(c_r\) satisfies \((r c_r\le M)\). If \(L_i\) is the ordinary
exterior count assigned to that row, the dense integer interval argument
gives \((L_i<5M/6)\). Opposite positions at projected height \((M-1)\)
occur at most once and are assigned injectively to their absent opposite
lifts.

A row is \textbf{good} if \((A_i\ge M/20)\), and \textbf{bad} otherwise.
Let \(b\) be the number of bad rows. Initially \((b=o(p))\). For a
good row let \(R_i\) be the total positive projected weight of its
ordinary exterior positions. Its lifts and those exterior positions
represent every integer in \[
 [0,A_i+R_i].
\] Two rich lifts complete a weight \((M-2)\), so
\((A_i+R_i\le M-3)\). Define the exact deficit \[
 D=\sum_{\substack{i\\\text{good}}}(M-A_i-R_i-1)\ge0.
 \tag{A.1.1}\label{three:eq:A.1.1}
\] Let \(t_i\) count all ordinary exterior positions assigned to row
\(i\), including its possible opposite singleton in a bad row. Let
\(P\) count positions divisible by \(p\), and \(Z\) those
divisible by \(M\). Full length gives the \textbf{identity} \[
 P=\sum_{i\in\mathbb F_p}(M-A_i-t_i).
 \tag{A.1.2}\label{three:eq:A.1.2}
\] In a good row \((R_i\ge t_i)\); in a bad row the estimates above give
\((M-A_i-t_i\ge M/10)\). Consequently \[
 P\ge D+(p-b)+bM/10,\qquad P\le M-1,
 \tag{A.1.3}\label{three:eq:A.1.3}
\] and therefore \((b\le10)\). Write \[
 Y=P-Z,\qquad Z\le p-1.
\] These are the nonunit positions outside the subgroup of order
\(p\).

Each such position has the unique description \[
 p u-jM,\qquad 1\le u<q,\quad j\in\mathbb F_p.
 \tag{A.1.4}\label{three:eq:A.1.4}
\] It is fixed by every \((g_i^{-1})\), since \((pM=N)\). For a packet
of such positions put \((Q_0=\sum u)\). If \((1\le v<p)\) and \[
 D_0=\sum[-vj]_p\le p-v,
\] then its actual weight in chart \((v/g_i)\) is \((vpQ_0+D_0M)\),
whenever the individual low terms do not wrap (all uses below have
\((u\le p)\), \((Q_0\le2p)\), so this is automatic). A single term is
also allowed with \((v=1)\).

If \((M-pQ_0\ge1)\), a good row whose represented interval reaches
\((M-pQ_0)\) completes the packet to \(N\), using one extra lift for
digit \((p-v-D_0)\) when this is positive. At most \(b\) good rows
lack that required lift. Thus freeness gives \[
 D\ge(p-2b)p Q_0.
 \tag{A.1.5}\label{three:eq:A.1.5}
\] Put \[
 J=\left\lfloor\frac{D}{p(p-2b)}\right\rfloor.
 \tag{A.1.6}\label{three:eq:A.1.6}
\] The single-term test first gives \((u\le J)\) for every position (the
final target remains positive, since \((u<q)\)). The packet test
excludes every packet with \[
 J<Q_0\le2J,\qquad
 \sum[-vj]_p\le p-v\quad\hbox{for some }1\le v<p.
 \tag{A.1.7}\label{three:eq:A.1.7}
\] In the critical strip, \eqref{three:eq:A.1.3} implies \((J\le p)\). Most
significantly, the lower bound coming from full length is \[
 Y\ge Jp^2+1+b(M/10-1-2pJ).
 \tag{A.1.8}\label{three:eq:A.1.8}
\] The comparison baseline is \textbf{\((Jp^2)\)}, not \((Jq)\). This
distinction is essential in the strip \((q=p^2+a)\).

\subsubsection*{2. Primitive low groups and their exact
caps}

For a nonzero digit \(j\), write \((d=[j^{-1}]_p\in[1,p-1])\). Terms
with the ordinary product \((ud\le J)\) form the \textbf{low groups}
indexed by \((s=ud\le J)\). For such a term \((u\mid s)\), and its
actual residue is \((u c_s)\), where \[
 c_s=p-[s^{-1}]_pM.
\] All other terms, together with digit-zero terms, will be counted
separately. For the moment assume \((1\le J\le p-1)\).

The original integer certificate in
the fourth-power argument of Appendix~\ref{fclass}, Lemma 1, has the following
critical-strip replacement. If the base \(c_s\) has at least \(J\)
copies, the weights \((u\mid s\le J)\) fill every integer from zero to
their total. Their total weighted count is at most \[
 C_s=q-1-[a-s]_p.
 \tag{A.2.1}\label{three:eq:A.2.1}
\] For \((s\ne a)\), choose \((y<q)\), \((y\equiv s\pmod p)\), largest
possible, and use chart whose pivot height is \((p+y)\); the certificate
gives weighted target \((y=q-[a-s]_p)\). This multiplier is a full unit
precisely when \((s\ne a)\). For \(s=a\), \(c_s\) has order \(q\). The
base copies fill every weighted amount through the group total; after
normalizing \(c_s\) to height \(p^2\), its multiples have heights
\(u p^2<N\). Weighted total at least \(q\) would therefore give \(N\),
so the weighted bound is again \(q-1=C_s\).

If the base has fewer than \(J\) copies, the integer padding argument
for the remaining weights, all at least two, gives instead \[
 \#\{\hbox{positions in group }s\}\le q/2+O(p^{3/2}).
 \tag{A.2.2}\label{three:eq:A.2.2}
\] To obtain this bound, discard stocks below
\(J\), at a cost \((O(J\tau(s))=O(p^{3/2}))\), divide surviving
weights by their gcd \(g\), use the bounded-weight interval with
shortest-path and packet reserve, and use the target \(y<q/g\),
\((y\equiv s/g\pmod p)\). In the critical strip \((q\sim p^2)\), its
certificate has enough pivots (at most \((M/2)\)) and all selected
scaled heights remain below \(N\). A group whose base has fewer than
\(J\) copies will be called bad. The same estimate remains valid with
any fixed multiple of \(J\) in place of \(J\).

For reference, without the cross constraints, the prefix argument and
\eqref{three:eq:A.2.1} yield \[
 Y\le Jp^2-J+p\min(J,a).
 \tag{A.2.3}\label{three:eq:A.2.3}
\] Indeed digit zero has total \(u\)-weight at most \(J\); digits
\((d>J)\) have total \(u\)-weight at most \(J\); for \((d\le J)\),
fewer than \(d\) terms can have \((ud>J)\). Their combined count is at
most \[
 pJ-J(J+1)/2.
\] Add \eqref{three:eq:A.2.1} over \((s\le J)\) and use \[
 \sum_{s=1}^J[a-s]_p
 =aJ-J(J+1)/2+p\max(0,J-a).
\] The maximum surplus in \eqref{three:eq:A.2.3} is at most \((p(p+1)/2)\). Since one
bad group loses \((q/2-O(p^{3/2}))\), \eqref{three:eq:A.1.8} allows at most one bad
group. If \((J\le\epsilon p)\), for a sufficiently small fixed
\(\epsilon>0\), it allows none.

A good low group with many positions in fact has many base copies:
because all nonbase weights are at least two and its total weight is
\((O(q))\), a group count \((>.75q-o(q))\) forces \((>.5q-o(q))\) base
copies. The no-cross surplus proves this for every good group in the
small-\(J\) case. In the large-\(J\) case the threshold for
declaring a group bad may be increased to \(p\), still with \eqref{three:eq:A.2.2},
so all the other bases have at least \((p-1)\) copies.

\subsubsection*{3. Cross caps apply to entire low
groups}

Suppose the base \(c_w\) has at least \((p-1)\) copies. The
mixed-support cross certificate, performed entirely among
\(p\)-nonunits, gives for \((s\ne w)\) \[
 B_{s,w}=\left[\frac{(a-s)w}{w-s}\right]_p.
\] It uses \(B_{s,w}\) copies of \(c_w\) and weighted amount
\(q-B_{s,w}\) of \(c_s\). Therefore, if the \(s\)-base has at least
\(J\) copies, \textbf{the whole weighted group}, not only the base
stock, satisfies \[
 \sum_{u\mid s}u\,c_{s,u}\le q-1-M_s,
\quad
 M_s=\max\left([a-s]_p,\;B_{s,w}:w\ne s\hbox{ and }c_w\hbox{ rich}\right).
 \tag{A.3.1}\label{three:eq:A.3.1}
\] The group weights fill the needed target because their maximum is at
most \(J\) and there are at least \(J\) ones. In the cross chart a
base height is at most \((p^2)\); every group multiple has height at
most \((Jp^2<N)\), so the replacement by actual positions is legitimate.

To obtain the cross certificate, choose $1\le k<p$ with $k(w-s)/w\equiv1\pmod p$ and $1\le t\le p$ with $t\equiv(s-a)k\pmod p$. Then $u=kq+t$ is a unit: $u\equiv sk\not\equiv0\pmod p$ and $0<t<q$. The heights of the bases $c_s,c_w$ in this multiplier are $pt,pt+M$, respectively. Indeed, the offset of a base $c_v$ is $k-u/v\pmod p$. Taking $B=p-t$ copies of the second and weight $q-B$ from the first gives $qpt+BM=N$. The following estimates follow from the cross certificates.

\begin{itemize}
\tightlist
\item
  For \((2\le J\le\epsilon p)\), with all bases \((1,\dots,J)\) rich, \[
  \sum_{s\le J}M_s-J(a-1)>.025pJ.
  \tag{A.3.2}\label{three:eq:A.3.2}
  \] The initial bounds $M_s\ge a-s$ fall short of $J(a-1)$ by $J(J-1)/2$. If $J>2a$, each $s>a$ gains $p$ upon reduction modulo $p$. Otherwise put $d=\min(J,a-1)\ge3J/8$. For $\lfloor d/4\rfloor<z\le\lfloor d/2\rfloor$ the pairs $(z,2z)$ are disjoint and number at least $d/6\ge J/16$. Their cross entries $2(a-z)$ and $p+2z-a$ improve the original sum for the two indices by $p-a+3z\ge(p-1)/2$. Subtracting the initial shortfall gives the stated bound for sufficiently small $\epsilon$.
\item
  For \((J\ge\epsilon p)\), after omission of at most one bad base, the identity $(w-s)(y-(a-s))=s(a-s)\pmod p$ for $y=B_{s,w}$ gives \[
  M_s\ge(1-\delta)p
  \tag{A.3.3}\label{three:eq:A.3.3}
  \] for every good \((s\ne a)\), where \(\delta>0\) is any fixed
  sufficiently small constant. Deleting one possible \(w\)-value does
  not affect the estimate: in intervals of length $T=\lfloor\min(\delta,\epsilon)p/2\rfloor$ for $w$ and for $y$ near $p$, completion of both interval sums and the Kloosterman bound \cite{Weil} give $T^2/p+O(\sqrt p\log^2 p)$ solutions. Each omitted $w$ costs at most one. The exceptional index \((s=a)\) costs only \((O(p))\) in
  the sum.
\end{itemize}

\subsubsection*{4. New count for the remaining, higher-weight
terms}

Let \(b_d\) be the total number of nonunit positions of digit
\(j=d^{-1}\), including all their weights \(u\). If \((d>J)\), the
original prefix test gives \((b_d\le J)\). Write \[
 W=\sum_{d>J}b_d.
\] Set \((v_d=\min(J,b_d))\). If every low base \((c_1,\dots,c_J)\) is
rich, then \[
 \sum_{d=1}^{p-1}v_d=J^2+W.
\] There cannot be \((J+1)\) positions whose digit cost in chart \(p-B\)
totals at most \(B\): take a prefix whose \textbf{weighted} sum first
exceeds \(J\); it has sum at most \((2J)\) and no greater digit cost,
contradicting \eqref{three:eq:A.1.7}. For $1\le K<p$ and $B\ge K(J+1)$ this implies $\sum_{j=1}^{K}v_{B/j}\le J$; for smaller $B$ the sum is at most $KJ$. Summing over $1\le B<p$ and using that each $B\mapsto B/j$ permutes the nonzero residues gives the first bound below. For the second, if $v_B+v_{B/2}>J$, choosing $v_B$ positions of cost one and $J+1-v_B$ of cost two forces $2J+2-v_B>B$. Thus for $B\le J$ the pair contributes at most $2J$, and for $B>J$ at most $J+(2J+1-B)_+$. Summing gives $2(J^2+W)\le(p-1)J+J^2+J(J+1)/2$. Hence
\[
 W\le pJ/K+K(J+1)J,
\qquad
 W\le pJ/2-J^2/4-J/4.
 \tag{A.4.1}\label{three:eq:A.4.1}
\] If one low base is missing, each bound loses only \((O(J))\), because
the identity for \(\sum v_d\) loses at most \(J\).

For \((d\le J)\), let \(w_d\) count positions with \((ud>J)\). There
are at most \((d-1)\) such positions. If the \(d\)-base is rich, put
all of them in a packet and fill to exactly \(d\) positions with
copies of that base. In chart \((p-d)\), all these positions have digit
one, so the total weight cannot exceed \(J\). Therefore \[
 \sum_{ud>J}(u-1)c_{u,d}\le J-d,
\qquad
 w_d\le\frac{J-d}{\lfloor J/d\rfloor}.
 \tag{A.4.2}\label{three:eq:A.4.2}
\] This is the new estimate absent from the two-coset argument. It keeps
arbitrary \((u>1)\) under control.

A convenient entirely elementary bound is \[
 \sum_{d=1}^J\frac{J-d}{\lfloor J/d\rfloor}
 \le\frac{11}{48}J^2+O(J).
 \tag{A.4.3}\label{three:eq:A.4.3}
\] For \((d>J/2)\), the sum is at most \((J^2/8+O(J))\). For
\((d\le J/2)\), the summand is at most \(d\), giving another
\((J^2/8+O(J))\). In the subinterval \((J/3<d\le J/2)\), replace this
bound by \(((J-d)/2)\); the resulting saving is \((J^2/48+O(J))\). One
missing base changes \eqref{three:eq:A.4.3} by only \((O(J))\), since \((w_d<d\le J)\).

Digit zero contributes at most \(J\). Combining \eqref{three:eq:A.4.1}--\eqref{three:eq:A.4.3}, all
positions outside the low groups number at most \[
 \frac{pJ}{2}-\frac{J^2}{48}+O(J),
 \tag{A.4.4}\label{three:eq:A.4.4}
\] with the same bound up to \((O(J))\) when one low base is missing.

\subsubsection*{\texorpdfstring{5. Consequences for
\((2\le J\le p-1)\)}{5. Consequences for J from 2 to p-1}}

Fix \(\epsilon=10^{-5}\), then choose \(\delta<\epsilon/100\).

If \((2\le J\le\epsilon p)\), all bases are rich. Formula \eqref{three:eq:A.4.1} with
\(K=128\), the crude \(\sum w_d\le J(J-1)/2\), and digit zero give an
exterior count smaller than \(.012pJ\) for all sufficiently large \(p\).
This is dominated by the \(.025pJ\) gain in \eqref{three:eq:A.3.2}. Hence \[
 Y<Jp^2,
\] contrary to \eqref{three:eq:A.1.8}.

If \(\epsilon p\le J\le p-1\) and all bases are rich, use \eqref{three:eq:A.3.3},
allowing \((O(p))\) for \(s=a\). Then \[
 Y-Jp^2
 \le J(a-p/2)+\delta pJ-J^2/48+O(p+J).
\] Since \(a\le(p+1)/2\), the first term is at most \(J/2\); the
quadratic negative term dominates, uniformly in this range. Again
\(Y<Jp^2\).

If exactly one base is bad, its whole group contributes only
\(q/2+O(p^{3/2})\), instead of roughly \(q-p\). The changes in \eqref{three:eq:A.4.4}
and in the cross-cap sum are only \(O(p+J)\). Thus there is an
additional negative term \(-q/2+O(p^{3/2})\), and the contradiction is
stronger.

Thus the dominant-class hypothesis cannot
lead to any deficit parameter \(2\le J\le p-1\). The no-cross bound also
absorbs any bad-row term in \eqref{three:eq:A.1.8} of order \(bM\), so a surviving
endpoint case has \(b=0\).

\subsubsection*{6. Endpoint cases and their
completion}

The endpoint \(J=0\) is immediate: the single-term bound leaves no
\(p\)-nonunits outside the order-\(p\) subgroup, while \eqref{three:eq:A.1.8} gives
\(Y\ge1\).

The cases \(J=1\) and \(J=p\) require separate certificates. They are
proved in full in Section 7 below, including the arbitrary ordinary
exterior positions in the row intervals. The \(J=p\) group has no
inverse and is handled by its explicit two-copy identity; it is not
included in the formulas for \(J\le p-1\).

\subsubsection*{7. Endpoint cases}

It remains to check the two endpoints of the critical strip.

\paragraph*{\texorpdfstring{\((J=1)\)}{(J=1)}}

The positive \((bM/10)\) term in \eqref{three:eq:A.1.8}, compared with the no-cross
capacity, first forces \((b=0)\). Put \[
 E=\sum_i(R_i-t_i)\ge0,
 \qquad D=p^2+e,\quad0\le e<p^2.
\] From full length and \((Z\le p-1)\), \[
 Y=D+p-Z+E\ge D+E+1.
\] All nonunit projected weights satisfy \((u=1)\). The base
\((c_1=p-M)\) has stock \(\beta\le p^2\), by \eqref{three:eq:A.2.1}. Each of the other
\(p-1\) digits has at most one position by the packet condition. Hence
\(Y\le p^2+p-1\), so \(e\le p-2\).

Write \(d_i=M-A_i-R_i-1\), so \(\sum_i d_i=D\). Some row has
\(d_i\le p\), and its low interval endpoint is \[
 C_i=A_i+R_i\ge M-p-1.
\] Any nonunit other than \(c_1\) has actual height \(p+jM\),
\(j\le p-2\), in this row, because all \(g_i^{-1}\) fix nonunits. Take
one such position, one separate lift of height \(1+(p-1-j)M\), and low
weight \(M-p-1\) from the row's interval. The three contributions sum
exactly to \(N\). The separate lift is a different lift and has
positive stock because every row is good. Consequently no such nonunit
exists. Now \(Y=\beta\le p^2\), contrary to \(Y\ge D+E+1\ge p^2+1\).

\paragraph*{\texorpdfstring{\((J=p)\)}{(J=p)}}

Again \(b=0\). The only low product \(ud=p\), with \(1\le d\le p-1\), is
\(u=p,d=1\). Its residue is \[
 y=p^2-M.
\] Its stock is at most one. Indeed, in chart \((p+1)/g_i\), its actual
positive height is \[
 (p+1)y\pmod N=p(p-a)>0.
\] One separate lift has height \(p+1+M\). Since \(D\le M-p-1\), some
row satisfies \[
 C_i=A_i+R_i\ge M-p^2-a.
\] This exceeds the positive low target \(M-2p^2-1\). Two positions of
type \(y\), that separate lift, and the scaled low interval would give
\[
 (p+1)(M-2p^2-1)+(p+1+M)+2p(p-a)=N.
\] The multiplier is a full unit, and the selected low positions scale
without wrap because their scaled total is less than \(N\).

For \(1\le s\le p-1\), keep caps \eqref{three:eq:A.2.1}, replacing a missing-base group
by its smaller \(q/2+O(p^{3/2})\) bound. Their sum is \[
 \sum_{s=1}^{p-1}C_s
 =(p-1)(q-1)-p(p-1)/2+a.
\] Digit zero contributes at most \(p\); for each other \(d\), terms
with \(ud>p\) number at most \(d-1\). Thus all positions outside these
\(p-1\) groups and the exceptional \(ud=p\) group number at most \[
 p+\sum_{d=1}^{p-1}(d-1)=(p^2-p+2)/2.
\] Adding the one exceptional position gives \[
 Y\le p^3-p^2+ap-p+3<p^3,
\] contrary to \eqref{three:eq:A.1.8}, which requires \(Y\ge p^3+1\).

\textbf{Critical-strip conclusion.} For \(q=p^2+a\),
\(4\le a\le(p+1)/2\), no hypothetical full-length free sequence can have
\(N-o(N)\) positions in one class modulo \(pq\). Equivalently, there
exists an absolute positive proportion outside every such class along
this range. This is a genuine unrestricted dispersion result, not an
assumption about two-coset support. The multiplicity bounds are proved in Part B,
and the unrestricted equality is completed by Part I.

\subsubsection*{8. Uniform completion below the quadratic
line}

Now let \(p<q<p^2\), write \[
 q=pk+a,\qquad 1\le k\le p-1,\quad1\le a\le p-1.
 \tag{A.8.1}\label{three:eq:A.8.1}
\] The general stock cap followed by the two-lift certificate at the
start of Section 1 supplies \(A_i<M\) under the dominant-class
hypothesis; no condition \(q/p\to\infty\) is needed. The ordinary
exterior and dense-row arguments of Section 1 also remain uniform: the
only large-bin scale ratio is \(M/(p\log^C M)=q/\log^C M\to\infty\).

Keep the exact \(D,P,Y,Z,b,J\) definitions \eqref{three:eq:A.1.1}--\eqref{three:eq:A.1.8}. Inequality
\eqref{three:eq:A.1.3} implies \(J\le k\). Indeed, for \(b>0\) and sufficiently large
\(p\), \[
 b(M/10-1)>2bq,
\] so \(D<(p-2b)q\); this also holds for \(b=0\) because
\(D\le M-p-1<M\). Thus \(J<q/p<k+1\). The singleton and packet tests
remain legal: \(u\le J\le k<p\), and \(M-pQ_0>0\) whenever \(Q_0\le2J\).

The exact local group caps are \[
 C_s=q-1-[a-s]_p,\qquad1\le s\le J.
 \tag{A.8.2}\label{three:eq:A.8.2}
\] They bound the \textbf{position count} in every low group, including
groups whose base stock is too small to fill all weighted amounts. We
prove this carefully, since this is the only new issue below \(p^2\).

\paragraph*{8.1 The generalized integer
certificate}

The \(s\)-group consists of residues \(u c_s\), \(u\mid s\), where
\(c_s=p-[s^{-1}]_pM\). For a divisor \(g\mid s\), let \(y\) be the
largest positive integer below \(q/g\) with \[
 y\equiv s/g\pmod p,
 \qquad X_0=q-gy.
\] Then \(0<X_0<pg\), and in the chart taking a rich pivot to height
\(p+y\), the residue \(g c_s\) has positive height \[
 p(pg-X_0).
\] The exact certificate is \[
 pX_0(p+y)+y\,p(pg-X_0)=p^2q=N.
 \tag{A.8.3}\label{three:eq:A.8.3}
\] If \(y\ge p+s/g\), then \(pX_0\le\min(p^2g,M-p^2g)\le M/2\), so the
rich pivot has enough copies. Every selected multiple of \(g c_s\) is at
its actual height, because its multiplier is at most \(s/g\) and its
resulting height is less than \(p^2s<N\).

The required inequality \(y\ge p+s/g\) follows whenever \(pg+s<q\). If
\(g<s\), then \(g\le s/2\le k/2\), so it holds. If \(g=s\le k-1\), then
\[
 (p+1)g\le(p+1)(k-1)<pk<q.
\] The only possible exception is \(g=s=J=k\) with \(a<k\). Equality
\(a=k\) would make \(q=(p+1)k\) composite. When \(g=1\) and \(s=a\), the
putative multiplier \(p+y=q\) is nonunit; this case is handled directly
by the order-\(q\) subgroup below. For every other case the multiplier
is a full unit: it is prime to \(p\), and when \(g\ge2\) it is below
\(q\).

If the base \(c_s\) has at least \(s\) copies, the weights \(u\mid s\)
fill every amount through their total. For \(s\ne a\), \eqref{three:eq:A.8.3} with
\(g=1\) gives weighted total at most \(C_s\). For \(s=a\), all group
positions belong to the order-\(q\) subgroup; their count is at most
\(q-1=C_s\) by the prime theorem. If a weighted bound is needed, the
base copies fill the weight \(q\) and give the same bound by direct
normalization.

If the base has fewer than \(s\) copies, discard all types of stock
below \(s\), costing at most \[
 (s-1)\tau(s)\le2s^{3/2}.
\] All surviving weights are at least two. Divide them by their gcd
\(g\), write \(b\) for their minimum and \(L_0=s/g\) for their maximum.
The bounded-weight shortest-path and packet argument represents every
target in \[
 [(b-1)L_0,\ W-(b-1)L_0].
\] The certificate target \(y\) exceeds the left endpoint. For \(g=1\),
use \(y\ge p(k-1)+s>(s-1)s\). For \(g\ge2\) and \(L_0\ge2\), one has
\(g\le k/2\) and \[
 y>q/g-p\ge q/(2g)\ge L_0^2.
\] The case \(L_0=1\) is immediate. Thus freeness gives
\(W<y+(b-1)L_0\), and the group count is at most \[
 q/(gb)+O(s^{3/2}+s)\le q/2+O(k^{3/2}).
 \tag{A.8.4}\label{three:eq:A.8.4}
\] For \(k\ge4\), this is smaller than \(C_s\) uniformly for
sufficiently large \(p\), since \[
 C_s\ge p(k-1),\qquad q/2<p(k+1)/2,
\] and \(p(k-3)/2\gg k^{3/2}\) uniformly over \(4\le k\le p-1\).

For clarity, the finitely many small values of \(k\) need no error
estimate. When \(k=1\), only the base group \(s=1\) exists. When \(k=2\)
or \(3\), each \(s\le k\) has, apart from its base, only the single
weight \(s\) (and for \(s=2\) this is weight two). A deficient base has
at most \(s-1\) positions. In the regular certificate case the single
remaining type has fewer than \(p+1\) copies, because its normalized
target is \(y=p+1\); this is below \(C_s\) after restoring the at most
two base copies. The cases \(s=a\) use the order-\(q\) theorem. The sole
irregular case \(s=k,a<k\) is dealt with next. This proves \eqref{three:eq:A.8.2} in
all regular cases.

\paragraph*{8.2 The only irregular singleton
type}

The exceptional retained group has only the nonbase weight \(u=k\),
whose residue is \[
 y_*=pk-M.
\] Its stock is at most one. This argument does not assume that all rows
are good, so there is no circular use of a later bad-row exclusion.

At least \(p-2b\) rows are good and have their offset-one lift good as
well. From the definition of \(J=k\), \[
 D<p(p-2b)(k+1).
\] Among those rows choose one with \[
 d_i:=M-A_i-R_i-1<p(k+1)\le2pk.
\] Its interval endpoint is at least \(M-2pk-1\). In chart
\((p+1)/g_i\), \[
 y_*\longmapsto p(k-a)>0,
\] and the available offset-one lift has height \(p+1+M\). If two
copies of \(y_*\) existed, the identity \[
 (p+1)(M-2pk-1)+(p+1+M)+2p(k-a)=N
 \tag{A.8.5}\label{three:eq:A.8.5}
\] would give a witness. The low target is positive, its scaled total is
less than \(N\), and the extra lift is physically separate from the
low interval.

All other types of this exceptional group were discarded below the stock
cutoff \(k\), so their combined count is at most
\((k-1)\tau(k)\le2k^{3/2}\). Together with the one retained position
this is less than \(C_k\ge p(k-1)\), uniformly for \(k\ge4\) and
sufficiently large \(p\). For \(k=2,3\) the only proper-divisor weight
is the base, giving at most \(k-1\) discarded positions and at most
\(k\) positions in all. Thus the endpoint also completes those direct
checks.

\paragraph*{8.3 The exact final
capacity}

The outer digit prefix bounds are the same as in Section 2 and require
only the packet exclusion: digit zero and digits \(d>J\) have total
projected weight at most \(J\), while for \(d\le J\) fewer than \(d\)
terms can have \(ud>J\). Adding their count bound \(pJ-J(J+1)/2\) to
\eqref{three:eq:A.8.2} gives \[
 \begin{aligned}
 Y
 &\le J(q-a)-J+p\min(J,a)\\
 &=Jpk-J+p\min(J,a)\\
 &\le Jp(k+1)-J\le Jp^2-J.
 \end{aligned}
 \tag{A.8.6}\label{three:eq:A.8.6}
\] This contradicts \eqref{three:eq:A.1.8}, which requires at least \(Jp^2+1\); its
bad-row correction is nonnegative for sufficiently large \(p\). For
\(J=0\), the single-term bound gives \(Y=0\), whereas \eqref{three:eq:A.1.8} gives
\(Y\ge1\).

\textbf{Uniform primary dispersion theorem.} For all sufficiently large
primes \(p<q<p^2+(p+3)/2\), a hypothetical free length-\(p^2q\) sequence
has a fixed positive proportion of positions outside every class modulo
\(pq\). The proportion and the starting prime are uniform in \(q\). If
no such fixed proportion existed, select an increasing sequence of
counterexamples whose outside proportions tend to zero; the preceding
dominant-class contradiction applies along that sequence. This is the
exact input used by Part B.

\renewcommand{\thesubsection}{\thesection.B}
\subsection{Two quotients and square-root stocks at order
\texorpdfstring{$p^2q$}{p²q}}\label{three:B}
Let \((p<q)\) be sufficiently large primes and \[
 q<p^2+(p+3)/2,\qquad N=p^2q,\quad M=pq,\quad X=p\sqrt q,\quad L=\log(2N).
\] A sequence of full length \(N\) is free if no unit chart has a
nonempty selection of positive heights summing to \(N\).

The primary dominant-class input is proved in Part A,
including the new unrestricted critical-strip packet argument. Its
Section 8 proves the full below-\(p^2\) extension, including the
irregular singleton and the small values of the quotient \(k\). The
input is:

\textbf{Primary dispersion.} Some absolute \((c>0)\) of the
positions lie outside every one class modulo \((M=pq)\).

We prove its quantitative strengthening and the multiplicity estimate below.

\subsubsection*{Multiplicities of unit residues}

For every fixed sufficiently small \(\nu>0\), \[
 \sum_{c_x\ge Xp^\nu}c_x=O_\nu(Np^{-c_\nu+o(1)})=o_\nu(N)
 \tag{B.0.1}\label{three:eq:B.0.1}
\] for some \(c_\nu>0\). Also \[
 \sum_{x\text{ unit}}\min(c_x,J)
 \ll(NJ)^{2/3}L^{5/2},\qquad1\le J\le X.
 \tag{B.0.2}\label{three:eq:B.0.2}
\] Thus all but \((o(N))\) positions are units with stocks at least
\((X/L^8)\), and their upper stocks can be taken as \((Xp^{o(1)})\), by
the usual diagonal choice in \eqref{three:eq:B.0.1}.

Proper-subgroup equality at orders \((pq,p^2,p,q)\) gives
\((O(M+p^2)=o(N))\) nonunits. The general complete-interval cap gives \[
 \max_{x\text{ unit}}c_x<11\max(N/p,N^{2/3})\le11M.
 \tag{B.0.3}\label{three:eq:B.0.3}
\] The capped-copy proof of \eqref{three:eq:B.0.2} is the prime-height averaging
argument used above: at stock layer \(h\),
take heights \((V\asymp(N^2/h)^{1/3})\), apply the dense integer
subset-sum theorem to \((CL^{3/2}V^2/N)\) distinct prime heights,
exclude the two prime divisors of \(N\), average the unit charts, and
sum the resulting \((O(L^{5/2}(N^2/h)^{1/3}))\) type bound.

\subsubsection*{1. The two pair alternatives and fixed-class
exceptions}

Write \(m=N/\ell\), where \(\ell=p\) or \(q\). Suppose two distinct unit types
occur at least \(U\) and \(V\) times, respectively, with \(UV>N\) and
\(U,V\le\lceil m/2\rceil\). For \(\ell=p\) assume \(U\ge X\) and, if
\(q>p^2\), also \(U\ge q\). For \(\ell=q\) assume \(q\le p^{2-\nu}\).
Then the pair satisfies at least one of the following alternatives.

\begin{enumerate}
\def\labelenumi{\arabic{enumi}.}
\tightlist
\item
  a full positive primitive unit ratio, denominator \((<N/U)\),
  numerator \((<N/V)\);
\item
  a positive primitive ratio modulo \(m\), denominator \((<m/U)\),
  numerator \((<m/V)\);
\item
  a signed primitive ratio in the other quotient, with coordinate
  product \((<2N/s^2)\), where \(s\) is the other prime.
\end{enumerate}

For \(\ell=q\), we will use this only when \((q\le p^{2-\nu})\). Then
the foreign product \((2q<p^2)\), ensuring unit coordinates after
division by \(p\). The proof is literally the two-prime version of the
prescribed-quotient proof: a negative full relation is tested by its
positive solutions; failure at the foreign prime supplies alternative 3,
while failure at \(\ell\) supplies a projected relation. A nonexact
negative projected relation is lifted using the inverse modulo
\(\ell b\); a nonunit inverse is again foreign. A nonexact positive
projected relation outside the claimed bounds is converted to a full
negative relation, whose residual projected obstruction contradicts
ordinary coprimality. Three consecutive positive solutions suffice in
the exact negative case, because only two distinct primes divide
\(N\).

For the primary quotient \(M=pq\), the following explicit proof handles
the repeated prime. All uses have \(U\ge X\), and also \(U\ge q\) if
\(q>p^2\). Put \(r=y/x\) and \[
 Q=\min(V,\lfloor X\rfloor,p^2-1).
\] The least circular gap among \(0,r,\ldots,Qr\) gives \[
 dr=\pm v\pmod N,\qquad d\le Q,\quad0<v\le N/(Q+1),\quad dv<N.
\] The numerator is within stock \(U\): if \(Q=V\) use \(UV>N\); if
\(Q=\lfloor X\rfloor\) use \(U\ge X\); if \(Q=p^2-1\) use
\(U\ge q=N/p^2\). The denominator is within \(V\) and is strictly below
\(p^2\).

If \(q\mid d\), then \(q\mid v\). Division by \(q\) and ordinary
reduction gives the foreign unit fraction modulo \(p^2\), with product
below \(p^2/q\); its coordinates are prime to \(p\) because their
product is below \(p^2\). If \(p\mid d\) instead, then \(p\mid v\) with
\textbf{exactly the same \(p\)-valuation one}, since \(d<p^2\) and \(r\)
is a unit modulo \(p^2\). After division and ordinary reduction we have
a signed projected relation \[
 br=\pm a\pmod M,\qquad pb\le V,\quad pa\le U,\quad ab<q,
\] with both coordinates full units. In particular neither coordinate
can acquire a factor \(q\) after reduction.

Otherwise reduce the full relation in unit coordinates. For a positive
full relation, if \(v\ge N/V\), take \(1\le i\le v\) with
\(di\equiv N\pmod v\) and use counts \(i,(N-di)/v\) in chart \(d/x\).
They are positive and fit the stocks. Reversing the roles gives
\(d<N/U\). Thus every surviving full positive relation has the required
smaller rectangle.

For a full negative relation, take \(1\le k\le d\) with
\(vk\equiv N\pmod d\) and put \(l=(N-vk)/d>0\). Then \(kr=l\pmod N\) and
\(vk+dl=N\). A unit \(k\) is a witness. If \(q\mid k\), then
\(q\mid l\), and the product \(kl<N\) gives the foreign alternative.
Otherwise \(p\mid k,l\). If \(l>v\), try \((k+d,l-v)\). Its first
coordinate is prime to \(p\); it is either a full unit, giving a
witness, or divisible by \(q\), giving a foreign fraction of product
below \(2N/q^2\). If \(l\le v\), divide the original pair by \(p\).
Since \(k\le d<p^2\), their \(p\)-valuations are exactly one; the
resulting positive projected relation has full-unit coordinates,
\(pb\le V\), \(pa\le U\), and \(ab<q\) as above.

It remains to process such a signed projected relation, writing an
integer representative as \[
 br=\pm a+tM.
\] Here \((a,b)=1\), all coordinates are full units, and \((t,b)=1\)
follows from the relation. If \(p\mid t\), it is a full relation. The
positive case uses the preceding positive test. In the negative case
\(3ab<N\); among the first three positive solutions of \(ak+bl=N\), at
most one first coordinate is divisible by each of \(p,q\). A unit
solution therefore supplies the witness with counts \(a,b\).

Suppose \(p\nmid t\). For the negative sign choose \(1\le k<pb\) with
\(tk\equiv1\pmod {pb}\). Then \(ak\equiv M\pmod b\), so \[
 l=(M-ak)/b>0,\qquad kr=l\pmod N,
 \qquad k(pa)+l(pb)=N.
\] Positivity follows from \(ab<q\). The counts \(pa,pb\) fit. The
chosen \(k\) is prime to \(p\); a factor \(q\) supplies the foreign
alternative by \(kl<N\), and otherwise it is a witness.

For the positive sign, suppose \(b\ge M/U\). Choose \(1\le k<pb\) with
\(tk\equiv-1\pmod {pb}\) and put \[
 w=(M-ak)/b>0.
\] Then \(kr=-w\pmod N\), \(k<V\), \(w\le U\), and \(kw<N\). A factor
\(q\) of \(k\) supplies the foreign alternative; otherwise \(k,w\) are
full units and coprime (a common factor divides \(M=ak+bw\)). Apply the
full negative test just given. A failure divisible by \(q\) is foreign.
Its only remaining obstruction has positive coordinates \(k_1,l_1\),
divisible by \(p\), with \[
 k_1\le k,\quad l_1\le w,\quad k_1r=l_1\pmod N.
\] After division by \(p\), \[
 0<k_0\le k/p<b,\qquad0<l_0\le w/p<M/(pb),
 \qquad ak_0\equiv bl_0\pmod M.
\] Both products are less than \(M\), because \(ak_0<ab<q\) and
\(bl_0<M/p=q\). Hence they are equal as ordinary integers, forcing
\(b\mid k_0\), impossible. \textbf{No unit assumption on these last
divided coordinates is needed:} the contradiction is purely integral, so
even a hypothetical second factor of \(p\) would not create an omitted
branch. This observation also justifies reversing the projected
relation, where its new denominator need not be below \(p\). Reversal
gives \(a<M/V\).

Every foreign fraction produced above has product \(<2p^2/q<2p<p^2\), so
its coordinates remain units modulo \(p^2\) after ordinary reduction.
This completes the primary alternatives with all valuation and shift
cases explicit.

For a fixed unit type and a fixed class in the prescribed quotient
\(m\), alternatives 1 and 3 account for at most \[
 F_m(U,V)\ll
 \begin{cases}
 1+N^2/(UV M)+L,&m=M,\\
 1+N^2/(UVp^2)+(1+q/p)L,&m=p^2.
 \end{cases}
 \tag{B.1.1}\label{three:eq:B.1.1}
\] Indeed full primitive rays have equal slope modulo \(m\), so
consecutive determinant triangles have area at least \((m/2)\). In the
foreign quotient, the common modulus is \(p\); a dyadic product
rectangle of area \(H\) contains \((O(1+H/p))\) signed rays of a fixed
slope. The two projections determine the full residue, since
\(\operatorname{lcm}(p^2,pq)=N\).

\subsubsection*{2. A secondary class cannot be
dominant}

Fix \(\nu>0\) and suppose \[
 q\le p^{2-\nu}.
 \tag{B.2.1}\label{three:eq:B.2.1}
\] Then a positive proportion of the positions lies outside each class
modulo \((m=p^2)\), with constants depending on \(\nu\).

Here the kernel is the coprime prime \(\ell=q\). We give the checks that
permit the \hyperref[three:AA:dominant]{dominant-class argument of Part AA},
without a balance assumption.

Suppose a class contains \((N-o(N))\) positions, normalized to
\((1\pmod m)\). Its unit lifts are indexed by
\((g\in\mathbb F_\ell^\times)\). By \eqref{three:eq:B.0.3}, the number of lifts with
stock at least \(\ell\) is \(\gg p\): the smaller stocks contribute at
most \(\ell^2=o(N)\). At most \(\ell/p=o(p)\) inverse offsets in
\([1,\ell-1]\) are nonunits. Thus every lift has stock \((<m)\), using
the two-lift certificate with counts \((m-(\ell-u),\ell-u)\).
Consequently all but \((o(\ell))\) lifts have stock \(((1-o(1))m)\);
call these rich.

For every ordinary exterior position, meaning one not divisible by
\(\ell\), its positive projected height \((r\in[2,m-2])\) satisfies
\((r=o(m))\), and its stock satisfies \((rc_r<m)\). The certificates are
those of the cited dominant-class proof. The choices of a multiplier in
an interval of length \(\ell\) discard only \((O(\ell/p)=o(\ell))\)
additional nonunit choices, leaving a rich row. The opposite class
contributes at most one position per absent opposite row. The low
exterior count in each row is less than \((5m/6)\), by the dense
subset-sum argument. Its formerly balance-dependent large-height check
is now \[
 \frac{m}{\ell L^C}\ge\frac{p^\nu}{L^C}\longrightarrow\infty,
\] which is stronger than needed.

Positions having projected height divisible by \(\ell\) have no low row.
For a fixed nonzero residue modulo \(\ell\), their count is \[
 o((m/\ell)^2)=o(m)=o(\ell^2),
\] because \(\ell>p\) and \(m=p^2\). The exact row counting from the
cited proof therefore remains valid: in a good row, the low interval and
successive largest invisible heights give total position count at most
\((m-3)\); in a bad row, the \((5m/6)\) bound leaves a fixed margin. The
subgroup of order \(\ell\) contributes at most \(\ell-1\) positions. All
nonmultiples of \(\ell\) together number at most \((\ell-1)m\), whereas
full length and the subgroup equality at order \(m\) require at least
\((\ell-1)m+1\). This contradiction proves secondary dispersion.

No precise boundary computation enters this secondary assertion; its
power separation \(m/\ell\ge p^\nu\) supplies the dense-bin margin used
here.

\subsubsection*{3. Growing families of
classes}

The primary dispersion strengthens to a positive proportion outside any
\(D_1=\lfloor p^{1/10}\rfloor\) classes modulo \(M\). Under \eqref{three:eq:B.2.1},
secondary dispersion strengthens to a positive proportion outside any
\(D_2=\lfloor p^{\nu/10}\rfloor\) classes modulo \((p^2)\).

Here is the full row reduction. If \(D\) classes carry \((N-o(N))\)
positions, retain classes with mass at least \((N/(DL))\). Write
\(m=N/\ell\) and \[
 H=\left\lfloor\frac{m}{2DL}\right\rfloor,
 \qquad B_0=\lceil 3DL\rceil,
 \qquad R_0=\lceil 6D B_0^2\rceil.
\] Each retained class has \(\gg\ell/(DL)\) lifts of stock at least
\(H\). Its stocks are \(<m\): for the primary kernel every nonzero
inverse below \(p\) is legal; for the secondary kernel the rich
alternatives outnumber the \(O(q/p)\) forbidden inverses. Formula
\eqref{three:eq:B.1.1} is \(o(\ell/(DL))\), because its relevant ratios are
respectively \[
 D^3L^3/q=o(1),
 \qquad (q/p^2)D^3L^3+D L^2/p=o(1).
\] Thus every two retained classes have a positive projected ratio with
coordinates at most \(B_0\). The ratios to a reference agree over the
ordinary rationals, since \(B_0^3<m\).

Make one row for each unit lift of the reference, assigning each type to
its rational full lift in that row. Omit stocks below \(2R_0+2\),
costing \(O(D\ell R_0)=o(N)\). In a row with count at least \(m/2\),
start with a pivot of stock at least \(m/(2D)\), append classes until
their relative denominator lcm first exceeds \(4D\), or until
exhaustion. All primitive positive weights are at most \(R_0\), and
their integer sums contain \([ R_0^2,\ W-R_0^2 ]\), where \(W\) is their
total weight.

We have \(R_0^2=o(m)\) and \(\ell R_0=o(m)\). A participating class
supplies an alternative lift whose inverse offset \(u<\ell\) is a full
unit. If \(W\ge m+R_0^2\), represent \(m-(\ell-u)w\) in the low row and
add \(\ell-u\) alternative copies, obtaining \(N\). Thus \(W<m+R_0^2\).
A stop at lcm \(>4D\) would already give pivot weight \(>2m\),
impossible. Each row therefore contains at most \(m+o(m)\) positions.

Their total is \(N-o(N)\), so all but \(o(\ell)\) rows have count
\((1-o(1))m\). Since the aligned weights are distinct,
\(W\ge2T-\max c_x\); hence each such row has a stock \((1-o(1))m\).
Apply the pair lemma at \(\lceil m/2\rceil\). Positive projected
coordinates are strictly below two, so distinct classes cannot use that
alternative. Formula \eqref{three:eq:B.1.1} permits only \[
 O(1+L)\quad\hbox{or}\quad O(1+q^2/p^2+(q/p)L)
\] partners in a fixed other class. These are \(o(\ell/D)\) in the
respective ranges. One class with more than this number of near-full
lifts therefore contains all near-full lifts, and has \(N-o(N)\) mass,
contrary to the corresponding one-class dispersion.

\subsubsection*{4. Power bounds for both individual
classes}

The primary class bound is \[
 \max_{A\pmod M}\#S_A\ll Np^{-\beta_1},\qquad \beta_1=1/100.
 \tag{B.4.1}\label{three:eq:B.4.1}
\] Under \eqref{three:eq:B.2.1}, the secondary class bound is \[
 \max_{A\pmod {p^2}}\#S_A\ll_\nu Np^{-\beta_2},
 \qquad \beta_2=\nu/100.
 \tag{B.4.2}\label{three:eq:B.4.2}
\] The exponents are intentionally conservative.

For either quotient write \(B=p^\beta\), and suppose a class has at
least \(N/B\) positions. The two-lift cap gives stocks below \(m\). It
has a set \(E\) of \(\gg\ell/B\) rich lifts of stock at least
\(U=\lfloor m/(3B)\rfloor\). Reserve them. Discard types below \[
 J_0=\lceil\ell B^3\rceil.
\] Their mass is \(o(N)\) by \eqref{three:eq:B.0.2}; in the secondary case
\(J_0^2/N\le p^{-\nu+6\beta}\). For each remaining type \(y\) outside
the distinguished class put \(V=\min(c_y,\lfloor m/4\rfloor)\). We have
\(UV>N\), and \eqref{three:eq:B.1.1} is \(o(|E|)\). Some rich lift therefore supplies
\[
 y/A=s/a\pmod m,\qquad1\le a\le4B,\quad1\le s<m/V.
 \tag{B.4.3}\label{three:eq:B.4.3}
\] Types with \(c_y\ge m/4\) occupy \(O(B)\) selected classes. All
others satisfy \(s c_y<m\). For each denominator \(a\), put the
remaining types into their unique low rows. Each row has at most one
type per height and therefore \(O(mL)\) positions.

\paragraph*{Good rows: the primary, repeated
kernel}

Normalize the distinguished class to \(g_i=1+iM\), with rich index set
\(E\subset\mathbb F_p\). A row is chart \(a/g_t\). A rich lift \(g_i\)
has digit \(a(i-t)\) above its common height \(a\). Put
\(e_*=\lceil16BL^2\rceil\). For \(e\le e_*\), \(k=(a,e)\), a good row
has a \(v\) satisfying \[
 1\le v\le p/(3k),\quad(v,k)=1,\quad va\equiv kM\pmod e,
 \quad t-\frac{k}{av}\in E\pmod p.
 \tag{B.4.4}\label{three:eq:B.4.4}
\] Choose \(v(a/k)\equiv M\pmod{e/k}\) and impose \(v\equiv1\pmod t\)
for each prime \(t\mid k\) with \(t\nmid e/k\). The Chinese remainder theorem
gives one residue class of modulus dividing \(e\). Its members are coprime to
\(k\), since \(M=pq\) and \(e<p\). As \(ke=o(p)\), the indicated interval
contains \(\gg p/(ke)\) members, hence \(\gg p/(ae)\). Their
images \(-k/(av)\) form a set \(C\) of that size. Every nontrivial
additive Fourier coefficient of \(C\) is \(O(\sqrt p L)\), by completion
of the progression and the complete Kloosterman bound for \(1/v\).
Additive Parseval gives \[
 \sum_t\left(|E\cap(t+C)|-|E||C|/p\right)^2\ll pL^2|E|.
\] Thus \(O(Ba^2e^2L^2)\) rows fail for this \(e\). Summing over \(e\)
and \(a\), all bad rows cost \(O(B^7L^9M)=o(N)\).

\paragraph*{Good rows: the secondary, coprime
kernel}

Here \(\ell=q,m=p^2\), and rows are the CRT charts
\(a/A\pmod m,t\pmod q\). The condition is \[
 1\le v\le q/(3k),\quad(v,k)=1,\quad p\nmid v,
 \quad va\equiv km\pmod e,
 \quad a-mk/v\in tE\pmod q.
 \tag{B.4.5}\label{three:eq:B.4.5}
\] Choose the residue class as after \eqref{three:eq:B.4.4}, with \(m=p^2\)
in place of \(M\). The progression retains \(\gg q/(ae)\) entries after excluding
multiples of \(p\). Its nonprincipal multiplicative character sums under
the fractional-linear map are \(O(\sqrt q L)\): complete the full
progression, and subtract its subprogression of multiples of \(p\); each
is a standard nondegenerate mixed Weil sum after completion.
Multiplicative Parseval gives the same \(O(Ba^2e^2L^2)\) bad-row bound.
Their total mass is \(O(B^7L^9m)=o(N)\).

\paragraph*{Eliminating large numerator
bins}

Select all projected classes in \eqref{three:eq:B.4.3} with \(s\le2B^2L^3\). There are
\(O(B^3L^3+B)=o(D_i)\) of them. In a remaining good row, a bin
\(H\le s<2H\) with fewer than \(m/(BL^2)\) positions contributes only
\(O(N/L)\) in total. For a larger bin, its maximum stock is
\(\mu\le m/H\). The dense integer subset-sum reduction gives an
\(e\le8m/T\le e_*\), and divided sums containing an interval whose lower
loss satisfies \[
 \lambda'\ll BHL^3/e^2=o(m/e),
\] and whose total exceeds \(a m/e\) by a factor tending to infinity.
Thus the actual weight \(km-va\), supplied by \eqref{three:eq:B.4.4} or \eqref{three:eq:B.4.5}, is
available.

The selected rich lift has height \(a+jm\), \(j=-k/v\pmod\ell\).
Choose \(1\le u\le v\) with \(uk\equiv\ell\pmod v\), and put
\(z=(\ell-uk)/v\). In the primary case \(u<p\), so it is a unit. In the
secondary case, if \(p\mid u\), replace \(u\) by \(u+v\) and \(z\) by
\(z-k\); \(p\nmid v\) and \(v\le q/(3k)\) ensure that the replacement is
a full unit and \(z-k>0\). We have \(ua<m\) (in the secondary case use
\(qa=o(m)\)), so the lift's actual height is \(ua+zm<N\). The low sum
scales without wrap, and \[
 u(km-va)+v(ua+zm)=\ell m=N.
\] There are enough reserved copies of the chosen lift since \(v<\ell\ll U\). This
contradiction shows that all but \(o(N)\) positions lie in the selected
\(o(D_i)\) classes, contradicting Section 3. This proves
\eqref{three:eq:B.4.1}--\eqref{three:eq:B.4.2}.

\subsubsection*{5. Full positive relations at a stock
band}

Fix a band \(Y\le c_x<2Y\), \(Y\ge Xp^\nu\), and put \[
 R=N/Y,\qquad B_1=M/Y.
\] At a fixed type, full positive primitive unit relations of height
\(<R\) number at most \[
 E(Y)\ll p^{o(1)}\{1+B_1^2+R^3/N+R^{3/4}\}.
 \tag{B.5.1}\label{three:eq:B.5.1}
\] This is the general physical denominator-grouping lemma of the
semiprime proof, with cutoff \(N/p=M\). The integer interval,
exterior Farey order \(<p\), and divisor congruence arguments depend
only on the least prime and \(N\le p^4(1+O(1/p))\), so apply here.
Explicitly group denominators of full fractions by \(t\) numerators,
obtain an interval with start \(O(QP)\) and endpoint \(\gg Y(Q+tP)\);
groups ending below \(CM\) cost \(O(B_1^2)\). In the others the exterior
test at order \(O(N/U)<p\) gives the congruence
\(s d a_0\equiv kN\pmod {d_0}\). Divisor summation gives
\(O(R^3/N+R^{3/4})p^{o(1)}\).

The bound is a power saving relative to \(R\), since \[
 B_1/p\le p^{-\nu+o(1)},\qquad R^2/N\le p^{-2\nu},\qquad R\ge p/11.
\] Fractions arising from a smaller virtual cap shrink to the actual
bounds \(<R\): otherwise the original stock \(Y\) completes \(N\) by the
full positive padding certificate. Thus \eqref{three:eq:B.5.1} controls both
prescribed-quotient tests.

\subsubsection*{6. Positive fraction boxes}

\paragraph*{6.1 The primary product
box}

Suppose fractions modulo \(M\) are in a box with \[
 AD\le C B_1,\qquad D\le C B_1,
\] and all associated types have stock \(Y\). Their number is \[
 O(p^{o(1)}B_1)+p^{1+o(1)}B_1^{3/4}.
 \tag{B.6.1}\label{three:eq:B.6.1}
\] Here is the two-row argument with the repeated-prime check. Assign
each type to its unique full lift of the projected reference, giving
\(p\) rows. In two rows, partition their common labels by the gcd with
a chosen numerator and clear denominators. Their primitive weights have
maximum \(W=O(B_1^2)\). As \[
 B_1^2\le q p^{-2\nu},\qquad
 B_1^2=o(X),\qquad B_1^2=o(Y),
\] the two-row lifting lemma applies. In detail set \[
 h_0=1+\lceil(W^2+pW)/M\rceil,\qquad V=\lfloor p/(4h_0)\rfloor.
\] A Farey approximation to an alternative digit gives coprime \(v,s\),
\(v\le V\), \(s\le2p/V\), \(vs\le p/2\), and \(v j=\pm s\pmod p\). The
two rows supply the two signs, because \(M^2=0\pmod N\); their inverse
transition has opposite digit. Every \(v<p\) is a full unit. Choose
\((h\in[h_0,h_0+s)\)) with \(vh\equiv p\pmod s\), and \(l=(p-vh)/s\). If
\(Y\sum w_i\ge200M\), the low row represents \(hM-lw_i\); scaling by
\(v\) and adding \(l\) alternatives of actual height \(vw_i+sM\) gives
\(N\). All bounds used here follow from \(Y\ge200\max(W,p)\) for large
\(p\).

Thus in each numerator-divisor part \(\sum w_i<200B_1\). This bounds the
number of common labels of two rows by \(p^{o(1)}\sqrt{B_1}\). There are
\(O(B_1)\) possible fraction columns. If column \(j\) has \(t_j\) rows,
double-count \(\sum_j\binom{t_j}{2}\), then use Cauchy--Schwarz. This
gives \eqref{three:eq:B.6.1}. All denominator lcms are full units; their prime factors
come from coordinates below \(p\).

For \(B_1\le p^\kappa\), use \eqref{three:eq:B.4.1} instead: all positive ratios to an
type occupy \(O(\max(2,B_1)^2)\) classes, so their band count is \[
 O(Rp^{2\kappa-\beta_1}).
 \tag{B.6.2}\label{three:eq:B.6.2}
\]

\paragraph*{6.2 The secondary raw
square}

Under \eqref{three:eq:B.2.1}, put \(B_2=p^2/Y\). Positive ratios modulo \(p^2\), with
both coordinates \(O(B_2)\), have at most \[
 p^{o(1)}\{q B_2^2/p+q\sqrt{B_2}\}
 \tag{B.6.3}\label{three:eq:B.6.3}
\] physical types in the band, provided \(B_2\ge2\). This is a
\textbf{raw square} estimate; it needs no second reference.

There are \(O(B_2^2)\) fraction classes. Discard those having at most
\(2+\lfloor(q-1)/p\rfloor\) eligible lifts, at the first cost in
\eqref{three:eq:B.6.3}. The other classes have a legal alternative inverse in every
row, since only multiples of \(p\) below \(q\) are forbidden. Clear
denominators in a row, after the partition by the gcd with the chosen numerator. At a
first crossing \(\sum w_i\ge4B_2\), the maximum weight is \(O(B_2^2)\),
including the first pair, and \[
 qB_2^2/p^2\le p^{-2\nu},\qquad B_2^4/p^2\le p^{-4\nu}.
\] Hence ordinary padding starts at \(o(p^2)\) and ends beyond \(2p^2\).
If \(u<q\) is the full-unit inverse of an alternative digit, it contains
the target \[
 p^2-(q-u)w_i=(1-o(1))p^2.
\] Scale by \(u\) and add \(q-u\) alternatives to get \(N\). Thus the
crossing is impossible, and a row has at most \(p^{o(1)}\sqrt{B_2}\)
distinct primitive weights. Sum over at most \(q\) rows, proving
\eqref{three:eq:B.6.3}.

Its ratio to \(R=qB_2\) is \(p^{o(1)}(B_2/p+B_2^{-1/2})\); here
\(B_2\le p/\sqrt q\,p^{-\nu}<p^{1/2}\). For \(B_2\le p^\kappa\),
including \(Y\ge p^2/2\), use \eqref{three:eq:B.4.2} and the bounded virtual ratio cap
instead. This gives \(O_\nu(Rp^{2\kappa-\beta_2})\). Consequently, for a
sufficiently small fixed \(\kappa<\beta_2/4\), \textbf{all secondary
positive alternatives have \(O(Rp^{-c})\) neighbours per type}.

\subsubsection*{7. The asymmetric simultaneous-exception
graph}

Let \(\mathcal D\) contain the unit ratios having signed primitive
representations with \[
 ad\le Cq\pmod M,
 \qquad uv\le Cp^2/q\pmod {p^2},
\] with unit coordinates in the relevant quotients. If each member of a
set \(\mathcal V\) has at most \(E\) other members with ratio outside
\(\mathcal D\), then \[
 |\mathcal V|\ll L^2(E+1)+\sqrt q\,p^{o(1)}.
 \tag{B.7.1}\label{three:eq:B.7.1}
\]

To prove this, choose a first type and partition its
\(\mathcal D\)-neighbours by sign and dyadic box in the \textbf{smaller
product} representation modulo \(p^2\). Put \(A_0=Cp^2/q\). A box has
area \(O(A_0)\). Choose a second fraction \(a_0/d_0\) in it. A remaining
fraction \(a/d\) whose ratio to this fraction is again short satisfies \[
 e a d_0\mp c d a_0=t p^2,\qquad ce\le A_0.
\] Here \(t=O(p^2/q^2)=O(1)\). If \(t\ne0\), then \(\max(c,e)\gg q\) and
\(\min(c,e)=O(p^2/q^2)=O(1)\). Fix the smaller coordinate and \(t\);
reduction modulo \(a_0\) gives \(O(1)\) numerator choices, and the
denominator divides a fixed nonzero integer of polynomial size, giving
\(p^{o(1)}\) choices. If \(t=0\), ordinary cancellation gives only
\(O(\sqrt{A_0}p^{o(1)})\) fractions, by the two numerator/denominator
gcds and the comparable box coordinates.

For each fixed projection modulo \(p^2\), the representations modulo
\(M\) have fixed slope modulo \(p\) and product \(O(q)\), so permit
\(O((1+q/p)L)\) full lifts. Thus the surviving full type count is \[
 \sqrt{p^2/q}(1+q/p)p^{o(1)}=O(\sqrt q\,p^{o(1)}).
\] The discarded exceptions cost \(O(L^2(E+1))\). This proof is uniform
down to \(q>p\); no assumption \(q/p\to\infty\) was made.

\subsubsection*{8. Completing every high-stock
band}

Fix \(\nu>0\), sufficiently small. All power-saving parameters below may
depend on \(\nu\).

\paragraph*{\texorpdfstring{Near the quadratic boundary:
\((q\ge p^{2-\nu})\)}{Near the quadratic boundary: (q at least p to the power (2-nu))}}

Then \(Y\ge Xp^\nu>\max(p^2,q)\). We prove explicitly that a fixed class
modulo \(p^2\) contains at most one such type. For two distinct unit
types \(x,y\) in the class write \[
 r=y/x=1+d p^2\pmod N,
 \qquad u=[d^{-1}]_q\in[1,q-1].
\] In chart \(u/x\) their heights are \(u,u+p^2\), since \[
 ur=u+p^2\pmod N.
\] The reverse ratio has offset \(d'=-d/r\pmod q\), whose inverse is \[
 v=[-u-p^2]_q\in[1,q-1].
\] In particular \[
 u+v=kq-p^2,\qquad1\le k\le p^\nu+2<p.
 \tag{B.8.1}\label{three:eq:B.8.1}
\] Whenever \(p\nmid u\) and \(u>q-p^2\), the two positive counts \[
 A_u=p^2-q+u,\qquad B_u=q-u
\] are at most \(\max(p^2,q)\le Y\), and \[
 A_u u+B_u(u+p^2)=N.
 \tag{B.8.2}\label{three:eq:B.8.2}
\] The multiplier is a full unit because \(u<q\) and \(p\nmid u\). The
same certificate holds for \(v\) in the reverse orientation.

If \(q\le p^2\), positivity is automatic in both orientations. Both
certificates could fail only if \(p\mid u,v\), which by \eqref{three:eq:B.8.1} would
force \(p\mid k\), impossible. If \(q=p^2+a>p^2\), an orientation fails
only for \(p\mid u\) or \(u\le a\). If \(u\le a\), equality \(u=a\)
would give \(v=0\), impossible, and hence \(u,v<a\) with \(u+v=a\). If
\(u>a\) is divisible by \(p\), then \(v=q+a-u>a\) and
\(v\not\equiv0\pmod p\), because \(2a\not\equiv0\pmod p\); the reverse
certificate succeeds. Thus the only remaining case has \(1\le u<a<p\)
and \[
 ur=u+p^2\pmod N,
 \qquad u+p^2<q.
\] Its two coordinates are coprime full units and their product is less
than \(N\). Choose \(1\le h\le u+p^2\) with \(uh\equiv N\pmod {u+p^2}\)
and put \(l=(N-uh)/(u+p^2)\). Then \(h<q\), \(0<l<q\), and in chart
\(u/x\) these counts give \(N\). Both stocks suffice. This proves the
fibre assertion.

The foreign projected alternatives therefore cost only \(O((p^2/q)L)\)
neighbours per type, a power saving compared with \(R\ge p/11\).
Together with \eqref{three:eq:B.5.1}, all nonprimary-positive edges have degree
\(E=o(R)\), with a power saving. For large \(B_1\), choose a type,
split its positive neighbours by dyadic numerator/denominator boxes, and
choose a second fraction in each box. A pair of positive descriptions and
\(B_1^3<M\) make ordinary cancellation legitimate. The surviving box has
product at most \(4B_1\), after the two gcd factors, so \eqref{three:eq:B.6.1} gives
\(o(R)\) survivors. For small \(B_1\), use \eqref{three:eq:B.6.2}. The whole band has
\(o(R)\) types, with a power saving.

\paragraph*{\texorpdfstring{Away from the boundary:
\((q\le p^{2-\nu})\)}{Away from the boundary: (q at most p to the power (2-nu))}}

Use both prescribed-quotient tests, clipping the second virtual stock at
\(\lceil p^2/2\rceil\) if necessary. Its squared stock still exceeds
\(N\) by a power of \(p\). Every pair is full positive, primary
positive, secondary positive, or belongs to \(\mathcal D\). By Sections
5 and 6.2, full and secondary positive alternatives have at most
\(E=o(R)\) neighbours at every vertex, with a power saving. The residual
term in \eqref{three:eq:B.7.1} is also a power saving compared with \(R\), because \[
 \sqrt q\,p^{o(1)}/R\le11p^{-\nu/2+o(1)}.
\]

The following two applications of \eqref{three:eq:B.7.1} avoid a hidden colour
assumption. Fix a type \(x\). Partition its primary-positive
neighbours by dyadic boxes of their fractions relative to \(x\). Inside
one such box \(V\), fix any \(y\in V\). A member \(z\in V\) joined to
\(y\) by a primary-positive relation has two positive descriptions in
the \textbf{same coordinate box}. Since \(B_1^3<M\), cancellation yields
a product box \(AD\le4B_1\), after divisor parts. Thus \eqref{three:eq:B.6.1} bounds
its number by \(K=o(R)\), for \(B_1\ge p^\kappa\). For smaller \(B_1\),
\eqref{three:eq:B.6.2} directly bounds the entire neighbourhood.

Every \(y\in V\) has at most \(K+E\) neighbours inside \(V\) outside
\(\mathcal D\). Apply \eqref{three:eq:B.7.1} to \(V\), then sum over \(O(L^2)\) boxes.
This shows that \textbf{the entire primary-positive neighbourhood of
\(x\)} is \(o(R)\), with a power saving. Finally every vertex of the
full stock band now has only \(o(R)\) edges outside \(\mathcal D\); a
second application of \eqref{three:eq:B.7.1} gives \(o(R)\) vertices in the band.

Keeping the fixed powers in these estimates gives
\(O(Rp^{-c_\nu+o(1)})\) types in every band. Multiplying by \(2Y\) and
summing \(O(L)\) bands proves \eqref{three:eq:B.0.1}.

\renewcommand{\thesubsection}{\thesection.C}
\subsection{Uniform class dispersion at order
\texorpdfstring{$pq^2$}{pq²}}\label{three:C}
We bound the multiplicity of each class modulo \(q^2\) and modulo \(pq\) for sequences in \(C_{pq^2}\).

Let \(p<q\) be sufficiently large primes and

\[
 N=pq^2,\qquad M_0=q^2,\qquad M_1=pq,
 \qquad q^2<p^3+p.
\]

We may assume \(q>2p\) when proving the statements below: the theorem of Section~\ref{three:balanced} already gives
equality for \(p<q<2p\). In fact the argument below applies throughout
\(q>2p\), without a fixed power separation. A sequence is \emph{free} if
no unit chart contains a nonempty subsequence of actual positive heights
summing to N. Stocks count original positions.

The proved prime, prime-square, and new semiprime theorems on the proper
subgroups give

\[
 \#\{p\mid x\}\le q^2-1,\quad
 \#\{q\mid x\}\le pq-1,\quad
 \#\{M_i\mid x\}\le N/M_i-1.                 \tag{C.0.1}\label{three:eq:C.0.1}
\]

Multipliers on these subgroups lift to full units by CRT. In particular
nonunits total \(O(N/p)\). The general complete-interval cap (Lemma~\ref{gen:unitcap}) gives every unit stock \(O(q^{2} )\). The clipped-copy
estimate (Section~\ref{sem:proof}, Part E, §2) applies with the same proof: at
most the two primes p,q are nonunit prime heights, so

\[
 \sum_{x\in(\mathbb Z/N\mathbb Z)^\times}\min(m_x,J)
 \ll (NJ)^{2/3}\log^{5/2}(2N),\qquad 1\le J\le\sqrt N. \tag{C.0.2}\label{three:eq:C.0.2}
\]

\subsubsection*{1. Two quotient pair lemmas, with no balance
assumption}

Take \((\ell,M)=(p,M_0)\) or \((q,M_1)\). Suppose distinct units \(x,y\) occur at least \(U\) and \(V\) times,
respectively, where \(U,V\) are positive integers with \(UV>N\) and
\(U,V\le\lceil M/2\rceil\). Let \(r\equiv y/x\pmod N\). At
least one of the following holds, in positive reduced coordinates:

\begin{enumerate}
\def\labelenumi{\arabic{enumi}.}
\tightlist
\item
  A positive full relation \(r=v/d\) mod N, with \(d<N/U\), \(v<N/V\),
  and full-unit coordinates.
\item
  A positive projected relation \(r=a/b\) mod M, with \(b<M/U\),
  \(a<M/V\), and coordinates prime to M.
\item
  A signed foreign relation:

  \begin{itemize}
  \tightlist
  \item
    for \(M=M_{0} \), modulo \(M_{1} \) with coordinate product \(<2p\);
  \item
    for \(M=M_{1} \), modulo \(M_{0} \) with coordinate product \(<2q^{2} /p\).
  \end{itemize}
\end{enumerate}

All foreign coordinates are units for their indicated modulus.

\textbf{Proof.} The proof of Lemma~\ref{three:bal:pairnew} works for both choices. Here are the checks which remove its
balanced-prime restriction. From the least circular gap among
\(0,r,\ldots,Vr\) obtain \(dr=\pm v\) mod N with \(d\le V\),
\(v<N/\)\((V+1)\)\(<U\), and \(dv<N\). A common foreign prime t divides
both coordinates and, after division, gives coordinate product
\(<N/t^{2} \). The resulting coordinates are units for the foreign quotient:
if its remaining prime divided both, their product would be at least
\(q^{2} \) in the foreign \(M_{0} \) case, or at least \(p^{2} \) in the foreign
\(M_{1} \) case; these contradict respectively \(2q^{2} /p<q^{2} \) and \(2p<p^{2} \).
Ordinary gcd reduction preserves the congruence.

If \(\ell\) divides both coordinates, division by \(\ell\) gives \(br\equiv\pm a\pmod M\) with
\(\ell b\le V\), \(\ell a\le U\), and \(ab<M/\ell\). For \(\ell=q\) both coordinates are less than \(p\), so both are full units.
For \(\ell=p\) only coprimality to \(q\) is required.

The full positive test gives the two bounds of alternative 1. For the
negative full test solve \(vk+dl=N\) with \(1\le k\le d\), \(l>0\). A unit k
is a witness. A foreign divisor yields alternative 3 because \(kl<N\).
Otherwise \(\ell\) divides both \(k\) and \(l\). If \(l>v\), replace the solution by
\((k+d,l-v)\). Its first coordinate is prime to \(\ell\) and its product is less than \(2N\), so it gives a witness or a foreign relation.
If \(l\le v\), division by \(\ell\) gives a positive projected relation with \(\ell b\le V\) and \(\ell a\le U\).

For a projected relation write \(bR=\pm a+tM\), where \(R\) represents \(r\).
If \(\ell\mid t\), the relation holds modulo \(N\) with full-unit coordinates.
In the negative case, \(3ab<N\) gives three positive solutions to \(ak+bl=N\).
At most two first coordinates are excluded by \(p,q\), so one is a unit.
If \(\ell\nmid t\), then \(\gcd(t,b\ell)=1\). In the negative case solve
\(tk\equiv 1\pmod{b\ell}\) with \(1\le k<b\ell\) and put \(l=(M-ak)/b>0\).
The identity \((\ell a)k+(\ell b)l=N\) uses the available stocks.
Since \(\ell\nmid k\), either \(k\) is a unit or a foreign prime divisor gives alternative 3.
In the positive case, if \(b\ge M/U\), solve \(tk\equiv-1\pmod{b\ell}\) and put
\(w=(M-ak)/b\). Then \(kr\equiv-w\pmod N\), \(k\le V\), \(w\le U\), and \(kw<N\).
The negative test gives a witness, a foreign relation, or a positive projected relation
\(b_0r\equiv a_0\pmod M\) with \(b_0<b\) and \(a_0<M/(\ell b)\).
In the last case \(ab_0=ba_0\) as integers, contradicting reducedness.
Reverse the positive relation for the numerator bound. This proves the claim. \(\square\)

For fixed y and a fixed \(M_i\) class, the full and foreign alternatives
account for at most

\[
 E_0(U,V)\ll 1+\frac{N^2}{UV M_0}+\log p,
 \qquad
 E_1(U,V)\ll 1+\frac{N^2}{UV M_1}+\frac qp\log p. \tag{C.1.1}\label{three:eq:C.1.1}
\]

Indeed the full fractions are fixed-slope rays modulo \(M_i\) in a
rectangle of area \(N^{2} /\)\((UV)\), giving the determinant bound. For the
foreign fractions the common modulus is q; split their hyperbolas into
dyadic boxes. The areas are \(O(p)\) and \(O(q^{2} /p)\), respectively. Thus
there are \(O(1)\) or \(O(1+q/p)\) rays per box. A foreign quotient
residue and the fixed \(M_i\) class determine the full type because
\(lcm(q^{2} ,pq)\)\(=N\).

\paragraph*{1.1 A useful exact same-fibre
fact}

Two distinct unit lifts of the same class modulo pq, each with at least
pq copies, give a witness for every \(p<q\).

Normalize one to 1, and write the other as 1+jpq, j\ensuremath{\ne}0 mod q. Since
\((pq)\)\ensuremath{^{2}} is divisible by N, swapping the types replaces j by \ensuremath{-}j. Choose
the orientation so \(b=[- j^{-1} ]q\) lies in {[}1,\((q- 1)\)/2{]}. For
v\ensuremath{\in}\{1,2\} put \(k=q- bv\). Both k are in {[}1,q\ensuremath{-}1{]}, and one is prime to
p (if \(p\mid b\) both are; otherwise at most one fails). Then \(kj=v\)
mod q, so the two actual heights in chart k are k and k+v pq. The counts
pq\ensuremath{-}b and b give

\[
 (pq-b)k+b(k+vpq)=pq(k+bv)=pq^2.
\]

This proves the fact. In particular a stock band above pq contains at
most one type in each pq class.

\subsubsection*{\texorpdfstring{2. No dominant class modulo
\(q^{2} \)}{2. No dominant class modulo q\ensuremath{^{2}}}}

There is an absolute \(c>0\) such that a free sequence of length N has
at least cN positions outside every unit class modulo \(M_{0} =q^{2} \). We
prove this by excluding a family with N\ensuremath{-}o(N) positions in a single
class.

We use the row argument of Section~\ref{aux:G:sub3} and the bounds \eqref{three:eq:L.7}--\eqref{three:eq:L.9}. Here the quotient is $M_0=q^2$, and we count all positions $x$ with $p\nmid x$, including multiples of $q$.

Normalize the class to 1 mod \(M_{0} \). Its p\ensuremath{-}1 ordinary lifts \(A_g\)
\((g\in F_p^*)\) have stocks \(a_g\). The general cap \(O(M_{0} )\), together
with dominance, supplies at least two lifts with stock \(\ge p\). A second
such lift and its inverse offset u\ensuremath{\in}{[}1,p\ensuremath{-}1{]} give the usual two-lift
witness unless \(a_g<M_{0} \). Here \(u<q\), so u is a full unit. Thus all
\(a_g<M_{0} \) and all but \(o(p)\) lifts have \(a_g=\)\((1- o(1))\)\(M_{0} \).

The proof of Lemma~\ref{aux:G:cap} and the height estimate immediately preceding it give, for every ordinary
exterior type of projected height \(2\le r\le M_{0} - 2\),

\[
 r=o(M_0),\qquad r m_x\le M_0.                 \tag{C.2.1}\label{three:eq:C.2.1}
\]

In the second multiplicity test in the proof of Lemma~\ref{aux:G:cap}, the multiplier uses an integer $t=\lfloor M_0/r\rfloor+l$ with $1\le l\le p$. The map from $t$ to the corresponding row is injective away from its pole modulo $p$. At most one choice has $q\mid t$, since $q>p$, and at most one has $p\mid t$. A rich row is therefore still available, even if $q$ divides $r$ or the exterior type. The bounds $r=o(M_0)$ and, in this test, $pr=o(M_0)$ keep both heights $t$ and $rt-M_0$ in $(0,M_0)$.

The argument of Lemmas~\ref{aux:G:tight} and~\ref{aux:G:ext} gives $L_g<5M_0/6$ for the number of low exterior positions, even in a deficient row. Every divisor used there is $O(\log^2 M_0)<p<q$, hence invertible modulo $M_0$. In the large-height case $M_0/(p\log^C p)\to\infty$, as required for the interval estimate. Opposite singletons are charged injectively to missing lifts.

Group the invisible ordinary types with $p\mid r$ by their nonzero residue $h$ modulo $p$. Their actual heights in row $g=h/M_0\bmod p$ are $M_0+r$. As in the proof of \eqref{aux:G:small}, the sum of the largest $\min(n_h,\lfloor p/2\rfloor)$ projected heights is $o(M_0)$. By \eqref{three:eq:C.2.1}, each level has at most $M_0/p\le p^2+1$ positions. Split each level among four multisets of capacity $p\lfloor p/2\rfloor$ per level. Applying Lemma~\ref{aux:Anc:compress} to each gives $n_h=o(M_0)$ (a multiset with fewer than $\lfloor p/2\rfloor$ entries contributes only $O(p)$). For the exact top-$(p-1)$
count, levels \(r\ge 2p\) already have capacity at most p(p\ensuremath{-}1), and
reducing the level \(r=p\) to that capacity deletes at most p entries
per row. The total counting deletion is \(\le p^{2} \) and is zero unless
\(M_{0} \ge p(p^{2} - p+1)\). A deficient row saves \(\ge M_{0} /12\) and therefore pays
for all those deletions whenever they occur, since then \(M_0/12>p^2\)
for large \(p\). Thus, if a deficient row exists, the \(p-1\) rows
together account for at most \((p-1)(M_0-1)\) positions after the deleted
entries are restored.

If all rows are good, their minimum stock m and second-largest stock b
satisfy

\[
 m\ge 10M_0/p+10,\qquad m+b\ge M_0.
\]

Suppose an invisible type of projected height $r$ has more than $p(p-1)$ copies. The argument for \eqref{aux:Anc:partial} gives $(p-5)r\le M_0-3-m$. Hence $pr<M_0$ and $3r<m$, by the lower bound on $m$. Put $b_r=\lfloor M_0/r\rfloor$ and $u_r=M_0-rb_r$. In \eqref{aux:Anc:forward} choose $l$ among $p,p-1,p-2$. Each of the primes $p,q$ divides at most one of the three consecutive integers $b_r+l$, so one is a unit. The first coefficient $u_r+r(p-l)$ is less than $3r<m$, and the second is at most $b_r$. Freeness forces the tested multiplicity to be at most $b_r-1$. This is at most $p(p-1)$ if $r\ge2p$, or if $r=p$ and $b_r\le p(p-1)+1$.

It remains to consider $r=p$ and $p(p-1)+2\le a=\lfloor q^2/p\rfloor\le p^2$. Write $u=q^2-pa$, so $1\le u<p$. Take $l=1$ unless $p\mid a+1$, in which case take $l=2$. Then $t=a+l$ is prime to $p$, and it is prime to $q$ since $pt-q^2=pl-u$ lies strictly between $0$ and $2p<q$. For a tested type of residue $h$ modulo $p$, take the row $g=-th/M_0\bmod p$. In the chart $t/A_g$ the lift and the tested type have heights $t$ and $pl-u$, respectively. The identity \eqref{aux:Anc:forward} becomes
\[
       \bigl(u+p(p-l)\bigr)(a+l)+(a-p+l)(pl-u)=pM_0.
\]
The first coefficient is less than $p^2<m$, so the tested type has at most $a-p+l-1$ copies. This is at most $p^2-p$, since $l=2$ implies $a\le p^2-1$.

This proves the required level capacity without a primality assumption
on \(M_{0} \). The top-\((p- 1)\) inequality then bounds every ordinary row
by \(M_{0} - 1\).

Finally the zero class modulo \(M_{0} \) contributes at most p\ensuremath{-}1. Thus all
ordinary positions number at most
\((p- 1)\)\((M_{0} - 1)\)+\((p- 1)\)\(=\)\((p- 1)\)\(M_{0} \). But the p-multiple
subgroup bound \eqref{three:eq:C.0.1} leaves at least
N\ensuremath{-}\((M_{0} - 1)\)\(=\)\((p- 1)\)\(M_{0} +1\) ordinary positions. This
contradiction proves the density gap.

\subsubsection*{3. No dominant class modulo
pq}

There is likewise an absolute \(c>0\) outside every unit class modulo
\(M_{1} =pq\). This is the shared-kernel case, so its row formulas are those
of the prime-power proof, Appendix~\ref{ci}, \S2, not the coprime-kernel
formulas used in §2.

Assume dominance and normalize the class to 1 mod \(M_{1} \). Its q lifts
are \(A_i=1+iM_{1} \), \(i\in F_q\), all full units, with stocks \(a_i\). By
the global \(O(q^{2} )\) cap there are \(\gg p\) rich-enough lifts of stock
at least q. More precisely dominance gives \(\gg p\) such lifts, and
\(q/p\le \)\((1+o(1))\)\(\sqrt p\), so their number exceeds all inverse offsets
u\ensuremath{\in}{[}1,q\ensuremath{-}1{]} divisible by p.~For any tested lift an alternative
rich-enough lift therefore has inverse offset u prime to pq. The
ordinary two-lift identity with \(M_{1} - q+u\) and q\ensuremath{-}u copies proves
\(a_i<M_{1} \). Hence all but \(o(q)\) indices are rich with
\(a_i=\)\((1- o(1))\)\(M_{1} \).

Call positions ordinary when \(q\nmid x\); these include p-multiples. Every
ordinary exterior projected height r is prime to q. In row \(A_i^{-1} \) its
offset is affine in i, and it is low in exactly one row. Appendix~\ref{ci}, \S2
gives \(r=o(M_{1} )\) and r \(m_x\le M_{1} \). For completeness, both tests used
there remain legal. Its first multiplier v lies in {[}1,q/2{]}; discard
\(p\mid v\), only \(O(q/p)\)\(=o(q)\) choices. In the second test
\(t=\lfloor M_1/r\rfloor+l\), \(1\le l\le q\), the rich-row map is injective off its
pole modulo q; discard \(q\mid t\) and the \(O(q/p)\) values with
\(p\mid t\). All chosen multipliers are full units. The identity in that
test is

\[
 (e+r(q-l))t+(\lfloor M_1/r\rfloor-q+l)(rt-M_1)=qM_1,
\]

where e is the remainder of \(M_{1} \) on division by r. The coefficient of
t is \(o(M_{1} )\), and both actual heights are positive and below \(M_{1} \).

The same dense row bound \(L_i<5M_{1} /6\) holds. Its auxiliary divisors are
\(O(\log ^{2} N)\)\(<p\), so are full units; its large-height case needs only
\(M_{1} /q=p\to \infty \). The following exact deficit argument handles every \(q>2p\).

Call row i good if \(a_i\ge M_{1} /20\), and let b be the number of bad rows.
In a good row let \(R_i\) be the total projected weight of its ordinary
exterior positions, and \(t_i\) their count. Its ones and exterior
positions represent \([0,W_i]\), where \(W_i=a_i+R_i\). Two rich
positive-offset lifts complete \(M_{1} - 2\), so \(W_i\le M_{1} - 3\). Put

\[
 D=\sum_{i\ {\rm good}}(M_1-W_i-1)\ge0,
 \qquad P_q=\#\{x:q\mid x\}.
\]

Opposite singletons are assigned only to bad rows. Full length gives
\(P_q=\Sigma _i(M_{1} - a_i- t_i)\), with the opposite singleton included in \(t_i\)
where needed. A good row contributes at least \(M_{1} - W_i=D_i+1\). A bad
row contributes at least \(M_{1} /10\) for large p, by the bound
\(L_i<5M_{1} /6\) and its stock \(<M_{1} /20\). Therefore

\[
 D+(q-b)+bM_1/10\le P_q\le M_1-1,
 \qquad b\le10,\quad D\le M_1-q.           \tag{C.3.1}\label{three:eq:C.3.1}
\]

Every q-multiple outside the M\ensuremath{_{1}}-subgroup has a unique expression
\(qu- jM_{1} \) with \(1\le u\le p- 1\) and \(j\in F_q\). It is fixed by every
\(A_i^{-1} \) since \(M_{1} \) times that term is divisible by N. Write
\(d=[-j]_q\), taking this offset digit in \(\{0,\ldots,q-1\}\); its
actual height is \(qu+dM_1\). For a good row whose lift at the
additional offset q\ensuremath{-}1\ensuremath{-}d is also good, the interval reaches \(T=M_{1} - qu\)
unless freeness forces \(W_i\le T- 1\). Indeed reserve one lowest lift,
represent T\ensuremath{-}1 from the remaining low interval, and replace the reserved
lift by one at height 1+\((q- 1- d)\)\(M_{1} \). Together with the tested
q-multiple these positions sum to N. T is positive since \(u<p\). If the
added offset is zero this is just the original reserved lowest lift.

At most b good rows fail to have the required extra good lift. Thus at
least q\ensuremath{-}2b good rows have \(D_i=M_{1} - W_i- 1\ge qu\). Consequently

\[
 D\ge(q-2b)qu\ge q^2-20q.
\]

This contradicts \(D\le pq- q\) when \(q>2p\) and q is large. Hence every
q-multiple lies in the subgroup \(M_{1} Z\), so \(P_q\le q- 1\). But \eqref{three:eq:C.3.1}
gives \(P_q\ge D+q+b(M_{1} /10- 1)\ge q\). This final contradiction proves the
claimed density gap for all \(q>2p\). No distinct-prime power-window
theorem is used.

\subsubsection*{4. A growing union of classes cannot carry almost all
mass}

Fix \(D=\lfloor p^{1/100}\rfloor\) and \(L=\log(2N)\). For \(i=0,1\), an absolute positive proportion of the unit positions lies outside any union of \(D\) classes modulo \(M_i\).

Suppose instead that \(D\) classes carry \(N-o(N)\) positions. Set
\[
 \tau=\frac{1}{DL},\qquad H=\left\lceil\frac{\tau M_i}{2}\right\rceil,\qquad
 B_0=2DL,\qquad R=\lceil 5DB_0^2\rceil.
\]
Discard classes of mass below \(\tau N\). In each retained class every multiplicity is less than \(M_i\) by the two-lift argument above.
For \(M_1\) the class has \(\gg p/(DL)\) lifts of multiplicity at least \(q\), more than the \(O(q/p)\) forbidden inverse digits.
For \(M_0\) all inverse digits below \(p\) are legal.
Writing \(\ell=N/M_i\), each retained class has at least \(\tau\ell/2\) lifts of multiplicity at least \(H\).

We have \(H^{2} >N\). By \eqref{three:eq:C.1.1}, the exception counts are respectively

\[
 O(D^2L^2+L)=o(p/(DL)),\qquad
 O((q/p)D^2L^2+(q/p)L)=o(q/(DL)).
\]

Thus between each two retained classes there is a positive projected
ratio of height \(\le B_{0} \). Normalize them to fractions \(f_j\) relative to
one class. Pairwise ratios agree over the rationals, because the
cross-products are at most \(B_{0} ^{3} <M_i\). All coordinates are \(<p\) and
hence full units. The rational lifts partition retained physical types
into \(\ell\) rows (\(p-1\) rows for \(M_0\), since the nonunit kernel lift is absent).

Discard types of multiplicity less than \(2R+2\), losing \(O(D\ell R)=o(N)\) positions. In a row of size \(T\ge M_i/2\), choose a pivot \(x_{\mathrm{pivot}}\) of multiplicity at least \(M_i/(2D)\), and let \(f_{\mathrm{pivot}}\) be its class fraction. Adjoin the other active classes of the row successively. Let \(b\) be the least common multiple of the denominators of the reduced ratios \(f_j/f_{\mathrm{pivot}}\) included so far. Stop when \(b>4D\) or all classes have been included. Throughout, \(b\le 4DB_0\), and the distinct integer weights
\[
 w_j=\frac{b f_j}{f_{\mathrm{pivot}}}
\]
are at most \(R\) and have gcd one. These are the actual heights after multiplication by the unit \(b/x_{\mathrm{pivot}}\). Write \(W\) for their total weight with multiplicity. The bounded-weight interval lemma gives every integer in \([R^2,W-R^2]\).

A participating class has at least \(\tau\ell/2\) original lifts of multiplicity at least \(H>\ell\). At most \(O(q/p)\) inverse digits are forbidden for \(M_1\), and none for \(M_0\), so we can choose an alternative lift whose inverse digit \(u\) is prime to \(N\).
If \(W\ge M_i+R^2\), the interval contains \(M_i-(\ell-u)w_j\), since \(w_j\le R\), \(\ell R=o(M_i)\), and \(R^2=o(M_i)\).
Multiplication by \(u\) and the addition of \(\ell-u\) copies of the alternative lift give \(N\). Thus \(W<M_i+R^2\). If \(b>4D\), the pivot alone contributes more than \(2M_i\), so every active class is included.

All rows have \(T\le M_i+o(M_i)\). Their total is \(N-o(N)\), so all but \(o(\ell)\) rows have \(T=(1-o(1))M_i\).
Let \(c_{\max}\) be the largest multiplicity in such a row. At most one weight equals one, so \(W\ge 2T-c_{\max}\), giving \(c_{\max}=(1-o(1))M_i\).
At the threshold \(\lceil M_i/2\rceil\), both coordinates of the positive projected alternative are less than two, so their ratio is one.
Formula \eqref{three:eq:C.1.1} bounds all high-stock lifts in all but one class by
\(O(L)\) per class for \(M_{0} \) and \(O((q/p)L)\) per class for \(M_{1} \).
Their combined counts are \(o(p)\) and \(o(q)\), respectively. One class
therefore carries N\ensuremath{-}o(N), contradicting §§2--3. \(\square\)

\subsubsection*{5. A power bound for each individual
class}

Put \(B=D^{1/3}/L^{2} \). Every class modulo either \(M_{0} \) or \(M_{1} \)
contains \(O(N/B)\) positions. Since \(B=p^{1/300-o(1)}\), this is a
uniform power saving. The nonunit total \(O(N/p)\) can be included in
the estimate.

Suppose a unit class A has \(\ge N/B\) positions. Its stocks are \(<M_i\)
by the argument in §4. It has a set \(E\) of \(\gg\ell/B\) rich lifts at threshold
\(X=\lfloor M_i/(3B)\rfloor\), where \(\ell=N/M_i\). Reserve this class and put
\(J=\lceil\ell B^3\rceil\). In both cases \(J^2/N=o(1)\) with a power saving, so \eqref{three:eq:C.0.2}
removes stocks \(<J\) at cost \(o(N)\). For a remaining exterior unit
type use \(Y=\min\{m_y,\lfloor M_i/4\rfloor\}\). We have \(XY>N\). Formula
\eqref{three:eq:C.1.1} is \(o(|E|)\), because its full part is \(O(\ell^{2} B/Y)\), and its
foreign part is \(O(L)\) or \(O((q/p)L)\). Each such type consequently
has a positive fraction

\[
 y/A=s/a\pmod {M_i},\qquad a\le4B,\quad s<M_i/Y. \tag{C.5.1}\label{three:eq:C.5.1}
\]

Set aside the \(O(B)\) classes of stocks \(\ge M_i/4\). For all other
assigned types, s \(m_y<M_i\).

For \(M_{0} \) the rest is the coprime-kernel argument of
Section~\ref{aux:D}, with q there
replaced by \(q^{2} \). The invisible \(p\mid s\) types cost
\(O(B M_{0} L)\)\(=o(N)\), using their per-type bound \(M_{0} /s\) and p\ensuremath{-}1
lifts. Each visible row has \(O(M_{0} L)\) positions. The good-row
multiplicative character estimate is over \(F_p\); all divisors
\(e\le 16BL^{2} \) are \(<p<q\), and every final multiplier \(u\le p/2\) is a full
unit. Its bad rows cost \(O(B^{7} M_{0} L^{9} )\)\(=o(N)\). Selected numerator
classes \(s\le 2B^{2} L^{3} \) total \(O(B^{3} L^{3} )\)\(=o(D)\). The remaining dense bins
give a witness exactly as in the cited proof. Thus \(o(D)\) classes
would carry N\ensuremath{-}o(N), contradicting §4.

For \(M_{1} \) use the shared-kernel \textbf{additive} Fourier argument of
the prime-power proof, Appendix~\ref{ci}, \S3. Now \(s<M_{1} /J=p/B^{3} <p\), so
every assigned numerator is already a full unit and there are no
invisible positions. For fixed a the q full-unit rows are multipliers
\(a+hM_{1} \), \(h\in F_q\). Each assigned type is low once, and its
offsets of rich lifts are h+aE. Each row has \(O(M_{1} L)\) positions.

For each \(1\le e\le e_* = \lceil16BL^2\rceil\), put \(k=\gcd(a,e)\).
Require a good row to contain an offset \(-k/l\pmod q\) in the distinguished class for some \(l\) satisfying

\[
 1\le l\le q/(3k),\quad (l,k)=1,\quad p\nmid l,
 \quad la\equiv kM_1\pmod e.                 \tag{C.5.2}\label{three:eq:C.5.2}
\]

Choose \(l(a/k)\equiv M_1\pmod{e/k}\) and impose \(l\equiv1\pmod t\)
for every prime \(t\mid k\) with \(t\nmid e/k\). By the Chinese remainder
theorem these conditions specify one residue class modulo a divisor \(d\) of \(e\).
Every member is coprime to \(k\), since \(e<p\) and \(M_1=pq\).
Let \(P\) be the part of this class in \([1,q/(3k)]\). Since \(ke\le4Be_*=o(q)\),
we have \(|P|\gg q/(ke)\). At most \(\lceil |P|/p\rceil\) members are
multiples of \(p\), since \(p\nmid d\). Thus
\(C=\{-k/l\bmod q:l\in P,\ p\nmid l\}\) has \(\gg q/(ke)\) elements by injectivity.

For each nonzero additive frequency, the sum over \(C\) is the difference
of the reciprocal sums over \(P\) and \(P\cap p\mathbb Z\). These are progressions
of steps \(d\) and \(pd\), respectively, both invertible modulo \(q\).
Completing each nonempty progression modulo \(q\) and applying the classical
Kloosterman bound \cite{Weil} gives \(O(\sqrt q\,L)\) for the difference.
Parseval with \(|E|\gg q/B\) bounds the number of rows missing \(C\) by \(O(B a^{2} e^{2} L^{2} )\). Summing in e and a, and
using the row cap, all bad-row mass is \(O(B^{7} M_{1} L^{9} )\)\(=o(N)\).

As in Appendix~\ref{ci}, \S3, keep numerator classes \(s\le 2B^{2} L^{3} \);
there are \(o(D)\). Any remaining good-row bin \(H\le s<2H\) with
\(n\ge M_{1} /\)\((BL^{2} )\) has maximum multiplicity \(\le M_{1} /H\). The dense
subset-sum reduction supplies \(e\le e_*\), a divided interval with endpoint
loss \(o(M_{1} /e)\), and total \(>>aM_{1} /e\). Therefore it represents the
positive target \(kM_{1} - la\); indeed l \(a=O(qB)=o(M_{1} )\), so the target
lies between \(M_{1} /2\) and \(aM_{1} \).

Choose \(u_{0} \in [1,l]\) with \(u_{0} \) \(k=q\) mod l \((u_{0} =1 if l=1)\). Of
\(u_{0} \) and \(u_{0} +l\) at least one is prime to p because \(p\nmid l\). Choose
that u. Then \(u\le 2l<q\), and

\[
 z=(q-uk)/l>0,\quad z<q,\quad z\equiv u(-k/l)\pmod q.
\]

Thus u is a full unit, u \(a<M_{1} \), and the rich lift has actual height
u \(a+zM_{1} <N\). Its stock X exceeds l. Low terms scale without
wraparound: their selected positive total is \(kM_{1} - la\), and its u
multiple is \(<ukM_{1} <N\). Using l copies of the chosen lift yields

\[
 u(kM_1-la)+l(ua+zM_1)=qM_1=N.
\]

This is a witness, excluding every large bin. The discarded small bins
total \(O(N/L)\), so \(o(D)\) classes would again carry N\ensuremath{-}o(N), contrary
to §4. This proves the power bound for both projections. \(\square\)

\renewcommand{\thesubsection}{\thesection.D}
\subsection{Square-root stocks at order
\texorpdfstring{$pq^2$}{pq²}}\label{three:D}
The two class bounds in Part C give the following estimates for the multiplicities of unit residues modulo \(pq^2\).

Let \(p<q\) be sufficiently large primes, \(q^{2} <p^{3} +p\), and put

\[
 N=pq^2,\quad M_0=q^2,\quad M_1=pq,\quad
 X=\sqrt N=q\sqrt p,\quad s=q/\sqrt p=X/p,
 \quad L=\log(2N).
\]

Assume S is a free sequence of full length N. The equality for
\(p<q<2p\) permits us to work with \(q>2p\); no fixed power separation
is assumed.

\subsubsection*{Theorem}

For every fixed \(\nu >0\), all but \(o(N)\) positions are units with
original stocks in

\[
 Xp^{-\nu}\le m_x\le Xp^\nu.                 \tag{D.T}\label{three:eq:D.T}
\]

All deletions in the proof remove entire physical types; the stocks of
the surviving types remain their original stocks. The \(o(N)\) is
uniform throughout \(q^{2} <p^{3} +p\). In fact each loss has a fixed power
saving in p, apart from harmless logarithms, with the saving allowed to
depend on \ensuremath{\nu}.

\subsubsection*{1. Inputs and full-positive
exceptions}

Part C gives the following bounds.

\begin{itemize}
\tightlist
\item
  Nonunits have \(O(N/p)\) positions, and every unit stock is at most
  \(11M_{0} \).
\item
  Each class modulo \(M_{0} \) or \(M_{1} \) has mass \(O(N p^{-\kappa })\), where we
  may fix \(\kappa =1/400\). Its proved bound \(p^{-1/300+o(1)}\) is stronger.
\item
  For each quotient, the pair lemma gives full positive, positive
  projected, or signed foreign alternatives. The foreign coordinate
  products are \(<2p\) modulo \(M_{1} \) and \(<2q^{2} /p\) modulo \(M_{0} \).
\item
  For fixed type and fixed projected class, the full and foreign
  alternatives occupy at most

\[
 C\left(L+\frac{N^2}{M_0UV}\right),\qquad
 C\left((q/p)L+\frac{N^2}{M_1UV}\right)       \tag{D.1.1}\label{three:eq:D.1.1}
\]

lifts, respectively.
\item If a band has stock \(Y\ge M_{1} \), every \(M_{1} \) class
contains at most one band type (the exact same-fibre lemma).
\end{itemize}

Fix a small absolute \(\delta >0\), for example \(\delta =\kappa /20\). Constants below
may depend on \ensuremath{\delta}. Use one common dyadic grid for the stock bands.
Replacing a threshold by the endpoint of its dyadic band changes it by
at most a factor two and has no effect on the estimates.

For a band \(Y\le m_x<2Y\) with \(Y^{2} /N\) growing as a positive power of p,
put \(D=N/Y\). At any type, its full positive relations of height
\(<D\) account for at most

\[
 E(Y)\ll p^{o(1)}\left(1+(M_0/Y)^2+D^3/N+D^{3/4}\right).
                                                        \tag{D.1.2}\label{three:eq:D.1.2}
\]

This is the denominator-grouping lemma in Section~\ref{sem:proof}, Part A, §3,
with its q replaced by \(M_{0} =N/p\). The proof requires only \(N\le 2p^{4} \) and
the least prime p, not that \(M_{0} \) be prime. Briefly, for d\ensuremath{\sim}Q and
numerator v\ensuremath{\sim}P, a group with t partners per denominator gives an actual
interval with \(F\ll QP\) and \(U\gg Y(Q+tP)\). If \(U\le C\) \(M_{0} \), the
pairs cost \(O((M_{0} /Y)^{2} )\). Otherwise its Farey order \(O(N/U)\)\(<p\)
uses only full units. Against one external reference numerator a/b it
gives

\[
 sda\equiv kN\pmod b,\quad
 s\ll\min(D/Q,D/(tP)),\quad
 |k|\ll1+bQP/N.
\]

Summing by gcds yields the other two terms of \eqref{three:eq:D.1.2}, using
\(\min (tQ,tD/Q,D/P)\)\(\ll D^{3/4}\). References are actual types outside
the interval's stocks, so there is no stock overlap. Every original
projected virtual cap below Y still gives a full fraction of height
\(<D\): if \(v\ge N/Y\), the integer completion with \(v\le Y\) and \(dv<N\)
already uses the actual available stocks and is a witness.

For later comparison,

\[
 \frac{YE(Y)}N\ll p^{o(1)}
 \left(\frac YN+\frac{M_0}{pY}+\frac N{Y^2}
                      +(Y/N)^{1/4}\right).              \tag{D.1.3}\label{three:eq:D.1.3}
\]

\subsubsection*{2. An asymmetric almost-clique
bound}

Let \(\mathcal D\) be the set of full unit ratios having both a signed reduced
fraction modulo \(M_{1} \) of product \(<2p\) and one modulo \(M_{0} \) of
product \(<2q^{2} /p\). Suppose a stock band B has at most E neighbours
outside \(\mathcal D\) at every type. Then

\[
 |B|\ll p^{o(1)}E+
 \begin{cases}
 s\,p^{o(1)},&Y<M_1,\\
 \sqrt p\,p^{o(1)},&Y\ge M_1.
 \end{cases}                                           \tag{D.2.1}\label{three:eq:D.2.1}
\]

\textbf{Proof.} Fix one type, remove its E exceptions, and partition
the \(M_{1} \) fractions into signed dyadic boxes of product \(O(p)\). In
one box choose a second type and remove its E exceptions. The same-box
lemma (Part S, Section 1) applies with modulus \(M_{1} \ge p^{2} \) and both
product bounds \(O(p)\), so at most \(\sqrt{p}\cdot p^{o(1)}\) \(M_{1} \) fractions
remain in that box. It uses only these two inequalities, not prime
comparability.

For any fixed \(M_{1} \) residue, the additional \(M_{0} \) fraction has a fixed
slope modulo the common prime q. Its dyadic product boxes have area
\(O(q^{2} /p)\), and the determinant ray count gives \(O((1+q/p)L)\)
possibilities. CRT then specifies a full type. This gives
\(O((q/p)p^{o(1)})\) possible types above each \(M_{1} \) fraction and hence
the first bound \(s=q/\sqrt{p}\). When \(Y\ge M_{1} \) the exact same-fibre lemma
replaces that number by one, proving the second bound. Summing the
\(O(L^{2} )\) boxes and their exceptions for the second type proves \eqref{three:eq:D.2.1}.
\(\square\)

The nonexceptional term in \eqref{three:eq:D.2.1}, multiplied by Y, is always
\(O(Np^{-1/2+o(1)})\) for bands with \(Y\le 11M_{0} \). Indeed for \(Y<M_{1} \),
\(sY/N\le sM_{1} /N=p^{-1/2}\), while for \(Y\ge M_{1} \), \(\sqrt p\) \(Y/N\le 11p^{-1/2}\).

\subsubsection*{\texorpdfstring{3. First whole-type deletion: stocks below
\(M_{0} \)
\(p^{-\delta }\)}{3. First whole-type deletion: stocks below M\ensuremath{_{0}} p\^{}\{-\ensuremath{\delta}\}}}

Consider a band with \(Y\ge M_{0} \) \(p^{-\delta }\). Apply both pair lemmas with
virtual stocks \(T_i=\min\{Y,\lfloor M_i/4\rfloor\}\). They satisfy
\(T_i^{2} >N\) with a power margin. All full positives are governed by
\eqref{three:eq:D.1.2}. Every positive quotient alternative has height at most
\(O(1+M_i/Y)\)\(=O(p^\delta )\), hence occupies \(O(p^{2\delta })\) projected
classes. By the class power bounds its physical neighbours have total
mass \(O(Np^{2\delta - \kappa })\), and their number is \(O((N/Y)p^{2\delta - \kappa })\).

Outside these full and positive-quotient neighbours, both foreign
alternatives hold, so the ratio belongs to \(\mathcal D\). By \eqref{three:eq:D.1.3}, uniformly
for these bands,

\[
 \frac{YE(Y)}N\ll p^{-1/4+o(1)}+p^{\delta-1+o(1)},
\]

where \(N/Y^{2} \le p^{1+2\delta }/q^{2} \le p^{-1+2\delta }\) and \(Y/N\le 11/p\). Apply \eqref{three:eq:D.2.1}.
The entire band has mass

\[
 O\bigl(Np^{2\delta-\kappa+o(1)}+Np^{-1/4+o(1)}\bigr).
\]

Summing \(O(L)\) bands removes \(o(N)\). The retained sequence \(S_{1} \)
has original largest stock

\[
 h'\ll M_0p^{-\delta}.                               \tag{D.3.1}\label{three:eq:D.3.1}
\]

This step does not require a bound on q/p beyond \(q^{2} <p^{3} +p\).

\subsubsection*{4. Delete active classes in each
band}

Start bands at \(Y_{0} =128X\) (rounding upward to the common dyadic grid).
For quotient \(M_i\) with kernel \(\ell_i=N/M_i\), call a class
\emph{active} in band Y if it has more than

\[
 K_0(Y)=C\left(L+\frac{N^2}{M_0Y^2}\right),\qquad
 K_1(Y)=C\left((q/p)L+\frac{N^2}{M_1Y^2}\right)        \tag{D.4.1}\label{three:eq:D.4.1}
\]

eligible physical types, with C a sufficiently large absolute constant.

For any two active classes, fix a type in one and vary types in the
other. Formula \eqref{three:eq:D.1.1} forces a positive projected relation. Using
\(T=\min\{Y,\lfloor M_i/4\rfloor\}\) when necessary gives coordinates
\(\le 4M_i/Y\). For \(Y\ge Y_{0} \) these fractions are full units, because

\[
 M_0/Y\le q/(64\sqrt p)<p/32,
 \qquad M_1/Y\le\sqrt p/64.
\]

They are rationally consistent: \((4M_i/Y)\)\(^{3} <M_i\). For \(i=0\) this
uses \(q\le \)\((1+o(1))\)\(p^{3/2}\); for \(i=1\) it has a still larger
power margin.

\paragraph*{4.1 The row deletion
estimate}

At a fixed band and quotient \(M=M_i\), provided \(Y<M/4\), all
positions in its active classes have total mass

\[
 O\bigl(\ell_i\sqrt{M_iY}\bigr).                    \tag{D.4.2}\label{three:eq:D.4.2}
\]

This is the lcm/packet proof of
Lemma~\ref{aux:Del:tail}. Its
transfer here is as follows. Normalize the consistent positive fractions
and partition physical types into rows by a lift of the reference class.
In a row, denominators and numerators relative to a pivot are
\(<R=M/Y\); they are full units. For a prefix whose denominator lcm
first exceeds 2R, the new lcm D satisfies \(D\le 2R^{2} \), the low weights are
\(\le 2R^{3} \), and a nonpivot representative of M mod D costs \(\le 6R^{3} \). The
inequalities

\[
 R^3\le M/64^3,
 \qquad \ell_i R^2\le M/64^2,
 \qquad 2R^2\le Y                               \tag{D.4.3}\label{three:eq:D.4.3}
\]

follow from \(Y\ge 64\max (\sqrt{N},M^{2/3})\); here \(M_i^{2/3}=O(X)\). Choose an
alternative original lift of the pivot in its active class. For \(M_{0} \)
every inverse digit \(u<\ell_{0} =p\) is a full unit. For \(M_{1} \), at most
\(\lfloor(q-1)/p\rfloor\) inverse digits are illegal; \eqref{three:eq:D.4.1} guarantees more
eligible alternatives, so one has u prime to N. Then
\(T=M-(\ell_i-u)D>M/2\). The pivot's D times stock exceeds 2M at
the first crossing and fills the low representative to T. Multiplication
by u and \(\ell_i- u\) copies of the alternative pivot give N,
contradicting freeness. Thus the entire row lcm remains \(\le 2R\).

At exhaustion, the same nonpivot representative and disjoint packets of
at most D terms modulo D show the row's total weight is \(<2M\). Each
packet has weight \(\le D^{2} R\le D\) times the pivot stock by \eqref{three:eq:D.4.3}, so it
cannot jump over the interval completed by the pivot. The weights of
distinct row types are distinct positive integers. With stocks \(<2Y\),
n row positions have weight \(\ge n(n+1)/\)\((4Y)\), and
\(n\ll\sqrt{MY}\). There are at most \(\ell_i\) rows. This proves
\eqref{three:eq:D.4.2}, including its stock and unit checks.

For \(M_{0} \) all active bands of \(S_{1} \) satisfy \(Y\ll M_{0} p^{-\delta }<M_{0} /4\).
Sum \eqref{three:eq:D.4.2} geometrically in \(\sqrt Y\). Their entire mass is

\[
 O(p\sqrt{M_0h'})=O(Np^{-\delta/2}).                \tag{D.4.4}\label{three:eq:D.4.4}
\]

For \(M_{1} \) first treat active bands with \(Y\ge M_{1} p^{-\delta }\). None exists
above \(Y\ge M_{1} \), by the same-fibre lemma. For the others, the positive
ratios against one fixed active class have height \(O(p^\delta )\); all active
classes therefore lie in \(O(p^{2\delta })\) projected classes. Their combined
mass is \(O(Np^{2\delta - \kappa })\) by the original class bound. Summing these
bands is \(o(N)\). On the remaining active bands \(Y<M_{1} p^{-\delta }\), \eqref{three:eq:D.4.2}
gives total \(O(q\sqrt{M_1^2p^{-\delta}})=O(Np^{-\delta/2})\).

Remove the union of all these active-band physical types in the two
projections. The loss is \(o(N)\), and in the retained sequence \(S_{2} \)
every surviving band class satisfies the corresponding count bound
\eqref{three:eq:D.4.1}. The deletions may be determined on \(S_{1} \) and their union
removed; no previous count is increased.

\paragraph*{4.2 Total class caps after
deletion}

For \(i=0,1\), summing inactive band contributions 2Y \(K_i(Y)\),
together with stocks below \(Y_{0} \), gives

\[
 \max_{A\bmod M_0}\sum_{x\in A\cap S_2}m_x=O(pX),
 \qquad
 \max_{A\bmod M_1}\sum_{x\in A\cap S_2}m_x=O(qX).   \tag{D.4.5}\label{three:eq:D.4.5}
\]

Indeed the reciprocal-stock sum is \(O(N^2/(M_iY_0))=O(\ell_i X)\). The
other sums are \(O(Lh')\) and \(O((q/p)Lh')\). By \eqref{three:eq:D.3.1} and
\(q\le \)\((1+o(1))\)\(p^{3/2}\), these are respectively \(O(pX)\) and
\(O(qX)\). The bounds \eqref{three:eq:D.4.1} remain available separately in each band
and are stronger than \eqref{three:eq:D.4.5} where needed below.

\subsubsection*{\texorpdfstring{5. Second high-stock deletion: stocks below
\(M_{1} \)
\(p^{-\delta }\)}{5. Second high-stock deletion: stocks below M\ensuremath{_{1}} p\^{}\{-\ensuremath{\delta}\}}}

In \(S_{2} \) take any band \(Y\ge M_{1} p^{-\delta }\). Every positive \(M_{0} \) relation
at one type has coordinates \(<M_{0} /Y\), so its types number at most

\[
 A_0(Y)\ll (M_0/Y)^2K_0(Y).
\]

Putting \(R=N/Y\) and using \(q\le 2p^{3/2}\),

\[
 A_0(Y)/R
 \ll p^{-1/2+\delta}L+p^{-1/2+3\delta}.             \tag{D.5.1}\label{three:eq:D.5.1}
\]

For the \(M_{1} \) relations use virtual cap \(\min (Y,\lfloor M_1/4\rfloor)\),
yielding

\[
 A_1(Y)\ll(1+M_1/Y)^2 K_1(Y).
\]

The same calculation, using \(Y\ll M_{0} p^{-\delta }\), gives
\(A_{1} (Y)/R\ll p^{-c+o(1)}\) for an absolute \(c>0\); explicitly its terms
are bounded by \(O(p^{-1+3\delta }+p^{-1/2+\delta }L)\). Full positives have
\(E(Y)=o(R)\) with a fixed power saving by \eqref{three:eq:D.1.3}, since
\(Y/X\ge p^{1/2- \delta }\).

At every type, all other partners are in \(\mathcal D\). Apply \eqref{three:eq:D.2.1} with
\(E=E(Y)+A_{0} (Y)+A_{1} (Y)\). Its residual term has mass
\(O(Np^{-1/2+o(1)})\). Thus these bands together have \(o(N)\) mass.
Remove them. The surviving sequence S\ensuremath{_{3}} has

\[
 h''\ll M_1p^{-\delta},                            \tag{D.5.2}\label{three:eq:D.5.2}
\]

and still satisfies \eqref{three:eq:D.4.1} and \eqref{three:eq:D.4.5}.

\subsubsection*{6. Final high-stock deletion at any square-root power
margin}

Fix \(\nu >0\) and take a surviving band \(Y\ge Xp^\nu \). All its stocks are
below \(M_{1} p^{-\delta }\) up to an absolute constant. We first count
\textbf{positive \(M_{1} \) alternatives}, and then use the cardinality of
the \emph{joint} foreign set \(\mathcal D\). It would be incorrect to bound the
whole single-quotient foreign neighbourhood by \(O(qL^{2} )\): the full part
of \(K_{1} (Y)\) is \(q\cdot N/Y^{2} \), not \((q/p)\)\(\cdot N/Y^{2} \).

\paragraph*{6.1 A direct positive square in the smaller
quotient}

Put \(B_{1} =M_{1} /Y\). Thus \(B_{1} \gg p^\delta \) and \(B_{1} \le \sqrt{p}\) \(p^{-\nu }\). For a
fixed unit z, types of stock \(\ge Y\) whose \(M_{1} \) ratios to z have
positive reduced coordinates \(a,d\le B_{1} \) number at most

\[
 P_1(Y)\ll p^{o(1)}\left((1+q/p)B_1^2+q\sqrt{B_1}\right).
                                                        \tag{D.6.1}\label{three:eq:D.6.1}
\]

Here is a complete one-row proof. The fractions are unique projected
labels since \(B_{1} ^{2} <M_{1} \). Remove labels having at most
\(1+\lfloor(q-1)/p\rfloor\) eligible physical lifts; their count is the first
term. Place the other types into the q rows z' a/d mod N, where z'
ranges through the q unit lifts of z. Split each row into dyadic
coordinate boxes. In each box, fix a fraction and partition the others by
the gcd of their numerators with its numerator. Include the fixed fraction
in each nonempty part and divide all numerators in that part by this gcd.
Beginning with the fixed fraction and one other member, clear the denominators by
their lcm. The resulting integer weights are primitive and distinct: the
first two divided numerators are coprime, and any prime in the lcm
misses a weight from a denominator of maximal valuation. This is a
full-unit chart since all coordinate prime factors are below p.

The first pair has maximum weight \(\le B_{1} ^{2} \). If a previous prefix has
weight sum \(<4B_{1} \), adjoining one denominator makes the new maximum at
most \(16B_{1} ^{2} \), by the factor-four dyadic ratio bound. At every such
prefix write W for its largest weight. Then

\[
 W^2\ll B_1^4=o(M_1),\qquad
 qW\ll qB_1^2=o(M_1),\qquad W=o(Y).          \tag{D.6.2}\label{three:eq:D.6.2}
\]

These follow respectively from \(B_{1} \le \sqrt{p}\) \(p^{-\nu }\), \(M_{1} =pq\ge p^{2} \), and
\(Y\ge q\sqrt{p}\) \(p^\nu \). If Y times the sum of the weights were at least
\(4M_{1} \), ordinary integer padding gives all integers from \(W^{2} \) through
at least \(2M_{1} \), using available copies. For any participating type,
its thick projected label supplies an alternative lift \(w_i+jM_1\) whose
inverse digit \(u=[j^{-1} ]_q\) is prime to p: at most \(\lfloor(q-1)/p\rfloor\)
alternatives are excluded. It is automatically prime to q. The low
target \(M_1-(q-u)w_i\) lies in that interval by \eqref{three:eq:D.6.2}, and q\ensuremath{-}u
alternative copies are available since \(Y>q\). In the further
multiplier u these positions give

\[
 u\bigl(M_1-(q-u)w_i\bigr)+(q-u)(uw_i+M_1)=N.
\]

All heights are actual and positive, and the alternative physical type
lies outside the row. Thus such a prefix is impossible. This excludes a
first pair already crossing \(4B_{1} \) as well as every later first
crossing. At exhaustion the primitive distinct weights have sum \(<4B_{1} \)
and hence number \(O(\sqrt{B}_{1} )\). Summing q rows, dyadic boxes and
numerator-divisor parts proves \eqref{three:eq:D.6.1}.

Since \(R=N/Y=qB_{1} \), formula \eqref{three:eq:D.6.1} gives

\[
 P_1(Y)/R\ll p^{o(1)}(B_1/p+B_1^{-1/2})=o(1)
                                                        \tag{D.6.3}\label{three:eq:D.6.3}
\]

with a fixed power saving.

\paragraph*{\texorpdfstring{6.2 Joint foreign alternatives and two
genuine \(M_{0} \)
types}{6.2 Joint foreign alternatives and two genuine M\ensuremath{_{0}} types}}

The whole set \(\mathcal D\) has cardinality \(O(qL^{2} )\). There are \(O(pL)\)
signed reduced \(M_{1} \) fractions of product \(<2p\). For each, the
compatible \(M_{0} \) fraction has fixed slope modulo q and product
\(<2q^{2} /p\), hence \(O((1+q/p)L)\) possibilities by the determinant
count. CRT specifies the full ratio. Consequently at every type \(\mathcal D\)
accounts for \(O(qL^{2} )\) neighbours, and

\[
 YqL^2/N\ll p^{-\delta}L^2=o(1).                  \tag{D.6.4}\label{three:eq:D.6.4}
\]

Apply both pair lemmas. If a pair is neither full positive nor positive
modulo \(M_{1} \), and is not in \(\mathcal D\), it \textbf{must} be positive modulo
\(M_{0} \): otherwise the two foreign alternatives would place it in \(\mathcal D\).
Thus the exceptional degree for positive \(M_{0} \) relations is at most
\(E(Y)+P_{1} (Y)+O(qL^{2} )\), with no assumption about a mixed graph of
positive-quotient relations.

Write \(B=M_{0} /Y\). We have

\[
 B^3/M_0=M_0^2/Y^3
 \le (1+o(1))p^{-3\nu}<1.
\]

Choose one actual type and discard its \(E(Y)+P_{1} (Y)+O(qL^{2} )\)
exceptions. Its quotient classes have unique positive fractions of
height \(\le B\). Choose one represented fraction of maximum height, and an
actual type representing it; discard its exceptions as well. Every
remaining quotient by this maximal fraction agrees over the rationals
with its short projected ratio, by the cross-product bound \(B^{3} <M_{0} \).

The elementary two-type divisor count now bounds the remaining
projected classes by \(Bp^{o(1)}\). Namely, if a/b has maximal
coordinate and c/d is another fraction, split by \(\gcd (a,c)\) and
\(\gcd (b,d)\). The reduced quotient-height constraint leaves at most B
possibilities in each divisor part. This is the exact argument in Section~\ref{sem:proof}, Part A, §4; it has no primality requirement on \(M_{0} \) once all
coordinates are units and \(B^{3} <M_{0} \).

By the total class cap \eqref{three:eq:D.4.5}, these classes carry at most

\[
 Bp^{o(1)}\,O(pX)=N(X/Y)p^{o(1)}
                \le Np^{-\nu+o(1)}.                \tag{D.6.5}\label{three:eq:D.6.5}
\]

The two types and their exceptions cost
\(O(YE(Y)+YP_{1} (Y)+YqL^{2} +Y)\)\(=o(N)\), with a fixed power saving: in
\eqref{three:eq:D.1.3} the only potentially large term is
\(M_{0} /\)\((pY)\)\(\le \)\((1+o(1))\)\(p^{-\nu }\); all the others save a power,
\eqref{three:eq:D.6.3} bounds the positive \(M_{1} \) exceptions, and \eqref{three:eq:D.6.4} bounds the
joint foreign exceptions. Summing \(O(L)\) bands proves the upper part
of \eqref{three:eq:D.T}.

Finally, \(\eqref{three:eq:C.0.2}\) in Part C, applied at \(J=Xp^{-\nu}\), deletes
stocks below that threshold at cost \[
O(Np^{-2\nu/3}L^{5/2})=o(N).
\] Together with \(O(N/p)\) nonunits and the preceding deletions, this
proves the theorem. \(\square\)

\textbf{Multiplicities of the retained types.} Uniform diagonalization in \eqref{three:eq:D.T}, followed
by the clipped-copy bound at \(J=\lfloor X/L^4\rfloor\), supplies a retained
family A of unit types with total mass N\ensuremath{-}o(N), original stocks at least
J and at most \(Xp^{o(1)}\), and \(|A|=Xp^{o(1)}\) (both lower and upper
subpower bounds). The lower-stock loss is \(O(NL^{-1/6})\). This is
exactly the family required in Part E; an upper stock cap \(Xp^\nu \) may
instead be fixed after the other proof parameters are chosen.

\renewcommand{\thesubsection}{\thesection.E}
\subsection{Common represented-interval
tools}\label{three:E}
Throughout this part we assume the multiplicity bounds stated below.

\subsubsection*{1. Hypotheses and notation}

Let \(N\) have three prime factors counted with multiplicity, let
\(p\) be its least prime factor, and suppose

\[
p^3\le N\le p^4(1+O(p^{-1})),\qquad X=\sqrt N,\quad M=N/p,\quad s=X/p,\quad L=\log(2N).
\]

Suppose a sequence of length \(N\) is free, meaning that no nonempty
selection has least-positive height sum \(N\) under one common unit
multiplier. Assume that a family \(A\) of distinct unit types
satisfies

\[
|A|=Xp^{o(1)},\qquad c_x\ge J=\lfloor X/L^4\rfloor\quad(x\in A).
\tag{E.1}\label{three:eq:E.1}
\]

The notation includes the lower subpower bound. Reserve
\((H=\lfloor J/L\rfloor)\) copies per type. In the estimates below, a
fixed positive fraction of \(H\) is interchangeable with \(H\). No
proper-subgroup theorem is used after \eqref{three:eq:E.1}.

We use the general local-height bound proved in Section~\ref{sem:proof}, Part E.A:

\[
\#\{x\in A:[ux]_N\le V\}
\ll 1+\sqrt{N/J}+V/J+V^2/N,\qquad V\le N/2,
\tag{E.2}\label{three:eq:E.2}
\]

for every unit \(u\). Its proof applies to an arbitrary modulus:
divide the positive integer heights by their ordinary gcd \((a unit)\),
use Kneser growth modulo their maximum, and append the remaining copies.
Thus the fact that \(M\) is composite creates no extra hypothesis in
\eqref{three:eq:E.2}.

\subsubsection*{2. Reset above the largest proper
subgroup}

\textbf{Lemma 1.} Fix \(\theta>0\). If a unit chart represents every
integer in \([F,U]\) without using the reserve, and

\[
1\le F\le U/100,\qquad Mp^\theta\le U<N,
\]

then some unit chart has at least \((U/X)p^{-o(1)}\) distinct reserve
types in a positive dyadic band of heights at most \(F\).

\textbf{Proof.} Put \((D=\lceil10N/U\rceil)\), \((R=2N/H)\), and
\((w=U/X)\). Then \((D<p)\), \((D=o(H))\), \((R=Xp^{o(1)})\), and
\((w\ge sp^\theta\ge p^{1/2+\theta})\). Every integer in \([1,D]\) is a
unit. The Farey-neighbour argument in Section~\ref{sem:proof}, Part B, Section 1,
therefore supplies signed primitive relations

\[
dx\equiv\pm v\pmod N,\quad d\le D,\quad v\le U/5,\quad dv\le N/2.
\]

Their coordinates are units, because \((d<p)\) and \(x\) is a unit. A
negative numerator \((v\ge F)\) gives a witness: solve \((vk+d\ell=N)\),
\((1\le k\le d<p)\), and combine a representation of \(v\) with
\(d\) reserve copies. A positive numerator \((v\ge N/H)\) gives a
witness by choosing \((i\in[F,F+v-1])\) with \((di\equiv N\pmod v)\);
then \((i\le U)\), \((di<N)\), and \((0<(N-di)/v\le H)\).

For the remaining positive numerators \((F<v\le R)\), use dyadic scales
\((v\asymp P_1,d\asymp Q)\), with \((t\le t_d<2t)\) partners per
denominator. Residue padding gives a represented interval with

\[
F'\le2QP_1,\qquad U'\gg QU+tP_1H.
\]

The argument uses only unit coordinates and the reserve, not primality
of \(M\). Groups whose last endpoint is at most a large constant times
\(M\) cost at most \((p^{o(1)}M^2/(UH))\). Otherwise the exterior
Farey test has order \((O(N/U')<p)\). Relative to one reference fraction
\((a/b)\), it gives

\[
tda\equiv kN\pmod b
\]

with a testing multiplier of size \((O(\min(D/Q,R/(tP_1))))\) (rename
that multiplier if needed to distinguish it from the occupancy
parameter), and \((|k|\ll1+bQP_1/N)\). Summing the soluble residue
classes by \(\sum_{j\le T}(j,b)\le T\tau(b)\) gives exactly the
denominator-group bound

\[
p^{o(1)}\left(M^2/(UH)+D^2R/N+R^{1/2}D^{1/4}\right).
\tag{E.3}\label{three:eq:E.3}
\]

Each term is \((o(|A|))\). Relative to \(X\), they are at most

\[
p^{-1-\theta+o(1)},\qquad
p^{-1-2\theta+o(1)},\qquad
p^{-1/2+o(1)},
\]

respectively; here \((N\ge p^3)\). At least a fixed positive proportion
of \(A\) therefore has signed numerator at most \(F\). There are
\((O(DL))\) sign, denominator, and dyadic-band choices, so one contains
\((|A|/(DL)=wp^{-o(1)})\) types. Reverse the unit chart for a negative
band. \(\square\)

The congruence in the proof is the same one as the fully expanded proof
in Section~\ref{sem:proof}, Part B; to avoid variable overloading it can
equivalently be written \((jda\equiv kN\pmod b)\),
\((j\ll\min(D/Q,R/(tP_1)))\).

\textbf{Lemma 2 (targeted exclusion).} Under the hypotheses of Lemma 1,
no represented interval can additionally satisfy, for fixed
\(\gamma>0\),

\[
F^2/w\le Np^{-\gamma},\qquad F/w^2\le p^{o(1)},\qquad w=U/X.
\tag{E.4}\label{three:eq:E.4}
\]

\textbf{Proof.} Lemma 1 gives \((b\ge wp^{-o(1)})\) types in a band of
maximum \((v\le F)\). Divide by their ordinary gcd. Kneser residue
padding followed by unused copies gives a new interval with

\[
F_1\ll v^2/b,\qquad U_1\gg Hbv.
\]

The seed is below \(N\) by the first condition in \eqref{three:eq:E.4}. Its per-type
residue reserve \((O(v/b))\) is \((o(H))\), since
\((v/b\le Xw^{-1/2}p^{-\gamma/2+o(1)})\). The seed is negligible
relative to the endpoint by the second condition. If the endpoint is
below \(N\), put \((w_1=U_1/X)\); then

\[
w_1\ge w^2p^{-o(1)},\qquad F_1/w_1\le p^{o(1)}.
\]

At subsequent stages this latter bound makes every new seed at most
\((Xp^{o(1)}<N)\), and every residue reserve \((p^{o(1)}=o(H))\). The
exponent of \(w\), initially at least \((1/2+\theta)\), doubles at
each stage up to subpower losses. A bounded number of stages forces an
endpoint at least \(N\). Each stage constructs an alternative interval
from a fixed fraction of the stocks; reservations are not cumulatively
consumed. \(\square\)

\subsubsection*{3. Short neighbourhoods and intermediate positive
relations}

All conclusions in Sections 3--4, 7, and the denominator lemma of
Section 8 of Section~\ref{sem:proof}, Part C extend after replacing its prime
symbol \(q\) by the integer \((M=N/p)\). In those sections every
exterior testing denominator is strictly below \(p\), and every
constructed chart is a product of full unit coordinates. The quotient
ring modulo \(M\) is never used.

For the quantitative bounds, write
\((s=p^\delta)\); now \((1/2\le\delta\le1+o(1))\). In a positive dyadic
box with numerator endpoint \(P_1\) and denominator endpoint
\((Q\le2P_1)\), a type and its \(t\) partners with one fixed
denominator give

\[
F\ll QP_1+P_1F_0,\qquad U\gg J(Q+tP_1),
\]

where \((F_0=O(p^{2\eta}))\) for the small primitive blocks of Section~\ref{sem:proof}, Part C. For fixed \((a\le10^{-5})\) and sufficiently small \(\eta>0\):

\begin{itemize}
\tightlist
\item
  No positive relation has \((sp^a\le P_1\le\sqrt Xp^{4a})\):
  \((F^2/(U/X)\ll P_1^3p^{o(1)}\le Np^{-.4})\), so Lemma 2 applies.
\item
  At \(\sqrt Xp^{4a}\le P_1\le Xp^{-.001}\), the short-vector exclusion
  uses first coordinates at most \(\sqrt Xp^{-3a+o(1)}<p\). The relative
  partner bound is \[
  p^{o(1)}\{t/P_1+1/P_1+Q/X+F_0/X+p^{-a}\}=p^{-c}
  \] for a fixed \((c>0)\).
\item
  With both coordinates in \([sp^{-4a},sp^{4a}]\), the one-chart proof
  for \(\delta\le.9\) and the two-chart divisor proof for \(\delta>.9\)
  are unchanged. They give at most \(sp^{-12a+o(1)}\) partners per
  type. Their only modulus requirements are full unit coordinates,
  \((N=p^2s^2)\), and \((s\le(1+o(1))p)\).
\item
  For coordinates bounded by \((sp^{-\xi})\), the common-denominator
  stopping argument and Lemma 2 put their denominators in one integer of
  size \((sp^{o(1)})\).
\end{itemize}

These are positive full-modulus estimates. They do not remove the
foreign quotient alternatives in a two-stock lemma; in particular they
do not themselves prove stock concentration or the physical short-ratio
theorem.

\subsubsection*{4. Translated windows when at most one small prime is
present}

The translated-window proof in Section 5 of Section~\ref{sem:proof}, Part C
extends under the following additional condition:

\[
\text{every prime divisor of }N\text{ other than }p\text{ exceeds }p^{1.02}.
\tag{E.5}\label{three:eq:E.5}
\]

It also extends, without \eqref{three:eq:E.5}, whenever \((N=p^2q)\) or \((N=pq^2)\),
\((p<q)\), in the stated quartic range. In each case a translated
interval of width \((CX)\), for fixed \((C>0)\), contains fewer than
\((Xp^{-.01})\) distinct frequent unit types in every unit chart.

To justify the extension, use precisely the parameters of that proof:
\(\omega=.01\), \(\Delta=p^{-.05}\), \(D\asymp\sqrt{N/W}\), maintained
span \((W\gg Xp^{-\omega})\). Every initial or replacement Farey
denominator is

\[
O(\sqrt Xp^{\omega/2}+sp^\omega).
\tag{E.6}\label{three:eq:E.6}
\]

Under \eqref{three:eq:E.5}, \eqref{three:eq:E.6} is \((O(p^{1.01+o(1)}))\), below every other prime.
For \((N=p^2q)\), the ratios of the two terms in \eqref{three:eq:E.6} to \(q\) are at
most

\[
p^{.505}q^{-3/4}\le p^{-.245},\qquad p^{.01}q^{-1/2}\le p^{-.49}.
\]

For \((N=pq^2)\), they are at most

\[
p^{.255}q^{-1/2}\le p^{-.245},\qquad p^{-.49}.
\]

Thus all nonunit denominators and inverse multipliers in that proof can
be divisible only by \(p\). No occurrence of primality of the former
symbol \(q\) remains: nontrivial difference gcds are units unless they
contain a prime divisor of \(N\); a nonunit gcd leaves at most
\((CX/p=o(Xp^{-.01}))\) possible heights, independently of which prime
divides it. The signed inverse repair \((v'=v-\operatorname{sgn}(v)d)\)
is now a full unit, and every replacement denominator \((e+jd)\) is also
a full unit. The positivity margin, the total trim cost
\(\sqrt Xp^{.07+o(1)}\), and the final exact-length padding calculation
are unchanged. Multiplicity of \(p\) in \(N\) is irrelevant to being
a unit.

The same Fejér calculation as Section 6 then proves the largest-height
positive partner count for \((P_1\ge Xp^{-.001})\). The total
nonunit-frequency weight remains \((O(1/(\alpha p^2)))\), with at most
three distinct prime divisors changing only the constant.

Part F proves the unrestricted translated-window theorem, including the
case of two small distinct prime divisors.

\renewcommand{\thesubsection}{\thesection.F}
\subsection{Translated windows for all three-factor
moduli}\label{three:F}
\subsubsection*{Hypotheses on multiplicities}

Let \(N\) have three prime factors counted with multiplicity, let \(p\)
be its least prime factor, and assume \[
p^3\le N\le p^4(1+O(p^{-1})),\qquad X=\sqrt N,\quad M=N/p,\quad s=X/p,\quad L=\log(2N).
\] Suppose a free sequence of length \(N\) has a family \(A\) of
distinct unit types with \[
|A|=Xp^{o(1)},\qquad c_x\ge J=\lfloor X/L^4\rfloor\quad(x\in A),
\] where the subpower notation includes a lower bound. These are
hypotheses, not a stock-concentration conclusion.

We use Lemmas 1--2 of Part E: the uniform reset above \(Mp^\theta\), and
the targeted interval exclusion \[
w=U/X,\quad F^2/w\le Np^{-\gamma},\quad F/w^2\le p^{o(1)}.
\tag{F.TW1}\label{three:eq:F.TW1}
\] Their proofs do not use primality of \(M\), and all exterior testing
multipliers there are below \(p\). We also use the general local-height
estimate \[
\#\{x\in A:[ux]_N\le V\}
 \ll1+\sqrt{N/J}+V/J+V^2/N,\qquad V\le N/2.
\tag{F.TW2}\label{three:eq:F.TW2}
\]

\textbf{Theorem.} For every fixed \(C>0\), every unit chart, and all
sufficiently large \(p\), a translated interval of width at most \(CX\)
contains fewer than \(Xp^{-1/100}\) types of \(A\). The conclusion
includes three distinct primes with a second prime arbitrarily close to
\(p\).

We use the interval estimate to bound the number of types in a positive window. When dividing a nonunit Farey remainder, we retain the contributions from all rows.

\subsubsection*{1. A stronger positive-window
bound}

Fix any \(\epsilon>0\). Uniformly for \(V\le CXp^{.04}\), in every unit
chart, \[
 B(V):=\#\{x\in A:[ux]_N\le V\}
 \le p^\epsilon\max\{\sqrt s,\ V/N^{1/3}\}
\tag{F.TW3}\label{three:eq:F.TW3}
\] for sufficiently large \(p\) (enlarging the fixed constant causes no
change).

Suppose this fails. Pigeonhole in positive dyadic bands and absorb
logarithms by slightly decreasing \(\epsilon\). We obtain \(b\) distinct
heights in one band such that \[
b\ge p^{\epsilon/2}\max\{\sqrt s,\ V/N^{1/3}\}.
\] Divide their ordinary gcd, a unit modulo \(N\), and let \(v\le V\) be
the new maximum. The divided weights are primitive and
\(v/2\le w_i\le v\); in particular \(v\ge b-1\).

Keep \(H=\lfloor J/L\rfloor\) copies per original type in reserve.
Kneser growth modulo \(v\) represents every residue using \(O(v/b)\)
summands. Padding by copies of \(v\), then appending the unused copies,
gives an interval \[
 F\ll v^2/b,\qquad U\gg Jbv.
\tag{F.TW4}\label{three:eq:F.TW4}
\] The per-type residue demand is
\(O(v/b)\le N^{1/3}p^{-\epsilon/2}=o(J)\). Its seed is below \(N\):
\(v^2/b\le V N^{1/3}p^{-\epsilon/2}=O(N^{5/6}p^{.04-\epsilon/2})<N\).
All the physical heights are actual because \(V=o(N)\).

If \(U\ge N\), this is already a witness. Otherwise, with \(w=U/X\), \[
w\ge b^2p^{-o(1)}\ge sp^{\epsilon-o(1)},\quad
F^2/w\ll (v/b)^3p^{o(1)}\le Np^{-3\epsilon/2+o(1)},\quad
F/w^2\ll b^{-3}p^{o(1)}.
\] Also \(F/U\ll V/(Jb^2)\le p^{.04-\epsilon+o(1)}/s=o(1)\). These
satisfy \eqref{three:eq:F.TW1} with fixed positive margins. The resulting contradiction
proves \eqref{three:eq:F.TW3}. The construction uses a fixed fraction of the stocks;
all resets have the original physical reserve available.

\subsubsection*{2. Nonunit remainders and their unit
lifts}

Put \(\omega=.01\). We will use Farey denominators \[
 d\le D\ll\sqrt Xp^{\omega/2}.
\tag{F.TW5}\label{three:eq:F.TW5}
\] For large \(p\), \(D<p^2\). If \(d\) is a nonunit then \(\ell=(d,N)\)
is one prime divisor of \(N\), appearing to the first power in \(d\). In
particular \(d'=d/\ell\) is a full unit.

Consider unit types \(x\in A\) for which \[
dx-aN=z,\qquad 0<|z|\le Z
\] for an integer \(a\), where \(Z/\ell\le CXp^{.04}\). Put
\(N_\ell=N/\ell\), \(w=z/\ell\). Then \[
d'x\equiv w\pmod{N_\ell},\qquad (w,N_\ell)=1.
\tag{F.TW6}\label{three:eq:F.TW6}
\]

If \(\ell\mid N_\ell\), \(w\) is a full unit. The \(\ell\) lifts of
\(d'\pmod{N_\ell}\) are units modulo \(N\), and each \(x\) maps to the
signed height \(w\) in exactly one of their charts. Thus \eqref{three:eq:F.TW3} bounds
their number by \(2\ell B(Z/\ell)\), for the two signs.

If \((\ell,N_\ell)=1\), \(w\) may be divisible by \(\ell\); simply
ignoring such heights is not legitimate. Instead partition by
\(e=v_\ell(|w|)\). In the applications below \(Z<N\le2p^4\), so there
are at most five possible values of \(e\). In the \(e\)-th part put
\(t=w/\ell^e\), a full unit, and use \[
\mu_e\equiv d'\ell^{-e}\pmod{N_\ell}.
\] Among the \(\ell\) lifts of \(\mu_e\) modulo \(N\), the unique one
taking a given \(x\) to \(t\) is automatically a unit, because both
\(x\) and \(t\) are units. Thus these types too are covered by at most
\(\ell\) unit charts with positive signed heights at most \(Z/\ell\).

Consequently, uniformly in every nonunit \(d\) satisfying \eqref{three:eq:F.TW5}, \[
\#\{x\in A:0<|dx-aN|\le Z\text{ for some }a\}
 \ll p^\epsilon\left(\ell\sqrt s+Z/N^{1/3}\right).
\tag{F.TW7}\label{three:eq:F.TW7}
\] The constant includes both signs and the bounded number of valuation
parts. This transfer counts actual physical types. It does not assume
that one original projected residue has only one full lift.

Two ranges will be needed. Set \(Y=Xp^{.04}\), and suppose the current
span is \(W\le CX\) and contains at least \(Xp^{-\omega}/2\) types, so
\(W\gg Xp^{-\omega}\).

For \(Z=Y\), and for \(Z\ll\sqrt{NW}\), the right side of \eqref{three:eq:F.TW7}, with
\(\epsilon=.01\), is bounded respectively by \[
p^{.01+o(1)}\left(\sqrt p\,s\,p^{\omega/2}+N^{1/6}p^{.04}\right),
\] and \[
p^{.01+o(1)}\left(\sqrt p\,s\,p^{\omega/2}+N^{1/6}\sqrt W\right).
\] Both are \(O(Xp^{-\omega-c})\) for an absolute \(c>0\); for example
any sufficiently small \(c<.2\) works after absorbing constants. Indeed
the first terms relative to \(Xp^{-\omega}=psp^{-\omega}\) save
\(p^{1/2-.01-3\omega/2}\), and \(N^{1/6}\sqrt W\ll X^{5/6}\) saves at
least \(p^{1/4-.01-\omega}\). The assumption \(Z/\ell\le CXp^{.04}\)
holds in the second range because \[
\sqrt{NW}/\ell\ll X^{3/2}/p\le(1+o(1))X.
\] For unit \(d\), \eqref{three:eq:F.TW2}, in either sign, bounds remainders at most
\(Y\) by \(O(\sqrt Xp^{o(1)}+p^{.08})\), which also saves a fixed power
relative to \(Xp^{-\omega}\).

\subsubsection*{3. Inverse multipliers at a central Farey
crossing}

Let \(a/d\) be reduced, \(d\le D\), and suppose a support interval of
unscaled width \(W\) crosses \(aN/d\). In our application \[
D=\left\lfloor\frac{11}{10}\sqrt{N/W}\right\rfloor,\qquad
d^2W\le\frac{121}{100}N<\frac43N.
\tag{F.TW8}\label{three:eq:F.TW8}
\]

Choose \(v\) with \(va\equiv1\pmod d\), \(0<|v|\le d/2\). If \(v\) is a
full unit, all heights \[
N/d+v(x-aN/d)
\tag{F.TW9}\label{three:eq:F.TW9}
\] are positive, since \(d|v|W<N\).

Suppose \(v\) is not a unit. For every three-factor \(N\) in the stated
range, at most two distinct prime divisors can be at most \(3D\). When
the three primes are distinct, their maximum is at least \(N^{1/3}\),
whereas \(D\ll N^{1/4}p^{.005}\) and \(N^{1/12}p^{-.005}\to\infty\). If
a prime repeats there are already at most two distinct prime divisors.
Also \(3D<p^2\). Thus \(v\) is divisible by exactly one prime divisor
\(\ell\) of \(N\), and at most one other prime can obstruct its nearby
shifts.

The two shifts \(v+d\) and \(v-d\) are prime to \(\ell\), because
\((v,d)=1\). The possible second prime rules out at most one of them:
otherwise it would divide \(2d\) and then \(v\), contrary to reducedness
and oddness. If one is ruled out, replacing it by the next shift of the
same sign, \(v+2d\) or \(v-2d\), is legal. Therefore there are a
positive full unit \(u_+\) and a negative full unit \(-u_-\), both
inverse representatives of \(a\pmod d\), with \[
u_++u_-\le3d,\qquad u_+,u_->0.
\tag{F.TW10}\label{three:eq:F.TW10}
\] If neither choice made all heights in \eqref{three:eq:F.TW9} positive, the distances
from the crossing to the two support endpoints would sum to at least \[
\frac Nd\left(\frac1{u_+}+\frac1{u_-}\right)
 \ge \frac{4N}{3d^2}>W,
\] a contradiction. Thus one legal inverse makes every selected height
positive.

If a selection of \(d\) original heights sums to \(aN\), their
transformed heights \eqref{three:eq:F.TW9} are integers, are congruent to a unit
multiple of the original heights, and sum to \(N\). Positivity therefore
makes them their actual least-positive representatives.

\subsubsection*{4. Eliminating a dense translated
interval}

Suppose an interval of width at most \(CX\) contains
\(b\ge Xp^{-\omega}\) frequent types. A wrap at zero puts at least
\(b/2\) types in a positive interval of width \(CX\), contradicting
\eqref{three:eq:F.TW2}. Work with the ordinary span of the support.

Whenever the gcd \(g\) of its differences exceeds one, \(g\) is a unit:
otherwise the span has at most \(1+CX/p=o(b)\) possible heights. Divide
by \(g\), shrinking the span, and restart. A wrap after division is
again excluded by \eqref{three:eq:F.TW2}.

At a stage with primitive differences and at least \(b/2\) types, let
its span be \(W\) and set \[
h=\left\lceil\frac{2W}{b_{\rm current}-1}\right\rceil,\quad
D=\left\lfloor\frac{11}{10}\sqrt{N/W}\right\rfloor,\quad
Y=Xp^{.04}.
\] Then \(h\ll p^\omega\), \(hW=o(Y)\), \(D=o(J)\), and \eqref{three:eq:F.TW8} holds.
At most two reduced Farey fractions of order \(D\) cross the scaled
support interval, by spacing \(1/D^2\).

The exact-length padding fact used below is elementary. Distinct offsets
in \([0,W]\), including 0 and \(W\), with gcd 1, represent every integer
in \[
[hW,(k-h)W]
\] as a sum of exactly \(k\) offsets for \(k\ge2h\). Kneser growth
modulo \(W\) reaches every residue in at most \(h\) terms; append copies
of \(W\) and fill to \(k\) terms with zero. At most \(k\) copies of any
type are used.

If a crossing \(a/d\) satisfies \(dW\le Y\), every type has signed
remainder at most \(Y\), contradicting \eqref{three:eq:F.TW2} or \eqref{three:eq:F.TW7}. Otherwise
suppose it is at distance at least \(hW/d\) from both endpoints.
Exact-length padding supplies \(d\) support heights summing to \(aN\).
Section 3 gives a unit inverse whose transformed heights are positive
and sum to \(N\), a contradiction.

All remaining crossings are within \(hW/d\) of one endpoint. Trim the
endpoint tail through each such crossing. Every trimmed type has signed
remainder at most \(hW<Y\), so Section 2 bounds each loss by
\(O(bp^{-c})\). Trim through the last left crossing and from the first
right crossing. The survivors lie in a single Farey gap. Restart if
their span is below \(0.9W\), or if their difference gcd is nontrivial.
Each restart shrinks the span by a fixed factor, so only \(O(\log N)\)
stages are possible. Total losses are \(o(b)\); the maintained count
\(b/2\) is justified.

At a stage without restart, the span \(W'\) is at least \(0.9W\) and the
difference gcd is 1. Let \(a/d<b/e\) be its Farey endpoints. At the
support midpoint the two positive remainders satisfy the Farey identity,
so one is at most \(N/(d+e)\le N/(D+1)\). Choose that side, with
denominator \(t=d\) or \(e\). Its remainders have one sign, and all are
positive and at most \(2N/(D+1)\ll\sqrt{NW}\). If \(t\) were a nonunit,
\eqref{three:eq:F.TW7} would bound the whole surviving family by \(o(b)\). Thus \(t\)
is a unit.

In this signed unit chart let \(u,v\) be the smallest and largest
positive heights. Then \[
v-u=tW',\qquad (u,t)=1,\qquad
uv\le\left(\frac{u+v}{2}\right)^2
 \le\frac{N^2}{(D+1)^2}
 <\frac{100}{121}NW.
\tag{F.TW11}\label{three:eq:F.TW11}
\] The normalized offsets are primitive. Put
\(h'=\lceil2W'/(b_{\rm current}-1)\rceil\ll p^\omega\). Exact-length
padding gives \(N\) whenever \[
ku\equiv N\pmod t,\qquad
\frac{N+th'W'}v\le k\le\frac{N-th'W'}u,\qquad k\le J.
\tag{F.TW12}\label{three:eq:F.TW12}
\] The real interval for \(k\) has width \[
\frac{tW'(N-h'(u+v))}{uv}>t:
\] use \eqref{three:eq:F.TW11}, \(W'\ge.9W\), and \(h'(u+v)=o(N)\). Since \((u,t)=1\),
it contains an integer in the required residue class.

If \(v\le Y\), \eqref{three:eq:F.TW2} again contradicts the surviving count. Thus
\(v>Y\), and the first admissible integer is at most \[
N/v+h'+t+1\le Xp^{-.04}+O(p^\omega+\sqrt Xp^{\omega/2})=o(J).
\] The two inequalities in \eqref{three:eq:F.TW12} imply \(k\ge2h'\), so exact-length
padding applies using available stocks. The selected actual heights sum
to \(N\), the final contradiction. This proves the theorem.

\subsubsection*{5. Consequence for large positive
ratios}

The proof in Section 6 of Section~\ref{sem:proof}, Part C now applies to every
three-factor modulus above, without a restriction on the second prime.
In a denominator group of \(t\) partners at numerator height
\(P\ge Xp^{-.001}\), the represented interval gives an empty arc of
length \(\gg tPJ\) for the frequent physical reserve. Put a translated
triangular kernel in the arc and use its nonnegative Fourier
coefficients before translation. The total nonunit-frequency weight is
\[
O(1/(\alpha p^2)),\qquad \alpha\gg tp^{-.001-o(1)},
\] with at most three prime divisors changing only the constant. Unit
frequencies are bounded by the translated-window theorem and the
positive Fejér majorant. The partner count per label is \[
O\!\left(Xp^{-.008+o(1)}/t\right),
\] which saves \(p^{.007-o(1)}\) relative to \(P\).

This proves the translated-window estimate under the frequent-type hypothesis when two distinct prime divisors are small.

\renewcommand{\thesubsection}{\thesection.G}
\subsection{A lower interval-reset
threshold}\label{three:G}
\subsubsection*{Statement and established
inputs}

Let \(N\) have three prime factors counted with multiplicity, with least
prime \(p\), and \[
p^3\le N\le p^4(1+O(p^{-1})),\qquad X=\sqrt N,\quad s=X/p,\quad M=N/p=Xs.
\] Let \(A\) be a family of distinct unit types in a free physical
sequence, with \[
|A|=Xp^{o(1)},\qquad c_x\ge J=X/\log^4(2N).
\] The lower subpower bound on \(|A|\) is part of the hypothesis.
Reserve \(H=J/\log(2N)\) copies of each type; rounding does not matter.

The Part E reset above \(Mp^\alpha\), and its targeted exclusion, are
proved in Part E. They imply the
positive-window bound of Part F: \[
B(V)\le p^\epsilon\max(\sqrt s,V/N^{1/3}),\qquad V\le C Xp^{.04}.                 \tag{G.LR1}\label{three:eq:G.LR1}
\] For every \(d<p^2\) with \((d,N)=\ell>1\), where \(\ell\) is
therefore one prime, valuation normalization and the \(\ell\) unit lifts
give \[
T_d(Z):=\#\{x\in A:0<|dx-aN|\le Z\text{ for some }a\in\mathbb Z\}
 \ll p^\epsilon(\ell\sqrt s+Z/N^{1/3}),                                 \tag{G.LR2}\label{three:eq:G.LR2}
\] provided \(Z<N\) and \(Z/\ell\le C Xp^{.04}\). The proof of \eqref{three:eq:G.LR2}
is Section 2 of Part F. Its only restriction on \(d\) is
\(d<p^2\); its narrower displayed Farey range is an application, not an
additional requirement. If \(\ell\) is coprime to \(N/\ell\), partition
the divided numerator by its \(\ell\)-valuation before lifting. This
includes the otherwise invisible rows.

\textbf{Theorem.} For every fixed \(\theta>0\), a physically represented
interval \([F,U]\), disjoint from the reserve, with \[
F\le U/100,\qquad U\ge X\sqrt s\,p^\theta,\qquad U<N                       \tag{G.LR3}\label{three:eq:G.LR3}
\] forces a unit chart containing at least \((U/X)p^{-o(1)}\) distinct
reserve types in a positive dyadic band of height at most \(F\).

Moreover the targeted exclusion remains valid at this lower threshold:
no such interval can satisfy, for a fixed \(\gamma>0\), \[
F^2/w\le Np^{-\gamma},\qquad F/w^2\le p^{o(1)},\qquad w=U/X.              \tag{G.LR4}\label{three:eq:G.LR4}
\]

\subsubsection*{1. Nonunit exterior denominators are
sparse}

When \(U\ge Mp^{.01}\), the Part E reset already applies. Thus assume \[
U<Mp^{.01}.
\] Set \(D=\lceil10N/U\rceil\) and \(R=2N/H\). For sufficiently large
\(p\), \[
D\ll(X/\sqrt s)p^{-\theta}<p^2,\qquad D=o(H).
\] The elementary Farey-neighbour test, which is a statement about
ordinary fractions and uses no units, gives for every type \(x\) \[
dx\equiv\pm v\pmod N,\quad 1\le d\le D,\quad 0<v\le U/5,\quad dv\le N/2.
                                                                            \tag{G.LR5}\label{three:eq:G.LR5}
\] Zero is impossible, as \(x\) is a unit and \(d<N\).

For each prime \(\ell\mid N\), there are \(O(D/\ell)\) denominators with
gcd \(\ell\). No denominator below \(p^2\) can contain two prime factors
of \(N\), even with multiplicity. Formula \eqref{three:eq:G.LR2}, with \(Z=U/5\),
applies since \[
Z/\ell\le Mp^{.01}/p\le(1+o(1))Xp^{.01}.
\] After summing over these denominators and at most three primes, their
total number of possible types is \[
O\!\left(p^\epsilon\left(D\sqrt s+\frac{DU}{pN^{1/3}}\right)\right)
 \ll p^\epsilon\left(Xp^{-\theta}+N^{2/3}/p\right)=o(Xp^{-o(1)}).          \tag{G.LR6}\label{three:eq:G.LR6}
\] The last step uses \(N^{1/6}/p\le p^{-1/3+o(1)}\), and takes
\(\epsilon\) smaller than \(\theta/4\) and an absolute constant. Discard
these exceptional types. Every remaining chosen denominator \(d\) is a
full unit, and hence so is its remainder \(v\).

\subsubsection*{2. Nonunit completion multipliers are also
sparse}

Consider a negative relation \(dx\equiv-v\pmod N\), with \(v\ge F\). Let
\(1\le k\le d\) solve \[
vk\equiv N\pmod d,\qquad a=(N-vk)/d.
\] We have \(a>0\), since \(vk\le dv\le N/2\), and \[
kx\equiv a\pmod N.
\] If \(k\) is a unit, multiply a physical representation of \(v\) by
\(k\) and add \(d\) reserve copies of \(x\). Their actual positive
heights sum to \[
kv+da=N,
\] a witness. There are enough reserve copies because \(d=o(H)\).

If \(k\) is not a unit, then \(p\le k\le D<p^2\), its gcd with \(N\) is
a single prime, and \[
0<a\le N/d\le N/k.
\] Formula \eqref{three:eq:G.LR2} applies with \(Z=N/k\), because for its prime gcd
\(\ell\), \[
Z/\ell=N/(k\ell)\le N/p^2\le(1+o(1))X.
\] Summing \eqref{three:eq:G.LR2} over \(k=\ell j\le D\) gives \[
\sum_{\substack{k\le D\\(k,N)>1}}T_k(N/k)
 \ll p^\epsilon\left(D\sqrt s+\frac{N^{2/3}}p\log(2N)\right)
 =o(Xp^{-o(1)}).                                                        \tag{G.LR7}\label{three:eq:G.LR7}
\] Thus, after one more negligible deletion, every negative relation in
\eqref{three:eq:G.LR5} has \(v<F\). 

For a positive relation with \(v\ge N/H\), choose \[
i\in[F,F+v-1],\qquad di\equiv N\pmod v.
\] This is possible because \((d,v)=1\), as in the primitive Farey test.
Its actual represented value is below \(U\), and \[
di\le dF+dv\le N/10+F+N/2<N,
\] The remaining coefficient \((N-di)/v\) lies in \([1,H]\). In the unit
chart \(d\), the representation of \(i\) and that many reserve copies of
\(x\) give sum \(N\). Hence positive remainders also satisfy \(v<R\).

\subsubsection*{3. The positive denominator grouping still
closes}

It remains to count positive relations with \(F<v\le R\). Group them in
dyadic numerator and denominator scales \(v\asymp P,\ d\asymp Q\), and
denominator occupancy \(t\). Exactly the residue-padding and
exterior-test proof in Lemma 1 of Part E gives \[
p^{o(1)}
 \left(\frac{M^2}{UH}+\frac{D^2R}{N}+R^{1/2}D^{1/4}\right).             \tag{G.LR8}\label{three:eq:G.LR8}
\] Here the exterior test within that proof is still performed only
after the newly represented endpoint exceeds a sufficiently large
constant times \(M=N/p\). Therefore its testing multiplier remains below
\(p\) and a unit. The original denominators need only be units, which
was established above; they need not be below \(p\).

For precision, a group constructs an interval with seed \(O(QP)\) and
endpoint \(\gg QU+tPH\). Groups whose endpoint is at most a constant
times \(M\) give \(p^{o(1)}M^2/(UH)\). In the other groups, a reference
fraction \(a/b\) gives \[
jda\equiv kN\pmod b,\quad
j\ll\min(D/Q,R/(tP)),\quad |k|\ll1+bQP/N.
\] Since \(b\) is a full unit, soluble residue classes can be summed
with \(\sum_{j\le T}(j,b)\le T\tau(b)\). This yields the last two terms
in \eqref{three:eq:G.LR8}, exactly as in the Part E reset.

Relative to \(X\), the three terms of \eqref{three:eq:G.LR8} are bounded by \[
p^{o(1)}\frac{N}{p^2U}
 \le p^{o(1)}\frac{\sqrt s}{p}p^{-\theta}
 \le p^{-1/2-\theta+o(1)},
\] \[
p^{o(1)}D^2/N\le s^{-1}p^{-2\theta+o(1)},
\] and \[
p^{o(1)}X^{-1/2}D^{1/4}
 \le X^{-1/4}s^{-1/8}p^{-\theta/4+o(1)}.
\] All save a fixed power. At least a fixed fraction of \(A\) therefore
has a signed numerator at most \(F\). The \(O(D\log N)\) denominator,
sign and band choices give at least \[
\frac{|A|}{D\log N}=(U/X)p^{-o(1)}
\] types in one unit chart and one positive band. This proves the
theorem.

\subsubsection*{4. Targeted exclusion and the short-relation
consequence}

For \eqref{three:eq:G.LR4}, apply the reset and Kneser padding exactly as in the targeted exclusion of Part E. A band of \(b\ge wp^{-o(1)}\) types of maximum
\(v\le F\) gives a new seed \(F_1\ll v^2/b\) and endpoint
\(U_1\gg Hbv\), with \[
w_1=U_1/X\ge w^2p^{-o(1)},\qquad F_1/w_1\le p^{o(1)}.
\] The initial seed and reserve demands are valid by \eqref{three:eq:G.LR4}. The new
lower threshold is preserved because \(w\ge\sqrt s\,p^\theta\), and
\(w_1\ge s p^{2\theta-o(1)}\). Subsequent steps can even use the Part E
reset. The positive exponent of \(w\), at least \(1/4+\theta\), doubles
and forces an endpoint at least \(N\) after boundedly many steps. This
proves the targeted exclusion.

Here is the precise consequence for the physical short-ratio proof.
Suppose a failed collision bound supplies one primitive group consisting
of a label and at least \(Pp^{-2\zeta}\) partners with the same
denominator, all positive weights at most \(P\), with the partner
weights in \([P/2,P]\). Its physical stocks give \[
F\ll Pp^{2\zeta+o(1)},\qquad
U\gg XP^2p^{-2\zeta-o(1)},\qquad w\gg P^2p^{-2\zeta-o(1)}.
\] For \[
P\ge s^{1/4}p^{4\zeta},
\] the new threshold holds with a fixed power margin, and
\(F=o(wp^{-o(1)})\). The reset would demand more distinct positive
heights below \(F\) than there are integers. Thus no such group exists.

Consequently, in the common-denominator physical short-ratio argument it
suffices to handle \[
P<s^{1/4}p^{4\zeta}.
\] Writing \(s=p^\delta\), this is \(\sigma=\log_p P<\delta/4+4\zeta\),
uniformly \(\delta\in[1/2,1+o(1)]\). It removes the previous upper strip
near \(\sigma=\delta/2\); it does not by itself settle the remaining
quotient-colour argument at smaller \(P\).

\renewcommand{\thesubsection}{\thesection.H}
\subsection{Finite iteration to every positive
exponent}\label{three:H}
\subsubsection*{Theorem}

Let \(N\) have three prime factors counted with multiplicity, let \(p\)
be its least prime factor, and \[
p^3\le N\le p^4(1+O(p^{-1})),\quad X=\sqrt N,\quad M=N/p.
\] Assume a free sequence has distinct unit types \(A\), with
\(|A|=Xp^{o(1)}\), each of stock at least \(J=X/\log^4(2N)\). The lower
bound implicit in this notation is required. Retain the original
physical reserve \(H=J/\log(2N)\).

For \textbf{every fixed} \(\theta>0\), a physically represented interval
\([F,U]\), disjoint from that reserve, satisfying \[
F\le U/100,\qquad Xp^\theta\le U<N
\] forces at least \((U/X)p^{-o(1)}\) distinct reserve types in one
positive dyadic band of height at most \(F\), in one unit chart.

The targeted exclusion also holds at every such threshold: \[
w=U/X,\quad F^2/w\le Np^{-\gamma},\quad F/w^2\le p^{o(1)}
\] for a fixed \(\gamma>0\) are incompatible with freeness.

There is no assertion at the constant threshold \(U=CX\). All constants
and sufficiently-large bounds may depend on the fixed \(\theta\).

\subsubsection*{1. A quantitative bootstrap
property}

Let \(R(a)\), for a fixed \(a>0\), denote the reset and targeted
exclusion with threshold \(Xp^a\). The Part E reset above \(Mp^\alpha\)
proves \(R(1.1)\): indeed \(M/X=X/p\le p^{1+o(1)}\).

We prove \[
R(a)\quad\Longrightarrow\quad R(3a/5),\qquad0<a\le1.1.                 \tag{H.IR1}\label{three:eq:H.IR1}
\] Finite iteration then gives the theorem for any prescribed fixed
\(\theta\): select \(k\) with \(1.1(3/5)^k<\theta\). This is a finite
sequence of theorems with fixed exponents, not a limit whose estimates
would need to be uniform as \(\theta\) tends to zero.

\subsubsection*{\texorpdfstring{2. Positive windows obtained from
\(R(a)\)}{2. Positive windows obtained from R(a)}}

For every fixed \(\epsilon>0\), the assumed targeted reset gives,
uniformly for \(V\le C Xp^{.04}\), \[
B(V)\le p^\epsilon\max\{p^{a/2},V/N^{1/3}\}.                            \tag{H.IR2}\label{three:eq:H.IR2}
\] The proof is the stronger positive-window argument already written in
Part F. If this bound fails, take a positive dyadic band of \(b\) types
with \[
b\ge p^{\epsilon/2}\max\{p^{a/2},V/N^{1/3}\},
\] divide its ordinary gcd, and let its new maximum be \(v\le V\).
Kneser padding gives \[
F\ll v^2/b,\qquad U\gg Jbv,\qquad w=U/X\gg bv\,p^{-o(1)}.
\] The per-type residue demand is
\(O(v/b)\le N^{1/3}p^{-\epsilon/2}=o(J)\). The seed is below \(N\),
since \(v^2/b\le V N^{1/3}p^{-\epsilon/2}<N\). If the endpoint reaches
\(N\), the witness is immediate. Otherwise \(v\ge b-1\) and \[
w\ge b^2p^{-o(1)}\ge p^{a+\epsilon-o(1)},\quad
F^2/w\le Np^{-3\epsilon/2+o(1)},\quad
F/w^2\ll b^{-3}p^{o(1)}.
\] It remains to check \(F/U=o(1)\) for small \(a\), without the old
crude estimate involving \(p^{.04-a}\). Use both lower bounds on \(b\):
\[
\frac F U\ll\frac{V}{Jb^2}
 \ll p^{o(1)}N^{-1/2}
 \min\!\left(\frac V{p^a},\frac{N^{2/3}}V\right)
 \le N^{-1/6}p^{-a/2+o(1)}=o(1).
\] Thus \(R(a)\) applies and contradicts the assumed dense band. This
proves \eqref{three:eq:H.IR2}.

The valuation-normalized lifting argument now gives, for all \(d<p^2\)
with \((d,N)=\ell>1\), \[
T_d(Z)\ll p^\epsilon\{\ell p^{a/2}+Z/N^{1/3}\},                         \tag{H.IR3}\label{three:eq:H.IR3}
\] whenever \(Z<N\) and \(Z/\ell\le C Xp^{.04}\). The proof handles
repeated \(\ell\) directly and coprime \(\ell\) by partitioning the
divided numerator by its \(\ell\)-valuation. All resulting charts are
full units, and there are \(O(\ell)\) charts and \(O(1)\) valuation
parts.

\subsubsection*{\texorpdfstring{3. Reset with exponent
\(3a/5\)}{3. Reset with exponent 3a/5}}

Put \(b=3a/5\) and assume \(U\ge Xp^b\). If \(U\ge Mp^{.01}\), use the
Part E reset. Otherwise put \(D=\lceil10N/U\rceil\). Then \[
D\ll Xp^{-b}<p^2,\quad D=o(H),\quad U=o(N).
\] Use the same elementary Farey test and the same canonical completion
as in Part G. The nonunit Farey denominators cost, by \eqref{three:eq:H.IR3}, \[
O\!\left(p^\epsilon\left(Dp^{a/2}+N^{2/3}/p\right)\right).
\] For a unit negative remainder, the canonical completion \(vk+dh=N\)
either uses a unit \(k\), giving a witness, or gives \(kx=h\), with
\(k\le D\) nonunit and \(0<h\le N/k\). Summing \eqref{three:eq:H.IR3} over these \(k\)
costs \[
O\!\left(p^\epsilon\left(Dp^{a/2}+N^{2/3}\log(2N)/p\right)\right).
\] Take \(\epsilon<\min(a/40,1/100)\). Relative to \(X\), the first
terms are at most \(p^{-a/10+\epsilon+o(1)}\), and the second at most
\(p^{-1/3+\epsilon+o(1)}\). Both are negligible relative to
\(|A|/X=p^{o(1)}\).

All surviving denominators are full units. The positive large-remainder
completion is unchanged. The remaining positive denominator groups are
still tested above the exterior cutoff \(M=N/p\); their count is \[
p^{o(1)}
 \left(M^2/(UH)+D^2R/N+R^{1/2}D^{1/4}\right),\qquad R=2N/H.
\] Relative to \(X\), these terms are bounded by \[
p^{o(1)}\frac{N}{p^2U}
 \le p^{-b+o(1)},\qquad
p^{-2b+o(1)},\qquad
X^{-1/4}p^{-b/4+o(1)}.
\] Here \(X/p^2\le1+o(1)\) is crucial for the first estimate. Each bound
has a fixed power saving. Hence a positive proportion of \(A\) has
signed remainder at most \(F\). Pigeonholing among \(O(D\log N)\)
choices proves the reset at exponent \(b\).

For the targeted exclusion, a reset band yields \(w_1\ge w^2p^{-o(1)}\),
exactly as in the preceding reset proofs. The new threshold is
preserved. All subsequent seeds are below \(N\), and a bounded number of
doublings, depending on the fixed \(b>0\), forces an endpoint at least
\(N\). This proves \(R(b)\), and therefore \eqref{three:eq:H.IR1}.

\subsubsection*{4. Consequences for final-block
arguments}

\paragraph*{4.1 All fixed-power short ratio
bands}

Suppose the common-denominator star extraction at a physical ratio
height \(P\ge p^{\tau/2}\), with fixed \(\tau>0\), supplies
\(Pp^{-2\zeta}\) distinct partners sharing a denominator, where
\(0<\zeta\ll\tau\). The corresponding primitive block has \[
F\ll Pp^{3\zeta},\qquad U/X\gg P^2p^{-3\zeta}.
\] Use the reset at exponent \(\theta=\tau/2\). The endpoint exceeds its
threshold, while it demands \(P^2p^{-3\zeta-o(1)}\) distinct positive
heights below \(Pp^{3\zeta}\), impossible for \(\tau/2>6\zeta\).

The common-denominator bound and this reset give the required count for short ratios.

\paragraph*{4.2 Intermediate primitive
blocks}

Fix \(0<a<b\), with \(3b<3\), for example \(b=1/1000\). A primitive
block of distinct physical weights of sum \[
p^a\le W\le p^b
\] cannot occur at all if every included physical type has stock at
least \(J\). Reserve the original \(H\) copies. With maximum weight
\(V\le W\) and \(k\) types, ordinary padding gives \[
F\ll V^2/k+V\ll W^2,\qquad U\gg JW,\qquad w=U/X\gg Wp^{-o(1)}.
\] If \(U\ge N\), the seed \(F<N\) gives a witness. Otherwise apply the
reset at exponent \(a/2\), and targeted exclusion: \[
F^2/w\ll W^3p^{o(1)}\le p^{3b+o(1)}\le Np^{-\gamma},
\qquad F/w^2\le p^{o(1)}.
\] Also \(F/U\ll W/J=o(1)\). These inequalities give a contradiction.

In particular a positive-merge procedure cannot first cross a fixed
small power weight threshold while keeping all its physical stocks and
the reserve. This conclusion is stronger than an \(o(N)\) mass bound,
but still concerns only physical blocks of such frequent types.

\renewcommand{\thesubsection}{\thesection.I}
\subsection{Asymmetric packing and the \texorpdfstring{$p^2q$}{p²q} cutoff}\label{three:I}
Let \[
p<q<p^2+(p+3)/2,\qquad N=p^2q,\qquad m=p^2,\qquad M=pq,\qquad X=\sqrt N.
\] Assume that a free sequence S of full length N exists. A free
sequence has no nonempty selection summing to N in least positive
representatives after a common unit multiplier.

The primary-class and stock inputs are proved in Part A and Part B. The
common analytic inputs are the reset at every fixed threshold
\(Xp^\theta \) and the positive-window/translated-window proofs. This part
supplies the new endgame: a polynomially accurate low-height partition,
large-product positive collisions, and an asymmetric pair of lists. No
constant-height heavy-endpoint deletion is needed.

\subsubsection*{1. What an arbitrary small-power reset
implies}

Fix a bootstrap frequent family \(A_{0} \) with stocks at least
\(J_{0} =X/\log ^{4} (2N)\), with the usual harmless change of logarithmic power
if necessary. Keep \(H_{0} =J_{0} /\log (2N)\) copies of each type in reserve. The
stock theorem supplies this family with mass N\ensuremath{-}o(N), \(|A_{0} |=Xp^{o(1)}\).
The common reset theorem has the following form:

For every fixed \(\theta >0\), an interval {[}F,U{]}, represented in a unit
chart without the bootstrap reserve, with \(F\le U/100\) and \(U\ge Xp^\theta \),
gives at least \((U/X)\)\(p^{-o(1)}\) distinct bootstrap types in a
positive band of heights at most F. Its targeted exclusion is valid if
\[
F^2/(U/X)\le Np^{-\gamma},\qquad F/(U/X)^2\le p^{o(1)}
\tag{I.A1}\label{three:eq:I.A1}
\] for a fixed \(\gamma >0\).

We need a slightly stronger, immediate consequence.

\textbf{Small-start corollary.} Fix \(d<1/10\) and \(a>0\). No
represented interval with \(F\le p^d\) and \(U\ge Xp^a\) exists, provided the
representation leaves the bootstrap reserve available.

Indeed apply the reset once. If the resulting count exceeds F there is
already a contradiction. Otherwise obtain \(b\ge p^{a-o(1)}\) distinct
primitive positive heights in a band, of maximum \(v\le F\). Their ordinary
gcd is a unit, since all heights are below p.~Using a fixed fraction of
the reserved copies, ordinary residue padding gives \[
F_1\ll v^2/b,\qquad
w_1:=U_1/X\gg bv\,p^{-o(1)}.
\] The per-type reserve demand \(O(v/b)\) is negligible. In particular
\(w_{1} \ge b^{2} p^{-o(1)}\ge p^{2a-o(1)}\), and \[
\frac{F_1}{w_1^2}\ll b^{-3}p^{o(1)},\qquad
\frac{F_1^2}{w_1}\ll (v/b)^3p^{o(1)}\le p^{3d+o(1)}.
\] The new start is below N, and \(F_{1} /U_{1} =o(1)\). The targeted exclusion
\eqref{three:eq:I.A1}, with an unused fixed fraction of the bootstrap reserve, is
therefore a contradiction. The finite iteration in the reset proof uses
alternative constructions, so no cumulative consumption is being
assumed.

The same conclusion applies to a primitive block whose physical stocks
are each much larger than its maximum weight, and whose interval was
constructed with a different, smaller reserve. Temporarily remove the
bootstrap-reserved copies from its physical types. For every affected
type \(H_{0} \le c_x/\log (2N)\); therefore the loss is at most a logarithmic
fraction of its total weighted mass, not \(H_{0} \) times an unrelated
maximum number of types. Ordinary padding still has start \(O(W^{2} )\),
where W is the sum of its distinct weights, and loses \(O(W^{2} )\) at the
upper endpoint. Thus a block with \(W\le p^{d/2}\) and endpoint at least
\(2Xp^a\) would contradict the small-start corollary.

In particular every original unit stock is less than \(2Xp^a\) for all
sufficiently large p.~This is an absolute stock bound, with no deletion
error depending on a.

\subsubsection*{2. A polynomially accurate
partition}

Fix a short-ratio separation exponent \(\tau >0\), sufficiently small. The
positive-ratio estimates below have a fixed strict exponent margin
\(c_{0} =c_{0} (\tau )>0\) before the auxiliary losses. Choose constants in the
order \[
0<a\ll b\ll\lambda\ll\eta\ll c_0,\tau,\qquad
4(\eta+\tau)<1/10.
\tag{I.A2}\label{three:eq:I.A2}
\] All these constants are fixed before p tends to infinity. For example
require \(b>10a\), \(\lambda >10b\), \(\eta >10\lambda \), and finally make \ensuremath{\eta} small enough
for every positive-count margin.

Retain all unit types of stock at least \[
J=\lfloor Xp^{-b}\rfloor.
\] The capped-copy theorem and proper-subgroup equalities show that
their original positions number \[
N-O\!\left(Np^{-2b/3+o(1)}+N/p\right).
\tag{I.A3}\label{three:eq:I.A3}
\] No upper-stock deletion is made. The absolute bound from Section 1
applies to every retained stock. Reserve \[
H=\lfloor Xp^{-2\lambda}\rfloor
\] copies of each retained type. The reserve loss is at most
\(Np^{b-2\lambda +o(1)}\) because there are at most \(Xp^b\) retained types.
The remaining stocks are \((1- o(1))\)J or larger.

Merge blocks whose labels have a positive full-unit ratio of height at
most \(p^\tau \), scale the weights by the two reduced coordinates, divide
their common gcd, and pool coinciding labels. A block starts with one
physical type of weight one. Before a first crossing of weight sum
\(p^\eta \), all weights and the weight sum after a merge or pooling lie
below \[
4p^{2(\eta+\tau)}.
\] The standard primitive padding lemma supplies an interval with start
at most \(p^{4(\eta+\tau)+o(1)}\) and endpoint at least \[
(1-o(1))JW\ge Xp^{\eta-b-o(1)}
\] if its new primitive weight sum W is at least \(p^\eta \). The
small-start corollary, with exponent \((\eta - b)\)/2, rules out that first
crossing. Thus the merging process never creates a block of weight sum
\(p^\eta \). It terminates with:

\begin{itemize}
\tightlist
\item
  distinct full-unit labels \(x_i\);
\item
  disjoint physical supports and positive primitive weights of sum below
  \(p^\eta \);
\item
  no positive full-unit label ratio of height at most \(p^\tau \);
\item
  represented intervals \([f_i,E_i]\), disjoint from the final reserve,
  with \(f_i\le Cp^{2\eta }\) and \(E_i\ge J/2\).
\end{itemize}

The small-start corollary also gives \[
E_i\le T:=2Xp^a
\tag{I.A4}\label{three:eq:I.A4}
\] for every block. The reserve-removal argument in Section 1 justifies
using the bootstrap reset for this conclusion.

Weights are at least one. Summing the endpoint losses, the final reserve
loss, and \eqref{three:eq:I.A3}, gives \[
\sum_iE_i\ge N-O(Np^{-c_{\rm mass}}),
\qquad c_{\rm mass}>3a,
\tag{I.A5}\label{three:eq:I.A5}
\] after decreasing the margin slightly. Explicitly the losses have
relative exponents \[
-2b/3+o(1),\quad -1,\quad b-2\lambda,\quad
-3/2+b+2\eta+o(1).
\] The last term bounds the padding loss \(Cp^{2\eta }\) per block. There
are at most \(Xp^b\) blocks.

\subsubsection*{3. The secondary pair test without the half-quotient
restriction}

We state the extension needed for large-product collisions. Let two
virtual unit stocks have endpoints \(U\ge V\), with \(UV>N\) and \(U\ge X\).
If \(q>p^{2} \), assume also \(U>q\); Section 4 verifies this automatically
in the application.

The primary pq-quotient alternative from Part B remains
valid: \[
\begin{gathered}\text{full positive rectangle};\quad\text{positive rectangle modulo }M;\\
\text{signed unit fraction modulo }m\text{ of product }<2m/q.\end{gathered}
\tag{I.A6}\label{three:eq:I.A6}
\] Here a positive rectangle for modulus h has reduced numerator
\(<h/V\) and denominator \(<h/U\).

For the secondary quotient the corresponding alternatives are: \[
\begin{gathered}\text{full positive rectangle};\quad\text{positive rectangle modulo }m;\\
\text{signed unit fraction modulo }M\text{ of product }<2q.\end{gathered}
\tag{I.A7}\label{three:eq:I.A7}
\] When \(q>m\), also allow the exceptional projection r\ensuremath{\equiv}\ensuremath{\pm}1 modulo q.
This last alternative has only four possible full ratios when combined
with the foreign alternative of \eqref{three:eq:I.A6}.

For \(q<m\), use the least circular gap with \[
Q=\min(V,\lfloor X\rfloor)<m,\qquad dr=\pm v\pmod N,
\quad d\le Q,\quad0<v\le N/(Q+1),\quad dv<N.
\] The numerator is within U. If p divides d, its valuation in d and v
is exactly one, because \(d<m=p^{2} \) and r is a unit modulo \(p^{2} \).
Division by p gives the signed foreign M-fraction of product \(<q\), in
unit coordinates. If q divides d, divide by q to obtain \[
br=\pm a\pmod m,\qquad qb\le V,\quad qa\le U,\quad ab<m/q<p.
\] These reduced coordinates are full units.

For a unit negative relation, use the canonical positive solution \[
vk+dl=N,\qquad1\le k\le d,\quad l>0.
\] If k is a unit, it is a witness. A p-divisible failure is foreign,
and cannot have \(p^{2} \) dividing both k and l: writing \(k=mk{}^{\prime} \),
\(l=ml{}^{\prime} \) would give \(vk{}^{\prime} +dl{}^{\prime} =q\), hence \(d<q<m\le k\), contrary to
\(k\le d\). A q-divisible failure with \(l>v\) is replaced by
\((k+d,l- v)\). This has first coordinate prime to q. If it were
divisible by \(p^{2} \), the two shifted coordinates would be m j,m t, and
\[
vj+dt=q.
\] Then \(d<q\), contradicting \(q\le k\le d\). Thus a nonunit shifted
solution is again a genuine unit-coordinate M-fraction after division by
p.~If \(l\le v\), division by q gives the small positive secondary
fraction.

Process the signed secondary fractions exactly as in the primary proof,
now with kernel q and quotient m. Write \(br=\pm a+t\) m. If q divides t,
it is a full relation; three consecutive positive completions handle an
exact negative relation because \(3ab<N\). Otherwise choose the inverse
of t or \ensuremath{-}t modulo qb. The negative case gives \[
k<qb,\quad l=(m-ak)/b>0,\quad kr=l\pmod N,
\quad k(qa)+l(qb)=N.
\] If p divides k, the equality \(ak+bl=m\) prevents a second p factor,
so the foreign fraction is valid. In the positive case, a coordinate
outside the claimed rectangle gives \[
kr=-w,\quad k<qb\le V,\quad w=(m-ak)/b\le U,\quad kw<N.
\] Apply the preceding negative test. Any residual q-divided obstruction
has \(k_{0} <b\) and \(l_{0} <m/\)\((qb)\), so \(ak_{0} \equiv bl_{0} \) modulo m is equality
over the integers and contradicts ordinary coprimality. No unit
assumption on these final divided coordinates is needed. This proves
\eqref{three:eq:I.A7} for every \(q<m\), without requiring \(U,V\le m/2\).

For \(q=m+a_{0} >m\) in the subcritical strip, \(a_{0} \le \)\((p+1)\)/2 and
\(X<q<2m\). Take \(Q=\min\{V,\lfloor X\rfloor\}\), so that \(v\le U\) and \(d\le\lfloor X\rfloor<q\). If d has p-valuation one, division gives the foreign
M-fraction. If d has valuation two, \(d=m\); since \(Q\ge m\), the gap
bound gives \(v<q\), so \(v=m\) and r\ensuremath{\equiv}\ensuremath{\pm}1 modulo q. No initial q-division
occurs.

A canonical unit-coordinate negative completion cannot fail at q because
\(k\le d<q\). If k,l are divisible by m, then \(k=l=m\) and \(d+v=q\):
indeed \(k\le d<q<2m\), and \(vk{}^{\prime} +dl{}^{\prime} =q\) with \(d\ge m\) forces \(k{}^{\prime} =l{}^{\prime} =1\).
The shifted solution \[
(m+d,m-v)
\] is positive and a full unit: its first coordinate is prime to p, and
\(q<m+d<2q\). It supplies the witness. All remaining nonunit failures
have exact p-valuation one and are the foreign M-fractions in \eqref{three:eq:I.A7}.
This proves the asserted strip alternative.

For represented blocks, each virtual witness either meets both starts
and transfers to the physical positions, or is marked as a bad virtual
edge because one coefficient is below \(F_{0} =Cp^{2\eta }\). This is the only
alteration to the pair proof.

\subsubsection*{4. Large-product positive collisions have a power
saving}

Put \[
\delta=p^{-\lambda},\qquad\beta=1-\delta,\qquad
K_i^+=\lfloor\beta E_i\rfloor.
\] A positive coincidence between unit multiples reduces to \[
r=y/x=v/d\pmod N,\qquad(v,d)=1,\quad(vd,N)=1,
\quad v\le\beta U,\quad d\le\beta V.
\] Assume \[
vd\ge\beta N.
\tag{I.A8}\label{three:eq:I.A8}
\] Then \(UV\ge vd/\beta ^{2} >N\). Orient \(U\ge V\), so \(U\ge X\). In the strip
\(q>m\), \(U>q\) automatically: otherwise both endpoints are at most q
and \[
vd\le\beta^2q^2<\beta N
\] for large p, since \(q^{2} /N=1+O(1/p)\) while \(\delta \gg 1/p\).

Every positive alternative in \eqref{three:eq:I.A6} or \eqref{three:eq:I.A7} is impossible. Indeed if
\(r=v_{0} /d_{0} \) modulo a quotient h, with \(v_{0} <h/V\) and \(d_{0} <h/U\), then \[
vd_0<\beta h,\qquad dv_0<\beta h.
\] The congruence is equality over the integers, so reduced fractions
coincide. For \(h=N\) this gives \[
vd<N^2/(UV)\le N^2\beta^2/(vd),
\] contradicting \eqref{three:eq:I.A8}; for proper h the contradiction is stronger.

Consequently every nonbad pair in \eqref{three:eq:I.A8} has simultaneous signed foreign
representations \[
ad<2q\pmod M,\qquad uv<2m/q\pmod m.
\tag{I.A9}\label{three:eq:I.A9}
\] There are \(O((1+m/q)\log  N)\) reduced signed fractions in the second
condition. For each of their slopes modulo the common prime p, the
determinant-triangle count bounds the first fractions by
\(O((1+q/p)\log  N)\). The two quotients have lcm N and therefore
determine the full ratio. Since \(q>p\) and \(q\le p^{2} +O(p)\), the number of
full ratios in \eqref{three:eq:I.A9} is \[
O(p\log^2 N).
\tag{I.A10}\label{three:eq:I.A10}
\] The strip exception r\ensuremath{\equiv}\ensuremath{\pm}1 modulo q adds at most four ratios: \eqref{three:eq:I.A6}
there has product \(<2m/q<2\), hence projection \ensuremath{\pm}1 modulo m.

At any label a bad virtual edge has one coefficient below \(F_{0} \). Orient
it as \(kx=- ly\), \(l<F_{0} \), \(k\le T\). The small coefficient is a full
unit, hence so is k. In chart \ensuremath{-}l/x, every physical type in the target
block has positive height at most \(Tp^\eta \). The local-height bound at
stock J gives \[
B(Tp^\eta)\ll1+\sqrt{N/J}+Tp^\eta/J+(Tp^\eta)^2/N
\ll\sqrt X\,p^{b/2+o(1)}.
\] Thus the bad-edge outgoing degree is at most \[
\sqrt X\,p^{2\eta+b/2+o(1)}.
\tag{I.A11}\label{three:eq:I.A11}
\] No undirected maximum-degree assertion is required: sum these
oriented counts.

In \eqref{three:eq:I.A8}, \(\max(v,d)\ge\sqrt{\beta N}\), so one primitive rational
representation contributes \(O(T/X)\)\(=O(p^a)\) coincidences. A fixed
full ratio can have several such representations because \(T>X\). The
determinant-triangle count in the square \([1,T]^{2} \) gives at most
\(O(1+T^{2} /N)\)\(=O(p^{2a})\) primitive rays. Thus the total cost per pair
is \(O(p^{3a})\). There are at most \(Xp^b\) labels. Combining \eqref{three:eq:I.A10}
and \eqref{three:eq:I.A11}, the number of large-product positive coincidences is at
most \[
O\!\left(Xp^{1+3a+b+o(1)}
       +X^{3/2}p^{3a+3b/2+2\eta+o(1)}\right)
=O(Np^{-c_{\rm high}})
\tag{I.A12}\label{three:eq:I.A12}
\] for an absolute constant \(c_{\rm high}>0\), for example any \(0<c_{\rm high}<2/5\)
after making all auxiliary constants small. This is far smaller than
\(Np^{-2a}\).

\subsubsection*{5. All remaining positive
collisions}

We prove a fixed power saving for positive coincidences with reduced
product \[
vd<\beta N.
\tag{I.A13}\label{three:eq:I.A13}
\] The estimate below retains the dependence on the multiplicity \(J\), the reserve \(H\), and the slack \(\delta\).

\paragraph*{5.1 The whole low range is
absent}

Let \(P=\max (v,d)\). The merging step excludes \(P\le p^\tau \). Suppose \[
p^\tau<P\le\sqrt X\,p^{4\tau}.
\tag{I.A14}\label{three:eq:I.A14}
\] Here \(P=o(J)\), and \(F_{0} =o(P)\). Temporarily trim the
bootstrap-reserved copies from the two blocks. This changes each
sufficiently long interval endpoint by at most a logarithmic fraction
and preserves start \(O(p^{2\eta })\). Use only a fixed small fraction of
each remaining block. In chart d/x their two coprime heights are d and
v, so padding gives an interval \[
F\ll P^2,\qquad U\gg JP,\qquad F/U=o(1).
\] Every physical height is actual, because \(Pp^\eta =o(N)\). If \(U\ge N\) it
is already a witness. Otherwise apply the arbitrary-threshold reset to
obtain \(b_{1} \ge Pp^{-b-o(1)}\) bootstrap types at heights at most \(CP^{2} \).
Dividing their ordinary gcd, write \(v_{1} \le CP^{2} \) for the new maximum. A
fixed fraction of the bootstrap reserve yields \[
F_1\ll v_1^2/b_1,\qquad w_1\gg b_1v_1p^{-o(1)}.
\] The residue demand is at most \(Pp^{b+o(1)}=o(H_{0} )\). Moreover \[
\frac{F_1}{w_1^2}\ll b_1^{-3}p^{o(1)},\qquad
\frac{F_1^2}{w_1}\ll(Pp^b)^3p^{o(1)}
\le N^{3/4}p^{12\tau+3b+o(1)}\le Np^{-1/2}
\] after making \ensuremath{\tau} small. The targeted exclusion applies and contradicts
\eqref{three:eq:I.A14}. Thus no label ratio occurs anywhere below
\(\sqrt{X}\)\(p^{4\tau }\).

This argument uses the common reset on the original physical sequence.
It is not a transfer from a logarithmically accurate retained family to
the final lists.

\paragraph*{5.2 Medium heights}

Now \[
\sqrt X\,p^{4\tau}\le P\le Xp^{-.001}.
\] Orient v as the larger coordinate and use dyadic denominator bounds
\(Q\le 2P\). Since \(P=o(J)\), a fixed fraction of each block suffices for
the initial padding; the small slack \ensuremath{\delta} is not used in this range. A
group of t to 2t partners per denominator represents \[
F\ll QP+PF_0,\qquad U\gg J(Q+tP),\qquad F=o(U),\qquad U<N.
\] Its original final reserve H is intact. In particular
\(tP\ll N/J=Xp^b\). The one-exterior-type Farey argument is legal at
order \(O(N/U)\)\(<p\), because \[
N/(JP)\le\sqrt X\,p^{b-4\tau}<p.
\] It assigns every reserved physical type to a nonzero point in its
determinant-N relation lattice in a rectangle with half-sides \[
R_0\asymp NQ/(JtP),\qquad
Z_0\asymp\max(N/H,QP,PF_0).
\] These are exactly the exterior test and lattice count of Section 4 of
Section~\ref{sem:proof}, Part C; all testing multipliers are below p.

Put \(\rho =t\) \(p^\tau /P\). The shrunken first half-side is \[
\rho R_0\ll\sqrt X\,p^{b-3\tau}<p,
\] so all nonzero first coordinates in it are units. Using
\(tP\ll Xp^b\) and \(\lambda \ll \tau \), the second half-side is at most
\(Xp^{b+\tau +o(1)}\). The local-height estimate at stock J excludes at most
\(\sqrt{X}\)\(p^{b/2+o(1)}\) physical types per first coordinate. The
total exclusion is at most \[
Xp^{3b/2-3\tau+o(1)}=o(|A|),
\] because \(|A|\gg Xp^{-a}\). There are no nonzero axis points. Thus
some physical type has no nonzero lattice point in the shrunken
rectangle.

The determinant-N lattice then has \(O(1+R_{0} Z_{0} /N+\rho ^{-1})\) points in the
full rectangle. Each eligible denominator divides a nonzero first
coordinate, so the divisor bound and at most 2t partners per denominator
yield \[
\frac{\#\text{partners}}P
\ll p^{o(1)}
\left\{\frac tP+\frac{p^{b+2\lambda}}P
       +p^b\frac QX+p^b\frac{F_0}X+p^{-\tau}\right\}.
\tag{I.A15}\label{three:eq:I.A15}
\] The first term is at most \(p^{b- 8\tau }\); the third is at most
\(2p^{b- .001}\); all other terms have larger fixed margins or equal
\(p^{-\tau }\). After logarithmic grouping this is \(O(p^{-\tau /2})\). No
quotient primality is used.

\paragraph*{5.3 Largest heights and the vanishing budget
slack}

It remains to treat \[
Xp^{-.001}\le P\le T.
\] The initial two-block padding starts below N: by \eqref{three:eq:I.A13}, \[
dv+O(PF_0)\le(1-\delta)N+o(\delta N)<N.
\] The counts d and v use at most \ensuremath{\beta} of their respective endpoint
budgets. Since \(F_{0} =o(\delta J)\), at least a fixed multiple of \ensuremath{\delta}J remains in
both initial blocks. Subsequent partners have first allowed shift at
most \(PF_{0} =o(\delta JP)\). Therefore a t-partner denominator group represents
an interval below N of length \[
\ell\gg\delta\,tPJ.
\tag{I.A16}\label{three:eq:I.A16}
\] Its reflection is empty of the final physical reserve: one reserved
term at any reflected height would complete a physical sum to N. This
explains exactly where the slack 1\ensuremath{-}\ensuremath{\beta} is spent.

We record the needed quantitative translated-window fact. For the set A
of retained physical types, with original stocks at least \(J=Xp^{-b}\),
every translated interval of width CX contains fewer than \(Xp^{-.01}\)
types, for fixed C and sufficiently small b. The old one-small-prime
proof remains valid for \(p^{2} q\):

\begin{itemize}
\tightlist
\item
  initial and replacement Farey denominators are
  \(O(\sqrt{X}p^{.005}+\sqrt{q}p^{.01})\), both \(o(q)\), uniformly
  \(q>p\);
\item
  the signed inverse repair therefore only needs to avoid p;
\item
  replacing the logarithmic stock by J enlarges the local-height trim
  bound only to \(\sqrt{X}\)\(p^{b/2+o(1)}\);
\item
  its total trim loss is at most
  \(\sqrt{X}\)\(p^{.07+b/2+o(1)}=o(Xp^{-.01})\);
\item
  the final exact-length padding uses at most
  \(Xp^{-.2}+O(\)\(\sqrt{X}\)\(p^{.01})=o(J)\) copies.
\end{itemize}

These are the complete stock-dependent checks in Section 5 of Section~\ref{sem:proof}, Part C, as extended to \(p^{2} q\) in Section 4 of Part E. The
window proof is a separate hypothetical witness construction in S; it
does not consume the reserve used to certify \eqref{three:eq:I.A16}.

Put a translated triangular kernel of common length \(h\asymp \delta tPJ\)
inside the empty interval for each denominator. Its untranslated
normalized Fourier coefficients g(k) are nonnegative, have sum one, and
satisfy \[
g(0)=\alpha=h/N\gg t p^{-.001-b-\lambda},\qquad
g(k)\ll1/(\alpha k^2).
\] Translation changes only phases. Emptiness and Cauchy--Schwarz imply
\[
\alpha^2|A|^2\le\sum_{k\ne0}g(k)|S(kd)|^2.
\] The nonunit-frequency weight is \(O(1/(\alpha p^{2} ))\)\(=o(\alpha ^{2} )\), since
\(\alpha ^{3} p^{2} \gg p^{2-.003-3b-3\lambda }\). For unit k, use a positive Fejér majorant
on the enlarged denominator range \(1\le d\le T\). Its spatial window has
width \(O(N/T)\)\(\le CX\), so the translated-window bound gives \[
\sum_{1\le d\le T}|S(kd)|^2\ll T|A|\,Xp^{-.01}.
\] Summing over denominators and using \(|A|\gg Xp^{-a}\), \(T=2Xp^a\),
then multiplying by at most 2t partners, bounds their number by \[
O\!\left(Xp^{-.008+2a+2b+2\lambda+o(1)}/t\right).
\tag{I.A17}\label{three:eq:I.A17}
\] Relative to \(P\ge Xp^{-.001}\), this saves a fixed power, for example
\(p^{-.006}\). Thus the growing coefficient cap costs only the
explicitly displayed powers after the high-product sector has been
separated.

\paragraph*{5.4 Total positive coincidence
count}

For each label and each oriented dyadic box, a partner pair contributes
\(O(K_i^+/P)\) coincidences. Sections 5.1--5.3 give no low pairs and
\(O(Pp^{-c})\) partners at every larger height, where c may be chosen
below \ensuremath{\tau}/2. The total endpoint bound \(\Sigma E_i\le T|A|\le 2Np^{a+b}\) suffices for
summation. Choose \(a+b\ll \tau \) and absorb logarithms. Together with
\eqref{three:eq:I.A12}, \[
\#\{\text{same-sign coincident pairs in the positive lists}\}
=O(Np^{-c_+}),\qquad c_+>3a.
\tag{I.A18}\label{three:eq:I.A18}
\] The identical estimate holds for any shorter negative lists, after
changing both signs.

\subsubsection*{6. Short negative lists and their opposite-sign
collisions}

Define \[
K_i^-=\min\left(K_i^+,\left\lfloor\frac N{5T}\right\rfloor\right).
\tag{I.A19}\label{three:eq:I.A19}
\] Include only coefficients coprime to N in both lists. Any
opposite-sign coincidence reduces to a unit fraction with coordinate
product at most N/5. The first three positive solutions of its
coefficient identity contain a full-unit multiplier: each of p and q
excludes at most one first coordinate. All three solutions are positive
because the product is below N/3.

If both reduced coefficients meet their blocks' starts, this supplies a
physical witness. Thus every surviving opposite-sign coincidence has a
coefficient below \(F_{0} =Cp^{2\eta }\).

No negative label ratio of height at most \[
h_0=Xp^{-1/10}
\] can occur. Choose one physical representative from each of its two
blocks. Their physical negative ratio has height at most \(h_{0} p^\eta =o(J)\);
its coordinate product is below N/3. Three consecutive positive
solutions then give a witness using at most J copies of each
representative.

Consequently every negative collision pair has height above \(h_{0} \) and
contributes at most \(O(T/h_{0} )\)\(=O(p^{a+1/10})\) coincidences. Its
reduced representation is unique: the two coordinate caps form a
rectangle of area at most N/5, so cross multiplication of two
representations has absolute determinant below N. At a fixed label and
fixed small coefficient, the local-height estimate counts at most
\(\sqrt{X}\)\(p^{b/2+o(1)}\) target physical types, exactly as in
\eqref{three:eq:I.A11}. Different target blocks are disjoint. Summing over at most
\(Xp^b\) labels and \(Cp^{2\eta }\) small coefficients gives \[
O\!\left(X^{3/2}p^{a+3b/2+2\eta+1/10+o(1)}\right)
=O(Np^{-c_-}),\qquad c_->3a.
\tag{I.A20}\label{three:eq:I.A20}
\] For example any \(c_-<3/5\) is available after making the auxiliary
constants sufficiently small.

Within a label there are no coincidences: the positive coefficients are
distinct, the negative coefficients are distinct, and \(K_i^++K_i^-<N\).

\subsubsection*{7. Final length and the repeated-small-prime
theorem}

Write \(S_{+} =\Sigma K_i^+\) before deleting nonunit coefficients. From \eqref{three:eq:I.A5},
\[
S_+\ge N-O(Np^{-c_{\rm mass}}+Np^{-\lambda}+Xp^b).
\tag{I.A21}\label{three:eq:I.A21}
\] Since \(K_i^+\le T\) and N/\((5T)\)\(\le T\), \eqref{three:eq:I.A19} implies \[
K_i^-\ge\frac{N}{5T^2}K_i^+-1.
\] Thus \[
S_-:=\sum_iK_i^-\ge
\frac1{20}p^{-2a}S_+-Xp^b.
\tag{I.A22}\label{three:eq:I.A22}
\] The unit restrictions discard at most \[
O\!\left((S_++S_-)/p+|A|\right)
=O(Np^{-1+a+b}+Xp^b).
\] All deficits in \eqref{three:eq:I.A21}, the floors, and this unit loss are
\(o(Np^{-2a})\), by \eqref{three:eq:I.A2}. Equations \eqref{three:eq:I.A21}--\eqref{three:eq:I.A22} therefore show
that the combined two lists have at least \[
N+\frac1{40}Np^{-2a}
\] entries for sufficiently large p.

Equations \eqref{three:eq:I.A18} and \eqref{three:eq:I.A20} show that passing to their union loses
\(o(Np^{-2a})\) entries. Indeed the loss in a finite multiset is at most
its number of unordered coincident pairs. The union would contain more
than N residues modulo N, a contradiction.

Hence, for all sufficiently large primes \(p<q\) in the stated
subcritical range, \[
\boxed{\,I_1(p^2q)=p^2q\quad\text{if}\quad
q<p^2+(p+3)/2.\,}
\]

The lower bound follows from \(N-1\) copies of a generator. Together with
the construction in Section~\ref{sec:sharp-three} for \(p\ge11\) and
\(q\ge p^2+(p+3)/2\), this proves the classification for \(N=p^2q\)
when \(p<q\) and \(p\) is sufficiently large. The final paragraph of
Section~\ref{sec:three-factor-split} gives the passage to sufficiently large \(N\).

\renewcommand{\thesubsection}{\thesection.J}
\subsection{Physical short relations at order
\texorpdfstring{$pq^2$}{pq²}}\label{three:J}
For \(N=pq^2\), the interval estimate of Part G bounds short positive relations between unit types. Section 6 combines this bound with those for the other ranges.

Let \(N=pq^{2} \), \(p<q\), \(q^{2} <p^{3} +p\), \(X=\sqrt{N}=q\sqrt{p}\), \(M_{0} =q^{2} \), \(M_{1} =pq\)
and \(s=X/p\). The known \(q<2p\) result lets us assume \(q>2p\). Write

\[
 s=p^\Delta,\qquad \tfrac12<\Delta\le1+o(1),\qquad
 X=p^{1+\Delta},\quad q=p^{\Delta+1/2}.
\]

Use the family of physical types from the stock theorem, with stocks
\(\ge J=X/L^{4} \), reserve \(H=J/L\), and \(|A|=Xp^{o(1)}\). Fix
\(0<\tau <10^{-6}\), and then \(0<\zeta <\tau /10^{4} \). All estimates are uniform for
these parameters. The small block parameter \ensuremath{\eta} and physical cap parameter
\ensuremath{\nu} are chosen afterward, below the resulting fixed collision savings.

\subsubsection*{1. Exact reset input and its independent
check}

The lower-reset theorem says that a represented interval {[}F,U{]},
disjoint from the reserve, with

\[
 F\le U/100,\quad X\sqrt s\,p^\theta\le U<N
\]

forces a unit chart with at least \((U/X)\)\(p^{-o(1)}\) distinct
frequent types in a positive dyadic band of height \(\le F\). It also gives
the targeted exclusion \(F^{2} /w\le Np^{-\gamma }\), \(F/w^{2} \le p^{o(1)}\), \(w=U/X\),
at this same threshold.

For clarity, the extension beyond unit Farey denominators \(<p\) is
legitimate for the following concrete reasons. Its \(D=\lceil10N/U\rceil\) is
\(<p^{2} \). For every nonunit \(d\le D\), \((d,N)\) is a prime \(\ell\) and \(d/\ell\)
is a full unit. The valuation-normalized CRT lift estimate of Part F
extends to every such d:

\[
 \#\{x:0<|dx-aN|\le Z\}
 \ll p^\epsilon\bigl(\ell\sqrt s+Z/N^{1/3}\bigr),
\]

when \(Z/\ell\le CXp^{.04}\). Nonunit Farey denominators cost at most
\(p^\varepsilon (D\sqrt{s}+N^{2/3}/p)\). For a unit denominator's negative completion
\(vk+da=N\), a nonunit canonical \(k\le d\) gives \(kx=a\) with \(a\le N/k\);
summing the same estimate costs \(p^\varepsilon (D\sqrt{s}+N^{2/3}L/p)\). In this second
use \(Z/\ell\le N/p^2=s^2\le (1+o(1))X\). Both costs are \(o(|A|)\). The
positive denominator grouping still uses its old exterior cutoff N/p,
and its three errors relative to X are at most

\[
 p^{-1/2-\theta+o(1)},\quad
 p^{-1/2-2\theta+o(1)},\quad p^{-7/16+o(1)}.
\]

The positive-window estimate used here requires only the initial interval estimate. After one application of the exclusion argument the endpoint exceeds \(Xs p^{\theta}\), as required for the next iteration.

\subsubsection*{2. Common denominators and extraction of dense
groups}

The general short-neighbourhood theorem gives a common denominator
integer of size \(sp^{o(1)}\) for the positive unit ratios at one
physical type whose coordinates are \(\le sp^{-.002}\). Its proof uses
only the Part E reset and full-unit denominator products, so applies to
\(N=pq^{2} \) exactly as recorded in Part E, §3. Consequently in a dyadic
ratio-height band P, there are at most \(Pp^{o(1)}\) neighbours at any
physical type, in either orientation.

We prove, for every dyadic \(P=p^\sigma \) in

\[
 p^{\tau/2}\le P\le s^{1/2}p^{2\zeta},
\]

that the number of distinct positive full-ratio pairs is

\[
 O(XPp^{-\zeta}).                                  \tag{J.2.1}\label{three:eq:J.2.1}
\]

These coordinates lie below \(sp^{-.002}\) because \(\Delta \ge 1/2\). Suppose
\eqref{three:eq:J.2.1} fails. Orient the larger coordinate as numerator. A greedy
extraction selects stars with at least \(Pp^{-2\zeta }\) partners sharing one
denominator, whose numerators lie in {[}P/2,P{]}. Remove their physical
types as they are selected. The incident-degree bound ensures that
before half of the original edges are removed, at least \(Xp^{-\zeta -o(1)}\)
physical types have been selected.

The star weights are its corresponding denominator and those distinct partner
numerators; they are primitive. Pool stars of equal unit label. Their
weights remain distinct (equal label and equal weight would be the same
physical type), are \(\le P\), and contain a primitive star. Thus the
pooled blocks have distinct labels and number

\[
 m\ge Xp^{-\sigma-2\zeta}.
\]

Every block has at least \(Pp^{-2\zeta }\) weights in {[}P/2,P{]}, starts and
endpoints satisfying

\[
 F_0\le p^{\sigma+3\zeta},\qquad
 T_0\ge Xp^{2\sigma-3\zeta},\qquad V_0=P.       \tag{J.2.2}\label{three:eq:J.2.2}
\]

These follow from the primitive integer-padding interval with stocks
J\ensuremath{-}H. Its per-type reserve is \(o(J)\), and the original physical reserve
remains untouched.

\subsubsection*{3. The lower reset removes the upper part of the short
core}

If \(P\ge s^{1/4}p^{4\zeta }\), the interval in any extracted block satisfies
the lower reset threshold with a fixed power margin. Indeed
\(U/X\ge P^{2} p^{-3\zeta }\ge \sqrt{s}\) \(p^{5\zeta }\). Its start has height at most
\(F_{0} \le Pp^{3\zeta }\), while the reset supplies at least \(P^{2} p^{-3\zeta -o(1)}\)
distinct heights below it. Since \(\sigma \ge \tau /2\gg \zeta \), this is impossible.

Thus we need only consider

\[
 \tau/2\le\sigma<\Delta/4+4\zeta\le .25+4\zeta+o(1).
                                                        \tag{J.3.1}\label{three:eq:J.3.1}
\]

The estimate therefore applies also near \(\sigma=\Delta/2\).

\subsubsection*{\texorpdfstring{4. All \(non-M_{0} \) alternatives are sparse in
the remaining
core}{4. All non-M\ensuremath{_{0}} alternatives are sparse in the remaining core}}

Put

\[
\begin{gathered}
 \rho=1.02\sigma,\quad T=\lfloor Xp^\rho\rfloor,\quad D=N/T,\quad D_0=N/T_0,\\
 B_0=M_0/T=s p^{-\rho},\qquad B_1=M_1/T=\sqrt p\,p^{-\rho}.
\end{gathered}
\]

Then \(T\le T_{0} \), \(T^{2} >N\), \(2T<M_{1} \), and \(B_{0} ^{3} <M_{0} \). The interval
pair-count hypotheses hold: \(D=o(T_{0} )\), \(F_{0} =o(T_{0} )\), \(DV_{0} <N\), and
\(D^{2} +DF_{0} =o(N)\).

\paragraph*{4.1 Full positives and small-coefficient virtual
witnesses}

The general full-positive block pair count, the same denominator
grouping used in packing §2, gives three exponents for the number of
full positive neighbours, up to \(O(\zeta )\)+o(1):

\[
 2\Delta-4\sigma,\qquad
 1+\Delta-2\sigma-2\rho,\qquad
 \tfrac34(1+\Delta-\sigma).
\]

They are all strictly below the lower exponent 1+\ensuremath{\Delta}\ensuremath{-}\ensuremath{\sigma}\ensuremath{-}2\ensuremath{\zeta} of m. Their
differences before the \(O(\zeta )\) terms are

\[
 \Delta-1-3\sigma,\quad -\sigma-2\rho,\quad
 -\tfrac14(1+\Delta-\sigma).
\]

The first two have fixed margins because \(\sigma \ge \tau /2\), and the last has an
absolute fixed margin.

For a bad virtual witness orient the edge toward its small-coefficient
block. In the chart determined by that coefficient, all physical types
of the target have heights \(\le TP\). Each target block supplies at least
\(Pp^{-2\zeta }\) such distinct physical types; summing at most \(F_{0} \) small
coefficients and applying SH gives outgoing degree at most

\[
 p^{\max((1+\Delta)/2,\,2(\rho+\sigma))+5\zeta+o(1)}.
\]

This is also smaller than m by an absolute power margin. For the larger
term the needed inequality is \(2\rho +3\sigma <1+\Delta \); by \eqref{three:eq:J.3.1}, its left side
is at most 1.26\ensuremath{\Delta}+O(\ensuremath{\zeta}), which is strictly smaller. All small coefficients
are full units because \(F_{0} <p\).

\paragraph*{\texorpdfstring{4.2 Positive \(M_{1} \)
relations}{4.2 Positive M\ensuremath{_{1}} relations}}

Apply the block positive-square lemma, Part K, §1, with the virtual
endpoint T and start \(F_{0} \). Its hypotheses hold:

\[
 B_1^4/M_1\ll p^{-4\rho},\quad
 qB_1^2/M_1=p^{-2\rho},\quad
 F_0B_1^2/M_1\ll p^{\sigma-2\rho-\Delta-1/2+3\zeta},
\]

all tending to zero; also \(T\gg q\) and \(B_{1} ^{2} =o(T)\). Its neighbour
bound is

\[
 p^{o(1)}\bigl((1+q/p+F_0)B_1^2+q\sqrt{B_1}\bigr).
\]

Relative to \(m\ge Xp^{-\sigma -2\zeta }\), the three possible leading exponents,
ignoring \(O(\zeta )\)+o(1), are

\[
 \sigma-2\rho-\tfrac12,
 \quad 2\sigma-2\rho-\Delta,
 \quad \sigma-\tfrac14-\rho/2.
\]

With \(\rho =1.02\sigma \) these are respectively \ensuremath{-}1/2\ensuremath{-}1.04\ensuremath{\sigma}, \ensuremath{-}\ensuremath{\Delta}\ensuremath{-}.04\ensuremath{\sigma}, and
.49\ensuremath{\sigma}\ensuremath{-}.25. The last is at most \ensuremath{-}.1275+O(\ensuremath{\zeta}), so every term is \(o(m)\)
with a power margin. This argument uses actual block intervals and
explicitly excludes inverse digits whose alternative coefficient falls
below its block start.

\paragraph*{4.3 Joint foreign
alternatives}

The joint set \(D_C\) has \(O(qL^{2} )\) full ratios. Its degree relative to
m is at most

\[
 p^{\sigma-1/2+2\zeta+o(1)}\le p^{-1/4+6\zeta+o(1)}.
\]

This is the term that had no saving near the old endpoint \(\sigma =1/2\), and
now has an absolute margin.

\subsubsection*{5. Two actual types give the
contradiction}

Apply the pair lemma in both projections to every virtual pair. If a
pair has no small-coefficient witness, no full positive alternative, no
positive \(M_{1} \) alternative, and is not in \(D_C\), it must be positive
modulo \(M_{0} \). The preceding bounds give a power-saving density for the
undirected exceptional graph. Small-coefficient edges were counted in
one orientation; summing those outgoing counts still bounds the number
of undirected edges.

Delete vertices of exceptional degree above m \(p^{-c/2}\), losing
\(o(m)\), for a sufficiently small fixed \(c>0\). Choose an actual
type and discard its exceptional neighbours. Normalize the remaining
projected classes to fractions of height \(\le B_{0} \), choose a represented
fraction of maximum height and an actual label carrying it, and discard
that second type's exceptions. At least m\ensuremath{-}o(m) labels remain.

Because \(B_{0} ^{3} <M_{0} \), all their rational quotients to the maximal fraction
equal the corresponding short \(M_{0} \) fractions over the integers. The
two-type divisor count bounds their number of projected classes by
\(B_{0} p^{o(1)}\). Each class has at most p\ensuremath{-}1 full unit labels.
Consequently

\[
 m-o(m)\le pB_0p^{o(1)}=Xp^{-\rho+o(1)},
\]

contrary to \(m\ge Xp^{-\sigma -2\zeta }\), since \(\rho - \sigma =.02\sigma \ge .01\tau >2\zeta \). This proves
\eqref{three:eq:J.2.1}.

Each physical pair of ratio height P supplies only \(O(X/P)\)
coincidences in lists capped by fixed multiples of X. Summing dyadic
bands therefore gives \(O(Np^{-c_{1} })\) same-sign coincident pairs
throughout this short core, for some \(c_{1} >0\).

\subsubsection*{6. Full range coverage and small-block
transfer}

We combine the positive-ratio estimates over the following ranges.

\begin{longtable}[]{@{}
  >{\raggedright\arraybackslash}p{(\columnwidth - 2\tabcolsep) * \real{0.5000}}
  >{\raggedright\arraybackslash}p{(\columnwidth - 2\tabcolsep) * \real{0.5000}}@{}}
\toprule\noalign{}
\begin{minipage}[b]{\linewidth}\raggedright
Ratio region
\end{minipage} & \begin{minipage}[b]{\linewidth}\raggedright
Input
\end{minipage} \\
\midrule\noalign{}
\endhead
\bottomrule\noalign{}
\endlastfoot
\(p^{\tau /2}\le P\le \sqrt{s}\) \(p^{2\zeta }\) & Sections 2--5 above \\
\(P\ge \sqrt{s}\) \(p^\zeta \), \(P\le sp^\tau \), smaller coordinate \(Q\le sp^{-3\tau }\) &
Direct-N denominator stopping and the old targeted reset; Section~\ref{sem:proof}, Part D, §3, which uses only full unit charts and
\(N\le \)\((1+o(1))\)p\ensuremath{^{4}} \\
\(P\le sp^\tau \) and \(Q>sp^{-3\tau }\) outside the preceding ranges & The near-s
box \([sp^{-4\tau },sp^{4\tau }]^{2} \) in Part E \\
\(P\ge sp^\tau \) & General medium/largest positive estimates, with the largest
range supplied by Part F \\
\end{longtable}

The first two ranges overlap. In the second range the Part E reset remains
applicable: at a fixed denominator, \(tP\ge sp^\zeta \) would give
\(U\ge M_{0} p^{\zeta /2}\), \(F/w^{2} \le p^{-2\tau -2\zeta +o(1)}\) and
\(F^{2} /w\le s^{3} p^{-5\tau +o(1)}<Np^{-c}\). Thus the existing proof transfers
without any quotient-field assumption.

It follows that all physical same-sign coincidences at reduced heights
\(\ge p^{\tau /2}\) have a fixed power saving, for caps \(\min (.8m_x,\gamma X)\), any
fixed \(\gamma <1\).

Now use the small blocks of packing §3, whose weights sum to \(<p^\eta \)
and whose distinct labels have no positive ratio of height \(\le p^\tau \). For
a label ratio of height \(h\le sp^{\tau /2}\), choose one fixed physical type
in each block. Its physical ratio has height h' in \([h/p^\eta ,hp^\eta ]\), so
\(h'\ge p^{\tau /2}\) and \(h'\le sp^\tau =o(J)\). The physical lists give
\(\gg J/h'\) coincidences, while the virtual block pair contributes
\(O(X/h)\). Their ratio is \(O(p^\eta L^{4} )\), absorbed by the physical
saving. Different label pairs use different physical pairs. Larger label
heights are covered directly by the general positive block estimate with
its near-s parameter \ensuremath{\tau}/2. Choosing \ensuremath{\eta},\ensuremath{\nu} sufficiently small therefore
proves the full positive hypothesis stated in packing §3.

Combining this result with the class and stock
notes, the intermediate-block result, the heavy-endpoint argument, and
the negative/final packing in Part K completes the subcritical equality
proof through Parts C--K.

\renewcommand{\thesubsection}{\thesection.K}
\subsection{Final packing and the \texorpdfstring{$pq^2$}{pq²} cutoff}\label{three:K}
We combine the multiplicity estimate of Part D with the bounds for positive relations from Part J. Section 3 applies these bounds to the lists constructed below.

Write

\[
\begin{gathered}
 N=pq^2,\quad M_0=q^2,\quad M_1=pq,\quad X=q\sqrt p,\\
 s=X/p,\quad L=\log(2N),\qquad p<q,\quad q^2<p^3+p.
\end{gathered}
\]

The known \(p<q<2p\) result lets us assume \(q>2p\). Keep N\ensuremath{-}o(N) unit
positions of stocks between \(J=\lfloor X/L^4\rfloor\) and \(Xp^\nu \), reserving
\(H=\lfloor J/L\rfloor\) copies per type. Here \(\nu >0\) will be chosen
sufficiently small after the other parameters. The number of physical
types is \(Xp^{o(1)}\). All blocks are disjoint families of these types,
with unit label z and distinct primitive positive physical weights w, so
\(x=wz\) mod N. Their represented intervals use no reserve.

We use SH, the general local-height estimate

\[
 \#\{x:[ux]_N\le V\}
 \ll1+\sqrt{N/J}+V/J+V^2/N,\quad V\le N/2,
                                                        \tag{K.0.1}\label{three:eq:K.0.1}
\]

and the elementary block interval with endpoint losses \(O(V^{2} /k+V)\) for
k primitive distinct weights of maximum V. These estimates follow from Section~\ref{sem:proof}, Part E.A, and Lemma~\ref{lem:padding}.

For fixed C, let \(D_C\) be the full unit ratios which are signed
fractions of product \(\le Cp\) modulo \(M_{1} \) and of product \(\le Cq^{2} /p\)
modulo \(M_{0} \). The determinant and Chinese remainder calculation of Part D gives

\[
 |D_C|\ll_C qL^2.                                   \tag{K.0.2}\label{three:eq:K.0.2}
\]

\subsubsection*{1. A positive square modulo pq for interval
blocks}

Suppose all eligible labels have represented intervals \([f_i,E_i]\),
with \(f_i\le F\), \(E_i\ge T\), and are distinct. At a fixed unit z consider
positive reduced fractions a/d modulo \(M_{1} \) with \(a,d\le B=M_{1} /T\), and
all coordinates units. Suppose

\[
 B\to\infty,\quad B^4=o(M_1),\quad qB^2=o(M_1),
 \quad FB^2=o(M_1),\quad B^2=o(T),\quad F=o(q),\quad T>2q.
                                                        \tag{K.1.1}\label{three:eq:K.1.1}
\]

Then the eligible full labels number at most

\[
 p^{o(1)}\left((1+q/p+F)B^2+q\sqrt B\right).       \tag{K.1.2}\label{three:eq:K.1.2}
\]

\textbf{Proof.} Delete projected labels with at most
\(2+\lfloor(q-1)/p\rfloor+\lceil F\rceil\) eligible lifts, paying the first term. In
each of the q rows z'a/d mod N, use dyadic coordinate boxes and
numerator-gcd parts exactly as in Part D, §6.1. The primitive distinct
weights of the first pair have maximum \(\le B^{2} \). If a previous prefix has
sum \(<4B\), a new member gives maximum \(\le 16B^{2} \) and total sum
\(O(B^{2} )\).

At every such prefix the interval starts contribute at most \(S_{0} =F\)
times the sum of the weights, hence \(S_{0} =o(M_{1} )\). Integer padding using
the remaining interval lengths starts by \(S_{0} +O(B^{4} )=o(M_{1} )\). If T times
the weight sum is \(\ge 4M_{1} \), it ends beyond \(M_{1} \). Choose an alternative
lift with inverse digit \(u=[j^{-1} ]_q\) prime to p and with \(q- u\ge f_{\mathrm{alt}}\).
At most \(\lfloor(q-1)/p\rfloor+\lceil F\rceil\) nonzero digits are forbidden, so such
a lift exists. Its coefficient q\ensuremath{-}u is \(\le q<T\), and the low target
\(M_1-(q-u)w_i=(1-o(1))M_1\) is in the interval. Scaling by
u and adding q\ensuremath{-}u alternative copies gives N. The block coefficients lie
in their represented intervals and transfer to disjoint original
positions; their total positive weight is N, so no selected height
wraps.

Thus no first crossing of weight sum 4B exists, including the first
pair. Distinct primitive positive weights with sum \(<4B\) number
\(O(\sqrt{B})\). Sum the q rows and subpower divisor parts. \(\square\)

\subsubsection*{2. Intermediate primitive blocks have negligible
mass}

Fix \(b=1/1000\) and any \(0<a<b\). Any disjoint family with distinct
labels and primitive weight sums

\[
 p^a\le W_i=\sum_xw_x\le p^b
\]

carries \(o(N)\) original positions, provided \(\nu <a/100\).

Cap the physical stocks at \(Xp^\nu \), and group block endpoints into
bands \(T\le E_i<2T\), \(T=Xp^r\). The block interval estimate gives,
uniformly in a nonempty band,

\[
 a/2\le r\le b+\nu,\quad
 V_0\le p^{r+o(1)},\quad F_0\le p^{2r+o(1)},\quad
 \mu_i\le Xp^{\nu+r/2+o(1)},                     \tag{K.2.1}\label{three:eq:K.2.1}
\]

where \(\mu _i\) is original physical mass. Put \(D=N/T\) and
\(B_i=M_i/T\). All virtual pairs of T copies fit both quotient pair
lemmas, since \(T^{2} >N\) and \(2T<M_{1} \).

A virtual witness with both coefficients above the block starts
transfers to a genuine witness. Mark witnesses with a small coefficient
as bad. At a type and a fixed small coefficient, all physical types
of target blocks lie in one unit chart at heights \(\le TV_{0} \); \eqref{three:eq:K.0.1},
multiplied by the physical cap \(Xp^\nu \), bounds their total mass.
Summing at most \(F_{0} \) small coefficients gives outgoing bad mass
divided by N bounded by

\[
 p^{\nu+2r-(1+\Delta)/2+o(1)}+
 p^{\nu+4r-(1+\Delta)+o(1)}+
 p^{\nu+6r-(1+\Delta)+o(1)},                     \tag{K.2.2}\label{three:eq:K.2.2}
\]

where \(X=p^{1+\Delta }\), \(1/2<\Delta \le 1+o(1)\). All save fixed powers. This
counts physical positions, not whole-block mass for every physical type.

The full-positive interval pair count from Section~\ref{sem:proof}, Part D, §1,
transfers with its main quotient replaced by \(M_0=N/p\). With the same endpoint \(T\) in both bounds, grouping by denominator gives

\[
 p^{o(1)}\left((1+M_0p^\theta/T)^2+D^3/N+(V_0D)^{3/4}\right),
                                                        \tag{K.2.3}\label{three:eq:K.2.3}
\]

for any fixed \(\theta =a/100\). The proof uses only Farey denominators \(<p\)
once an interval endpoint exceeds \(M_{0} p^\theta \), so all multipliers are full
units. Its other hypotheses hold: \(D=o(T)\), \(F_{0} =o(T)\), \(DV_{0} <N\),
and \(D^{2} +DF_{0} =o(N)\). Multiplying by the maximal \(\mu _i\) and dividing by
N gives exponents

\[
 \Delta-1-\tfrac32r+2\theta+\nu,\quad
 -\tfrac52r+\nu,\quad
 -\tfrac14(1+\Delta)+\tfrac12r+\nu,
\]

all uniformly negative.

Positive \(M_{1} \) neighbours are bounded by \eqref{three:eq:K.1.2}, with \(B_{1} =\sqrt{p}\)
\(p^{-r}\) and \(F=F_{0} \). Its hypotheses hold: \(B_{1} ^{4} /M_{1} \le p^{-4r+o(1)}\),
\(qB_{1} ^{2} /M_{1} =p^{-2r}\), \(F_{0} B_{1} ^{2} =p^{1+o(1)}=o(M_{1} )\), and \(T\gg q\). Their
outgoing mass is \(o(N)\). Explicitly divide their number by
\(R=N/T=qB_{1} \): the three ratios are bounded by

\[
 p^{-1/2-r+o(1)},\quad p^{-\Delta+r+o(1)},\quad
 p^{-1/4+r/2+o(1)};
\]

the further mass factor is \(\mu _i\) \(R/N\le p^{\nu - r/2+o(1)}\). Joint foreign
ratios in \(D_C\) have outgoing mass
\(O(qL^{2}  \max  \mu _i)\)\(=Np^{-1/2+\nu +r/2+o(1)}=o(N)\).

The small-coefficient edges are oriented toward the block carrying that
small coefficient; the preceding SH estimate is an outgoing-mass bound.
Let \(B_i\) be the total undirected exceptional-neighbour mass. Weighted
double counting gives \(\Sigma _i\) \(\mu _i\) \(B_i\le 2Np^{-c}\Sigma _i\) \(\mu _i\) for
some \(c>0\). Delete vertices with \(B_i>Np^{-c/2}\); their original
mass is \(o(N)\). This makes the next two type removals legitimate
even when a vertex originally had many incoming small-coefficient edges.

Outside these exceptions both quotient pair lemmas force a positive
\(M_{0} \) relation. Two successive actual types now leave, at cost
\(o(N)\), at most \(B_{0} p^{o(1)}\) rational classes, because \(B_{0} ^{3} <M_{0} \).
Each such class has at most p\ensuremath{-}1 distinct full unit labels. Their entire
mass is at most

\[
 pB_0p^{o(1)}\max_i\mu_i
 \le Np^{\nu-r/2+o(1)}=o(N).
\]

Summing the logarithmically many bands proves the assertion. No
collision theorem or label-height separation was used in this section.
\(\square\)

\subsubsection*{3. Small retained blocks and the remaining positive
input}

Use the usual low-threshold positive merges: merge labels with full
reduced positive ratio height \(\le p^\tau \), scaling their primitive physical
weights. Set a block aside once its weight sum reaches \(p^\eta \); pool
equal labels. Choose \(0<\eta \ll \tau \ll b\). All set-aside pooled blocks have
weight sums between \(p^\eta \) and \(p^b\), so Section 2 removes \(o(N)\)
mass. The remaining active blocks have distinct labels, primitive weight
sums \(<p^\eta \), no positive label ratio of height \(\le p^\tau \), and intervals

\[
 [f_i,E_i],\quad f_i=O(p^{2\eta}),\quad E_i\gg J,
 \quad \sum_iE_i\ge N-o(N),\quad
 E_i\le Xp^{\eta+\nu}.                           \tag{K.3.1}\label{three:eq:K.3.1}
\]

For any subfamily, its original mass is at most the sum of its endpoints
plus \(o(N)\): the physical reserve loss is at most H times the number
of types, and the total interval-start loss is
\(O(p^{2\eta }|A|)\)\(=o(N)\). Each block has at most \(\sqrt{2p^\eta}\) physical
types and hence original mass \(\le \sqrt{2}\) \(Xp^{\nu +\eta /2}\).

We use the following bound on equal-sign coincidences.

For any fixed \(\beta ,\gamma <1\), the unit-coefficient lists on these
blocks, capped by \(\min (\beta E_i,\gamma X)\), have \(O(Np^{-c})\) same-sign
coincident pairs, for some \(c>0\) independent of sufficiently small
\ensuremath{\eta},\ensuremath{\nu}.

Part J, Section 6, proves this bound over all three ranges by passing from fixed representatives to the small blocks.

\subsubsection*{4. Negative collisions in the final
lists}

Fix \(\gamma <1/\sqrt{2}\), \(\beta <1\). For a negative primitive full relation
\(dy=- vx\) with d,v unit coordinates below the corresponding caps,
suppose both coefficients meet their represented starts. Solve

\[
 vk+dl=N,\quad 1\le k\le d,\quad l>0.
\]

If a solution's first coordinate is a unit, the v and d block
coefficients give a genuine witness. Since \(dv<N/2\), the first two
solutions \((k,l)\) and \((k+d,l- v)\) are positive. If neither is a
unit, they are divisible by different primes p,q. Their products are
\(<N\) and \(<2N\), respectively. Division by those primes gives both
signed projected relations required for \(D_{2} \); their coordinates are
units in the quotient because the divided products are \(<2p\) or
\(<2q^{2} /p\), below the square of every remaining nonunit prime.

Moreover \(dv\ge N/3\). Otherwise a third positive solution exists, and
among three first coordinates at most one is divisible by p and one by
q; one is a full unit. Hence any unforced pair of this kind has
\(\max (d,v)\)\(\ge X/\sqrt{3}\) and gives only \(O(1)\) coincidences in the lists.
By \eqref{three:eq:K.0.2}, all these negative coincidences total

\[
 O(|\mathcal B|qL^2)=Np^{-1/2+o(1)}=o(N).       \tag{K.4.1}\label{three:eq:K.4.1}
\]

It remains to count a relation with a coefficient \(<F_{0} =O(p^{2\eta })\). Put
\(h_{0} =Xp^{-1/10}\). A negative label relation of height \(\le h_{0} \) induces,
between fixed physical types of the two blocks, a primitive negative
full relation of height \(\le h_{0} p^\eta =o(J)\). Its coordinate product is
\(<N/3\) and both physical stocks suffice, so the preceding
three-solution test is a witness. Thus every remaining negative relation
has height \(>h_{0} \).

At a fixed type and small coefficient, \eqref{three:eq:K.0.1} at \(V=Xp^\eta \) counts at
most \(\sqrt X\) \(p^{o(1)}\) target physical types. The small coefficient is a
full unit since \(F_{0} <p\). Different target blocks are physically
disjoint. Each label pair contributes at most
\(O(X/h_{0} )\)\(=O(p^{1/10})\) coincidences. Therefore their total is

\[
 O\bigl(X^{3/2}p^{2\eta+1/10+o(1)}\bigr)=o(N),
\]

because \(X\ge p^{3/2}\). This proves the complete negative-collision
estimate. \(\square\)

\subsubsection*{5. Heavy endpoints have negligible original
mass}

Assume the positive input in Section 3. Then blocks with \(E_i\ge 1.3X\)
carry \(o(N)\) original mass.

\paragraph*{5.1 Independent rows for the pq
projection}

Take an endpoint band \(T\le E_i<2T\) with \(T\ge 1.3X\). At any fixed type,
consider its actual positive \(M_{1} \) alternatives a/d satisfying

\[
 1\le a,d<M_1/T,\qquad ad<p;
                                                        \tag{K.5.1}\label{three:eq:K.5.1}
\]

without reversing the label ratio. Each coordinate is below \(\sqrt p/1.3\), and
the numerator is also below T/q because \(T^{2} >N\). Every positive \(M_{1} \)
pair alternative therefore belongs to this family. We claim that its
number of partners is

\[
 q p^{o(1)}+Xp^{-c/2+O(\eta+\nu)+o(1)}=o(X).       \tag{K.5.2}\label{three:eq:K.5.2}
\]

Split the coordinates into geometric boxes of ratio \(\rho =1.01\), with
upper bounds A,D. Then \(AD\le \rho ^{2} p\), \(D\le \rho \sqrt{p}\), \(A\le \rho T/q\). Put each full
label into its unique row z'a/d modulo N, with z' a lift of the signed
type modulo \(M_{1} \). There are q rows.

In a row consider an independent set for the graph of full positive
label ratios of height at most \(H_T=2\rho T/q\). Its numerators and
denominators are individually distinct: equality of either would give
such a short full ratio. Fix a numerator, split by its gcd with
the other numerators, divide it out, and build primitive weights by
denominator lcms as above. In one part let W be their sum. The first
pair has \(W\le 2\rho ^{2} p=o(X)\).

Suppose a first crossing \(W\ge .82X\) occurs at \(k\ge 3\) members. If $d^*$ is the new least common multiple and $A'$ the bound for the divided numerators, then

\[
 d^*<\frac{.82\rho XD^2}{(k-1)A'},\qquad
 W=O(DX).                                           \tag{K.5.3}\label{three:eq:K.5.3}
\]

Start each block at $f_i$ and choose $0\le h_i<d_i$ so that the total weight of the coefficients $f_i+h_i$ is congruent to $N$ modulo $d^*$. The primitive weights generate all residues modulo $d^*$, and the additive order of the $i$th weight divides $d_i$. The initial weight is at most $(F_0+D)W=o(N)$. Each further packet of $d_i$ coefficients has divided weight $a'_i$. Since $DA'\ll p=o(T)$, there are enough packets for the interval construction.

For $k=3$, the bound $d^*\le D^3$ gives $d^*(\max_i a'_i)^2\le D(AD)^2=O(p^{5/2})=o(N)$. For $k\ge4$, put $v=\max_i a'_i$. By Lemma~\ref{lem:padding} the interval starts at weight at most $d^*\lceil 2v/k\rceil v$ after restoring the factor $d^*$. By \eqref{three:eq:K.5.3} and $q>2p$, the ratio of this bound to $N$ is at most
\[
 \frac{2(.82)\rho^4}{k(k-1)}\frac{N}{q^3}+o(1)
 =\frac{2(.82)\rho^4}{k(k-1)}\frac pq+o(1)<.1.
                                                        \tag{K.5.4}\label{three:eq:K.5.4}
\]

The remaining packet endpoint is at least \((1- o(1))\)T
\(W\ge \)\((1- o(1))\)\((1.3)(.82)N>1.06N\). Thus the integer target N is
represented with all block coefficients inside their intervals, a
contradiction. No first crossing occurs. At exhaustion \(W<.82X\), so
all distinct denominators divide one integer below \(XD<N\). Each part
has \(p^{o(1)}\) members. Therefore every row's short-ratio graph has
independence number \(p^{o(1)}\).

The positive input bounds the total number of short full-ratio edges
among all heavy labels. Each such pair, of height \(\le H_T\ll \sqrt{p}\)
\(p^{\eta +\nu }\), supplies at least cq \(p^{-\eta - \nu }\) same-sign coincidences at
the cap .8X, which is below \(.8E_i\). Its total edge count is

\[
 E_{\rm short}\ll (N/q)p^{-c+\eta+\nu}.
\]

If \(t_j\) is a row's cardinality, Turán's bound gives
\[
 \sum_j t_j^2\le p^{o(1)}\left(\sum_j t_j+2E_{\rm short}\right).
\]
Cauchy--Schwarz over the \(q\) rows
yields \eqref{three:eq:K.5.2}, after summing the subpower boxes and divisor parts. The
inference does not assume a hard separation of all labels at height
\(H_T\).

\paragraph*{\texorpdfstring{5.2 Reduce heavy pairs to the \(q^{2} \)
quotient}{5.2 Reduce heavy pairs to the q\ensuremath{^{2}} quotient}}

Virtual pairs of T copies fit both quotient lemmas, since
\(T\le Xp^{\eta +\nu }=o(M_{1} )\). A small-coefficient virtual witness has degree at
most

\[
 F_0\,O\left(1+\sqrt X L^2+Tp^\eta/J+T^2p^{2\eta}/N\right)
 =Xp^{-c_0}
\]

for an absolute \(c_{0} >0\) and sufficiently small \ensuremath{\eta},\ensuremath{\nu}. This is \eqref{three:eq:K.0.1} in
the chart determined by the small coefficient; every target block has at
least one distinct physical type there. Full positive alternatives of
height \(\le D=N/T\) give \(O(Np^{-c})\) exceptional edges, using the
same-sign lists capped at D: \(D\le X/1.3\) and \(D/E_i\le 1/1.3^{2} \). Positive
\(M_{1} \) neighbours have degree \(o(X)\) with a power saving by \eqref{three:eq:K.5.2}.
Joint foreign \(D_C\) neighbours number \(O(qL^{2} )\)\(=Xp^{-1/2+o(1)}\).
Outside these cases, the pair is positive modulo \(M_{0} \) with height
\(B_{0} =M_{0} /T\).

Consequently the entire exceptional graph has \(O(Np^{-\kappa })\) edges for a
fixed \(\kappa >0\) independent of sufficiently small \ensuremath{\eta},\ensuremath{\nu}. Choose \ensuremath{\kappa} smaller
than c and the other savings. Note

\[
 D=pB_0,\quad B_0\le X/(1.3p)<p,\quad
 B_0^3/M_0\le(1.3)^{-3}(1+o(1))<1.             \tag{K.5.5}\label{three:eq:K.5.5}
\]

Suppose the band has \(m\ge Xp^{-\kappa /10}\) labels. Remove vertices of
exceptional degree \(>Xp^{-\kappa /2}\), losing \(o(m)\). Two genuine types
then leave m\ensuremath{-}o(m) labels in at most \(B_{0} p^{o(1)}\) rational classes.
Delete classes with fewer than \(p^{1- \kappa /4}\) labels, losing \(o(m)\),
and let \(m'\ge m/2\) remain.

Rows above the \(M_{0} \) reference class contain at most one label of each
rational class. There are p\ensuremath{-}1 rows, so at least \({m'}^{2} /\)\((3p)\)
common-row pairs. A pair of compatible rational classes in the same row
has a full ratio of height \(\le B_{0} \) and therefore at least p\ensuremath{-}1 same-sign
coincidences at cap D. The positive input makes these pairs
\(o({m'}^{2} /p)\). Thus at least \({m'}^{2} /\)\((4p)\) common-row pairs join
incompatible classes.

Every full cross-pair of two incompatible classes is exceptional;
otherwise its positive \(M_{0} \) ratio and \(B_{0} ^{3} <M_{0} \) would force rational
compatibility. If the class sizes are \(l_f,l_g\), their common-row
pairs are at most \(\min (l_f,l_g)\), while their exceptional cross-edges
number \(l_fl_g\ge p^{1- \kappa /4}\min (l_f,l_g)\). Hence

\[
 E_{\rm exc}\ge p^{1-\kappa/4}\frac{m'^2}{4p}
 \gg Np^{-9\kappa/20},
\]

contradicting \(E_exc=O(Np^{-\kappa })\). Therefore each heavy band has fewer
than \(Xp^{-\kappa /10}\) labels. The original mass cap \(\sqrt 2\) \(Xp^{\nu +\eta /2}\) per
block and \(\nu +\eta /2<\kappa /20\) show that all heavy bands carry \(o(N)\) mass.
This proves the heavy-endpoint assertion. \(\square\)

\subsubsection*{6. Final signed packing}

Remove heavy blocks; \eqref{three:eq:K.3.1} and its subfamily comparison still give
\(\Sigma E_i\ge N- o(N)\), with \(E_i<1.3X\). Take both signs of all unit
coefficients up to

\[
 K_i=\left\lfloor\min(.9E_i,.68X)\right\rfloor.
\]

Their total list length is at least

\[
 \left(\frac{2(.68)}{1.3}-o(1)\right)N>1.04N.
\]

Floors and nonunit coefficients cost \(o(N)\), because there are
\(Xp^{o(1)}\) blocks and the nonunit density is at most 1/p+1/q.
Same-sign coincident pairs are \(o(N)\) by the positive input, and
opposite-sign ones are \(o(N)\) by Section 4, since \(.68^{2} <1/2\). There
are no within-label collisions as \(2K_i<N\). Passing to the union
therefore leaves more than N different residues, a contradiction.

Thus \(I_1(pq^2)=pq^2\) throughout the stated range.

\renewcommand{\thesubsection}{\thesection.L}
\subsection{The all-rich distinct-prime
reduction}\label{three:L}
Let \(p<q<r\) be distinct sufficiently large primes, let \[
 M=qr<p^3+p,\qquad N=pM,\qquad B=p(p-1),
\] and call a sequence free if no unit chart makes a nonempty physical
selection have positive sum \(N\). We adapt the row count \eqref{aux:Anc:count} and the bounds \eqref{aux:Anc:partial} and~\eqref{aux:Anc:full} to the composite quotient \(M\),
retaining every non-\(p\)-divisible type. It reduces the all-rich case
to one arithmetic endpoint, which Part M excludes.

The only proper-subgroup inputs are \(I_1(p)=p\) and \(I_1(M)=M\). The
latter follows from the semiprime classification:
\(r<p^2<q^3+q\). Thus a free sequence has at most \(M-1\) positions
divisible by \(p\), and at most \(p-1\) nonzero positions divisible by
\(M\).

\subsubsection*{1. Statement}

Normalize a unit class modulo \(M\) to the class \(1\). Denote its
\(p-1\) unit lifts by \(A_g\), where \(A_g=g\pmod p\), and their stocks
by \(a_g\). Let \(a_*\) be the smallest stock and let \(a^{(2)}\) be the
second largest, counting ties. Suppose \[
 a_*\ge10M/p+10,\qquad a_*+a^{(2)}\ge M.
\tag{L.1}\label{three:eq:L.1}
\]

\textbf{Theorem.} A free sequence of length \(N\) satisfying \eqref{three:eq:L.1} is
impossible unless \[
 p<q<2p,\qquad q\mid p^2+1,\qquad
 r=\frac{p(p^2+1)}q-1.
\tag{L.2}\label{three:eq:L.2}
\] In \eqref{three:eq:L.2}, write \(d=q-p\), so that \(2\le d\le p-2\) and \(M=p^3-d\).
Any free length-\(N\) sequence satisfying \eqref{three:eq:L.1} must have a row with
exactly the following non-\(p\)-divisible positions assigned to it:

\begin{itemize}
\tightlist
\item
  \(\alpha=M-B-1\) copies of its lift;
\item
  \(B+1\) copies of the unique assigned exterior type of projected
  height \(p\);
\item
  no visible exterior positions and no other invisible projected height.
\end{itemize}

Moreover its positions divisible by \(p\) number at least \(M-p+1\), and
it has at least one nonzero position divisible by \(M\).

This last exceptional configuration is a necessary condition, not a
construction or a proof of strict inequality.

\subsubsection*{2. Rows include nonunits of the
quotient}

In row \(g\), use the legal chart \(A_g^{-1}\). A type not divisible by
\(p\), with residue \(h\ne0\pmod p\) and projection \(s\in[1,M-1]\), has
actual height \[
 s+jM,\qquad j\equiv(h/g-s)/M\pmod p,\quad 0\le j<p.
\tag{L.3}\label{three:eq:L.3}
\] There is no requirement that \(s\) be a unit modulo \(M\). A type
divisible by \(q\) or \(r\) is included in these rows whenever it is not
divisible by \(p\).

The opposite class \(M-1\) cannot occur, since the opposite of each such term is present among the lifts.
For any other exterior type, the two rows with largest lift multiplicities have different values of \(j\) by \eqref{three:eq:L.3}. Choose one with \(J=p-1-j\ne1\).
If \(a_g\ge M-s\), take the exterior term and \(M-s\) lifts of projected height one. Their offsets must sum to \(J\).
For \(J=0\) use only offset zero. For \(J\ge2\), use one lift at offset \(J\) if it is available. If \(J\) is the unique missing offset, use offsets \(1\) and \(J-1\). When \(J=2\), \eqref{three:eq:L.1} supplies two copies at offset \(1\).
Fill the remaining places at offset zero. In each case the sum is \(s+jM+(M-s)+JM=N\), contradicting freeness. Hence \[
 s\le M-1-a^{(2)}\le a_*-1.
\tag{L.4}\label{three:eq:L.4}
\]

If \(p\nmid s\), the type is low in exactly one row. Let \(V_g\) be the
total projected weight of these visible exterior positions and let
\(L_g\) be their count. Together with the \(a_g\) ones they form a
complete ordinary interval \[
 [0,W_g],\qquad W_g=a_g+V_g.
\tag{L.5}\label{three:eq:L.5}
\] This follows by appending their heights, all at most
\(a_*-1\le a_g-1\).

If \(p\mid s\), assign the type to row \(g=h/M\pmod p\), where its
actual height is \(M+s\). Let \(\mathcal B_g\) be the multiset of its
projected heights and \(n_g=|\mathcal B_g|\). Thus the positions not
divisible by \(p\) and not divisible by \(M\) number \[
 E=\sum_g(a_g+L_g+n_g).
\tag{L.6}\label{three:eq:L.6}
\]

\subsubsection*{3. Largest invisible
heights}

Put \(k=p-1\), \(K=p-5\), and let \(T_t\) be the sum of the \(t\)
largest elements of \(\mathcal B_g\). For \(0\le t\le\min(K,n_g)\), \[
 W_g+T_t\le M-3.
\tag{L.7}\label{three:eq:L.7}
\] Indeed, reserve two positive offsets in the distinguished class summing to \(p-1-t\ge4\).
At most two choices meet the omitted offset. The \(t\) invisible
positions and those two lifts leave the target \(M-2-T_t\) for the low
interval \eqref{three:eq:L.5}. This proves \eqref{three:eq:L.7} whenever \(T_t\le M-2\). It begins at
zero and inducts because the next projected height is at most
\(a_*-1\le W_g-1\).

If \(n_g\ge k\), the four entries after the first \(K\) have size at
most \(T_K/K\). Hence \[
 T_k\le M-3-W_g+4M/(p-5)<M,
\] using \eqref{three:eq:L.1}. The \(k\) invisible positions alone leave \(M-T_k\) for
\eqref{three:eq:L.5}, so \[
 W_g+T_k\le M-1.
\tag{L.8}\label{three:eq:L.8}
\] If \(n_g<k\), the first \(\min(K,n_g)\) projected heights have weight
at least \(n_g\), for large \(p\), and \eqref{three:eq:L.7} already implies
\(W_g+n_g\le M-1\).

We use the elementary capacity fact: if a multiset of positive multiples
of \(p\) has \(n\ge k\) entries and each value occurs at most \(pk=B\)
times, the sum of its \(k\) largest entries is at least \(n\). Fill the
levels \(p,2p,\ldots\) in increasing order to capacity \(B\); this
minimizes the ordered entries. Writing \(n=aB+t\), the last \(k\)
entries of the filled multiset have sum \(aB+p\min(t,k)\ge n\).

Thus capacity \(B\) for every invisible physical type gives \[
 a_g+L_g+n_g\le M-1
\tag{L.9}\label{three:eq:L.9}
\] in every row. Together with the two subgroup bounds, \eqref{three:eq:L.9} bounds the
whole sequence by \(N-1\).

\subsubsection*{4. Uniform capacity tests and their only
failure}

Suppose an invisible type of projected height \(s\) has stock exceeding
\(B\). From \eqref{three:eq:L.7}, \[
 (p-5)s\le M-3-a_*,\qquad ps<M,\qquad4s<a_*.
\tag{L.10}\label{three:eq:L.10}
\] Write \[
 t=\lfloor M/s\rfloor,\qquad u=M-st,\quad0<u<s.
\] The remainder is nonzero because \(p\mid s\) and \(p\nmid M\).

For \(1\le l\le p\), put \(v=t+l\) and \(z=sl-u\). If \(v\) is a full
unit, choose the row whose residue is \(g=-vh/M\pmod p\). In chart
\(v/A_g\), the lift and the tested type have actual heights \(v,z\).
Both are positive and below \(M\). The exact identity is \[
 (u+s(p-l))v+(t-p+l)z=pM.
\tag{L.11}\label{three:eq:L.11}
\] Among \(l=p,p-1,p-2,p-3\), each of the three prime factors forbids at
most one value. Some \(v\) is a full unit; its first coefficient is
below \(4s<a_*\), and its second is at most \(t\). Therefore every
tested stock is at most \(t-1\).

For \(s\ge2p\), this is already below \(B\). The same holds for \(s=p\)
if \(t\le B+1\). Consider the remaining case \[
 s=p,\qquad B+2\le t\le p^2.
\tag{L.12}\label{three:eq:L.12}
\] The number \(t+1\) is automatically coprime to \(M\): any prime
factor of \(M\) dividing it would divide \(p(t+1)-M\in[1,p-1]\). Thus
\(l=1\) works unless \(p\mid t+1\). Its first coefficient is below
\(p^2<a_*\), and it gives stock at most \(t-p\le B\).

In the interval \eqref{three:eq:L.12}, the only failure is \(t=p^2-1\). Then \(l=2\)
works unless \(p^2+1\) is divisible by \(q\) or \(r\). Write
\(M=p^3-d\), \(1\le d\le p-1\). A common prime divisor of \(M\) and
\(p^2+1\) divides \(p+d\in(p,2p)\), so it equals \(p+d\). It must be
\(q\), since \(M\asymp p^3\) prevents \(r<2p\). This is exactly \eqref{three:eq:L.2}.
Otherwise \(l=2\) gives stock at most \(B\).

In \eqref{three:eq:L.2}, \(l=3\) is legal. The integer \(p^2+2\) is not divisible by
\(p\) or \(q\). Also \[
 (p^2-1)/2<r<p^2,
\] so a divisor \(r\) of the odd integer \(p^2+2\) would have quotient
one or two; neither is possible. Formula \eqref{three:eq:L.11} now gives the exact
residual bound \[
 c_{s=p}\le B+1.
\tag{L.13}\label{three:eq:L.13}
\] All other invisible stocks retain the bound \(B\). Those at
\(s\ge2p\) satisfy the stronger bound \[
 c_s\le(p-1)^2=B-k.
\tag{L.14}\label{three:eq:L.14}
\] Indeed, if such a stock exceeded \((p-1)^2\), it would contain at
least \(K\) copies. The same use of \eqref{three:eq:L.7} would give \eqref{three:eq:L.10}, and the
four-choice test \eqref{three:eq:L.11} would give
\(c_s\le\lfloor M/s\rfloor-1\le\lfloor M/(2p)\rfloor-1<(p-1)^2\), a
contradiction. This does not assert the stronger floor bound for
arbitrary small stocks.

\subsubsection*{5. Exact reduction at the exceptional
endpoint}

Deleting one copy from a height-\(p\) stock \(B+1\) makes the capacity
lemma applicable. Hence every row contributes at most \(M\), and a row
without this excess stock contributes at most \(M-1\).

Suppose a row contains \(B+1\) copies of height \(p\) and \(H\ge1\)
higher invisible heights. If \(H<k\), its largest \(k\) projected
heights sum to at least \(B+pH\); subtracting \(B+1+H\) gives an excess
of at least \(p-2\). If \(H\ge k\), subtract \(p\) from all \(H\) higher
heights. By \eqref{three:eq:L.14}, each resulting level has capacity at most
\(C=(p-1)^2=B-k\). Filling levels to capacity \(C\), the largest \(k\)
shifted heights have sum at least \(H+k\): for \(H=aC+t\), the lower
bound is \(aB+p\min(t,k)\), and its difference from \(H\) is at least
\(k\). Consequently the original top-\(k\) sum again exceeds the full
count \(B+1+H\) by at least \(k-1=p-2\).

By \eqref{three:eq:L.8}, such a row contributes at most \(M-p+1\). The other \(p-2\)
rows contribute at most \(M\). This gives \(E\le(p-1)(M-1)\), already
incompatible with length \(N\) after adding the subgroup caps. Therefore
every row with excess stock has no higher invisible height.

For a remaining row with \(B+1\) copies at height \(p\), \eqref{three:eq:L.8} says \[
 a_g+V_g\le M-B-1=\alpha.
\] Its count is at most \[
 M-(V_g-L_g).
\] If it exceeds \(M-1\), integrality forces \(V_g=L_g=0\), because
every visible exterior height is at least two, and \(a_g=\alpha\). Some
row must exceed \(M-1\), or the total sequence has length at most
\(N-1\). This proves the saturated-row assertion.

Finally \(E\le(p-1)M\). If \(T\) counts positions divisible by \(p\),
and \(Z\) counts nonzero positions divisible by \(M\), length \(N\)
gives \(T+Z\ge M\). Since \(T\le M-1\) and \(Z\le p-1\), \[
 T\ge M-p+1,\qquad Z\ge1.
\]

\subsubsection*{6. Completion of the all-rich
theorem}

Part M proves that the exceptional configuration isolated in Section 5
is also impossible. Its semiprime stability theorem applies because the
subgroup sequence has length at least \(M-p+1\), with \(q^2/9<r<q^2\).
In a smooth chart one subgroup generator has at least \(M-2p+3\) copies.
The three explicit certificates in Part M, Section 3, combine those
copies with the saturated row and give \(N\).

Consequently the all-rich hypotheses in Section 1 are incompatible with
a free sequence of length \(N\), throughout \(qr<p^3+p\).

\renewcommand{\thesubsection}{\thesection.M}
\subsection{Semiprime stability and the exact exceptional
endpoint}\label{three:M}
Throughout, ``free'' means that no legal unit chart makes the positive
representatives of a nonempty selection sum to the modulus. Stocks count
actual positions.

\subsubsection*{1. The endpoint and the two inputs
needed}

Let \(p<q<r\) be distinct sufficiently large primes, and suppose

\[
q=p+d,\qquad 2\le d\le p-2,\qquad q\mid p^2+1,
\qquad r=\frac{p(p^2+1)}q-1.
\]

Put

\[
M=qr=p^3-d,\quad N=pM,\quad B=p(p-1),\quad
\alpha=M-B-1,\quad c=B+1.
\]

The all-rich row reduction supplies, in one legal chart, the following
disjoint stocks:

\begin{itemize}
\tightlist
\item
  at least \(\alpha\) copies of the unit of height \(1\);
\item
  at least \(c\) copies of the unit of height \(y=M+p\);
\item
  a sequence of positions divisible by \(p\), written \(pT\), with \[
  M-p+1\le |T|\le M-1.
  \tag{M.1.1}\label{three:eq:M.1.1}
  \]
\end{itemize}

The sequence \(T\) is free in \(C_M\). Indeed an index-one selection in
\(T\) lifts, after multiplication of every selected positive height by
\(p\), to a selection of sum \(N\). A unit chart modulo \(M\) has a lift
prime to \(p\), since \((p,M)=1\).

The exceptional arithmetic also gives

\[
\frac{p^2-1}{2}<r<p^2<q^2,
\qquad \frac{q^2}{9}<r<q^2
\tag{M.1.2}\label{three:eq:M.1.2}
\]

for large \(p\). Thus \(M\asymp q^3\), with \textbf{the larger prime
\(r\) below the square of the smaller prime \(q\)}. This is far below
the semiprime cubic transition \(r=q^3+q\).

The proof below has two parts:

\begin{enumerate}
\def\labelenumi{\arabic{enumi}.}
\tightlist
\item
  a free semiprime sequence this close to full length must be smooth
  (Section 2);
\item
  every such smooth \(T\) gives an explicit witness using only the
  displayed lift and \(y\) stocks (Section 3).
\end{enumerate}

No property of the order-\(p\) positions is needed for the second part.

\subsubsection*{2. A robust semiprime stability
statement}

\paragraph*{2.1 Precise statement}

\textbf{Proposition 2.1.} Fix \(c_0>0\). Let \(a<b\) be sufficiently
large primes with

\[
c_0a^2\le b<a^2,\qquad n=ab.
\]

Let \(S\) be free in \(C_n\), with

\[
n-a+2\le |S|\le n-1.
\tag{M.2.1}\label{three:eq:M.2.1}
\]

Then some unit chart makes the positive representatives of \textbf{all}
positions of \(S\) have sum at most \(n-1\).

We apply the semiprime argument to \eqref{three:eq:M.2.1}. The next two subsections establish the complete-interval dichotomy and the density gap at this length. Section 2.4 verifies the remaining estimates.

\paragraph*{2.2 Complete-core dichotomy at near-full
length}

Let \(D\) be the largest weight of a complete subsequence in any unit
chart, where complete means that all integers from \(0\) to its full
positive weight are represented by subsets of its actual positions.
Freeness gives \(D<n\).

If a maximizing core contains every position, the conclusion of
Proposition 2.1 holds. Suppose it has an exterior position. An exterior
height at most \(D+1\) extends the core or gives \(n\), while a height
at least \(n-D\) completes to \(n\). Thus

\[
D<n/2.
\tag{M.2.2}\label{three:eq:M.2.2}
\]

Assume

\[
D\ge11\max\{b,n^{2/3}\}.
\]

The complete-interval proof in Lemma~\ref{gen:unitcap} applies with
\(k=\lfloor n/D\rfloor<a\) and \(n\ge1024k^3\). Its Farey grouping,
physical packets, and lcm argument do not use \(|S|=n\). They discard
fewer than

\[
E<2k^3+n/32
\]

positions, and the retained total positive weight is less than
\(n+32k^3\). Maximality bounds the number of retained ones by \(D\), so
the same weight is at least

\[
2(|S|-E)-D
>\frac{3n}{2}-2(a-2)-2E
>\frac{23n}{16}-2a+4-4k^3.
\]

This contradicts the upper bound, because

\[
\frac{7n}{16}-2a+4-36k^3>0
\]

for large \(a\), using \(n\ge1024k^3\) and \(n\asymp a^3\).
Consequently, in the nonsmooth case,

\[
\max_{x\text{ unit}}m_x
\le D<11\max\{b,n^{2/3}\}=O_{c_0}(a^2)=o(n).
\tag{M.2.3}\label{three:eq:M.2.3}
\]

All primality and physical-stock checks are unchanged: every Farey
denominator and short multiplier is below \(a\), and all selected
positions are actual positions of \(S\). Nonunit stocks are bounded by
their orders, as usual.

\paragraph*{\texorpdfstring{2.3 The strengthened density gap: row
bound
\(b-3\)}{2.3 The strengthened density gap: row bound b-3}}

We prove that, under \eqref{three:eq:M.2.1} and \eqref{three:eq:M.2.3}, no single nonzero class modulo
\(b\) contains \(n-o(n)\) unit positions. Apply the row estimates of Section~\ref{aux:G}, with its primes renamed \(a,b\).

To apply Lemmas~\ref{aux:G:cap} and~\ref{aux:G:ext}, first note that the proper
prime subgroups contain at most \(a+b-2=o(n)\) positions. A dominant
class contains two lifts of stock at least \(a-1\), since \eqref{three:eq:M.2.3} is
\(o(n)\). The local same-class calculation in Section~\ref{aux:T}
therefore makes every stock in this class less than \(b\). Its deficits
from \(b\) sum to \(o(n)\), so all but \(o(a)\) lifts are rich, of stock
\((1-o(1))b\). The bound \(b/a\to\infty\), needed for the exterior tests
and dense-bin estimates, holds in the stated range.

The exterior-height estimate preceding Lemma~\ref{aux:G:cap} and the lemma itself now give

\[
s=o(b),\qquad m_s s\le b,
\tag{M.2.4}\label{three:eq:M.2.4}
\]

for every ordinary exterior unit height \(s\ne b-1\). Its low-row count
is \(<5b/6\), uniformly even in rows with no lift. Opposite terms
contribute at most one charge to a row with a missing lift. None of
these assertions uses total length exactly \(n\).

For one invisible group let \(n_h\) be its number of positions; its
projected heights are multiples \(ja\). By \eqref{three:eq:M.2.4},

\[
n_h\le \sum_{1\le j\le b/a}\frac{b}{ja}
\le \frac ba H_{\lfloor b/a\rfloor}
=O(a\log a).
\tag{M.2.5}\label{three:eq:M.2.5}
\]

Since \(b<a^2\), every invisible stock is already below \(a\), so the
counting deletion in Section~\ref{aux:G:sub3} \(D^*\) is zero.

Let a row be good when its multiplicity of the lift is at least \(b/20\). Write
\(W\) for the weight of its complete low interval (lifts and visible
exterior terms), and \(T_t\) for the sum of its \(t\) largest invisible
projected heights. Put \(K=a-2K_0-5=(1-o(1))a\), where \(K_0=o(a)\) is
one plus the number of nonrich lifts of the distinguished class. The two-lift argument in Section~\ref{aux:G:sub3} gives

\[
W+T_t\le b-3\quad(0\le t\le\min(K,n_h)).
\tag{M.2.6}\label{three:eq:M.2.6}
\]

If \(n_h\ge a-1\), its continuation gives

\[
W+T_{a-1}\le b-1.
\tag{M.2.7}\label{three:eq:M.2.7}
\]

The improvement is now purely quantitative:

\begin{itemize}
\tightlist
\item
  If \(n_h\ge a-1\), then \[
  T_{a-1}\ge a(a-1)\ge n_h+2
  \] for large \(a\), by \eqref{three:eq:M.2.5}. Thus \eqref{three:eq:M.2.7} gives \(W+n_h\le b-3\).
\item
  If \(0<n_h<a-1\), then \[
  T_{\min(K,n_h)}\ge a\min(K,n_h)\ge n_h+2.
  \] Equation \eqref{three:eq:M.2.6} is more than sufficient.
\item
  If \(n_h=0\), equation \eqref{three:eq:M.2.6} at \(t=0\) gives \(W\le b-3\).
\end{itemize}

The count of lifts plus visible terms is at most \(W\). Hence
\textbf{every good row has at most \(b-3\) unit positions}. Every bad
row, including its possible opposite charge, has at most

\[
b/20+5b/6+O(a\log a)+1<b-3.
\]

There are \(a-1\) rows. Adding the two proper subgroup bounds therefore
yields

\[
|S|\le(a-1)(b-3)+(b-1)+(a-1)
=n-2a+1,
\tag{M.2.8}\label{three:eq:M.2.8}
\]

contrary to \eqref{three:eq:M.2.1}. This proves the needed one-class density gap for
nonsmooth near-full sequences.

The growing-union argument in Section~\ref{aux:G:sub4} now applies as written.
It begins with \(n-o(n)\) unit mass in
\(D=\lfloor\min(a^{1/14},(b/a)^{1/20})\rfloor\) classes, discards
\(o(n)\), obtains \(n-o(n)\) row mass, and concentrates into one
dominant class. Its final contradiction is \eqref{three:eq:M.2.8}. Consequently an
absolute positive fraction of \(n\) unit positions lies outside every
union of these \(D\) classes, uniformly in the present range.

\paragraph*{2.4 Semiprime estimates at nearly full length}

The table gives the estimates used for sequences satisfying \eqref{three:eq:M.2.1}.

\begin{longtable}[]{@{}
  >{\raggedright\arraybackslash}p{(\columnwidth - 4\tabcolsep) * \real{0.3333}}
  >{\raggedright\arraybackslash}p{(\columnwidth - 4\tabcolsep) * \real{0.3333}}
  >{\raggedright\arraybackslash}p{(\columnwidth - 4\tabcolsep) * \real{0.3333}}@{}}
\toprule\noalign{}
\begin{minipage}[b]{\linewidth}\raggedright
Estimate
\end{minipage} & \begin{minipage}[b]{\linewidth}\raggedright
Where used
\end{minipage} & \begin{minipage}[b]{\linewidth}\raggedright
Near-full check
\end{minipage} \\
\midrule\noalign{}
\endhead
\bottomrule\noalign{}
\endlastfoot
Proper subgroup counts & Nonunit deletion & At most \(a+b-2=o(n)\), for
every free sequence. \\
Maximum unit stock & Stock input and dominant-class reduction & Supplied
by \eqref{three:eq:M.2.3} in the nonsmooth case. \\
Growing-class density gap & The single-class theorem & Supplied by
Section 2.3; the contradiction has margin at least \(a-1\). \\
Clipped-copy estimate & Low-stock deletion & Its proof in \hyperref[aux:capmain]{Part E, Lemma B.1} selects prescribed copies from the tested types and averages prime
heights; it does not use \(|S|=n\). The chosen submultiset has at most
\(n\) positions independently of \(|S|\). \\
Single-class power bound & First high-stock deletion & The proof in
Section~\ref{aux:D} uses only the preceding cap, the local two-stock
lemma, clipped copies, and a fixed positive exterior mass from the
growing-class gap. \\
Arbitrary-class deletion & Class stock cap & Lemma~\ref{aux:Del:tail} is
explicitly stated for free sequences of arbitrary length. \\
Full-positive neighbour and two-type counts & Square-root stock
concentration & Local actual-stock arguments; the total number of
positions is only used as an upper bound \(\le n\). \\
Reserve and interval reset & Positive-ratio and block proofs & Require
\(\sqrt n\,a^{o(1)}\) frequent unit types with their actual stocks and
mass \(n-o(n)\); exact original length is not used. \\
Positive, negative, and heavy-block estimates & Final packing & Depend
on those multiplicity and reserve bounds and on local freeness, all
already retained. \\
\end{longtable}

For clarity, the clipped-copy proof's prime-window average omits the two
prime factors \(a,b\); its transitive unit action is unchanged. Taking
\(J=\lfloor\sqrt n/\log^4(2n)\rfloor\), its loss is \(o(n)\). The
high-stock proof in Section~\ref{sem:proof}, Part A, Sections 3--6, retains all its exponents because
\(b/a\asymp a\) lies in its fixed power-gap range. In conjunction with
the transferred single-class estimate it gives

\[
\sum_{m_x\ge\sqrt n\,a^\nu}m_x=o(n)
\]

for each fixed \(\nu>0\). The surviving family carries

\[
|S|-o(n)=n-o(n)
\]

positions; in particular its number of types has both subpower bounds
\(\sqrt n\,a^{o(1)}\). This is exactly the input to Section~\ref{sem:proof}, Part
B, Section~\ref{sem:proof}, Part C, and Section~\ref{sem:proof}, Part D.

Section~\ref{sem:proof}, Part D, paragraphs 1--6, leaves light blocks of mass
\(n-o(n)\), endpoint below \(6\sqrt n/5\), and summed endpoints at least
\(n-o(n)\). Section 7 uses both signs with caps

\[
\min\{.9U_i,2\sqrt n/3\}.
\]

It therefore has at least \((10/9-o(1))n\) list entries and only
\(o(n)\) coincident pairs. The deficit \(n-|S|\le a-2=o(n)\) is already
absorbed; no exact-length equality is used in this final step. The union
would contain more than \(n\) residues, a contradiction.

Thus the nonsmooth case is impossible. This proves Proposition 2.1.

\subsubsection*{3. An explicit witness from every smooth endpoint
sequence}

Apply Proposition 2.1 with \((a,b,n)=(q,r,M)\). Equation \eqref{three:eq:M.1.1} implies
its length condition, since \(p<q\). Let \(t\bmod M\) be a unit chart in
which the whole \(T\) has positive sum at most \(M-1\). Since
\(|T|\ge M-p+1\), the excess of this sum over the number of positions is
at most \(p-2\). Therefore the type \(g=t^{-1}\bmod M\) occurs at least

\[
m_g\ge |T|-(p-2)\ge M-2p+3
\tag{M.3.1}\label{three:eq:M.3.1}
\]

times. Put \(\Delta=M-m_g\), so \(1\le\Delta\le2p-3\), and take the
representative \(1\le t<M\).

We use only copies of the original lift \(1\), the one saturated
exterior type \(y=M+p\), and the subgroup generator \(pg\). These three
physical types are distinct.

\paragraph*{\texorpdfstring{3.1 If
\(p\nmid t\)}{3.1 If p does not divide t}}

The integer \(t\) is a full unit modulo \(N\). In chart \(t\), the
lift has actual height \(t\) and \(pg\) has height \(p\). Choose

\[
j=\max\{1,\lceil\Delta/t\rceil\}.
\]

Then \(\Delta\le jt<M\): if \(t\ge\Delta\), this is immediate, and
otherwise \(jt<2\Delta<4p<M\). Also \(j\le2p-3\), so
\(pj\le2p^2-3p<\alpha\). Use \(pj\) lifts and \(M-jt\) copies of
\(pg\). The latter count is positive and at most \(m_g\), and

\[
(pj)t+(M-jt)p=pM=N.
\tag{M.3.2}\label{three:eq:M.3.2}
\]

\paragraph*{\texorpdfstring{3.2 If \(t=ph\) and
\(h\ge p\)}{3.2 If t=ph and h is at least p}}

Write \(h=kp+u\), with \(1\le k\le p-1\) and \(0\le u\le p-1\). The
quotient height of the saturated \(y\) after multiplication by
\(t\bmod M\) is

\[
b=[pt]_M=p^2u+kd.
\tag{M.3.3}\label{three:eq:M.3.3}
\]

It satisfies \(2\le d\le b<M\) and \(p\nmid b\). The upper bound follows
from \(d<p\):

\[
p^2(p-1)+(p-1)d<p^3-d=M.
\]

Choose the lift of the chart modulo \(N\) whose \(p\)-component puts the
fixed physical type \(y\) at height \(b\). This is a legal unit chart
because \(b\not\equiv0\pmod p\) and \(y\) is a unit. In this chart
\(pg\) still has actual height \(p\), independently of the
\(p\)-component.

Take \(j=\max\{1,\lceil\Delta/b\rceil\}\). Since \(b\ge2\) and
\(\Delta\le2p-3\), we have \(j\le p-1\); also \(\Delta\le jb<M\), by the
same small/large split as above. The \(y\) count \(pj\le B<c+1\) is
available. The exact witness is

\[
(pj)b+(M-jb)p=pM.
\tag{M.3.4}\label{three:eq:M.3.4}
\]

\paragraph*{\texorpdfstring{3.3 If \(t=ph\) and
\(1\le h<p\)}{3.3 If t=ph and h is between 1 and p-1}}

Set

\[
v=\lceil p/h\rceil,\qquad e=hv-p,\qquad
s=p^2e+d,\qquad A=p^2(h-e)-d.
\tag{M.3.5}\label{three:eq:M.3.5}
\]

Here \(0\le e<h\), with \(e=0\) only when \(h=1\). Also

\[
h-e=p-h(v-1)\ge1,
\qquad h-e\le p/v\le p/2.
\]

Thus \(0<A<M/2<m_g\). The number \((phv)\) is a unit modulo \(M\),
because each of \(p,h,v\) is less than \(q\) (including \(v=p\) when
\(h=1\)). In its quotient chart, \(pg\) has actual height \(pv\), and
\(y\) has projected height

\[
[p(phv)]_M=p^2e+d=s<M.
\]

Since \(p\nmid s\), choose the chart's \(p\)-component to make this one
saturated \(y\) type actually low at \(s\). The chart is a full unit
modulo \(N\). The identity

\[
\boxed{\quad A\,(pv)+p(v-1)s=pM=N\quad}
\tag{M.3.6}\label{three:eq:M.3.6}
\]

follows from \(hv=p+e\). The stock demand on \(y\) is
\(p(v-1)\le p(p-1)=B<c\). The stock demand on \(pg\) is \(A<M/2\),
supplied by \eqref{three:eq:M.3.1}.

This identity improves the previous shifted-generator certificate: it
uses neither order-\(p\) positions nor more than one saturated exterior
lift.

The three cases cover every unit \(t\bmod M\), and each contradicts
freeness. Thus the exceptional endpoint cannot occur once Proposition
2.1 is available.

\renewcommand{\thesubsection}{\thesection.N}
\subsection{Least-prime class
dispersion}\label{three:N}
Let \(p<q<r\) be distinct sufficiently large primes, and put \[
N=pqr,\qquad M=qr<p^3+p,\qquad X=\sqrt N,\qquad L=\log(2N),
\qquad D=\lfloor p^{1/200}\rfloor.
\] A sequence is free when no legal unit chart makes a nonempty physical
selection have positive sum \(N\). All counts below count actual
positions.

\textbf{Theorem.} There is an absolute \(c>0\) such that every free
sequence of length \(N\) has at least \(cN\) unit positions outside
every union of at most \(D\) classes modulo \(M\). Moreover \[
\max_{a\bmod M}\operatorname{mass}(a)
\ll N L^2D^{-1/3}.
\tag{N.1}\label{three:eq:N.1}
\] In particular one may use \(O(Np^{-1/1000})\), after increasing the
sufficiently-large threshold.

We prove the endpoint case of the least-prime class bound, using the semiprime theorem at proper divisors and the endpoint stability estimate.

\subsubsection*{1. Uniform local inputs}

Every proper two-prime divisor is subcritical: \(r<p^2\), since
\(q\ge p+2\) and \(qr<p^3+p\). All proper-subgroup equalities needed
here therefore follow from the semiprime and prime-order
theorems. In particular \[
\#\{p\mid x\}\le M-1,\quad
\#\{M\mid x\}\le p-1,\quad
\#\{x:\gcd(x,N)>1\}=O(N/p).
\tag{N.2}\label{three:eq:N.2}
\] The general complete-interval cap gives \[
h_{\rm unit}<11\max(M,N^{2/3})=11M.
\tag{N.3}\label{three:eq:N.3}
\] The prime-height clipped-copy proof omits the three prime factors of
\(N\) and otherwise gives \[
\sum_{x\ {\rm unit}}\min(m_x,J)
\ll (NJ)^{2/3}L^{5/2},\qquad 1\le J\le X.
\tag{N.4}\label{three:eq:N.4}
\]

For unit stocks \(U,V\), \(UV>N\), with \(U,V\le\lceil M/2\rceil\), the
least-quotient pair lemma gives a full positive fraction, a positive
fraction modulo \(M\), or a signed foreign fraction modulo \(N/q\) or
\(N/r\). For a fixed target and a fixed unit class modulo \(M\), the
number of full-positive and foreign exceptions is \[
E(U,V)\ll 1+\frac{N^2}{MUV}+L.
\tag{N.5}\label{three:eq:N.5}
\] This bound follows from Part Z, Sections 2--3. The foreign
term is \(O(L)\): for foreign kernel \(s>p\), the shared-modulus
determinant bound is \(O(1+p/s)=O(1)\) per dyadic box. No bound on
global foreign cardinality is assumed.

If a unit class has two lifts of stock at least \(p-1\), every stock in
that class is below \(M\). The local two-lift certificate uses an
inverse digit in \([1,p-1]\), automatically a full unit. Consequently
any class of mass at least \(\tau N\), for \(\tau=D^{-6}\), has that cap
and at least \(\tau p/2\) lifts of stock at least \(\tau M/2\). The
global cap \eqref{three:eq:N.3}, \(\tau p\to\infty\), and the negligible infrequent
mass \(O(p^2)\) justify the first assertion; splitting stocks at
\(\tau M/2\) proves the second.

\subsubsection*{\texorpdfstring{2. A class cannot carry \(N-o(N)\)
positions}{2. A class cannot carry N-o(N) positions}}

Assume a unit class carries \(N-o(N)\) positions and normalize it to
\(1\bmod M\). Its \(p-1\) unit lifts have stocks \(a_g<M\). Their
deficits sum to \(o(N)\), so all but \(o(p)\) lifts are rich, of stock
\((1-o(1))M\).

Here \textbf{ordinary} means not divisible by \(p\). Ordinary exterior
positions include types divisible by \(q\) or \(r\). The row estimates of Section~\ref{aux:G} apply to these positions with the
following unit checks.

For every ordinary exterior projected height \(2\le s\le M-2\), the two
local stock tests give \[
s=o(M),\qquad s\,m_s\le M.
\tag{N.6}\label{three:eq:N.6}
\] The first multiplier is below \(p\). In the second the candidate
multiplier is \(\lfloor M/s\rfloor+l\), \(1\le l\le p\). Each of \(q,r\)
forbids at most one candidate and \(p\) forbids at most one. The
rich-row map is injective off its pole modulo \(p\), so a legal rich
choice remains. The integer certificate also applies when \(s\) or the
original type is divisible by \(q\) or \(r\).

The dense low-row proof gives a visible exterior count below \(5M/6\) in
every row, including deficient rows. Its auxiliary divisors are
polylogarithmic and below \(p\), hence units modulo \(N\) and the
composite \(M\). Its large-bin estimate only needs
\(M/(pL^C)\to\infty\), which holds since \(M\ge p^2\). Opposite
singletons are charged only to rows with a missing lift.

For invisible heights \(p\mid s\), group by their nonzero residue modulo
\(p\). In the assigned row they have heights $M+s$. The proof of \eqref{aux:G:small}, together with \eqref{three:eq:N.6}, gives \(o(M)\)
positions in each group. For the exact top-\((p-1)\) count, every level
\(s\ge2p\) has capacity at most \(B=p(p-1)\). At \(s=p\), reducing to
that capacity deletes at most \(p\) positions per group, hence at most
\[
D^*\le p^2
\tag{N.7}\label{three:eq:N.7}
\] positions altogether. This deletion is for counting only and is zero
unless \(M\ge p(p^2-p+1)\).

A row is good if \(a_g\ge M/20\). In a good row, terms of the lowest lift and visible
terms form a complete interval. After the counting deletion, the top-$(p-1)$ calculation in Section~\ref{aux:G:sub3} bounds its count by \(M-1\). A bad row, including
its opposite charge, has original count at most \[
M/20+5M/6+o(M)+1<M-1-M/12.
\tag{N.8}\label{three:eq:N.8}
\]

If a bad row exists, \eqref{three:eq:N.8} pays for \textbf{all} the deletions in \eqref{three:eq:N.7}:
when they are nonzero, \(M\asymp p^3\) and \(M/12>p^2\). Thus ordinary
positions not divisible by \(M\) number at most \((p-1)(M-1)\). Adding
at most \(p-1\) positions divisible by \(M\) gives at most \((p-1)M\)
ordinary positions. This contradicts \eqref{three:eq:N.2}, which requires at least
\((p-1)M+1\).

If every row is good, the smallest multiplicity of the lift is at least \(M/20\) and
the second largest is \((1-o(1))M\). Therefore \[
a_*\ge10M/p+10,\qquad a_*+a^{(2)}\ge M.
\tag{N.9}\label{three:eq:N.9}
\] The all-rich theorem in Part L, Section 6, excludes \eqref{three:eq:N.9}.
Its former exception \(M=p^3-d,\ q=p+d\mid p^2+1\) is excluded by Part
M. This is the precise new input at the endpoint.

Both alternatives are impossible. A contradiction/subsequence argument
therefore gives an absolute positive density gap outside any single unit
class, uniformly in the stated subcritical range.

\subsubsection*{3. A growing union cannot carry almost all
mass}

Suppose at most \(D\) classes carry \(N-o(N)\) unit mass. Put \[
\tau=D^{-6},\quad H=\lceil\tau M/2\rceil,\quad
B_0=2D^6,\quad R_0=5DB_0^2,\quad C_0=10(D+1)R_0^2+10.
\] Discard classes below mass \(\tau N\), at cost \(D\tau N=o(N)\).
Every retained class has stocks below \(M\) and \(\gg\tau p\) lifts of
stock at least \(H\). We have \(H^2>N\), and \[
E(H,H)\ll D^{12}+L=o(\tau p).
\tag{N.10}\label{three:eq:N.10}
\] Every two retained classes therefore have a positive projected ratio
of height at most \(B_0\). Their normalized rational representatives are
pairwise compatible, since the cleared cross-products are below
\(B_0^3<M\). All coordinates are below \(p\), hence full units.

Partition retained types into CRT rows using these fractions, and
discard stocks below \(C_0\), at cost \(O(DpC_0)=o(N)\). For a row of
count at least \(M/2\), choose a pivot of stock at least \(M/(2D)\), and
adjoin classes until the denominator lcm first exceeds \(4D\), or until
exhaustion. The lcm is at most \(4DB_0\); the distinct primitive weights
are at most \(R_0\), and represent \([R_0^2,W-DR_0^2]\).

A participating class has an alternative original lift of stock at least
\(H>p\). Its inverse digit lies below \(p\) and is a full unit. The
alternative-lift certificate forces \(W<M+C_0\). A first lcm crossing
would make the pivot alone weigh more than \(2M\), so it cannot occur.
Each retained row has count below \(M\): one type has stock below \(M\),
while with two weights a count at least \(M\) and a weight at least two
of stock \(C_0\) would force \(W\ge M+C_0\).

The retained mass is \(N-o(N)\). Thus almost all rows have count
\((1-o(1))M\), and their largest stock is \((1-o(1))M\), by
\(W\ge2\,\mathrm{count}-\max\mathrm{stock}\). At threshold
\(\lceil M/2\rceil\), all classes other than at most one have only
\(O(L)\) large lifts. Otherwise \eqref{three:eq:N.5} would give a positive quotient
fraction with both coordinates strictly below two between different
classes, an impossibility. As \(DL=o(p)\), one fixed class carries
\(N-o(N)\) mass, contradicting Section 2.

All margins follow from \(M\ge p^2\): \(D^{18}=o(p)\), \(B_0^3<M\),
\(DpC_0=o(N)\), \(pR_0=o(M)\), and \(R_0^2=o(M)\).

\subsubsection*{4. The single-class power
estimate}

Put \(B_1=D^{1/3}/L^2\). Suppose a unit class \(A\) has mass at least
\(N/B_1\). Its stocks are below \(M\), and \(\gg p/B_1\) rich lifts have
stock at least \(X_0=\lfloor M/(3B_1)\rfloor\). Reserve them. Use the
outside lower threshold \(J=\lceil pB_1^3\rceil\). Equation \eqref{three:eq:N.4} loses
\(o(N)\) mass because \[
J^2/N\ll B_1^6/p=o(1)
\tag{N.11}\label{three:eq:N.11}
\] by a fixed power margin.

For an outside unit type use \(Y=\min(m_y,\lfloor M/4\rfloor)\ge J\).
Then \(X_0Y>N\), while \eqref{three:eq:N.5} accounts for only
\(O(p^2B_1/Y+L)=o(p/B_1)\) reserved lifts. Thus every remaining type has
an assignment \[
y/A=s/a\pmod M,\qquad a\le4B_1,\qquad s<M/Y.
\tag{N.12}\label{three:eq:N.12}
\] The types clipped at \(M/4\) occupy \(O(B_1)\) projected classes.
Every other assigned type satisfies \(s\,m_y<M\).

The rest is the coprime-kernel proof in Section~\ref{aux:D}, with these exact composite-modulus checks. Invisible
numerators \(p\mid s\) cost \(O(B_1ML)=o(N)\), and every visible row has
\(O(ML)\) positions. All auxiliary denominator and dense-bin divisors
are below \(O(B_1L^2)<p\), hence units modulo the composite \(M\). The
fractional-linear character estimate is over \(\mathbb F_p\), with
nonzero determinant because \(p\nmid M\). The progression parameters and
final completion multiplier are below \(p\), so neither \(q\) nor \(r\)
excludes a candidate.

Bad rows cost \(O(B_1^7ML^9)=o(N)\). The selected small numerators
occupy \(O(B_1^3L^3)=o(D)\) classes. In every other dense bin the construction of Section~\ref{aux:D:sub3} gives a selection of actual positions of total height $N$. Hence fewer than \(D\) classes would
carry \(N-o(N)\) positions, contradicting Section 3. This proves \eqref{three:eq:N.1}
for unit positions. Adding the \(O(N/p)\) nonunit mass proves it for all
positions.

\renewcommand{\thesubsection}{\thesection.O}
\subsection{Middle-prime class
dispersion}\label{three:O}
Let \(p<q<r\) be distinct primes, let \(p\) tend to infinity, and assume
\[
 N=pqr,\qquad qr<p^3+p.
\tag{O.1}\label{three:eq:O.1}
\] Put \[
 M=N/q=pr,\qquad X=\sqrt N,\qquad L=\log(2N),\qquad
 D=\lfloor p^{1/200}\rfloor.
\tag{O.2}\label{three:eq:O.2}
\] The quotient here is \(M=pr\), whose kernel is the middle
prime \(q\). A sequence is free when no unit chart gives a nonempty
physical selection of positive sum \(N\).

\textbf{Theorem.} There is an absolute \(c>0\) such that a free sequence
of length \(N\) has at least \(cN\) unit positions outside every union
of at most \(D\) classes modulo \(M\). Moreover \[
 \max_{a\bmod M}\operatorname{mass}(a)
 \ll N L^2D^{-1/3}.
\tag{O.3}\label{three:eq:O.3}
\] The estimate counts all positions, not just units.

The proof uses the semiprime equality theorem only at proper
divisors. It does not assume the desired three-factor equality or the
least-prime all-rich endpoint. At the end we also prove an
arbitrary-class deletion estimate for a subsequence with a small maximum
stock.

\subsubsection*{1. Scale inequalities and preliminary estimates}

From \eqref{three:eq:O.1}, \[
 q^2<qr<p^3+p,\quad q\le2p^{3/2},\quad r<p^2<pq,
 \quad M/q=pr/q>p.
\tag{O.4}\label{three:eq:O.4}
\] For all sufficiently large \(p\), using \(q\ge p+2\), \[
 M<q(q^2-q+1).
\tag{O.5}\label{three:eq:O.5}
\] Indeed \(qM=N<p^4+p^2<q^4-q^3+q^2\); the last inequality follows by
expansion at \(q=p+2\), and its right-hand side is increasing
thereafter.

We need the following estimates.

\begin{enumerate}
\def\labelenumi{\arabic{enumi}.}
\tightlist
\item
  Every proper divisor with two prime factors is subcritical for the
  semiprime classification: its larger prime is at most
  \(r<p^2\), and its smaller prime is at least \(p\). Thus
  \(I_1(N/\ell)=N/\ell\) for every prime \(\ell\mid N\). The prime-order
  equality also applies. In particular the total nonunit mass is at most
  \[
  N/p+N/q+N/r=O(N/p).
  \tag{O.6}\label{three:eq:O.6}
  \]
\item
  Each nonunit has order at most $N/p$ and occurs fewer times than its order. For units, Lemma~\ref{gen:unitcap} therefore gives the overall multiplicity bound \[
  h<11\max(N/p,N^{2/3})=11N/p.
  \tag{O.7}\label{three:eq:O.7}
  \]
\item
  The general clipped-copy estimate gives, for \(1\le J\le X\), \[
  \sum_{x\ {\rm unit}}\min(c_x,J)
  \ll (NJ)^{2/3}L^{5/2}.
  \tag{O.8}\label{three:eq:O.8}
  \] Its proof averages over prime heights and excludes the three prime
  divisors of \(N\), changing only a fixed constant from the semiprime
  proof.
\item
  Let an integer multiset have $n$ terms, maximum multiplicity $\mu$, maximum weight $H$ and total weight $W$. If $n^2\ge C\mu H L^3$ for a sufficiently large absolute constant $C$, the reduction of Bringmann and Wellnitz \cite[Theorem~4.1]{BW} gives an integer $1\le e\le4\mu W/n^2$ such that retaining the multiples of $e$ and dividing them by $e$ leaves a dense multiset with at least $3n/4$ terms and no almost-divisor for the parameter of their interval theorem \cite[Theorem~4.2]{BW}. Writing $W'$ for its total weight, its subset sums contain $[\lambda,W'-\lambda]$ with $\lambda\ll\mu(H/e)W'L/n^2$. If the initial multiset already satisfies the almost-divisor exclusion, one may take $e=1$. Each application below verifies the required density and $e<p$.
\item
  For a nonprincipal multiplicative character on \(\mathbb F_q\), a
  fractional linear function with distinct zero and pole has a complete
  mixed character sum \(O(\sqrt q)\). Completing an interval along any
  nonzero-step arithmetic progression gives \(O(\sqrt q\log q)\). This is the Cochrane--Pinner estimate \cite[(1.3)]{CPThree}.
\end{enumerate}

\subsubsection*{2. The middle-kernel pair lemma and fixed-class
exceptions}

For unit types \(x,y\) of stocks at least \(U,V\), suppose \[
 UV>N,\qquad U,V\le\lceil M/2\rceil.
\] Writing \(R=y/x\), at least one of the following holds:

\begin{itemize}
\tightlist
\item
  a full positive reduced relation \(dR=v\pmod N\), with unit
  coordinates \(d<N/U\), \(v<N/V\);
\item
  a positive reduced relation \(bR=a\pmod M\), with \((ab,M)=1\),
  \(b<M/U\), \(a<M/V\);
\item
  a foreign signed relation \(eR=\pm c\pmod{N/\ell}\), with
  \(\ell\in\{p,r\}\), unit coordinates modulo \(N/\ell\), and
  \(ce<2N/\ell^2\).
\end{itemize}

The full proof in Part Z, Section 2, applies with the kernel changed
from \(p\) to \(q\). Here is the complete check of the only
kernel-sensitive divisibility assertions. Coordinates with product below
\(N\) cannot share two prime factors because \((pq)^2>N\). In the sole
shifted negative test where the product is only below \(2N\), the first
coordinate is prime to the prescribed kernel \(q\). Its only possible
two-prime divisor would be \(pr=M\), but \[
 M^2/N=pr/q\ge p>2.
\] Foreign division therefore leaves units in the foreign quotient. The
rest of that proof uses the initial circular gap, the positive
completion test, the negative test and its one shifted pair, division by
the prescribed kernel, the congruences \(tk\equiv\pm1\pmod{qb}\), and
the strictly decreasing positive-denominator contradiction. Every
occurrence of the kernel in these steps is algebraic. The four-solution
exact negative test only needs all three primes greater than three. No
inequality that \(q\) is the least prime is used.

Fixing \(y\) and a unit class \(A\bmod M\), the full positive and
foreign alternatives account for at most \[
 O\left(1+\frac{N^2}{MUV}+\left(1+\frac qp\right)L\right)
\tag{O.9}\label{three:eq:O.9}
\] lifts \(x\in A\). For full positive slopes, consecutive primitive
rays have determinant a nonzero multiple of \(M\), so their disjoint
triangles in the relevant rectangle give the first two terms. A foreign
kernel \(\ell\) shares modulus \(t=N/(q\ell)\) with \(M\). A dyadic
fraction box has area \(O(N/\ell^2)=O(qt/\ell)\); its rays with a fixed
reduction modulo \(t\) number \(O(1+q/\ell)\). Sum over \(O(L)\) boxes,
both signs, and \(\ell=p,r\). The two quotient reductions determine the
full type by CRT. This proves \eqref{three:eq:O.9}, including its factor \(q/p\).

\subsubsection*{3. A cap inside every sufficiently populous
class}

A unit class modulo \(M\) has \(q-1\) unit lifts. Call a lift frequent
here if its stock is at least \(q-1\). If the class contains more than
\(\lfloor(q-1)/p\rfloor+1\) frequent lifts, every stock in that class is
below \(M\).

Suppose \(x\) has stock at least \(M\). For another frequent lift write
\[
 y/x=1+jM\pmod N,\qquad j\ne0\pmod q.
\] Put \(b=[-j^{-1}]_q\in[1,q-1]\), \(k=q-b\). In chart \(k/x\), the
actual heights are \(k,k+M\) whenever \(k\) is a full unit. Counts
\(M-b,b\) fit the stocks, and their sum is \(M(k+b)=N\). As \(y\)
varies, the values \(k\) are distinct. They lie below \(q<r\), and at
most \(\lfloor(q-1)/p\rfloor\) are divisible by \(p\). Hence some
frequent lift supplies a legal \(k\), a contradiction.

In particular a class of mass at least \(\tau N\), \(\tau=D^{-6}\), has
this cap. Its infrequent positions number at most \(q^2=o(\tau N)\); by
\eqref{three:eq:O.7}, it has at least \(\tau p/22\) frequent lifts. This exceeds
\(q/p+2\), since \[
 \tau p^2/q\gg p^{1/2}D^{-6}\longrightarrow\infty.
\tag{O.10}\label{three:eq:O.10}
\] The same conclusion holds for mass \(N/B\) with \(B\le D\).

This argument does not exchange the orientation of the lifts: the stock
\(M-b\) must be assigned to the large-stock type.

\subsubsection*{4. A density gap outside one
class}

Suppose, for contradiction, that a family of free length-\(N\) sequences
has \((1-o(1))N\) unit positions in one class modulo \(M\). Normalize it
to \(1\), and write its unit lifts and stocks as \(A_g,a_g\),
\(g\in\mathbb F_q^\times\).

Section 3 gives \(a_g<M\). Markov's inequality provides \(q-o(q)\) rich
lifts with stocks at least \((1-\epsilon)M\), where \(\epsilon\to0\).
Put \(K_0=1+\#\{\text{nonrich lifts}\}=o(q)\). In every chart, at most
\(K_0\) offsets in the distinguished class lack a rich lift, including the omitted
nonunit-\(q\) offset. Every \(J\in[0,q-1]\) with \(J+1>2K_0\) is a sum
of two rich offsets; both can be positive when \(J-1>2K_0\).

Include all positions not divisible by \(q\), whether or not they are
units modulo \(M\). For an exterior type of projection \(s\in[2,M-1]\)
and nonzero residue \(h\pmod q\), its row-\(g\) height is \[
 s+jM,\qquad j=(h/g-s)/M\pmod q,\quad0\le j<q.
\tag{O.11}\label{three:eq:O.11}
\] For a fixed type the offsets are distinct as \(g\) varies.

\paragraph*{4.1 Exterior stocks}

A type with \(s=M-1\) has stock at most one: in a row with \(j\le1\),
two copies and two rich lifts with offsets summing to \(q-2-2j\) would
give \(N\). Its opposite lift is absent. Charge that possible single
position to the missing row.

Every other exterior projection has \(s=o(M)\), uniformly. Choose a rich
row with \(j\le q/4\). If \(a_g\ge M-s\), one exterior term, \(M-s-2\)
terms of the lowest lift, and two rich offsets summing to \(q-1-j\) give \(N\). Thus
\(s<M-a_g\le\epsilon M\).

We claim \[
 c_y s\le M.
\tag{O.12}\label{three:eq:O.12}
\] If \(c_y\ge q/4\), we also claim \(sq=o(M)\).

Choose \(1\le v\le q/2\), \(p\nmid v\), for which \(g=vh/(M+sv)\pmod q\)
is rich. The map is injective off one pole. Nonrich residues exclude
\(o(q)\) candidates, and multiples of \(p\) exclude \(O(q/p)=o(q)\).
Such a full unit \(v\) therefore exists. In chart \(v/A_g\), the lift
and tested type have actual heights \(v,sv+M\). Set \[
 y_0=\min(c_y,\lfloor q/4\rfloor,\lfloor M/(2s)\rfloor).
\] If \(a_g\ge M-sy_0\), these exterior copies, \(M-sy_0-2\) low
lifts, and two rich offsets of sum \(q-v-y_0\) give \(N\). Hence
\(sy_0=o(M)\). The last minimum is impossible, giving either
\(c_ys=o(M)\) or \(sq=o(M)\).

In the latter case put \(t=\lfloor M/s\rfloor\), \(u=M-st\). For
\(1\le l\le q\), put \(v_0=t+l\), \(z=sl-u=sv_0-M\). The map
\(v_0\mapsto v_0h/(sv_0-M)\pmod q\) is injective off its pole. In this
interval, multiples of \(p,q,r\) exclude only \(O(q/p)+O(1)=o(q)\)
candidates. Choose a full unit \(v_0\) giving a rich row. Both heights
lie in \((0,M)\), and \[
 (u+s(q-l))v_0+(t-q+l)z=qM.
\tag{O.13}\label{three:eq:O.13}
\] The first coefficient is below \(sq=o(M)\); the second is positive
and at most \(t\). Freeness gives \(c_y<t\), proving \eqref{three:eq:O.12}. If \(u=0\),
the same identity still works with \(z=sl>0\). Nonunit projected heights
therefore cause no omitted case.

\paragraph*{4.2 Low exterior positions}

Let \(L_g\) count exterior positions low in row \(g\), excluding the
opposite charge. Each type is low in exactly one row when \(q\nmid s\),
and in none otherwise. Each height occurs at most once as a physical
type in a row.

For every fixed \(\eta>0\), there is a fixed \(R(\eta)\) such that fewer
than \(\eta M\) positions counted by \(L_g\) have \(s>R(\eta)\),
uniformly in the row. In a bin \(H=2^j\le s<2H\), suppose its count
satisfies \(n\ge\beta M/(j+1)^2\) for fixed \(\beta>0\). By \eqref{three:eq:O.12}, its
maximum stock is at most \(M/H\). Dense subset-sum reduction gives \[
 e\le8M/n=O_\beta((j+1)^2)<p,
\] a divided multiset of count at least \(3n/4\), total at least
\(3nH/(4e)\), and interval seed \(\lambda\ll_\beta HL^3/e^2\). Density
holds because \(\mu\max s\le2M\) and \(n\gg_\beta M/L^2\).

For \(H\le M/\log^6(2M)\), choose \(1\le k\le e\) with
\(kM\equiv2\pmod e\). The target \((kM-2)/e\) lies in the divided
interval once \(j\) exceeds a constant depending on \(\beta\): its seed
is \(o(M/e)\), and its total exceeds \(2M\). For larger \(H\), choose
\(q/4\le k\le q/2\) in the same congruence class. The target has size
\(\asymp qM/e\); its seed is negligible and the interval total divided
by \(qM/e\) tends to infinity, since \[
 H/(qL^2)\gg M/(qL^8)\ge p/L^8\longrightarrow\infty.
\] The congruence is soluble because \(e<p\) is a full unit. The
selected original low weights total \(kM-2\); two rich offsets summing
to \(q-k\) complete \(N\). Summing the resulting bound
\(n<\beta M/(j+1)^2\) proves the tail estimate.

Consequently \[
 L_g<5M/6
\tag{O.14}\label{three:eq:O.14}
\] eventually, even if \(a_g=0\). Discard fewer than \(M/100\) high
weights and the \(o(M)\) weights of stock below \(C=10(R+1)^3+10\). If
\eqref{three:eq:O.14} fails, more than \(4M/5\) positions remain on fixed weights at
most \(R\). Divide their gcd \(e\le R<p\). At most one divided weight is
one; its stock is at most \(M/2\), by \eqref{three:eq:O.12}, because every original
exterior height is at least two. The divided total exceeds \(11M/10\).
Primitive bounded weights with these stocks represent
\([R^2,W-O(R^3)]\): reserve at most \(R-1\) copies per weight to cover
residues of a reference weight, pad with that weight, then append the
remaining terms. For \(1\le k\le e\) with \(kM\equiv2\pmod e\), the
interval contains \((kM-2)/e\). Two rich offsets finish as before.

\paragraph*{4.3 Invisible rows and the exact
count}

For each \(h\ne0\pmod q\), collect in \(\mathcal B_h\) all exterior
projected heights divisible by \(q\), and put \(n_h=|\mathcal B_h|\). In
row \(g=h/M\), they have heights \(M+s\). We first prove \[
 \max_h n_h=o(M).
\tag{O.15}\label{three:eq:O.15}
\] Choose a full unit \(v=o(q)\) with \(g=vh/M\) rich. Among the first
\(K_0+\lfloor q/p\rfloor+3=o(q)\) positive integers, nonrich images and
multiples of \(p\) cannot exclude every candidate. In chart \(v/A_g\),
the heights are \(vs+M\). Put \(k_0=\lfloor q/2\rfloor\). The largest
\(\min(k_0,n_h)\) projected heights have sum \(o(M)\); otherwise the
first prefix reaching \(M-a_g\) has sum \(o(M)\), and its terms,
\(M-\text{sum}-2\) terms of the lowest lift, and two rich offsets of sum
\(q-v-\text{prefix length}\) give \(N\).

Each level's stock is at most \(M/s\le M/q<q^2\). Split each level among
four multisets of capacity \(qk_0\). In a multiset of positive multiples
of \(q\) with that capacity, its largest \(\min(k_0,n)\) entries have
sum at least \(n\): filling the smallest levels to capacity minimizes
this sum. Applying this to the four parts proves \eqref{three:eq:O.15}.

By \eqref{three:eq:O.5}, each invisible stock satisfies \[
 c_s\le\lfloor M/q\rfloor\le q(q-1).
\tag{O.16}\label{three:eq:O.16}
\] There is no endpoint deletion in this quotient.

A row with \(a_g\ge M/20\) has a complete low interval \([0,W_g]\), with
\(W_g\ge a_g+L_g\), since all exterior low heights are \(o(M)\). Put
\(K=q-2K_0-5\). For the sum \(T_t\) of its \(t\) largest invisible
heights, two rich offsets give \[
 W_g+T_t\le M-3,\qquad0\le t\le\min(K,n_{Mg}).
\] The induction starts at zero; each next height is \(o(M)<W_g\). If at
least \(q-1\) invisible positions exist, each of the next \(q-1-K=o(q)\)
heights after \(K\) is at most \(T_K/K=O(M/q)\). Hence
\(T_{q-1}\le M-3-W_g+o(M)<M\), using \(W_g\ge M/20\). Exactly \(q-1\)
such terms then imply \(W_g+T_{q-1}\le M-1\). The capacity inequality
using \eqref{three:eq:O.16} gives \(T_{q-1}\ge n_{Mg}\). If fewer exist, their first
\(\min(K,n_{Mg})\) heights already weigh at least their count. Thus
every such row contributes at most \(M-1\).

A row with \(a_g<M/20\), including its possible opposite charge,
contributes at most \(M/20+5M/6+o(M)+1<M-1\). All non-\(q\)-divisible
positions outside the zero class therefore number at most
\((q-1)(M-1)\). The \(q\)-divisible subgroup contributes at most
\(M-1\), and the nonzero \(M\)-divisible subgroup at most \(q-1\). Their
total is at most \(N-1\), a contradiction.

This proves an absolute uniform density gap outside one class, without a
sharp all-rich endpoint theorem.

\subsubsection*{\texorpdfstring{5. A union of \(D\)
classes}{5. A union of D classes}}

Suppose at most \(D\) classes contain all but \(o(N)\) unit positions.
Put \[
 \tau=D^{-6},\quad H=\lceil\tau M/2\rceil,\quad
 B_0=2D^6,\quad R_0=5DB_0^2,\quad
 C_0=10(D+1)R_0^2+10.
\] Discard classes of mass below \(\tau N\). Section 3 caps all stocks
in every retained class below \(M\), and each has at least \(\tau q/2\)
lifts of stock at least \(H\).

For two retained classes, fix a rich lift of one and vary rich lifts of
the other. The pair lemma's full and foreign exceptions number at most
\[
 O\left(1+\frac{q^2}{\tau^2M}+\left(1+\frac qp\right)L\right)
 =o(\tau q).
\] Here \(M/q\ge p\) and \(D^{18}L=o(p)\). Hence every class ratio has a
positive reduced representative of height at most \(B_0\). Normalize
against one class and choose fractions \(f_i\). Every rational quotient
\(f_i/f_j\) equals its short representative over the integers: the two
cross-products are below \(B_0^3<M\). All coordinates are below \(p\).

Assign to row \(t\in\mathbb F_q^\times\) the type in class \(i\) with
residue \(tf_i\pmod q\). Remove stocks below \(C_0\). The total loss
beyond the original exception is \[
 O(N/p)+D\tau N+DqC_0=o(N),
\] since \(DC_0/M=O(D^{28}/M)=o(1)\).

In a row of count at least \(M/2\), choose a pivot of stock at least
\(M/(2D)\). Include active classes successively until the lcm \(m\) of
their denominators relative to the pivot first exceeds \(4D\), or all
are included. Always \(m\le4DB_0\). The resulting integer weights
\(w_i=mf_i/f_{\rm pivot}\) are distinct, primitive, and at most
\(R_0<p\). Primitivity follows because any common divisor divides the
pivot \(m\), while a denominator attaining its largest valuation
supplies a numerator weight not divisible by that prime. CRT gives a
legal unit chart with precisely these actual heights.

Their total weight \(W\) is below \(M+C_0\). Otherwise bounded-weight
residue padding represents \([R_0^2,W-DR_0^2]\). Any included class has
\(\gg\tau q\) rich alternative lifts. Their nonzero offsets \(j\) are
distinct, and at most \(q/p\) inverses \(u=[j^{-1}]_q\) are divisible by
\(p\). Since \(\tau q\gg q/p\), choose an alternative with a full unit
inverse \(u<q<r\). Put \(l=q-u\). The interval contains \(M-lw_i\),
since \(qR_0=o(M)\) and \(R_0^2=o(M)\). Multiplication by \(u\),
followed by \(l\) copies of the alternative, gives \[
 u(M-lw_i)+l(uw_i+M)=N.
\] Its original stock is at least \(H\gg q\). The scaled selected total
is below \(N\); the alternative height \(uw_i+M\) is positive and below
\(N\). Thus all displayed heights are actual, a contradiction.

A first crossing \(m>4D\) would make the pivot alone weigh more than
\(2M\), so it cannot occur. The full row therefore has bounded primitive
weights and \(W<M+C_0\). Its count is below \(M\): a single type has
stock below \(M\); if there are at least two weights and count at least
\(M\), a weight at least two has stock at least \(C_0\), forcing
\(W\ge M+C_0\).

The retained total is \((1-o(1))N\). Hence all but \(o(q)\) rows have
count \((1-o(1))M\). Their largest stock is \((1-o(1))M\), because at
most one weight is one and \(W\ge2\,\text{count}-\text{largest stock}\).

At threshold \(\lceil M/2\rceil\), at most one class can have more than
\[
 C\left(1+q^2/M+(1+q/p)L\right)
\] lifts, for a sufficiently large absolute \(C\). Otherwise the pair
lemma and \eqref{three:eq:O.9} would give between two different classes a positive
quotient fraction with both coordinates strictly below two, hence ratio
one. The other \(D\) classes account for only \(O(DqL/p)=o(q)\)
large-stock rows. Thus one fixed class contains \((1-o(1))N\) mass,
contradicting Section 4.

This proves the theorem's first assertion.

\subsubsection*{6. Small denominator assignments from a populous
class}

Put \(B=D^{1/3}/L^2\). Suppose a unit class \(A\) contains at least
\(N/B\) positions. Section 3 caps its stocks below \(M\). With
\(H_A=\lfloor M/(3B)\rfloor\), the residues of its lifts of stock at
least \(H_A\) form \(E\subset\mathbb F_q^\times\), of size \(\gg q/B\).

Set \(J=\lceil qB^3\rceil\). It is below \(X\), and \eqref{three:eq:O.8} shows that
discarding unit types of stock below \(J\) costs \(o(N)\), because \[
 J^2/N\ll B^6/(M/q)\le B^6/p.
\] For every remaining type \(y\) outside \(A\), apply the pair lemma
with \(U=H_A\), \(V=\min(c_y,\lfloor M/4\rfloor)\). Its hypotheses hold.
By \eqref{three:eq:O.9}, at most \[
 O\left(1+\frac{q^2B}{V}+\left(1+\frac qp\right)L\right)
 =o(|E|)
\] rich lifts fail to give a positive quotient fraction. Assign one such
relation \[
 y/A=s/a\pmod M,\qquad a\le4B,\qquad s<M/V.
\tag{O.17}\label{three:eq:O.17}
\] Types with stock at least \(M/4\) occupy \(O(B)\) classes, since then
\(s\le5\). Include them and \(A\) in an eventual union. Every other
assigned type has \(c_y s<M\) and \(s<M/J\).

For a fixed denominator \(a\), a row has multiplier \(a/A\pmod M\) and
\(t\pmod q\). An assigned type is low at height \(s\) in exactly one row
if \(q\nmid s\), and in none otherwise. At most one physical type in a
row has a given height. The invisible mass for this denominator is at
most \[
 (q-1)\sum_{1\le i\le M/(qJ)}\frac{M}{qi}\ll ML.
\] Across denominators it is \(O(BML)=o(N)\). The visible mass in one
row is at most \(\sum_{s\le M/J}M/s\ll ML\).

\subsubsection*{7. Good rows and legal
multipliers}

Put \(e_*=\lceil16B\log^2(2M)\rceil<p\). A row \(t\) is good for \(a\)
if for every \(1\le e\le e_*\), with \(k=(a,e)\), there is \(v\) such
that \[
 1\le v\le q/(2k),\quad(v,k)=1,\quad p\nmid v,\quad
 va\equiv kM\pmod e,\quad a-Mk/v\in tE\pmod q.
\tag{O.18}\label{three:eq:O.18}
\] The added exclusion \(p\nmid v\) is necessary because \(q\) is not
the least prime.

For a fixed \(e\), the congruence \(v(a/k)\equiv M\pmod{e/k}\), together
with \(v\equiv1\) modulo prime divisors of \(k\) not dividing \(e/k\),
specifies an arithmetic progression of modulus at most \(e\). It has
\(\gg q/(ke)\) members in \([1,q/(2k)]\). Remove the members divisible
by \(p\); they form one further arithmetic progression, and the
remaining size is still \(\gg q/(ke)\). By injectivity, their image
\(C\) under \(v\mapsto a-Mk/v\pmod q\), after omitting zero, has size
\(\gg q/(ae)\).

For every nonprincipal multiplicative character modulo \(q\), \[
 \left|\sum_{c\in C}\chi(c)\right|\ll\sqrt qL.
\] Complete the original progression and subtract the progression of
multiples of \(p\). Both have nonzero steps modulo \(q\), and the same
fractional linear function has distinct zero and pole. The two mixed
Weil bounds therefore give this estimate without a factor \(q/p\).

The mean of \(|tE\cap C|\), over \(t\ne0\), is
\(|E||C|/(q-1)\gg|E|/(ae)\). Character orthogonality and Parseval give a
squared-deviation total \(O(qL^2|E|)\). Consequently \(O(Ba^2e^2L^2)\)
rows fail for this \(e\). Summing over \(e\le e_*\), at most
\(O(Ba^2e_*^3L^2)\) rows are bad for \(a\). Multiplying by their row
mass \(O(ML)\) and summing \(a\le4B\), the total bad-row mass is \[
 O(B^7ML^9)=o(N).
\tag{O.19}\label{three:eq:O.19}
\]

\subsubsection*{8. Dense bins in a good row}

Put \(R_1=B^2\log^3(2M)\). Include every class admitting \eqref{three:eq:O.17} with
\(s\le2R_1\) in the eventual union. The total number of classes is
\(O(B+BR_1)=O(D/L^3)=o(D)\).

Fix a good row and denominator \(a\). Bin its remaining visible
positions by \(H\le s<2H\), with \(H>R_1\) and \(H\le M/J\). Bins of
count below \(M/(B\log^2(2M))\) cost \(O(N/L)\) over all \(O(Bq)\) rows
and \(O(L)\) bins per row.

Any other bin has maximum stock at most \(M/H\). Dense subset-sum
reduction supplies \[
 e\le8M/n\le e_*<p.
\] The reduced multiset has at least \(3n/4\) positions, total
\(W'\ge3nH/(4e)\), and interval seed \[
 \lambda'\ll BH\log^3(2M)/e^2=o(M/e).
\] Density holds uniformly because \(M\ge p^2\), \(B=p^{1/600+o(1)}\),
and \(n\ge M/(BL^2)\). Also \(W'/(aM/e)\to\infty\), since \(H>R_1\).

Choose \(k,v\) from \eqref{three:eq:O.18}. Then \[
 Z=(kM-va)/e\in\mathbb Z,\qquad M/(2e)\le Z\le aM/e,
\] because \(va=O(qB)=o(M)\). The bin represents \(kM-va\) in its actual
low heights.

Take \(1\le u_0\le v\) with \(u_0k\equiv q\pmod v\), using \(u_0=1\) for
\(v=1\). If \(p\nmid u_0\), use \(u=u_0\); otherwise use \(u=u_0+v\).
Since \(p\nmid v\), the chosen \(u\) is not divisible by \(p\). Also \[
 uk\le2vk<q,\qquad u<q<r.
\] The strict inequality follows because \(2vk\le q\) is even while
\(q\) is odd. Thus \(u\) is a full unit and \(z=(q-uk)/v\) is a positive
integer below \(q\).

Condition \eqref{three:eq:O.18} supplies a rich lift at height \(a+jM\) in this row,
with \(j=-k/v\pmod q\). After multiplication by \(u\), its actual height
is \(ua+zM\): \(z\equiv uj\pmod q\), \(ua=o(M)\), and the displayed
value lies in \((0,N)\). The stock is at least \(H_A\gg q\ge v\). The
selected low terms have scaled total \(u(kM-va)<N\), so their positive
values are also actual representatives. Finally \[
 u(kM-va)+v(ua+zM)=qM=N.
\] This contradiction excludes every remaining dense bin.

All but \(o(N)\) unit positions lie in the union of \(o(D)\) classes,
contradicting Section 5. Hence every unit class has mass \(O(N/B)\). The
total nonunit mass \(O(N/p)\) from \eqref{three:eq:O.6} is smaller, proving \eqref{three:eq:O.3} for
all positions.

\subsubsection*{9. Arbitrary-class deletion with a small maximum
stock}

Let a free subsequence, of any length, have maximum unit stock
\(h<M/2\). One can delete whole physical types of total mass \[
 O(q\sqrt{Mh})
\tag{O.20}\label{three:eq:O.20}
\] so that every remaining \(M\)-class has unit mass \[
 O\left(qX+h(1+q/p)L\right).
\tag{O.21}\label{three:eq:O.21}
\] In particular \eqref{three:eq:O.21} is \(O(qX)\) if \(h\le Mp^{-\delta}\) for a
fixed \(\delta>0\). The foreign-exception factor \(q/p\) is retained
explicitly.

Set \(Y_0=\lceil64\max(X,M^{2/3})\rceil\). By \eqref{three:eq:O.5}, \(M<q^3\), so
\(M^{2/3}<X\). Types below \(Y_0\) cost \(O(qX)\) per class. At stock
band \(Y\le c_x<2Y\), call a class active if its number of band types
exceeds a sufficiently large constant times \[
 1+\frac{N^2}{MY^2}+\left(1+\frac qp\right)L.
\tag{O.22}\label{three:eq:O.22}
\] The inactive mass, summed over bands, is \[
 O\left(h(1+q/p)L+\frac{N^2}{MY_0}\right)
 =O\left(qX+h(1+q/p)L\right).
\] We delete the active-band types.

By \eqref{three:eq:O.9}, every pair of active classes has a positive quotient fraction
of height \(R=M/Y\). These fractions are coherent over the integers
because \(R^3<M\). Their coordinates are below \(p\): \(R\le M/(64X)\),
while \(M/q\le O(p^2)\). Assign classes to the \(q-1\) CRT rows. Every
active class has more than \(C(1+q/p)L\) alternative band lifts, so a
legal inverse \(u<q\), prime to \(p\), can be chosen whenever needed.

Fix a row and pivot. Order the nonpivot denominators decreasingly. At
the first lcm crossing \(D_1>2R\), let the preceding lcm be \(A\le2R\)
and the last denominator \(b<R\); then \(D_1\le Ab\). Successive cyclic
quotients represent every residue modulo \(D_1\) with weight at most \[
 D_1R\sum_i(\gamma_i-1)/d_i
 \le AR(A-1+b)\le6R^3.
\] Each step uses at most \(\gamma_i-1<R<Y\) copies. The low weights are
at most \(2R^3\), and \[
 R^3\le M/64^3,\qquad qR^2\le M/64^2.
\] For a legal alternative inverse \(u\), put \(l=q-u\) and
\(T=M-lD_1>M/2\). The residue representative costs below \(T\). The
pivot fills the difference since \(D_1Y>2M\). Adding the alternative
after multiplication by \(u\) gives \(uT+l(uD_1+M)=N\), a contradiction.
Thus the whole row's lcm is at most \(2R\).

In the final chart represent \(M\) modulo the lcm by the same
bounded-stock construction. Append disjoint zero-sum packets modulo the
lcm, each with at most that many terms, until the pivot can fill \(T\),
giving a contradiction, or fewer than that many terms remain. Packet
weights are at most \(D_1^2R\le D_1Y\), since \(2R^2\le Y\). It follows
that the entire row weight is below \(2M\). Every displayed selected
total is below \(N\), and all multipliers are units, so these are
physical witnesses whenever a crossing occurs.

Distinct physical types in one row have distinct positive integer
heights. Each has stock below \(2Y\); thus \(n\) positions have weight
at least \(n(n+1)/(4Y)\). The row count is \(O(\sqrt{MY})\). Summing
over fewer than \(q\) rows and geometrically over \(Y\) proves \eqref{three:eq:O.20}.

For \(h\le Mp^{-\delta}\), the second term of \eqref{three:eq:O.21} is \(O(qX)\).
Indeed \(M/X=X/q\), and \[
 \frac{h(q/p)L}{qX}\le p^{-\delta}\frac{M}{pX}L
 =p^{-\delta}\frac{X}{pq}L=o(1),
\] since \(r<pq\) implies \(X<pq\). The remaining \(hL/(qX)\) term is
smaller.

\renewcommand{\thesubsection}{\thesection.P}
\subsection{Prescribed-quotient tests at actual
stocks}\label{three:P}
Let \(p<q<r\) be distinct primes with \(qr<p^3+p\), let \(N=pqr\), and
let \(\ell\in\{p,q,r\}\). Put \(M=N/\ell\). For sufficiently large
\(p\), \[
 r<p^2<pq,\qquad (pq)^2>N.
\tag{P.1}\label{three:eq:P.1}
\]

\textbf{Lemma.} Suppose two distinct full unit types \(x,y\) in a free
sequence have original stocks at least positive integers \(U,V<N\), with
\(UV>N\). Put \(R=y/x\pmod N\). At least one of the following holds:

\begin{enumerate}
\def\labelenumi{\arabic{enumi}.}
\tightlist
\item
  A full positive reduced relation \(dR=v\pmod N\), with full unit
  coordinates \(d<N/U\), \(v<N/V\).
\item
  A positive reduced relation \(bR=a\pmod M\), with \((ab,M)=1\),
  \(b<M/U\), \(a<M/V\).
\item
  A signed reduced relation \(eR=\pm c\pmod{N/s}\), for a prime
  \(s\ne\ell\) dividing \(N\), with \((ce,N/s)=1\) and \(ce<2N/s^2\).
\end{enumerate}

There is no upper hypothesis \(U,V\le M/2\). In particular, when both
stocks are at least \(M\), alternative 2 is impossible.

\subsubsection*{1. Full signed relations and the shifted-pair
repair}

The least circular gap among \(0,R,\ldots,VR\) gives \[
 dR=\pm v\pmod N,\qquad
 1\le d\le V,\quad0<v\le N/(V+1)<U,\quad dv<N.
\tag{P.2}\label{three:eq:P.2}
\] Coordinates of a full relation have the same gcd with \(N\). By
\eqref{three:eq:P.1}, any such relation of product below \(N\) has at most one prime
factor of \(N\) in that gcd. Dividing by a foreign prime gives
alternative 3. Dividing by the prescribed prime \(\ell\), and reducing,
gives a signed relation modulo \(M\) with \[
 \ell b\le V,\qquad \ell a\le U,
 \qquad ab<M/\ell,
 \qquad (ab,M)=1.
\tag{P.3}\label{three:eq:P.3}
\] Otherwise \eqref{three:eq:P.2} has full unit coordinates and can be reduced over the
integers.

A primitive full positive relation with \(v\ge N/V\) gives a witness.
Indeed choose \(1\le i\le v\) with \(di\equiv N\pmod v\). Then
\(i\le v<U\) and \(0<(N-di)/v\le V\), since \(dv<N\). In chart \(d/x\),
these are the two available counts. Reverse the types for the other
coordinate. Thus a surviving full positive relation has the bounds in
alternative 1.

For a primitive full negative relation, choose \[
 vk+dl=N,\qquad1\le k\le d,\qquad l>0.
\tag{P.4}\label{three:eq:P.4}
\] It gives \(kR=l\pmod N\). A full unit \(k\) is a witness, with counts
\(v,d\). A foreign divisor of \(k\) gives alternative 3 because
\(kl\le dl<N\). The remaining failure has \(\ell\mid k,l\).

If \(l\le v\), division by \(\ell\) produces a positive quotient
relation satisfying \eqref{three:eq:P.3}. If \(l>v\), consider \[
 (k+d,l-v).
\tag{P.5}\label{three:eq:P.5}
\] The first coordinate is prime to \(\ell\), the pair is positive, and
its product is below \(2N\). If its gcd with \(N\) contains at most one
prime, it gives a full unit witness or alternative 3.

The only possible two-prime gcd is \(pq\), and then necessarily
\(\ell=r\): the other products \(pr\) and \(qr\), squared, exceed
\(2N\). By \eqref{three:eq:P.1}, \[
 \frac{2N}{(pq)^2}=\frac{2r}{pq}<2.
\] Consequently a pair \eqref{three:eq:P.5} divisible by \(pq\) has both coordinates
exactly \(pq\). Put \(M=pq\) in this case. Equation \eqref{three:eq:P.4} becomes
\(M(v+d)=N\), so \[
 v+d=r,
 \qquad k=M-d,\quad l=M+v.
\] The next pair of solutions is \[
 (k+2d,l-2v)=(M+d,M-v).
\tag{P.6}\label{three:eq:P.6}
\] It is positive because \(v<r<M\). Its first coordinate is prime to
\(p,q\), being congruent to the full unit \(d\) modulo those primes.
Since the previous failure had \(r\mid k=M-d\), it is congruent to
\(2d\not\equiv0\pmod r\). Thus \eqref{three:eq:P.6} is a full unit chart, and the
unchanged available counts \(v,d\) give \(N\). This excludes the
two-prime case completely.

\subsubsection*{2. Projected relations and
descent}

Take a primitive signed projected relation satisfying \eqref{three:eq:P.3}, and write
\[
 bR=\pm a+tM
\] with an integer representative of \(R\). If \(\ell\mid t\), this is a
full relation. Its coprime coordinates are full units. The positive sign
uses the full positive test above. For the negative sign, \(4ab<N\),
because \(ab<N/\ell^2\) and \(\ell\ge5\). In the first four positive
solutions \((k+jb,l-ja)\), \(0\le j\le3\), of \(ak+bl=N\), each of the
three primes excludes at most one first coordinate. A full unit choice
yields a witness with available counts \(a,b\).

Suppose \(\ell\nmid t\). Then \((t,\ell b)=1\), since \((a,b)=(M,b)=1\).
For the negative sign choose \(1\le k<\ell b\) with \[
 tk\equiv1\pmod{\ell b}.
\] The positive integer \(l=(M-ak)/b\) satisfies \[
 kR=l\pmod N,\qquad (\ell a)k+(\ell b)l=N.
\] These counts fit \eqref{three:eq:P.3}, and \(kl<N\). A unit \(k\) gives a witness;
otherwise \(\ell\nmid k\), and its one foreign divisor gives alternative
3.

For a positive projected relation suppose \(b\ge M/U\). Choose
\(1\le k<\ell b\) with \(tk\equiv-1\pmod{\ell b}\), and put \[
 w=(M-ak)/b>0.
\] Then \(kR=-w\pmod N\), \(k<V\), \(w<U\), and \(kw<N\). A foreign
divisor gives alternative 3. Otherwise \(k,w\) are full units and
coprime: a common divisor would divide \(M=ak+bw\), contradicting
\((k,M)=1\).

Apply Section 1 to this full negative relation. Its shifted two-prime
case was already excluded by \eqref{three:eq:P.6}. Besides a witness or alternative 3,
its only remaining failure gives \[
 b_0R=a_0\pmod M,\qquad
 0<b_0\le k/\ell<b,\qquad
 0<a_0\le w/\ell<M/(\ell b).
\] Both \(ab_0\) and \(ba_0\) are below \(M\), and they are congruent
modulo \(M\). They are equal as integers. Since \((a,b)=1\), this
implies \(b\mid b_0\), a contradiction. Thus \(b<M/U\). Reversing the
pair gives \(a<M/V\), completing alternative 2.

Every displayed stock bound follows from \eqref{three:eq:P.2} or \eqref{three:eq:P.3}. No step needs
\(U,V\le M/2\), or \(M>2\sqrt N\). The inequalities \(U,V<N\) ensure the
initial circular gap is nonzero; they hold automatically for two
distinct types in a free sequence of length \(N\).

\subsubsection*{3. Fixed-class exceptions}

For any prescribed kernel \(\ell\), fixed type, and fixed unit class
modulo \(M=N/\ell\), full and foreign alternatives occupy at most \[
 O\left(1+\frac{N^2}{MUV}+(1+\ell/p)\log(2N)\right)
\] physical lifts. The disjoint-triangle argument for the full rectangle
gives the first two terms. A foreign quotient with kernel \(s\) shares
the third prime \(t=N/(\ell s)\); its signed product boxes have area
\(O(N/s^2)=O(\ell t/s)\), and hence \(O(1+\ell/s)\) rays of a fixed
slope modulo \(t\). Summation over the two foreign primes and dyadic
boxes gives the final term. CRT fixes the full type.

This extends the pair proof in Part Z with two explicit changes: removal
of an unused stock upper bound, and the second-shift unit witness \eqref{three:eq:P.6}
for the largest kernel.

\renewcommand{\thesubsection}{\thesection.Q}
\subsection{Bounded fibres at stocks above the
quotient}\label{three:Q}
Let \(p<q<r\) be sufficiently large distinct primes, with \(qr<p^3+p\),
and set \(N=pqr\), \(M=pq\). In particular \(r<p^2<pq=M\) and
\(q<(p^3+p)^{1/2}\).

\textbf{Lemma.} In a free sequence, any one unit class modulo \(M\)
contains at most ten physical types whose original stocks are at least
\(M\). More generally, for the three quotients \(M_\ell=N/\ell\), the
corresponding high-stock fibre caps are \[
 \begin{array}{c|ccc}
 \ell&p&q&r\\\hline
 \#\{x\text{ in one }M_\ell\text{-class}:c_x\ge M_\ell\}
 &1&2&10.
 \end{array}
\]

No identity asserting opposite inverse digits is used. The exact
reverse-digit identity below is essential because the kernel \(r\) is
coprime to \(M\).

\subsubsection*{1. The two directed inverse
digits}

Fix two distinct full unit types \(x,y\) in the same class modulo \(M\),
each of stock at least \(M\). Normalize by \(x^{-1}\), and write \[
 y/x=1+jM\pmod N,\qquad 1\le j<r.
\] Let \(u=[j^{-1}]_r\in\{1,\ldots,r-1\}\), and put \(b=r-u\). If \(u\)
is a full unit, its chart gives the positive heights \(u\) and \(u+M\),
since \(uj\equiv1\pmod r\). Their actual representatives are those
integers: \(u+M<N\). The available counts \(M-b\) and \(b\) are positive
and at most \(M\), because \(b<r<M\). They give \[
 (M-b)u+b(u+M)=M(u+b)=rM=N.
\] Thus freeness forces \(u\) to be a nonunit. Because \(u<r<pq\), it is
divisible by exactly one of \(p,q\).

Reverse the pair. Its offset is \[
 j'=-j/(1+jM)\pmod r,
\] so its inverse digit is \[
 u'=[-u-M]_r\in\{1,\ldots,r-1\}.
\] The reverse digit is also a nonunit, by the same physical witness.
Hence \[
 u+u'+M=t r,
\quad
 t\in\left\{\left\lfloor M/r\right\rfloor+1,
                 \left\lfloor M/r\right\rfloor+2\right\},
\quad 1\le t\le p+1.
\tag{Q.1}\label{three:eq:Q.1}
\] The last bound follows from \(M/r=pq/r<p\).

\subsubsection*{2. At most four mixed
neighbours}

Call the pair \emph{mixed} if the two inverse digits are divisible by
different primes among \(p,q\). In one orientation write \[
 u=pa,\qquad u'=qb,
\qquad pa+qb=tr-pq.
\tag{Q.2}\label{three:eq:Q.2}
\] The bounds \(u,u'<r<pq\) give \(1\le a<q\) and \(1\le b<p\). For each
of the two possible values of \(t\), reduction of \eqref{three:eq:Q.2} modulo \(p\)
fixes \(b\) uniquely in this range; then \(a\) is fixed. Allowing the
reversed divisibility orientation yields at most four possible directed
digits \(u\).

At a fixed type \(x\), distinct partners give distinct \(j\), hence
distinct \(u\). Consequently every type has at most four mixed
neighbours in the fibre.

\subsubsection*{3. The remaining relation is
triangle-free}

The two inverse digits cannot both be divisible by \(q\): \eqref{three:eq:Q.1} would
imply \(q\mid t\), but \(t\le p+1<q\). If both are divisible by \(p\),
\eqref{three:eq:Q.1} forces \(t=p\), because this is the only positive multiple of
\(p\) at most \(p+1\).

Put \(h=r-q\). Then \[
 u=pa,\qquad u'=p(h-a),\qquad 1\le a<h.
\tag{Q.3}\label{three:eq:Q.3}
\] The possibility \(t=p\) in \eqref{three:eq:Q.1} also gives \(M/r>p-2\), whence \[
 0<h<\frac{2q}{p-2}.
\tag{Q.4}\label{three:eq:Q.4}
\] Since \(q=O(p^{3/2})\), for sufficiently large \(p\), \[
 2h^2<r.
\tag{Q.5}\label{three:eq:Q.5}
\] For example, \eqref{three:eq:Q.4} gives \(2h^2/r<8q/(p-2)^2=o(1)\).

Call \eqref{three:eq:Q.3} the \emph{same-prime} relation. Reduce the unit types modulo
\(r\). Relative to a type of residue one, a same-prime partner has
ratio \[
 1+\frac{M}{pa}
 =1+\frac qa
 =\frac{a-h}{a}\pmod r.
\tag{Q.6}\label{three:eq:Q.6}
\] Suppose two distinct partners correspond to
\(a,b\in\{1,\ldots,h-1\}\), and are themselves joined by a same-prime
relation with parameter \(c\) in the same range. Equation \eqref{three:eq:Q.6} gives \[
 \frac{a(b-h)}{b(a-h)}=\frac{c-h}{c}\pmod r,
\] and, after cancelling the nonzero factor \(h\), \[
 (b-a)c\equiv b(h-a)\pmod r.
\tag{Q.7}\label{three:eq:Q.7}
\] Both sides have absolute value below \(h^2\), so \eqref{three:eq:Q.5} makes \eqref{three:eq:Q.7} an
equality of ordinary integers. If \(b<a\), its left side is negative and
its right side is positive. If \(b>a\), it forces \[
 c=\frac{b(h-a)}{b-a}>h,
\] because \(b(h-a)-h(b-a)=a(h-b)>0\). Both cases are impossible. The
same-prime relation is therefore triangle-free.

\subsubsection*{4. Counting the fibre}

Fix a type in the fibre. At most four other types are mixed
neighbours. Any two of its same-prime neighbours cannot be joined by the
same-prime relation, by Section 3; since every pair is either mixed or
same-prime, they must be mixed neighbours of each other. The
mixed-degree bound of four implies there are at most five such
same-prime neighbours. Including the type, the fibre contains at most
\[
 1+4+5=10
\] types. This proves the lemma.

\subsubsection*{5. The two smaller kernels}

The directed inverse-digit witness of Section 1 applies to any kernel
\(\ell\) for which \(M_\ell>\ell\). This holds for all three kernels
here. It shows that for every pair in one high-stock fibre, both
directed digits \(u,u'\in[1,\ell-1]\) must be nonunits, and \[
 u+u'+M_\ell=t\ell,
\quad t\in\{\lfloor M_\ell/\ell\rfloor+1,
                    \lfloor M_\ell/\ell\rfloor+2\}.
\tag{Q.8}\label{three:eq:Q.8}
\] For \(\ell=p\), every such digit is a full unit. Hence no pair
exists, giving cap one.

For \(\ell=q\), every nonunit digit below \(q<r\) is divisible by \(p\).
Since \(M_q=pr\), \eqref{three:eq:Q.8} forces \(p\mid t\). Among its two consecutive
possible values at most one is divisible by \(p\). Write that value
\(t=pk\) and put \(h=kq-r\). Then \[
 u=pa,\quad u'=p(h-a),\quad1\le a<h,
 \qquad 0<h<2q/p.
\] Here \(h\) is fixed for the whole fibre, independently of the pair.
Because \(q\le2p^{3/2}\), one has \(2h^2<q\) for sufficiently large
\(p\). The normalized ratio modulo \(q\) is \[
 1+\frac{pr}{pa}=1+\frac ra=\frac{a-h}{a}\pmod q.
\] Exactly the calculation \eqref{three:eq:Q.7}, now modulo \(q\), excludes a triangle
of distinct types. Every pair would be of this one relation, so the
fibre has at most two types.

\subsubsection*{Fibres of high multiplicity}

The lemma needs stocks at least \(M=pq\); it does not bound lower-stock
fibres. Its proof concerns only actual two-type witnesses and elementary
congruences. It supplies a uniform high-fibre cap in the largest-kernel
projection, including the boundary \(r\asymp p^2\), where a generic
rich-alternative argument alone can lose its saving.

\renewcommand{\thesubsection}{\thesection.R}
\subsection{Physical product boxes without a repeated
kernel}\label{three:R}
Let \(N=pqr\), \(p<q<r\), \(qr<p^3+p\). Fix a prime kernel
\(\ell\in\{p,q,r\}\), put \(M=N/\ell\), \(X=\sqrt N\), and fix
\(\nu>0\). Let \[
 Y\ge Xp^\nu,\qquad B=M/Y\ge1.
\tag{R.1}\label{three:eq:R.1}
\] All stocks below are original physical stocks at least \(Y\). A
product box means positive reduced fractions \[
 A/2<a\le A,\qquad D/2<d\le D,\qquad
 AD\le C B,\quad D\le C B,
\tag{R.2}\label{three:eq:R.2}
\] for a fixed constant \(C\). The fractions describe quotient ratios to
one fixed unit label modulo \(M\).

\textbf{Lemma.} The number of physical types with these descriptions is
at most \[
 N^{o(1)}
 \left(\left(1+\frac{\ell}{p}\right)B+\ell\sqrt B\right).
\tag{R.3}\label{three:eq:R.3}
\] The estimate is uniform over the three kernels. It does not require
\(M^2=0\pmod N\), nor opposite inverse digits in two rows.

The essential improvement is that a packet seed is bounded by a constant
times \(B^3\). A direct two-weight Frobenius seed could be as large as
\(B^4\), which is too large near the quartic scale.

\subsubsection*{1. Scale bounds and thin
columns}

Since \(\ell\ge p\), \eqref{three:eq:R.1} gives \[
 B\le (X/\ell)p^{-\nu}\le(1+o(1))p^{1-\nu}.
\] Consequently every coordinate in \eqref{three:eq:R.2} is below \(p\) for
sufficiently large \(p\), and is a full unit. Moreover \[
 \frac{B^3}{M}=\frac{M^2}{Y^3}
 \le\frac{X}{\ell^2}p^{-3\nu}=o(1),\qquad
 \frac{\ell B^2}{M}=\frac{N}{Y^2}=o(1),\qquad
 B=o(Y).
\tag{R.4}\label{three:eq:R.4}
\] Also \(r<X\), since \(r<pq\), so \(Y>\ell\).

There are \(O(AD)=O(B)\) fraction columns. For any full unit chart, at
most \[
 b_\ell=\sum_{\substack{s\mid N\\s\ {\rm prime},\ s\ne\ell}}
       \left\lfloor\frac{\ell-1}{s}\right\rfloor
 \le2\ell/p
\] inverse digits in \([1,\ell-1]\) are nonunits. Discard columns with
at most \(b_\ell+1\) eligible physical lifts. This costs
\(O((1+\ell/p)B)\) types.

In every retained column and every occupied row, there is an alternative
physical lift outside that row whose nonzero offset \(j\) has a full
unit inverse \(u=[j^{-1}]_\ell\). Indeed the alternative offsets, and
hence their inverses, are distinct, and there are more than \(b_\ell\)
of them. This assertion uses no reverse orientation of two fixed lifts.

Choose a full unit lift of the projected reference. Since all \(a,d\)
are full units, each type belongs to exactly one of the \(\ell-1\) rows
in which its full ratio to the reference lift is the ordinary fraction
\(a/d\pmod N\). We bound one row.

\subsubsection*{2. A packet seed used in a large numerator
part}

We use the lattice estimate of \hyperref[three:AA:ratios]{Part AA, Lemma 2.1}, and its interval consequence in \hyperref[three:AA:interval]{Lemma 2.2}. Fix a sufficiently large absolute integer \(K\), for example
\(K=100\). If more than \(4K^2\) distinct unit residues modulo \(v\) are
available, two can be chosen, \(a,b\), so that \[
 ax+by=0\pmod v,\quad |x|,|y|\le K
\] has only the zero solution. The lattice of this congruence has
determinant \(v\) and no nonzero vector of sup-norm at most \(K\). A
reduced basis gives covering radius less than \(4v/K\) once \(v>4K^2\).
With \(R=\lceil4v/K\rceil\), residues modulo \(v\) have representatives
\(ax+by\), \(0\le x,y\le2R\). Their positive cost is at most
\(4Rv=O(v^2/K)\).

Padding by the weight \(v\), then appending remaining weights at most
\(v\), yields a complete ordinary interval with seed \(O(v^2/K)\), using
at most \(O(v)\) copies of each of the three seed weights \(v,a,b\).
With available packet stocks much larger than \(v\), its endpoint is the
total packet weight minus \(O(v^2)\). The same construction with packet
weight one has seed zero.

The selection of two residues is also explicit. For any fixed nonzero
\(y\), let \(g=(y,v)\). A congruence \(x+\rho y=0\pmod v\), with
\(|x|,|y|\le K\), has solutions only when \(g\mid x\). There are
\(O(K/g)\) such \(x\)'s and at most \(g\) possible \(\rho\)'s for each.
Summing over \(0<|y|\le K\) gives at most \(4K^2\) forbidden unit
ratios. Thus any set of more than \(4K^2\) residues contains the
required pair.

\subsubsection*{3. Numerator gcd parts and first
crossings}

In the row, fix a fraction with maximal numerator \(a_0\). Partition the
other fractions by \(g=(a_0,a)\). There are \(N^{o(1)}\) parts. Include
the fixed fraction in each argument; this repetition is only for separate
alternative witness tests.

Within one part divide all numerators by \(g\), a full unit. Write
\(v=a_0/g\), so every other divided numerator is a unit modulo \(v\),
and lies between \(v/2\) and \(v\). Denominators remain reduced and in
the same interval.

First consider a part with more than \(4K^2\) distinct divided
numerators. Choose two of them from Section 2. Order the fractions
beginning with the fraction and those two selected members. Their first
two fractions, after clearing denominators, have integer weights at most
\(Dv\le AD\le CB\), so their sum is at most \(2CB\).

Fix a constant \(C_0>100(C+1)\). Continue including fractions until the
primitive integer weight sum, after clearing the current denominators,
first reaches \(C_0B\), or all fractions are included. Every cleared
family is primitive: a common prime divisor would either divide all
numerators, impossible because the fraction is coprime to every other
numerator in this part, or divide the lcm, in which case a denominator
attaining its maximal valuation supplies a weight not divisible by that
prime.

A first crossing therefore occurs only at step at least three. Let
\(Q_-\) be the preceding denominator lcm and \(Q\) the new lcm. Since
the preceding fraction weight is \(Q_-v/d_0\), with \(d_0\le D\), its
total below \(C_0B\) gives \[
 Q_-\le C_0BD/v,\qquad Q\le DQ_-.
\tag{R.5}\label{three:eq:R.5}
\] If \(W\) is the sum at the crossing, the old weights are multiplied
by at most \(D\). The new rational fraction is within a factor four of
the fraction, so \[
 W=O_C(BD),\qquad
 Qv^2\le C_0BD^2v=O_C(B^3).
\tag{R.6}\label{three:eq:R.6}
\] Here \(Dv\le AD\le CB\) and \(D\le CB\) are the crucial product-box
bounds. In particular every weight is below \(M\),
\(\ell\max w_i=o(M)\), and \[
 DW=O_C(BD^2)=O_C(B^3)=o(M).
\tag{R.7}\label{three:eq:R.7}
\]

\subsubsection*{\texorpdfstring{4. Completing the crossing to
\(N\)}{4. Completing the crossing to N}}

Choose any participating type \(i\) and one of its original alternative
lifts with a legal inverse \(u<\ell\). In the current chart, its low
height is \(w_i\), and the alternative height is \(w_i+jM\), \(j\ne0\).
Put \(l=\ell-u\) and \[
 T=M-lw_i=(1-o(1))M.
\tag{R.8}\label{three:eq:R.8}
\]

All residues modulo \(Q\) can be represented by coefficients
\(0\le h_i<d_i\) on the current integer weights \(w_i=Qa_i/d_i\). They
generate modulo \(Q\), by primitivity; the order of \(w_i\) divides
\(d_i\), so any representation can be reduced separately to these
ranges. Choose such a representation \[
 S=\sum_i h_iw_i\equiv T\pmod Q,\qquad0\le S\le DW=o(M).
\tag{R.9}\label{three:eq:R.9}
\] The original stocks suffice since \(d_i\le D=o(Y)\).

The remaining copies of type \(i\) provide packets of \(d_i\) copies.
After division by \(Q\), each packet has weight \(a_i\). Its packet
stock is at least \((Y-D)/d_i-1\), and is much larger than \(v\), since
\[
 Dv\le CB=o(Y).
\tag{R.10}\label{three:eq:R.10}
\] The three selected seed numerators are present. Section 2 gives a
packet interval starting at \(O(v^2/K)\). By \eqref{three:eq:R.6} and \eqref{three:eq:R.9}, its
unscaled start plus \(S\) is \(o(M)\), below \(T\). Its endpoint, in
original units, is at least \[
 (1-o(1))Y W\ge(1-o(1))C_0M>T.
\tag{R.11}\label{three:eq:R.11}
\] Indeed residue corrections use at most \(D\) copies per type;
rounding packets loses fewer than \(D\); seed reserves lose
\(O(Dv)=o(Y)\) copies per seed type. Append every remaining packet,
whose weight is at most \(v\), to the seeded complete interval.

The integer \((T-S)/Q\) is represented. Together with \eqref{three:eq:R.9}, the
physical low terms sum to \(T\). Their image under multiplication by the
full unit \(u\), followed by \(l\) copies of the alternative, gives \[
 uT+l(uw_i+M)=\ell M=N.
\tag{R.12}\label{three:eq:R.12}
\] The alternative is outside the row and therefore disjoint from all
selected positions. Its stock is at least \(Y>\ell\). The low scaled
total is below \(N\), and \(uw_i+M\in(0,N)\) by \eqref{three:eq:R.7}; all displayed
positive values are the actual representatives. This contradicts
freeness.

Thus no crossing exists. At exhaustion, the primitive distinct weights
have sum below \(C_0B\), and their number is \(O_C(\sqrt B)\).

\subsubsection*{5. Parts with few distinct
numerators}

A part with at most \(4K^2\) distinct divided numerators need not
contain only finitely many fractions: the denominators can vary. Handle
each of these numerator values separately. Divide by that numerator, a
full unit, so all fractions are \(1/d_i\).

Clear denominators and test the first crossing of total weight \(C_0B\).
The initial single weight is one. At a later crossing the new total is
\(O_C(BD)\), and all bounds \eqref{three:eq:R.7}--\eqref{three:eq:R.10} hold. After the residue
correction, every packet has weight one, so no lattice seed is needed.
The same endpoint estimate \eqref{three:eq:R.11} and completion \eqref{three:eq:R.12} exclude the
crossing.

At exhaustion, if \(Q\) is the final lcm, every integer weight is at
least \(Q/D\), so \(Q<C_0BD=N^{O(1)}\). Every denominator divides this
one integer. Distinct fractions with the same numerator have distinct
denominators, hence there are \(N^{o(1)}\) of them. The bounded number
of numerator values contributes \(N^{o(1)}\) types.

Combining the parts, one physical row has at most \(N^{o(1)}\sqrt B\)
types. Sum over fewer than \(\ell\) rows and restore the thin columns to
obtain \eqref{three:eq:R.3}.

\subsubsection*{6. The saving on a product box}

Relative to the natural band scale \(N/Y=\ell B\), \eqref{three:eq:R.3} has ratio at
most \[
 N^{o(1)}\left(\frac1\ell+\frac1p+B^{-1/2}\right).
\] It is a fixed power saving whenever \(B\ge p^\kappa\), for any fixed
\(\kappa>0\). For smaller \(B\), a separate class-dispersion input is
needed.

The lemma is for a product box of area \(O(B)\). It is not a raw square
bound of area \(O(B^2)\). In a raw square the first two cleared weights
can already cross the target \(O(B)\), and the three-numerator seed need
not be available. That case is not covered by this proof.

The initial interval for the packet sums follows from \hyperref[three:AA:interval]{Part AA, Lemma 2.2}. All applications and the
first-crossing estimates needed for this lemma are supplied above. No
opposite-digit identity or repeated prime is assumed.

\renewcommand{\thesubsection}{\thesection.S}
\subsection{Simultaneous-quotient
graphs}\label{three:S}
Let \(N=pqr\), \(p<q<r\), \(N\le2p^4\), and let \(L=\log(2N)\). For a
prime \(\ell\mid N\), put \[
 M_\ell=N/\ell,\qquad F_\ell=N/\ell^2,\qquad H_\ell=N/\ell^3.
\] Fix an absolute constant \(C\). Let \(\mathcal D_{ij}\) contain the
full unit ratios possessing a signed reduced fraction of coordinate
product at most \(CF_i\) modulo \(M_i\), and one of product at most
\(CF_j\) modulo \(M_j\), all quotient coordinates being units. Set
\(\mathcal D=\bigcup_{i<j}\mathcal D_{ij}\).

We bound the intersection of the three quotient conditions. To apply the bound to pairs of types with comparable multiplicities, we also need the projected positive alternatives and the hypotheses of the prescribed-kernel lemma.

\subsubsection*{1. Same-box fraction
comparison}

Let \(M\ge2\), \(F\ge1\), \(F\le N^{O(1)}\), and let \(A/2<a\le A\),
\(B/2<b\le B\), \(AB\le C_1F\). Fix a reduced fraction \(a_0/b_0\) in
this box, with unit coordinates modulo \(M\). The number of reduced
fractions \(a/b\) in the box, also with unit coordinates, for which \[
 \frac{a/b}{a_0/b_0}=\pm c/e\pmod M,\qquad ce\le C_2F,
\] with positive reduced unit coordinates \(c,e\), is at most \[
 \left(1+\sqrt F+\frac{F^2}{M}\right)N^{o(1)}.
\tag{S.1}\label{three:eq:S.1}
\] Constants depend only on \(C_1,C_2\); logarithms and divisor bounds
are included in \(N^{o(1)}\).

The congruence is \[
 ea b_0\mp cb a_0=tM.
\tag{S.2}\label{three:eq:S.2}
\] For \(t=0\), only the positive sign is possible. The ordinary
quotient lies between \(1/4\) and \(4\), so its reduced coordinates are
\(O(\sqrt F)\). With \(g=(a,a_0)\), \(j=(b,b_0)\), reducedness gives
\((ab_0,ba_0)=gj\). Consequently \((A/g)(B/j)=O(\sqrt F)\). Summing the
resulting \(O(\sqrt F)\) choices over the divisor pairs \(g\mid a_0\),
\(j\mid b_0\) proves the \(t=0\) contribution.

Now suppose \(t\ne0\). Since \(ab_0,ba_0=O(F)\), \[
 |t|M\ll F(c+e).
\] Together with \(ce\le C_2F\), this gives the crucial bound \[
 |t|\min(c,e)\ll F^2/M=:H.
\tag{S.3}\label{three:eq:S.3}
\] It is better to retain this product inequality than to bound each of
\(t\) and \(\min(c,e)\) separately. Reciprocate both original fractions
and \(c/e\) if needed, so that \(e=\min(c,e)\). Thus \(e|t|\ll H\).

For fixed \(e,t\), reduction of \eqref{three:eq:S.2} modulo \(a_0\) gives \[
 ea b_0\equiv tM\pmod{a_0}.
\] Put \(g=(e,a_0)\). Since \((M,a_0)=(b_0,a_0)=1\), solubility requires
\(g\mid t\), and the interval for \(a\) contains \(O(g)\) possible
values.

The total number of triples \((e,t,a)\) is \(H N^{o(1)}\). One direct
verification, retaining both signs of \(t\), is \[
 \sum_{e|t|\ll H}(e,a_0)
 \le
 \sum_{1\le |t|\ll H}\frac{H}{|t|}\tau(a_0)
 \ll H L\,\tau(a_0).
\] Here \(\sum_{e\le E}(e,a_0)\le E\tau(a_0)\), obtained by writing the
gcd as a sum of Euler totients over common divisors. The additional
condition \((e,a_0)\mid t\) may be omitted in this upper bound.

For fixed \(e,t,a\), equation \eqref{three:eq:S.2} makes \(b\) divide the nonzero
integer \((ea b_0-tM)/a_0\), with the appropriate sign. Its magnitude is
polynomial in \(N\). The divisor bound gives \(N^{o(1)}\) choices. If
\(H\) is below a sufficiently small fixed constant, \eqref{three:eq:S.3} permits no
nonzero \(t\); otherwise \(1+H\) absorbs all fixed constants. This
proves \eqref{three:eq:S.1}.

\subsubsection*{2. Cardinalities and fibres of the joint
sets}

The quotients \(M_i,M_j\) share the third prime \(t=N/(ij)\). Fixing a
residue in \(M_i\), the \(M_j\) fractions have a fixed slope modulo
\(t\). A dyadic fraction rectangle of product \(O(F_j)\) contains at
most \[
 O(1+F_j/t)=O(1+i/j)
\] primitive rays of that slope, by the disjoint-triangle determinant
count. Thus \[
 \#\{\rho\in\mathcal D_{ij}:\rho=\rho_0\pmod{M_i}\}
 \ll(1+i/j)L.
\tag{S.4}\label{three:eq:S.4}
\] Choose \(i\ge j\). There are \(O(F_iL)\) signed fractions in \(M_i\).
Therefore \[
 |\mathcal D_{ij}|\ll F_i(1+i/j)L^2
 \ll \frac{N}{ij}L^2=tL^2,
\] and \[
 |\mathcal D|\ll rL^2.
\tag{S.5}\label{three:eq:S.5}
\]

\subsubsection*{3. A three-quotient
near-clique}

Let \(\mathcal A\) be a family of full unit types for which every type
has at most \(E\) partners with ratio outside \(\mathcal D\). Then \[
 |\mathcal A|
 \ll L^4(E+1)+
 \left(\frac{\sqrt N}{p}+\frac{N}{p^3}+1\right)N^{o(1)}.
\tag{S.6}\label{three:eq:S.6}
\]

Fix \(x_0\), remove its exceptions, and partition the other types by the
chosen pair \(\{i,j\}\), two signs, and dyadic fraction boxes in these
two quotients. There are \(O(L^4)\) parts. Within one part, fix \(x_1\)
and remove its exceptions. The pair witnessing \(y/x_1\in\mathcal D\)
shares at least one of \(i,j\) with the initial pair. In the shared
quotient the two initial fractions are in one box and have the same
sign. Apply \eqref{three:eq:S.1}, then \eqref{three:eq:S.4} to bound the full lifts in the initial
pair.

For shared kernel \(i\), this gives \[
 \left(1+\sqrt{F_i}+H_i\right)(1+i/j)N^{o(1)}
 \ll \left(1+\frac{\sqrt N}{p}+\frac{N}{p^3}\right)N^{o(1)}.
\] Indeed \(\sqrt{F_i}=X/i\), \(H_i=N/i^3\), and multiplication by
\(i/j\) yields \(X/j\) and \(N/(i^2j)\), respectively, both bounded by
the displayed quantities. Sum over the parts to obtain \eqref{three:eq:S.6}.

The improvement from a quadratic to a linear \(H_i\) term comes entirely
from retaining \(|t|\min(c,e)\ll H_i\) in \eqref{three:eq:S.3}.

\renewcommand{\thesubsection}{\thesection.T}
\subsection{Stock concentration at fixed subquartic
distance}\label{three:T}
Fix \(\eta>0\). Let \(p<q<r\) be distinct primes, with \[
 N=pqr\le p^{4-\eta},\qquad X=\sqrt N,\qquad L=\log(2N).
\tag{T.1}\label{three:eq:T.1}
\] If this range is nonempty for arbitrarily large \(p\), we may assume
\(0<\eta<1\). Suppose a free sequence of length \(N\) exists.

\textbf{Theorem.} For every fixed \(\nu>0\), all but \(o_{\eta,\nu}(N)\)
positions are units whose original physical stocks lie in \[
 Xp^{-\nu}\le c_x\le Xp^\nu.
\tag{T.2}\label{three:eq:T.2}
\] All deletions remove whole physical types. Each loss has a fixed
power saving apart from logarithms.

This is a stock-concentration theorem, not by itself the full equality
theorem. Its exponent range reaches every \(qr\le p^{3-\eta}\); the
range with no fixed power distance from \(p^3\) is explicitly outside
this result.

\subsubsection*{1. Class inputs in all three
quotients}

For each \(\ell\in\{p,q,r\}\), put \(M_\ell=N/\ell\). Then \[
 \frac{M_\ell}{\ell}\ge p^\eta,\qquad
 \frac{p^2}{\ell}\ge p^\eta.
\tag{T.3}\label{three:eq:T.3}
\] Indeed \(r\le N/(pq)\le p^{2-\eta}\), and \(pq/r\ge p^\eta\); the
smaller kernels have larger values of both expressions. Also \[
 M_\ell<\ell(\ell^2-\ell+1)
\tag{T.4}\label{three:eq:T.4}
\] for large \(p\), since \(N\le\ell^4p^{-\eta}\).

For every quotient \(M_\ell\), the full class-dispersion proof in Part O
gives \[
 \max_{a\bmod M_\ell}\operatorname{mass}(a)
 \ll_\eta Np^{-\beta},\qquad \beta=\eta/1000,
\tag{T.5}\label{three:eq:T.5}
\] after increasing the lower threshold for \(p\). The exact changes and
all their quantitative checks are as follows.

Choose \(D_0=\lfloor p^{\eta/200}\rfloor\), \(\tau=D_0^{-6}\). The
general multiplicity cap is \(11N/p\). A class of mass \(\tau N\) has at
least \(\tau p/22\) lifts of stock at least \(\ell-1\), since
\(\ell^2=o(\tau N)\) by \eqref{three:eq:T.3}. A fixed large stock \(M_\ell\) has at
most \(2\ell/p\) illegal inverse digits among its alternative lifts. The
frequent lifts exceed this number because
\(\tau p^2/\ell\ge p^\eta D_0^{-6}\to\infty\). Thus the
orientation-preserving argument of its Section 3 caps every such class
stock below \(M_\ell\).

The prescribed-quotient pair proof is legal for all three kernels. Every
product below \(2N\) excludes a two-prime gcd, because
\((pq)^2/N=pq/r\ge p^\eta>2\). The fixed-class exception count is \[
 O\left(1+\frac{N^2}{M_\ell UV}+
              (1+\ell/p)L\right).
\tag{T.6}\label{three:eq:T.6}
\] The two foreign-prime determinant contributions are each at most
\(O((1+\ell/p)L)\). At rich stock \(H=\tau M_\ell/2\), division by the
number \(\asymp\tau\ell\) of rich lifts makes the first term at most
\(O(D_0^{18}p^{-\eta})\) and the foreign term \(O(D_0^6L/p)\), both
negligible.

In the density-gap proof, all ordinary types mean those not divisible by
\(\ell\), including nonunits of the quotient. Remove multiples of the
other two primes when choosing a multiplier in an interval of length
\(\ell\); they exclude only \(O(\ell/p)=o(\ell)\) choices. For the small
multiplier used in an invisible row, the first
\(K_0+2\lfloor\ell/p\rfloor+5=o(\ell)\) integers suffice. The dense-bin
tail estimates need only \(M_\ell/\ell\gg L^8\), which follows from
\eqref{three:eq:T.3}. By \eqref{three:eq:T.4}, invisible stocks already have capacity at most
\(\ell(\ell-1)\); there is no exact-endpoint deletion. The row count and
the proper-subgroup caps give \(N-1\), just as in that proof.

The growing-class alignment uses coordinates \(B_0=2D_0^6\), weights
\(R_0=5D_0B_0^2\), and a stock threshold \(C_0=O(D_0R_0^2)\). All
coordinates are below \(p\). The estimates \(D_0^{18}\ll p^\eta\),
\(D_0^{13}\ll p^\eta\), \(D_0^{28}\ll M_\ell\), and
\(\tau M_\ell\gg\ell\) verify every pair, padding, target, and stock
margin. Rich alternatives outnumber the at most \(2\ell/p\) bad inverse
digits.

In the single-class step put \(B=D_0^{1/3}/L^2\), and clip at
\(J=\ell B^3\). The lost mass is negligible because
\(J^2/N=B^6\ell/M_\ell\le B^6p^{-\eta}\). The rich-lift and fixed-class
arguments give the same small-denominator assignments and the same
\(O(BM_\ell L)\) invisible loss.

For a good row, use \(1\le v\le\ell/(3k)\), rather than \(\ell/(2k)\),
and exclude multiples of both other primes. An allowed progression minus
these two subprogressions, plus their intersection, still has size
\(\gg\ell/(ke)\). Completing its four progressions gives the same
\(O(\sqrt\ell L)\) character bound, because every progression step is
nonzero modulo the prime \(\ell\). Bad rows therefore cost
\(O(B^7M_\ell L^9)=o(N)\), as before.

In the final completion choose among \(u_0,u_0+v,u_0+2v\), where
\(u_0k\equiv\ell\pmod v\). Each of the two other primes forbids at most
one choice because \(v\) is a full unit. The chosen \(u\) is a full
unit, \(uk\le3vk<\ell\), and \(z=(\ell-uk)/v>0\). The strict inequality
follows since the prime \(\ell>3\) cannot equal \(3vk\). The original
physical identity \[
 u(kM_\ell-va)+v(ua+zM_\ell)=N
\] then applies. Its positive heights and stock demands are valid
because \(a=O(B)\ll M_\ell/\ell\) and the rich stock
\(M_\ell/(3B)\gg\ell\). These changes exhaust the dependence on the
order of the kernel prime. The proved bound
\(NL^2D_0^{-1/3}=Np^{-\eta/600+o(1)}\) implies \eqref{three:eq:T.5}.

\subsubsection*{2. Full positive exceptions}

For a stock band \(Y\le c_x<2Y\), \(Y\ge Xp^\nu\), let \(R=N/Y\). At
each type the number of full positive ratios with reduced unit
coordinates below \(N/Y\) is \[
 E(Y)\ll N^{o(1)}
 \left(1+\left(\frac{N/p}{Y}\right)^2+
                  \frac{(N/Y)^3}{N}+(N/Y)^{3/4}\right).
\tag{T.7}\label{three:eq:T.7}
\] This is the full-positive denominator-grouping lemma in Section~\ref{sem:proof}, Part A, Section 3, whose proof only uses the least prime and
\(N\le2p^4\). Its original physical interval and exterior reference are
disjoint; no frequent-family hypothesis is needed.

Dividing by \(R\) gives \[
 \frac{E(Y)}R\ll N^{o(1)}
 \left(\frac YN+\frac{N/p}{pY}+\frac N{Y^2}
                          +(Y/N)^{1/4}\right)=p^{-c_1+o(1)}
\tag{T.8}\label{three:eq:T.8}
\] for some \(c_1>0\) depending on \(\nu\). Here \(Y\le11N/p\),
\(Y\ge Xp^\nu\), and \(X\le p^2\).

If a prescribed-kernel test uses a smaller virtual stock, its full
positive coordinates still shrink to these actual \(N/Y\) bounds by the
integer completion test: a coordinate at least \(N/Y\) would give a
witness with the actual stocks.

\subsubsection*{3. Positive colours and a same-colour box
bound}

Apply the three prescribed-kernel pair tests using \[
 T_\ell=\min(Y,\lfloor M_\ell/4\rfloor).
\] They satisfy \(T_\ell^2>N\) by a fixed power margin, using \eqref{three:eq:T.3}.
Each pair of distinct band types is therefore full positive, positive in
some quotient \(M_\ell\), or belongs to the union \(\mathcal D\) of
paired foreign quotients defined in Part S. If no positive alternative
occurs, all three tests are foreign, and at least two foreign quotients
are different.

Write \(B_\ell=M_\ell/Y\), and fix \[
 0<\kappa<\beta/10.
\] If \(B_\ell\le p^\kappa\), the positive alternatives occupy
\(O(p^{2\kappa})\) classes, even with the virtual cap. By \eqref{three:eq:T.5}, their
number at each type is at most \[
 O(Rp^{2\kappa-\beta}).
\tag{T.9}\label{three:eq:T.9}
\] Thus this entire colour has small degree.

For \(B_\ell>p^\kappa\), virtual clipping is unnecessary and the
positive fractions have both coordinates below \(B_\ell<p\). Their cubes
are below the modulus: \[
 B_\ell^3/M_\ell\le (X/\ell^2)p^{-3\nu}=o(1).
\tag{T.10}\label{three:eq:T.10}
\] At a type \(x\), partition its positive neighbours into \(O(L^2)\)
dyadic coordinate boxes.

Fix a second type \(y\) in one such box. Among its other members \(z\),
consider those joined positively to \(y\) in this same quotient. If
\(a_0/d_0\), \(a/d\) are the initial fractions relative to \(x\), the
short fraction for \(z/y\) equals their ordinary rational quotient by
\eqref{three:eq:T.10}. Partition by \(g=(a,a_0)\), \(j=(d,d_0)\). Ordinary cancellation
gives \[
 (A/g)(D/j)\le4B_\ell
\] for the box dimensions. After a full-unit change of reference, the
surviving types lie in a positive product box of area \(O(B_\ell)\),
with denominator bound \(O(B_\ell)\). The full product-box proof in Part
R therefore bounds them by \[
 K_\ell\ll N^{o(1)}
 \left((1+\ell/p)B_\ell+\ell\sqrt{B_\ell}\right)
 =R\,p^{-c_2+o(1)}
\tag{T.11}\label{three:eq:T.11}
\] for a positive \(c_2\) depending on \(\kappa\). Divisor parts are
absorbed by \(N^{o(1)}\). This is a bound on same-colour degree inside
an initial coordinate box, uniform in its second type. It is not a
bound for an arbitrary second type in the whole positive
neighbourhood.

\subsubsection*{4. A finite mixed-colour
lemma}

The following abstract induction avoids assuming a single positive
colour. Suppose a vertex family has \(m\) positive colours, where \(m\)
is fixed, and one distinguished relation \(\mathcal D\). At every
vertex:

\begin{itemize}
\tightlist
\item
  full exceptional edges have degree at most \(E\);
\item
  for each positive colour, its neighbourhood is covered by at most
  \(L_0\) boxes;
\item
  inside any such box, same-colour degree at every vertex is at most
  \(K\).
\end{itemize}

Assume every subfamily with at most \(T\) non-\(\mathcal D\) neighbours
at each vertex has size at most \(C_0(T+S)\). Then the whole family has
size \[
 O_m\bigl((C_0L_0)^{O(m)}(E+K+S)\bigr).
\tag{T.12}\label{three:eq:T.12}
\] The same bound holds when some colours have global degree at most
\(K\).

Here is a direct induction. More generally suppose a current subfamily
has \(j\) colours with maximum degree at most \(K'\), leaving \(m-j\)
uncontrolled colours. If no uncontrolled colour remains, the near-clique
hypothesis gives size at most \(C_0(E+jK'+S)\). Otherwise fix an
uncontrolled colour and any one box of one of its neighbourhoods. That
colour now has maximum degree at most \(K\) inside the box, while all
\(j\) existing degree bounds persist under restriction. Apply the
induction with \(j+1\) controlled colours to this box. Sum over at most
\(L_0\) boxes to bound the whole selected-colour neighbourhood. This
supplies a global degree bound for that colour in the current subfamily.
Repeating for the finitely many uncontrolled colours, then applying the
near-clique bound, proves \eqref{three:eq:T.12}. Keeping a single dominating degree
bound throughout incurs only a fixed power of \(C_0L_0\).

In the present application \(m=3\), \(L_0=O(L^2)\), and \(C_0=O(L^4)\).
Thus all losses in \eqref{three:eq:T.12} are logarithmic; they do not turn a fixed
power saving into a non-saving bound.

\subsubsection*{5. Joint foreign relations and completion of each
band}

The improved same-box determinant estimate in Part S gives the
near-clique bound \[
 |\mathcal A|\ll L^4(T+1)+
       \left(\frac Xp+\frac{N}{p^3}+1\right)N^{o(1)}.
\tag{T.13}\label{three:eq:T.13}
\] Under \eqref{three:eq:T.1}, the residual term has a fixed power saving relative to
\(R=N/Y\): \[
 \frac{Y}{N}\left(\frac Xp+\frac{N}{p^3}+1\right)
 \le 11\left(\frac X{p^2}+\frac N{p^4}+\frac1p\right)
 \ll p^{-\eta/2}.
\tag{T.14}\label{three:eq:T.14}
\] Apply the mixed-colour lemma with \eqref{three:eq:T.8}, \eqref{three:eq:T.9}, \eqref{three:eq:T.11}, and \eqref{three:eq:T.13}.
Every band contains at most \[
 R\,p^{-c_{\eta,\nu}+o(1)}
\] types. Multiplication by \(2Y\) and summation over \(O(L)\) bands
shows that stocks above \(Xp^\nu\) carry \(o(N)\) mass.

Finally the general clipped-copy estimate at
\(J=\lfloor Xp^{-\nu}\rfloor\) gives mass
\(O(Np^{-2\nu/3}L^{5/2})=o(N)\) below that threshold. Proper-subgroup
equalities bound nonunits by \(O(N/p)\). This proves \eqref{three:eq:T.2}.

\renewcommand{\thesubsection}{\thesection.U}
\subsection{Canonical pairs and the Euclidean
corner}\label{three:U}
This part proves the stock-sensitive pair classification used for the
first deletion in Part V.

Let \[
p<q<r,\qquad qr<p^3+p,\qquad N=pqr.
\] For sufficiently large p one has \(r<p^{2} <pq\), hence \((pq)\)\(^{2} >N\).
Write \(X=\sqrt{N}\).

\subsubsection*{1. The stock-sensitive pair
statement}

Suppose two distinct unit types x,y both have at least Y copies, where Y
is a positive integer and \[
2X<Y<N/4,\qquad R=N/Y.
\tag{U.C1}\label{three:eq:U.C1}
\] Put \(\rho =y/x\) modulo N. In a free sequence, at least one of the
following holds.

\begin{enumerate}
\def\labelenumi{\arabic{enumi}.}
\tightlist
\item
  A full positive primitive unit fraction for \ensuremath{\rho} has both coordinates
  below R.
\item
  For \(s=p\) or q, a positive primitive unit fraction modulo N/s has
  both coordinates at most 3R/s.
\item
  A signed primitive unit fraction modulo N/r has coordinate product
  below \(3N/r^{2} \).
\item
  The full ratio belongs to a set H(Y), depending only on N,Y, with \[
  |H(Y)|\ll
  \left(1+\frac{R^2}{pq}+\frac Rp\right)N^{o(1)}.
  \tag{U.C2}\label{three:eq:U.C2}
  \]
\end{enumerate}

The \(o(1)\) only absorbs divisor bounds. The proof does not replace a
genuine two-type condition by an arbitrary simultaneous-exception set.
It retains the positive integer vectors produced by the actual
completion.

In the proof, an integer vector \((K,L)\) is a full relation if K\ensuremath{\rho}\ensuremath{\equiv}L
modulo N. A positive full relation which is a full unit vector, and
whose positive integer heights admit \(\alpha K+\beta L=N\) with \(1\le \alpha ,\beta \le Y\), is an
actual two-type index-one witness. This observation checks the
representatives automatically: positive heights appearing in such an
identity are less than N.

\subsubsection*{2. Produce one positive nonunit vector with small second
coordinate}

Take the least circular gap among 0,\ensuremath{\rho},\ldots,Y\ensuremath{\rho}: \[
d\rho=\pm v\pmod N,\qquad
1\le d\le Y,\quad0<v\le N/(Y+1)<R,\quad dv<N.
\tag{U.C3}\label{three:eq:U.C3}
\] Ordinary reductions are made when needed.

If both coordinates are units and the sign is positive, the standard
two-type integer completion either gives a witness or shrinks both
coordinates below R. Its stocks fit because \(d\le Y\) and \(v<R<Y\). This
is alternative 1.

Suppose the sign is positive and the coordinates are nonunits. Their gcd
with N contains only one prime, because \((pq)\)\(^{2} >N\) and \(dv<N\). If
that prime is r, divide and reduce to get alternative 3. Otherwise
divide by s\ensuremath{\in}\{p,q\}, reduce over the quotient N/s, and multiply back by
s. We obtain a positive full relation \[
P=(K,L)=s(a,b),\qquad
(K,L)=s,\quad KL<N,\quad K\le Y,\quad L<R.
\tag{U.C4}\label{three:eq:U.C4}
\] The divided coordinates are units for N/s. Multiplication by s after
ordinary reduction is legitimate because the reduced common factors are
units modulo N/s.

For a negative full unit relation, take its canonical positive
completion \[
vk+dl=N,\qquad1\le k\le d,\quad l>0.
\] If k is a unit, it is a witness. If \(l>3v\), the first four positive
completions \((k+jd,l- jv)\), \(0\le j\le 3\), contain a full unit: each of the
three prime divisors excludes at most one first coordinate. Thus
freeness forces \(l\le 3v\). Since \(kl\le dl<N\), a nonunit completion has
exactly one prime in its gcd; its ordinary gcd divides N by the
displayed identity. If the prime is r, alternative 3 follows. Otherwise
\((k,l)\) is a vector \eqref{three:eq:U.C4} with \[
L\le3R.
\tag{U.C5}\label{three:eq:U.C5}
\]

Finally suppose the initial negative relation is divisible by \(s=p\) or
q. Divide and reduce it to \[
b\rho=-a+t(N/s),\quad (a,b)=1,\quad
sa\le v,\quad sb\le d,\quad ab<N/s^2.
\] If s divides t, it is a full unit negative relation. Four positive
completions give a witness, since \(4ab<N\) and a,b fit the stocks.

Otherwise choose the inverse k of t modulo sb, with \(1\le k<sb\), and put
\[
l=((N/s)-ak)/b>0.
\] Then \(k\rho =l\) modulo N and \[
(sa)k+(sb)l=N.
\] The first coordinate is prime to s. If \(l>2sa\), among the first
three positive shifts \((k+j sb,l- j sa)\), \(0\le j\le 2\), one is a full
unit: all are prime to s, and each of the other two primes excludes at
most one. This gives a witness. Hence \(l\le 2sa\le 2R\). Also \(kl<N\) and
\(k\le Y\). A nonunit completion is therefore either alternative 3 or a
vector \eqref{three:eq:U.C4}--\eqref{three:eq:U.C5}.

If the initial negative gcd is r, charge alternative 3 directly. These
cases exhaust \eqref{three:eq:U.C3}.

We have therefore obtained, outside alternatives 1 and 3, a positive
full relation \[
P=(K,L)=s(a,b),\quad s\in\{p,q\},\quad
(K,L)=s,\quad KL<N,\quad K\le Y,\quad L\le3R.
\tag{U.C6}\label{three:eq:U.C6}
\] If \(K<R\), its divided fraction is alternative 2. We may assume
\(K\ge R\) for the rest of the proof.

\subsubsection*{3. One inverse step and its positive
neighbour}

Write \[
a\rho=b+t(N/s).
\] If s divides t, a,b are full units. They are within the available
stocks: \(a\le Y/s\) and \(b\le 3R/s<Y\). The ordinary positive test gives
alternative 1 or a witness.

Otherwise choose \[
1\le k<K=sa,\qquad tk\equiv-1\pmod K,
\qquad z=\frac{N-Lk}{K}=\frac{(N/s)-bk}{a}.
\tag{U.C7}\label{three:eq:U.C7}
\] The choice is possible because \((t,K)\)\(=1\). We have \[
0<z\le N/K\le Y,\qquad k< K\le Y,\qquad
k\rho=-z\pmod N,\qquad Kz+Lk=N.
\] In particular \(kz<N\), and k is prime to s.

If this negative vector is divisible by r, it gives alternative 3. If it
is divisible by the other small prime \(t_{0} \), consider \[
Q=P-(k,-z)=(K-k,L+z).
\tag{U.C8}\label{three:eq:U.C8}
\] It is positive, unit modulo both p and q, and \[
zQ_x+kQ_y=N.
\tag{U.C9}\label{three:eq:U.C9}
\] Its product is below 2N, since \[
(K-k)(L+z)<KL+Kz<N+N.
\] Thus Q is either a full-unit witness or is divisible by r, giving
alternative 3. A two-prime gcd containing r is impossible because
\((pr)\)\(^{2} >3N\) for large p.

It remains to consider the case where k,z are both full units. The same
positive neighbour Q in \eqref{three:eq:U.C8} again satisfies \eqref{three:eq:U.C9}, has product below
2N, and is prime to s. It is either a witness, alternative 3, or \[
Q=t_0(u,w),\qquad t_0\in\{p,q\}\smallsetminus\{s\}.
\tag{U.C10}\label{three:eq:U.C10}
\] The ordinary gcd of Q divides N by \eqref{three:eq:U.C9}; thus it is exactly \(t_{0} \)
in the last case. The two positive neighbours satisfy \[
Q_x<K,\quad Q_y>L,\quad
KQ_y-LQ_x=N,
\quad aw-bu=r.
\tag{U.C11}\label{three:eq:U.C11}
\]

This step explicitly handles the otherwise omitted possibility that the
inverse k is itself divisible by the other small prime. It does not
assume that an inverse prime to s is already a full unit.

\subsubsection*{4. Small cross-coordinate
case}

If \(Q_x<R\), then \[
1\le b\le3R/s,\qquad1\le u<R/t_0,
\qquad aw=r+bu.
\tag{U.C12}\label{three:eq:U.C12}
\] There are \(O(1+R^{2} /(pq))\) pairs \((b,u)\). For each, the divisor
bound gives \(N^{o(1)}\) possible positive factors \((a,w)\) of r+bu.

The two quotient fractions b/a modulo N/s and w/u modulo \(N/t_{0} \)
determine at most one full ratio, since their quotient moduli have lcm
N. Thus this case contributes \[
O((1+R^2/(pq))N^{o(1)})
\] ratios to H(Y).

\subsubsection*{5. The Euclidean corner forces a constant-length divisor
interval}

Suppose \(Q_x\ge R\). Put \[
n=\lceil K/Q_x\rceil\ge2,\qquad
Z=nQ-P=(\zeta,\xi).
\tag{U.C13}\label{three:eq:U.C13}
\] Then \(0\le \zeta <Q_x\) and \(\xi >Q_y\). The first coordinate cannot be zero:
Z is a full relation, so \(\zeta =0\) would imply \(N\mid\xi\), while \[
Q_x\xi-Q_y\zeta=N
\] would force \(Q_x=1\), contradicting \(Q_x\ge R>4\). Hence \(\zeta >0\).

If Z is a full unit vector, its explicit witness is \[
(\xi-Q_y)\zeta+(Q_x-\zeta)\xi=N.
\tag{U.C14}\label{three:eq:U.C14}
\] Both coefficients are positive. The second is below \(Q_x\le Y\), and
the first is \[
\frac{N-(Q_x-\zeta)Q_y}{Q_x}<N/Q_x\le Y.
\] Thus all stocks fit.

Also \[
\zeta\xi
=\frac{\zeta}{Q_x}N+\frac{\zeta^2}{Q_x}Q_y
<N+Q_xQ_y<3N.
\tag{U.C15}\label{three:eq:U.C15}
\] The vector is prime to \(t_{0} \), because Z\ensuremath{\equiv}\ensuremath{-}P modulo \(t_{0} \). A nonunit
Z is consequently divisible by s or r. If r divides it, \eqref{three:eq:U.C15} gives
alternative 3. The possibility of two remaining prime factors is
excluded by \((pr)\)\(^{2} >3N\).

In the final case s divides Z. Since Q is a unit modulo s, this forces
\(s\mid n\). Write \(n=sh\), \(h\ge1\), and \(\zeta=sc\). Then \[
a=h t_0u-c,\qquad
0<c<(t_0/s)u,\qquad b<(t_0/s)w.
\] The last inequality is simply \(L<Q_y\) from \eqref{three:eq:U.C11}. Using
\(aw- bu=r\), we get \[
0<h t_0uw-r=cw+bu<2(t_0/s)uw.
\] Consequently the integer \[
A=huw
\] lies in the fixed interval \[
\frac r{t_0}<A<
\frac r{t_0(1-2/s)}
<\frac r{t_0}+4.
\tag{U.C16}\label{three:eq:U.C16}
\] The final inequality uses \(r<st_{0} =pq\) and sufficiently large p.

There are at most four possible integers A. Each has \(N^{o(1)}\)
ordered positive factor triples \((h,u,w)\). For each such triple, b has
at most 3R/s choices, and \[
a=(r+bu)/w
\] is determined. The two quotient fractions again fix the full ratio.
This case therefore contributes \(O((1+R/p)N^{o(1)})\) ratios. Together
with Section 4 it proves \eqref{three:eq:U.C2}.

No long Euclidean iteration is needed: one inverse step and one corner
suffice.

\renewcommand{\thesubsection}{\thesection.V}
\subsection{The uniform first stock
deletion}\label{three:V}
The pair estimate in Sections 1--5 of Part U gives an initial deletion bound outside the fixed subquartic range. We apply it to a nearly complete graph in a single quotient.

Let \(N=pqr\), \(p<q<r\), \(qr<p^3+p\). Let \(S\) be a free sequence of
length \(N\). Let \(\beta>0\) be a common exponent for the proved least-
and middle-quotient class bounds. Fix \[
 0<\delta<\min(\beta/10,1/20),\qquad
 Y_0=\lfloor(N/p)p^{-\delta}\rfloor,
 \quad R_0=N/Y_0=p^{1+\delta+o(1)}.
\]

\textbf{Proposition.} If \(Y_0\ge pq\), all original positions on unit
types of stock at least \(Y_0\) have mass \(o(N)\), with a fixed power
saving. No condition comparing \(q/r\) is required.

\subsubsection*{1. Every non-largest-foreign alternative has small
degree}

The canonical pair lemma applies at the common virtual stock \(Y_0\).
Indeed \(Y_0/\sqrt N\ge p^{1/2-\delta+o(1)}\), and \(Y_0<N/4\).

At every type, full positive alternatives have degree \[
 E_1\ll N^{o(1)}
 \left(1+p^{2\delta}+R_0^3/N+R_0^{3/4}\right)=o(p),
\] uniformly for all \(N\ge p^3\), since \(R_0^3/N\le p^{3\delta+o(1)}\).

The small positive alternatives in quotients \(N/p,N/q\) occupy
\(O(p^{2\delta})\) classes each. Their original mass bounds give degree
\[
 E_2\ll p^{1+3\delta-\beta+o(1)}=o(p).
\] The canonical hard set has size \[
 E_3\ll(1+R_0^2/(pq)+R_0/p)N^{o(1)}
 \ll p^{2\delta+o(1)}=o(p).
\] Put \(E=E_1+E_2+E_3\). Every type has at most \(E\) partners not
satisfying the remaining signed foreign relation modulo \(pq\), whose
coordinate product is at most \[
 3F,\qquad F=N/r^2=pq/r<p.
\]

\subsubsection*{2. A single-quotient near-clique
bound}

Normalize at one type, remove its at most \(E\) exceptions, and
partition its foreign fractions by sign and dyadic coordinate boxes.
There are \(O(\log^2N)\) boxes.

In one box fix a second type and remove its at most \(E\) exceptions.
The same-box determinant lemma of Part S, Section 1, applies with
modulus \(M=pq\) and both product scales \(O(F)\). It leaves at most \[
 (1+\sqrt F+F^2/M)N^{o(1)}
 \ll\sqrt p\,N^{o(1)}
\] distinct \(pq\)-fractions, since \(F<p\) and \(M\ge p^2\). Every
physical type has original stock at least \(Y_0\ge pq\), so the
high-fibre theorem gives at most ten full types per such fraction.

Consequently the entire high-stock family has at most \[
 O(\log^2N)(E+1)+\sqrt p\,N^{o(1)}=o(p)
\] types. The general stock cap \(11N/p\) then gives \(o(N)\) original
positions, proving the proposition.

\subsubsection*{3. Multiplicity bounds in the two ranges}

If \(N\le p^{7/2}\), the subquartic multiplicity theorem applies
with \(\eta=1/2\).

If \(N>p^{7/2}\), then \[
 r>\sqrt{qr}=\sqrt{N/p}>p^{5/4},
 \qquad
 \frac{Y_0}{pq}=(1+o(1))\frac rp\,p^{-\delta}
 >p^{1/4-\delta+o(1)}.
\] Thus \(Y_0\ge pq\) and the proposition gives the initial deletion.
The established post-deletion product-box and mixed-colour argument,
with the largest-kernel class bound in Part W, Section 2,
then gives square-root stock concentration for every fixed exponent
\(\nu>0\).

The same-box estimate for two fixed types treats the foreign colour corresponding to the largest prime.

\renewcommand{\thesubsection}{\thesection.W}
\subsection{The full distinct-prime stock
theorem}\label{three:W}
Let \[
p<q<r,\qquad qr<p^3+p,\qquad N=pqr,\qquad X=\sqrt N,\qquad L=\log(2N),
\] where p,q,r are sufficiently large primes. A free sequence has no
nonempty selection whose least positive heights, after one common unit
multiplier, sum to N.

\subsubsection*{Theorem}

For every fixed \(\nu >0\) there is \(c_\nu >0\) such that a free sequence S
of length N satisfies \[
\sum_{\substack{x\ {\rm unit}\\m_x\ge Xp^\nu}}m_x
=O_\nu(Np^{-c_\nu+o(1)}).
\tag{W.S1}\label{three:eq:W.S1}
\] Moreover, \[
\sum_{\substack{x\ {\rm unit}\\m_x<Xp^{-\nu}}}m_x
\ll Np^{-2\nu/3}L^{5/2}.
\tag{W.S2}\label{three:eq:W.S2}
\] Every deletion in this proof removes entire original physical types,
so the stocks of the surviving types remain their original stocks.

Consequently S has a family \(A_{0} \) of distinct unit types with mass
N\ensuremath{-}o(N), original stocks at least \[
J_0=\lfloor X/L^4\rfloor,
\] upper stocks \(Xp^{o(1)}\), and \[
|A_0|=Xp^{o(1)}
\] with both upper and lower subpower bounds. These are the multiplicity bounds used in Part Y.

\subsubsection*{1. Uniform arithmetic and class
inputs}

Since \(q\ge p+2\) and \(qr<p^{3} +p\), \[
r<p^2<pq,\qquad p^3<N<p^4+p^2,\qquad r<X.
\tag{W.S3}\label{three:eq:W.S3}
\] Every proper two-prime divisor is subcritical for the semiprime theorem. Hence all nonunit positions number \(O(N/p)\). The
general complete-interval cap and prime-height clipped-copy bound give
\[
\max_{x\ {\rm unit}}m_x<11N/p,
\tag{W.S4}\label{three:eq:W.S4}
\] \[
\sum_{x\ {\rm unit}}\min(m_x,J)
\ll(NJ)^{2/3}L^{5/2},\qquad1\le J\le X.
\tag{W.S5}\label{three:eq:W.S5}
\]

For a prime kernel \(\ell \) write \(M_\ell =N/\ell \). The least- and
middle-kernel class theorems give, uniformly throughout the present
range, \[
\max_C\operatorname{mass}(C\bmod M_\ell)
\ll Np^{-\beta_0},\qquad \ell=p,q,\qquad\beta_0=1/1000.
\tag{W.S6}\label{three:eq:W.S6}
\] This follows from Sections~\ref{three:N} and~\ref{three:O}, including the exceptional endpoint treated in Section~\ref{three:M}. 

All three actual-stock prescribed-quotient pair tests are proved in Part
P. They have no half-quotient upper restriction. A pair of types with
stocks at least Y and \(Y^{2} >N\) is full positive, positive in a
prescribed quotient with both coordinates below \(M_\ell /Y\), or signed
foreign with product below \(2N/s^{2} \). For the largest kernel, the second shift \eqref{three:eq:P.6} produces a unit when the first shift is divisible by two primes.

\subsubsection*{2. An adaptive largest-kernel class
bound}

Fix a sufficiently small \(\nu >0\). If \(M_r<Xp^\nu \), the positive
r-quotient colour is empty in every band \(Y\ge Xp^\nu \), because its
positive coordinates would be below \(M_r/Y<1\). If \(M_r\ge Xp^\nu \), then
\[
\frac{M_r}{r}=\left(\frac{M_r}{X}\right)^2\ge p^{2\nu},
\qquad
r=\frac{X^2}{M_r}\le Xp^{-\nu}\le(1+o(1))p^{2-\nu}.
\tag{W.S7}\label{three:eq:W.S7}
\] In particular \(p^{2} /r\ge \)\((1- o(1))\)\(p^\nu \). These inequalities are
global; no assumption that q is close to p is needed.

Apply the explicit all-kernel transfer in Section 1 of Part T to the
single kernel r, with \[
\sigma=\min(\nu/2,1/100),\qquad
D_0=\lfloor p^{\sigma/200}\rfloor,\qquad \tau_0=D_0^{-6}.
\] The transfer's scale assumptions are exactly the two margins in
\eqref{three:eq:W.S7}, together with its automatic density capacity inequality. We
record all of them here.

A class of mass \(\tau _{0} N\) has at least \(\tau _{0} p/22\) lifts of stock at least
r\ensuremath{-}1, because the smaller stocks contribute at most \(r^{2} =o(\tau _{0} N)\). At
most 2r/p alternative inverse digits are nonunits. The rich lifts
outnumber them since \[
\tau_0p^2/r\ge p^{\nu-6\sigma/200+o(1)}\longrightarrow\infty.
\] The two-lift certificate thus caps every stock in such a class below
\(M_r\), and supplies \(\gg \tau _{0} r\) lifts at stock \(H=\tau _{0} M_r/2\).

At these rich stocks the full fixed-class exceptions, divided by the
number of rich lifts, are at most \[
O(D_0^{18}r/M_r)=O(D_0^{18}p^{-2\nu})=o(1).
\] The foreign fixed-class contribution gives \[
O(D_0^6L/p)=o(1).
\] Also \(H^{2} >N\) by a fixed power margin.

The dense-bin row proof has \(M_r/r\ge p^{2\nu }\). Its exact invisible-stock
capacity is automatic: \[
M_r<r(r^2-r+1).
\tag{W.S8}\label{three:eq:W.S8}
\] Indeed \(N<p^{4} +p^{2} <r^{4} - r^{3} +r^{2} \) for large p, since \(r\ge p+2\). Thus this
kernel has no exceptional all-rich endpoint.

The growing-class parameters \(B_{0} =2D_{0} ^{6} \), \(R_{0} =5D_{0} B_{0} ^{2} \) and cutoff
\(C_{0} =O(D_{0} R_{0} ^{2} )\) satisfy all the stated margins: \[
D_0^{18}\ll p^\sigma,\quad
rR_0/M_r\ll D_0^{13}p^{-2\nu}=o(1),\quad
D_0^{28}\ll M_r.
\] All short coordinates and dense-bin divisors are below p and hence
full units. Rich alternatives exceed the \(O(r/p)\) illegal inverse
digits.

In the single-class step put \(B=D_{0} ^{1/3}/L^{2} \) and clip at \(J_r=rB^{3} \).
Its clipped-copy loss is negligible by \[
J_r^2/N=B^6r/M_r\le B^6p^{-2\nu}=o(1).
\] The good-row character proof is over the prime field of size r. Use
\(v\le r/\)\((3k)\), excluding multiples of p and q. Inclusion-exclusion of
those two progressions preserves both the required progression size and
the completed \(O(\sqrt{r}L)\) character bound. Among \(u_{0} ,u_{0} +v,u_{0} +2v\),
one multiplier avoids both other primes; it satisfies \(uk<r\) and
\(ua<M_r\) because \(rB=o(M_r)\). Thus the original physical witness and
all stock budgets remain valid. Bad rows cost \(O(B^{7} M_rL^{9} )\)\(=o(N)\),
and the selected small classes number \(O(B^{3} L^{3} )\)\(=o(D_{0} )\).

The transferred class bound is therefore \[
\max_C\operatorname{mass}(C\bmod M_r)
\ll_\nu N L^2D_0^{-1/3}
\ll_\nu Np^{-\beta_\nu},
\qquad \beta_\nu=\sigma/1000,
\tag{W.S9}\label{three:eq:W.S9}
\] whenever this positive colour can occur. This proves the required
adaptive input rather than assuming a uniform largest-class theorem at
\(M_r/r\approx 1\).

\subsubsection*{3. A uniform first deletion below
N/p}

Fix \[
0<\delta<\min(\beta_0/20,1/100).
\tag{W.S10}\label{three:eq:W.S10}
\] There is a fixed \(c_{\rm init}>0\) such that \[
\sum_{m_x\ge (N/p)p^{-\delta}}m_x
=O(Np^{-c_{\rm init}+o(1)}).
\tag{W.S11}\label{three:eq:W.S11}
\]

We distinguish the two ranges in Part V.

If \(N\le p^{7/2}\), apply the independent stock theorem in Part T with its
subquartic margin 1/2 and stock exponent 1/10. Since \[
\frac{(N/p)p^{-\delta}}X
=\frac Xp p^{-\delta}\ge p^{1/2-\delta},
\] every type counted in \eqref{three:eq:W.S11} is among those it deletes, with a fixed
power saving.

Now assume \(N>p^{7/2}\). Set \[
Y_0=\lfloor(N/p)p^{-\delta}\rfloor,\qquad
R_0=N/Y_0=p^{1+\delta+o(1)}.
\] Since \(r>q\), \[
r>\sqrt{N/p}>p^{5/4},\qquad
Y_0/(pq)=(1+o(1))(r/p)p^{-\delta}
>p^{1/4-\delta+o(1)}.
\] In particular \(Y_{0} \ge pq\). Apply the canonical pair theorem of Part U,
Sections 1--5, with the same virtual stock \(Y_{0} \) to every type whose
original stock is at least \(Y_{0} \). Its hypotheses hold because
\(Y_{0} /X\ge p^{1/2- \delta +o(1)}\) and \(Y_{0} <N/4\). At a fixed type:

\begin{itemize}
\tightlist
\item
  full positives have degree \[
  p^{o(1)}(1+p^{2\delta}+R_0^3/N+R_0^{3/4})=o(p);
  \] here \(R_{0} ^{3} /N\le p^{3\delta +o(1)}\) uniformly for \(N\ge p^{3} \);
\item
  the short positive p- and q-quotient fractions occupy \(O(p^{2\delta })\)
  classes, giving degree \[
  O(Np^{2\delta-\beta_0}/Y_0)
  =p^{1+3\delta-\beta_0+o(1)}=o(p);
  \]
\item
  the canonical remainder has cardinality \[
  O((1+R_0^2/(pq)+R_0/p)N^{o(1)})
  =O(p^{2\delta+o(1)})=o(p).
  \]
\end{itemize}

Let \(E=o(p)\) be the sum of these three degree bounds. Every remaining
pair satisfies a signed foreign relation modulo pq, with coordinate
product below 3F, where \[
F=N/r^2=pq/r<p.
\] This single colour is treated by two types. Normalize at a first
type, discard its at most E exceptions, and partition its signed
fractions into \(O(L^{2} )\) dyadic coordinate boxes. In one box fix a
second type and discard its at most E exceptions. The same-box
determinant lemma in Part S, Section 1, leaves at most \[
\left(1+\sqrt F+F^2/(pq)\right)N^{o(1)}
\ll\sqrt p\,N^{o(1)}
\] distinct pq-fractions. Since every type under consideration has
original stock at least \(Y_{0} \ge pq\), the largest-kernel high-fibre theorem
in Part Q supplies at most ten full types per such fraction. Thus the
entire high-stock family has \[
O(L^2)(E+1)+\sqrt p\,N^{o(1)}=o(p)
\] types, with a fixed power saving. Their individual stocks are
\(O(N/p)\) by \eqref{three:eq:W.S4}, proving \eqref{three:eq:W.S11} in this range. The two fixed
ranges together prove \eqref{three:eq:W.S11} uniformly.

Delete these entire physical types. Every remaining original stock is
below \[
h=(N/p)p^{-\delta}
\tag{W.S12}\label{three:eq:W.S12}
\] up to an immaterial fixed factor from the floor. The descent gives the required deletion bound also in the near-quartic range.

\subsubsection*{4. Every remaining upper stock
band}

It suffices to treat \(0<\nu <1/100\); a smaller exponent implies the claim
for any larger fixed \ensuremath{\nu}. Consider a band \[
Y\le m_x<2Y,\qquad Y\ge Xp^\nu,\qquad Y<h,
\qquad R=N/Y.
\tag{W.S13}\label{three:eq:W.S13}
\] Use the actual-stock pair lemma at \(U=V=Y\) in all three quotients.

\paragraph*{4.1 Full positive
exceptions}

The full-positive denominator-grouping theorem gives at each type \[
E(Y)\ll N^{o(1)}
\left(1+(M_p/Y)^2+R^3/N+R^{3/4}\right).
\tag{W.S14}\label{three:eq:W.S14}
\] Its relative terms satisfy \[
\frac1R\le p^{-1-\delta+o(1)},\qquad
\frac{(M_p/Y)^2}R=\frac N{p^2Y}\le p^{-\nu+o(1)},
\] \[
\frac{R^3/N}R=\frac N{Y^2}\le p^{-2\nu},
\qquad
R^{-1/4}\le p^{-(1+\delta)/4+o(1)}.
\] Thus \(E(Y)\le Rp^{-c_1+o(1)}\) for a fixed \(c_{1} >0\) depending only on
\ensuremath{\nu}.

\paragraph*{4.2 Positive quotient
colours}

Put \(B_\ell =M_\ell /Y\). If \(B_\ell \le 1\), its strict positive rectangle is empty.

Let \[
\beta_*=\min(\beta_0,\beta_\nu),\qquad
0<\kappa<\beta_*/10.
\] If \(1<B_\ell \le p^\kappa \), \eqref{three:eq:W.S6} or the adaptive bound \eqref{three:eq:W.S9} gives global
degree \[
O(Rp^{2\kappa-\beta_*}).
\tag{W.S15}\label{three:eq:W.S15}
\] For \(\ell =r\) the hypothesis of \eqref{three:eq:W.S9} is automatic whenever \(B_r>1\),
because \(M_r>Y\ge Xp^\nu \).

For \(B_\ell >p^\kappa \), its positive fractions have coordinates below \[
B_\ell\le(X/\ell)p^{-\nu}\le p^{1-\nu+o(1)}<p,
\] and \[
B_\ell^3/M_\ell\le(X/\ell^2)p^{-3\nu}=o(1).
\tag{W.S16}\label{three:eq:W.S16}
\] At a type partition its positive neighbours into \(O(L^{2} )\) dyadic
coordinate boxes. Within one box, a second same-colour positive relation
is the ordinary rational quotient of the two original descriptions, by
\eqref{three:eq:W.S16}. Splitting by the two numerator/denominator gcds yields a
product box of area \(O(B_\ell )\) and denominator bound \(O(B_\ell )\).

The complete packet proof in Part R therefore bounds same-colour degree
inside that box by \[
K_\ell\ll N^{o(1)}
\left((1+\ell/p)B_\ell+\ell\sqrt{B_\ell}\right).
\] Since \(R=\ell B_\ell \), \[
K_\ell/R\ll N^{o(1)}
(1/\ell+1/p+B_\ell^{-1/2})
\le p^{-c_2+o(1)}
\tag{W.S17}\label{three:eq:W.S17}
\] for fixed \(c_{2} >0\). This is a boxwise same-colour estimate, not an
unrestricted codegree assertion.

\paragraph*{4.3 The joint foreign
relation}

If none of the three prescribed tests supplies a full or projected
positive alternative, at least two foreign kernels are different. Thus
the pair lies in the joint relation D of Part S.

For every subfamily B whose vertices have at most T partners outside D,
its proved near-clique estimate is \[
|B|\ll L^4(T+1)
+\left(X/p+N/p^3+1\right)N^{o(1)}.
\tag{W.S18}\label{three:eq:W.S18}
\] By \eqref{three:eq:W.S12}, the residual term divided by R is at most \[
\frac YN\left(X/p+N/p^3+1\right)N^{o(1)}
\le p^{-\delta+o(1)}
\left(X/p^2+N/p^4+1/p\right)
=p^{-\delta+o(1)}.
\tag{W.S19}\label{three:eq:W.S19}
\] This is now a fixed power saving even at N\ensuremath{\approx}p\ensuremath{^{4}}.

\paragraph*{4.4 Finite colour
induction}

There are three positive quotient colours, each with \(O(L^{2} )\) boxes.
The full exceptions have degree E(Y). Each positive colour either has
the global bound \eqref{three:eq:W.S15}, or has the same-colour bound \eqref{three:eq:W.S17} within
its boxes. Apply the finite mixed-colour lemma in Part T, Section 4,
with D as the distinguished relation and \eqref{three:eq:W.S18} as its near-clique
bound.

For clarity, that induction successively restricts to a box of an
uncontrolled colour. Inside the box that colour becomes controlled,
while existing degree bounds persist. After at most three such steps all
positive colours are controlled, and \eqref{three:eq:W.S18} applies. Summing the
\(O(L^{2} )\) boxes at each step loses only a fixed power of L. It never
assumes all pairs initially have the same projected colour.

Equations \eqref{three:eq:W.S14}--\eqref{three:eq:W.S19} consequently bound the whole stock band by \[
Rp^{-c_3+o(1)}
\] types, for fixed \(c_{3} >0\) depending on \ensuremath{\nu}. Multiplication by its
maximum stock 2Y gives mass \(O(Np^{-c_{3} +o(1)})\). Sum the \(O(L)\)
dyadic bands and restore the initial loss \eqref{three:eq:W.S11}. This proves \eqref{three:eq:W.S1}.

\subsubsection*{5. Lower stocks and the bootstrap
family}

Equation \eqref{three:eq:W.S5} at \(J=Xp^{-\nu }\) gives \eqref{three:eq:W.S2}, because the entire stock
of each type below J is included in \(\min (m_x,J)\). Adding the
proper-subgroup bound costs \(O(N/p)\).

At \(J_{0} =X/L^{4} \), the same estimate gives lower-stock loss \[
O((NJ_0)^{2/3}L^{5/2})
=O(NL^{-1/6})=o(N).
\] For the upper end, apply \eqref{three:eq:W.S1} for every fixed \(\nu >0\) and choose a
standard diagonal sequence \ensuremath{\nu}(p)\ensuremath{\downarrow}0 whose deleted mass is \(o(N)\). These
are whole-type deletions. The retained original stocks lie between
\(J_{0} \) and \(Xp^{o(1)}\) and their mass is N\ensuremath{-}o(N). Therefore \[
Xp^{-o(1)}\le|A_0|\le XL^4=Xp^{o(1)}.
\] This proves the asserted multiplicity bounds.

\subsubsection*{6. The distinct-prime equality}

For \(N\le p^{7/2}\) the subquartic multiplicity bound applies directly.
For \(N>p^{7/2}\) we use the deletion estimate \eqref{three:eq:W.S11} from Part V and the class bound with the margins \eqref{three:eq:W.S7}.
Part Y now gives a contradiction for a free sequence of length \(N\). Hence
\[
\boxed{I_1(pqr)=pqr\quad\text{for sufficiently large }p<q<r
\text{ whenever }qr<p^3+p.}
\] The lower bound comes from N\ensuremath{-}1 copies of a generator. The construction in Lemma~\ref{lem:generaldiv} gives strict inequality on the complementary range.

\renewcommand{\thesubsection}{\thesection.X}
\subsection{Common neighbours of simultaneous foreign
relations}\label{three:X}
Let \(N=pqr\), with \(p<q<r\) distinct sufficiently large primes and \[
qr<p^3+p,\qquad X=\sqrt N.
\] Thus \(r<pq\), \(r<X\), \(q<X/\sqrt p\), and
\(X\le p^2(1+O(p^{-2}))\). All subpower factors below are uniform as
\(p\to\infty\), since \(N=p^{O(1)}\).

For a prime \(i\mid N\), write \[
M_i=N/i,\qquad F_i=N/i^2.
\] Fix an absolute constant \(C\ge2\). Let \(\mathcal D_{ij}\) be the
full unit ratios having signed reduced unit-coordinate fractions of
product at most \(CF_i\) modulo \(M_i\) and at most \(CF_j\) modulo
\(M_j\). Put \[
\mathcal D=\mathcal D_{pq}\cup\mathcal D_{pr}\cup\mathcal D_{qr}.
\] These sets are closed under inversion.

The determinant-and-CRT counts in Part S, Section 2, give \[
|\mathcal D_{pr}|+|\mathcal D_{qr}|\ll q\log^2(2N),
\tag{X.1}\label{three:eq:X.1}
\] and, for \(\{i,j\}=\{p,q\}\), the number of full ratios in
\(\mathcal D_{pq}\) over a fixed residue modulo \(M_i\) is \[
O((1+i/j)\log(2N)).
\tag{X.2}\label{three:eq:X.2}
\] The result below upgrades these counts after the labels have been
separated at short signed full ratios. No stock condition is needed in
the graph theorem itself.

\subsubsection*{1. Multiplicative intersection of short-fraction
sets}

For \(M\ge2\) and \(F\ge1\), let \(\mathcal S_F(M)\) consist of residues
represented by \[
\pm a/b\pmod M,\qquad (a,b)=1,\quad (ab,M)=1,\quad ab\le F.
\] Assume \(M,F\le N^{O(1)}\). Let \(R\) be a unit modulo \(M\) having
\textbf{no} signed reduced unit-coordinate representation of product at
most \(H\), where \(H\ge1\). Then \[
|\mathcal S_F(M)\cap R\mathcal S_F(M)|
\ll N^{o(1)}
\left(\frac F{\sqrt H}+\frac{F^2}{M}\right).
\tag{X.3}\label{three:eq:X.3}
\] If \(H\ge F^2\), the intersection is empty.

Count ordered representing fractions instead of distinct residues. For
each of the four fixed sign choices, write them as \(a/b,c/d\), and
reduce their ordinary quotient: \[
\frac{ad}{bc}=\frac uv,\qquad (u,v)=1,\qquad
ad=ku,\quad bc=kv.
\] Since \(ab,cd\le F\), \[
k^2uv=abcd\le F^2,\qquad
1\le k\le F/\sqrt{uv}.
\tag{X.4}\label{three:eq:X.4}
\] The reduced \(u/v\) represents \(R\) or \(-R\) modulo \(M\) and has
unit coordinates. Hence \(uv>H\).

For each fixed \((u,v,k)\), the equations in \eqref{three:eq:X.4} have at most
\(\tau(ku)\tau(kv)=N^{o(1)}\) factorizations. All relevant integers are
polynomially bounded in \(N\). For \(uv\asymp P\), split into
\(O(\log N)\) dyadic coordinate rectangles. In each, primitive rays of a
fixed slope modulo \(M\) number \(O(1+P/M)\): consecutive distinct rays
have nonzero determinant divisible by \(M\), and their triangles are
disjoint. The required total is therefore at most \[
N^{o(1)}
\sum_{\substack{P\text{ dyadic}\\H\ll P\ll F^2}}
\frac F{\sqrt P}\left(1+\frac PM\right)
\ll N^{o(1)}
\left(\frac F{\sqrt H}+\frac{F^2}{M}\right).
\] This proves \eqref{three:eq:X.3}. Counting all representations makes their possible
nonuniqueness modulo \(M\) harmless.

\subsubsection*{2. Two short hard-quotient fractions give one short full
fraction}

Fix \(0<\tau<1/10\) and put \(H=p^\tau\). Suppose a full unit ratio
\(R\) has a signed fraction of product at most \(H\) in each of
\(M_p=qr\) and \(M_q=pr\). Their coordinates are individually at most
\(H\). Modulo the common prime \(r\), their signed cross-products agree.
Each has absolute value at most \(H^2\), and \(2H^2<r\). They therefore
agree as ordinary integers, with the same sign. Reducedness makes the
two signed rational fractions identical.

Its coordinates are units in both quotients, hence modulo \(N\). CRT
gives the same full signed ratio, of height at most \(H\).

Consequently, if \(R\) has no signed full-unit fraction of height at
most \(p^\tau\), at least one of its two reductions has no signed
unit-coordinate fraction of product at most \(H\).

\subsubsection*{3. Uniform common-neighbour
bound}

Let \(A\) be a set of distinct full unit labels such that no ratio of
distinct labels has a signed full-unit fraction of height at most
\(p^\tau\). Join \(x,y\in A\) when \(y/x\in\mathcal D\).

Any two distinct vertices have at most \[
K\ll N^{o(1)}
\left(Xp^{-\tau/2}+q+\frac{N}{p^3}\right)
\tag{X.5}\label{three:eq:X.5}
\] common neighbours. In particular, for large \(p\), \[
K\le Xp^{-\tau/3}.
\tag{X.6}\label{three:eq:X.6}
\]

Fix \(x_0,x_1\). Neighbours for which at least one of \(z/x_0,z/x_1\)
belongs to \(\mathcal D_{pr}\cup\mathcal D_{qr}\) cost \(O(q\log^2N)\),
by \eqref{three:eq:X.1}. For every other common neighbour both ratios are in
\(\mathcal D_{pq}\).

Section 2 supplies a quotient \(M_i\), \(i\in\{p,q\}\), where
\(R=x_1/x_0\) has no product-\(H\) signed fraction. Apply \eqref{three:eq:X.3} with
\(F=CF_i\), and multiply by \eqref{three:eq:X.2}. This gives \[
N^{o(1)}
(1+i/j)\left(F_iH^{-1/2}+\frac{F_i^2}{M_i}\right),
\qquad \{i,j\}=\{p,q\}.
\tag{X.7}\label{three:eq:X.7}
\] The main terms satisfy \[
(1+p/q)F_p\le2N/p^2\le(2+o(1))X,\qquad
(1+q/p)F_q\le2N/(pq)=2r<2X,
\] and the error satisfies \[
(1+i/j)\frac{F_i^2}{M_i}\ll N/p^3.
\] Together with the easy-colour loss this proves \eqref{three:eq:X.5}. Since
\(q<Xp^{-1/2}\) and \(N/p^3\le(1+o(1))Xp^{-1}\), the subpower loss is
absorbed to give \eqref{three:eq:X.6}.

\subsubsection*{4. Edge count for the asymmetric
packing}

If \(m=|A|\), a graph with maximum common-neighbour count \(K\) has \[
e(A)\ll m^{3/2}\sqrt K+m.
\tag{X.8}\label{three:eq:X.8}
\] Indeed, counting ordered pairs of neighbours gives \[
\sum_x d_x(d_x-1)\le m(m-1)K.
\] Cauchy--Schwarz, with \(\sum_xd_x=2e(A)\), proves \eqref{three:eq:X.8}.

For \(m\le Xp^b\), equation \eqref{three:eq:X.6} yields \[
e(A)\ll Np^{3b/2-\tau/6}+Xp^b.
\tag{X.9}\label{three:eq:X.9}
\] Choose \(b\ll\tau\). This saves a fixed power relative to \(N\). In
the asymmetric packing, a high-product pair contributes at most
\(O(p^{3a})\) positive coincidences when all endpoints are at most
\(2Xp^a\). Equation \eqref{three:eq:X.9}, multiplied by that factor, is \(o(Np^{-2a})\)
whenever \(a\ll b\ll\tau\).

The short negative-ratio exclusion needed here is local. Representatives
of two small blocks have stock at least \(J=Xp^{-b}\), and a negative
label ratio of height at most \(p^\tau\) becomes a physical ratio of
height at most \(p^{\tau+\eta}\). Its product is below \(N/5\); the
first four positive completions include a full unit, since the three
distinct primes exclude at most one each. The coefficient counts fit
\(J\). Positive ratios up to \(p^\tau\) are absent by the merging rule.

Thus simultaneous foreign ratios have a power-saving edge count after
the low-height partition even when \(r\sim X\). For a high-stock band containing only \(O(p)\) types, Part V gives the initial reduction.

\renewcommand{\thesubsection}{\thesection.Y}
\subsection{Uniform asymmetric packing at distinct-prime
order}\label{three:Y}
Let \(p<q<r\) be distinct sufficiently large primes with \[
qr<p^3+p,\qquad N=pqr,\qquad X=\sqrt N,\qquad L=\log(2N).
\] Thus \(p^3<N<p^4+p^2\), \(r<p^2<pq\), and \(r<X\).

\textbf{Conditional forcing theorem.} Suppose a free sequence \(S\) of
length \(N\) has a family \(A_0\) of distinct unit types with original
stocks at least \[
J_0=\lfloor X/L^4\rfloor,\qquad |A_0|=Xp^{o(1)},
\tag{Y.1}\label{three:eq:Y.1}
\] where the notation includes a lower subpower bound. Then a
contradiction follows. Consequently the square-root-stock theorem
implies \(I_1(pqr)=pqr\) throughout the displayed subcritical range.

This proof does not assume a bounded prime ratio or a fixed distance
from the quartic scale. Its new arithmetic input is the common-neighbour
bound in Part X, which handles the hard simultaneous-foreign ratios even
when \(r\sim X\).

The local and analytic inputs are the general clipped-copy and
short-height bounds, the proper-subgroup equalities, the
arbitrary-threshold reset (Part H), and the translated-window
construction (Part F). We check below the extension from logarithmic
stocks to the smaller polynomial stock used in the final lists.

\subsubsection*{1. Small starts and absolute endpoint
bounds}

Keep \(H_0=\lfloor J_0/L\rfloor\) copies of each bootstrap type in
reserve. The reset says that, for every fixed \(\theta>0\), an
interval \([F,U]\) represented without this reserve, with \[
F\le U/100,\qquad Xp^\theta\le U<N,
\] forces at least \((U/X)p^{-o(1)}\) distinct bootstrap heights in one
positive band at heights at most \(F\). Its targeted exclusion applies
if \[
F^2/(U/X)\le Np^{-\gamma},\qquad F/(U/X)^2\le p^{o(1)}
\tag{Y.2}\label{three:eq:Y.2}
\] for some fixed \(\gamma>0\).

For every fixed \(d<1/10\) and every fixed \(a>0\), no represented
interval can have \[
F\le p^d,\qquad U\ge Xp^a
\tag{Y.3}\label{three:eq:Y.3}
\] while leaving the bootstrap reserve available. If \(U\ge N\), the
witness is immediate. Otherwise the reset first gives
\(B\ge p^{a-o(1)}\) distinct small primitive heights, with maximum
\(v\le p^d\); if \(B>F\), there is already a contradiction. A fixed
fraction of the reserve gives, by residue padding, \[
F_1\ll v^2/B,\qquad w_1=U_1/X\gg Bv\,p^{-o(1)}.
\] Here \(w_1\ge B^2p^{-o(1)}\), the per-type residue demand \(O(v/B)\)
fits the reserve, \(F_1<U_1/100\), and \[
F_1/w_1^2\ll B^{-3}p^{o(1)},\qquad
F_1^2/w_1\ll(v/B)^3p^{o(1)}\le p^{3d+o(1)}<Np^{-2}.
\] The unused fixed fraction of the reserve permits \eqref{three:eq:Y.2}, a
contradiction. The reset's constructions are alternatives; no cumulative
stock consumption is asserted.

The same bound applies to small primitive blocks formed using a
different reserve. Temporarily remove the bootstrap reserve from their
physical types. Each affected type loses at most \(1/L\) of its original
stock. The block's weighted mass therefore loses at most that fraction,
and primitive padding still has start \(O(W^2)\) and upper loss
\(O(W^2)\), where \(W\) is the sum of its distinct weights. A block of
polynomially small \(W\) and endpoint at least \(2Xp^a\) would
contradict \eqref{three:eq:Y.3}.

In particular every original unit stock is less than \(2Xp^a\), for
every fixed \(a>0\) and sufficiently large \(p\). No high-stock deletion
error is used in this absolute bound.

\subsubsection*{2. A partition with polynomially small mass
loss}

Fix \(0<\tau<10^{-6}\). Choose fixed exponents in the hierarchy \[
0<a\ll b\ll\lambda\ll\eta\ll\tau,\qquad
4(\eta+\tau)<1/10.
\tag{Y.4}\label{three:eq:Y.4}
\] In addition take \(b,\lambda,\eta<10^{-5}\) and make all auxiliary
exponents small enough for the explicit margins below. For example
\(b>10a,\lambda>10b,\eta>10\lambda\), followed by \(\eta\ll\tau\), is
consistent.

Retain all unit types of stock at least \[
J=\lfloor Xp^{-b}\rfloor.
\] Proper-subgroup equalities remove \(O(N/p)\) nonunits. The
clipped-copy estimate leaves mass \[
N-O(Np^{-2b/3+o(1)}+N/p).
\tag{Y.5}\label{three:eq:Y.5}
\] There are at most \(Xp^{b+o(1)}\) retained types. Reserve
\(H=\lfloor Xp^{-2\lambda}\rfloor\) copies of each. The reserve costs at
most \(Np^{b-2\lambda+o(1)}\).

Start with singleton primitive blocks. Merge two labels whenever their
ratio is a positive full-unit fraction of height at most \(p^\tau\);
scale the two sets of weights by the coordinates, divide their common
gcd, and pool coinciding labels. All these small weights and divisors
are full units. Before a first crossing of weight sum \(p^\eta\), the
new weight sum is below \(4p^{2(\eta+\tau)}\). Primitive padding gives
start at most \(p^{4(\eta+\tau)+o(1)}\) and endpoint at least \[
(1-o(1))JW\ge Xp^{\eta-b-o(1)}
\] if the new weight sum is at least \(p^\eta\). Section 1, applied
after temporarily removing the bootstrap reserve, rules out that
crossing. Thus the process ends with disjoint physical blocks having:

\begin{itemize}
\tightlist
\item
  distinct full-unit labels \(x_i\);
\item
  distinct primitive positive weights of sum less than \(p^\eta\);
\item
  no positive full-unit ratio of height at most \(p^\tau\);
\item
  actual represented coefficient intervals \([f_i,E_i]\), disjoint from
  the final reserve, with \(f_i\le F_0=Cp^{2\eta}\) and \(E_i\ge J/2\).
\end{itemize}

Section 1 also gives the absolute bound \[
E_i\le T:=2Xp^a.
\tag{Y.6}\label{three:eq:Y.6}
\] The weight of each position is at least one. Summing the low-stock,
nonunit, reserve, and padding losses gives \[
\sum_iE_i\ge N-O(Np^{-c_{\rm mass}}),\qquad c_{\rm mass}>3a.
\tag{Y.7}\label{three:eq:Y.7}
\] The relative loss exponents are \[
-2b/3+o(1),\quad -1,\quad b-2\lambda,\quad
-3/2+b+2\eta+o(1).
\] No logarithmic loss is inserted into this final mass balance.

We also record a local separation fact now, before the graph count:
there is no negative label ratio of height at most \[
h_0=Xp^{-1/10}.
\tag{Y.8}\label{three:eq:Y.8}
\] Choosing one physical representative in each block turns such a ratio
into a negative physical ratio of height at most \(h_0p^\eta=o(J)\) and
product \(<N/5\). For a primitive negative relation, the first four
positive completions of its coefficient identity are positive. Each of
the three primes forbids at most one multiplier; one completion is a
full unit. The two coefficient counts fit the original stocks, giving a
witness. In particular both signs are separated up to \(p^\tau\).

\subsubsection*{3. High-product positive
collisions}

Put \[
\delta=p^{-\lambda},\qquad \beta=1-\delta,\qquad
K_i^+=\lfloor\beta E_i\rfloor.
\tag{Y.9}\label{three:eq:Y.9}
\] A positive coincidence reduces to \[
y/x=v/d\pmod N,\qquad (v,d)=1,\quad(vd,N)=1,\qquad
v\le\beta U,\quad d\le\beta V,
\] where \(U,V\) are its two endpoints. First consider \[
vd\ge\beta N.
\tag{Y.10}\label{three:eq:Y.10}
\] Then \(UV>N\).

Use the unrestricted actual-stock pair test Part P for each of the three
prescribed kernels. It applies to virtual endpoint stocks \(U,V<N\). A
virtual witness whose coefficients both meet the represented starts
would transfer to physical positions. Mark a pair bad if a virtual
witness has one coefficient below \(F_0\); every other pair is a free
virtual pair and satisfies the three pair tests.

Every positive alternative, full or projected, is impossible in \eqref{three:eq:Y.10}.
Indeed, if it has reduced coordinates \(v_0<h/V,d_0<h/U\) modulo a
quotient \(h\mid N\), then \[
vd_0<\beta h,\qquad dv_0<\beta h.
\] Their congruence is an ordinary equality. Reducedness makes the
fractions identical, and hence \[
(vd)^2<h^2\beta^2\le N^2\beta^2,
\] contrary to \eqref{three:eq:Y.10}. Thus all three prescribed tests are foreign. At
least two foreign kernels differ, because the test with prescribed
kernel \(s\) cannot select \(s\) as its foreign kernel. The pair ratio
therefore belongs to \(\mathcal D\) from the collision-graph theorem.

Section 2 has exactly the signed separation required there. With
\(m\le Xp^{b+o(1)}\) labels, its common-neighbour and edge estimates
give \[
e_{\mathcal D}\ll Np^{3b/2-\tau/6+o(1)}+Xp^{b+o(1)}.
\tag{Y.11}\label{three:eq:Y.11}
\] This replaces a global \(O(rL^2)\) cardinality estimate, which would
not save a power when \(r\sim X\).

For a bad virtual pair orient its small coefficient as \(kx=-\ell y\),
\(\ell<F_0\), \(k\le T\). Since \(\ell\) is a full unit, so is \(k\). In
chart \(-\ell/x\), every physical type in the target block has positive
height at most \(Tp^\eta\). The uniform short-height estimate at stock
\(J\) gives \[
B_J(Tp^\eta)
\ll1+\sqrt{N/J}+Tp^\eta/J+(Tp^\eta)^2/N
\ll\sqrt X\,p^{b/2+o(1)}.
\] Distinct target blocks have disjoint supports. Summing the
orientations bounds bad edges by \[
O\!\left(X^{3/2}p^{3b/2+2\eta+o(1)}\right).
\tag{Y.12}\label{three:eq:Y.12}
\]

For one primitive rational representation in \eqref{three:eq:Y.10}, the number of
coincidences is \(O(T/X)=O(p^a)\). A fixed full ratio can have several
representations in the square \([1,T]^2\). Their primitive rays have
determinants divisible by \(N\), so there are \(O(1+T^2/N)=O(p^{2a})\).
The total contribution per pair is therefore \(O(p^{3a})\). Equations
\eqref{three:eq:Y.11}--\eqref{three:eq:Y.12} imply \[
C_{\rm high}
\ll Np^{3a+3b/2-\tau/6+o(1)}
+X^{3/2}p^{3a+3b/2+2\eta+o(1)}
+Xp^{3a+b+o(1)}
=o(Np^{-3a}).
\tag{Y.13}\label{three:eq:Y.13}
\]

\subsubsection*{\texorpdfstring{4. Positive collisions of product below
\(\beta N\)}{4. Positive collisions of product below beta N}}

Now take \[
vd<\beta N.
\tag{Y.14}\label{three:eq:Y.14}
\] The estimates are quantitative in the stock \(J\), reserve \(H\), and
slack \(\delta\).

\paragraph*{4.1 No low ratios beyond the merge
scale}

Put \(P=\max(v,d)\). Merging excludes \(P\le p^\tau\). Suppose \[
p^\tau<P\le\sqrt X\,p^{4\tau}.
\tag{Y.15}\label{three:eq:Y.15}
\] Here \(P=o(J)\) and \(F_0=o(P)\). Temporarily trim the bootstrap
reserve from both blocks; each endpoint changes by at most a logarithmic
fraction, and its start remains \(O(p^{2\eta})\). A fixed fraction of
the two coefficient intervals, in chart \(d/x\), gives a represented
interval \[
F\ll P^2,\qquad U\gg JP,\qquad F/U=o(1).
\] Its physical heights are actual because \(Pp^\eta=o(N)\). If
\(U\ge N\), there is a witness. Otherwise an arbitrary-threshold reset
gives at least \[
B_1\ge Pp^{-b-o(1)}
\] bootstrap types at heights at most \(CP^2\). After dividing their
ordinary gcd, write \(v_1\le CP^2\) for the maximum. A fixed fraction of
the bootstrap reserve gives \[
F_1\ll v_1^2/B_1,\qquad w_1\gg B_1v_1p^{-o(1)}.
\] The per-type residue demand \(O(Pp^{b+o(1)})\) is \(o(H_0)\).
Moreover \[
F_1/w_1^2\ll B_1^{-3}p^{o(1)},\qquad
F_1^2/w_1\ll(Pp^b)^3p^{o(1)}
\le N^{3/4}p^{12\tau+3b+o(1)}<Np^{-1/2}.
\] The new seed is below \(N\), \(F_1/U_1=o(1)\), and the reset
threshold is preserved. The targeted exclusion contradicts \eqref{three:eq:Y.15}.

\paragraph*{4.2 Medium heights}

For \[
\sqrt X\,p^{4\tau}\le P\le Xp^{-.001},
\] orient \(v\) as the larger coordinate and use dyadic denominator
scale \(Q\le2P\). A group of \(t\) through \(2t-1\) partners sharing one
denominator gives, with a fixed fraction of each budget, \[
F\ll QP+PF_0,\qquad U\gg J(Q+tP),\qquad F=o(U).
\] If \(U\ge N\), there is a witness; otherwise \(tP\ll N/J=Xp^b\). The
original final reserve is intact.

The exterior Farey test has order \[
O(N/U)\ll N/(JP)\le\sqrt X\,p^{b-4\tau}<p.
\] Thus all its multipliers are full units even with three distinct
prime factors. The determinant-\(N\) lattice rectangle has half-sides \[
R_0\asymp NQ/(JtP),\qquad
Z_0\asymp\max(N/H,QP,PF_0).
\] These are the exterior test and lattice argument in Section~\ref{sem:proof},
Part C, Section 4.

Put \(\rho=tp^\tau/P\). The shrunken first half-side is at most
\(\sqrt X\,p^{b-3\tau}<p\). The second half-side is at most
\(Xp^{b+\tau+o(1)}\). Per first coordinate, the short-height bound
excludes at most \(\sqrt X\,p^{b/2+o(1)}\) physical types. The total
exclusion is \[
Xp^{3b/2-3\tau+o(1)}=o(|A|),
\] since the retained original types have \(|A|\gg Xp^{-a}\), by \eqref{three:eq:Y.5}
and the absolute stock bound. There are no nonzero axis points. Some
reserve type therefore has no nonzero lattice point in the shrunken
rectangle.

The primitive-lattice count in the full rectangle, followed by the
divisor count for the eligible denominators, gives \[
\frac{\#\{\text{ratio representations}\}}P
\ll p^{o(1)}
\left(
\frac tP+\frac{p^{b+2\lambda}}P
+p^b\frac QX+p^b\frac{F_0}X+p^{-\tau}
\right).
\tag{Y.16}\label{three:eq:Y.16}
\] The first term is at most \(p^{b-8\tau}\); the third is at most
\(2p^{b-.001}\). Every term saves at least \(p^{-\tau/2}\) after
slightly decreasing the exponent and absorbing logarithms.

\paragraph*{4.3 Largest heights, including two small distinct
primes}

It remains to consider \(Xp^{-.001}\le P\le T\). By \eqref{three:eq:Y.14}, the initial
two-block seed satisfies \[
dv+O(PF_0)\le(1-\delta)N+o(\delta N)<N.
\] The counts \(v,d\) spend at most a \(\beta\) fraction of the two
endpoint budgets. Since \(F_0=o(\delta J)\), a fixed multiple of
\(\delta J\) remains in each initial block. Subsequent partners have
first positive shift at most \(PF_0=o(\delta JP)\). A denominator group
of \(t\) partners therefore represents an interval below \(N\) of width
\[
\ell\gg\delta tPJ.
\tag{Y.17}\label{three:eq:Y.17}
\] Its reflection is empty of the final physical reserve.

We need the translated-window bound for the \textbf{new} retained family
of stocks \(J=Xp^{-b}\): \[
\#(A\cap I)<Xp^{-.01}
\tag{Y.18}\label{three:eq:Y.18}
\] for every fixed-width interval \(|I|\le CX\) in every unit chart.
Here are its stock-dependent checks against Part F.

First, its positive-window proof still gives, for \(V\le CXp^{.04}\), \[
B_J(V)\le p^{.02}\max\{\sqrt{X/p},V/N^{1/3}\}
\tag{Y.19}\label{three:eq:Y.19}
\] when \(b\) is sufficiently small. In the hypothetical dense band the
padded endpoint is now \(w\gg Bv\,p^{-b}\). Taking the proof's density
margin larger than \(4b\) gives \(w\gg (X/p)p^\epsilon\),
\(F^2/w\le Np^{-3\epsilon/2+b+o(1)}\), and
\(F/w^2\ll B^{-3}p^{2b+o(1)}\). The bootstrap reserve is removed first
by the relative-loss rule of Section 1. The old targeted reset therefore
gives the same contradiction. The fixed exponent .02 leaves ample
margin.

The valuation-normalized CRT transfer for nonunit Farey denominators
then gives \[
T_d(Z)\ll p^{.02}
\{\ell\sqrt{X/p}+Z/N^{1/3}\},
\qquad \ell=(d,N),
\] in the ranges of \eqref{three:eq:F.TW5}--\eqref{three:eq:F.TW7}. By \eqref{three:eq:F.TW10} the positive and negative unit inverse
representatives have absolute-value sum at most \(3d\), and the Farey
order is \(\lfloor1.1\sqrt{N/W}\rfloor\). The nonunit trim losses still
save a fixed power relative to \(Xp^{-.01}\), including the case of a
second prime arbitrarily close to \(p\). The unit short-height trim
bound is now \(O(\sqrt Xp^{b/2+o(1)}+p^{.08})\), also negligible.
Finally its exact-length selection uses at most \[
Xp^{-.04}+O(p^{.01}+\sqrt Xp^{.005})=o(J)
\] copies of each type. All restarts retain more than half the
hypothetically dense support. These checks prove \eqref{three:eq:Y.18}.

Put a translated triangular kernel of common length
\(h\asymp\delta tPJ\) inside the empty arc in \eqref{three:eq:Y.17}. Its untranslated
normalized coefficients \(g(k)\) are nonnegative, sum to one, and
satisfy \[
g(0)=\alpha=h/N\gg tp^{-.001-b-\lambda},\qquad
g(k)\ll1/(\alpha k^2).
\] Translation only adds phases. Emptiness and Cauchy--Schwarz give \[
\alpha^2|A|^2\le\sum_{k\ne0}g(k)|S(kd)|^2.
\] The three nonunit prime-frequency progressions have total weight
\(O(1/(\alpha p^2))=o(\alpha^2)\). For unit \(k\), the positive Fejér
majorant on \(1\le d\le T\) has spatial window \(O(N/T)\le CX\).
Equation \eqref{three:eq:Y.18} gives \[
\sum_{1\le d\le T}|S(kd)|^2\ll T|A|\,Xp^{-.01}.
\] Summing over denominators and using \(|A|\gg Xp^{-a}\) yields at most
\[
O\!\left(Xp^{-.008+2a+2b+2\lambda+o(1)}/t\right)
\tag{Y.20}\label{three:eq:Y.20}
\] ratio representations after multiplying by the \(2t\) partners.
Relative to \(P\ge Xp^{-.001}\), this saves a fixed power, for instance
\(p^{-.006}\).

\paragraph*{4.4 Total positive collision
bound}

For an oriented primitive fraction of height \(P\), the number of
coincidences is \(O(K_i^+/P)\), where \(i\) is its fixed numerator. The
preceding bounds count ratio representations, so multiple rational
representations of one full ratio are already included. The crude upper
bound \(\sum E_i\le T|A|\ll Np^{a+b}\) is sufficient. Sum the dyadic
boxes and use \(a+b\ll\tau\). Together with \eqref{three:eq:Y.13}, this gives \[
C_+=O(Np^{-c_+}),\qquad c_+>3a.
\tag{Y.21}\label{three:eq:Y.21}
\] The same estimate applies to any shorter negative lists after
changing both signs.

\subsubsection*{5. The shorter negative
lists}

Define \[
K_i^-=\min\left(K_i^+,\left\lfloor N/(5T)\right\rfloor\right).
\tag{Y.22}\label{three:eq:Y.22}
\] Use only coefficients coprime to \(N\). Every opposite-sign
coincidence has reduced coordinate product at most \(N/5\). The first
\textbf{four} positive completions of the coefficient identity are
positive; each of \(p,q,r\) excludes at most one first coordinate. A
full unit completion exists.

If the two reduced coefficients meet the represented starts, this
transfers to a physical witness. Otherwise one coefficient is below
\(F_0\). By \eqref{three:eq:Y.8}, its height exceeds \(h_0=Xp^{-1/10}\), so each pair
contributes at most \(O(T/h_0)=O(p^{a+1/10})\) coincidences. Its reduced
fraction is unique: the two coordinate caps give a rectangle of area at
most \(N/5\), and any two different representations would have a nonzero
determinant divisible by \(N\).

For each type and each of \(O(F_0)\) small coefficients, the
short-height argument from \eqref{three:eq:Y.12} counts \(O(\sqrt Xp^{b/2+o(1)})\)
target physical types. Distinct target blocks are disjoint. Hence \[
C_-\ll X^{3/2}
p^{a+3b/2+2\eta+1/10+o(1)}
=O(Np^{-c_-}),\qquad c_->3a.
\tag{Y.23}\label{three:eq:Y.23}
\] Here \(X\ge p^{3/2}\) gives a fixed margin greater than .6 before the
small auxiliary losses. There are no within-label coincidences because
\(K_i^++K_i^-<N\).

\subsubsection*{6. The final surplus}

Before removing nonunit coefficients, put \(S_+=\sum K_i^+\). Equation
\eqref{three:eq:Y.7} gives \[
S_+\ge N-O(Np^{-c_{\rm mass}}+Np^{-\lambda}+Xp^b).
\tag{Y.24}\label{three:eq:Y.24}
\] Since \(K_i^+\le T\), \[
K_i^-\ge\frac{N}{5T^2}K_i^+-1.
\] Thus \[
S_-:=\sum K_i^-
\ge\frac1{20}p^{-2a}S_+-Xp^{b+o(1)}.
\tag{Y.25}\label{three:eq:Y.25}
\] Removing coefficients divisible by any of the three primes costs at
most \[
O((S_++S_-)/p+|A|)
=O(Np^{-1+a+b+o(1)}+Xp^{b+o(1)}).
\] Every deficit in \eqref{three:eq:Y.24}, the floors in \eqref{three:eq:Y.25}, and this unit loss is
\(o(Np^{-2a})\). The combined signed lists therefore have at least \[
N+\frac1{40}Np^{-2a}
\] entries for large \(p\).

Equations \eqref{three:eq:Y.21} and \eqref{three:eq:Y.23} show that passing to the union loses
\(o(Np^{-2a})\) entries. A multiset's loss upon taking its union is at
most its number of unordered coincident pairs. The union would contain
more than \(N\) residues modulo \(N\), the required contradiction.

This proves the forcing assertion. Part W supplies the multiplicity bounds \eqref{three:eq:Y.1}, completing the distinct-prime case.

\renewcommand{\thesubsection}{\thesection.Z}
\subsection{Least-quotient pair and fixed-class
lemmas}\label{three:Z}
Let \(p<q<r<pq\) be distinct primes, with \(p\ge5\), and put \[
 N=pqr,
 \qquad M=qr=N/p.
\] The candidate subcritical range \(qr<p^3+p\) implies \(r<p^2<pq\), so
it is included. A sequence is free if no nonempty physical selection has
positive sum \(N\) in a common unit chart.

The purpose of this lemma is to remove the small-product hypothesis from
the pair and fixed-class arguments when the prescribed kernel is the
least prime \(p\). It does not assert that all foreign alternatives have
small global cardinality.

\subsubsection*{1. A divisibility
observation}

If positive integers \(u,w\) satisfy \(uR=\pm w\pmod N\), with \(R\) a
full unit, then they have the same gcd with \(N\). If \(uw<N\), their
common gcd has at most one prime factor of \(N\): otherwise \[
 uw\ge(pq)^2>N.
\] If instead \(uw<2N\) and \(p\nmid u\), their gcd still has at most
one prime factor, because the only possible two-prime divisor is
\(qr=M\), and \[
 M^2>2N.
\] Consequently division by a foreign prime \(s\in\{q,r\}\) gives
coordinates that are units modulo \(N/s\) in either of these two
situations. Their reduced product is below \(N/s^2\), respectively
\(2N/s^2\).

\subsubsection*{2. Uniform prescribed-quotient
alternatives}

\textbf{Lemma.} Let distinct unit types \(x,y\) in a free sequence have
physical stocks at least the positive integers \(U,V\), with \(UV>N\)
and \(U,V\le\lceil M/2\rceil\). Write \(R=y/x\pmod N\). At least one of
the following occurs:

\begin{enumerate}
\def\labelenumi{\arabic{enumi}.}
\tightlist
\item
  A full positive reduced relation \[
  dR=v\pmod N,
  \quad (dv,N)=1,
  \quad d<N/U,
  \quad v<N/V.
  \]
\item
  A positive reduced relation in the least-prime quotient \[
  bR=a\pmod M,
  \quad (ab,M)=1,
  \quad b<M/U,
  \quad a<M/V.
  \]
\item
  For a foreign prime \(s\in\{q,r\}\), a signed reduced relation \[
  eR=\pm c\pmod{N/s},
  \quad (ce,N/s)=1,
  \quad ce<2N/s^2.
  \]
\end{enumerate}

\textbf{Proof.} A least circular gap among \(0,R,\ldots,VR\) gives \[
 dR=\pm v\pmod N,
 \quad1\le d\le V,
 \quad0<v\le N/(V+1)<U,
 \quad dv<N.
\tag{Z.1}\label{three:eq:Z.1}
\] If a foreign prime divides the coordinates, Section 1 gives
alternative 3. If only \(p\) divides them, divide by \(p\) and reduce to
obtain a signed quotient relation with \[
 pb\le V,
 \quad pa\le U,
 \quad ab<M/p,
 \quad (ab,M)=1.
\tag{Z.2}\label{three:eq:Z.2}
\] Otherwise the full coordinates in \eqref{three:eq:Z.1} are units, and their ordinary
gcd can be removed.

For a primitive full positive relation, if \(v\ge N/V\), choose
\(1\le i\le v\) with \(di\equiv N\pmod v\). The positive count
\((N-di)/v\) is at most \(V\), while \(i\le v<U\). In chart \(d/x\),
these actual copies give \(N\). Reversing the roles yields \(d<N/U\).
Thus a surviving full positive relation gives alternative 1.

For a primitive full negative relation, choose \[
 vk+dl=N,
 \qquad1\le k\le d,
 \qquad l>0.
\tag{Z.3}\label{three:eq:Z.3}
\] Then \(kR=l\pmod N\), and counts \(v,d\) fit the original stocks. A
full unit \(k\) gives a witness. If a foreign prime divides \(k\), then
\(kl\le dl<N\), and Section 1 gives alternative 3. The remaining failure
has \(p\mid k,l\). If \(l>v\), replace the pair by \[
 (k+d,l-v).
\] The first coordinate is prime to \(p\); both are positive, satisfy
the same weighted equation \eqref{three:eq:Z.3}, and have product below \(2N\). The
second divisibility observation gives either a unit witness or
alternative 3. If \(l\le v\), division by \(p\) yields a positive
quotient relation in the bounds \eqref{three:eq:Z.2}. Its coordinates are units modulo
\(M\), by the first observation.

It remains to analyze a primitive signed quotient relation satisfying
\eqref{three:eq:Z.2}. Write \[
 bR=\pm a+tM
\] using an integer representative of \(R\). If \(p\mid t\), the
relation is full. Its coprime coordinates are full units. The positive
sign reduces to the preceding positive test. For the negative sign,
\(4ab<N\), since \(ab<M/p\) and \(p\ge5\). The first four solutions \[
 (k+jb,l-ja),\qquad j=0,1,2,3,
\] of \(ak+bl=N\), with \(1\le k\le b\), are positive. Each of the three
prime factors forbids at most one of their first coordinates. At least
one is a full unit and gives a witness using counts \(a,b\).

Suppose \(p\nmid t\). We have \((t,pb)=1\), because \((a,b)=(M,b)=1\).
For the negative sign choose \(1\le k<pb\) with \[
 tk\equiv1\pmod{pb}.
\] Then \[
 l=(M-ak)/b>0,
 \quad kR=l\pmod N,
 \quad (pa)k+(pb)l=N.
\] These counts fit \eqref{three:eq:Z.2}. Here \(kl<N\). A unit \(k\) gives a witness;
a nonunit \(k\), already prime to \(p\), gives alternative 3 by Section
1.

For a nonexact positive relation, suppose \(b\ge M/U\). Choose
\(1\le k<pb\) with \(tk\equiv-1\pmod{pb}\), and put \[
 w=(M-ak)/b>0.
\] Then \(kR=-w\pmod N\), \(k<V\), \(w<U\), and \(kw<N\). If \(k\) is
nonunit, it has a foreign prime factor and gives alternative 3.
Otherwise both coordinates are full units, and their ordinary gcd is
one: any common divisor divides \(M=ak+bw\), whereas \((k,M)=1\).

Apply the full negative test. Besides a witness or alternative 3, its
only possible failure gives a positive quotient relation \[
 b_0R=a_0\pmod M,
 \quad0<b_0\le k/p<b,
 \quad0<a_0\le w/p<M/(pb).
\] Both \(ab_0\) and \(ba_0\) are below \(M\). Their congruence modulo
\(M\) is therefore an ordinary equality, which forces \(b\mid b_0\),
impossible. Thus \(b<M/U\). Reversing the pair yields \(a<M/V\). This
proves alternative 2 and the lemma. \(\square\)

Every use of the factor \(2N\) above occurs in a shifted pair whose
first coordinate is prime to \(p\). Thus no assertion of the false
general implication ``product below \(2N\) excludes two prime factors''
has been made.

\subsubsection*{3. Uniform fixed-class exception
count}

\textbf{Corollary.} Fix a unit type \(y\) and a unit class \(A\pmod M\).
Among lifts \(x\in A\) satisfying the stock hypotheses, alternatives 1
and 3 account for at most \[
 O\!\left(1+\frac{N^2}{UVM}+\log(2N)\right)
\tag{Z.4}\label{three:eq:Z.4}
\] types. The constant is absolute, independent of the ratios of
\(p,q,r\).

\textbf{Proof.} In the full positive rectangle, the reduced slopes all
have the same reduction modulo \(M\). Consecutive primitive rays have
determinant a nonzero multiple of \(M\), so the disjoint-triangle bound
gives \(O(1+N^2/(UVM))\) rays. Each full fraction determines \(x\).

For a foreign kernel \(s\in\{q,r\}\), write \(t=N/(ps)\) for the third
prime. The foreign quotient \(N/s=pt\) and \(M=st\) share modulus \(t\).
A dyadic box for fractions of product below \(2N/s^2=2pt/s\) has area
\(O(pt/s)\). Fixing the reduction modulo \(t\), the same ray argument
gives \[
 O(1+p/s)=O(1)
\] rays per box. There are \(O(\log(2N))\) boxes and two signs. The two
quotient reductions determine the full type by CRT, since their least
common multiple is \(N\). Sum over the two foreign primes. \(\square\)

\renewcommand{\thesubsection}{\thesection.AA}
\subsection{Supporting local class and lattice
lemmas}\label{three:AA}
The following two lemmas are used in the class transfer and the physical product-box proof. The first lemma is a balanced-order statement; the application
in Part B, Section 2, supplies the explicit changes needed outside that
range. The second lemma is an integer-lattice statement with no
prime-ratio hypothesis.

\subsubsection*{1. One class cannot contain almost all positions in the
balanced
range}\label{three:AA:dominant}

The proper-subgroup input is the semiprime theorem of Section~\ref{sem:proof}, the general stock cap is Lemma~\ref{gen:unitcap}, and
the dense integer subset-sum input is \cite[Theorems 4.1--4.2]{BW}.

Let \(p<q<r\) be sufficiently large primes with \[
qr\le6p^2.
\] Put \(N=pqr\), \(P=p\), \(L=\log(2N)\). Fix any \(\ell\in\{p,q,r\}\),
and put \(m=N/\ell\). Then \[
P^3<N\le6P^3,\qquad
P\le\ell<6P,\qquad m\asymp\ell^2,\qquad (m,\ell)=1.
\tag{AA.CL-1}\label{three:eq:AA.CL-1}
\] All implicit constants in this section are uniform in this balanced
range.

A free sequence has no nonempty selection of actual positions whose
least positive heights, in a common unit chart, sum to \(N\).
Proper-subgroup equality gives at most \(N/s-1\) positions divisible by
a prime \(s\mid N\), so all nonunits total \(O(P^2)\); the subgroup of
order \(\ell\) has at most \(\ell-1\) positions. The general
complete-interval cap gives every unit type stock \(O(m)\). Every
integer below \(P\) is a full unit. At most ten integers in
\([1,\ell-1]\) are nonunits: each of the other two primes has at most
five multiples there.

\textbf{Lemma 1.} There is an absolute constant \(c>0\) such that every
free sequence of length \(N\) has at least \(cN\) unit positions outside
every single residue class modulo \(m\).

Projected residues used to index rows below are represented in
\(\{0,\ldots,m-1\}\); actual heights modulo \(N\) always retain the
least-positive convention.

\textbf{Proof.} Suppose to the contrary that, along an infinite family,
one class contains \((1-o(1))N\) positions. Its projection is a unit
after discarding \(O(P^2)\) nonunits. Normalize it to \(1\pmod m\). Its
unit lifts \(A_g\), indexed by \(g\in\mathbb F_\ell^\times\), satisfy
\(A_g\equiv1\pmod m\) and \(A_g\equiv g\pmod\ell\). Write \(a_g\) for
their stocks.

The individual \(O(m)\) cap and the total mass show that the number of
lifts of stock at least \(\ell\) tends to infinity. At any such lift
choose eleven distinct alternative lifts, each of stock at least
\(\ell\). In its inverse chart an alternative has height \(1+jm\),
\(j\ne0\). Among the eleven distinct inverse digits \(u=[j^{-1}]_\ell\),
at most ten are nonunits modulo \(N\), by the inverse-digit bound in the
hypotheses above. For a legal \(u\), the two heights become \(u,u+m\),
and the counts \(m-(\ell-u),\ell-u\) give \(N\). Thus \(a_g<m\) for
every \(g\).

Consequently there is \(\epsilon=o(1)\) such that all but \(o(\ell)\)
lifts have stock at least \((1-\epsilon)m\). Call them rich. In every
unit chart, their offsets above the common projected height occupy all
but \(o(\ell)\) of the \(\ell\) possible offsets. Every integer \(J\)
with \(\ell/5\le J<\ell\) is therefore the sum of two positive rich
offsets: among the \(J-1\) ordered pairs, each missing offset excludes
at most two pairs. Equal offsets have enough physical copies.

Consider an exterior position \(y\) not divisible by \(\ell\). Write
\(h=y\pmod\ell\), and let \(r\in\{0,\ldots,m-1\}\) be the projection of
\(y\) modulo \(m\). The cases \(r=0,1\) are respectively the subgroup of
order \(\ell\) and the distinguished class. For \(2\le r\le m-1\), its height
in row \(1/A_g\) is \(r+jm\), where \[
j=(h/g-r)/m\pmod\ell.
\]

If \(r=m-1\), the opposite lift \(-y\) is absent, and this exterior
type has stock at most one. Indeed choose a row with \(j=0\) or \(1\);
at least one exists. Two copies of \(y\), and two rich lifts whose
positive offsets sum to \(\ell-2-2j\), give \(N\). Charge a possible
singleton to its missing opposite corresponding row. There is at most one per
missing row, hence \(o(\ell)\) in total.

For \(2\le r\le m-2\), choose a rich row with \(j\le\ell/4\). If
\(a_g\ge m-r\), one exterior term, \(m-r-2\) terms of the lowest lift, and two rich
lifts of total offset \(\ell-1-j\) give \(N\). Thus \[
r<m-a_g\le\epsilon m.
\] This holds uniformly, including for types not coprime to \(m\).

\paragraph*{1.1 Exterior
multiplicities}

Let \(c\) be the stock of such a type. We prove \(cr<m\).

Choose \(1\le v\le P/2\) such that \(g=vh/(m+rv)\pmod\ell\) is rich.
This fractional map is injective off its pole. Since \(P>\ell/6\), the
interval offers a fixed positive proportion of \(\ell\) choices, whereas
only \(o(\ell)\) are lost. The integer \(v\) is a full unit because
\(v<P\). In multiplier \(v/A_g\), the two actual heights are \(v,rv+m\).

Put \[
y_0=\min\!\left(c,\left\lfloor\frac\ell4\right\rfloor,
                    \left\lfloor\frac{m}{2r}\right\rfloor\right).
\] If \(a_g\ge m-ry_0\), use \(y_0\) exterior terms, \(m-ry_0-2\) low
lifts, and two rich lifts of total offset \(\ell-v-y_0\). The
correcting offset satisfies \(\ell-v-y_0\ge\ell/4\), because
\(v\le P/2\le\ell/2\) and \(y_0\le\ell/4\); it is also below \(\ell\).
Their weight is \(N\). Therefore \(ry_0=o(m)\). Since \(r=o(m)\), the
last floor cannot attain the minimum. Hence either \(cr=o(m)\), or
\(r\ell=o(m)\).

In the second case put \(M_0=\lfloor m/r\rfloor\), \(e=m-rM_0\). Choose
\(1\le j\le\ell\), and set \[
t=M_0+j,\qquad z=rt-m=rj-e.
\] Choose \(t\) coprime to \(N\) and \(g=th/z\pmod\ell\) rich. The
fractional map is injective off its pole. An interval of \(\ell<6P\)
consecutive integers contains at most six multiples of each prime. Thus
only \(O(1)\) choices are excluded, uniformly in this range, and the
required rich row exists. Both \(t,z\) lie in \((0,m)\). In chart
\(t/A_g\) they are actual heights, and \[
\bigl(e+r(\ell-j)\bigr)t+(M_0-\ell+j)z=\ell m.
\] The first coefficient is \(o(m)\), and the second is positive and at
most \(M_0\). Thus \(c\ge M_0\) gives a witness, proving \(c<M_0\) and
\(cr<m\).

\paragraph*{1.2 Low exterior count in a
row}

Let \(L_g\) count exterior positions of actual height \(r\) in row
\(1/A_g\), with \(2\le r\le m-2\). We prove \(L_g<5m/6\), uniformly.

In a dyadic bin \(H=2^j\le r<2H\) with \(t\ge\beta m/(j+1)^2\)
positions, the maximum multiplicity is \(\mu\le m/H\). The density
inequality \[
t^2\gg\mu(2H)L^3
\] holds with a power margin. The dense subset sum theorems give \[
d\le\frac{4\mu\sum r}{t^2}\le\frac{8m}{t}
\] and at least \(3t/4\) divisible terms whose divided sums contain
\([\lambda,W-\lambda]\), where \[
W\ge\frac{3tH}{4d},\qquad
\lambda\ll\frac{L\mu(2H/d)^2}{t}
        \ll_\beta\frac{HL^3}{d^2}.
\] Here \(d=O_\beta((j+1)^2)<P\), so \((d,m)=1\).

For \(H\le m/L^6\), choose \(1\le s\le d\) with \(sm\equiv2\pmod d\).
Once \(j\) exceeds a constant depending on \(\beta\), the target
\((sm-2)/d\) lies in the interval: \(\lambda=o(m/d)\) and
\(W/m\gg_\beta H/(j+1)^4\). For \(H>m/L^6\), choose
\(\ell/4\le s\le\ell/2\) in the same congruence class. Then
\(\lambda=o(\ell m/d)\) and \(W/(\ell m/d)\to\infty\). In either case
the actual sum \(sm-2\), plus two rich lifts of total offset
\(\ell-s\), gives \(N\).

Choose \(\beta\) small. All but \(m/100\) positions counted by \(L_g\)
then have bounded heights \(r\le R\), for an absolute \(R\). Discard
bounded types having fewer than \(10(R+1)^3+10\) copies, losing
\(O_R(1)\). If \(L_g\ge5m/6\), more than \(4m/5\) positions remain.
Divide their weights by their gcd \(d\le R\). At most one divided weight
is one; its stock is at most \(m/2\) because its original height is at
least two. The divided total exceeds \[
2(4m/5)-m/2=11m/10.
\] Bounded primitive weights of these stocks represent
\([R^2,W-O(R^3)]\). To see this, reserve enough copies to represent all
residues modulo a reference weight by shortest paths, then use its
copies as an interval and append unused weights. The reserve costs
\(O(R^3)\) in total weight. The target \((sm-2)/d\), with
\(1\le s\le d\) and \(sm\equiv2\pmod d\), is inside the interval. Two
rich lifts give the same contradiction. Thus \(L_g<5m/6\).

\paragraph*{1.3 Positions with no low
row}

If \(\ell\nmid r\), an exterior type is low in exactly one row. For
\(\ell\mid r\), group the remaining positions by \(h=y\pmod\ell\). In
row \(g=h/m\), their actual height is \(m+r\). Their number \(n_h\) is
\(o(m)\), uniformly: there are \(o(m/\ell)\) possible positive multiples
\(r\), each of stock at most \(m/r\le m/\ell\), and \(m\asymp\ell^2\).

A good row has \(a_g\ge m/20\). Its terms of the lowest lift and its \(L_g\) exterior
positions represent \([0,W_g]\), because all appended heights are
\(o(m)\), and \[
W_g\ge a_g+2L_g.
\] Let \(B_i\) be the sum of the \(i\) largest projected heights of the
\(n_h\) matched positions, with \(B_0=0\). For \[
0\le i\le\min\!\left(n_h,\left\lfloor\frac\ell2\right\rfloor\right)
\] freeness implies \(W_g+B_i\le m-3\). Indeed, whenever \(B_i\le m-2\),
take the \(i\) terms of heights \(m+r\), two rich lifts of positive
total offset \(\ell-1-i\), and a low sum \(m-2-B_i\). These would give
\(N\) if \(W_g\) reached that target. The inequality starts at \(i=0\);
the next increment \(r=o(m)<W_g\) preserves \(B_{i+1}\le m-2\), so
induction is valid.

At the final \(i\), one has \(B_i\ge n_h\): either all terms are
selected, or \[
B_i\ge\ell\left\lfloor\frac\ell2\right\rfloor>n_h
\] since \(n_h=o(m)\). Hence \(a_g+L_g+n_h\le m-3\). A bad row
contributes at most \[
m/20+5m/6+o(m)+1<m-1,
\] including its possible opposite singleton. A good row receives no
such singleton because its lift is present. All \(\ell-1\) rows
therefore contribute at most \((\ell-1)(m-1)\) nonmultiples of \(\ell\),
outside \(r=0\). The subgroup \(m\mathbb Z/N\mathbb Z\) adds at most
\(\ell-1\). The total is at most \((\ell-1)m\). At length \(N\),
however, the number of nonmultiples of \(\ell\) is at least \[
N-(m-1)=(\ell-1)m+1,
\] a contradiction.

Thus one class always misses a fixed positive fraction of the positions.
Since all nonunit positions number \(O(P^2)=o(N)\), a smaller fixed
positive fraction can be taken to consist of unit positions. This proves
the lemma.

\subsubsection*{2. A quantitative three-weight lattice
seed}

\paragraph*{Lemma 2.1. Boundedly many bad
ratios}\label{three:AA:ratios}

Let \(v\) and \(K\) be positive integers with \(v>K\). At most \(4K^2\)
unit residues \(z\pmod v\) admit a relation \[
 x+zy\equiv0\pmod v,\qquad
 (x,y)\ne(0,0),\quad |x|,|y|\le K.
\tag{AA.LS-1}\label{three:eq:AA.LS-1}
\]

\textbf{Proof.} For a unit \(z\), neither \(x\) nor \(y\) can be zero in
a nonzero relation, because \(v>K\). Fix \(0<|y|\le K\), and put
\(g=\gcd(y,v)\). Solvability requires \(g\mid x\). There are at most
\(2K/g\) nonzero eligible values of \(x\), and each congruence has at
most \(g\) solutions in \(z\). Thus this \(y\) costs at most \(2K\)
residues. Summing the \(2K\) possible \(y\) gives \(4K^2\). \(\square\)

\paragraph*{Lemma 2.2. An inexpensive three-weight
interval}\label{three:AA:interval}

Let \(K\ge100\), and let \(A\) be a set of more than \(4K^2\) distinct
integers in \([1,v-1]\), each coprime to \(v\). There exist \(a,b\in A\)
such that the positive weights \(a,b,v\), with at most \(v\) copies of
each, represent an integer interval of length at least \(v\) beginning
at \[
 F\le \frac{20v^2}{K}.
\tag{AA.LS-2}\label{three:eq:AA.LS-2}
\] All remaining copies of weights in \([1,v]\) can then be appended to
extend its right endpoint.

\textbf{Proof.} Fix \(a\in A\). Since multiplication by
\(a^{-1}\pmod v\) is a permutation, \hyperref[three:AA:ratios]{Lemma 2.1} supplies \(b\in A\) such
that \[
 ax+by\equiv0\pmod v,\qquad |x|,|y|\le K
\] has no nonzero solution. In particular \(a\ne b\). Define the full
rank lattice \[
 \Lambda=\{(x,y)\in\mathbb Z^2:ax+by\equiv0\pmod v\}.
\] Its determinant is \(v\), because \(a\) is a unit modulo \(v\). Let
\(u\) be its shortest nonzero vector in Euclidean norm, and write
\(\lambda=\lVert u\rVert\). Then \(\lambda>K\). Also \(\lambda^2\le4v\):
the usual square pigeonhole argument gives a nonzero lattice vector with
coordinates at most \(\lceil\sqrt v\rceil\), and here \(v>4K^2\) makes
the displayed bound immediate.

The shortest vector is primitive as an element of \(\Lambda\), so it
extends to a lattice basis \((u,w)\). Subtract an integer multiple of
\(u\) from \(w\) so that its component parallel to \(u\) has absolute
value at most \(\lambda/2\). Its perpendicular component has length
\(v/\lambda\). Hence \[
 \lVert w\rVert\le\lambda/2+v/\lambda\le3v/\lambda,
 \qquad \lVert u\rVert\le4v/\lambda.
\] Every point of the plane is within Euclidean distance at most \[
 \frac{\lVert u\rVert+\lVert w\rVert}{2}
 \le\frac{7v}{2\lambda}<\frac{4v}{K}
\] of \(\Lambda\). Put \(R=\lceil4v/K\rceil\). Thus the square
\([-R,R]^2\) meets every integer coset of \(\Lambda\). Translating the
square shows that \([0,2R]^2\) also meets every integer coset.
Equivalently, every residue modulo \(v\) has a representative \[
 ax+by,\qquad 0\le x,y\le2R.
\tag{AA.LS-3}\label{three:eq:AA.LS-3}
\]

These representatives lie in \([0,4Rv]\). Therefore every integer in \[
 [4Rv,4Rv+v-1]
\] is represented using at most \(2R\) copies of \(a\), \(2R\) of \(b\),
and \(4R\) of \(v\). Indeed first use \eqref{three:eq:AA.LS-3} for its residue, then
pad the nonnegative difference by copies of \(v\). Since \(v>4K^2\), we
have \(R\le5v/K\); the reserve in each selected type is at most
\(20v/K\le v\). Its start satisfies \eqref{three:eq:AA.LS-2}.

An interval with at least \(v\) consecutive integers remains an interval
after appending one available weight at most \(v\), because the interval
and its translate overlap or are adjacent. Repeating this for the
remaining positions proves the last assertion. \(\square\)

\renewcommand{\thesubsection}{\thesection.AB}
\subsection{The balanced case with a repeated larger prime}\label{three:balanced}
\begin{theorem}\label{three:bal:main}
For all sufficiently large primes $p$ and every prime $q$ with $p<q<2p$,
\[
                            I_1(pq^2)=pq^2 .
\]
Equivalently, given $pq^2$ integers there is a nonempty selection whose least positive representatives after one common multiplication by a unit modulo $pq^2$ sum to exactly $pq^2$.

\end{theorem}
The smaller prime divides the group order just once. A short relation modulo the larger prime squared can therefore have a denominator divisible by the smaller prime. The first lemma lifts such a relation directly. In the final counting argument, using the number of distinct packet weights keeps the starting point below the target throughout $q<2p$.

Write $\pi=q$ for the larger prime for the rest of the proof, so $n=p\pi^2$, $X=\sqrt n$, $L=\log(2n)$ and $m=n/p=\pi^2$. A free sequence is one for which no nonempty selection has sum of least positive representatives $n$ in any unit chart, that is, after one common multiplication by a unit. Let $c_x$ be the multiplicity of $x$. We argue by contradiction from a free sequence of length $n$. All estimates are uniform for $p<\pi<2p$.

\subsubsection*{The pair lemma for the square quotient}
Write $Q=\pi$ in this section, $M=Q^2$, $N=pM$. A fraction modulo $M$ is only required to have coordinates coprime to $M$.
\begin{lemma}\label{three:bal:pairnew}
In a free sequence let distinct units $x,y$ have at least $U,V$ copies, with $UV>N$ and $U,V\le\lceil M/2\rceil$. Set $r=y/x\bmod N$. At least one of the following occurs:
\begin{enumerate}
\item $r=v/d\bmod N$ with $d<N/U$, $v<N/V$;
\item $r=a/b\bmod M$ with $b<M/U$, $a<M/V$;
\item $r=\pm c/e\bmod pQ$ with $ce<2p$.
\end{enumerate}
All displayed coordinates are positive, reduced and units in their indicated modulus.
\end{lemma}
\begin{proof}
Whenever $ur=\pm w\bmod N$, $Q\mid u$ and $uw<2N$, also $Q\mid w$. After division, the coordinates have product $<2p$ and are units modulo $pQ$: divisibility of one by either prime would force divisibility of the other and a product at least $p^2$. Reduce to obtain alternative 3.

The least gap among the $V+1$ multiples $0,r,\ldots,Vr$ gives $dr=\pm v\bmod N$ with $d\le V$, $v\le N/(V+1)<U$ and $dv<N$. A factor $Q$ gives alternative 3. A factor $p$ gives a signed ratio modulo $M$ with $pb\le V$, $pa\le U$, $ab<M/p$ after division and reduction. If the full coordinates are units, cancel their ordinary gcd. For a positive full relation with $v\ge N/V$, choose $1\le i\le v$ with $di\equiv N\bmod v$. In chart $d/x$ the counts $i,(N-di)/v$ give the target and fit the stocks. Interchange the two types for the bound on $d$.

For a negative full relation take $1\le k\le d$ with $vk\equiv N\bmod d$, and $l=(N-vk)/d>0$. The pair gives $kr=l\bmod N$ and $vk+dl=N$. If $k$ is a unit there is a witness. A factor $Q$ gives alternative 3 by $kl<N$. Otherwise $p\mid k,l$. If $l>v$, use $k+d,l-v$, whose first coordinate is prime to $p$ and whose product is $<2N$. This gives a witness or alternative 3. If $l\le v$, divide by $p$ to get a positive projected relation of the same small sizes as above.

In either projected sign take an integer $R$ representing $r$ and write $bR=\pm a+tM$. When $p\mid t$ the relation holds modulo $N$, and both coordinates are full units because they are coprime to each other. For a positive relation apply the exact positive test above. For a negative relation $ab<M/p$, hence $3ab<N$. There are three positive choices $(k+jb,l-ja)$, $j=0,1,2$, obtained from the exact negative test with $d=b$, $v=a$. Each prime excludes at most one first coordinate, so a unit choice works.

Suppose now $p\nmid t$. We have $(t,bp)=1$ since $(a,b)=1$. For the negative sign choose $1\le k<bp$ with $tk\equiv1\bmod bp$. Then $l=(M-ak)/b$ is a positive integer since $pab<M$, and
\[
               kR-l=M(kt-1)/b\equiv0\pmod N.
\]
The identity $k(pa)+l(pb)=N$ uses available coefficients. The multiplier $k$ is prime to $p$. If $Q\mid k$, alternative 3 follows from $kl<N$; otherwise there is a witness. This single congruence modulo $bp$ remains valid when $p\mid b$.

For the positive sign, if $b\ge M/U$, choose $1\le k<bp$ with $tk\equiv-1\bmod bp$. Then $w=(M-ak)/b>0$, $kR+w=M(kt+1)/b\equiv0\bmod N$. We have $w\le U$, $k\le V$, $kw<N$, and $p\nmid k$. A factor $Q$ in $k$ gives alternative 3. Otherwise $(k,w)=1$ as their common divisors divide $M$, so the exact negative test applies. Apart from a witness or alternative 3, that test gives $k_0 r=l_0\bmod M$ with $0<k_0\le k/p<b$ and $0<l_0\le w/p<M/(pb)$. Hence $ak_0=bl_0$ as ordinary integers: they are congruent modulo $M$ and both below $M$. This contradicts $b\nmid k_0$. Reverse the original positive relation to exclude $a\ge M/V$; the reverse also remains nonexact. This proves the lemma.
\end{proof}

For fixed $y$ and a unit class $A\bmod M$, the first and third alternatives together account for at most
\[
          O\left(1+N^2/(UVM)+\log(2p)\right)                         \tag{*}
\]
lifts $x\in A$ with the indicated stock. In the full rectangle the primitive rays have a fixed slope modulo $M$, so successive rays cut off triangles of area at least $M/2$ and each fraction specifies $x$. For alternative 3, split denominators dyadically. Each rectangle has area $O(p)$ and the slope is fixed modulo $Q$, so it contributes $O(1)$ signed rays. A ray determines $x\bmod pQ$, which together with $A$ determines $x\bmod N$.

\subsubsection*{Individual classes modulo the larger prime squared}
Continue to write $Q=\pi$, $m=Q^2$, $N=n$. During the class estimates $N$ denotes the modulus and a local bin size may be denoted by $n$. By Lemma~\ref{gen:unitcap} and Theorem~\ref{aux:Bal:main}, every unit has stock $O(m)$ and every class modulo $pQ$ has $O(np^{-1/9}L^3)$ positions. Dividing by $p$ or $Q$ and lifting a unit multiplier from the corresponding subgroup gives at most $m-1$ multiples of $p$ and $pQ-1$ multiples of $Q$, by the prime-square and balanced-semiprime equalities. We now prove the same class bound modulo $m$.

\paragraph{A single class.} Suppose along an infinite family that one class contains $(1-o(1))N$ positions. Dropping the $O(m)$ nonunits, normalize it to $1\bmod m$. Its lifts with nonzero residue $g\bmod p$ are $A_g$, with stocks $a_g$ (use all such $g$, even with zero stock). At least three have stock $\ge p$ by the individual $O(m)$ cap. At each such lift choose another of stock $\ge p$. In chart $1/A_g$ it is $1+jm$, $j\ne0\bmod p$. Multiplication by $v=[j^{-1}]_p<p<Q$ gives heights $v,v+m$. The counts $m-(p-v)$ and $p-v$ give $N$, so every $a_g<m$. Consequently there is $\epsilon=o(1)$ for which all but $o(p)$ of the lifts have stock $\ge(1-\epsilon)m$. Call these rich. In any unit chart at most $o(p)$ of the offsets above the common projected height are not rich. Every $J$ with $p/5\le J<p$ is a sum of two positive rich offsets: among the $J-1$ ordered pairs only $o(p)$ fail. Equal indices have enough stock.

Consider exterior positions with $p\nmid x$, projected height $r\in[2,m-1]$, and residue $h\ne0\bmod p$. In row $1/A_g$ their height is $r+jm$ where $j=(h/g-r)/m\bmod p$. For $r=m-1$ the opposite lift must be absent, and at most one copy of a given such type occurs: choose $g$ with $j\le1$, use two copies and two rich lifts of offset sum $p-2-2j$. The number of these opposite positions is $o(p)$, at most one per missing opposite lift; charge it to that row. For any other $r$, among the $\gg p$ rows with $j\le p/4$ choose a rich one. If $a_g\ge m-r$, take one exterior, $m-r-2$ terms of the lowest lift, and two rich lifts of total offset $p-1-j$. This gives $N$, even if a chosen rich offset is zero. Hence $r< m-a_g\le\epsilon m$ uniformly.

\paragraph{Exterior stocks.} If a type of projected height $2\le r\le m-2$ has stock $c$, then $cr\le m$ for all sufficiently large members of the putative family. Choose $1\le v\le p/2$ making $g=vh/(m+rv)\bmod p$ rich. This map is injective off its pole; also $v<Q$ as $p<2Q$. In multiplier $v/A_g$ the lift has height $v$ and the exterior term has height $rv+m$, provided $rv+m<N$, which follows from $r=o(m)$. Put $y=\min(c,\lfloor p/4\rfloor,\lfloor m/(2r)\rfloor)$. If $a_g\ge m-ry$, use $y$ exterior terms, $m-ry-2$ terms of the lowest lift and two rich lifts of total offset $p-v-y$. Freeness forces $ry<m-a_g=o(m)$. The last term in the minimum cannot bind because $r=o(m)$. Hence either $cr=o(m)$ or $rp=o(m)$.

In the latter case write $M=\lfloor m/r\rfloor$ and $e=m-rM$. Choose $1\le l\le p$ and put $t=M+l$, $z=rt-m=rl-e$. Choose $t$ coprime to $Qp$ and $g=th/z\bmod p$ rich. The fractional map is injective off its pole, and among the $p$ choices at most two have $Q\mid t$. In multiplier $t/A_g$ the actual heights are $t,z$ (both are positive and below $m$). The identity
\[
       (e+r(p-l))t+(M-p+l)z=mp
\]
has first coefficient less than $rp=o(m)$ and second positive and at most $M$. Thus $c<M$, giving the claimed bound.

\paragraph{Counting the low exterior positions.} Write $L_g$ for the number of exterior positions of heights $2\le r\le m-2$ having actual height $r$ in row $1/A_g$. We show $L_g<5m/6$ uniformly, including rows with no available lowest lift. For $H=2^j$, let a bin $\mathcal B$ of such weights in $[H,2H)$ contain $n$ terms. If $n\ge\beta m/(j+1)^2$ for fixed $\beta>0$, its largest multiplicity is $\mu\le m/H$ (each low height is one type). Since $j=O(\log m)$, we have $n^2\gg\mu(2H)\log^3(2N)$. The dense subset-sum theorems \cite[Theorems 4.1--4.2]{BW} give an integer $b\le4\mu(\sum_{w\in\mathcal B}w)/n^2\le8m/n$ such that the multiples of $b$ divided by $b$ have at least $3n/4$ terms and realize an interval $[\lambda,\Sigma'-\lambda]$, where $\Sigma'$ is their total and
\[
     \Sigma'\ge3nH/(4b),\qquad
     \lambda\ll \frac{\log(2N)\,\mu(2H/b)^2}{n}
                \ll_\beta H\log^3(2m)/b^2.
\]
In particular $b=O_\beta((j+1)^2)<Q$, so $m$ is invertible modulo $b$. For $H\le m/\log^6(2m)$ take $1\le t\le b$ with $tm\equiv2\bmod b$. The target $(tm-2)/b$ is in the interval for $j$ above a constant depending on $\beta$: $\lambda=o(m/b)$ and $\Sigma'/m\gg_\beta H/(j+1)^4$. For $H>m/\log^6(2m)$ instead choose $p/4\le t\le p/2$ in that residue class. Here $\lambda=o(pm/b)$, and $\Sigma'/(pm/b)\gg_\beta H/(p\log^2 m)\to\infty$, since $m\asymp p^2$. In either case the actual low sum $tm-2$ together with two rich lifts of positive offsets summing to $p-t$ gives $N$. Hence bins past that constant have $n<\beta m/(j+1)^2$. Choosing $\beta$ small shows that all but $m/100$ low exterior positions in each row have heights bounded by an absolute constant $R$.

Discard also weights with fewer than $10(R+1)^3+10$ copies from the bounded part, losing $O_R(1)$ positions. If $L_g\ge5m/6$, more than $4m/5$ remain. Divide their distinct weights by their gcd $b\le R$. At most one becomes one and that stock is at most $m/2$. The divided total $W$ is at least $2(4m/5)-m/2=11m/10$. The divided weights realize every integer in $[R^2,W-O(R^3)]$. Indeed, for a reference weight $a$, reserve $a-1$ copies of every other weight. By a shortest additive path modulo $a$ these reserves represent each residue at weight at most $R^2$. All copies of $a$ give a common interval starting at $R^2$ of width at least $R$; all unreserved terms extend it. Now use $(tm-2)/b$ with $1\le t\le b$, $tm\equiv2\bmod b$, and two rich lifts as before. This proves the bound for $L_g$.

\paragraph{Positions missed by the low rows.} An exterior type with $p\nmid r$ is low in exactly one row. For $p\mid r$, collect all remaining positions of fixed residue $h$; in row $g=h/m\bmod p$ they have height $m+r$. Their number $n_h$ is $o(m)$ uniformly: there are $o(m/p)$ possible positive multiples $r$ since $r=o(m)$, each of stock at most $m/r\le m/p=O(p)$. Indeed $(m/p)^2=O(m)$ since $Q<2p$, so $o(m/p)$ choices of weight times $O(m/p)$ copies give $o(m)$.

A good row has $a_g\ge m/20$. Its terms of the lowest lift and $L_g$ exterior positions represent every integer from zero to their total weight $W_g$, since each appended height is $o(m)$. For the matched $n_h$ positions let $B_i$ be the sum of their $i$ largest projected heights, starting at $B_0=0$. We have $W_g+B_i\le m-3$ for $0\le i\le\min(n_h,\lfloor p/2\rfloor)$. Whenever $B_i\le m-2$, take the $i$ terms at height $m+r$ and two positive rich lifts with offsets summing to $p-1-i$. Their remaining target is $m-2-B_i$, giving the bound by freeness. This starts at zero and the next $r=o(m)<W_g$ preserves the premise. At the final $i$ one has $B_i\ge n_h$: if $i=n_h$ this follows from positivity, and otherwise $B_i\ge p\lfloor p/2\rfloor> n_h$, since $p^2\asymp m$ and $n_h=o(m)$. Hence $a_g+L_g+n_h\le m-3$. A bad row contributes at most $m/20+5m/6+o(m)+1<m-1$, including any opposite charge. Each of the $p-1$ rows thus counts at most $m-1$ positions. The class zero modulo $m$ adds at most $p-1$ positions by the project prime-order theorem, because it is the subgroup of order $p$. All nonmultiples of $p$ together number at most $(p-1)m$. But at length $N$ there are at least $N-(m-1)=(p-1)m+1$. Thus a fixed positive fraction of the positions always lies outside any one class modulo $m$.
\paragraph{Several classes.} Now put $D=\lfloor p^{1/3}/L^2\rfloor$. A unit class with at least three lifts of stock $\ge p$ has all stocks below $m$, by the same two-lift witness just given.
Suppose $D$ classes cover $(1-o(1))N$ unit positions along a family. Set $\tau=1/(DL)$, $H=\lceil\tau m/2\rceil$, $B_0=2DL$, $R=\lceil5DB_0^2\rceil$. Retain classes with unit mass at least $\tau N$, losing at most $N/L$. Since $m+p^2=o(\tau N)$, each has at least three stocks at least $p$ and all its unit stocks are $<m$. It has at least $\tau p/2$ different lifts at threshold $H$. Now $H^2>N$, $H\le m/4$ and
\[
           1+2N^2/(H^2m)+O(\log p)=O(D^2L^2+L)=o(\tau p).
\]
Thus (*) supplies a positive ratio of height $\le B_0$ between each two retained classes modulo $m$. Relative to one class choose fractions $f_i$, including $1$. Every $f_i/f_j$ equals its short ratio over the rationals because the two cross-products are $\le B_0^3<m$. All their coordinates are units modulo both $m$ and $p$.

For $t\in\mathbb F_p^\times$ put in row $t$ the lift of class $A_i$ whose residue modulo $p$ is $tf_i$. Omit stocks $<2R+2$, at cost at most $Dp(2R+2)=o(N)$. Each retained position occurs in one row. We use this elementary interval fact: for bounded positive integer weights of gcd one and maximum $a\le R$, each with stock at least $2R+2$, all integers in $[R^2,W-R^2]$ are subset sums, where $W$ is total weight. Modulo $a$, adjoin generators until their subgroup is full. For each index of enlargement $h_i$, reserve $h_i-1$ copies of its weight. These reserves represent every residue by successive cosets, and $\sum(h_i-1)\le\prod h_i-1=a-1$. Their total weight is at most $a(a-1)$. The copies of weight $a$ therefore yield a full interval from $a^2$ to $a$ times their stock, of width at least $a$. Appending all unreserved weights extends it through at least $W-a^2$. If $a=1$, all sums from zero to $W$ occur.

In a row of count $T\ge m/2$, take a pivot of stock $\ge m/(2D)$. Insert its other active classes until the least common denominator $b$ of their ratios to the pivot first exceeds $4D$, or until all are included. At every step $b\le4DB_0$, the integer weights $w_i=bf_i/f_{\rm pivot}$ are distinct, of gcd one, and at most $R$. Minimality of the common denominator implies the gcd assertion since the pivot weight equals $b$. The CRT multiplier $b/A_{\rm pivot}\bmod m$, $b/(tf_{\rm pivot})\bmod p$ gives these actual low heights. Each active class has alternative lifts of stock $\ge H>p$. Choose one of indices $j\ne0$ with $u=[j^{-1}]_p$ a unit, possible since $u<p<Q$. With $l=p-u$, the target $m-lw_i$ is at least $m-pR>R^2$. If $W\ge m+R^2$, the interval supplies this low sum. In the further multiplier $u$, adding $l$ copies of the alternative type gives $u(m-lw_i)+l(uw_i+m)=N$, with legal actual heights. We used $pR=o(m)$ and $R^2=o(m)$, since $R=O(Q/L^4)$. Hence $W<m+R^2$. A stop at $b>4D$ would give pivot weight exceeding $2m$ in total. Thus all active classes in the row have aligned weights as stated.

Every row has $T\le m+o(m)$. Since their total is $(1-o(1))N$, all but $o(p)$ rows satisfy $T=(1-o(1))m$ uniformly. At most one aligned weight equals one, so $W\ge2T-M_t$ for largest stock $M_t$. In all these rows $M_t=(1-o(1))m$. Apply (*) at the stock threshold $X=Y=\lceil m/2\rceil$. Then two distinct classes each with more than $O(\log p)$ lifts at this threshold would have ratio with both coordinates $<2$, an impossibility. All but one class together can account for at most $O(D\log p)=o(p)$ of the indicated rows. The remaining class has $(1-o(1))N$ unit positions, contrary to the one-class bound just proved. Thus these $D$ classes always miss at least a fixed positive fraction of the unit positions.

\subsubsection*{A power saving for an individual class}
Let $B=Q^{1/9}/L^3$ and suppose a class $A$ contains $N/B$ or more unit positions. Its stocks are $<m$ as above. With $X=\lfloor m/(3B)\rfloor$ there is a set $E\subset\mathbb F_p^\times$ of size $\gg p/B$ of coordinates with stock at least $X$. Reserve this class. We bound the short denominators for this class.

For a free sequence, the unit stocks $c_y$ satisfy
\[
              \sum_y\min(c_y,J)\ll (NJ)^{2/3}L^{5/2}
              \qquad(1\le J\le\sqrt N).                               \tag{**}
\]
For completeness, at level $h$ put $V=\lceil(N^2/h)^{1/3}\rceil$. In a given chart one cannot have $t=\lceil C L^{3/2}V^2/N\rceil$ distinct prime heights in $(V/2,V]$ of stock $h$ or more. With $h$ copies each, $ht^2/V\gg C^2 L^3$, every divisor at least two misses at least $h(t-1)$ positions, and the dense subset-sum interval \cite[Theorem 4.2]{BW} includes $N$: its lower endpoint is $O(LV^2/t)=o(N)$ and the total is $\gg L^{3/2}N$. If there are fewer than $ht$ positions the claim is automatic. Averaging over unit multipliers, the interval has $\gg V/L$ eligible prime heights since at most $Q,p$ are excluded. This gives $O(L^{5/2}(N^2/h)^{1/3})$ unit types at level $h$; summing gives (**).

Set $J=\lceil pB^3\rceil$. The mass of unit types with stock below $J$ is $o(N)$ by (**), since $J^2/N\ll Q^{-1/3}L^{-18}$. For any other type $y$ outside $A$ take $Y=\min(c_y,\lfloor m/4\rfloor)$. Then $XY>N$ and $Y\ge J$. Estimate (*) bounds the exceptional lifts of $A$ by $O(1+Bp^2/Y+L)=o(|E|)$. Lemma~\ref{three:bal:pairnew} consequently gives an assignment
\[
           y/A=s/a\pmod m,\qquad 1\le a\le4B,\quad 1\le s<m/Y .
                                                                         \tag{A}
\]
The types with $c_y\ge\lfloor m/4\rfloor$ have $s\le5$ and are set aside in $O(B)$ selected classes together with $A$. For each remaining type fix one assignment. It has $sc_y<m$ and $s<m/J<p<Q$ since $B\to\infty$ and $Q<2p$. In particular all the assigned numerators are visible in low rows. For denominator $a$ use charts $a/A\bmod m$, $t\bmod p$, $t\in\mathbb F_p^\times$. Each assigned type appears at actual height $s$ in exactly one such row. At most one type in a fixed row has a given height, so its total assigned low count is $O(mL)$.

\paragraph{Rows with available correcting terms.} Write $e_*=\lceil16B L^2\rceil$. For a fixed $a$ a row is good if for each $e\le e_*$, writing $k=(a,e)$, some $\ell$ satisfies
\[
  1\le\ell\le p/(2k),\quad (\ell,k)=1,\quad
  \ell a\equiv km\pmod e,\qquad a-mk/\ell\in tE\pmod p.              \tag{B}
\]
At most $O(Ba^2e_*^3L^2)$ rows fail. To verify this fix $e$ and impose $\ell(a/k)\equiv m\pmod{e/k}$ and $\ell\equiv1$ modulo the prime factors of $k$ not dividing $e/k$. All solutions in the resulting progression of modulus at most $e$ are coprime to $k$, since $e_*<Q$. There are $\gg p/(ke)$ such integers in the required interval. Their distinct images $a-mk/\ell$ give a set $C$ of size $\gg p/(ae)$ after removing zero. Every nonprincipal multiplicative character modulo $p$ has sum $O(\sqrt p L)$ on $C$: complete the sum on the progression segment in $\mathbb F_p$. The fractional linear argument is nondegenerate with a simple zero and pole, and \cite[(1.3)]{CPThree} bounds each nonzero linear additive twist by $O(\sqrt p)$. The zero-frequency twist is $O(1)$ by the projective permutation, and the interval has Fourier $\ell^1$ norm $O(L)$ in normalized coordinates. Multiplicative Parseval bounds the sum over $t$ of squared deviations of $|tE\cap C|$ from $|E||C|/(p-1)$ by $O(p L^2|E|)$. Thus at most $O(Ba^2e^2 L^2)$ rows miss $C$. Sum over $e$. Summed over $a\le4B$, the bad rows cost at most $O(B^7L^9 m)=o(N)$ positions.

\paragraph{Removing large numerators.} Put $R_1=B^2 L^3$. Select every class arising with $s\le 2R_1$, a total of $O(B+BR_1)=o(D)$ including the earlier classes. In a good row, group the remaining low positions into bins $H\le s<2H$ for $H$ a power of two. Here $H>R_1$ and $H\le m/J$. Bins with $n<m/(B L^2)$ terms together cost $O(N/L)$ over $O(BpL)$ bins. In a remaining bin the largest multiplicity is $\mu\le m/H$. The density condition $n^2\gg \mu(2H)L^3$ holds with power savings. By \cite[Theorems 4.1--4.2]{BW}, for some $e\le 4\mu\sum s/n^2\le8m/n\le e_*$, the multiples of $e$ divided by $e$ have at least $3n/4$ terms, and realize the full integer interval $[\lambda',W'-\lambda']$ with
\[
   W'\ge 3nH/(4e),\qquad
   \lambda'\ll \frac{L\,(m/H)(2H/e)^2}{n}
                 \ll \frac{BH L^3}{e^2}=o(m/e).
\]
Here $H\le m/J$ and $W'/(am/e)\to\infty$ by $H>R_1$, $a\le4B$. These inequalities retain the logarithmic density and almost-divisor margins in the cited reduction and interval theorems.

Use (B) with this $e$. The rich lift it specifies has actual height $a+jm$ with $j=-k/\ell\bmod p$. The integer $(km-\ell a)/e$ lies between $m/(2e)$ and $am/e$ since $pB=o(m)$; hence the bin represents $km-\ell a$ by its actual low heights. Choose $1\le u\le\ell$ with $uk\equiv p\pmod\ell$, taking $u=1$ at $\ell=1$. Set $z=(p-uk)/\ell$. Then $0<z<p$, $z=uj\bmod p$ and $u\le p/2<Q$. In this further unit chart the selected low heights simply scale by $u$, and the lift now has height $ua+zm<N$. Its stock $X$ exceeds $p$ and it lies outside the bin. The actual weight becomes
\[
                   u(km-\ell a)+\ell(ua+zm)=N.
\]
This contradiction eliminates all the large bins. Hence the selected $o(D)$ classes carry all but $o(N)$ unit positions, contradicting the preceding bound for $D$ classes. We have proved every class has unit mass $< N/B$ for sufficiently large $Q$. Adding the global $O(m)$ nonunits completes the square-class estimate.

\subsubsection*{Two quotient moduli}
Return to $X=\sqrt n$ and $m=n/p$. By Section~\ref{aux:Bal} and the preceding square-class estimate, the nonunits occupy $O(p^2)$ positions, every unit has stock $O(p^2)$, and each unit class modulo either $\pi^2$ or $p\pi$ has $O(np^{-1/9}L^3)$ positions. Also,
\[
 \sum_{x\in(\Z/n\Z)^\times}\min(c_x,V)\ll(nV)^{2/3}L^{5/2}\qquad(1\le V\le X).
\]
For two distinct units each with stock at least $h$, where $X<h\le\lfloor p^2/2\rfloor$, apply the two pair lemmas Lemma~\ref{aux:Bal:pair} and Lemma~\ref{three:bal:pairnew} to their ratio $r$. Together the alternatives are:
\begin{enumerate}
\item a positive reduced fraction modulo $n$, with both coordinates $<n/h$ and units;
\item a positive reduced fraction modulo some $M\in\{\pi^2,p\pi\}$, with both coordinates $<M/h$ and units modulo $M$;
\item for \emph{each} $M\in\{\pi^2,p\pi\}$ a signed fraction modulo $M$ whose positive coordinates are units modulo $M$ and whose coordinate product is $<8p$.
\end{enumerate}
Indeed, after discarding the full and either short positive alternative, each pair lemma gives its signed alternative in the other quotient.

For fixed $C$, let $\mathcal D_C$ denote the set of units $r\bmod n$ having a signed reduced representation $\pm a/d$ with $ad\le Cp$ and both coordinates units modulo the respective modulus, in \emph{each} quotient. For any prescribed $r\bmod\pi$ and either modulus, only $O_C(L)$ fractions occur. For one sign and $2^j\le d<2^{j+1}$ all reduced vectors lie in a rectangle of area $2Cp$. Distinct rays have determinants divisible by $\pi$, so the disjoint triangles between successive rays have area at least $\pi/2$. Summing over denominators and signs proves the claim. The two projections together determine $r\bmod n$. Consequently $|\mathcal D_C|\ll_C pL^2$. For fixed projection in one quotient, at most $O_C(L)$ full ratios in this set lift it.

\begin{lemma}\label{three:bal:intersection}
Let $M$ be either quotient. Fix a multiplicative box $A/2<a\le A$, $D/2<d\le D$ with $AD\le C_1p$. Choose a reduced fraction $a_0/d_0$ in the box. Among reduced positive fractions $a/d$ in the box with units as coordinates modulo $M$, at most $p^{1/2+o(1)}$ have ratio to the fraction representable by a signed fraction $\pm c/e\bmod M$ with $ce\le C_2p$ and both coordinates units. The constants $C_1,C_2$ are fixed.
\end{lemma}
\begin{proof}
There is an integer $t$ with
\[
                  ead_0\mp cda_0=tM .
\]
Here $|t|=O(1)$ since $M\ge p^2$, $AD=O(p)$ and $c,e=O(p)$. If $t\ne0$, then $c+e\gg p$ and $\min(c,e)=O(1)$. By reciprocal symmetry assume $e=O(1)$. Modulo $a_0$ we have $ed_0a\equiv tM$. Since $(a_0,d_0)=1$, this gives $O(1)$ choices for $a$ in its interval of length $O(a_0)$. Once $e,t,a$ are fixed, $d$ divides the nonzero integer $ead_0-tM$, whose absolute value is $O(p^2)$. It is nonzero since the product $cda_0$ is positive. Thus all such solutions cost $p^{o(1)}$ fractions. Reciprocation exchanges the two coordinates of the fraction as well and preserves the hypotheses.

For $t=0$ the reduced ordinary fraction $ad_0/(da_0)$ has coordinate product at most $C_2p$. Its ratio lies between $1/4$ and $4$, so both reduced coordinates are $O(\sqrt p)$. Put $g=(a,a_0)$ and $j=(d,d_0)$. The cancellation factor is exactly $gj$ since the two original fractions were reduced. Thus $(A/g)(D/j)\ll\sqrt p$ by the bound on $ad_0/(gj)$. There are $p^{o(1)}$ divisor pairs $g,j$, and at most $O(\sqrt p)$ possibilities for $(a/g,d/j)$ per pair.
\end{proof}

Here is a consequence used for very large stocks. If a set of unit types has, at each of its types, at most $E$ other members whose ratio falls outside $\mathcal D_C$, then its size is
\begin{equation}\label{three:bal:dense}
                          O(L^2(E+1))+p^{1/2+o(1)}.
\end{equation}
Fix one member. Discard its exceptions and partition the rest by sign and dyadic box of a fraction in the first quotient. Every occupied box has $AD\le4Cp$. In each box take a second member and discard its exceptions there. Lemma~\ref{three:bal:intersection} bounds the remaining first-quotient fractions. Relative to the first member each fraction has $O_C(L)$ admissible lifts. The two signs on the first pair cancel in the ratio to the second reference.

\subsubsection*{Concentration of multiplicities}
We use one form of the rectangle count from Appendix~\ref{mc}, recording its proof and the adjustment for either quotient. Let $M=n/\ell$, $\ell\in\{p,\pi\}$. Assume $H/p\to\infty$ and set $B=M/H\ge1$. Consider types of stock at least $H$ represented in this quotient by $z a/d$ in positive reduced coordinates $a\le A_0$, $d\le D_0$, with both coordinates units modulo $n$. If $A_0D_0=o(p)$ and $B D_0=o(p)$, their number is
\begin{equation}\label{three:bal:rect}
                 O(A_0D_0)+p^{1+o(1)}\sqrt B .
\end{equation}
The interval argument below will also use a version for larger rectangles, proved after the small-rectangle case.

Discard classes with at most two eligible lifts at cost $O(A_0D_0)$. Among the rest, place the actual types in rows $z'a/d\bmod n$ for the at most $\ell$ lifts $z'$ of $z$. Every occupied row uses a unit $z'$. Within a box distinct rational values give distinct projected residues since cross products are $O(p)<M$. Split each row dyadically in both coordinates. Choose a fraction, partition by the gcd of its numerator with each remaining numerator, include the fraction in each part and divide numerators by that gcd $g$. For successive members in a part use integer weights $w_i=d_* (a_i/g)/d_i$ with $d_*$ the current lcm of denominators. They are primitive: the first two divided numerators are coprime and any prime dividing $d_*$ misses a weight from a denominator of maximal valuation. This is the unit chart $d_* /(gz')$. The weights of a prefix are within a factor four of each other.

If their maximum $w=o(p)$ and $H\sum w_i\ge4M$, integer padding represents $[w^2,M]$. Shortest paths modulo $w$ and padding by $w$ first give $[w^2,w^2+w-1]$ using at most $w+1$ copies per type; the remaining copies extend the interval past $M$. At any participating height $w_i$ select an eligible alternative lift $w_i+jM$ for which $u=[j^{-1}]_\ell$ is a unit modulo $n$. There are two distinct alternatives, their inverses are distinct, and at most one integer in $[1,\ell-1]$ is a nonunit. With $l=\ell-u$ take the low target $M-lw_i$ and $l$ copies of the alternative. Their actual heights after multiplication by $u$ sum to $u(M-lw_i)+l(uw_i+M)=n$. The alternative types are disjoint from the prefix. Thus $H\sum w_i<4M$.

The first two weights are at most $A_0D_0=o(p)$, so their sum is $<4B$. On adjoining a member to a prefix whose maximum is $<4B$, the new maximum is at most $16BD_0=o(p)$. The same test forbids crossing $4B$. The final distinct positive weights thus number $O(\sqrt B)$. Summing over rows, boxes and divisor parts proves \eqref{three:bal:rect} in the small rectangle.
We need the following extension of the rectangle estimate in the proof of the interval lemma below. Here $H\asymp X/L^6$, $B=M/H$, $A_0D_0=O(p)$, $D_0\ll X/(p n^{.005})$ and every assigned fraction has $ad\le M/(2\ell)$. Under these hypotheses \eqref{three:bal:rect} still holds, with an additional $O(p)$ exceptional types if the coordinates are initially known to be units only modulo $M$. Indeed, a coordinate divisible by a prime factor of $n$ is $O(p)$ and the other coordinate is $O(1)$. This costs $O(1)$ fractions and at most $2p$ full lifts per fraction.

Discard the classes with at most two eligible lifts and form the same rows, dyadic boxes and numerator-gcd parts as above. In a box with denominator upper bound $D$ and divided numerator upper bound $A'$, it suffices first to show that only $n^{o(1)}$ distinct denominators occur in each part. Take prefixes starting with the fraction and one further fraction, with lcm $d_*$, primitive weights $w_i=d_*a'_i/d_i$, and $W=\sum_iw_i$. The first pair has $W\le 2A_0D_0=o(n/H)$. Suppose a first crossing $W\ge4n/H$ occurs. Before the last member the lcm was at most $8(n/H)D/A'$ because each rational value is at least $A'/(2D)$. On adjoining the new member the lcm grows by at most $D$, and all rational values in the box differ by at most a factor four. Thus $d_*\ll(n/H)D^2/A'$ and $W\ll(n/H)D$. In particular every weight is its actual positive height in this chart.

Choose $0\le h_i<d_i$ so that $S=\sum h_i w_i\equiv n\bmod d_*$. This is possible because the weights generate modulo $d_*$ and each has order dividing $d_i$. Then
\[
 S\le DW\ll nD^2/H=o(n),\qquad
 d_*(A')^2\ll(n/H)D^2 A'\ll n pD/H=o(n).
\]
Here $pD/H\ll L^6 n^{-.005}$. In packets of $d_i$ remaining copies, the divided weights are the integers $a'_i$ of gcd one. At $v=\max a'_i$, shortest paths modulo $v$ and padding give $[v^2,v^2+v-1]$ using at most $v+1$ packets per type. Every remaining packet extends the interval. They are available since $D(v+2)=O(p)=o(H)$. The full-weight endpoint exceeds $n$ because the packets left even after those reserves have total weight at least $(1-o(1))HW\ge (4-o(1))n$. The divided target $(n-S)/d_*$ is therefore attained, contradicting freeness. At exhaustion $W<4n/H$ implies $d_*\le WD<n$, so the distinct denominators divide a single integer below $n$.

For one fixed denominator the types in a row are positive distinct numerators in a unit chart. Divide by their common gcd. If their number is $t\ge10$ and maximum $v$, then $v\le M/(2\ell)$ and $v^2\le M$, since $n/\ell^3<4$. The integer padding bound recalled below (Kneser's theorem) starts the interval at $\lceil2v/t\rceil v\le M/5+v<M/2$. This uses $O(v+1)=o(H)$ copies per type. If $H\sum_i w'_i\ge4M$ for these normalized numerator weights $w'_i$, the interval extends past $M$. An alternative lift of any participating weight with an admissible inverse digit then works as above, since $M-(\ell-u)w'_i\ge M/2$. Hence $t(t+1)/2\le\sum w'_i<4M/H$, or $t<10$. The total over the divisor parts, distinct denominators and rows gives $O(A_0D_0)+p^{1+o(1)}\sqrt{M/H}+O(p)$ as required.

\begin{proposition}\label{three:bal:stocks}
In a free sequence of length $n$, all but $o(n)$ positions are units of stock between $X/L^6$ (rounded down) and $\lceil XL^8\rceil$.
\end{proposition}
\begin{proof}
For the upper tail consider dyadic bands $H\le c_y<2H$ beginning at $\lceil XL^8\rceil$. Set $h=\min(H,\lfloor p^2/2\rfloor)$, $R=n/h$. We have $h\asymp H$ by the earlier individual cap. At a fixed type of this band the number of partners in the full positive alternative is $\ll R/L^{12}$. More explicitly, the denominator-grouping proof in Appendix~\ref{mc}, \S3 gives
\[
 \ll L^3\{(m/h)^2+R^3/n+n^{o(1)}R^{3/4}\}.
\]
The grouping uses $m=n/p$ as its cutoff: a denominator group with dyadic scales $P,Q$ and occupancy between $t$ and $2t$ builds an interval of endpoint $\ge (Qh+tPh)/8$; groups with $Qh+tPh\le100m$ cost $O((m/h)^2)$ each. Otherwise its Farey order $\lceil4n/U\rceil$ is below $p$, so every multiplier in that test is a unit. The residue-class count of Appendix~\ref{mc} uses only coprimality of the full coordinates with $n$. Dividing the displayed terms by $R$ before the logarithms gives $O(p/h)$, $n/h^2\ll L^{-16}$ and $n^{o(1)}R^{-1/4}$, respectively.

If $h\le p^{2-1/50}$, the ratios in $\mathcal D_8$ cost $O(pL^2)=o(R/L^{12})$. For a positive tight quotient alternative apply \eqref{three:bal:rect} with $A_0=D_0=B=M/h$. These coordinates are $<p$ and $B^2=O(p/L^{16})$. Here $B\gg p^{1/50}$. Since $R=\ell B$, the two terms of \eqref{three:bal:rect} are $o(R/L^{12})$. In particular the whole band has $O(1+R/L^{12})$ members.

If $h>p^{2-1/50}$ then the positive tight fractions have coordinates $O(p^{1/50})$. At each type they cover $O(p^{2/50})$ classes in each quotient. Their total mass, by the individual class bounds, is $\ll n p^{2/50-1/9}L^3$. Dividing by $h$ bounds their number by $o(R/L^{12})$. Thus the hypotheses of \eqref{three:bal:dense} apply with $E\ll R/L^{12}$. Since $R\gg p$, the resulting band has $O(R/L^9)$ members. In both regimes multiplication by $2H$ and summation over $O(L)$ bands gives $O(n/L^8)$ upper-tail positions. The capped multiplicity inequality at $V=\lceil X/L^6\rceil$ bounds the low tail by $O(n/L^{3/2})$, and the nonunits contribute $O(p^2)$.
\end{proof}

\subsubsection*{Frequent units and integer sums}\label{three:bal:integersec}
Put $J=\floor{X/L^6}$, $J_0=\floor{J/1000}$, and let $A$ consist of the units with $J\le c_x\le\lceil XL^8\rceil$. In the rest of the proof retain only these types. Write $n^{o(1)}$ for uniform subpower factors. By Proposition~\ref{three:bal:stocks},

\begin{equation}\label{three:bal:mass}
           \sum_{x\in A}c_x=(1-o(1))n,\qquad |A|=Xn^{o(1)}.
\end{equation}
An interval $[F,U]$ is represented if every integer in it is a sum of actual positive heights of some of its assigned positions in one chart. If a coefficient $i$ represented in this chart is used at positive height $k$ with $ki\le n$, each contributing positive height scales without wraparound. This allows subsequent changes of chart whenever the final target is $n$.

We recall the integer padding argument of Section~\ref{sec:interval}. Let $b$ distinct positive weights of gcd one have maximum $v$. Modulo $v$ their images contain zero and generate the group. With $h=\lceil2v/b\rceil$ every residue is represented in at most $h$ summands. Indeed if the $h$-fold sumset had a proper stabilizer $K$, the weights occupy at least two of its cosets, and $|C+K|-|K|\ge b/2$. Kneser's theorem gives size at least $|K|+hb/2\ge v$. Padding by $v$ gives $[hv,hv+v-1]$ with at most $h+1$ copies per weight. Each further copy extends the right endpoint by its weight. The case $v=1$ is immediate. For a set of $b$ offsets of gcd one in $[0,W]$ containing both endpoints, with $d=\lceil 2W/(b-1)\rceil$, every integer in $[dW,(k-d)W]$ is a sum of exactly $k$ offsets if $k\ge2d$. Use at most $d$ terms for its residue modulo $W$, pad with $W$ to the target, and fill the remaining places with zeros.

\subsubsection*{When a Farey denominator is a nonunit}
For the following uses of a negative relation, suppose $dx=-v\bmod n$ with coprime unit coordinates, $dv<n$, and $2d<p^2$. Choose $1\le k\le d$ with $vk\equiv n\bmod d$ and write $l=(n-vk)/d>0$. Thus $kx=l\bmod n$. Any positive pair
\[
                   (k+jd,l-jv),\qquad j=0,1,2,
\]
whose first coordinate is a unit produces $n$ with coefficients $v,d$ in those two directions, whenever these coefficients are available. Three positive pairs guarantee a unit: each prime excludes at most one of the three first coordinates. If $l\le v$ and the first pair fails, it gives a positive ratio modulo $n/\ell$ of coordinates at most $d/\ell,v/\ell$ for the prime $\ell\mid k$. If $v<l\le2v$ and both positive pairs fail, they fail at different primes. Dividing each congruence by its prime gives $x\in\mathcal D_{16}$: the undivided products are at most $4dv<4n$, and $4n/\ell^2<16p$. In each failure its first coordinate is at most $2d<p^2$, so after division the denominator is a unit modulo $n/\ell$ and the numerator is one as well. Ordinary common divisors can be removed. This two-prime obstruction also satisfies $n=vk+dl\le3dv$. We refer to these observations as the negative-relation test.

\begin{lemma}\label{three:bal:reset}
Suppose $[F,U]$, $U<n$, is represented using at most $\lfloor J/2\rfloor$ positions of each type, with $1\le F\le U/100$. Write $w=U/X$. If $w\ge n^{.005}$, some unit chart puts at least $w n^{-o(1)}$ types of $A$ in one dyadic band of positive heights at most $F$.
\end{lemma}
\begin{proof}
Set $H=\lfloor J/2\rfloor$, $D=\lceil 10n/U\rceil$, $R=2n/H$. Every tested type has $H$ positions outside the represented interval. For a unit of height $x$ in its chart, take the two neighbors of $x/n$ in the Farey sequence of order $D<n$. Their positive remainders $z=dx-an$ and $y=bn-ex$ satisfy $ez+dy=n$, $d+e>D$. The smaller of $z,y$ is at most $n/(d+e)$. The products $dz$ and $ey$ have product at most $n^2/4$. If the smaller remainder is $z$ and $dz>n/2$, then $ey<n/2$ and $y<n/d<2z$; the reversed case is identical. We obtain a signed relation $q x=\pm v\bmod n$ with
\[
                     q\le D,\qquad v\le 2n/D\le U/5,
                     \qquad qv\le n/2 .
\]
If the denominator $q$ is divisible by a prime $\ell\mid n$, divide the congruence by $\ell$ and reduce. The resulting fraction modulo $M=n/\ell$ has $ad\le M/(2\ell)$, $d\le D/\ell$. The divided denominator is a unit of $M$ since the original denominator is $<p^2$ and divisible by only one prime exactly once. The numerator is a unit of $M$ by the congruence. The rectangle extension accounts for any coordinate not a full unit. In rectangles of ratio 1.03 there is $A_0D_0=O(p)$ and $D_0\ll X/(pw)$ with $w\ge n^{.005}$. The extension of estimate \eqref{three:bal:rect}, with its product condition, costs $n^{5/12+o(1)}=o(|A|)$ types over all signs, rectangles and primes. The exponent follows from $\ell\asymp n^{1/3}$ and $M/H=n^{1/6+o(1)}$.

Otherwise reduce the full relation in unit coordinates. For a negative fraction with $v\ge F$, the coefficient $v$ lies in $[F,U]$ and there are $q\le H$ exterior copies. Apply the negative-relation test with $d=q$. As $qv<n/2$, we have $l>v$. Apart from a witness, the ratio is in $\mathcal D_{16}$, costing $O(pL^2)=o(|A|)$ types in this fixed chart. For a positive fraction with $v\ge n/H$ choose $i\in[F,F+v-1]$ with $qi=n\bmod v$. We have $i\le U$ and $qi\le DF+qv<n$. Use coefficient $i$ at height $q$ and $(n-qi)/v\le H$ exterior copies at height $v$. Thus each remaining full type has a signed fraction with numerator below $F$ in the negative case and below $n/H$ in the positive case.

We count the positive assignments with numerator greater than $F$. Take dyadic upper bounds $P,Q$ and group denominators with between $t$ and $2t-1$ numerators, $t$ a power of two. In chart $q$ times the interval chart, use $q[F,U]$ and $q-1$ copies of one numerator $v$ with $(v,q)=1$. These represent $[q(F+v),qU]$ by first filling the residue modulo $q$. Here $U\gg R$, $H\gg D$ with power margins, so the width exceeds $P$. Append remaining copies of all group numerators of that denominator, obtaining $F'\le 2QP$, $F'\le U'/2$, $U'\gg QU+tPH$. We have $F'<n$ since $DR=o(n)$; hence $U'<n$. If $QU+tPH\le 1000m$, the entire group costs $O((m/U)(m/H))$ types (if nonempty both upper bounds are positive constant multiples of at least one). Otherwise one may take $U'\ge(QU+tPH)/8>100m$.

For these latter groups the one-exterior-type argument of Section~\ref{sec:interval} applies at $n$ since all denominators up to $D'=\lceil4n/U'\rceil$ are below $p$. Explicitly, for an exterior height $x'$ let $z'=d'x'-a'n>0$, $y'=b'n-e'x'>0$ at its two Farey neighbors of order $D'$. If $y'<F'$ there is a small negative remainder. If $F'\le y'\le U'$ the identity $e'z'+d'y'=n$ gives a witness. Otherwise $d'<n/U'$, $e'>3n/U'$, $z'<U'/3$. For $z'>2n/H$ put $i=\lceil(y'-U')/z'\rceil$ and use $(e'+id')z'+d'(y'-iz')=n$. Here $y'-iz'\in[F',U']$ and $e'+id'<2D'+n/z'\le H$. Thus some $1\le s\le D'$ gives a signed remainder of size at most $\max(F',2n/H)$.

Fix a type $a/b$ in the group. For each $q\ne b$ its exterior copies are disjoint from the new interval. The test gives $sqa\pm bz''=kn$, with
\[
 s\le S=C\min(D/Q,R/(tP)),\qquad |k|\ll 1+bQP/n .
\]
Indeed $sqa\ll DR$, $bR\ll DR$ and $|z''|\le\max(2QP,R)$. For $q=b$ use $s=1,k=0$ in the congruence modulo $b$. For fixed $s$, $(s,b)$ divides $k$ and each such $k$ gives at most $(s,b)$ residue classes for $q\bmod b$. Each class occurs at most twice in the dyadic interval. Since $\sum_{s\le S}(s,b)\le S\tau(b)$, the number of types in the group is
\[
 \ll D^2R/n+\tau(b)\min(tQ,tD/Q,R/t)
 \ll D^2R/n+\tau(b)R^{1/2}D^{1/4}.
\]
Use $tS\ll R/P$, $bQ\ll D^2$, $t\le P$, and the trivial bound of $Q$ denominators. The last inequality follows by two geometric means. The sum over $O(L^3)$ groups is $o(|A|)$: the first term is $Xn^{o(1)}/w^2$, the second at most $n^{3/8+o(1)}$, and the small groups cost $n^{1/3+o(1)}$. The remaining $\gg |A|$ types have numerator at most $F$ in absolute value. Group by signed denominator and dyadic numerator. There are $O(DL)$ possibilities, yielding the claimed number in one unit chart.
\end{proof}

\subsubsection*{Components and short intervals}
\begin{lemma}\label{three:bal:forbid}
No subset of $A$ has, in one unit chart, primitive positive heights of maximum $W$ in $[n^{.01},n^{.32}]$.
\end{lemma}
\begin{proof}
The padding argument, even using shortest paths of length at most $W-1$, gives an interval with $F_0\le 2W^2$, $w_0=U_0/X\ge W n^{-o(1)}$, using at most $\lfloor J/2\rfloor$ copies per type. Use only the unused copies of $W$ if desired for the latter bound. Then $F_0/U_0=o(1)$ and $F_0<n$. In general take the band supplied by Lemma~\ref{three:bal:reset}, of size $b\ge w n^{-o(1)}$. Divide its heights by their gcd (a unit). The new maximum $v$ satisfies $b\le v\le F$, and all heights exceed $v/2$. Using at most $\lfloor J/2\rfloor$ copies per type, padding gives $F'\le 3v^2/b$ and $w'=U'/X\ge b v n^{-o(1)}$ whenever $\lceil2v/b\rceil+1\le J/4$. The new interval is built afresh. In particular
\[
 F'\le n^{o(1)}F^2/w,\qquad w'\ge w^2 n^{-o(1)},\qquad
 F'/w'\le n^{o(1)}F/w^2 .
\]
On the first pass the reserve is $O(Wn^{o(1)})$, $F_1\le W^3 n^{o(1)}<n$, and $F_1/w_1\le n^{o(1)}$. On later passes the reserve is $n^{o(1)}$, $F'/w'\le n^{o(1)}$, and while $U<n$ we have $F'\le Xn^{o(1)}<n$. All finite passes have $F/U<1/100$ and $w\ge n^{.005}$. The exponent of $w$ starts at least $.01-o(1)$ and at least doubles up to $o(1)$ errors, so within seven passes $U\ge n$. This gives the target.
\end{proof}

Join two types of $A$ when their ratio has a positive rational expression of height at most $n^{.01}$ (height is the maximum of its two coordinates, with unit denominator). All pairs along a path have such a ratio. Multiplying two consecutive short expressions gives height at most $n^{.02}$, and Lemma~\ref{three:bal:forbid} forces its reduced height below $n^{.01}$. The short ratios are consistent as ordinary rationals since both cross products in a triangle are at most $n^{.03}<n$. In one component divide every rational coordinate by the largest, obtaining positive fractions at most one with denominators at most $n^{.01}$. Starting with the coordinate one, increase the common denominator by successive lcms. A first crossing of $n^{.01}$ gives primitive integer heights of maximum between $n^{.01}$ and $n^{.02}$, excluded by the lemma. Thus a component has a unit label $b$ with its types of the form $b\lambda_x$, with distinct positive $\lambda_x\le n^{.01}$ of gcd one.

Two distinct labels have no signed unit fraction of height at most $n^{.29}$. Such a fraction gives a ratio between chosen types of height at most $n^{.30}$. A positive ratio is ruled out by Lemma~\ref{three:bal:forbid} or joins the components. For a negative coprime ratio $-v/q$, the identity $vk+ql=n$, $1\le k\le q<p$, $l>0$ gives a legal chart and sufficient stocks $v,q<J$. In particular labels are distinct. Put $n_b=\sum_{x\text{ in }b}c_x$; then $n_b\le Xn^{.01+o(1)}$. Reserve $J_0$ copies of each member. Padding the positive $\lambda_x$ with at most $n^{.01}+1$ additional copies per type and then appending the rest gives component $b$ every coefficient in an integer interval $[f_b,M_b]$ with
\begin{equation}\label{three:bal:cap}
      f_b\le 2n^{.02},\qquad M_b\ge .998n_b,\qquad M_b\ge J/2 .
\end{equation}
Every coefficient used at a positive label height with product at most $n$ lifts to its physical positions. Components use disjoint positions.

\begin{lemma}\label{three:bal:windows}
In every unit chart $[1,2X]$ contains at most $n^{.14}$ members of $A$ and at most $n^{.14}$ labels. The interval $[1,X n^{.012}]$ contains at most $n^{.26}$ labels. Every translated interval of span $2X$ contains at most $n^{.34}$ members of $A$.
\end{lemma}
\begin{proof}
If the first assertion fails, take one type per counted label if necessary. Some dyadic band has $b\ge n^{.14-o(1)}$ types of heights $\le 2Xn^{.01}$. Divide by their gcd and write $v$ for the new maximum. The reserve $O(v/b+1)$ fits. With half the stock per type we obtain $F\le3v^2/b<n$, $w=U/X\ge bv n^{-o(1)}$, and $F/U\ll v n^{o(1)}/(X b^2)=o(1)$. Under freeness $U<n$, so $v\le X n^{o(1)}/b$. Lemma~\ref{three:bal:reset} gives a band of $b'\ge bv n^{-o(1)}$ types up to $F$. Its required reserve is $O(v n^{o(1)}/b^2+1)\ll J/4$. The new start is at most $O(v^3n^{o(1)}/b^3)\le X^3n^{o(1)}/b^6<n$, while the endpoint is at least $X(b')^2n^{-o(1)}\ge X b^4n^{-o(1)}>n$. For the wider interval, a violation gives $b\ge n^{.26-o(1)}$ types of maximum $v\le X n^{.022}$ in a dyadic band after normalization. Already $3v^2/b<n$, $2v/b+2<J/4$, and $X b^2n^{-o(1)}>n$.

For the translated bound we give the affine argument of Section~\ref{sec:local} with its unit checks. Suppose $s>n^{.34}$ types lie in an interval of span $2X$. Put $B_0=\lceil100L\rceil$, $r=\lceil s/(100B_0)\rceil$ and $Y=\sqrt{nr}/100$. Any $r$ types in $[1,Y]$ suffice: after dividing their gcd, padding with maximum $v\le Y$ starts at most at $2Y^2/r+Y<n$, its reserve is $O(Y/r+1)=o(J)$, and the unused total exceeds $Jr(r+1)/4>n$.

If an interval crosses zero, choose a sign to put at least half its elements in $[1,2X]$. Otherwise divide the gcd of the ordinary coordinate differences whenever it exceeds one, shrinking the span. This divisor is a unit: if divisible by either prime, an interval of span $2X$ could hold at most $1+2X/p<s/2$ such types. After this change a wrap again finishes the proof. At a stage with primitive differences, endpoints $x_1,x_2$, span $W$ and $s'\ge s/2$ types, put
\[
 d_0=\lceil2W/(s'-1)\rceil,\qquad D=\lfloor(6/5)\sqrt{n/W}\rfloor .
\]
We have $d_0W\le 30n/s<Y/100$, $D\le2\sqrt{n/s}<p$, since $.34>1/3$. All positive Farey denominators here are units.

For a reduced $a/d$ of order $D$ strictly between $x_1/n$ and $x_2/n$, if $dW\le Y$, the signed distances $dx-an$ put at least $r$ types in $[1,Y]$ in one chart. If $an/d$ is at least $d_0W/d$ from both endpoints, the exact-length offset padding represents $an-dx_1$ by exactly $d$ offsets. The selected heights sum to $an$. Here $d\ge2$; choose $v$ with $0<|v|\le d/2$ and $va=1\bmod d$. The new heights $n/d+v(x-an/d)$ are positive because $d^2W<2n$, and sum to $n$. The multiplier $v$ is a unit. In the central case $d\ge 2d_0$ follows from the two margins.

All crossings are therefore close to an endpoint. Trim through the last left crossing and back to the first right crossing. The trimmed sets each have fewer than $r$ types since their distances in the corresponding signed unit chart are at most $d_0W<Y$. The endpoint neighborhoods have width less than $W/100$ by $dW>Y$. The remaining interval lies in a single Farey gap; its endpoints have denominator $n$ when scaled by $n$. Restart if its span $W'$ is less than $.9W$ or if its differences permit gcd division. Such a restart shrinks the span by at least a factor $.9$, so at most $B_0$ stages occur and at least $s/2$ types are retained.

In a surviving gap $a/d<b/e$, take the smaller of the midpoint heights $dx-an$ and $bn-ex$. It is at most $n/(d+e)\le n/(D+1)$ by the Farey identity. In that chart let $u,v$ be the least and greatest remaining height, $t=d$ or $e$ the step. Then $v-u=t W'$, $(u,t)=1$, and $uv\le((u+v)/2)^2\le25nW/36$. If $v\le Y$ we are done. Otherwise for the $s''\ge s/2$ retained types put $d'=\lceil2W'/(s''-1)\rceil$. The offsets $(x-u)/t$ have primitive differences, so exact-length padding attains $n$ whenever
\[
 ku=n\bmod t,\qquad (n+td'W')/v\le k\le(n-td'W')/u,\qquad k\le J.
\]
These two endpoints ensure $k\ge2d'$ whenever an integer between them is used. The interval width is $tW'(n-d'(u+v))/(uv)>t$ because $W'\ge .9W$, $d'(u+v)<n/20$ (use $d'\ll W/s+1$, $u+v\le2\sqrt{nW}$ and $W\le2X$). Its first integer of the required residue class is at most $n/Y+d'+t+1<J$ since $v>Y$, $tW'\le v$ and $t\le 2\sqrt{n/s}$. This proves the translated bound.
\end{proof}

\subsubsection*{Counting full positive relations}
\begin{proposition}\label{three:bal:partners}
Fix a label $b$. Consider reduced positive unit relations $c/b=v/q\bmod n$ between distinct labels, oriented with
\[
           q\le v\le X,\qquad q\le .9M_c,\qquad v\le .9M_b .
\]
In dyadic bands $v\in(P/2,P]$, $q\in(Q/2,Q]$ there are at most $P n^{-.004}$ such $c$ for large $p$.
\end{proposition}
\begin{proof}
The reduced fraction for a ratio in this square is unique by cross multiplication. Write $V=X/P$. We have $P>n^{.29}$ by label separation. Group denominators with $t$ through $2t-1$ numerators as before, $t$ dyadic.

First suppose $P\ge n^{.46}$. Denominators $q\le n^{.01}$ cost at most $O(n^{.15})$ partners by the first window of Lemma~\ref{three:bal:windows}. For a larger $q$, multiply by $q/b$ and start with one partner $v$. In this chart the two labels have heights $q,v$. An interval starts at $F=q f_b+v(f_c+q)$ and ends at $U=qM_b+v(M_c-q)$. To see this, choose a coefficient of $c$ among $f_c,\ldots,f_c+q-1$ to meet the residue modulo $q$; this covers from $F$ to $qM_b+vf_c$. Its width $q(M_b-v-f_b)$ exceeds $v$. Extend by increments of $v$. The final width is $\gg vM_c$ since $q\le .9M_c$, $v\le .9M_b$ and $f_i=o(M_i)$. If $F\ge n$, then $qv\ge n-4Xn^{.02}$, hence both coordinates are $\ge X-4n^{.02}$. Discard all such pairs at a cost $O(n^{.04})$ per type. Group the rest anew. For each denominator append all other partners in its group: their initial costs $v_i f_i\ll Pn^{.02}$ fit inside the existing width $\gg PJ$. The width attained is $\gg tPJ$, with start $<n$ and end $<n$ by freeness. A reserved copy remains of each type of $A$. Consequently in chart $q/b$ the reflection of this interval is an empty arc of length $\gg tPJ$ for $A$.

Choose an integer $h\asymp tPJ$, with a sufficiently small fixed constant so that a translate of the triangular function $f=h^{-1}1_{[0,h-1]}*1_{[-h+1,0]}$ fits in each empty arc of the group. Necessarily $h<n/2$. Put $\alpha=h/n$, so $\alpha\gg t/(V L^6)$. Use normalized Fourier coefficients of $f$ and $S(k)=\sum_{x\in A}\exp(2\pi i k[xb^{-1}]_n/n)$. The coefficients $\widehat f(k)$ are nonnegative of sum one and $\widehat f(0)=\alpha$. Translation, inversion and Cauchy--Schwarz give
\[
          \alpha^2 |A|^2\le\sum_{k\ne0}\widehat f(k)|S(kq)|^2 .
\]
For centered $k\ne0$, $\widehat f(k)\ll1/(\alpha k^2)$. The nonzero multiples of either prime together cost $O(|A|^2/(\alpha p^2))=o(\alpha^2|A|^2)$ since $V\le n^{.04}$.
For unit $k$ the Fej\'er estimate gives
\[
                 \sum_{1\le q\le X}|S(kq)|^2\ll X |A| n^{.34}.
\]
Indeed majorize the $q$ range by twice the Fej\'er weights of length $2\lceil X\rceil+2$. On expanding the square, divide the distances from each point of $kA/b$ into one-sided intervals of width $1/\lceil X\rceil$ on the unit circle. Each contains at most $n^{.34}$ points by Lemma~\ref{three:bal:windows}; the kernel is $O(X/(1+i^2))$ on the $i$th such interval. Summing first over group denominators yields $O(n^{.34+o(1)}V^2/t)$ partners. Relative to $P$ this is $O(n^{-.16+o(1)}V^3/t)$. Summing in $t$ and including the discarded pairs proves the assertion throughout this range.

Now $n^{.29}<P<n^{.46}$. We have $t\le n^{.14}$ by the positive window. In chart $q/b$, pay the initial coefficients of $b$ and every partner of denominator $q$ in the group. Above these fixed terms all increments through the remaining capacities are allowed. For $q>1$ the numerators give at least $t/(1+P/q)$ distinct units modulo $q$. With zero adjoined these fill the group in at most $h\le\min(q-1,\lceil 2P/t\rceil)$ summands by the Cauchy--Davenport--Chowla addition theorem (each addition grows a proper sumset by at least the number of distinct nonzero units in this set). For $q=1$ take $h=0$. At cost at most $hP$ choose a residue; adding pivots of height $q$ gives $[hP,hP+P]$ above the initial costs. At most $2P+1$ pivot increments and $h$ increments per numerator suffice. They cost $o(J)$ per label. Append further increments to obtain
\[
 F\ll n^{.02}(q+tP)+\min(qP,3P^2/t),\qquad U\gg J(q+tP).
\]
Here $F<n$, $F/U=o(1)$ by the $qP$ bound and $P=o(J)$, and $U<n$ under freeness. Since $U\gg JP\gg m$, every Farey denominator in the one-exterior test of Lemma~\ref{three:bal:reset} is below $p$. Its $J_0$ reserved copies yield for each $x\in A$ a nonzero $s$ with
\[
 |sq|\le R=CXL^6Q/(tP),\qquad
 |\langle sqx/b\rangle_n|\le Z=C(XL^6+n^{.02}tP+P^2/t).
\]
Brackets here indicate the centered remainder. Take $B_1=n^{.01}$. There exists $x\in A$ for which the lattice $\{(r,z):z=rx/b\bmod n\}$ has no nonzero point in the centered rectangle of half-sides $RtB_1/P,ZtB_1/P$. The first side is $\ll n^{.22+o(1)}<p$, the second is $o(X)$: bound its three terms by $n^{.5+.14+.01-.29+o(1)}$, $O(n^{.02+.28+.01})$, and $O(n^{.46+.01})$. Nonzero first coordinates in this rectangle are units and each rules out at most $2n^{.14}$ choices by the positive window. Their total is $o(|A|)$. There are no nonzero axis points.

For that $x$ the larger rectangle of half-sides $R,Z$ contains $O(1+RZ/n+P/(tB_1))$ lattice points. Scale it to the unit square. Its lattice determinant becomes $n/(RZ)$; its minimum length is greater than $tB_1/P$. Lines parallel to a primitive shortest vector of length $l$ have spacing $n/(RZl)$, and points on any line have spacing $l$. This proves the count by multiplying the two line and point bounds (if $l>3$ only the origin occurs). Each eligible $q$ divides a nonzero $|r|=|sq|$ at a counted point, with at most $n^{o(1)}$ divisors. The partner count divided by $P$ is therefore
\[
 \ll n^{o(1)}\{t/P+tRZ/(nP)+1/B_1\}
 \ll n^{o(1)}\{t/P+1/P+n^{.02}t/X+P/X+1/B_1\}.
\]
Summing over $O(L)$ groups preserves a saving of at least $n^{-.004}$. This completes the proof.
\end{proof}

\subsubsection*{Fractions between heavy labels in each quotient}
\begin{lemma}\label{three:bal:heavybox}
Fix $M=n/\ell$ for $\ell\in\{p,\pi\}$, $1.3X\le T\le X n^{.011}$, a sign and a unit label $b$. Among labels with $n_c\ge T$, at most $p^{1+o(1)}$ satisfy
\[
       c/b=\pm a/d\pmod M,\qquad
       1\le d\le a\le T/\ell,\qquad ad\le K,\qquad K=n/\ell^2,
\]
with reduced unit coordinates.
\end{lemma}
\begin{proof}
Split both coordinates into geometric intervals of ratio $\rho=1.01$ with upper endpoints $A_0,D$. In an occupied box $D\le\rho\sqrt K$, $A_0D\le\rho^2K$, and $A_0\le \rho T/p<n^{.19}$. The sign is absorbed into the fraction. For every lift $z$ of the signed distinguished class modulo $M$, collect the full labels $c=z a_i/d_i\bmod n$ assigned to this box. Any eligible label can be assigned a representation and appears in just one row for that representation. Fractions in each box have product bounds guaranteeing uniqueness modulo $M$ by cross multiplication. In a single row no two fractions have the same denominator: their ratio would have full height at most $A_0<n^{.29}$, contrary to label separation. The numerators are distinct as well: equal numerators give a full ratio of height at most $D<n^{.29}$.

Fix a fraction in the row, denote its numerator by $a_0$, and group the other fractions by $g=(a_i,a_0)$. Include the fixed fraction in each nonempty group, write $a'_i=a_i/g$, $A'=A_0/g$, and start the list with the fixed fraction and one other member. Its first two numerators are coprime. Let $d_* $ be the lcm of all denominators so far, and set
\[
           w_i=d_* a'_i/d_i,qquad W=\sum_i w_i .
\]
The weights are primitive by the valuation argument used for \eqref{three:bal:rect}. They are full label heights in chart $d_* /(gz)$ whenever $W<n$. The first pair has $W\le2A_0D=o(X)$.

Suppose that appending a $k$th member gives the first $W\ge .82X$, $k\ge3$. Before this step the lcm was $d_{\rm old}$ and each rational value $a'_i/d_i$ was at least $A'/(\rho D)$. Thus
\[
 d_*\le Dd_{\rm old}< \frac{.82\rho X D^2}{(k-1) A'},\qquad
 \frac{d_*(A')^2}{n}<\frac{.82\rho^4}{k-1}\frac{K^{3/2}}{X} .
\]
Here $D^2 A'\le\rho^3K^{3/2}$ and $K^{3/2}/X=n/\ell^3<4$. Also $W\ll DX$: when the new member is added the lcm grows by at most $D$, and the largest and smallest rational values in the box differ by at most $\rho^2$. All these label heights are therefore actual positive representatives.

Start each component at $f_i$. Choose further counts $0\le h_i<d_i$ so that $\sum_i (f_i+h_i)w_i=n\bmod d_*$. Every residue is attainable since the weights generate modulo $d_*$, and each has additive order dividing $d_i$. The total initial weight is at most $(2n^{.02}+D)W=o(n)$. For each $i$ we may add up to $K_i=\lfloor(M_i-f_i-h_i)/d_i\rfloor$ packets of $d_i$ label units; their weights after division by $d_*$ are $a'_i$. We have $M_i\ge.998 T\ge1.297X$ and $D A'\ll p=o(X)$, so $K_i\gg A'+1$ uniformly with a factor tending to infinity. Put $v=\max_i a'_i\le A'$. If $k=3$, then $d_*\le D^3$ and $d_*v^2\le D(A'D)^2=O(p^{5/2})=o(n)$. Use the ordinary shortest-path reserve for an interval starting at $v^2$. If $k\ge4$, the $k$ divided numerator weights are distinct and of gcd one. In the modulus $v$, the integer padding estimate of Section~\ref{three:bal:integersec} starts the interval at $\lceil2v/k\rceil v$ using at most $v+1$ packets per type. Now
\[
 \frac{d_*\lceil2v/k\rceil v}{n}
 \le \frac{2(.82)\rho^4}{k(k-1)}\frac{n}{\ell^3}
           +O(D^2/X)<.58
\]
for large $p$. This follows from the lcm bounds above and $k(k-1)\ge12$. Thus in both cases the start, including the initial residue cost, lies below $n$.

Appending the unused packets gives a full-weight endpoint at least
\[
      \sum_i (M_i-f_i-h_i-d_i(v+2))w_i
      \ \ge\ (1-o(1))(.998)(1.3) X W>1.05n .
\]
Thus the divided target $(n-\sum(f_i+h_i)w_i)/d_*$ lies in the interval. The realized coefficients belong to $[f_i,M_i]$ and lift using disjoint components to a witness. This contradiction rules out the first crossing.

On exhausting the list, $W<.82X$ implies $d_*\le X D<n$, since even one rational value is at least $1/D$. Every distinct denominator divides this one integer. Hence a group has only $n^{o(1)}$ members. The divisor classes and geometric boxes likewise cost $n^{o(1)}$. Summing over at most $\ell\le2p$ rows proves the estimate.
\end{proof}

\subsubsection*{Large components and signed multiples}
\begin{lemma}\label{three:bal:heavy}
The components of mass $n_b\ge1.3X$ carry $o(n)$ positions.
\end{lemma}
\begin{proof}
Fix one dyadic band $T\le n_b<2T$ beginning at $1.3X$. We have $T\le X n^{.011}$ for large $p$. For every pair of its labels let $r=c/b$. The smallest circular gap among $0,r,\dots,\lfloor X\rfloor r$ has length $<X$. It gives $qr=\pm v\bmod n$, $q,v\le X$, $qv<n$. If the denominator has a prime divisor $\ell\mid n$, divide by $\ell$ and reduce to get a projected fraction of product $\le n/\ell^2$ and coordinates $\le T/\ell$. Both divided coordinates are positive and at most $T/\ell<p$, so they are units modulo $n$. Orient the smaller projected coordinate as denominator and apply Lemma~\ref{three:bal:heavybox}. Otherwise reduce the full fraction.

For any full negative relation under consideration the two coordinates $d,v$ are at most $\max(X,T/2)$. Provided both coefficients meet the component starts, apply the negative-relation test. A single failed pair with $l\le v$ gives a positive projected fraction satisfying Lemma~\ref{three:bal:heavybox}: its product is at most $dv/\ell^2<n/\ell^2$, and its coordinates after division are at most $T/\ell<p$. Two failed pairs give a member of $\mathcal D_{16}$, of which there are $O(pL^2)$ per type. Otherwise there is a witness.

For a positive reduced fraction whose coordinates are both $\le 2n/T$, retain the full positive relation. If $v>2n/T$, choose $1\le v'\le v$ with $qv'=n\bmod v$ and set $q'=(n-qv')/v\in(0,T/2)$. Then $q'r=-v'\bmod n$ and $q'v'<n$ since $v'\le v$. When $q>2n/T$, instead choose $1\le q'\le q$ with $q'v=n\bmod q$ and put $v'=(n-q'v)/q<T/2$. Again $q'r=-v'\bmod n$ and $q'v'<n$. These congruences use only that the original $q,v$ are units. If a prime $\ell\mid n$ divides one of $q',v'$, divide both by $\ell$ and apply Lemma~\ref{three:bal:heavybox}; otherwise reduce and use the negative test.

All initial or complementary negative coordinates fit the upper capacities, since $\max(X,T/2)\le .9(.998)T$. If a coefficient falls below its $f_i$, orient that small coordinate as denominator. It is at most $2n^{.02}$, and the numerator is at most $T$. The wider window of Lemma~\ref{three:bal:windows} in the corresponding negative chart bounds the number of these partners per label by $O(n^{.02+.26})$. For retained positive fractions orient with larger coordinate as numerator; the capacities satisfy the $.9$ conditions above. Proposition~\ref{three:bal:partners}, summed over dyadic boxes with $P\le4n/T$, gives at most $O(L(n/T)n^{-.004})$ such partners per label. The other pairs have been assigned, in one orientation, to the $p^{1+o(1)}$ projected partners per label. If there are $s$ labels in the band, counting its $s(s-1)/2$ unordered pairs implies
\[
        s\ll 1+L(n/T)n^{-.004}+n^{.28}+p^{1+o(1)} .
\]
Multiplying by $2T$ and summing over $O(L)$ bands costs $o(n)$ since $T\le X n^{.011}$. This proves the claim.
\end{proof}

\begin{proof}[Proof of Theorem~\ref{three:bal:main}]
For each light component, form the two lists $\pm i b$ for $1\le i\le K_b=\lfloor\min(.9M_b,.68X)\rfloor$. Their total length before deletion is $S_0=2\sum_b K_b$, with the sum over the light components. These components carry $(1-o(1))n$ positions. Since $K_b\ge(.68/1.3)n_b-1$ and there are at most $|A|=Xn^{o(1)}$ labels,
\[
 S_0\ge \left(\frac{2(.68)}{1.3}-o(1)\right)n.
\]
Deleting indices divisible by $p$ or $\pi$ removes at most $(1/p+1/\pi)S_0=o(n)$ entries, since $S_0\le2X|A|=n^{1+o(1)}$. The remaining lists of units therefore have total length $S>1.04n$ for all sufficiently large $p$.

A same-sign coincidence between labels yields a full positive relation by canceling an ordinary gcd which is a unit modulo $n$. Orient it as in Proposition~\ref{three:bal:partners}. At fixed $P,Q$ each partner costs at most $2K_b/P$ coincidences per sign. Thus the total of such pairs is $O(L^2 n^{-.004}\sum_b K_b)=o(n)$. For an opposite-sign coincidence the reduced coordinates are within their upper capacities and their product is at most $.68^2n<n/2$. If both coefficients meet their starts, the negative-relation test yields a member of $\mathcal D_{16}$ with reduced coordinate product at least $n/3$, since $l>v$. There are $O(pL^2)$ such partners per label, and each gives only $O(1)$ coincidences, as its greater coordinate is at least $\sqrt{n/3}$. Their total is $O(|A|pL^2)=o(n)$. Otherwise one coefficient is below its component start. Orient it as denominator. There are $O(n^{.02+.14})$ such partners per label by the first positive window, since the numerator is at most $X$. The greater coordinate exceeds $n^{.29}$ by separation, so at most $O(X/n^{.29})$ multiples occur per pair. Over all labels this costs $O(|A|n^{.16}X/n^{.29})=o(n)$. Within one label there are no coincidences since $2K_b<n$. Passing from the lists to their union loses at most the number of unordered coincident pairs. This yields more than $n$ distinct residues, a contradiction.

Finally $n-1$ copies of $1$ have no nonempty zero sum even before choosing a chart, since a unit has additive order $n$. This proves sharpness.
\end{proof}

\endgroup

\appendix
\section{An initial multiplicity bound}\label{app:coarse}
\begin{lemma}\label{lem:coarse}
If a length-$p$ sequence is free, its maximum multiplicity is less than $11p^{2/3}$.
\end{lemma}
\begin{proof}
Maximize $M<p$ over subsequences and multipliers for which the subsequence has positive total weight $M$ and represents every integer in $[0,M]$. A single type in a suitable multiplier shows that $M\ge\max c_x$. Suppose $M\ge11p^{2/3}$ and fix a maximizing subsequence. Write $k=\floor{p/M}$, so $p\ge1024k^3$. There is at least one exterior term, since $p$ positions have positive total at least $p$. A height at most $M+1$ would extend the interval or reach $p$, and a height at least $p-M$ would complete to $p$. Thus every exterior height lies in $[M+2,p-M-1]$. Thus $M<p/2$, $2\le k<p$ and $kM<p$.

For each exterior term take the Farey neighbors $a/b<x/p<c/d$ of order $k$. Put $z=bx-ap$, $y=cp-dx$. Then $dz+by=p$ and $b+d\ge k+1$. At least one of $z,y$ is at most $M$, since $(k+1)M>p$. Assign the term to a positive group at $b$ with label $z$ if $z\le M$, and otherwise to a negative group at $d$ with label $y$. Each label is coprime to its denominator. Denominator one is impossible by the range of $x$.

In a negative group at $d$, suppose $d$ labels $y_i$ agree modulo $d$, with common class $r$. Choose $1\le l<d$ such that $lr\equiv p\pmod d$. In multiplier $l$ the corresponding actual heights are $(p-ly_i)/d$, positive since $kM<p$. Their sum is $p-lj$, where $j=\sum_i y_i/d$ is an integer at most $M$. Use a representation of $j$ from the maximizing subsequence. This gives $p$, so all negative groups together have fewer than $k^3$ positions.

In a positive group at $d$ write $W_d$ for the total of its labels. We have
\begin{equation}\label{eq:groupweight}
                         W_d<p-M .
\end{equation}
If there are fewer than $d-1$ terms this follows from $dM<p$. Otherwise, among any $d-1$ terms one can select a sum congruent to $p$ modulo $d$. Indeed each label generates $\Z/d\Z$, so adding a choice between zero and that label grows every proper subsum set by at least one. The selected weight is at most $(d-1)M<p$. If it reaches $p-dM$, complete it to $p$ with the original subsequence in multiplier $d$. While it is smaller, append disjoint nonempty packets of zero sum modulo $d$, of length at most $d$. Such a packet exists among any $d$ remaining terms by the partial sums argument. Its weight is at most $dM$, so the first crossing of $p-dM$ would again give $p$. At termination the selected weight is less than $p-dM$ and at most $d-1$ unused terms remain. This proves \eqref{eq:groupweight}.

Take $Y=32k$. Then $2Yk^2<p$ and $kY\le M$. Discard the negative groups, the positive labels larger than $Y$, and any remaining group at $d$ with fewer than $d-1$ positions. By \eqref{eq:groupweight} the number of discarded positions is
\begin{equation}\label{eq:discard}
               E<k^3+k^2+kp/(Y+1)<2k^3+p/32 .
\end{equation}
Order the surviving denominators $d_1>\dots>d_s$, and let $D_i=\lcm(d_1,\ldots,d_i)$, $D_0=1$, $\gamma_i=D_i/D_{i-1}$. For any prefix with final lcm $D$, consider the integer weights $Dy/d_i$ of its positions. Every residue modulo $D$ can be obtained with weight at most
\begin{equation}\label{eq:prefix}
                 DY\sum_i (\gamma_i-1)/d_i .
\end{equation}
In fact the subgroup generated through group $i$ has size $D_i$. Each position from group $i$ generates the quotient of order $\gamma_i$ by the previous subgroup. Choosing among $\gamma_i-1\le d_i-1$ positions represents any prescribed quotient class by the same growth argument. Work backwards through the groups.

If some $D_i$ first exceeds $k$, write $L_0=D_{i-1}\le k$, $d=d_i$ and $D=D_i\le L_0d$. The earlier part of the sum in \eqref{eq:prefix} is at most $(L_0-1)/d$, since $\sum_{h<i}(\gamma_h-1)\le \prod_{h<i}\gamma_h-1$. The last part is at most one. Choose residue $p$ in \eqref{eq:prefix}. Its weight is at most $L_0Y(L_0-1+d)\le2Yk^2<p$. Since $DM>p$, the original subsequence supplies $(p-\text{weight})/D$ in multiplier $D$. This is a unit as every prime factor of $D$ is at most $k<p$. We obtain the target. Thus the lcm $D$ of all surviving groups is at most $k$.

In multiplier $D$ the retained original subsequence has total $DM<p$ and the other retained weights are $Dy/d_i$. From \eqref{eq:prefix} start with a selection of their weights in class $p\bmod D$ and total at most $DY(D-1)<p$. Append packets of at most $D$ positions summing to zero modulo $D$ as above. Each packet weighs at most $D^2Y\le DM$. A crossing of $p-DM$ would give the target. When fewer than $D$ positions remain, the total retained weight, including the original subsequence, is therefore less than $p+k^2Y$. If no exterior group survived, the same upper bound holds directly. At most $M$ retained positions have height one, by maximality of $M$. Thus the retained weight is at least $2(p-E)-M>3p/2-2E$. Together with \eqref{eq:discard} and $p\ge1024k^3$ this contradicts the upper bound $p+32k^3$.
\end{proof}

\section{Concentration in residue classes at cube order}\label{ci}
Put $N=p^3$, $m=p^2$, $L=\log(2p)$ and $D=\lfloor p^{1/3}/L^2\rfloor$. Assume a free sequence of length $N$. The equality $I_1(p^2)=p^2$ proved in Section~\ref{square} bounds the number of nonunits by $m-1$: divide these terms by $p$ and lift the multiplier. The subgroup of multiples of $m$ likewise contributes at most $p-1$ positions by Theorem~\ref{th:main}. Every unit has multiplicity less than $11N^{2/3}$. Indeed the argument of Section~\ref{square} for the initial complete interval applies verbatim: for $M\ge11N^{2/3}$ the order $\lfloor N/M\rfloor$ is below $p$, every nonzero height has reduced denominator at least $p$, and the largest proper divisor of $N$ is $p^2<M$.

\begin{proposition}\label{ci:prop}
More than $cN$ unit positions lie outside any union of $D$ classes modulo $m$, for some absolute $c>0$. Every single class contains $O(Np^{-1/9}L^3)$ positions.
\end{proposition}
\begin{lemma}\label{ci:gap}
No class modulo $m$ contains $(1-o(1))N$ positions along a family of free length-$N$ sequences with $p\to\infty$.
\end{lemma}
\begin{proof}
Suppose such a family exists. Normalize its dominant unit class to $1\bmod m$. Its lifts are $A_s=1+sm$, $s\in\mathbb F_p$, with stocks $a_s$. There are at least three stocks $\ge p$, by the $O(m)$ bound. At any such lift $A_s$ take another $A_i$ with stock $\ge p$. In the multiplier $v/A_s$, where $1\le v<p$ and $v(i-s)=1\bmod p$, the two heights are $v,v+m$. Using $m-p+v,p-v$ copies gives $N$. Thus all $a_s<m$. Some $\epsilon=o(1)$ has $a_s\ge(1-\epsilon)m$ except for $o(p)$ indices, by averaging the deficits. Call these lifts rich. In every unit multiplier the $p$ offsets of the distinguished class are permuted. Every $J<p$ with $J\ge p/5$ is a sum of two positive rich offsets, because $J-1$ ordered positive pairs are possible and only $o(p)$ are disallowed. Coincident indices have sufficient stock.

Write each term not divisible by $p$ outside the distinguished class as $y=r+im$, $2\le r<m$, $p\nmid r$. In row $1/A_s$ its height is $r+jm$ with $j=i-rs\bmod p$ in $[0,p-1]$. For $r=m-1$, its opposite lift must be absent, and there is at most one copy: make $y$ low, take two copies and two rich lifts with offsets summing to $p-2$. Charge each such singleton to its absent opposite lift, at most one per absent row. For $2\le r\le m-2$, choose a rich row with $j\le p/4$. If it had $a_s\ge m-r$, one copy of $y$, $m-r-2$ terms of the lowest lift and two rich lifts of total offset $p-1-j$ would sum to $N$. Hence $r=o(m)$ uniformly.

\emph{Exterior stocks.} For each such $y$ of stock $b_y$ we have $r b_y\le m$. Here are the details because the kernel of the projection has order dividing $m$. Choose $1\le v\le p/2$ for which $s=(i-1/v)/r\bmod p$ is rich; the map is injective. In multiplier $v/A_s$ the heights are $v,rv+m$. Put $h=\min(b_y,\lfloor p/4\rfloor,\lfloor m/(2r)\rfloor)$. If $a_s\ge m-rh$, use $h$ exterior terms, $m-rh-2$ terms of the lowest lift and two rich lifts of total offset $p-v-h$. Thus $rh=o(m)$ uniformly. The last floor cannot bind, so either $rb_y=o(m)$ or $rp=o(m)$. In the latter case put $M=\lfloor m/r\rfloor$, $e=m-rM$. For $1\le l\le p$ put $t=M+l$ and take $s=(i+1/t)/r\bmod p$. Excluding the multiple of $p$ leaves a rich $s$, by injectivity. Multiplier $t/A_s$ gives heights $t,z=rt-m=rl-e$, both positive and below $m$. Now
\[
  (e+r(p-l))t+(M-p+l)z=N .
\]
The first stock required is $o(m)$ and the second is positive and at most $M$. Freeness forces $b_y<M$.

\emph{Counting each row.} Let $L_s$ count low exterior terms of projected heights $2,\ldots,m-2$ in row $1/A_s$. Uniformly $L_s<5m/6$. In a bin $H=2^j\le r<2H$ with $n\ge\beta m/(j+1)^2$ terms the maximum stock is $\mu\le m/H$. Thus $n^2\gg\mu(2H)L^3$ with a power margin. By \cite[Theorems~4.1--4.2]{BW} some $d\le4\mu\sum r/n^2\le8m/n$ gives at least $3n/4$ multiples of $d$, whose divided subset sums cover $[\lambda,W-\lambda]$, where
\[
     W\ge 3nH/(4d),\qquad
     \lambda\ll L\mu(2H/d)^2/n\ll_\beta HL^3/d^2 .
\]
Here $d\ll_\beta(j+1)^2<p$. For $H\le m/L^6$ choose $1\le t\le d$ with $tm\equiv2\pmod d$. For all $j$ larger than a constant depending on $\beta$, $(tm-2)/d$ lies in this interval: $\lambda=o(m/d)$ and $W/m\gg_\beta H/(j+1)^4$. For $H>m/L^6$ choose $p/4\le t\le p/2$ in the same congruence class. Now $\lambda=o(pm/d)$ and $W/(pm/d)\gg_\beta H/(pL^2)\to\infty$. In both cases add two rich lifts of total offset $p-t$ to the low sum $tm-2$. This contradicts freeness. Taking small fixed $\beta$, all but $m/100$ low exterior positions therefore have heights bounded by some absolute $R$. Discard the bounded heights of stock less than $10(R+1)^3+10$, losing $O_R(1)$. If $L_s\ge5m/6$, more than $4m/5$ remain. Divide their weights by their gcd $d\le R$. At most $m/2$ copies now have weight one, by $rb_y\le m$ and $r\ge2$. Their divided total $W$ exceeds $11m/10$. The divided subset sums cover $[R^2,W-O(R^3)]$: for a weight $a$ reserve $a-1$ copies of every other weight; shortest paths modulo $a$ give representatives of weight at most $R^2$. Copies of $a$ fill a common interval of width at least $R$, and all other unreserved terms extend it. Again use $(tm-2)/d$, $1\le t\le d$, and two rich lifts. This proves the row bound.

Write $P_0$ for the number of $p$-multiples and put $\Delta=\sum_s(m-a_s)$. A row with $a_s\ge m/20$ has its low subset sums covering $[0,W_s]$, since every appended exterior weight is $o(m)$. Two rich positive offsets in the distinguished class summing to $p-1$ imply $W_s\le m-3$. Since $W_s\ge a_s+2L_s$, its contribution $m-a_s-L_s$ is at least $(m-a_s)/2$. A row with $a_s<m/20$ has $m-a_s-L_s-1\ge m/12$ for large $p$, even paying for an opposite singleton. Every $p$-nonmultiple is now counted exactly once, using the assigned row for the singletons. Summing at length $pm$ gives
\begin{equation}\label{ci:def}
                  \Delta/12\le P_0\le m-1 .
\end{equation}
In particular more than $3p/4$ indices have $a_s\ge m-64p$. In any fixed unit base chart $v$ ($1\le v<m$), the lifts $v/A_s$ send $A_s$ to $v$ and $A_{s+j/v}$ to $v+jm$. For any prescribed offset $j$, we can make both these stocks at least $m-64p$ since the two sets of allowable indices intersect. All $p$-multiples keep the same height as $s$ varies.

\emph{Bounding $P_0$.} Apart from the subgroup $m\Z/N\Z$, write the $p$-multiples as $p t+i m$ with $1\le t\le p-1$ and $0\le i<p$. In the base chart $v=1$ take one such term and $b=m-pt\ge p$ lifts, raising one lift by $(p-1-i)m$. Whenever $pt\ge64p$ the guaranteed stocks suffice and the total is $N$. Thus $t<128$ for every occurring type.

Each individual type has stock less than $p$. Here $B=(pt+im)/p=t+ip$ is a unit modulo $m=p^2$. Let $1\le v<m$ represent $B^{-1}\bmod m$ and write $v=kp+h$ with $0\le k<p$ and $1\le h<p$. The term now has height $p$. Take $p$ lifts at base height $v$, raising one by $(p-k-1)m$ if $k<p-1$, and add $p-h$ copies of the term. Their total height is $pv+(p-k-1)m+(p-h)p=p^3=N$, proving the stock bound.

Fix $i\ne0$ and let $1\le z<p$ satisfy $zi=-1\bmod p$. In base chart $v=p-z$ the terms of that label have actual heights $vpt+m$ for large $p$. If a selection of $j\le z$ such terms has $128\le T=\sum t\le255$, then $b=m-pT$ is positive and at most $m-64p$. Take $b$ lifts and raise one by $(z-j)m$. The weight is
\[
              v(m-pT)+vpT+jm+(z-j)m=N .
\]
Thus if $z\ge128$, fewer than $128$ terms can have that label: take the first partial sum reaching $128$ among $128$ terms. The $O(1)$ smaller labels contribute $O(p)$ in total since each has fewer than $128$ possible $t$ and each stock is $<p$. The same individual bound applies to $i=0$, and the subgroup of multiples of $m$ adds at most $p-1$. Consequently $P_0=O(p)$.

By \eqref{ci:def}, $\Delta=O(p)$. All $p$ lifts of the distinguished class now have at least $m-O(p)>p$ copies. In each row $1/A_s$ one can reserve $p-1$ occurrences of height $m+1$. The remaining target is $m-p+1$. Therefore $a_s\le m-p$ for every $s$, implying $\Delta\ge p^2$. This contradiction proves the lemma.
\end{proof}
\subsection{Two stocks and two projections}
\begin{lemma}\label{ci:pair}
Let $x,y$ be distinct units with stocks at least $X,Y$, where $XY>N$ and $X,Y\le\lceil m/2\rceil$. Put $r=y/x\bmod N$. In a free sequence at least one of the following holds, with positive reduced coordinates which are units for their indicated modulus.
\begin{enumerate}
\item $r=v/d\bmod N$ with $d<N/X$, $v<N/Y$.
\item $r=a/b\bmod m$ with $b<m/X$, $a<m/Y$.
\end{enumerate}
\end{lemma}
\begin{proof}
The least circular gap among $0,r,\ldots,Yr$ gives $dr=\pm v\bmod N$ with $1\le d\le Y$, $0<v\le N/(Y+1)<X$, $dv<N$. If $p\mid d,v$, divide by $p$ and reduce to obtain a signed relation modulo $m$ of denominator $b\le Y/p$, numerator $a\le X/p$, and $ab<m/p$. The divided coordinates are at most $\lceil p^2/2\rceil/p<p$ for large odd primes. Otherwise the original exact relation reduces to coprime unit coordinates.

For a positive exact relation $dr=v$ in the stated initial rectangle with $dv<N$, if $v\ge N/Y$ take $1\le w\le v$ with $dw=N\bmod v$. Height $d$ is used $w\le X$ times, and height $v$ is used $(N-dw)/v$ times, a positive integer at most $Y$. Reverse the roles for the other bound in alternative 1. For a negative exact relation choose $1\le k\le d$ with $vk=N\bmod d$, $l=(N-vk)/d>0$. Then $kr=l\bmod N$. A unit $k$ gives $N$ with $v,d$ copies at heights $k,l$, respectively. In the remaining failure $p\mid k,l$. If $l>v$, replace the pair by $(k+d,l-v)$, obtaining a unit chart. Hence the final failure gives $k\le d,l\le v$ both divisible by $p$. Division yields a positive relation modulo $m$ of the same small sizes and product $<m/p$ (use $kl<N$).

For a primitive negative projected relation $a+br=tm$, exactness gives the negative test with $b<p$, hence a witness. Otherwise choose $1\le k<pb$ with $ak=m\bmod b$, $tk=1\bmod p$. Then $l=(m-ak)/b>0$, $kr=l\bmod N$, and $kl<N$. The congruence $tk=1\bmod p$ makes $k$ a unit. In the chart $k/x$ take $pa$ copies of $x$ and $pb$ of $y$; their total is $p(ak+bl)=N$. For a positive projected relation write $br=a+tm$. If exact, use the positive test. If $p\nmid t$ and $b\ge m/X$, choose $1\le k<pb$ with $ak=m\bmod b$, $tk=-1\bmod p$. Then $kr=-w\bmod N$, $w=(m-ak)/b>0$, $k\le Y$, $w<m/b\le X$ and $kw<N$. Here $k$ is a unit and $(k,w)=1$, since a common divisor divides $m$. Apply the exact negative test. Its only remaining failure gives, after division by $p$, $k_0<b$, $l_0<m/(pb)$ and $k_0r=l_0\bmod m$. Thus $ak_0=bl_0$ as ordinary integers (both are below $m$), contradicting $b\nmid k_0$. Reversing the positive relation rules out $a\ge m/Y$ as well.
\end{proof}

Fix $y$ and a unit residue class $A\bmod m$. Among distinct lifts $x$ of $A$ the first alternative accounts for at most
\begin{equation}\label{ci:exceptions}
          1+2N^2/(XYm)+O(L)
\end{equation}
lifts at the indicated thresholds. In the first alternative the primitive vectors lie on a fixed slope modulo $m$. Consecutive real slopes bound disjoint triangles of area at least $m/2$ in a rectangle of area $N^2/(XY)$. An exact ratio determines $x$.
\subsection{A growing number of classes}
Suppose $D$ classes cover $(1-o(1))N$ units. Set $\tau=1/(DL)$, $H=\lceil\tau m/2\rceil$, $B_0=2DL$, $R=\lceil5DB_0^2\rceil$. Retain classes with mass $\ge\tau N$, losing at most $N/L$. Each has three stocks at least $p$ by the $O(m)$ bound, hence all its stocks are $<m$ by the first paragraph of Lemma~\ref{ci:gap}. At least $\tau p/2$ stocks reach $H$. Since $H^2>N$ and $O(1+D^2L^2+L)=o(\tau p)$, \eqref{ci:exceptions} supplies a positive projected fraction with coordinates at most $B_0$ between any two retained classes. Relative to a fixed reference class $A$ write these fractions $f_i$. Their pairwise quotients agree with the short fractions over the rationals, since the cross-products are $\le B_0^3<m$. All coordinates are units modulo $N$.

For each of the $p$ lifts $z$ of $A$, assign to its row the type $f_i z\bmod N$ of class $i$. These rows partition all retained types, since multiplication by each $f_i$ permutes the kernel. Discard stocks $<2R+2$, losing $O(DpR)=o(N)$. Positive weights of gcd one and maximum $a\le R$, each with stock at least $2R+2$, realize $[R^2,W-R^2]$ in subset sums, with $W$ their total. Indeed successive subgroup enlargements modulo $a$, of indices $h_i$, require $h_i-1$ reserved copies of the newly adjoined weight to represent all residues. At most $\sum(h_i-1)\le a-1$ copies are reserved. The largest weight then yields a common interval starting at $a^2$ of width at least $a$, which all unreserved terms extend through $W-a^2$.

In a row of count $T\ge m/2$, choose a pivot of stock $\ge m/(2D)$. Adjoin active classes until the least common denominator $b$ of the ratios to the pivot exceeds $4D$ or exhaustion. Always $b\le4DB_0$, and $w_i=b f_i/f_{\rm pivot}$ are distinct positive integers $\le R$ of gcd one (the pivot has weight $b$). The single unit multiplier $b/(f_{\rm pivot} z)$ makes all these the actual heights. For any participating class choose an alternative lift of stock $\ge H$ whose height is $w_i+jm$ with $j\ne0$ and $u=[j^{-1}]_p$ prime to $p$; at most one nonzero choice of $j$ is forbidden. Brackets denote the representative in $1,\ldots,p-1$. If $W\ge m+R^2$, the low terms represent $m-(p-u)w_i$, since $pR=o(m)$ and $R^2=o(m)$. After the further multiplier $u$, add $p-u$ copies of the alternative, now of actual height $u w_i+m$. The total is $N$. Therefore $W<m+R^2$. A stop at $b>4D$ would make the pivot contribution exceed $2m$. All active classes are thus included.

The row counts are at most $(1+o(1))m$. Since their sum is $(1-o(1))N$, all but $o(p)$ rows have $T=(1-o(1))m$ uniformly. As at most one divided weight is one, $W\ge2T-\max_i a_{i,z}$, so each such row has a stock $(1-o(1))m$. At threshold $X=Y=\lceil m/2\rceil$, \eqref{ci:exceptions} is $O(L)$, and a positive projected fraction in alternative 2 must be $1$. Hence at most one class can have more than $O(L)$ lifts at this threshold. The rest account for at most $O(DL)=o(p)$ of the near-full rows. One class contains $(1-o(1))N$ positions, contrary to Lemma~\ref{ci:gap}. This proves the first assertion.
\subsection{A power bound for the size of one class}
Write $B=p^{1/9}/L^3$. Suppose a class $A$ has $\ge N/B$ unit positions and normalize it to $1\bmod m$. Its stocks are below $m$, and some set $E\subset\mathbb F_p$ of size $\gg p/B$ has physical stocks $\ge X=\lfloor m/(3B)\rfloor$ at $1+im$, $i\in E$. Reserve all terms of this class. Writing the sum over unit types, we have
\begin{equation}\label{ci:trim}
       \sum_y\min(c_y,J)\ll (NJ)^{2/3}L^{5/2},\qquad 1\le J\le\sqrt N .
\end{equation}
It uses only the size of $N$ and the fact that the only possible nonunit prime height is $p$. Indeed at level $h$ set $V=\lceil(N^2/h)^{1/3}\rceil$, $t=\lceil C L^{3/2}V^2/N\rceil$. A chart containing $t$ distinct primes in $(V/2,V]$, each of stock $\ge h$, gives $N$ by \cite[Theorem~4.2]{BW} applied to $h$ copies each. The density parameter $ht^2/V\gg C^2 L^3$ suffices, each divisor misses at least $h(t-1)$ terms, and the interval has lower endpoint $O(L V^2/t)=o(N)$ and total $\gg L^{3/2}N$. Averaging over unit charts, using $\gg V/L$ prime heights, bounds the number of unit types by $O(L^{5/2}(N^2/h)^{1/3})$. Sum over $h\le J$ to get \eqref{ci:trim}.

Set $J=\lceil pB^3\rceil$. Stocks below $J$ cost $o(N)$ by \eqref{ci:trim}. For every remaining unit type $y$ outside $A$, put $Y=\min(c_y,\lfloor m/4\rfloor)\ge J$. Here $XY>N$ and the exceptions in \eqref{ci:exceptions} are $O(1+Bp^2/Y+L)=o(|E|)$. Thus some positive fraction gives
\[
        y=s/a\pmod m,\qquad a\le4B,\quad s<m/Y.
\]
Set aside the $O(B)$ classes with $c_y\ge\lfloor m/4\rfloor$, $s\le5$, and the distinguished class. Assign every other surviving type one such pair $(a,s)$; $sc_y<m$, $s<m/J<p$. For fixed $a$, the $p$ charts $a+hm$, $h\in\mathbb F_p$, put each assigned type at its small actual height $s$ exactly once, since the type is a unit modulo $p$. At any one height in a chart there is at most one type, so the total assigned low count in a row is $O(mL)$.

\paragraph{Available offsets.} In row $h$ the rich offsets of the reserved class are $h+aE$ in $\mathbb F_p$. Put $e_*=\lceil16BL^2\rceil$. Call the row good if for each $e\le e_*$, writing $k=(a,e)$, there exists $\ell$ with
\[
 1\le\ell\le p/(2k),\qquad (\ell,k)=1,\qquad
 \ell a=km\pmod e,\qquad -k/\ell\in h+aE\pmod p .
\]
Fix $a,e$. Impose $\ell(a/k)=m\bmod(e/k)$, and $\ell=1$ modulo the primes of $k$ not dividing $e/k$. These congruences give a progression of modulus at most $e$ whose entries are coprime to $k$, since $m$ is prime to $e$. It has $\gg p/(ke)$ entries in the indicated interval. Their images $-k/\ell$ form a set $C$ of the same size. Each nonzero additive Fourier coefficient (unnormalized) of $1_C$ is $O(\sqrt p L)$. Complete the interval on that progression modulo $p$. After a linear change of its variable every full twist is a classical Kloosterman sum $\sum_{x\ne0}\exp(2\pi i(ux+v/x)/p)$ with $v\ne0$, bounded by $2\sqrt p$ by \cite{Weil} (the zero linear twist has size one). The normalized Fourier coefficients of an interval have $\ell^1$ norm $O(L)$. Additive Parseval gives
\[
 \sum_h\left(|(h+aE)\cap C|-|C||E|/p\right)^2\ll pL^2 |E|.
\]
Consequently $O(Ba^2e^2L^2)$ rows miss $C$. Summing over $e$ and $a\le4B$, and using the $O(mL)$ row count, all bad rows together cost $O(B^7 L^9 m)=o(N)$.

\paragraph{Eliminating large numerators.} Select all classes arising with $s\le2B^2L^3$. Including those already set aside, their number is $O(B^3L^3+B)=o(D)$. In the remaining good rows group low terms in dyadic bins $H\le s<2H$ with $B^2L^3<H\le m/J$. Bins with $n<m/(BL^2)$ terms cost $O(N/L)$ in total over $O(BpL)$ bins. In a larger bin $\mu\le m/H$ bounds the maximum stock. Using \cite[Theorems~4.1--4.2]{BW} as in the proof of Lemma~\ref{ci:gap}, some $e\le8m/n\le e_*$ gives divided subset sums containing $[\lambda,W'-\lambda]$ with
\[
   W'\ge 3nH/(4e),\qquad
   \lambda\ll L(m/H)(2H/e)^2/n\ll BH L^3/e^2=o(m/e).
\]
The density condition follows from $n^2\gg mL^3$; also $W'/(am/e)\to\infty$ by the lower bound on $H$. Choose the rich offset $j=-k/\ell\bmod p$ provided by goodness for this $e$. Then $(km-\ell a)/e$ is integral and lies between $m/(2e)$ and $am/e$, so the low terms realize $km-\ell a$. Choose $1\le u\le\ell$ with $uk=p\bmod\ell$ (take $u=1$ for $\ell=1$). We have $u\le p/2<p$, so $u$ is a unit. Now $z=(p-uk)/\ell$ satisfies $0<z<p$ and $z=uj\bmod p$. In the further multiplier $u$, the low weights scale without wraparound, the rich lift has actual height $ua+zm<N$, and its stock exceeds $\ell$. The sum is
\[
                   u(km-\ell a)+\ell(ua+zm)=N.
\]
Thus no larger bin survives. The selected $o(D)$ classes contain $(1-o(1))N$ units, contradicting the first assertion. This proves the second assertion, including the $O(m)$ nonunits.

\section{The largest multiplicity at cube order}\label{mc}
Put $N=p^3$, $m=p^2$ and $L=\log(2p)$. A sequence is free if no unit multiplier makes the least positive representatives of a nonempty subsequence sum to the integer $N$. Write $c_x$ for the multiplicity of $x$ and $\mathcal U=(\Z/N\Z)^\times$.
\begin{proposition}\label{mc:th:main}
For every sufficiently large prime $p$, a free sequence of length $N$ satisfies
\[
                \max_{x\in\mathcal U} c_x\ll \sqrt N\, L^{15/4}.
\]
\end{proposition}
By the preceding appendix, a free sequence of length $N$ contains at most $m-1$ nonunits, each unit has multiplicity $O(m)$, and every residue class modulo $m$ contains $O(Np^{-1/9}L^3)$ positions. For $1\le J\le\sqrt N$,
\begin{equation}\label{mc:cap}
  \sum_{x\in\mathcal U}\min(c_x,J)\ll (NJ)^{2/3} L^{5/2}.
\end{equation}
The last estimate uses the dense subset sum theorem of Bringmann and Wellnitz \cite{BW}. We also use the two-type lemma of the preceding appendix. If distinct units $x,y$ have multiplicities at least $X,Y$ with $X,Y\le\lceil m/2\rceil$ and $XY>N$, one of the following holds:
\begin{align}
 y/x&=v/q\pmod N, & 1\le q<N/X,\quad 1\le v<N/Y,\label{mc:full}\\
 y/x&=a/b\pmod m, & 1\le b<m/X,\quad 1\le a<m/Y.\label{mc:proj}
\end{align}
The coordinates in each pair are coprime positive integers and are units in the indicated modulus.

\subsection{Small positive fractions modulo the square}
\begin{lemma}\label{mc:weights}
Suppose that in one unit multiplier distinct units have positive heights $w_1,\ldots,w_k$ with gcd one and $w=\max w_i\le p/8$. Each is available $Y\ge 2p+2$ times. Suppose also that one of their classes modulo $m$ has an additional, distinct lift of multiplicity at least $p$, outside these types. If the sequence is free then $Y\sum_i w_i<4m$.
\end{lemma}
\begin{proof}
Modulo $w$ the weights generate the full group. A shortest path from zero to any residue uses at most $w-1$ weights. Padding with copies of $w$ gives every integer in $[w^2,w^2+w-1]$ with at most $w+1$ copies per weight. The case $w=1$ is immediate. Each unused copy translates this interval by at most its length and therefore extends it. If $Y\sum_i w_i\ge4m$, the unreserved copies have total weight at least $2m$, so all integers from $w^2$ through $m$ are available.

Let the additional lift have height $w_i+jm$ with $1\le j<p$. Set $u=[j^{-1}]_p\in[1,p-1]$ and $\ell=p-u$. The low types supply $m-\ell w_i\in[7m/8,m]$. After the additional multiplication by $u$ each of these selected contributions is its actual representative, since their total is at most $um<N$. The additional lift has actual height $uw_i+m$, as $uj=1\pmod p$ and $uw_i<m$. Taking $\ell$ copies gives precisely
\[
            u(m-\ell w_i)+\ell(uw_i+m)=pm .
\]
\end{proof}

\begin{lemma}\label{mc:rect}
Let $Y\ge2p+2$, $B=m/Y$, and $B\ge1$. Fix a unit $x$ and $A,D\ge1$ with
\[
                        AD\le p/1000,\qquad BD\le p/1000 .
\]
In a free sequence the number of distinct units $y$ of multiplicity at least $Y$ satisfying $y/x=a/b\bmod m$ for some $1\le a\le A$, $1\le b\le D$ is
\[
                         O(AD)+p^{1+o(1)}\sqrt B.
\]
The $o(1)$ is absolute and uniform in these parameters.
\end{lemma}
\begin{proof}
Reduce the fractions. Distinct rational numbers in this rectangle remain distinct modulo $m$ by cross multiplication. Classes containing only one eligible lift cost at most $AD$ types. In every remaining class each eligible lift has a second eligible lift. For every lift $z$ of $x\bmod m$, collect all eligible types $y=z(a/b)\bmod N$. Each eligible type appears in exactly one such collection, with at most one type per fraction in each collection. There are $p$ collections.

In one collection split the fractions dyadically by both coordinates. The largest and smallest rational values in a part differ by a factor of at most four. Choose a fraction $a_0/b_0$ in this part. Partition its other members by $g=(a_i,a_0)$, and include the fraction in the argument for each nonempty part of this partition. For each numerator in the part, including $a_0$, write $a'_i=a_i/g$. This is a unit change. The chosen numerator and each other numerator are now coprime. For any initial list containing the fraction and one other member let $d$ be the lcm of the denominators. The integer weights $w_i=da'_i/b_i$ are primitive. Indeed at a prime dividing $d$, select a denominator attaining the maximal valuation. Its reduced numerator is a unit at that prime. A prime not dividing $d$ cannot divide both of the first two numerators. The multiplying unit $d/(gz)$ gives these weights modulo $N$, so whenever they are at most $p/8$ they are the actual positive heights. Different fractions retain different classes modulo $m$, and an alternative lift of any member still lies outside the list.

For the first pair the maximum weight is at most $AD\le p/1000$. Lemma~\ref{mc:weights} gives $\max w_i<4B$. On appending another member the lcm grows by a factor at most $D$, and the dyadic ratio bound gives a new maximum at most $4D$ times the old one. A first crossing of $4B$ would therefore have maximum at most $16BD<p/8$, contrary to Lemma~\ref{mc:weights}. At exhaustion the same lemma gives $\sum w_i<4B$. The distinct positive integers $w_i$ then number at most $\sqrt{8B}$. A singleton initial dyadic part costs one. There are $O(L^2)$ dyadic parts and at most $\max_{a\le p}\tau(a)=p^{o(1)}$ divisor classes per part, by the elementary divisor bound. Summing over the $p$ lifts proves the assertion.
\end{proof}

\subsection{Fractions in the full modulus}
\begin{lemma}\label{mc:group}
Let a unit type have at least $X$ copies and let other units of stock at least $Y$ be assigned reduced fractions \eqref{mc:full}. Set
\[
        D=N/X,\quad R=N/Y,\quad D_1=m/X,\quad R_1=m/Y .
\]
Suppose $2p+2\le Y\le X\le\lceil m/2\rceil$ and $XY\ge 10^5N$. In a free sequence the number of assigned types is
\[
   O\!\left(L^3\left[D_1R_1+D^2R/N+
            \left(\max_{j\le 2D}\tau(j)\right) R^{1/2}D^{1/4}\right]\right).
\]
\end{lemma}
\begin{proof}
We detail the modification to denominator grouping in the prime-modulus argument that accounts for nonunit multipliers. In the chart where the type is $1$ each assigned type has a unique reduced fraction, since $DR<N$. Fix dyadic upper endpoints $P,Q$ for numerators and denominators. Group denominators carrying between $t$ and $2t-1$ numerators, with $t$ a power of two. Let $n$ count these denominators. In the chart obtained by multiplying by one such $q$, the type has height $q$ and the numerators have heights in $(P/2,P]$. Reserve $q-1$ copies of one such $v$ coprime to $q$. With the $X$ copies of the chosen type they represent all integers in $[q(1+v),qX]$ by filling the prescribed residue modulo $q$ first. This has width at least $P$. All other copies of numerators from this denominator can now extend the interval. The resulting interval $[F',U']$ satisfies
\[
 F'=q(1+v)\le 2QP,\qquad F'\le U'/2,\qquad
 U'\ge (QX+tPY)/8 .
\]
Here $P\le2R$, $Q\le2D$, $X\ge10^5R$ and $Y\ge10^5D$. In particular $F'<N$. Freeness implies $U'<N$.

Groups with $QX+tPY\le 100m$ have $Q\le100D_1$, $P\le100R_1$ and cost $O(D_1R_1)$ per group. For the others $U'>12m$. Set $D_0=\lceil4N/U'\rceil<p$. All integers from $1$ to $D_0$ are units modulo $N$, and $Y\ge4D_0$ since $U'\ge X/8$. In this range the one-exterior-type Farey argument works at $N$. for an exterior unit of positive height $w$ use the neighbors $a/d<w/N<b/e$ of order $D_0$. Then $z=dw-aN>0$, $v'=bN-ew>0$, $ez+dv'=N$ and $d+e>D_0$. If $v'<F'$, take $s=e$ with small negative height. If $v'\in[F',U']$, multiply its representation by $d$ and add $e$ exterior terms of height $z$ to get $N$. If $v'>U'$, then $d<N/U'$, $e>3N/U'$ and $z<U'/3$. Unless $z\le2N/Y$, putting $i=\lceil(v'-U')/z\rceil$ gives $v'-iz\in[F',U']$ and $(e+id)z+d(v'-iz)=N$ with fewer than $2D_0+N/z\le Y$ exterior terms. All new multipliers are units and all positive contributions lift term by term. Hence for some $1\le s\le D_0$, the exterior height $sw$ has a signed representative of absolute value at most $\max(F',2R)$.

Fix a member $x'/y'$ of the group in lowest terms. For $q\ne y'$ its stock is disjoint from the interval construction. Applying the preceding test to its height in chart $q$ gives
\[
  1\le s\le S=C\min(D/Q,R/(tP)),\qquad
  sqx'\equiv kN\pmod {y'},\qquad |k|\ll 1+y'QP/N.
\]
Indeed $sqx'\pm y'z'=kN$ for a signed height of size $|z'|\le\max(2QP,2R)$, and $sqx'\ll DR$, $y'R\ll DR$. For $q=y'$ use $s=1$, $k=0$. The absolute $C$ can be chosen so that $S\ge1$ by the bounds on $U'<N$.
For fixed $s$, let $g=(s,y')$. Since $(y',N)=(y',x')=1$, solubility requires $g\mid k$, and each such $k$ gives $g$ classes of $q$ modulo $y'$. The interval $(Q/2,Q]$ meets each class at most twice. Using $\sum_{s\le S}(s,y')\le S\tau(y')$ gives
\[
    tn\ll D^2R/N+
       \tau(y')\min(tQ,tD/Q,R/t).
\]
For the first term use $tS\ll R/P$, $y'Q\ll D^2$. For the minimum use also $n\le Q$ and $t\le P$. The minimum is at most $R^{1/2}D^{1/4}$ by two geometric means. There are $O(L^3)$ groups, each with fewer than $2tn$ members.
\end{proof}

\subsection{The maximum multiplicity}
\begin{proof}[Proof of Proposition~\ref{mc:th:main}]
Choose a small absolute $c>0$ and put $J=\lfloor c\sqrt N/L^{15/4}\rfloor$. By \eqref{mc:cap} at most $N/8$ unit positions have multiplicity below $J$. A free sequence has at most $m-1$ nonunits. Remove the entire unit type of largest multiplicity $h$, costing $O(m)$. The remaining types thus contain a dyadic band $H\le c_y<2H$, $H\ge J$, carrying $\gg N/L$ positions. Set
\[
               X=\min(h,\lfloor m/2\rfloor),\qquad
               Y=\min(H,\lfloor m/2\rfloor).
\]
Then $Y\asymp H$ by $h=O(m)$, and the band contains $\gg R/L$ types for $R=N/Y$.

Suppose $h>C_0\sqrt N L^{15/4}$ for an absolute $C_0$ chosen large compared with $1/c$. For large $p$ the same lower bound holds for $X$. Thus $XY\ge10^5N$ and $D=N/X\le R$. The number in Lemma~\ref{mc:group} is $o(R/L)$. Indeed $D_1R_1/R=D_1/p\ll p^{-1/2}$, $D^2/N\ll L^{-15/2}$, and $R^{-1/2}D^{1/4}\le R^{-1/4}$ with $R\ge 2p$. The divisor factor in this last term is $p^{o(1)}$.

The two-type lemma now puts $\gg R/L$ types in \eqref{mc:proj}. Apply Lemma~\ref{mc:rect} with $A=B=m/Y$ and denominator bound $D_1=m/X$. The product $BD_1=m^2/(XY)\le p/10^5$ satisfies both hypotheses. If $B\ge p^{1/40}$, the count $O(BD_1)+p^{1+o(1)}\sqrt B$ is $o(R/L)$ since $R=pB$. If $B<p^{1/40}$, then $D_1\le B$, so these types occupy at most $B^2$ classes modulo $m$. Their total mass is $O(B^2Np^{-1/9}L^3)=o(N/L)$, whereas their stock is at least $Y$ and $YR=N$. Both alternatives contradict the count. This proves the maximum bound.
\end{proof}

\section{Dispersion at fourth-power order}\label{fclass}
\subsection{Counting the nonunits}\label{fdisp:s1}
Put $N=p^4$, $M=p^3$, $m=p^2$ and normalize a chosen unit pivot to one. Write $g_i=1+iM$ for its lifts modulo $M$, $P$ for the nonunit count, and $Z$ for the count of multiples of $M$. In these coordinates each nonunit not divisible by $M$ has the unique form $pq-jM$, with $1\le q<m$ and $0\le j<p$. Write $Y=P-Z$ for their number. Changing pivots by $g_i^{-1}$ fixes all these terms. For a selection of them put $Q=\sum q$. Write $[z]_p$ for the digit in $[0,p-1]$ when the argument may vanish.
\begin{lemma}\label{fdisp:count}
Suppose $0\le J\le p-1$, each $q\le J$, and a pivot has at least $M/2$ copies. Suppose no selection with $J<Q\le 2J$ admits $1\le a<p$ with $\sum[-aj]_p\le p-a$. Then $Y\le Jm-J$ in any index-one avoider, for large $p$.
\end{lemma}
\begin{proof}
Digit zero has total $q$-weight at most $J$, by taking a prefix just crossing $J$ and using $a=1$. For a nonzero digit put $d=[j^{-1}]_p$ and use $a=p-d$. Each term of this digit then contributes one to the digit sum. For $d>J$ the same prefix argument bounds its total $q$-weight by $J$. For $d\le J$ at most $d-1$ of its positions have $qd>J$, since a prefix of any $d$ such positions crosses $J$. The total outside $qd\le J$, including digit zero, is at most
\[
           J+(p-1-J)J+J(J-1)/2.
\]

For a fixed $s=qd\le J$, the terms are $q c_s$ with $q\mid s$, where $c_s=p-[s^{-1}]_p M$. We bound their count by $m-p+s-1$. Here are details of the integer representation needed for this bound. For any $g\mid s$ let $y$ be the largest positive integer $<m/g$ congruent to $s/g$ modulo $p$. Put $X=m-gy$. Then $0<X<pg$ and in the chart sending the chosen pivot to $p+y$, the height of $gc_s$ is $p(pg-X)$. Indeed $y g[s^{-1}]_p\equiv1\pmod p$, and expansion of the product gives the stated residue. It is positive and below $N$. The identity
\[
                pX(p+y)+ y\,p(pg-X)=N
\]
gives a witness from $pX$ pivots and total weight $y$ in units of $gc_s$, provided the available multiples are used at their actual heights. This holds for multiples $q/g\le s/g$ since $(q/g)p(pg-X)<p^2s<N$. There are enough pivots: $g(p+s/g)=pg+s<m$, so $y\ge p+s/g$, and
\[
                 pX\le\min(p^2 g,M-p^2 g)\le M/2 .
\]

If the base $c_s$ has at least $s$ copies, the integer weights $q\le s$ give every subset sum from zero to their total. Use $g=1$ and $y=m-p+s$. Avoidance gives the claimed count. Otherwise discard types of stock below $s$, losing at most $(s-1)\tau(s)\le2p^{3/2}$ positions. If any remain, divide their weights by their gcd $g$. Their minimum is $b$, their maximum is at most $L=s/g$, and $gb\ge2$. Each has at least $s$ copies. In a stock of total normalized weight $W$, every target in $[(b-1)L,W-(b-1)L]$ is attained. To see this, choose a representative for the target modulo $b$ by a shortest walk using at most $b-1$ weights different from $b$. Among the remaining positions of weight different from $b$, repeatedly remove nonempty packets of at most $b$ terms of sum divisible by $b$ until at most $b-1$ terms remain. Such a packet exists among any $b$ terms by their partial sums. After division by $b$, packet sums are at most $L$, and the unspent copies of $b$ give at least $s$ ones. Their sums fill the entire interval up to their total, proving the assertion.

The preceding certificate target $y$ exceeds $(b-1)L$. For $g=1$ this follows from $s<p$; for $g\ge2$ and $L\ge2$ one has $g<p/2$ and $y>m/g-p\ge m/(2g)\ge L^2$. The case $L=1$ is immediate. Consequently $W<y+(b-1)L$, or the certificate would give index one. The number of retained positions is at most $W/b<m/(gb)+L\le m/2+p$. Restoring the discarded positions still gives at most $m-p+s-1$ for large $p$. Summing the bound over $s=1,\ldots,J$ and adding the previous digit counts gives exactly $Jm-J$.
\end{proof}

Write $m=p^2$, $M=p^3$, and $N=p^4$. A sequence modulo $N$ is free if no nonempty selection has least positive representatives summing to $N$ after one common multiplication by a unit. Counts include repetitions.
\begin{proposition}\label{fclass:main}
There is an absolute $c>0$ such that, for all sufficiently large primes $p$, any free sequence of length $N$ has at least $cN$ unit positions outside each of the following:
\begin{enumerate}
\item any one residue class modulo $p^2$;
\item any union of at most $c\sqrt p$ residue classes modulo $p^3$.
\end{enumerate}
\end{proposition}

\subsection{Inputs and the reduction for a class modulo \texorpdfstring{$p^2$}{p squared}}\label{fclass:s1}
A chart means multiplication by a unit. The equalities $I_1(p)=p$ and $I_1(M)=M$ imply that the number $P$ of nonunits is at most $M-1$ and that at most $p-1$ terms are divisible by $M$. Divide positions in the corresponding subgroup and lift the unit. A zero would already be a witness.

Each unit multiplicity is at most $M$ for large $p$. We give the parameter checks for the Farey interval lemma of Appendix~\ref{app:coarse}. Maximize $A$ over the total weights of stocks representing $[0,A]$ in a chart. It dominates every unit multiplicity. If $A>M$, the order $k=\lfloor N/A\rfloor$ is below $p$, $kA<N$ since $N$ has no proper divisor above $M$, and $1024k^3\le N$. There is an exterior position since the length is $N$. Its height lies between $A+2$ and $N-A-1$, so $A<N/2$. Every nonzero $x/N$ in lowest terms has denominator at least $p$ and cannot be a Farey endpoint at order $k$. Every Farey denominator, every multiplier $1\le l<d\le k$, and every lcm of the surviving denominators is a unit modulo $N$. These are all the invertibility requirements in Appendix~\ref{app:coarse}. Its negative groups, discard estimate and final packet bound therefore apply, with fewer than $E=2k^3+N/32$ positions discarded and remaining weight at most $N+32k^3$. The same weight is at least $2(N-E)-A$ (at most $A$ ones in the final chart), a contradiction.

Suppose along some sequence of primes that a class modulo $m$ contains $N-o(N)$ positions. It is a unit class. We show that a single class modulo $M$ then contains $N-o(N)$ as well. Use $T=o(N)$ for the exterior count and $H$ for the largest stock in the original class. For lifts with $b/a=1+md$ and $d$ a unit mod $m$, put $x=[d^{-1}]_m$, $y=m-x$. In chart $x/a$, $m-y$ copies of $a$ and $y$ of $b$ have total $N$. If $H<m$, the average gives $H=m-o(m)$. At a maximum pivot, the $y$ run over all units modulo $m$. At least $m/5$ satisfy $m/4\le y\le m/2$. Those lifts have at most $m/2$ copies, all others fewer than $m$, contradicting $T=o(N)$. Thus $H\ge m$.

Normalize a maximum lift to 1. Among the $p$ lifts $1+iM$ let $k$ have stock below $m$. The number $B$ in the original class but outside this finer class satisfies
\[
                 B\le\tfrac12 p(p-1)\{k(k+1)+p-2\}.
\]
on a subclass $b=1+um+tM$, $1\le u<p$, the quotient $(b/(1+iM)-1)/m$ is $u+(t-i)p$ modulo $m$. Its inverse has low digit $v=[u^{-1}]_p$ and high digit affine in $t-i$ with nonzero slope. For each $t$ take the largest such high digit $w_t$ among the $p-k$ stocks at least $m$. The pair witness bounds this stock of $b$ by $p(p-1-w_t)+p-1-v$. The sets of high digits run through all translates of a set missing $k$ elements. The sum of $p-1-w_t$ is at most $k(k+1)/2$, by adding the triangular numbers of the lengths of the missing runs. Sum over $t$ and $v$. As the pivot class has at most $(p-k)M+km$ positions, $T\ge k(M-m)-B$. Since $k+1\le p$, this gives $T\ge k(M/2-m)-M/2$. Hence $k=o(p)$, $B=o(N)$, proving the reduction.

\subsection{A class modulo \texorpdfstring{$p^3$}{p cubed} cannot hold almost all units}\label{fclass:s2}
Suppose $g_i=1+iM$, $i\bmod p$, have stocks $A_i$ with $\sum_i A_i=N-o(N)$. The bound $A_i\le M$ implies $A_i\ge(1-\eta)M$ on all but $o(p)$ indices, with some $\eta=o(1)$. Call these indices rich. In any chart the digits $0,\ldots,p-1$ of this class are permuted. Each integer $p/5\le D\le p-1$ is a sum of two positive digits of rich lifts: among $D-1$ candidate ordered pairs, only $o(p)$ are spoiled. A repeated lift has enough copies.

\paragraph{Exterior unit heights and stocks.} Write each exterior unit as $r+iM$, $2\le r<M$. For $r=M-1$, its opposite is an absent pivot. It can occur at most once: in the chart $1/g_s$ making it low, two copies of height $M-1$ and two rich lifts with digit sum $p-2$ would give $N$. Assign these singletons injectively to their absent opposites, and set them aside. All other exterior units have $r=o(M)$ uniformly. Indeed choose a rich pivot $s$ for which its exterior digit $j=i-rs\bmod p$ lies in $[0,p/4]$. If $A_s\ge M-r$, one exterior term, $M-r-2$ low pivots and two positive rich digits summing to $p-1-j$ reach $N$. Here $r\le M-2$.

Let $b_y$ be the stock of such an exterior unit. We have $rb_y\le M$. Choose $1\le v\le p/2$ with $s=(i-1/v)/r$ rich modulo $p$; this map is injective. In chart $v/g_s$ the exterior height is $vr+M$. Put $h=\min(b_y,\lfloor p/4\rfloor,\lfloor M/(2r)\rfloor)$. Use $h$ exterior terms, $M-rh-2$ pivots and two rich digits of sum $p-v-h$. Avoidance implies $rh=o(M)$ uniformly, as otherwise the low pivot stock suffices. The last floor cannot bind. Thus $rb_y=o(M)$ or $rp=o(M)$. In the latter case write $u=\lfloor M/r\rfloor$, $f=M-ru$. For $t=u+l$, $1\le l\le p$, choose $p\nmid t$ with $s=(i+1/t)/r$ rich. In chart $t/g_s$ the pivot has height $t$, and the exterior term has height $z=rt-M=rl-f>0$. The identity
\[
             (f+r(p-l))t+(u-p+l)z=N
\]
uses $o(M)$ pivots and a positive number at most $u$ of the exterior type. Thus $b_y<u$.

\paragraph{A bound in each chart.} Assign each ordinary exterior unit to the unique $s$ where its height in chart $1/g_s$ equals $r$. Write $L_s$ for the count so assigned. We show $L_s<5M/6$, including when the pivot itself is absent. This is the dense subset sum argument of Appendix~\ref{ci} at $M=p^3$; we record the scale checks.

Write $L=\log(2M)$ and take a small fixed $\beta>0$. In a dyadic bin $H=2^j\le r<2H$ with $n\ge\beta M/(j+1)^2$ terms the maximum stock $\mu\le M/H$: each low height is a single actual type. Thus $n^2/(2H\mu)\gg_\beta M/L^4$. By \cite[Theorems~4.1--4.2]{BW} some $d\le4\mu\sum r/n^2\le8M/n$ retains at least $3n/4$ multiples, whose subset sums after division by $d$ contain $[\lambda,W-\lambda]$ where
\[
        W\ge3nH/(4d),\qquad \lambda\ll L\mu(2H/d)^2/n
                        \ll_\beta H L^3/d^2 .
\]
The density has a power margin over the logarithmic requirement in \cite{BW}, and $d\ll_\beta(j+1)^2<p$. If $H\le M/L^6$, choose $1\le t\le d$ with $tM\equiv2\pmod d$. For all $j$ above a fixed bound depending only on $\beta$, $W/M\gg_\beta H/(j+1)^4>2$ and $\lambda=o(M/d)$, so $(tM-2)/d$ is represented. If $H>M/L^6$, choose $p/4\le t\le p/2$ with the same congruence. Now $\lambda=o(pM/d)$, while $W/(pM/d)\gg_\beta H/(pL^2)\to\infty$. Again one obtains $tM-2$. Two positive rich pivot digits of sum $p-t$ complete either selection to $N$. Thus all but $M/100$ positions have $r\le R_0$ for a fixed $R_0$, since the smaller bins in population contribute at most $\sum_j\beta M/(j+1)^2$.

Discard bounded heights of stock below $10(R_0+1)^3$, costing $O_{R_0}(1)$. If $L_s\ge5M/6$, more than $4M/5$ positions remain. Divide these weights by their gcd $d\le R_0$. At most $M/2$ copies have divided weight one, by $rb_y\le M$ and $r\ge2$. The divided total exceeds $11M/10$. The divided sums contain every integer between $R_0^2$ and their total minus $O(R_0^3)$. Indeed, if $a$ is a weight, reserve $a-1$ copies of each other weight. Shortest paths modulo $a$ give representatives up to $R_0^2$. Copies of $a$ give a common interval starting at $R_0^2$ of width at least $R_0$, which all unreserved terms extend. Again $(tM-2)/d$ with $1\le t\le d$, $tM\equiv2\pmod d$ is available. This proves the chart bound.

\paragraph{Using charts with small or absent pivots.}
A row $i$ is good if $A_i\ge M/20$. Put $b=\#\{i:i\text{ is not good}\}$, initially $o(p)$, and let $R_i$ be the sum of the ordinary exterior heights assigned to row $i$. In every good row the ones and assigned heights fill $[0,A_i+R_i]$ because $r=o(M)$ uniformly. Two positive rich digits of sum $p-1$ can complete the weight $M-2$. Hence $A_i+R_i\le M-3$ there. Define
\[
 D=\sum_{i\ {\rm good}}(M-A_i-R_i-1)\ge0 .
\]
In a bad row the count $t_i$ of assigned exterior positions includes its possible opposite singleton. Thus $M-A_i-t_i\ge M-M/20-5M/6-1\ge M/10$ for large $p$. In good rows $t_i=L_i$ and $R_i\ge t_i$. The identity $P=\sum_i(M-A_i-t_i)$ gives
\begin{equation}\label{fclass:lower}
       P\ge D+(p-b)+bM/10.
\end{equation}
In particular $b\le10$. Put $J=\lfloor D/(p(p-2b))\rfloor$. Inequality \eqref{fclass:lower} and $P<M$ imply $0\le J\le p-1$: for $b>0$ the term $bM/10$ exceeds $2bp^2$.

Write every nonunit outside the multiples of $M$ uniquely as $pq-jM$ with $1\le q<m$, $0\le j<p$. Consider a single such term with $a=1$, or a packet with all $q\le p-1$, $Q=\sum q\le2p$, and $1\le a<p$ satisfying $D_0=\sum[-aj]_p\le p-a$. Here $[\,]_p$ denotes the digit in $[0,p-1]$. In chart $a/g_i$ the packet has height $apQ+D_0M$; for the single term read $Q=q$. All previously assigned ordinary units of a good row have actual height $ar<N$ there. The represented interval, scaled by $a$, is therefore still available. To finish needs lower weight $M-pQ\ge1$ and extra digit $p-a-D_0$. If positive, reserve one lift of that digit and reduce the lower weight request by one. Its physical index is $i+(p-a-D_0)/a\pmod p$, so at most $b$ good rows can lack the required lift. Every other good row must satisfy $A_i+R_i\le M-pQ-1$. In the exceptional good rows their ordinary deficit in $D$ remains nonnegative. Consequently
\[
                D\ge(p-2b)pQ .
\]
Single terms first give $q\le J$. The packet test then excludes every packet with $J<Q\le2J$ and the displayed digit condition.

Apply the nonunit counting lemma of Lemma~\ref{fdisp:count}. Its hypotheses are precisely $q\le J\le p-1$, this packet exclusion, and a pivot with at least $M/2$ copies; the latter holds at every rich pivot. Hence $Y$, the nonunit count outside multiples of $M$, is at most $Jm-J$. But $Y\ge P-(p-1)$, so \eqref{fclass:lower} gives
\[
 Y\ge Jm+1+b(M/10-1-2pJ)\ge Jm+1 .
\]
This contradiction rules out a class modulo $M$ of size $N-o(N)$. With Section~\ref{fclass:s1} it proves part 1 by contradiction along families. Nonunits account for only $O(M)$ positions.

\subsection{Many residue classes modulo \texorpdfstring{$p^3$}{p cubed}}\label{fclass:s3}
\begin{lemma}\label{fclass:two}
Let $m\le H\le M$ and let two distinct units $x,y$ each have at least $H$ copies in a free sequence. Their ratio $r=y/x$ has a positive reduced expression with both coordinates $<N/H$ modulo $N$, or one with both coordinates $<M/H$ modulo $M$. The coordinates are units.
\end{lemma}
\begin{proof}
The least circular gap among $0,r,\ldots,mr$ gives $dr=\pm v\bmod N$, $1\le d\le m$, $1\le v<m$, $dv<N$. If $p$ divides one coordinate it divides both, and division by $p$ gives a projected relation modulo $M$ with positive unit coordinates $b\le p$, $a<p$ and $ab<m$. Indeed simultaneous divisibility by $p^2$ is excluded by $v<m$. Remove ordinary common factors, all units at the relevant modulus.

For a full positive relation $dr=v$, if $v\ge N/H$ choose $1\le k\le v$ with $dk\equiv N\pmod v$. In chart $d/x$ use $k\le H$ copies of height $d$ and $(N-dk)/v\le H$ of height $v$. Both counts are positive by $dv<N$. Interchange the roles for the other bound. For a reduced full negative relation $dr=-v$, with $d,v$ units within the stocks and $dv<N$, take $1\le k\le d$ with $vk\equiv N\pmod d$ and $l=(N-vk)/d>0$. Then $kr=l\bmod N$. Unit $k$ gives a witness with $v,d$ copies. If $p\mid k$ and $l>v$, replace $(k,l)$ by $(k+d,l-v)$, obtaining a unit chart. The remaining obstruction has $p\mid k,l$ and $k\le d$, $l\le v$. For the initial relation division by $p$ again gives a positive projected relation with unit coordinates $\le p$ and product $<m$.

For a reduced projected negative relation $br=-a+tM$, $a,b<p$, the case $t=0\bmod p$ gives the full negative test with $k\le b<p$. Otherwise choose $1\le k<pb$ satisfying $ak\equiv M\pmod b$, $tk\equiv1\pmod p$. Then $kr=(M-ak)/b\bmod N$ with both heights positive, and $pa,pb\le m$ copies complete $N$. For a projected positive relation $br=a+tM$, the exact case is already a full small positive fraction ($a,b<p\le N/H$). In the other case, if $b\ge M/H$ choose $1\le k<pb$ with $ak\equiv M\pmod b$ and $tk\equiv-1\pmod p$. This gives $kr=-w\bmod N$, $w=(M-ak)/b>0$, $k\le H$, $w\le H$ and $kw<N$. Both coordinates are units and coprime since a common factor divides $M$. Apply the full negative test. Its obstruction would give, after division by $p$, a new positive relation $k_0r=l_0\bmod M$ with $0<k_0<b$, $0<l_0\le w/p<M/(pb)$. Thus $ak_0=bl_0$ as ordinary integers since both are below $M$, impossible as $a,b$ are coprime. Interchanging the roles also gives $a<M/H$.
\end{proof}

Suppose $d=o(\sqrt p)$ fine classes contain $N-o(N)$ units, $d\ge1$. Choose $\epsilon\to0$ slowly enough that $d/\epsilon=o(\sqrt p)$. Retain classes of mass at least $\epsilon N/d$, losing at most $\epsilon N$. Each has many lifts of stock $\ge H=\lfloor\epsilon M/(2d)\rfloor$, since individual stocks are at most $M$ and $pH\le\epsilon N/(2d)$. In particular $H\gg m$ and $(N/H)^2=o(M)$. Put $B=\lceil M/H\rceil=o(\sqrt p)$. Between two retained classes Lemma~\ref{fclass:two} forces a positive projected fraction with coordinates $\le B$: at a fixed lift of one class, at most one partner lift of the other can yield the full alternative. Indeed two such full fractions agree modulo $M$ and their cross-products are below $M$, so they agree over the rationals and determine the same lift modulo $N$.

Fix a reference class and take its ratios to the others in the orientation $f_i=\text{class}_i/\text{reference}$. Their quotients over the rationals agree with the pairwise short fractions, because $B^3<M$. For each of the $p$ lifts $z$ of the reference form a row of lifts $f_i z\bmod N$. These rows partition the retained positions. Put $R=\lceil5d B^2\rceil$. We have $R^2=o(M)$ and $pR=o(M)$. Discard stocks below $2R+2$, at cost $O(pdR)=o(N)$.

In a row of remaining count $T\ge M/2$, choose a pivot of stock at least $M/(2d)$. Adjoin terms by type until the lcm $b$ of their relative denominators first exceeds $4d$, or until exhaustion. At every such step $b\le4dB$. The relative fractions multiplied by $b$ give distinct positive integer weights $w_i\le R$ of gcd one. The pivot has weight $b$ and the lcm is minimal. One common unit chart gives those actual heights. With stocks at least $2R+2$ all integer weights in $[R^2,W-R^2]$ are represented, $W$ being their total weight. Put $w=\max w_i$. For each target residue, fix just one shortest path of weight $\le w^2$, then partition the other non-$w$ positions into packets of at most $w$ terms of weight divisible by $w$ until at most $w-1$ terms remain. Packet weights divided by $w$ are $\le w$, and the copies of $w$ fill between them. The endpoint lost is at most $(w-1)w$. This proves the claimed interval, including the case $w=1$.

An alternative lift of any included class has stock at least $H$ and height $w_i+jM$, $j\ne0$. Write $u=[j^{-1}]_p\in[1,p-1]$. If $W\ge M+R^2$, the low stock realizes $M-(p-u)w_i$, since $pR=o(M)$. After multiplication by $u$, add $p-u$ of the alternative lift with actual height $uw_i+M$. The sum is $N$. Thus $W<M+R^2$. A stop at $b>4d$ would already give pivot weight exceeding $2M$. Hence all active types are included. We have shown that every row has $T\le M+o(M)$.

The row counts sum to $N-o(N)$. All but $o(p)$ rows therefore have $T=(1-o(1))M$ uniformly. As the weights are distinct, $W\ge2T-\max_i c_{i,z}$ for the stocks $c_{i,z}$ of the row. Thus every such row has a stock $(1-o(1))M$. At threshold $H'=\lceil M/2\rceil$, two lifts in distinct classes cannot have the projected alternative unless the classes agree, since both coordinates must be strictly below $2$. The full alternative permits at most one partner in a fixed class by the same determinant argument. As $d=o(p)$, one class has at least two of the near-full stocks. It then holds them all. This contradicts Section~\ref{fclass:s2}.

Finally, if no fixed $c$ worked in part 2, take $c=1/j$ and choose successively larger counterexample primes. At most $\sqrt p/j=o(\sqrt p)$ classes would contain $N-o(N)$ units, since $P<M$. This is the excluded situation. Decreasing $c$ if necessary gives the same constant in both parts.

\section{Fourth-power multiplicities}\label{fstock}
Write $n=p^4$, $M=p^3$, $m=p^2=\sqrt n$ and $L=\log(2p)$. A sequence is free if no unit multiplier gives a nonempty selection of least positive representatives summing to $n$. Write $c_x$ for the multiplicity of the actual residue $x$ modulo $n$. All estimates are uniform as $p\to\infty$ through primes.
\begin{proposition}\label{fstock:main}
In a free sequence of length $n$, all but $O(n/L^2)$ positions are occupied by units $x$ satisfying
\[
                         m/L^8\le c_x\le m L^8 .
\]
Every unit, including an exceptional one, has $c_x\ll p^{5/2} L^{15/4}$.
\end{proposition}

\subsection{Two unequal stocks and their ratios}\label{fstock:s1}
We use three inputs. From Proposition~\ref{fclass:main}, $c_x\le M$ for units, and there is $\delta>0$ such that outside any $\delta\sqrt p$ classes modulo $M$ there are at least $\delta n$ unit positions. By the prime-cube equality, fewer than $M$ positions are nonunits. Finally estimate~\ref{ci:trim} gives
\begin{equation}\label{fstock:cap}
  \sum_{p\nmid x}\min(c_x,J)\ll(nJ)^{2/3}L^{5/2},\qquad 1\le J\le m.
\end{equation}
The modulus check for this last estimate is as follows. At a layer of stock $h$ take $V=\lceil(n^2/h)^{1/3}\rceil$. If a chart contains $t=\lceil C L^{3/2}V^2/n\rceil$ distinct prime heights in $(V/2,V]$ with $h$ copies each, the dense subset sum theorem \cite[Theorem~4.2]{BW} supplies $n$: the density $ht^2/V\gg C^2L^3$, the endpoint loss is $O(LV^2/t)=o(n)$, the total is $\gg L^{3/2}n$, and any nontrivial divisor misses all but at most one prime. As at most one prime height is a nonunit, averaging bounds the layer by $O(L^{5/2}(n^2/h)^{1/3})$. Summing proves \eqref{fstock:cap}.

\begin{lemma}\label{fstock:pairs}
Suppose two distinct units $x,y$ have at least $X,Y$ copies respectively, $Y\le X\le M$, $XY>n$. Put $D=n/X$, $R=n/Y$, $D_1=M/X$, $B=M/Y$. Then $r=y/x$ has a reduced positive expression $v/d$ modulo $n$ with $d<D$, $v<R$, or $a/b$ modulo $M$ with $b<D_1$, $a<B$. All denominators and numerators in the alternatives are units.
\end{lemma}
\begin{proof}
Use integer stocks and the least circular gap among $0,r,\ldots,Qr$ for $Q=\min(Y,m)$. It gives $dr=\pm v\bmod n$, $d\le Q$, $0<v\le n/(Q+1)\le X$, $dv<n$. If $p\mid d,v$, division by $p$ gives a signed relation modulo $M$ with unit coordinates, denominator $b<p$, numerator $a\le X/p$, $pb\le Y$, $ab<m$. In fact $d\le m$ and $d=m$ would imply $p^2\mid v$ while $v<m$. Ordinary common factors can be removed.

For a positive full relation with reduced unit coordinates $d,v$, if $v\ge R$ take $1\le k\le v$ with $dk\equiv n\pmod v$. In chart $d/x$ the counts $k\le X$, $(n-dk)/v\le Y$ complete $n$. Interchanging roles rules out $d\ge D$. For a reduced negative full relation $dr=-v$, take $1\le k\le d$ with $vk\equiv n\pmod d$ and $l=(n-vk)/d$. Then $kr=l\bmod n$. A unit $k$ gives the target with $v,d$ copies. If $p\mid k$ and $l>v$, use $k+d,l-v$ instead. The remaining obstruction has $p\mid k,l$, $k\le d$, $l\le v$. For the original full relation $d<m$; after division by $p$ this is a positive projected relation in the same bounds.

For a reduced projected negative relation $br=-a+tM$, the exact case $p\mid t$ uses the full negative test with $k\le b<p$. Otherwise choose $1\le k<pb$ with $ak\equiv M\pmod b$ and $tk\equiv1\pmod p$. Then $kr=(M-ak)/b\bmod n$ and $pa,pb$ copies at these positive heights complete the target. For a positive projected relation $br=a+tM$ the exact case is already a small full fraction: $b<p\le D$, and $a<R$ follows from $v<n/Y$ if $Y\le m$, or $a<p\le R$ if $Y>m$. Otherwise, if $b\ge M/X$, choose $1\le k<pb$ with $ak\equiv M\pmod b$, $tk\equiv-1\pmod p$. It gives $kr=-w\bmod n$, $w=(M-ak)/b>0$, $k\le Y$, $w\le X$, $kw<n$; both coordinates are units and coprime since their gcd divides $M$. The full negative test's only obstruction gives $k_0r=l_0\bmod M$, $0<k_0<b$, $0<l_0<M/(pb)$ after division by $p$. Thus $ak_0=bl_0$ as integers since both are less than $M$, impossible. Interchange the roles to exclude $a\ge M/Y$: this last test uses $ab<m$, $pa\le X$, $pb\le Y$ and does not require both coordinates below $p$.
\end{proof}

We recall the full-fraction bound from Lemma~\ref{mc:group} in the notation of Lemma~\ref{fstock:pairs}. For $Y\ge2p+2$, $XY\ge10^5 n$, $X\le M/2$, the number of partners of a fixed pivot admitted by the full alternative is
\begin{equation}\label{fstock:full}
 E(X,Y)\ll L^3\left(D_1B+D^2 R/n+p^{o(1)}R^{1/2}D^{1/4}\right).
\end{equation}
The change from cubes to fourth powers in this calculation uses $M=n/p$ for the cutoff and $n$ for the integer target. To detail the check, bin full fractions by dyadic bounds $P,Q$ on numerator and denominator, and by $t\le\text{number of numerators per denominator}<2t$. For a fixed denominator $q$, the type at height $q$, $q-1$ copies of a coprime numerator and the remaining numerator stocks supply an integer interval $[F,U]$ with $F\le2QP$, $F\le U/2$, $U\ge(QX+tPY)/8$. Indeed the reserves fill each residue modulo $q$, the pivots pad the interval to $qX$, and it can then be extended, as $X\ge10^5 R$ and $Y\ge10^5D$. Groups with $QX+tPY\le100M$ cost $O(D_1B)$. Otherwise $U>12M$ and the Farey test at order $\lceil4n/U\rceil<p$ in Appendix~\ref{mc} uses only units. For a fixed group member $a/b$ it gives, for each other $q$, an $s\le C\min(D/Q,R/(tP))$ and
\[
             sqa\equiv k n\pmod b,\qquad |k|\ll 1+bQP/n .
\]
Precisely, its signed remainder $z$ for the exterior height $q a/b$ has $|z|\le\max(F,2R)$, so $sqa\pm b z=kn$. The exterior stock is disjoint whenever $q\ne b$, and for $q=b$ take $s=1,k=0$ in the congruence. A solvable $k$ is divisible by $(s,b)$ and gives that many residue classes of $q$ modulo $b$. Since $b\asymp Q$, each such class occurs $O(1)$ times. Summing with $\sum_{s\le S}(s,b)\le S\tau(b)$, and using the trivial number $O(Q)$ of denominators, yields
\[
 O\big(D^2R/n+\tau(b)\min(tQ,tD/Q,R/t)\big)
\]
types in the group. The minimum is at most $R^{1/2}D^{1/4}$. This proves \eqref{fstock:full}. The signed-remainder step and interval construction in full are included in the proof of Lemma~\ref{mc:group}.

\subsection{An initial bound for the largest stock}\label{fstock:s2}
We give the projected-box count needed at this stage. Consider $a\le A$, $b\le D_1$ and partners $y\equiv z a/b\bmod M$ with stock at least $Y$, $B=M/Y\ge1$. If $Y\ge2\sqrt M+2$, $AD_1\le\sqrt M/10$ and $16BD_1\le\sqrt M/10$, their number is
\begin{equation}\label{fstock:ordinary}
                   O(AD_1)+p^{1+o(1)}\sqrt B .
\end{equation}
Fractions are unique for a projected class by cross multiplication. A class with a single eligible lift costs one. For the others, a row indexed by a lift $z'$ of $z$ contains $y=z'a/b\bmod n$. There are $p$ rows. In each, bin both coordinates dyadically. In each box, fix a fraction and denote its numerator by $a_0$. Partition the other fractions by $g=(a,a_0)$ and include the fixed fraction in each nonempty part. Divide numerators by $g$. Begin with the fixed fraction and one other member, and clear denominators by their lcm; repeat as more members are appended. These give primitive distinct positive integer weights: a prime dividing the lcm is excluded from the common divisor by a maximal denominator valuation, and a prime outside it cannot divide the first two reduced numerators. Their chart is the lcm divided by $gz'$.

For weights with maximum $W\le\sqrt M/10$ their stocks attain $[W^2,\lfloor Y\sum w_i/2\rfloor]$ whenever the upper endpoint is at least $W^2$. Indeed shortest paths modulo $W$ use at most $W-1$ terms; padding by $W$ gives $[W^2,W^2+W-1]$ from at most $W+1$ copies of each type. The unused copies, at least $Y/2$ per type, extend this interval without gaps. If $Y\sum w_i\ge4M$, take another lift of a participating type at height $w_i+jM$, $j\ne0$. With $u=[j^{-1}]_p$ and $l=p-u$, the low stock supplies $M-lw_i$. Multiplication by $u$ and addition of $l$ alternative copies of height $u w_i+M$ give $n$. Thus $W<4B$. The first pair has $W\le AD_1$; a new denominator increases $W$ by at most $4D_1$ since all fractions in a dyadic box have ratios between $1/4$ and $4$. Consequently a first crossing of $4B$ is impossible. At exhaustion $\sum w_i<4B$, giving $O(\sqrt B)$ distinct weights. Divisor parts and bins cost $p^{o(1)}$, proving \eqref{fstock:ordinary}.

Let $h$ be the largest unit stock, and set $X=\min(h,\lfloor M/2\rfloor)$. Suppose $h>Cp^{5/2}L^{15/4}$. Choose $J=\lfloor c m/L^{15/4}\rfloor$ with $c$ small enough that \eqref{fstock:cap} discards at most $\delta n/4$ positions below $J$. Remove the pivot. Group the other stocks in dyadic bands $H\le c_y<2H$ starting at $J$, and set $Y=\min(H,\lfloor M/2\rfloor)$. Then $Y\asymp H$, $XY\gg n$, and $B D_1=M^2/(XY)\le\sqrt M/200$ by taking $C$ large. In every band \eqref{fstock:full} is $o(R/L^2)$: its three ratios to $R$, before the logarithms, are $m/X$, $n/X^2$, and at most $p^{o(1)}R^{-1/4}$ with $R\ge p$. Thus the full alternatives over all bands carry $o(n)$ positions. For $B\ge p^{1/8}$ \eqref{fstock:ordinary} with $A=B$ is also $o(R/L^2)$, since $D_1/p=m/X$ and the second ratio is $p^{o(1)}/\sqrt B$. For $B<p^{1/8}$ the projected alternatives of \emph{all} such bands lie in at most $O(p^{1/4})$ classes: both coordinates are $\le p^{1/8}$ since $D_1\le B$, and the reference pivot is fixed. This leaves fewer than $\delta n$ units outside these classes, contradicting Proposition~\ref{fclass:main}. Hence
\begin{equation}\label{fstock:max}
                         h\ll p^{5/2}L^{15/4}.
\end{equation}

\subsection{A lifting test using two rows}\label{fstock:s3}
In one row of fractions as above, clearing a list of denominators and a common numerator factor gives primitive weights $w_i$. If the same fractions occur in two different rows, each row can supply the low weights. For a fixed member, the other row supplies an alternative lift. Its extra digit is $j$ in the first normalization and $-j$ in the second, with $j\ne0\bmod p$: the row parameters differ by a factor $1+tM$, whose inverse is $1-tM\bmod n$, and the digit is $tw_i$ up to sign. This permits a larger range of integer weights.
\begin{lemma}\label{fstock:sign}
Suppose both rows have stock $Y$ at each listed weight, $Y\ge200p$, and $W=\max_i w_i\le\min(m/200,Y/200)$. For sufficiently large $p$, freeness implies $Y\sum_i w_i<200M$.
\end{lemma}
\begin{proof}
Assume the reverse inequality. In either row the padding argument gives all integers from $W^2$ to $\lfloor Y\sum_i w_i/2\rfloor$. Fix one member of weight $w_i$ and its signed digit $\pm j$. Put
\[
 h_0=1+\left\lceil (W^2+pW)/M\right\rceil,\qquad
 V=\lfloor p/(4h_0)\rfloor .
\]
For large $p$ we have $h_0\le p/100$ and $1\le V<p$. There are $1\le v\le V$ and $1\le s\le 2p/V$ with $(v,s)=1$, $v s\le p/2$, and $v j=\pm s\bmod p$. Indeed the Farey neighbors of $j/p$ at order $V$ give denominators $d,e$ and positive remainders $z,y$ satisfying $ez+dy=p$, $d+e>V$. The smaller remainder is at most $p/V$. If it is $z$ and $dz>p/2$, then $ey<p/2$ since $(dz)(ey)\le p^2/4$, and $y<p/d<2z$. The other ordering is symmetric. The Farey fractions are reduced and their denominators are below $p$, so each remainder is coprime to its respective denominator.

Choose $h_0\le h<h_0+s$ with $v h\equiv p\pmod s$. We have $vh\le p/4+p/2<p$. Thus $l=(p-vh)/s$ is a positive integer at most $p$. Also $s\le10h_0$ and $hM\le12h_0 M\le Y\sum_i w_i/2$ by $Y\sum w_i\ge200M$ and $Y\ge200\max(W,p)$. Hence $hM-lw_i$ lies in the low interval. Choose the row in which the alternative digit becomes $s$ after multiplication by $v$. The alternative has actual height $v w_i+sM<n$ since $v w_i<M$, $s<p$. The chosen low sum scales without wrap (its scaled total is below $n$). Adding $l$ alternatives gives
\[
                 v(hM-lw_i)+l(vw_i+sM)=pM.
\]
The alternative type is disjoint from the low stock and has enough copies.
\end{proof}

\begin{lemma}\label{fstock:inc}
Suppose $mL^8\le Y\le h$, and put $B=M/Y$. In a dyadic box of reduced fractions with $a\le A$, $b\le D'$, $AD'\le4B$, $D'\le2B$, at most
\[
                        O(B)+p^{1+o(1)}B^{3/4}
\]
actual unit types of stock at least $Y$ project to $za/b\bmod M$, for any fixed unit $z$.
\end{lemma}
\begin{proof}
Use the $p$ rows and at most $K\le4B$ rational labels as columns. Any two rows have at most $p^{o(1)}\sqrt B$ common labels. To see this, use just the common labels and repeat the fraction gcd partition and the lcm construction in Section~\ref{fstock:s2}. The first pair has maximum at most $4B$. If the previous maximum was less than $200B$, the next is at most $800BD'$. These are both below $\min(m/200,Y/200)$ for large $p$ since $B\le p/L^8$. Lemma~\ref{fstock:sign} applies to each prefix in both rows and forbids the first crossing of $200B$. At exhaustion $\sum w_i<200B$ in each divisor part. Distinct weights give the claimed intersection bound.

If column $j$ occurs in $t_j$ rows, then $\sum_j \binom{t_j}{2}\le \binom{p}{2}p^{o(1)}\sqrt B$. By Cauchy--Schwarz the total number of incidences $I=\sum t_j$ satisfies $I^2\le K(I+p^{2+o(1)}\sqrt B)$. This proves the lemma. Each incidence is exactly one actual type.
\end{proof}

\subsection{Counting all high-stock positions}\label{fstock:s4}
Start new dyadic bands at $Y=\lceil mL^8\rceil$ and consider a nonempty band $Y\le c_y<2Y$. Here $Y<M/2$ for large $p$ by \eqref{fstock:max}. Write $R=n/Y=pB$. At any type in this band, \eqref{fstock:full} with $X=Y$ leaves at most $E\ll R/L^5$ full alternatives, since $m/Y\le L^{-8}$ and $p^{o(1)}R^{-1/4}$ saves a power of $p$. All other partners have a small positive projected fraction with coordinates $<B$.

Fix one such type, with projected residue $z$. Split its projected partners into $O(L^2)$ dyadic numerator-denominator boxes. In each nonempty box choose a second type $a_0/b_0$ from its actual members. Except for at most $E$ types there is a small positive projected ratio to that type as well. Allow the type itself with ratio one. If $a/b$ is such a member, the reduced rational number $ab_0/(ba_0)$ agrees over the integers with this second ratio: their cross-products are below $B^3<M$. Its numerator and denominator are thus at most $B$. Write $g=(a,a_0)$, $k=(b,b_0)$. The cancellation factor is exactly $gk$ because the original fractions were reduced. If $A,D'$ are upper dyadic edges, then
\[
                  (A/g)(D'/k)\le 4 B .
\]
Indeed $a>A/2$ and $b_0>D'/2$ with the usual dyadic convention. After division by these fixed factors the numerator and denominator are in a dyadic box of these new sizes, the denominator bound is at most $2B$, and the new reference is $zg/k$. There are only $p^{o(1)}$ divisor parts. Lemma~\ref{fstock:inc} bounds the survivors in all parts and boxes by $p^{o(1)}B+p^{1+o(1)}B^{3/4}$. By \eqref{fstock:max}, $B\gg p^{1/2}/L^{15/4}$, so this is $o(R/L^5)$. The exceptional types from both types together number $O(L^2 E+1)=O(R/L^3)$. Multiplying by $2Y$ and summing $O(L)$ bands bounds the entire high-stock mass by $O(n/L^2)$.

At the lower end, \eqref{fstock:cap} at $\lceil m/L^8\rceil$ gives $O(n L^{-17/6})$. Adding the $O(M)$ nonunits proves the position estimate.

\section{Unit classes at square order}\label{icl}
Put $N=p^2=2m+1$. Let \(s\ge1\) be fixed. In any free sequence, restrict to any \(s\) nonzero residue classes modulo \(p\) and cap every individual multiplicity there at \(p\). The resulting number of positions is at most
\begin{equation}\label{sqb:1}
(1/3+o_s(1))p^2 .
\end{equation}
\subsection{A simultaneous configuration in the fibres}

We prove \eqref{sqb:1} by contradiction along a sequence of increasing primes. Pass to a subsequence with a fixed number \(s\) of distinct occupied classes under consideration. Suppose after capping there are at least \((1/3+\varepsilon)N\) positions. All following finite constants may depend on \(s,\varepsilon\) or on fixed rational relations extracted on the subsequence.

For each pair of quotient classes, pass to a subsequence where its ratio is either one fixed nonzero rational number modulo \(p\), or eventually avoids every fixed finite set of nonzero rational numbers. This is a finite diagonal extraction, using the enumeration of the rationals for each pair. The first alternative is an equivalence relation when identity pairs are included. In each equivalence class write the quotient residues as \(c_i b_j\bmod p\) for fixed nonzero signed integers \(c_i\) and a common nonzero reference residue \(b_j=b_j(p)\). To see this, express all ratios to a reference as fixed fractions and clear their fixed denominators. We use \(j\) here only to label an equivalence class.

Choose a rational mesh \(\eta>0\) smaller than \(1/10\) and so small that \(s\eta<\varepsilon/8\). In coordinates specified below, the stock of type \(A_i(1+pt)\) divided by \(p\) is in \([0,1]\). Round each of these \(s\) quantities down to a multiple of \(\eta\). For any choice of the nonzero integer lifts \(A_i\) of the quotient residues in a common chart, the column sum before rounding has mean at least \(1/3+\varepsilon\) over \(t\in\mathbb F_p\), since each parametrization is bijective on its fibre. The column sum is at most \(s\). Therefore a single rounded vector of total at least \(1/3+\varepsilon/2\) occurs on a set \(E\) of density at least \(\delta=\delta(s,\varepsilon,\eta)>0\). This density lower bound is chosen before the coordinates. Call indices with positive rounded entry active; each then supplies at least \(\lfloor\eta p\rfloor\) copies at every row in \(E\).

Take \(K=\lceil 12/\eta\rceil\). The finite multidimensional Szemer\'edi theorem \cite{FK} gives \(D\) such that every subset of \([D]^{s+1}\) of density at least \(\delta\) contains a translate and a positive integer dilate of the pattern consisting of zero and the first \(K+1\) points on each positive coordinate axis. Put \(L=\operatorname{lcm}(1,\ldots,D)\).

We may now choose a common quotient multiplier so that each reference \(b_j\) has a signed representative \(B_j\) with \(|B_j|<p/(2L\max_i |c_i|)\). Indeed, divide the unit cube into sufficiently small fixed boxes and use two of the first boundedly many multiples of the vector \((b_j/p)_j\) in the same box. The difference of the two multipliers is nonzero modulo \(p\) for sufficiently large \(p\). Lift the multiplier to a unit of \(C_N\). Choose the integer lifts \(A_i=c_iB_j\) in this chart, so \(0<|A_i|<p/(2L)\). Form \(E\) as above with these lifts and retain its rounded entries.

For the \(s+1\) field directions \(v=1,A_1^{-1},\ldots,A_s^{-1}\) there are a row \(t_0\) and an integer \(1\le d\le D\) such that
\begin{equation}\label{sqb:3}
t_0+\ell d v/L\in E\qquad(0\le\ell\le K+1)
\end{equation}
in every one of these directions. Average translates of the image of \([D]^{s+1}\) under the linear map with coordinate steps \(v/L\), counting preimages. Some translate has a preimage of \(E\) of density at least \(\delta\). The multidimensional theorem applied there gives \eqref{sqb:3}. The presence of consecutive points on each axis makes the dilation integer. Coincidences between directions cause no problem. Write \(r=L/d\).

There are two ways of using \eqref{sqb:3}.

\emph{Active classes in two different rational equivalence classes, or with opposite signs in one equivalence class.} Pick such a pair \(i,j\). There are positive integers \(n_i,n_j\le\lfloor\eta p\rfloor\), with \(\eta p/4\le n_i+n_j<p\), such that \(n_i A_i+n_j A_j=0\bmod p\). For opposite signs take a multiple of the fixed primitive positive relation, scaling the larger count to between \(\eta p/3\) and \(\eta p/2\). For different equivalence classes the lattice of integer solutions has determinant \(p\) and shortest nonzero length \(\lambda\to\infty\); otherwise one fixed bounded relation recurs. Also \(\lambda=O(\sqrt p)\), by applying pigeonhole to the residues of a square grid with more than \(p\) points. Extend a shortest vector to a lattice basis and reduce the other vector along it. The second vector has norm at most \(\lambda/2+p/\lambda\), whence the covering radius is \(o(p)\). A point near \((\eta p/3,\eta p/3)\) then suffices (take \(\eta<1/10\)).

In multiplier \(r(1-pt_0)\), direction \(A_i^{-1}\) in \eqref{sqb:3} puts the actual type of residue \(A_i\) at signed height \(rA_i+\ell p\). Since \(0<|rA_i|<p\), this supplies all ordinary positive heights \([rA_i]_p+qp\) for \(q=0,\ldots,K\), each with at least \(n_i\) copies. The same holds simultaneously for the other type and \(n_j\). Put the selected positions in level zero initially. Their positive sum is divisible by \(p\) and less than \(N\), because there are fewer than \(p\) positions. Moving each position independently by zero through \(K\) levels adds any multiple of \(p\) through \(pK(n_i+n_j)\ge N\). All position counts fit at every level even if every term of one residue is put in the same level. This yields exactly \(N\).

\emph{All active classes on one rational ray with a common sign.} Write \(A_i=B e_i\) for the active indices with fixed positive integers \(e_i\) of gcd one; include their common sign and the gcd of the active coefficients in the nonzero integer \(B\). It is prime to \(p\). Use direction 1 of \eqref{sqb:3} and multiplier \(B^{-1}r(1-pt_0)\bmod N\). At the three rows indexed by \(\ell=0,1,2\), the active types now have actual positive heights
\[
                            e_i(r+\ell p).
\]
These integers are less than \(N\) for large \(p\). In each row there are \(h_i\) copies available with \(h_i\) the floor of \(p\) times the rounded stock. We have \(V=\sum e_i h_i\ge(1/3+\varepsilon/3)p\). The coefficient sums from one row include every integer of \([C,V-C]\) for a fixed \(C\). Indeed, choosing one coefficient \(e\), reserve a bounded number of copies of the others to attain all residues modulo \(e\) with bounded weights; their residues generate \(C_e\). Copies of \(e\) extend this to a consecutive interval up to \(eh_e\), apart from a bounded initial segment. Every remaining term extends that interval by its weight. Constants can be taken uniformly over the finitely many possible active subsets.

Choose the three row coefficients
\[
       w_2=\lfloor(p-r)/3\rfloor,\quad
       w_0=w_2+r,\quad w_1=p-2w_2-r .
\]
Each lies in \([C,V-C]\) for large \(p\), since \(r\le L\) is bounded. They sum to \(p\) and \(w_1+2w_2=p-r\). Their actual positive weight is \(rp+p(p-r)=N\). This contradiction proves \eqref{sqb:1}.
\subsection{A frequently occurring unit}\label{ivsq:frequent}
Suppose a unit has at least $cN$ copies for fixed $c>0$. The largest complete block has weight $M\ge cN$. If it has an exterior term, then $2\le k=\lfloor N/M\rfloor\le1/c<p$ and $kM<N$, since $N$ has no proper divisor above $p$. Every exterior fraction has reduced denominator at least $p$ and the least common multiple of any of the Farey denominators is a unit. The proof in Appendix~\ref{app:coarse} with $Y=\lfloor N/(4k^2)\rfloor$ now discards $O_c(1)$ terms, as in Section~\ref{halfproof}. The remaining terms have total less than $N$ in one multiplier. The endpoint argument in the proof of Proposition~\ref{prop:halfendpoint} uses only this bounded loss, the oddness of $N$ and the invertibility of two. Applied with $Q=N$, it shows that a nonrectifiable sequence of length at least $(N+1)/2$ has length exactly $(N+1)/2$ and is $2^{(N-5)/2}3^2(-1)$ up to multiplication by a unit.

\section{Counting relations at square order}\label{irat}
Put $N=p^2$, $L=\log(2N)$. Write $v_x$ for the multiplicity of a unit $x$, $\bar x$ for its image modulo $p$, and $M$ for the largest weight of a complete block. The following estimate describes positions occupied by units of high multiplicity after projection modulo $p$. For any fixed \(A>0\) and \(p/L^A\le H\le p\), if the largest complete-block weight is below \(N^{.68}\), all but \(o_A(N)\) positions on unit types of stock at least \(H\) project into a set of the form
\begin{equation}\label{sqr:1}
a\,\mathcal R(C_0p/H),\qquad
       \mathcal R(T)=\{u/v\bmod p:1\le |u|,v\le T\},\quad a\in\mathbb F_p^\times.
\end{equation}

\subsection{Local inputs and their range}

Suppose along a subsequence the free sequence has at least \(cN\) positions for fixed \(c>0\) and maximum complete weight \(M<N^{.68}\). A complete block has positive total \(M\) and represents every integer from zero to \(M\) in its chart. Theorem~\ref{th:main} bounds kernel positions by \(p-1\). Put $J_0=\lfloor pN^{-.009}\rfloor$. For the frequent units there is the component decomposition of Sections~\ref{sec:classes}--\ref{sec:finish}. All but \(o(N)\) positions are on components of mass less than \(1.5p\). Their edges are the positive rational relations of height at most \(N^{.045}\) between physical types. We record the transfer checks here.

\par\noindent The capped-stock bound on units in Section~\ref{square} discards \(O(L^{5/2}(N J_0)^{2/3})=o(N)\) positions. The largest unit stock is at most \(M\). If it exceeds \(pN^{.0091}\), reserve that stock as ones and apply Lemma~\ref{lem:group} to a dyadic stock band \([H',2H')\) with \(H'\ge J_0\) and mass \(\gg_c N/L\). As in Section~\ref{halfproof}, with \(D=10N/h\), \(R=10N/H'\), the count divided by \(R\) is \(O(L^3(R^{-.15}+N^{-.0182}))=o(1/L)\). Here \(R\gg N^{.32}\), \(hJ_0/N\gg N^{.0001}\), and the tested denominators are less than \(p\). Thus \(h\le pN^{.0091}\). The lower cardinality input \(|A_{\rm freq}|\gg pN^{-.0103}\) follows, as does the upper bound \(O(pN^{.009})\) from the bound \(|S|<N\).
\par\noindent The reset, component, window and positive-pair arguments use these cardinality and stock bounds, as explained in Section~\ref{halfproof}. Their changes of chart at square order are justified in Section~\ref{square}; in particular all small Farey denominators are units, and the kernel used in the positive-pair sieve vanishes at every nonzero nonunit frequency. For the heavy-component estimate the shortest-gap argument uses \(0,r,\ldots,(p-1)r\) for a unit \(r\); some gap is strictly less than \(p\), since equality of all gaps would make \(r\) a multiple of \(p\). The complementary negative certificate and its unit checks are in Section~\ref{square}. Before numerical simplification the heavy mass is \(O(L^2N^{1-.0044}+LpN^{.0103+.045}(1+N^{.09+.30}))=o(N)\).
\par\noindent For any set of representatives from distinct components, retain exactly \(\lceil H\rceil\) copies of each. In our use there are \(n\gg_c p\) representatives and \(n\le N/H\), up to harmless integer rounding. The resulting sequence has length \(\gg_cp^2/L^A>N^{.999}\), maximum complete weight still below \(N^{.68}\), and exactly \(n\) frequent types. The cardinality bounds required by the reset and positive-pair proofs hold directly. Each new component is a singleton because no original edge joins representatives. Its label is therefore the physical unit itself. In particular distinct representatives have no signed rational relation modulo \(N\) of height at most \(N^{.279}\). For oriented positive fractions \(c/b=v/d\), \(1\le d\le v<p\) with both coordinates at most \(H/2\), in any dyadic rectangle of maximum numerator endpoint \(V\) there are \(O(VN^{-.0044})\) partners per label. This is Proposition~\ref{prop:positive} with the square checks above; these coordinates fit the singleton capacities. In any unit multiplier at most \(N^{.141}\) representatives have height at most \(2p\).

We also need the following estimate for truncated multiplicities.
\begin{equation}\label{sqr:2}
\sum_{x\ {\rm unit}}\min(v_x,T)
                          \ll (NT)^{2/3} L,\qquad 1\le T\le p.
\end{equation}
We first give an integer subset-sum lemma.

\begin{lemma}[A progression of ordinary subset sums]\label{ivsq:prog}
Let $b\ge10$ distinct integers in $(M/2,M]$ each have $H\ge1$ copies, where $M,H$ are integers. If $Hb^2\ge440M$, their ordinary subset sums contain
\[
 a,a+s,\ldots,a+Ms,\qquad
 1\le s\le\frac{5M}{2b},\qquad a+Ms\le\frac{45M^2}{b}.
\]
\end{lemma}
\begin{proof}
Let $r(z)$ be the number of unordered pairs of distinct types summing to $z$ and $B_i=\{z:r(z)\ge i\}$. For fixed $z$, its $r(z)$ pairs are disjoint in types, hence supply $Hr(z)$ disjoint pairs of physical positions. Choose $z_0$ with $r(z_0)=r_0$ maximal. The levels of size less than $b/2$ contribute at most $b^2/4$ to the sum of the level sizes, since $r_0\le b/2$. Thus for the last level $R$ of size at least $b/2$,
\[
 \sum_{i=1}^R |B_i|\ge b(b-1)/2-b^2/4\ge b^2/5.
\]
Form slots $1\le j\le\lfloor HR/8\rfloor$ and set $E_j=B_{\lceil8j/H\rceil}$. The number of slots containing $z$ equals $\lfloor H\min(R,r(z))/8\rfloor$. Since all possible $z$ are in $(M,2M]$, the slot sizes sum to at least $Hb^2/40-M\ge10M$. Retain the shortest initial segment of length $k$ with total size at least $5z_0$. Then
\[
 k\le1+10z_0/b\le21M/b,\qquad k\le Hr_0/8.
\]

Every slot permits zero or one of its entries. We find a common divisor $s\mid z_0$ and a subcollection of slots such that every retained entry is divisible by $s$ and the normalized optional sums cover $C_{z_0/s}$. Start with $s=1$. If the current sumset in $C_{z_0/s}$ is proper, take its stabilizer $K$, of index $d\ge2$. For any slot meeting a nonzero coset of $K$, its enlarged set $C_j=\{0\}\cup(E_j/s)$ meets at least two cosets. Consequently $|C_j+K|-|K|\ge |E_j|/2$. Entries have distinct residues in this chart because the unscaled entries span less than $z_0$. By Kneser's addition theorem the sum of these gains is at most $z_0/s$. Discard these slots and replace $s$ by $sd$. All remaining entries are divisible by the new $s$. The sum of the original sizes discarded over all steps is strictly less than $4z_0$, by geometric decrease of the modulus. At least $z_0$ weight of slots remains, so the process terminates with full coverage. Each surviving slot has at least $b/2$ distinct multiples of $s$ in an interval of width $M$, giving $s\le M/(b/2-1)\le 5M/(2b)$. Each has at most $2M/s$ entries, so $z_0\le2kM/s$, in particular $s\le2k$.

For a required residue in the last quotient choose the optional entries and go through their original slots in order. A nonzero choice at slot $j$ has at least $8j$ disjoint physical representations. Fewer than $2j$ positions have been used, so a fresh representation exists. The chosen sum is at most $2kM$, is a multiple of $s$, and leaves at least $Hr_0-2k\ge6k$ disjoint pairs of sum $z_0$. Take $a=s\lceil2kM/s\rceil$. Every target $a+is$ for $0\le i\le M$ has a chosen sum in its residue modulo $z_0$, below the target. Pad with pairs of sum $z_0$. The target is at most $2kM+(M+1)s\le5kM$, so fewer than $5k$ pivot pairs suffice. Finally $2kM+(M+1)s\le45M^2/b$ by $k\le21M/b$, $s\le5M/(2b)$ and $M\ge10$. This proves the assertion.
\end{proof}

\begin{proof}[Proof of \eqref{sqr:2}]
For each integer $1\le H\le T$ put $D_H=(N^2/(4H))^{1/3}$, $M=\lceil D_H\rceil$, $m=\lceil64M^2/N\rceil$. Then $M^2/N>.39$, $m\ge25$, $m\le67M^2/N$ and $M\le1.001D_H$. If one multiplier puts $m$ distinct prime heights of multiplicity at least $H$ in $(M/2,M]$, apply Lemma~\ref{ivsq:prog} to $b=\lfloor.8m\rfloor\ge.76m$ of them. Indeed $Hb^2/M\ge.76^2\,64^2/4>440$. Its progression ends below $45M^2/(.76m)<N$, and $s\le3.3M/m<.004Hm$. At most one of the remaining prime types divides $s$, as the product of two exceeds $M^2/4>s$. There are at least $(.2m-1)H$ coprime positions. Reserve $s-1$ of them, whose subsums fill $C_s$, since adding a unit strictly enlarges any proper nonempty intermediate sumset. If the progression starts at $a$, then every target in $[a+(s-1)M,a+sM]$ is obtained by choosing its residue relative to $a$ from the reserve and filling the rest from the progression. This interval has width $M$ and lies below $N$. At least $.196Hm$ unused positions remain, of total weight greater than $.098HmM\ge .098(64/4)N>N$. Appending them reaches $N$.

By the prime number theorem, $(M/2,M]$ contains $\gg M/\log M$ primes for large $p$, and at most one of them divides $N$. Averaging over unit multipliers therefore bounds the number of unit types of multiplicity at least $H$ by $O(Nm\log M/M)=O(N^{2/3}H^{-1/3}\log(2N))$. Summing over $H\le T$ proves \eqref{sqr:2}.
\end{proof}

\subsection{Ambient count for any choice of representatives}

Put \(K=\lfloor H/1000\rfloor\). Take nonnegative weights \(w_i\) of total \(K\), equal to \(K\) times the law of \(K+U_0+\cdots+U_{99}\), where the independent uniform integer variables start at zero; the lengths of their supports are \(\lfloor K/2\rfloor\) for \(U_0\) and \(\lfloor K/500\rfloor\) for the others. The support lies in \([K,2K]\) and the weights are bounded. On \([1.22K,1.44K]\) they are at least 1 for large \(p\), since every sum of the 99 shorter variables leaves an admissible value for the first variable.

For the set \(B\) of \(n\) representatives define \(P(z)=\sum_{ib=z,\ b\in B}w_i\) on \(C_N\). With unnormalized Fourier transform,
\begin{equation}\label{sqr:3}
\sum_zP(z)^2\ll nK,\qquad
         \max_{r\ {\rm unit}}|\widehat P(r)|\ll K N^{.23}.
\end{equation}
For the first bound the diagonal costs \(O(nK)\). Off the diagonal, \(ib=jc\) gives a positive reduced fraction in the singleton partner box; cancellation is legal since the indices are smaller than \(p\). The fraction is unique by cross multiplication, and in a rectangle with numerator endpoint \(V\) each pair contributes \(O(K/V)\). The partner bound summed over \(O(L^2)\) rectangles gives \eqref{sqr:3}.

For the second bound, we use a wider window for these singletons. If more than \(N^{.23}\) types in a unit chart had positive height at most \(N^{.52}\), some dyadic band would have \(m\gg N^{.23}/L\) types. Divide their heights by their gcd, a unit, to obtain primitive heights in \((v/2,v]\). One has \(v>N^{.279}\), or two heights would violate the signed separation. The Lemma~\ref{lem:padding} supplies an interval starting at most at \(3v^2/m<N\): reserve \(\lceil 2v/m\rceil+O(1)=o(H)\) copies per type to obtain consecutive sums, then append at least \(H/2\) copies per type. Its endpoint is \(\gg H m v>N\) since \(.5+.23+.279>1\). This contradicts freeness. Apply the window with both signs. For all remaining labels with \(\|rb\|_N>N^{.52}\), the 99 short uniform factors alone bound the contribution per label by \(K(CN/(K N^{.52}))^{99}=K N^{-1.98+o(1)}\). This proves \eqref{sqr:3}.

Let \(T_N\) be the weighted count of
\[
                     ib+jc+x=0\pmod N,\qquad b,c,x\in B,
\]
and \(T_p\) the count over the same actual labels with the congruence reduced modulo \(p\). Fourier inversion and \eqref{sqr:3} give
\begin{equation}\label{sqr:4}
|T_N-T_p/p|\ll K N^{.23}\sqrt{nK}\sqrt n .
\end{equation}
Indeed the zero and nonunit frequencies are exactly the lifted quotient characters, contributing \(T_p/p\). On the remaining frequencies use one supremum and Cauchy--Schwarz with Parseval on \(P\) and \(1_B\).

We next give an upper bound on \(T_N\). For \(b=c\), the possible \(x\) lie in a window of length \(4K\) beginning at one in multiplier \(-1/b\); there are at most \(N^{.141}\) choices and \(O(K)\) pairs of indices per choice. For distinct labels let \(\lambda_N\) be the shortest length of their relation lattice \(\{(u,v):ub+vc=0\bmod N\}\). When \(\lambda_N\le100K\), divide a shortest relation by the ordinary gcd, a unit modulo \(N\). Neither coordinate vanishes. A same-sign relation would give an index-one witness: for coprime \(u,v>0\) choose \(1\le z\le v\) with \(uz\equiv N\bmod v\); then \(w=(N-uz)/v>0\), and the chart \(z/b\) sends \(c\) to \(w\). Both coefficients are within the available stocks, and \(z<p\). Thus only positive \emph{ratios} occur. For each fixed target \(x\), two solutions differ by a vector collinear with this primitive relation: the determinant is divisible by \(N\) and has absolute value at most \(200K^2<N\). A pair in the rectangle of numerator endpoint \(V\) admits \(O(1+K/V)=O(K/V)\) choices per target, as \(V\le200K\). The positive-pair bound gives a total \(O(n^2 K L^2N^{-.0044})\).

For \(\lambda_N>100K\) an ambient congruence would itself give a witness. The chart lattice \(\{(z,w):zc=wb\bmod N\}\) is a rotation of the relation lattice, of determinant \(N\). Its shortest length \(\lambda_N\le2p\) by the shortest-gap argument. Choose a basis starting with a shortest vector and reduce the second along it. The lengths are bounded by \(\lambda_N\) and \(\lambda_N/2+N/\lambda_N\). Rounding to the nearest lattice point in this basis costs at most \(3.5N/\lambda_N\). If the resulting point has both coordinates divisible by \(p\), add one basis vector having a unit coordinate; there is one since the lattice contains \((b,c)\). This costs at most another \(4N/\lambda_N\). The new point has two unit coordinates. Applying this near \((N/(8K),N/(8K))\) produces positive chart heights \(z,w\le .20N/K\) (strict inequalities at the endpoints follow from \(\lambda_N>100K\)). Thus \(iz+jw<N\) and the reserved \(x\) has actual height \(N-iz-jw\). Stocks allow the single extra position even if \(x\) repeats one of the two labels. This excludes the remaining triples. We have proved
\begin{equation}\label{sqr:5}
T_N\ll nK N^{.141}+n^2 K L^2 N^{-.0044}.
\end{equation}

\subsection{Projected pairs and the transfer to physical mass}

Call an ordered pair far if the shortest relation between its two projected labels modulo \(p\) has Euclidean length greater than \(10^4p/K\); denote the number by \(F\). The projected relation lattice has determinant \(p\), shortest length \(\lambda_p\le2\sqrt p\), and covering radius at most \(3.5p/\lambda_p\) by the same reduced-basis argument (no unit restriction here). For each far pair and each target \(x\), its affine solution lattice covers the plane within distance \(0.001K\). The square \([1.22K,1.44K]^2\) therefore contains \(\gg K^2/p\) solutions. Indeed round every point in the square with a boundary strip of width \(0.001K\) removed; its area is covered by fundamental nearest-point cells of area \(p\) centered inside the full square. The weights there are at least one. Consequently \(T_p\gg F n K^2/p\).

Together \eqref{sqr:4} and \eqref{sqr:5} imply, uniformly over representative choices whenever \(n\gg_c p\),
\begin{equation}\label{sqr:6}
F\ll_{A,c} n^2 N^{-.003}.
\end{equation}
To check the margin divide \eqref{sqr:4} and \eqref{sqr:5} by \(n^3K^2/N\), using \(K\ge p/L^{A+o(1)}\) up to an absolute factor. The three relative errors are at most \(N^{-.02+o(1)}, N^{-.359+o(1)}, N^{-.0044+o(1)}\), respectively. A non-far pair has projected ratio in \(\mathcal R(10^4p/K)\): both coordinates of a short relation are nonzero since \(10^4p/K<p\), and the denominator is invertible.

Now take, in each light component, the physical types of stock at least \(H\) and let their total mass be \(W_b\). Omit empty components. The removed heavy components cost \(o(N)\); low-stock terms are outside the current assertion. If \(W=\sum_b W_b\) is a positive fraction of \(N\), then \(n\gg p\), since \(H\le W_b<1.5p\). Select one representative per component independently, with probability proportional to its physical stock. For any selection \eqref{sqr:6} bounds the total weighted far pairs by \((1.5p)^2 F=o(N^2)\), since \(n\le N/H\ll p L^A\). Taking expectation gives the same estimate for pairs of physical positions in distinct components. Same-component pairs cost at most \(1.5pW=o(N^2)\). Some actual label position then has only \(o(N)\) far partners. Since \(K=\lfloor H/1000\rfloor\), this proves \eqref{sqr:1}. If \(W/N\to0\) the claimed exceptional mass bound is automatic. These alternatives on subsequences prove the uniform little-oh formulation.

Take $H=\lceil\delta p\rceil$ for fixed $0<\delta<1$. By \eqref{sqr:1}, all but $o_\delta(N)$ high-multiplicity positions lie in a bounded number of classes. Equation~\eqref{sqb:1} bounds their number after capping each stock at $p$ by $(1/3+o_\delta(1))N$. In each class at most one type has stock above $p$. Indeed two distinct lifts $x,y$ in the class have $y/x=1+dp$ with $d$ a unit modulo $p$. In the multiplier $[d^{-1}]_p/x$ their heights are $a$ and $a+p$, where $a=[d^{-1}]_p$. Taking $a$ of the former and $p-a$ of the latter gives $p^2$. Each stock is at most $M<N^{.68}$, so restoring the excess in these boundedly many classes costs $o_\delta(N)$ positions. This proves the same upper bound for the full mass at multiplicities at least $\delta p$.

\section{Auxiliary estimates for composite orders}\label{app:composite}
Three estimates enter the semiprime classification in Section~\ref{sem:proof}: the near-diagonal equality (Section~\ref{aux:Aff}), the bound for the mass above one residue (Theorem~\ref{aux:D:main}), and the deletion of whole types (Lemma~\ref{aux:Del:tail}). We prove them in this order. The last subsection gives the corresponding class estimate at balanced three-factor orders used in Section~\ref{three:balanced}.
\subsection{Transfer to two distinct primes}\label{aux:C}
\begin{theorem}\label{aux:C:positive}
For sufficiently large primes $p\le q<2p$ one has $\Ia(pq)=pq$.
\end{theorem}

\subsubsection{Transferring the analytic estimates}\label{aux:C:sub1}\label{aux:C:transfer}
Hereafter $N=pq$, $p<q<2p$, $X=\sqrt N$, and $L=\log(2N)$. Thus $X/\sqrt2<p<X<q<\sqrt2X$. Assume a free sequence of length $N$. Use the parameters of the prime argument:
\[
j=.009,\quad a=.0103,\quad e=.0124,\quad b_0=.0095,\quad B=.045,\quad J=\lfloor XN^{-j}\rfloor .
\]
We spell out the changes to the prime-square transfer Section~\ref{square}. Every multiplier used for a change of generator must lie in $\U$.

\paragraph{Nonunits and large multiplicity.}
A zero term gives the desired selection. Among nonzero terms of order $p$, division by $q$ gives a free sequence modulo $p$: any unit multiplier modulo $p$ lifts to a unit modulo $N$, with the original heights $q$ times the reduced heights. The analogous assertion holds for terms of order $q$. By Theorem~\ref{th:main} these two classes contain at most $p+q-2$ positions in all for sufficiently large $p$. Keep all positions in the initial complete-interval argument of Section~\ref{app:coarse}. As in Section~\ref{square}, its conclusion gives a maximum unit multiplicity $<11N^{2/3}$. In a hypothetical complete interval of weight $M\ge11N^{2/3}$, $k=\lfloor N/M\rfloor<p$, $kM<N$ since $q$ is the largest proper divisor and $M<N$, and every nonzero height divided by $N$ has reduced denominator at least $p$. Farey denominators and all prime factors of the successive least common multiples are at most $k$. These are the divisibility and invertibility checks for that argument. Only after this step omit nonunits.

\paragraph{Unit types and local counts.}
Let $A$ be the unit types of multiplicity at least $J$. In averaging over prime heights at most $p$ and $q$ must be discarded. The capped multiplicity bound of Section~\ref{sec:classes} gives $\sum_{x\in\U}\min(c_x,J)\ll L^{5/2}(NJ)^{2/3}=o(N)$.
The subsequent interval and component arguments of Sections~\ref{sec:interval}--\ref{sec:local} use the checks detailed in Section~\ref{square}. More explicitly, the orders $\lceil4N/U\rceil$ and $10N/U$ at the grouped tests are $o(X)$ as $U/X$ grows by a positive power of $N$; at the raw reset $4\lceil4N/U\rceil\le J/2=o(X)$. All these denominators are $<p$. The nested tests only increase $U$. Gcds of unit heights and least common denominators of the primitive prefixes are units. The coordinates of composed positive component edges are at most $N^{2B}$, and the negative type relations used for label separation have coordinates $<N^{.325}<p$. Their legal multiplier follows from Lemma~\ref{aux:C:bezout}. In the translated-window restart a gcd of differences divisible by $p$ or $q$ would leave at most $1+\lfloor2X/p\rfloor\le3$ distinct heights in a span of $2X$; that restart retains more than $N^{.337}/2$ distinct types. The other translated-window denominators are $\le2\sqrt{N/s}=o(X)$ for $s>N^{.337}$. These checks give the same bounds as in Section~\ref{square}:
\[
 \begin{gathered}
 .999XN^{-a}\le|A|\le2XN^j,\qquad \sum_b n_b>.999N,\qquad n_b\le XN^{a+B},\\
 f_b\le2N^{2B},\qquad M_b\ge\max(.998n_b,J/2).
 \end{gathered}
\]
Each label $b$ is a unit. Its component represents all coefficients in $[f_b,M_b]$, with the reserved copies in Section~\ref{sec:classes} unused; the components are disjoint. Distinct labels have no signed unit fraction with maximum coordinate $\le N^{.279}$. In any unit chart the windows $[1,2X]$, $[1,2XN^{a+B}]$ contain at most $N^{.141}$ and $N^{.30}$ labels respectively; the first bound also holds for types. A translated window of span $2X$ contains at most $N^{.337}$ types.

\paragraph{Two boxes for positive relations.}
Orient $dc=vb$ with coprime unit coordinates $d\le v$, $d\le.9M_c$, $v\le.9M_b$. Count in each box separately:
\[
 (d,v)\in [1,X]^2\qquad\text{or}\qquad 1\le d<p,\quad 1\le v<q .
\]
Within either box a ratio has at most one positive reduced representative since the determinant has absolute value less than $N$. Both boxes have $d\le X$, $v<2X$. For dyadic upper endpoints $P,Q$ of $v,d$, the number of partners of a fixed $b$ in either box is $O(PN^{-.004})$. Here are the details affected in Proposition~\ref{prop:positive}.

Write $V=X/P$. For $V<N^{.041}$ the denominators $d\le N^{.01}$ account for at most $N^{.151}$ partners by the first positive window. For larger denominators use the legal chart $d/b$ and the two-component interval from Section~\ref{sec:count}, which starts at $F=df_b+v(f_c+d)$. If $F>N$ then $dv>N-O(XN^{2B})$. Writing $D_*,V_*$ for $X,X$ or $p,q$, the relations $D_*V_*=N$, $d\le D_*$, $v\le V_*$ show that $D_*-d$ and $V_*-v$ are both $O(N^{2B})$. This costs $O(N^{4B})$ partners. For each remaining denominator with dyadic partner multiplicity $m$, the same disjoint extensions and reflection leave an empty arc of length at least $mN/(100VN^j)$.

Set $h=\lfloor mN/(400VN^j)\rfloor$. With counting convolution on $C_N$ take
\[
 f=f_h*K_p*K_q,\qquad
 f_h=h^{-1}1_{[0,h-1]}*1_{[-h+1,0]},\qquad
 K_s=s^{-2}1_{[0,s-1]}*1_{[-s+1,0]} .
\]
Here $h\gg N^{.95}$ and the support fits in a translate of the empty arc since $2(h+p+q)<4h$. Normalizing Fourier coefficients by $1/N$, they are nonnegative and sum to $f(0)\le1$; the constant coefficient is $h/N$. A character of order $s=p$ or $q$ has zero sum over $[0,s-1]$. Thus only unit frequencies survive off zero. With $S_b(y)=\sum_{x\in A}\exp(2\pi i y(x/b)/N)$, weighted Cauchy--Schwarz gives
\[
 (h/N)^2 |A|^2\le \sum_{k\in\U}\widehat f(k)|S_b(kd)|^2.
\]
For a unit $k$, the Fej\'er estimate of Section~\ref{sec:count} applied in the chart $k/b$ gives
\[
 \sum_{1\le d\le X}|S_b(kd)|^2\le200X|A|N^{.337}.
\] Summation gives the same relative bound $O(N^{.337+a+2j-.5}V^3)$, besides the two discarded counts divided by $P$. All three are $O(N^{-.004})$.

For $N^{.041}\le V\le N^{.221}$ the upper endpoint $P<X$ lies in the original range of Section~\ref{sec:count}. All moduli in Chowla's theorem there are ordinary integer denominators; their numerators are coprime by reduction. In the small rectangle the charts $r/b$ have $0<|r|\le160N^{.009+.221+.103}<p$. In the large rectangle only the determinant $N$ of $z\equiv rx/b\pmod N$ and divisors of $|r|$ enter; there is no division by $r$ modulo $N$. The moments and scalar comparisons of Section~\ref{sec:count} and Section~\ref{sec:prime-parameters} therefore apply with their original strict margins. This proves the partner bound.

\subsubsection{Short relations and collisions}\label{aux:C:sub2}\label{aux:C:count}
\begin{lemma}\label{aux:C:bezout}
Every unit slope $t$ has a signed representative $dt\equiv\pm v\pmod N$ with $d<p$, $v<q$, and $d,v$ coprime units. Given a negative relation $dc=-vb$ with coprime unit coordinates and $dv<N$, there is a unit chart in which $b,c$ have positive heights $k,l$ with $vk+dl=N$.
\end{lemma}
\begin{proof}
The $p$ cyclic gaps of $0,t,\ldots,(p-1)t$ average $q$. If every gap were $q$, all points would be multiples of $q$. Thus one gap is $v<q$, with absolute index difference $d<p$. It is a unit as it equals $\pm dt$ modulo $N$. Cancel the gcd. For the second assertion interchange labels so $d\le v$. Choose $1\le k\le d$ with $vk\equiv N\pmod d$ and put $l=(N-vk)/d>0$. Any prime factor of $N$ dividing one of $k,l$ divides both. If $d<p$, $k$ is a unit. Otherwise such a factor would yield $N\ge p(v+d)\ge2p^2>N$, impossible. Now $\left(k/b\right)c\equiv l\pmod N$ by the negative relation. If $v\in[f_b,M_b]$ and $d\in[f_c,M_c]$, the component representations lift to disjoint original positions of total weight $N$.
\end{proof}

Consider a dyadic band $T\le n_b<2T$ starting at $T=1.6X$. Retain a larger of the two classes of labels according as their representatives modulo $q$ are in $[1,(q-1)/2]$ or its negative. Any two retained labels satisfy $c\not\equiv-b\pmod q$. Apply the short slope lemma to their ratio and orient $d\le v$ (swapping when necessary preserves $d<p$, $v<q$). Both coordinates are $<\sqrt2 X<.9(.998)T$. A negative relation is dealt with by the lemma; a positive one with $v\le2N/T$ by the positive partner bound in the second box. Otherwise choose $1\le v'\le v$ with $dv'\equiv N\pmod v$ and put $d'=(N-dv')/v$. Then
\[
  d'v+dv'=N,\qquad 0<d'<T/2,\qquad d'v'<N,\qquad d'c=-v'b\pmod N.
\]
A factor of $N$ dividing either complementary coordinate divides both. Since $v'<q$, such a factor must be $p$. In that case $v\ge v'\ge p$, so $d'<N/v\le q$; since $q<2p$ we get $v'=d'=p$. Hence $v+d=q$ and $dc=vb$ gives $c\equiv-b\pmod q$, excluded by the choice of the retained class. In all other cases the complementary coordinates are units and coprime (their gcd divides $N$). Both fit the upper capacities, so the negative certificate applies.

Every remaining negative pair must have a coordinate $<2N^{2B}$, with the other $\le T$. Orient with the small denominator. The wider positive window in the opposite chart bounds these partners by $O(N^{2B+.30})$ per label. Positive partners contribute $O(L(N/T)N^{-.004})$, on summing over dyadic rectangles. Bounding unordered pairs bounds the number of retained labels by twice the maximum oriented count plus one. Doubling for the full band and summing over bands gives heavy mass
\[
 O\big(L^2N^{1-.004}+LX N^{a+B}(1+N^{2B+.30})\big)=o(N).
\]

For each light label put $K_b=\lfloor.9\min(M_b,X)\rfloor$ and form the two lists $\pm i b$, $1\le i\le K_b$. Keep only unit indices. Only $O(1)$ entries per label were discarded, and there are $o(N)$ labels. Since $n_b<1.6X$, $K_b\ge(.9\cdot.998/1.6)n_b-1$. The light mass exceeds $.997N$ for large $p$, hence the total retained length $H>1.1N$.
For an equal-sign collision the common gcd of the indices is a unit, and cancellation gives a relation in the first box. Each pair in a dyadic numerator interval contributes at most $2K_b/P$ collisions per sign. The positive partner bound thus gives $O(L^2N^{-.004}H)=o(H)$. For opposite signs, a reduced negative pair has product $<N$ and fits the upper capacities. A coordinate is below $2N^{2B}$, whereas the larger exceeds $N^{.279}$ by separation. Using the smaller for the denominator, the short positive window counts $O(N^{2B+.141})$ partners per label. Each pair contributes $O(X/N^{.279})$ multiples. This costs $O(N^{1+j+2B+.141-.279})=o(N)$. Entries of a single label are distinct since $2K_b<N$. There are then at least $H-o(H)-o(N)>N$ distinct entries, a contradiction. This proves Theorem~\ref{aux:C:positive}.

\subsection{The fixed-ratio range}\label{aux:W}
Put $N=pq$, $X=\sqrt N$ and $R=q/p$. A sequence is \emph{free} if under every common unit multiplier no nonempty selection of its positive representatives has integer sum $N$. Thus $I_1(N)=N$ exactly when no sequence of length $N$ is free. Here and below sufficiently large means sufficiently large $p$, uniformly in the stated range.
\begin{theorem}\label{aux:W:th:strip}
For sufficiently large primes $p<q\le 13p/5$, one has $I_r(pq)=pq$ for every integer $r\ge1$.
\end{theorem}

\subsubsection{Analytic inputs and uniformity}\label{aux:W:sub1}
We use Sections~\ref{sec:interval}--\ref{sec:count}, Section~\ref{sec:prime-parameters}, and Appendix~\ref{app:coarse} of the prime argument, with the composite-modulus checks of Section~\ref{square} and Section~\ref{aux:C}. We record the needed input and the changes to its range here. Write $L=\log(2N)$, $j=.009$, $a=.0103$, $B=.045$, $J=\floor{XN^{-j}}$. If a length-$N$ sequence is free, its frequent unit types of multiplicity at least $J$ split into disjoint components with unit labels $b$. Each type in component $b$ equals $\lambda b$, $1\le\lambda\le N^B$. Write $n_b$ for the mass of the component. In the chart sending $b$ to $1$ its positions realize every integer coefficient in $[f_b,M_b]$, with
\[
 \sum_b n_b>.999N,\quad n_b\le X N^{a+B},\quad
 f_b\le2N^{2B},\quad M_b\ge\max(.998n_b,J/2).
\]
There are at most $2XN^j$ labels. Distinct labels have no signed relation with coprime unit coordinates both at most $N^{.279}$. In any unit chart the positive intervals $[1,2X]$ and $[1,2XN^{a+B}]$ contain at most $N^{.141}$ and $N^{.30}$ labels respectively.
For a fixed first label $b$, count positive relations $dc=vb$ with coprime unit coordinates $d\le v$, $d\le.9M_c$, $v\le.9M_b$. In each dyadic rectangle with numerator upper endpoint $P$ there are $\bigO(PN^{-.004})$ partners. For the power range $q\le p^{51/50}$ we use only the square $d,v\le X$. For Theorem~\ref{aux:W:th:strip} we also use $d<p$, $v<q$.
\par\smallskip
\noindent\textbf{Checks on uniformity.}
In the power range $p\ge N^{50/101}$, $q\le N^{51/101}$, and $R\le N^{1/101}$. The two nonunit subgroups together contribute at most $p+q-2$ positions by Theorem~\ref{th:main} and lifting units. They are kept in the initial complete-interval argument of Section~\ref{app:coarse}. There its Farey order is at most $N^{1/3}/11<p$ and a putative interval weight $M\ge11N^{2/3}$ exceeds the largest proper divisor $q$. The reduced denominators of nonzero heights divided by $N$ are at least $p$. All prime factors of the least common multiples of the Farey denominators are units. The subsequent averaging over unit prime heights loses at most two primes. These give the same unit multiplicity and capped mass bounds as in Section~\ref{aux:C}.
The grouped Farey orders are $O(XN^{-.0103})$ for the maximum-multiplicity test and $O(XN^{-.035})$ for the grouped reset. The raw test has $4\lceil4N/U\rceil\le J/2<p$ whenever it is used. The medium-numerator test has $U\ge J P/16$, $P>N^{.279}$. Orders only decrease under extension. The primitive prefix denominators are units, and the type relations for separation have coordinates $<N^{.325}<p$. In the translated-interval restart, a nonunit gcd of differences would leave at most $1+2X/p\le 1+2N^{1/202}$ distinct heights, whereas more than $N^{.337}/2$ survive. Its other denominators are at most $2\sqrt{N/s}$ for $s>N^{.337}$. These bounds verify the input to the short-interval estimates under the stated change of range.
In the positive partner estimate the two interval convolutions of Section~\ref{aux:C} kill the frequencies of orders $p,q$, and $p+q=o(N^{.95})$ fits the support bound. The small-rectangle auxiliary chart has multiplier of absolute value at most $160N^{.009+.221+.103}<p$. The remaining large-rectangle argument uses the lattice determinant $N$, integer divisors, and the same scalar margins. For the extra rectangle in the fixed-ratio range, $d\le X$, $v\le\sqrt{13/5}X<2X$, and the determinant of two representatives in the box has absolute value $<N$. In the large-numerator argument, if $dv>N-O(XN^{2B})$ near its top corner, then $p-d,q-v=O(N^{2B})$, since both side lengths are comparable with $X$. The excluded count is $O(N^{4B})$ per label. For $X/P\ge N^{.041}$ the numerator is already within the square. This exhausts the size checks in the transfer of the analytic estimate. We use the positive-start hypothesis $1\le F\le U/2$ in the interval reset as in Section~\ref{square}.
\subsubsection{Certificates and counting pairs of labels}\label{aux:W:sub2}
In a legal unit chart sending $b,c$ to positive heights $k,l$, respectively, a relation $v k+d l=N$ gives the target whenever $v\in[f_b,M_b]$ and $d\in[f_c,M_c]$. Lift the two representations on disjoint positions. Each individual scaled summand is positive and at most the represented total, so ordinary integer heights are preserved.
\begin{lemma}\label{aux:W:lem:comp}
If $dc=vb$ with coprime unit coordinates, $dv<N$, choose $1\le w\le v$ with $dw\equiv N\modu v$ and set $z=(N-dw)/v$. In the chart $d/b$ the heights of $b,c$ are $d,v$. In particular $w d+zv=N$ is a certificate when $w,z$ fit the respective coefficient intervals, even if $w,z$ are nonunits.
\end{lemma}
\begin{proof}The equality is an integer equality with $z>0$. The chart is a unit because $d,b$ are units. The preceding lifting argument uses $w,z$ only as coefficients. Also $zc=-wb\modu N$, so if one coefficient is $<p$ both are units.\end{proof}
For a negative relation $dc=-vb$ with coprime unit coordinates, $d\le v$ and $dv<N$, take $1\le k\le d$ with $vk\equiv N\modu d$ and $l=(N-vk)/d>0$. If $k$ is a unit then $l$ is a unit, and $k/b$ sends $c$ to $l$, since $d$ is invertible. This applies in particular if $d<p$.
\par\smallskip
\noindent\textbf{Heavy bands.}
Let $T\le n_b<2T$ be a band, and suppose a pair of labels has a short signed relation. Interchange the labels to put $d\le v$. In the fixed strip we use $d<p,v<q$ and $T\ge\max(1.51X,1.003q)$. Such a relation exists by taking a minimum cyclic gap among $0,t,\ldots,(p-1)t$ for the unit slope $t$. Its length is $<q$ since gaps all equal to $q$ would imply $q\mid t$. The index difference is $<p$, so both coordinates are units and their gcd can be cancelled. In the power range we instead use $d,v\le X$, $dv<N$, $T\ge1.6X$. We treat exceptions to the existence of a usable relation in Section~\ref{aux:W:sub4}.
For a usable negative relation both coordinates fit the upper capacities and a legal chart exists. Freeness forces one coordinate below its initial endpoint. For a positive relation with $v\le2N/T$, the positive partner estimate applies since $2N/T\le.9(.998)T$. Otherwise Lemma~\ref{aux:W:lem:comp} has $z<N/v<T/2$ and $w\le v\le .998T$ in either case. Thus one of $w,z$ must be below an initial endpoint. In either small-coordinate case the corresponding signed relation has a unit denominator at most $2N^{2B}$ after orientation, and numerator at most $2XN^{a+B}$, in fact at most $T$ for large $N$ in these bands. For each fixed first label the wider positive window in the opposite chart bounds such partners by $O(N^{2B+.30})$. The positive partners with $v\le2N/T$ cost $O(L (N/T)N^{-.004})$ per first label, summing the dyadic rectangles.
If the exceptional degree per label in this band is bounded by $D$, orienting the other unordered pairs as above gives
\[
 \#\{b:T\le n_b<2T\}\ll 1+L(N/T)N^{-.004}+N^{2B+.30}+D .
\]
Multiplying by $2T$ and summing doubling bands, with $T\le XN^{a+B}$, bounds their total mass by
\begin{equation}\label{aux:W:eq:bands}
 O\!\left(L^2N^{1-.004}+LXN^{a+B}(1+N^{2B+.30}+D)\right).
\end{equation}
\subsubsection{Proof of the fixed-ratio theorem}\label{aux:W:sub3}
By Theorem~\ref{aux:C:positive} it suffices to treat $2p<q\le13p/5$. In the preceding heavy argument $D=0$. The mass above $T_0=\max(1.51X,1.003q)$ is $o(N)$ by \eqref{aux:W:eq:bands}. For each remaining label put $K_b=\floor{\min(.9M_b,X)}$. Form the two lists $\pm ib$, $1\le i\le K_b$, omitting nonunit indices and every integer
\[
                       p\le i\le \floor{q/2}.
\]
We show that more than $N$ distinct residues survive. Write $m_b$ for the number of positive indices kept at label $b$. Here $X<2p$ and $q>X$, so the omitted interval already includes the sole possible nonunit index. Before the cap at $X$ is active, $m_b\ge(2/R)K_b-O(1)$. This follows by inspecting the three intervals ending at $p,q/2,X$. Hence $2m_b\ge (4/R)(.9)(.998)n_b-O(1)>1.006n_b-O(1)$ in the uncapped case. For a capped label,
\[
 2m_b\ge2p(\sqrt R+1-R/2)-O(1)>1.006T_0-O(1).
\]
For the last inequality divide by each of $1.51\sqrt R$ and $1.003 R$ after removing $p$. Both ratios decrease on $[2,13/5]$; at $13/5$ their minimum exceeds $1.00655$. Thus the total list length $H$ is at least $1.006(.999N-o(N))-O(XN^j)>1.004N$ for large $N$.
\par
Equal-sign collisions, after cancelling the gcd of the unit indices, give positive relations in the square. Each partner in its oriented numerator rectangle contributes at most $2K_b/P$ coincidences per sign. The positive partner estimate gives $O(L^2N^{-.004}H)=o(H)$, using $K_b=O(m_b+1)$ and the label bound.
For opposite signs cancel the gcd to get coprime $d,v\le X$ with $d\le v$. If the canonical negative chart fails, its $k\le d<X<2p$ is necessarily $p$. Then $p\mid l$ as well and $p\le d\le v$. The equation $q=v+(l/p)d<3p$ forces $l=p$ and $d+v=q$. Since $ip$ with $i\ge2$ exceeds $X$, a common scale on $d,v$ greater than one is impossible. The actual smaller index would be $d\in[p,q/2]$, which was omitted. All remaining negative relations therefore have legal charts. One coordinate is at most $2N^{2B}$ and the larger exceeds $N^{.279}$ by separation. Orient the smaller as denominator. The short positive window in the opposite chart bounds partners per label by $O(N^{2B+.141})$. There are at most $X/N^{.279}$ common scales per relation, for a total of $O(N^{1+j+2B+.141-.279})=o(N)$. Within each label the entries are distinct since $2K_b<N$. Thus $H-o(H)-o(N)>N$ distinct residues are required, a contradiction. Finally $N\le I_r(N)\le I_1(N)$, using $N-1$ copies of a generator for the lower bound. This proves Theorem~\ref{aux:W:th:strip}.
\subsubsection{Obstructions in the power range}\label{aux:W:sub4}
Let $M$ be the greatest number of component labels in any one residue class modulo $q$. The exceptional slopes needed in the square lie in the following set after reduction modulo $q$,
\[
 \mathcal E=\{\pm v/d\pmod q:\ v,d\ge1,\ vd\le R\}.
\]
The denominators are $<q$. The set has size $O(R\log(2R))$ by summation over the denominator. Its symmetry under inversion permits either orientation. The number of exceptional partners per label is at most $D=O(MR\log(2R))$.
\par
Indeed take a minimum cyclic gap among $0,t,\ldots,\floor X t$ for a unit slope. The gap $v_0$ and index difference $d_0$ are at most $X$, with $v_0d_0<N$. If either is nonunit, both are multiples of $p$ since $X<q$. Division by $p$ gives a signed relation modulo $q$ of coordinate product at most $X^2/p^2=R$. Otherwise their ordinary gcd can be cancelled and the resulting signed relation holds modulo $N$. A negative relation can still have a nonunit canonical chart. Here $k\le d\le X<q$, so $k=pA$, $l=pB'$ with positive integers $A,B'$. Then
\[
                vA+dB'=q,\qquad AB'<N/p^2=R .
\]
The product bound follows from $k\le d$ and $l<N/d$. Thus $c/b=-v/d=B'/A\pmod q$. Moreover $d\ge p$ in this case. A positive relation always admits the original-chart complement of Lemma~\ref{aux:W:lem:comp}. These exhaust the exceptions.

\subsection{Positions outside one class}\label{aux:F}
\begin{theorem}\label{aux:F:spread}
For all sufficiently large primes $p<q$, with no restriction on $q/p$, every free sequence of length $N$ has more than $.9p^2$ unit positions outside each specified nonzero residue class modulo $q$. If $q\ge3p$, it has at least $(p-1)(p-2)+1$ such positions. Equivalently, an arbitrary supply of nonunits and up to the corresponding number of exceptional unit positions (strictly below the lower bound) cannot yield a counterexample supported otherwise in a single class.
\end{theorem}
\begin{proof}
For $q\le13p/5$ the unrestricted conclusion of Section~\ref{aux:W} already excludes a free sequence. Assume $q>13p/5$ and suppose such a sequence exists. Subgroup lifting and the prime theorem give at least $(p-1)(q-1)+1$ unit positions. In one nonzero class modulo $q$ there are $p-1$ unit lifts. Call a lift frequent for this paragraph if it occurs at least $p-1$ times, and write $b$ for their number.
\par
Suppose $b\ge2$. From any frequent lift $g$ the $b-1$ other frequent lifts $h$ give distinct numbers $s=[qg/(h-g)]_p$ in $[1,p-1]$. The least is at most $p-b+1$. In its chart the two positive heights are $s,s+q$. Using $q-p+s$ copies of $g$ and $p-s$ copies of $h$ would give
\[
 (q-p+s)s+(p-s)(s+q)=pq .
\]
Thus the multiplicity of $g$ is at most $q-p+s-1\le q-b$. The class contains at most $b(q-b)+(p-1-b)(p-2)$ unit positions. For $q\ge3p$ this bound increases up to $b=p-1$, giving $(p-1)(q-p+1)$ and the claimed external lower bound. In $13p/5<q<3p$ the outside lower bound is nondecreasing in $q$ for fixed $b$. Evaluating at $13p/5$ and putting $z=b/p$, it is at least
\[
 p^2(1.6-1.6z+z^2)-O(p)\ge .96p^2-O(p)>.9p^2 .
\]
\par
If $b\le1$, the unit count inside the class is at most $h_{\max}+(p-2)^2$, where $h_{\max}$ is the maximum unit multiplicity. For $q\le 5p$, the multiplicity input in Section~\ref{aux:W:sub1} and its prime-square antecedent gives $h_{\max}\le\sqrt N N^{.0103}=o(p^2)$. This leaves $(p-1)(q-1)+1-(p-2)^2-o(p^2)$ outside, sufficient for both assertions in that range. For $q\ge5p$ use $h_{\max}<N/2$. Indeed otherwise make a maximizing type ones; a height at least $N-h_{\max}$ completes the target immediately, and all smaller heights extend the attainable interval $[0,h_{\max}]$ without gaps until $N$ is reached. Now $N/2+(p-2)^2\le(p-1)(q-p+1)$ for $q\ge5p$ and sufficiently large $p$. This proves the theorem.
\end{proof}

\subsection{Completion using several classes}\label{aux:M}
\begin{theorem}\label{aux:M:th:main}
Let $p<q\le p^{51/50}$ be sufficiently large primes. For every free sequence of length $N=pq$ and every set of at most $10^{-5}\log N$ classes modulo $q$, more than $2p^2/5$ unit positions lie outside the set.
\end{theorem}

\subsubsection{Inputs and large classes}\label{aux:M:sub1}
We use the transfer in Section~\ref{aux:W} and the one-class estimate of Theorem~\ref{aux:F:spread}. For a free sequence of length $N$, unit multiplicities are at most $h=N^{.5103}$, nonunit positions number at most $p+q-2$, and more than $.9p^2$ unit positions lie outside each single nonzero class modulo $q$. The second bound follows from the prime theorem by lifting from each subgroup. In the range $q\le13p/5$ the unrestricted theorem Section~\ref{aux:W} already suffices. We may suppose we have a free counterexample above this range.
\par
Put $n=\fl{10^{-5}\log N}$. Suppose at most $2p^2/5$ units lie outside a chosen union of $n$ or fewer classes. Retain those chosen classes with at least $N^{.98}$ unit positions. Write $a_i$ for their distinct nonzero residues and $L_i$ for their unit counts. Discarded chosen classes together contain at most $nN^{.98}=o(p^2)$ units, since $p\ge N^{50/101}$. There are at least two retained classes by the one-class estimate. Number the largest one $0$. For sufficiently large $p$, $L_0\ge .58N/n$.
\par
In class $i$ write $H_i=\fl{L_i/(2p)}$ and let $A_i\subset\FF_p^\times$ be the reductions of the unit types present at least $H_i$ times. The Chinese remainder theorem identifies each with exactly one lift in its class. With $m_i=|A_i|$ we have
\[
 m_i\ge L_i/(2h)>N^{.469},\qquad .49N^{.48}\le H_i\le q/2.
\]
Indeed, the lifts below the threshold contain at most $pH_i\le L_i/2$ positions. We write $K=\ce{N^{.32}}$ and $T=\fl{N^{.37}}$.
\subsubsection{Combining two large classes}\label{aux:M:sub2}
\begin{lemma}\label{aux:M:lem:two}
For any distinct retained classes $a,b$, the congruence $ka+lb=0\pmod q$ is impossible for $K\le k\le H_a$ and $1\le l\le T$. Here subscripts $a,b$ denote the corresponding class data.
\end{lemma}
\begin{proof}
For distinct $g,h'\in A_a$ choose $s=[qg/(h'-g)]_p$, $1\le s<p$, and the unit $u=s/g\pmod N$, using the actual lift to divide by $g$. We have $u(h'-g)=q\pmod N$. In this chart the two heights are $s,s+q$. A third type $x$ in class $a$ has height $s+jq$ with $j\in[0,p-1]$ equal to $(x-g)/(h'-g)\pmod p$.
\par
A fraction $1-o(1)$ of the ordered pairs admit a third lift with $K/4\le j\le K/2$. For completeness put $D=(A_a-g)\setminus\{0\}$, $I=[K/4,K/2]\cap\mathbb Z$, and let $E$ consist of the multipliers $e=(h'-g)^{-1}$ such that $eD\cap I$ is empty. The normalized Fourier coefficients of $1_I$ have absolute sum $O(\log p)$ by the geometric series bound. For every nonzero frequency $v$, Cauchy--Schwarz and orthogonality give $|\sum_{e\in E,d\in D}\exp(2\pi i ved/p)|\le\sqrt{p|E||D|}$. Thus $|E||D||I|/p\ll (\log p)\sqrt{p|E||D|}$, and the fraction of bad pairs is $O(p^3\log^2p/(m_a^2 K^2))=o(1)$. For a good pair every $ks+cq$, $0\le c<p$, can be made with exactly $k$ positions of class $a$. Write $c=jv+w$, $0\le w<j$, and use $v$ terms at the third height, $w$ at the second and $k-v-w$ at the first. We have $v+w\le4p/K+K/2\le K$ and all three multiplicities are sufficient.
\par
We need a pair for which class $b$ simultaneously has a type of height $t+j' q$ with $t=[s b/a]_q$ and $1\le j'\le U=\fl{p/(8T)}$. Put $\lambda=(h'-g)^{-1}\pmod p$. For $y\in A_b$, its offset here is $\lambda y-t/q\pmod p$. The following elementary occupancy estimate will also be used below. For $A,I\subset\FF_p$ and a uniformly random affine permutation $x\mapsto\lambda x+v$, with $\lambda\ne0$, the number of images in $I$ has mean $\mu=|A||I|/p$ and variance at most $\mu$, by pairwise sampling without replacement. The probability of an empty intersection is at most $1/\mu$. Restricting the translations to nonzero values increases this upper bound by at most $p/(p-1)$.
\par
For fixed $\lambda$, $g$ determines $h'$, and distinct $g$ give distinct $s$ and distinct $t\in[1,q-1]$. Thus a given $(\lambda,-t/q\bmod p)$ arises at most $\ce{q/p}$ times. With $I=[1,U]$ the proportion of ordered pairs missing the desired $b$-type is
\[
 O\!\left(\frac{(1+q/p)p^3}{m_a^2 m_b U}\right)=o(1).
\]
Indeed $q/p\le N^{1/101}$, $p\le N^{1/2}$, and $U\gg N^{50/101-.37}$. Select an ordered pair good in both senses. For the given congruence the integer
\[
 c=(N-ks-l(t+j'q))/q
\]
is in $[0,p-1]$. In fact $ks<N/2$, $lt\le Tq=o(N)$, and $lj'q\le N/8$. The $k$ terms previously described and $l$ copies of the selected $b$-type sum to exactly $N$; $H_b>T$ and the two classes are distinct. This contradicts freeness.
\end{proof}
\begin{lemma}\label{aux:M:lem:coords}
There are a nonzero $a_*\pmod q$ and distinct positive integers $w_i\le N^{.027}$, of collective gcd one, such that $a_i=w_i a_*\pmod q$.
\end{lemma}
\begin{proof}
For $v=b/a\pmod q$, Lemma~\ref{aux:M:lem:two} says that the first $T$ multiples of $[v]_q/q$ on the circle miss $[-H_a/q,-K/q]$. Dirichlet approximation gives relatively prime $d,j$, $1\le d\le T$, with $|d[v]_q/q-j|\le 1/T$. The first $d$ multiples differ by at most $1/T$ on the circle from the grid of mesh $1/d$. Hence $(H_a-K)/q\le1/d+2/T$, which gives
\[
    dv=e\pmod q,\qquad d\le3q/H_a,\qquad 0<|e|\le q/T,\qquad (d,e)=1 .
\]
Apply this also with the classes reversed, say $d',e'$. Then $ee'=dd'\pmod q$. The products have absolute value $o(q)$, since $q/T\ll N^{.135}$ and $3q/H_i\ll N^{.025}$. Thus equality holds over the integers, and reduction gives $|e|=d'$ and $|e'|=d$. If $e<0$, multiplying $dv=e$ by $\ce{K/|e|}$ contradicts Lemma~\ref{aux:M:lem:two}: the negative numerator magnitude lies in $[K,2K]$, and the denominator is $O(KN^{.025})<T$. Thus $e>0$.
\par
Relative to $a_0$ all denominators are at most $3q/H_0\le 12n$ for sufficiently large $p$. Let $D=\operatorname{lcm}(1,\ldots,\ce{12n})$. The classical bound $\log\operatorname{lcm}(1,\ldots,j)\le2j$ for sufficiently large $j$ follows, for example, from $\psi(j)\sim j$. Hence $D\le N^{.001}$. Clear the denominators using $D$ and then divide all weights by their common gcd, adjusting the base residue. The numerators are at most $3q/H_i\ll N^{.025}$. This yields the asserted positive weights, including the weight of $a_0$. Distinctness follows from distinct residues.
\end{proof}
\subsubsection{A bound for the weight in each row}\label{aux:M:sub3}
Fix $a_*,w_i$ as in Lemma~\ref{aux:M:lem:coords} and write $W=\max_i w_i$. The $p-1$ unit lifts $z$ of $a_*\pmod q$ index rows. In row $z$ and class $i$ put all occurrences of the type $w_i z$. This partitions the retained unit positions. Let $c_i(z)$ be their counts, and $V_z=\sum_i w_i c_i(z)$ their integer weight.
\begin{lemma}\label{aux:M:lem:rows}
Apart from at most $N^{.41}$ rows, $V_z<q$.
\end{lemma}
\begin{proof}
Put $Y=\ce{N^{.18}}$. Consider a unit chart $u=s/z\pmod N$, $p/4\le s\le p/2$. Ordinary row heights are $w_i s$. For an available type $x\in A_i$ its height has the form $w_i s+jq$ modulo $N$, with
\[
    j=\frac{s}{qz}x-\frac{w_i s}{q}\pmod p .
\]
Whenever $Y\le j\le2Y$, the displayed height is its actual positive representative, since $W p+2Yq=o(N)$.
\par
We first show that, in every nonexceptional row and for each pivot weight $w$ among the $w_i$, there is such a chart with $s\equiv p\pmod w$ in which both of the following hold.
\begin{itemize}
\item Each retained class supplies an available type at an offset $j_i\in[Y,2Y]$ divisible by $w$.
\item Class $0$ supplies two distinct available types at different prime offsets $b,c\in[Y,2Y]$.
\end{itemize}
For uniform independent nonzero $s,z\pmod p$, the slope $s/(qz)$ and the intercept $-w_i s/q$ of the affine map are uniform and independent among nonzero residues. The interval contains $\gg Y/w$ multiples of $w$ and $\gg Y/\log Y$ primes. By the mean and variance estimate in Lemma~\ref{aux:M:lem:two}, the chance to miss a required set, or have fewer than two in the prime set, is $O(pW\log N/(mY))$, where $m=\min_i m_i>N^{.469}$. For a fixed $w$, count the bad pairs $(s,z)$ by union over the retained classes and the prime test. A row with no good $s\in[p/4,p/2]$ congruent to $p$ modulo $w$ accounts for $\gg p/w$ bad pairs. Taking the union over at most $n$ pivot weights, the number of exceptional rows is
\[
 O\!\left(\frac{(n+1)^2(\log N)p^2 W^2}{mY}\right)<N^{.41}.
\]
Here $1+2(.027)-.469-.18=.405$. This argument requires simultaneous occupancy only in the chosen chart. It does not assume independence between the different classes.
\par
Suppose $V_z\ge q$ in a nonexceptional row. Select a pivot index with maximal count and let $w$ be its weight. Its count is at least $q/(nW)>W$. In each other type group its copies into blocks of $w$, setting aside fewer than $w$ positions. Dividing the resulting weights by $w$, the pivot supplies ones and every block has weight at most $W$. Therefore all integer sums from zero to the total divided weight are available, by adding the blocks to the initial interval of ones. In original weights every multiple of $w$ up to $V_z-nW^2$ is available.
\par
In the chart just constructed choose the preliminary filler terms from the types of offsets $j_i$. The weights $w_i$ generate $\mathbb Z/w\mathbb Z$, since their collective gcd is one. The directed graph with these increments has a path of at most $w-1$ steps from zero to $q\bmod w$. For $w=1$ use the empty path. Choose a term of the indicated class for each step. The preliminary base weight $E_0$ satisfies $E_0\equiv q\pmod w$ and $E_0\le wW$. The sum of its offsets $J_0$ is divisible by $w$ and at most $2wY$.
\par
The integer $(p-s-J_0)/w$ is $\gg p/w>4Y^2$ for large $p$. By coprimality of the two prime offsets it equals $b v+c t$ for nonnegative integers $v,t$ (choose $t$ in $[0,b-1]$ to meet the congruence). Append $wv$ and $wt$ copies of the two class-$0$ types. Now the total offset is exactly $p-s$, and the combined base weight $E$ still satisfies $E\equiv q\pmod w$. Every filler offset lies in $[Y,2Y]$. The total number of filler positions lies between $p/(4Y)$ and $p/Y$. This uses fewer copies than $\min H_i$, including when a preliminary type coincides with a correction type. The strictly positive offsets keep all fillers disjoint from the row, since the only row type in their own class has offset zero. We have
\[
       nW^2 < p/(4Y)\le E\le W p/Y < q .
\]
Thus $q-E$ is an available row weight divisible by $w$. Combining it with all fillers gives a sum of actual heights
\[
                      (q-E)s+Es+(p-s)q=pq .
\]
This contradicts freeness, proving the lemma.
\end{proof}
\subsubsection{Total weight}\label{aux:M:sub4}
The exceptional rows have weight at most $N^{.41} n W h=o(p^2)$ in total, because $.41+.027+.5103=.9473<100/101$. Lemma~\ref{aux:M:lem:rows} thus bounds the total retained weight by $N+o(p^2)$.
\par
On the other hand the retained unit positions alone number at least $N-2p^2/5-o(p^2)$, using the nonunit bound as well. At most one of the distinct positive weights can equal one. If such a class exists, Theorem~\ref{aux:F:spread} puts more than $.9p^2$ unit positions outside it, of which at most $2p^2/5+o(p^2)$ were omitted. If no weight is one, every retained unit has weight at least two, and the same lower estimate on the extra weight follows since $N\ge p^2$. Consequently the total retained weight is at least $N+.1p^2-o(p^2)$. This contradicts the upper bound and proves Theorem~\ref{aux:M:th:main}.

\subsection{Coefficient intervals and signed lists}\label{aux:PW}
\begin{theorem}\label{aux:PW:main}
Let $N=pq$, where $p<q$ are sufficiently large primes. If $q/p\le N^{1/2000}$, then $I_r(N)=N$ for every integer $r\ge1$. In particular this holds whenever $q\le p^{1.001}$.
\end{theorem}

\subsubsection{Analytic inputs and coefficient intervals}\label{aux:PW:sub1}
Put $X=\sqrt N$, $R=q/p$, $L=\log(2N)$ and assume $R\le N^{.0005}$. Thus $p=X/\sqrt R$, $q=X\sqrt R$ and $p^2=N/R\ge N^{.9995}$. By Theorem~\ref{aux:W:th:strip} we can assume $R>13/5$. Suppose henceforth that there is a free sequence of length $N$. The estimates with $O$ and $o$ are uniform under these restrictions.
\par
Set $J=\fl{XN^{-.009}}$, $B=.045$, $F=\ce{2N^{2B}}$, and $h=N^{.5103}$. By Section~\ref{aux:W:sub1}, nonunit terms number at most $p+q-2$, genuine unit types have multiplicities $c_x\le h$, and $\sum_x\min(c_x,J)\ll L^{5/2}(NJ)^{2/3}$. Discarding unit types with $c_x<J$, together with nonunits, thus costs $O(L^{5/2}N^{.994}+q)=o(p^2)$ positions. Remaining types are partitioned into disjoint components labelled by units $b$, with $x=\lambda_x b$ and distinct $1\le\lambda_x\le N^B$ in each component. Write
\[
 n_b=\sum_{x\text{ in }b}c_x,\qquad S_b=\sum_{x\text{ in }b}\lambda_x c_x .
\]
There are at most $2N^{.509}$ labels, and $n_b\le N^{.5553}$. Two distinct labels have no signed fraction with coprime unit coordinates both at most $N^{.279}$. In any unit chart there are at most $N^{.141}$ labels of height at most $2X$ and at most $N^{.30}$ of height at most $2XN^{.0553}$.
\par
With the analytic reserve intact, component $b$ realizes every integer coefficient of $b$ in $[f_b,M_b]$ with $f_b\le F$, $M_b\ge J/2$, and $M_b\ge .998S_b$. With the reserve returned it realizes every coefficient through an endpoint $U_b\ge M_b$ satisfying
\begin{equation}\label{aux:PW:full}
 U_b\ge(1-O(N^{-.44})) S_b .
\end{equation}
Indeed the padding in Proposition~\ref{prop:labels} uses at most $N^B+1$ copies per type and gives an interval of at least $\max\lambda_x$ consecutive coefficients. Appending each further copy extends its upper endpoint by $\lambda_x$. With the reserve, at most $.002c_x$ copies per type were set aside in the padding and reserve together. Without the reserve the omitted proportion is at most $(N^B+1)/J$. These observations give both weighted assertions. A virtual use of $i$ copies of label $b$ means one coefficient $i$ from this interval. In a chart where $b$ has positive height $z$, a represented product $iz\le N$ lifts to ordinary positive heights: each used $\lambda_x z\le iz$. In all certificates we aggregate uses of the same label before lifting.

\begin{lemma}\label{aux:PW:positive}
Fix a label $b$. Consider positive relations $dc=vb$ modulo $N$ with coprime unit coordinates, $d\le v$, $d\le .9 M_c$, $v\le .9 M_b$. For a dyadic rectangle $P/2<v\le P$, $Q/2<d\le Q$, there are $O(PN^{-.004})$ partners in either of the ranges
\[
  d,v\le X,\qquad\text{or}\qquad d\le X<v<q,\quad dv<.9N .
\]
\end{lemma}
\begin{proof}
The square estimate follows from Section~\ref{aux:W:sub1}. For the extension use the large-numerator proof of Section~\ref{sec:count} in the unit-frequency form of Section~\ref{aux:C}. We give the changes. With $P\ge X$ the denominators $d\le N^{.01}$ cost at most $O(N^{.31})$ by the wider window, since $q<2XN^{.0553}$. At $d>N^{.01}$, in the chart $d/b$, the two-component interval starts at $d f_b+v(f_c+d)<.9N+(q+X)F<N$. Its upper endpoint is $dM_b+v(M_c-d)$ and its width is $\gg vJ$, by the $.9$ margins exactly as in Section~\ref{sec:count}. Partners of the same denominator give distinct heights. Each further partner extends the interval by $v_iM_i\gg PJ$, since its initial shift $v_i f_i$ is less than the current width. Freeness and the genuine reserve leave a reflected empty arc of length $\gg mPJ$ for each denominator in a bin with between $m$ and $2m-1$ partners.
\par
For clarity, put $V=X/P\le1$ and take a triangular kernel of half-width $h_0\asymp mPJ$ with sufficiently small absolute constant. Convolve it with the normalized triangular kernels of widths $p,q$ as in Section~\ref{aux:C}. Its translate fits the arc since $h_0\gg N^{.98}$, its constant coefficient is $h_0/N$, and its nonzero Fourier coefficients vanish at nonunit frequencies. For the set $A$ of frequent genuine types let $D_b(y)=\sum_{x\in A}\exp(2\pi i y(x/b)/N)$. The translated-window estimate from Section~\ref{aux:C} gives $\sum_{d\le X}|D_b(kd)|^2\le200X|A|N^{.337}$ for a unit $k$. Fourier inversion and weighted Cauchy--Schwarz on the empty arcs therefore bound the number of denominators in the bin by $O(XN^{.337}/(|A|(h_0/N)^2))$. Since $|A|\gg XN^{-.0103}$ and $h_0/N\gg m/(VN^{.009})$, the number of incidences is $O(N^{.337+.0103+.018}V^2/m)$. Sum over dyadic $m$ and add the small denominators. This proves the assertion. In particular no estimate near $dv=N$ is used.
\end{proof}

\subsubsection{How many genuine positions can lie in a given union of fibres?}\label{aux:PW:sub2}
We first strengthen the logarithmic-class theorem of Section~\ref{aux:M} in the present narrower range.
\begin{lemma}\label{aux:PW:spread}
More than $.4p^2$ genuine unit positions lie outside any prescribed union of at most $N^{.01}$ residue classes modulo $q$.
\end{lemma}
\begin{proof}
Assume the contrary. Retain chosen classes having at least $N^{.98}$ unit positions, losing at most $N^{.99}=o(p^2)$ more positions. Denote their nonzero residues by $a_i$ and their unit counts by $L_i$. By Theorem~\ref{aux:F:spread} more than $.9p^2$ units lie outside each single class, so at least two classes survive. In class $i$ choose unit lifts occurring at least $H_i=\fl{L_i/(2p)}$ times. There are $m_i\ge L_i/(2h)>N^{.469}$, and $H_i\ge .49N^{.48}$. The two-class argument in Section~\ref{aux:M} applies separately to each pair: relative to a fixed base the quotient is a positive reduced fraction $e_i/d_i$ with both coordinates $\le 3q/\min H_i<N^{.026}$.
\par
We record the numerical form of the row argument in Lemma~\ref{aux:M:lem:rows}. For any subfamily of $s$ such classes with primitive positive weights $w_i$ of maximum $W$, write $a_i=w_i a_*$ modulo $q$ and $m=\min m_i$. In the $p-1$ unit lifts $z$ of $a_*$ let $V_z=\sum_i w_i c_{w_i z}$. With $Y=\ce{N^{.20}}$,
\begin{equation}\label{aux:PW:rowbound}
 V_z<q\quad\text{apart from }O\!\left(\frac{(s+1)^2 Lp^2 W^2}{mY}\right)\text{ rows}.
\end{equation}
The numerical requirements in that proof are $p/W\gg Y^2$, $(s+2)W^2=o(p/Y)$, $Wp/Y=o(q)$, $\min H_i\gg p/Y$, $q/(sW)\gg W$, and $2WY=o(p)$, with power savings where needed. To recall the certificate, affine occupancy supplies for each pivot $w$ a chart sending $z$ to $t\in[p/4,p/2]$, $t\equiv p\pmod w$, a lift from each class at an offset divisible by $w$ in $[Y,2Y]$, and two lifts in one class at distinct prime offsets. The row of weight $V_z\ge q$ supplies every multiple of $w$ through $V_z-sW^2$ when the type with maximal count is the pivot, by grouping other types into blocks of $w$. At most $w-1$ filler terms adjust the base weight modulo $w$. Multiples of $w$ copies at the two prime offsets complete offset $p-t$ by the two-coin argument. The total filler base weight $E$ satisfies $sW^2<E<q$, so row weight $q-E$ completes $pq$. The exceptional count is obtained by the affine variance calculation given explicitly below. Each exceptional row has weight at most $sWh$.

For a subfamily containing the base, use primitive weights $D,e_iD/d_i$ with $D=\operatorname{lcm}_i d_i$; their collective gcd is one by minimality of $D$. Insert successively only denominators which increase $D$. Stop at first crossing of $W>N^{.021}$, or when all remaining denominators divide $D$. In the latter case insert one remaining class if its numerator would cause a crossing. Before a crossing there have been $O(\log N)$ insertions, since each enlargement at least doubles $D\le W$. At the crossing the old weights increase by a factor $\le N^{.026}$ and the new weight is at most $D_{\rm old}e_i$, so $W\le N^{.047}$. Formula \eqref{aux:PW:rowbound} applies for this subfamily. The total exceptional weight is at most
\[
 N^{1+3(.047)-.469-.20+.5103+o(1)}=N^{.9823+o(1)}=o(p^2).
\]
The total weight is therefore at most $N+o(p^2)$, yet the crossing class alone contributes more than $N^{.021+.98}$. This is impossible. All classes can consequently be given simultaneous primitive weights $\le N^{.021}$.
\par
There are at most $N^{.02}$ retained classes (already by the mass threshold). Applying \eqref{aux:PW:rowbound} again bounds their total exceptional weight by $N^{1+3(.02)+3(.021)-.469-.20+.5103+o(1)}=N^{.9643+o(1)}$. All displayed requirements hold also for this choice. At most one of the distinct weights equals one. The retained mass is at least $N-.4p^2-o(p^2)$, and the mass on weights at least two exceeds $.5p^2-o(p^2)$ by Theorem~\ref{aux:F:spread}, also when there is no weight one. The total weight exceeds $N+.1p^2-o(p^2)$, contradicting \eqref{aux:PW:rowbound}.
\end{proof}

\subsubsection{Weights for the dense fibres of component labels}\label{aux:PW:sub3}
Call a nonzero class modulo $q$ \emph{dense} if it contains at least $m=N^{.48}$ distinct component labels, and \emph{thin} otherwise. There are at most $2N^{.029}$ dense classes. The density here counts labels, not genuine positions. We use $H=\fl{J/3}$; every label can supply each coefficient in $[F,H]$.

\begin{lemma}\label{aux:PW:virtual}
If there are dense classes, their residues have the form $w_i a_*$ with distinct positive primitive integer weights $w_i\le N^{.0098}$. Except in $O(N^{.40})$ rows $z$ over $a_*$, each label $b=w_i z$ in a dense class satisfies $U_b<q/w_i$. Each row contains at most one such label.
\end{lemma}
\begin{proof}
First take distinct dense classes $a,b'$, and set $K=\ce{N^{.33}}$, $T=\fl{N^{.37}}$. There is no congruence $ka+lb'=0\pmod q$ for $K\le k\le H$ and $F\le l\le T$. Here are the details accommodating the initial coefficient gap. For two distinct labels $g,h'$ from class $a$, take the unit chart $u=t/g$ with $t=[qg/(h'-g)]_p\in[1,p-1]$, where this last quotient uses reductions modulo $p$. Their heights are $t,t+q$. A third label in $a$ has height $t+\beta q$ with $K/8\le\beta\le K/4$ for all but a proportion $O(p^3L^2/(m^2K^2))=o(1)$ of pairs, by the interval Fourier estimate Lemma~\ref{aux:M:lem:two}. Simultaneously a label in $b'$ has height $t'+j'q$, where $t'=[t b'/a]_q$ and $1\le j'\le U=\fl{p/(8T)}$. Indeed the failure proportion is $O((1+R)p^3/(m^3U))=o(1)$ by the affine variance and at most $\ce{q/p}$ preimages of each slope and intercept in the ordered-pair parametrization of Section~\ref{aux:M}. For such a pair the required offset $c=(N-kt-l(t'+j'q))/q$ lies in $[p/2,p)$. Preassign $F$ copies to each of the three labels in $a$. The remaining offset $c-(1+\beta)F$ is positive. Divide it by $\beta$, using the quotient at offset $\beta$ and the remainder at offset one. These require at most $8p/K+K/4<k-3F$ further copies. Fill the balance at offset zero. The three coefficients and $l$ all belong to $[F,H]$. This would lift to an exact sum $N$.
\par
Consequently the multiples $l(b'/a)/q$ on the circle, using the integer representative of $b'/a$, avoid $[-H/q,-K/q]$ for $F\le l\le T$. Apply Dirichlet approximation of order $\fl{T/2}$ to this step. A block of $d\le T/2$ consecutive multiples starting at $F$ is within $3/T$ of a translated full grid of mesh $1/d$ (translate by the actual first multiple). As in Section~\ref{aux:M}, this gives a primitive relation $d(b'/a)=e\pmod q$, with $d\le3q/H$, $0<|e|\le3q/T$. Apply this also to the inverse ratio. Since the products of the two numerators and of the two denominators have sum of absolute values $<q$, they agree over the integers. Reduction gives $|e|$ equal to the reverse denominator. Both coordinates are therefore at most $3q/H<N^{.0095}$. A negative sign is impossible: multiply by $\ce{K/|e|}$, which gives $k\in[K,2K]$, $F\le l\le T$ (in particular $K/N^{.0095}\gg F$).
\par
For a subfamily, clear these denominators relative to its base as in Lemma~\ref{aux:PW:spread}. At a first crossing of $W=\max w_i>N^{.0098}$ the resulting weights would still obey $W\le N^{.0198}$. We prove a row test valid up to this larger bound. There are $s\le 2N^{.029}$ classes; the case of one class uses its sole weight one. Put $Y=\ce{N^{.18}}$. For a row $z$ and a chart sending it to $t\in[p/4,p/2]$, the height of a label $x$ from class $i$ is $w_i t+jq$ modulo $N$, with
\[
 j=\frac{t}{qz}x-\frac{w_i t}{q}\pmod p .
\]
For $j\in[Y,2Y]$ this is the actual positive height. For uniform nonzero independent $t,z\pmod p$ the slope and intercept are independent uniform nonzero residues. A uniformly random affine permutation takes a subset of size $m_i\ge m$ into a target set of size $u$ with mean intersection $m_i u/p$ and variance at most that mean, by sampling without replacement. Restricting the intercept to be nonzero costs a bounded factor in a failure probability. For any pivot weight $w$, require one label per class at an offset divisible by $w$ in $[Y,2Y]$, and two in a designated class at distinct prime offsets there. The targets have sizes $\gg Y/w$ and $\gg Y/L$, respectively, and both means grow as powers. Chebyshev bounds failure of each requirement by $O(pWL/(mY))$. For each pivot, a row with no suitable $t\in[p/4,p/2]$, $t\equiv p\pmod w$, accounts for $\gg p/w$ bad pairs. Union over the requirements and pivots therefore gives at most
\begin{equation}\label{aux:PW:virtualbad}
 O((s+1)^2 Lp^2 W^2/(mY))
\end{equation}
exceptional rows.
\par
Suppose on a good row a label of weight $w$ has $U_b\ge q/w$. Use the chart for this pivot. On each distinct designated filler label preassign $w\ce{F/w}$ copies, including the two labels at prime offsets $b_1,b_2$. This makes the initial base weight and offset multiples of $w$. Using the weights of the chosen classes, reach $q\bmod w$ in at most $w-1$ further steps in the cyclic group of order $w$ (their collective gcd is one). Use the designated labels of offsets divisible by $w$ for these steps. The resulting offset $J_1$ is divisible by $w$ and satisfies $J_1\ll ((s+2)(F+w)+w)Y=o(p)$. Now $(p-t-J_1)/w$ is an integer greater than $4Y^2$. It equals $b_1u+b_2v$ with $u,v\ge0$, by coprimality (choose $0\le v<b_1$ to solve the congruence). Append $wu,wv$ copies at the prime offsets. All fillers together have offset $p-t$ and use at most $p/Y<H$ copies. Every used label has coefficient at least $F$ and lies off the row. Their base weight $E$ satisfies $E\equiv q\pmod w$ and $E\le Wp/Y=o(q)$. The row label supplies the integer $(q-E)/w\in[F,U_b]$. The total is $(q-E)t+Et+(p-t)q=N$, contradicting freeness.
\par
At a first crossing, \eqref{aux:PW:virtualbad} is at most $N^{1+.058+.0396-.48-.18+o(1)}=N^{.4376+o(1)}$. All $\ge m$ labels of a crossing class would have to occupy exceptional rows since $U_b\ge J/2>q/N^{.0098}$. Their rows are distinct. This proves there is no crossing. In the full family $s\le W\le N^{.0098}$ by distinctness, so \eqref{aux:PW:virtualbad} is $O(N^{.40})$. Finally, two labels on the same row would have the positive ratio of their two weights, contrary to label separation. This proves the lemma.
\end{proof}

\subsubsection{Removing heavy thin labels}\label{aux:PW:sub4}
\begin{lemma}\label{aux:PW:heavy}
The thin labels with $n_b\ge1.6X$ have total mass $o(p^2)$.
\end{lemma}
\begin{proof}
First consider all labels above $2q$, in doubling bands $T\le n_b<2T$ starting at $2q$. For the slope between any two labels use the smallest cyclic gap among $0,t,\ldots,(p-1)t$ modulo $N$. It is strictly less than $q$: equality would make all gaps equal to $q$, impossible for unit $t$. Thus there is a signed relation with one coordinate $<p$ and the other $<q$. Both are units by the relation, and after cancellation and orientation $d\le v$ we have $d<p$, $v<q$, $dv<N$. For a negative relation $dc=-vb$, take $1\le k\le d$ with $vk\equiv N\pmod d$, $l=(N-vk)/d>0$. The chart $k/b$ is a unit and realizes heights $k,l$ for $b,c$. Both coefficients $v,d$ fit the upper endpoints of the bands, so freeness requires one $<F$. For a positive relation with $v\le 2N/T\le p$, the square estimate of Lemma~\ref{aux:PW:positive} applies, since $2N/T\le.9(.998)T$. Otherwise choose $1\le w\le v$ with $dw\equiv N\pmod v$, $z=(N-dw)/v$. Then $0<z<N/v<T/2$ and $w\le v<q$. These coefficients in chart $d/b$ realize $wd+zv=N$, hence one is $<F$ and $zc=-wb$ is a small-coordinate relation. Both coordinates are units since the smaller is $<p$. The larger coordinate is in the wider positive window in all cases. Orienting the smaller as denominator, at most $O(FN^{.30})$ partners occur per label (use the appropriate signed chart). The positive partners in the square cost $O(L^2(N/T)N^{-.004})$ per label; summing dyadic numerator sizes geometrically saves one $L$. Counting pairs within the band, as in Section~\ref{aux:W}, bounds the number of labels by $O(1+L(N/T)N^{-.004}+FN^{.30})$. Multiply by $2T$ and sum, using $T\le N^{.5553}$. The mass is $O(L^2N^{.996}+L N^{.9453})=o(p^2)$.
\par
Next use bands starting at $1.6X$, truncated below $2q$, restricted to thin labels. Use the square-gap argument of Section~\ref{aux:W:sub4} on each pair. Its exceptional slopes modulo $q$ are of the form $\pm A/B$ with $AB\le R$ (in particular $A,B\le R$). Indeed a nonunit minimum-gap relation in the square has both coordinates divisible by $p$; divide by $p$. For a failed negative chart one has $k=pA$, $l=pB$, $vA+dB=q$, so $AB\le R$ and $c/b=B/A\pmod q$. All usable relations give the same two estimates as above, with $v\le X$, $T\ge1.6X$. Since every partner lies in a thin class, the exceptional degree is $O(m R^2)$, $m=N^{.48}$. Summing these bands adds at most $O(Lq mR^2)=o(p^2)$ to the bounds already given. This proves the assertion.
\end{proof}

\subsubsection{Signed lists}\label{aux:PW:sub5}
Drop heavy thin labels and the exceptional dense rows of Lemma~\ref{aux:PW:virtual}. The latter lose at most $O(N^{.40+.5553})=o(p^2)$ genuine positions, by row uniqueness. The remaining mass is $N-o(p^2)$. For each remaining label define
\[
 K_b=\begin{cases}
 \fl{\min(.9M_b,(q-1)/(2w_i))},&b\text{ in dense class }i,\\
 \fl{\min(.9M_b,X)},&b\text{ thin}.
 \end{cases}
\]
Take the lists $\pm ib$, $1\le i\le K_b$ and let $H_*=2\sum_b K_b$ be their total length before removing nonunit indices. For a dense label, \eqref{aux:PW:full}, $U_b<q/w_i$ and $M_b\ge.998S_b$ give
$2K_b\ge(1-O(N^{-.44}))S_b-O(1)$. For a thin label $n_b<1.6X$ gives $2K_b\ge1.24n_b-O(1)$. Write $T_1$ for the retained thin mass and $G$ for the number of retained positions in dense components having $\lambda_x\ge2$. Since $\sum_b S_b\le NN^B$, rounding and interval losses are $o(p^2)$ and
\[
 H_*\ge N+.24T_1+G-o(p^2).
\]
Every retained position outside the dense \emph{label} classes either lies in a thin component or has $\lambda_x\ge2$ in a dense component. By Lemmas~\ref{aux:PW:spread} and \ref{aux:PW:virtual}, $G+T_1\ge.4p^2-o(p^2)$, including when the dense family is empty. Consequently
\begin{equation}\label{aux:PW:surplus}
 H_*>N+.09p^2
\end{equation}
eventually. Omitting nonunit indices costs $O(H_*/p+N^{.509})$ since all indices are $<q$.
\par
Within each label the retained entries are distinct. Between two dense labels an opposite-sign collision would require $q\mid iw_i+jw_j$ with this positive sum $\le q-1$. An equal-sign collision would require $iw_i=jw_j$ first modulo $q$ and hence over the integers. Writing the two labels as $w_i z,w_j z'$ modulo $N$, cancellation of the common unit then gives $z=z'$, contradicting row uniqueness. It remains to bound collisions involving at least one thin label.

\subsubsection{The signed-relation descent}\label{aux:PW:sub6}
Cancel the gcd of the two actual unit indices to obtain a primitive signed relation
\[
 dc=\pm vb\pmod N,\qquad d\le v,\quad d\le X,\quad v<q,\quad
 d\le .9M_c,\quad v\le .9M_b .
\]
Here $v$ comes from the list of $b$, and $d$ from that of $c$. Call the initial relation tall if $d\ge p/2$.
\par
For a positive relation with $d<p/2$, $dv<N/2$. Use Lemma~\ref{aux:PW:positive}. For a fixed pair, primitive fractions in a fixed dyadic rectangle differ as real numbers by at least $N/Q^2$: their cross determinants are nonzero multiples of $N$. They lie in an interval of length $O(P/Q)$, so there are $O(1+PQ/N)$ fractions. In a rectangle meeting $dv<N/2$ we have $PQ<2N$, hence only $O(1)$ per pair. Each has at most $2K_b/P$ common scales. Summation gives $O(L^2N^{-.004} H_*)$ equal-sign collisions in this case.
\par
For a negative relation with $d<p/2$, the $k,l$ construction of Lemma~\ref{aux:PW:heavy} has $k<p$, and $l>0$ since $dv<N/2$. The legal chart forces one of $d,v$ to be $<F$. The other exceeds $N^{.279}$ by separation. For a fixed label, every small denominator and sign give at most $N^{.141}$ partners with larger coordinate $\le2X$, and at most $N^{.30}$ for larger coordinates $>2X$. For a given pair there is only one such primitive fraction in either orientation with denominator $\le F$ and numerator $<q$, since $2Fq<N$. The allowed common scales are respectively $O(q/N^{.279})$ and $O(q/X)$. Summing over labels and the two orientations gives
\begin{equation}\label{aux:PW:smallloss}
 O\!\left(N^{.509} F\left(N^{.141}qN^{-.279}+N^{.30}q/X\right)\right)=o(p^2).
\end{equation}

\begin{lemma}\label{aux:PW:tall}
For the tall relations involving at least one thin label, the number of pairs of colliding list entries is $o(H_*/R)$.
\end{lemma}
\begin{proof}
Both initial labels have $K_b\ge p/2$, so there are $O(H_*/p)$ eligible labels. We first bound the number of their distinct unordered label pairs. During the following descent the two coordinates never increase on their respective labels. They remain within the original capacities, one is at most $X$, and both are $<q$. We can interchange the labels to write $d\le v$ at each step.
\par
If the sign is positive and $dv<.9N$, stop. Lemma~\ref{aux:PW:positive} costs $O(L^2 qN^{-.004})$ partners per oriented label. If the sign is positive and $dv\ge.9N$, choose $1\le w\le v$ with $dw\equiv N\pmod v$ and put $z=(N-dw)/v$. For $z>0$ the chart $d/b$ gives an exact sum with coefficients $w,z$ if they are available. Here $w\le v\le M_b$ and $z<N/v\le d/.9\le M_c$. Hence one coefficient is $<F$. The signed relation $zc=-wb$ has unit coordinates since the smaller is a unit. Its larger coordinate is $O(q)$, within the wider window. This terminal case costs $O(FN^{.30})$ partners per oriented label. For $z<0$ the new positive relation $(-z)c=w b$ has $-z<d$, $w\le v$. If both coordinates are units their gcd is one because it divides $dw+zv=N$. Recur. Otherwise both coordinates are multiples of $p$ and are $<q$, so division gives a slope modulo $q$ with numerator and denominator at most $R$. The equality $z=0$ would imply $d\mid N$ and hence $d=1$, $w=N$, impossible.
\par
For a negative relation, choose $1\le k\le d$, $vk\equiv N\pmod d$, and put $l=(N-vk)/d$. If $l>0$ and $k$ is a unit, then $k/b$ gives heights $k,l$ (with $l<N$). Freeness forces one of $v,d$ to be $<F$, another small-coordinate terminal case. If $l>0$ and $k$ is a nonunit, then $k=pA$, $l=pB$ and $vA+dB=q$. Here $d\ge k\ge p$, $k<q$ and $l<N/d\le q$, so $A,B\le R$ and $c/b=B/A\pmod q$. For $l<0$ the relation $kc=-(-l)b$ has $k\le d$, $-l<v$. If the coordinates are units, they are coprime as before and we recur; if not, both are multiples of $p$ and we again obtain a signed slope modulo $q$ with coordinates at most $R$. The case $l=0$ forces $v=1$, $k=N$, impossible. The relation $kc=lb$ used here follows by multiplying $dc=-vb$ by $k$ and reducing $vk+dl=N$ modulo $N$. Each recursive step strictly decreases the product of the positive coordinates, so the procedure terminates.
\par
All quotient slopes belong to the inversion-invariant set $\{\pm A/B\bmod q:1\le A,B\le R\}$. Orient each such pair so that the partner being counted is thin. Its degree per label is then $O(mR^2)$ even when the label itself is dense. In the other terminal cases both endpoints still belong to the original eligible set, so their permitted orientation when counting pairs causes no loss. This proves the bound
\[
 O\big((H_*/p)(L^2qN^{-.004}+FN^{.30}+mR^2)\big)
\]
for distinct pairs.
\par
For each such initial pair and sign, there are $O(1+PQ/N)=O(R)$ primitive representatives per dyadic rectangle by the determinant spacing argument, since $P,Q\le 2q$. A tall representative admits at most $2q/p=2R$ common scales. Thus the number of actual collisions is at most
\[
 O\!\left(\frac{H_*}{p} L^2 R^2 (L^2 qN^{-.004}+FN^{.30}+mR^2)\right).
\]
After division by $H_*/R$, the three terms are $O(L^4R^4 N^{-.004})$, $O(L^2 R^3 N^{.39}/p)$ and $O(L^2R^5 N^{.48}/p)$. Each tends to zero, since $R\le N^{.0005}$ and $p\ge N^{.49975}$.
\end{proof}

Subtracting all the losses from $H_*$, the two lists represent at least $H_*-o(H_*/R)-o(p^2)$ distinct residues. Here subtracting unordered collision pairs bounds the loss for every multiplicity. If $H_*\le 2N$, the losses are $o(p^2)$ since $N/R=p^2$, contradicting \eqref{aux:PW:surplus}. If $H_*>2N$ the count still exceeds $N$. This contradiction proves Theorem~\ref{aux:PW:main}. Its stated power range follows from $(q/p)^{2000}\le p^2\le pq$ when $q\le p^{1.001}$.

\subsection{Weights in the collision count}\label{aux:E}
Let \(N=pq\) for primes \(p<q\), put \(X=\sqrt N\), \(R=q/p\) and \(L=\log(2N)\). 

\begin{theorem}For sufficiently large \(p\), if
\[
                         R\le \frac{N^{.006}}{L^4},
\]
then \(I_1(pq)=pq\), hence \(I_r(pq)=pq\) for every integer \(r\ge1\).
\end{theorem}

Use the analytic inputs and coefficient intervals from Section~\ref{aux:PW}. In its notation \(B=.045\), \(F=\lceil2N^{2B}\rceil\), \(J=\lfloor N^{.491}\rfloor\), and the mass of a component is \(n_b\le N^{.5553}\). The weighted interval endpoints satisfy \(M_b\ge .998S_b\) and \(U_b\ge (1-O(N^{-.44}))S_b\). The starting range \(R\le13/5\) follows from Section~\ref{aux:W}. Assume \(R>13/5\) and that a free sequence of length \(N\) exists. We use
\[
              p\ge N^{.497},\qquad q\le N^{.503},
              \qquad p^2=N/R\ge N^{.994}L^4.
\]
The transfer in Section~\ref{aux:W:sub1} applies since \(.006<1/101\). In particular the number of rare unit positions and nonunits is \(O(L^{5/2}N^{.994}+q)=o(p^2)\).

\subsubsection{Positive partner bounds}\label{aux:E:sub1}
Keep the admissible coordinates and orientations of Lemma~\ref{aux:PW:positive}. In the square \(d,v\le X\), the bound per dyadic rectangle is \(O(PN^{-.007})\), with \(P\) the upper endpoint of the numerator scale. Apply the estimates of Section~\ref{sec:count} transferred in Section~\ref{aux:C} and Section~\ref{aux:W:sub1}. Put \(V=X/P\). For \(V<N^{.041}\), the large-numerator contribution divided by \(P\) is \(O(N^{-.1347}V^3)=O(N^{-.0117})\). The two discarded contributions are at most \(O((N^{.151}+N^{.18})/P)\). For \(V\ge N^{.041}\), the five terms of Section~\ref{sec:count} have exponent bounds
\[
-.058,\quad -.181,\quad -.180,\quad
 .009-.41(.041)=-.00781,\quad
 \max(-.26(.041),-.023)=-.01066 .
\]
The two divisor-moment contributions have bounds \(.009-.77(.041)=-.02257\) and \(.009+.221-.32=-.09\), apart from fixed powers of \(L\). The gap from \(-.007\) absorbs those powers and the dyadic sums within each rectangle. These computations use the original asymptotic parameters \(j=.009\), \(a=.0103\), \(B=.045\) of Section~\ref{sec:classes}.

If \(v\ge p/2\), the square estimate improves to \(O(PN^{-.12})\). Indeed \(V\le2\sqrt R\), and \(-.1347+3(.006)/2=-.1257\). The discarded contributions fit the same bound. The extended box \(d\le X<v<q\), \(dv<.9N\) from Lemma~\ref{aux:PW:positive} has this bound too. There \(V\le1\), the initial interval starts below \(N\) by the product restriction, and the small-denominator contribution is \(O(N^{.31})\) with \(P\ge X\).

\subsubsection{Fibre estimates}\label{aux:E:sub2}
The genuine-position statement of Lemma~\ref{aux:PW:spread} holds for any union of at most \(N^{.013}\) classes modulo \(q\). Its proof discards classes of mass below \(N^{.98}\), losing at most \(N^{.993}=o(p^2)\). The bound \(3q/\min H_i<N^{.026}\) still follows from \(q\le N^{.503}\) and \(\min H_i\ge .49N^{.48}\). The first crossing and full-family exceptional weights have exponents \(.9823\) and \(.9643\), respectively, up to \(o(1)\). The other inequalities in that row argument hold with \(p\ge N^{.497}\), \(Y=\lceil N^{.20}\rceil\), and with \(s=N^{o(1)}, W\le N^{.047}\) at the crossing or \(s\le N^{.02}, W\le N^{.021}\) for the full family. In particular \(p/W\gg Y^2\), \((s+2)W^2=o(p/Y)\), \(Wp/Y=o(q)\), \(\min H_i\gg p/Y\), \(q/(sW)\gg W\), and \(2WY=o(p)\).

Set \(m=N^{.478}\). A class of at least \(m\) labels is dense, so there are at most \(2N^{.031}\) dense classes. In Lemma~\ref{aux:PW:virtual}, keep \(K=\lceil N^{.33}\rceil\), \(T=\lfloor N^{.37}\rfloor\) and \(Y=\lceil N^{.18}\rceil\). The two failure proportions in the two-class test tend to zero since
\[
 1.5-2(.478)-2(.33)=-.116,\qquad
 .006+1.5-3(.478)-.497+.37=-.055.
\]
The positive reduced pair coordinates from the two-direction approximation are at most \(3q/\lfloor J/3\rfloor<N^{.0122}\). The multiplication excluding a negative pair still uses at least \(F\) and at most \(T\) copies in the second class, since \(K/N^{.0122}\gg F\) and \(2K N^{.0122}<T\). In clearing denominators use the first crossing of \(W>N^{.0125}\), so \(W\le N^{.025}\) at the crossing. The target-set occupancy and filler proof of Lemma~\ref{aux:PW:virtual} applies since \(.031+.09+.18<.497\), \(.497-.025>2(.18)\), and \(.025<.18\). The exceptional rows at a crossing number at most
\[
 O\big(LN^{1+2(.031)+2(.025)-.478-.18}\big)
   =O(LN^{.454})=o(m).
\]
Each label of the crossing class would have to lie in one of these rows, since \(U_b\ge J/2>q/N^{.0125}\). Therefore \(W\le N^{.0125}\). Since the weights are distinct, the full family also has \(s\le N^{.0125}\). Its exceptional row count is \(O(LN^{.392})=O(N^{.40})\). The row uniqueness and the bound \(U_b<q/w_i\) on good rows follow from the row certificate. There are at most \(N^{.013}\) dense classes, so the genuine-position bound above applies to their union.

With the stronger square partner bound, the heavy-band calculation of Lemma~\ref{aux:PW:heavy} discards \(O(L^2N^{.993}+LN^{.9453})\) positions. Its thin-class exceptional contribution is \(O(LqmR^2)=O(LN^{.993})\). Both are \(o(p^2)\). The exceptional dense rows cost \(O(N^{.40+.5553})=o(p^2)\).

\subsubsection{Counting initial collisions after descent}\label{aux:E:sub3}
Keep the signed lists of Section~\ref{aux:PW:sub5} with length \(H_*=2\sum_b K_b\) before omitting nonunit indices. The fibre estimates give \(H_*>N+.09p^2\) by the same weighted mass comparison. Two dense labels give no collisions. Collisions involving a thin label and a reduced small coordinate \(d<p/2\) are covered by Section~\ref{aux:PW:sub6}. Their positive part is \(O(L^2N^{-.007}H_*)\) using the partner bounds above, and their negative part is \(O(N^{.964}+N^{.902})=o(p^2)\).

For the tall relations, keep the descent in Lemma~\ref{aux:PW:tall}. Two refinements give the following bounds.

\textbf{The terminal positive fraction has numerator at least \(p/2\).} In a fixed order of the labels write the initial signed slope as \(\pm v_0/d_0\) with \(p/2\le d_0,v_0<q\). If a terminal positive expression had both coordinates \(<p/2\), the congruence comparing the two slopes would have signed cross determinant of absolute value \(<2q(p/2)=N\). Thus it would vanish over the integers. With equal signs the primitive expressions must coincide, and with opposite signs their positive coordinates cannot give determinant zero. After orienting the terminal expression with larger coordinate in the numerator, it must be at least \(p/2\). The positive terminal cases now cost \(O(L^2 qN^{-.12})\) partners per terminal label. The small-coordinate terminal cases cost \(O(FN^{.30})\) as before. The quotient-slope cases cost \(O(mR^2)\) by choosing the thin label as the partner. For each tall colliding label pair choose one terminal case and its corresponding label.

\textbf{The number of initial collisions for a pair scales with its label's index cap.} Fix an assigned label \(b\) and partner \(c\). A tall collision uses actual indices \(g v_1\), \(g d_1\) on \(b,c\) respectively, where \(g\) is the common scaling factor. At fixed \(g\) and sign, the primitive coordinates are bounded by \(K_b/g,K_c/g\). Inside a dyadic rectangle with upper endpoints \(P,Q\), distinct fractions differ by at least \(N/Q^2\) because their cross determinant is a nonzero multiple of \(N\). The range of fractions has length at most \(2P/Q\), so there are \(O(1+PQ/N)\) of them. The sum of \(PQ\) over the rectangles is \(O(K_bK_c/g^2)\). Thus at fixed \(g\) there are \(O(L^2+K_bK_c/(Ng^2))\) primitive possibilities. Since \(g\le2K_b/p\) and \(K_c<q\), summing over \(g\) and both signs gives \(O(L^2K_b/p)\) initial collisions for the pair. This uses the initial list capacity at the label selected by the terminal case, even if the descent interchanged the labels.

Sum the last estimate over labels with their three degree bounds. After division by \(H_*/R\), the tall-collision loss is
\[
 O\left(L^4 R^2 N^{-.12}
       +L^2 R N^{.39}/p
       +L^2 R^3 N^{.478}/p\right)=o(1).
\]
The worst exponent here is \(3(.006)+.478-.497=-.001\). Omitting nonunit indices costs \(O(H_*/p+N^{.509})\). Consequently the signed lists still require \(H_*-o(H_*/R)-o(p^2)>N\) distinct residues. The last inequality follows by considering \(H_*\le2N\), when \(H_*/R=O(p^2)\), and \(H_*>2N\), when all losses are \(o(H_*)\). This contradiction proves the result.

\subsection{The surplus from occupied classes}\label{aux:RW}
\begin{theorem}For sufficiently large primes \(p<q\), put \(N=pq\), \(R=q/p\) and \(L=\log(2N)\). If
\[
 R\le N^{.0132}/L^4,
\]
then \(I_1(pq)=pq\).
\end{theorem}

This proof continues Section~\ref{aux:PW} and Section~\ref{aux:E}. It uses the row certificate in Lemma~\ref{aux:PW:virtual} for a lower bound on the surplus of signed list entries and changes the frequent-type cutoff. Write \(X=\sqrt N\). We use \(p\ge N^{.4934}\), \(q\le N^{.5066}\) and \(p^2=N/R\ge N^{.9868}L^4\). By Theorem~\ref{aux:W:th:strip} it suffices to consider \(R>13/5\). Assume that a sequence of length \(N\) avoids index one. There is no zero term.

\subsubsection{Retaining more positions}\label{aux:RW:sub1}
Use the following parameters, with all decimals interpreted as exact rationals.
\[
\begin{gathered}
 a=.0103,\quad j=.0198,\quad e=.011,\quad b_0=.0203,\quad B=.064,\quad
 \\ u=.0434,\quad W_{\max}=.3225,\quad \eta=.028,\\
 J=\lfloor XN^{-j}\rfloor,\quad J_0=\lfloor J/1000\rfloor,\quad
 g=2e+b_0=.0423,\quad F_{\max}=\lceil2N^{2B}\rceil .
\end{gathered}
\]
A type is frequent if it is a unit and occurs at least \(J\) times. Let \(A\) be the set of frequent types.

\textbf{Multiplicity bounds.} Theorem~\ref{th:main} and lifting units from the two subgroups give at most \(p+q-2\) nonunit positions. Keep them for the initial complete-interval argument of Section~\ref{app:coarse}. Its use at \(N\) has the checks of Section~\ref{aux:C}. For a putative complete interval of weight \(M\ge 11N^{2/3}\), the order \(\lfloor N/M\rfloor\) lies below \(p\), the denominators of the nonzero heights divided by \(N\) are at least \(p\), and \(M\) exceeds the largest proper divisor \(q\). The multipliers and their least common multiples are units. This bounds the maximum unit multiplicity by \(11N^{2/3}\).

The capped-copy bound of Lemma~\ref{lem:mass} for unit types is \(O(L^{5/2}(NT)^{2/3})\) for \(1\le T\le X\), since at most the two primes \(p,q\) are lost from the prime window in its averaging argument. First use the \textbf{old cutoff} \(T=\lfloor XN^{-.009}\rfloor\) in that lemma's proof of the maximum-multiplicity bound. If \(h>XN^a\), use the \(h\) ones as the complete core and a dyadic band above this old cutoff for the exterior types. Such bands contain \(N-o(N)\) of the original positions after dropping the core. The grouped Farey tests have denominators at most \(10N^{.4897}<p\), and the grouped exceptional count divided by its \(R\)-parameter tends to zero faster than \(1/L\), as in Lemma~\ref{lem:mass}. Hence \(h\le XN^a\). Now use the capped-copy bound at the new cutoff \(J\). The mass on the frequent types is \(N-o(p^2)\), since
\[
 L^{5/2}(NJ)^{2/3}+q
   =O(L^{5/2}N^{.9868}+N^{.5066})=o(p^2).
\]
Also \(|A|\gg XN^{-a}\) and \(|A|\le 2XN^j\).

\textbf{Interval growth and components.} Use the grouped Farey lemma of Section~\ref{sec:interval} and its reset argument with the new cutoff. For an interval \([F,U]\) formed using at most half the stock of each type, suppose \(1\le F\le U/2\), \(U<N\), and \(w=U/X\ge N^u\). Apply the lemma with exterior stock \(\lfloor J/2\rfloor\). The two exceptional terms are, up to logarithms, at most \(N^{.425+j/2}\) and \(N^{1/2+j-2u}\), both \(o(|A|)\). Here the denominator order is \(O(X/w)<p\) and \(w\) exceeds \(N^j\) by a power. The nonexceptional types fall into at most \(O((X/w)L)\) classes when grouped by sign, denominator and dyadic numerator band. One band has at least \(wN^{-e}\) types since \(e>a\). Dividing their positive heights by their gcd gives maximum \(v\le F\) and at least \(m\ge wN^{-e}\) distinct heights in \((v/2,v]\). The padding argument of Lemma~\ref{lem:padding} gives
\[
 F'\le3v^2/m,\qquad w'=U'/X\ge mvN^{-b_0},
\]
provided \(\lceil 2v/m\rceil+1\le J/4\). The new interval uses at most half the stock, and \(b_0>j\) absorbs the fixed factors from that restriction. Thus
\[
 F'\le3N^e F^2/w,\qquad w'\ge w^2N^{-g},\qquad
 F'/w'\le3N^g F/w^2.
\]
The construction starts anew in each chart, using the previous interval to locate the next band.

As in Lemma~\ref{lem:forbid}, no primitive set of actual heights can have maximum \(W\) in \([N^B,N^{W_{\max}}]\). More generally a seed interval using at most half the stock, with \(F\le6W^2\), \(w\ge WN^{-b_0}\), and \(F\le U/2\), is impossible in that range. Indeed \(B-b_0=.0437>u>g\). The first reset starts below \(N\) since \(3W_{\max}+e+b_0=.9988<1\), and the reserve exponent \(W_{\max}+e+b_0=.3538\) is below \(.4802\). At the first reset \(F'/w'\ll N^{g+2b_0}\ll N^{.085}\). The inequality \(F/w\le N^{.085}\) thereafter persists. The reserve and start exponents are at most \(e+.085\) and \(1/2+e+.170\), respectively. Each step at least doubles \(w\) for sufficiently large \(N\), so it eventually reaches the target. A primitive set of heights of maximum \(W\) gives such a seed via shortest paths modulo \(W\) and padding by \(W\), as in Section~\ref{sec:classes}.

Join types whose ratio is a positive primitive fraction of height at most \(N^B\). The path and least common multiple construction of Section~\ref{sec:classes} yields disjoint components labelled by units \(b\), with actual types \(\lambda_x b\), \(1\le\lambda_x\le N^B\) and primitive positive \(\lambda_x\). The first height crossing is at most \(N^{2B}\), within the forbidden range. Triangle consistency uses \(N^{3B}<N\). In each component retain its actual \(J_0\) reserve per type. With \(S_b=\sum_{x\text{ in }b}\lambda_x c_x\), the same shortest-path padding establishes
\[
 f_b\le F_{\max},\quad M_b\ge\max(.998 S_b,J/2),\qquad
 U_b\ge (1-O(N^{B-.4802}))S_b ,
\]
where \(U_b\) is the endpoint when using all available copies including the reserve. Using half the copies per type also gives an interval starting by \(2N^{2B}\) with endpoint at least \(J/3\) and at least \(n_b^2/(6h)\), where \(n_b\) is the component's mass. The latter lower bound follows by appending at least a third of each type's copies, using \(\sum_x\lambda_x c_x\ge n_b^2/(2h)\). Therefore \(n_b\le XN^\eta\). Otherwise the half-stock interval has \(w\gg N^{2\eta-a}\), with \(2\eta-a=.0457>u\). The next reserve and start fit, and its new ratio \(F'/w'\ll N^{g+2B-2u}=N^{.0835}\) permits the same iteration.

\textbf{Separation and local counts.} Distinct labels have no negative coprime unit relation of height at most \(N^{.258}\). A relation that short induces one on actual types with height at most \(N^{.322}\). In the negative case, solving \(v k+d l=N\) with \(1\le k\le d\) in the usual Bézout chart gives a unit \(k\) because \(d<p\), and the actual stocks suffice. Positive relations of label height at most \(N^{.258}\) likewise induce a type relation of height at most \(N^{.322}\), so the actual types must be joined. For a positive label relation with maximum coordinate \(W\in(N^{.258},N^{.28}]\), form the seed directly in the chart of these two labels. Preload their half-stock lower coefficients, at total cost at most \(4WN^{2B}\le4W^2\). As the two heights are coprime, padding modulo the larger height \(W\) uses at most \(W+1\) increments per label, and appending at least a fixed multiple of \(J\) increments at height \(W\) gives \(w\ge WN^{-b_0}\). The lower endpoint is at most \(6W^2\) and below half the upper endpoint. This is the seed excluded above. Thus positive separation holds to \(N^{.28}\).

In any unit chart, \([1,2X]\) contains at most \(N^{.15}\) labels, \([1,2XN^{.04}]\) contains at most \(N^{.15}\) frequent types, and \([1,2XN^\eta]\) contains at most \(N^{.270}\) labels. For either of the first two bounds, a violation gives a band of \(m>N^{.149}\) actual heights of normalized maximum \(v\le2XN^B\). This uses one actual type per label when starting from labels. Apply padding to get \(F\le3v^2/m\), \(w\ge mvN^{-b_0}\). Its reserve fits, \(w\ge N^u\), and \(F\le U/2\). If \(U<N\), then \(v<XN^{b_0}/m\), and the next reset starts at most at \(27X^3 N^{e+4b_0}/m^6<N\), with its reserve still within \(J/4\). Its endpoint is at least \(Xm^4N^{-3b_0-2e}>N\). For the wide window the one-band padding step itself gives a witness, using \(m>N^{.269}\) and \(v\le2XN^{\eta+B}\).

The translated-window estimate of Section~\ref{sec:local} still gives at most \(N^{.337}\) frequent types in any interval of span \(2X\). In that proof the surviving intervals contain \(\gg N^{.337}\) types, so a gcd of differences divisible by \(p\) or \(q\) is impossible. Such a gcd would leave at most \(1+2X/p=O(N^{.0066})\) distinct heights. The Farey orders and the final chosen cardinality there are \(O(N^{.3315+o(1)})\), below \(J\). The small positive window used in that argument starts at \(1\) and ends at \(Y_0=\sqrt{Nr_0}/100\) with \(r_0\gg N^{.337}/L\). The initial padding has reserve \(O(\sqrt{N/r_0})\) and remaining weight \(\gg Jr_0^2>N\), as required in Section~\ref{sec:classes}. These and the earlier Farey bounds ensure legal unit charts throughout. Any formal representation of total weight \(N\) lifts to actual positive heights because each positively weighted contributing term is at most \(N\).

\subsubsection{Positive partner estimate}\label{aux:RW:sub2}
In the square of Lemma~\ref{aux:PW:positive} the bound per dyadic rectangle is \(O(PN^{-.0133})\). In its extended box \(d\le X<v<q,\ dv<.9N\), and also in the part of the square with \(v\ge p/2\), the stronger bound \(O(PN^{-.09})\) holds.

For the large numerators use the triangle with the two unit-frequency filters of Section~\ref{aux:C}, as in Lemma~\ref{aux:PW:positive}. The exponent of the normalized count is
\[
 .337+a+2j-.5+3\log_N(X/P)=-.1131+3\log_N(X/P).
\]
The support before filtering has radius \(\gg PJ\ge N^{.9470}\) when \(P\ge XN^{-.0332}\), so filtering by intervals of widths \(p,q\) still fits. The contribution is \(O(N^{-.0135})\) in that range, and \(O(N^{-.0933})\) if \(P\ge p/2\). The small denominators \(d\le N^{.01}\) cost \(O(N^{.16})\) in the square and \(O(N^{.28})\) in the extended box. In the square the excluded corner \(dv>N-O(XN^{2B})\) costs \(O(N^{4B})\). In the extended box the product restriction keeps the starting point below \(N\).

For \(V=X/P\ge N^{.0332}\) use the averaged lattice count with partial preload from Section~\ref{sec:count}. For each fixed denominator in a group of between \(m\) and \(2m-1\) partners, prepare just \(\min(m,\lceil\sqrt P/N^B\rceil)\) partners initially. Chowla's theorem modulo \(d\), followed by padding with the label at height \(d\), gives a short interval. Extend it first by the unused increments of one prepared partner, then by the other components. This gives \(F\ll P^2/m+N^B P^{3/2}+N^{2B}P\) and \(U\gg JmP\). The crude bound \(F\ll N^{2B}mP+dP\) from the same construction gives \(F<N\) and \(F<U/2\), since \(m\le N^{.15}\), \(P\le XN^{-.0332}\), and \(d\le P\). All genuine \(J_0\) reserves remain available. The one-type Farey test for each \(x\in A\) gives a positive \(s\le S\ll N^j V/m\) such that the centred representative of \(sdx/b\) has absolute value at most
\[
 Z\ll XN^j+P^2/m+N^B P^{3/2}+N^{2B}P .
\]
Here the test order is below \(J_0/4\) since \(P>N^{.28}\) by positive separation.

For fixed \(x,s\), count positive first coordinates in the rectangle of half-sides \(P,Z\) on the lattice \(z\equiv shx/b\pmod N\). Scale to a unit square and let \(\lambda\) be the shortest nonzero maximum norm. The lattice has count \(O(1+PZ/N+1/\lambda)\) there, by Pick's theorem or by counting parallel rows. Every nonzero \(h\) in the rectangle satisfies \((sh,N)=1\) since \(h\le P<p\) and \(S<p\). With \(Y=XN^{.04}\), the positive window bounds at most \(2N^{.15}\) choices of \(x\) for each such \(h\) with \(0<|z|\le Y\). Hence for \(t\le\min(1,Y/Z)\), the fraction of \(x\) with \(\lambda\le t\) is at most \(4PtN^{.15}/|A|\), and is zero when \(t<1/P\). Integrating gives mean \(1/\lambda\ll1+Z/Y+PLN^{.15}/|A|\). Summing over \(s\) and normalizing the partner count by \(P\) gives the four bounds
\[
 O\left(mS/P+mSZ/N+mSZ/(PY)+mSLN^{.15}/|A|\right).
\]
For the four rows of this expression the exponent bounds are respectively
\[
 \begin{array}{l}
 -.0402,\\
 -.2404,\quad -.0134,\quad -.1662,\quad -.3522,\\
 -.0604,\quad -.0202,\quad -.0962,\quad -.1722,\\
 -.0999 .
 \end{array}
\]
These use \(N^{.0332}\le V\le N^{.22}\). The gap to \(-.0133\) absorbs the fixed powers of \(L\) and the grouping. This proves the partner bounds.

\subsubsection{Dense classes and the signed list surplus}\label{aux:RW:sub3}
Use \(m=N^{.459}\) as the density threshold for labels modulo \(q\). There are at most \(2N^{.0608}\) dense classes. In Lemma~\ref{aux:PW:virtual} take \(K=\lceil N^{.32}\rceil\), \(T=\lfloor N^{.353}\rfloor\), \(H=\lfloor J/3\rfloor\). In the two-class argument the third-offset and affine failure probabilities tend to zero since \(1.5-2(.459)-2(.32)=-.058\) and \(.0132+1.5-3(.459)-.4934+.353=-.0042\). The preload of three labels has offset \(O(KF_{\max})=o(p)\). The coprime positive pair coordinates are below \(N^{.0267}\) by the two-direction approximation, since they are at most \(3q/H\). The sign exclusion still applies, as \(.32+.0267<.353\) and \(.32-.0267>2B\).

Clear denominators relative to a fixed base class. At a first crossing of \(W>N^{.027}\) one may take a subfamily of \(s=O(L)\) classes with \(W\le N^{.054}\). Indeed include the base, then include only denominators that increase the common least multiple \(D\). Before a crossing, each increase at least doubles \(D\le W\), and a final numerator whose denominator already divides \(D\) may be included to produce a crossing. The weights are primitive by minimality of \(D\). Apply the row test of Lemma~\ref{aux:PW:virtual} with offset window \(Y_*=\lceil N^{.215}\rceil\). Its reserve compatibility follows from \(.0608+.128+.215<.4934\), \(.054+2(.215)<.4934\), and \(.054<.215\). The exceptional rows are \(O((s+1)^2Lp^2 W^2/(mY_*))=N^{.434+o(1)}=o(m)\). Each label in the crossing class would have to be in such a row, since \(U_b\ge J/2>q/N^{.027}\). Thus the full family has weights \(w_i\le N^{.027}\), and \(s\le N^{.027}\) by distinctness. Its row loss is again \(N^{.434+o(1)}\le N^{.44}\). Each good row has at most one label and \(w_iU_b<q\) for that label.

Remove heavy thin components as in Lemma~\ref{aux:PW:heavy}. The analytic and small-coordinate terms cost \(O(L^2N^{.9867}+LN^{.926})\). For the thin exception the quotient slopes have coordinates with product at most \(R\). There are \(O(R\log(2R))\) pairs of positive coordinates of that kind, giving total heavy-band loss \(O(L^2qmR)=O(L^2N^{.9788})\). All these losses are \(o(p^2)\). Exceptional dense rows cost at most \(N^{.44+.528}=o(p^2)\).

For a good dense label, cap the signed list at $\lfloor\min(.9M_b,(q-1)/(2w_i))\rfloor$. For each remaining thin label, use $\lfloor\min(.9M_b,X)\rfloor$. Write \(H_*\) for their total length, \(T_1\) for the retained thin mass, and \(G\) for the number of retained dense positions with \(\lambda_x\ge2\). The weighted endpoint comparison in Section~\ref{aux:PW:sub5} gives \(H_*\ge N+.24T_1+G-o(p^2)\). Its interval loss is \(O(N^{1+2B-.4802})=o(p^2)\) and its rounding loss is \(O(N^{.5198})\).

To bound the surplus, let \(D_i\) count the retained dense positions with \(\lambda_x=1\) in class \(i\), and \(D=\sum_i D_i=N-T_1-G-o(p^2)\). Row uniqueness and \(U_b\ge(1-O(N^{B-.4802}))S_b\) imply \(\sum_i w_iD_i\le N+o(p^2)\). If a class with weight one exists, its \(D_i\) is at most \(N-.9p^2\) by the one-class bound Theorem~\ref{aux:F:spread}, which is uniform without a restriction on \(q/p\). All other weights are at least two, hence \(2D-(N-.9p^2)\le N+o(p^2)\). If every weight is at least two, the row upper bound gives \(2D\le N+o(p^2)\). In both cases \(G+T_1\ge .45p^2-o(p^2)\). Consequently
\[
                              H_*>N+.10p^2
\]
for sufficiently large \(p\).

\subsubsection{Finishing the collision count}\label{aux:RW:sub4}
Delete nonunit indices at cost \(O(H_*/p+N^{.5198})\). There are no dense-dense collisions by row uniqueness and the caps. For relations whose primitive smaller coordinate is \(<p/2\), positive collisions cost \(O(L^2H_*N^{-.0133})\) by Section~\ref{aux:RW:sub2} and the determinant count in Section~\ref{aux:E}. A negative collision in this range has a legal Bézout chart. A coordinate must be below \(F_{\max}\), and the other exceeds \(N^{.258}\) by separation. Since the latter index before reducing is \(<q\), deleting prefixes of length \(F_{\max}q/N^{.258}\) on both signs of each label removes every such negative collision. This costs \(O(N^{.5198+.128+.5066-.258})=o(p^2)\).

For the other collisions continue the signed descent from Lemma~\ref{aux:PW:tall} and the pair-weighted count in Section~\ref{aux:E}. A terminal positive fraction has larger coordinate at least \(p/2\), so its partner degree is \(O(L^2qN^{-.09})\). Small-coordinate terminals cost \(O(F_{\max}N^{.270})\). In any quotient terminal, one unreduced nonunit coordinate is at most \(X\) and the other below \(q\). On descent the coordinates never increase, while for a failed negative chart with positive heights \(k,l\) one has \(k\le d\le X\) and \(l<N/d\le q\) since \(p\mid k\). Dividing both coordinates by \(p\) gives one coordinate at most \(\sqrt R\) and the other at most \(R\), up to interchanging them. Hence there are \(O(R^{3/2})\) quotient slopes and the degree, counting the thin side as partner, is \(O(mR^{3/2})\).

For each terminal label the pair-weighted bound of Section~\ref{aux:E} is \(O(L^2K_b/p)\) initial collisions per partner. Thus after division by \(H_*/R\) the tall loss is
\[
 O\left(L^4R^2N^{-.09}+L^2R N^{.398}/p
                   +L^2 R^{5/2}m/p\right)=o(1).
\]
The last exponent is \(3(.0132)+.459-.5=-.0014\). All deletions together cost \(o(H_*/R)+o(p^2)\), and the surplus established above forces more than \(N\) distinct residues, whether \(H_*\le2N\) or \(H_*>2N\). This proves the theorem. For the lower bound use \(N-1\) copies of one generator.

\subsection{The near-diagonal estimate}\label{aux:Aff}
\begin{theorem}Let \(p<q\) be sufficiently large primes. Put \(N=pq\), \(X=\sqrt N\), \(R=q/p\), and \(L=\log(2N)\). If
\[
                         R\le N^{.021}/L^4 ,
\]
then \(I_1(pq)=pq\).
\end{theorem}

The proof continues Section~\ref{aux:RW}. The changes are to the Fourier count, the argument producing pair ratios between dense classes, and the completion from a row. Write \(p\ge N^{.4895}\), \(q\le N^{.5105}\). Then \(p^2\ge N^{.979}L^4\). Assume \(R>13/5\), the other case being covered by Section~\ref{aux:W}, and suppose that a sequence of length \(N\) is free.

\subsubsection{Analytic setup with the lower multiplicity cutoff}\label{aux:Aff:sub1}
In the order of the parameters in Section~\ref{aux:RW:sub1} use
\[
\begin{array}{c|rrrrrrr}
 &a&j&e&b_0&B&u&W_{\max}\\ \hline
 &.011&.0315&.0117&.032&.089&.0565&.318 .
\end{array}
\qquad
\eta=.035,\qquad \rho_+=.28,\qquad \rho_-=.35 .
\]
Thus \(J=\lfloor N^{.4685}\rfloor\), \(F_{\max}=\lceil 2N^{.178}\rceil\), and \(g=2e+b_0=.0554\). As in Section~\ref{aux:RW}, use the cutoff \(\lfloor N^{.491}\rfloor\) first to prove the maximum unit multiplicity bound \(h\le XN^a\). The order of the grouped Farey test in that step is \(O(N^{.489})<p\). The complete-core order is \(O(N^{1/3})<p\), the core there exceeds \(q\), and nonzero heights have reduced denominator at least \(p\) after division by \(N\). The prime window loses at most two primes from the unit average. The capped-copy estimate at the new \(J\) therefore discards
\[
                     O(L^{5/2}N^{.979}+q)=o(p^2)
\]
rare positions and nonunits. The remaining type set \(A\) satisfies \(|A|\gg XN^{-a}\) and \(|A|\le2XN^j\).

The two grouped reset exceptions have exponents at most \(.425+j/2\) and \(.5+j-2u\) up to logarithms, both below \(.5-a\). Growth holds by \(B-b_0>u>g\), the first reset starts below \(N\) by \(3W_{\max}+e+b_0=.9977\), and the reserve fits since \(W_{\max}+e+b_0=.3617<.4685\). For iteration use \(F/w\le N^{.125}\) following the first reset, since \(g+2b_0=.1194<.125\). The same bound holds after starting the growth from a component of mass exceeding \(XN^\eta\), by \(2\eta-a>u\) and \(g+2B-2u<.125\). The iteration then uses at most \(O(N^{e+.125})\) copies per type in the padding and starts at most at \(O(N^{.5+e+.250})<N\). These are the tests of Section~\ref{aux:RW:sub1}. Thus the components and the reserved and unreserved intervals have the same conclusions with \(n_b\le XN^\eta\).

For positive separation up to height \(N^{.2285}\), pass to actual types using \(.2285+B<W_{\max}\). For the range \(N^{.2285}<W\le N^{.28}\), pad directly using the half-stock coefficient intervals of the two labels as in Section~\ref{aux:RW}, since \(W>N^{2B}\). For a negative ratio between labels of height at most \(N^{\rho_-}\), the corresponding ratio between any two actual types has both coordinates at most \(N^{.439}<\min(J,p)\). The Bézout certificate at that negative ratio uses a legal unit and fits the stocks. This gives the stated negative separation without any constraint from the positive seed maximum.

Use positive window bounds of \(N^{.161}\) for actual types in \([1,2XN^{.078}]\), \(N^{.182}\) for labels in \([1,2X]\), and \(N^{.260}\) for labels in \([1,2XN^\eta]\). Each uses the two reset steps of Section~\ref{aux:RW:sub1}. In these three cases a violation starts with a band of more than \(N^{.160}\), \(N^{.181}\), or \(N^{.259}\) actual types respectively, with maximum at most \(2N^{.578}\), \(2N^{.589}\), or \(2N^{.624}\). For each, the initial bounds \(F\le3v^2/m\), \(w\ge mvN^{-b_0}\) give \(F<N\), \(F\le Xw/2\) and \(w\ge N^u\), and both reserves fit. The second start is at most \(27X^3N^{e+4b_0}/m^6<N\) and the endpoint is at least \(Xm^4N^{-3b_0-2e}>N\). In the wide label range the second reset is used as well.

\subsubsection{Shorter translated intervals and the Fourier estimate}\label{aux:Aff:sub2}
Put \(\theta=.3698\) and \(\alpha_1=.163\). In every unit chart, a translated interval of span at most \(N^\theta\) contains at most \(N^{\alpha_1}\) actual types of \(A\). Use the affine Farey argument of Section~\ref{sec:local} with \(Y=XN^{.078}\) and \(s>N^{\alpha_1}\). A trimmed portion of at least \(\lceil s/(8\lceil5L\rceil)\rceil\) types in \([1,Y]\) contradicts the positive window bound. The difference gcd is a unit because the span is below \(p\). The padding quantity \(O(W^2/s+W)\) is \(o(Y)\) for each remaining span \(W\le N^\theta\), since \(2\theta-\alpha_1=.5766<.578\). The Farey order is \(O(\sqrt{N/s})<J\), so all multipliers there are units. In the final gap the padding loss satisfies \((W/s+1)\sqrt{NW}=o(N)\) since \(3\theta/2-\alpha_1<.5\), and the final chosen cardinality is at most \(N/Y+O(W/s+\sqrt{N/s}+1)<J\). These are the tests in Section~\ref{sec:local}, including the span contraction and exact-cardinality padding. In particular the number of available types remains above \(s/2\) throughout its trimming argument.

Keep the square and extended box of Section~\ref{aux:RW:sub2}, using dyadic numerator endpoint \(P\) and \(V=X/P\). The square partner count per rectangle is \(O(PN^{-.0212})\). In the whole extended box and in the square with \(v\ge p/2\), it is \(O(PN^{-.10})\).

For \(V\ge N^{.0528}\) use the averaged lattice estimate of Section~\ref{aux:RW:sub2}, with \(\mu=.078\), \(\alpha=.161\) for the positive type window and \(m\le N^{.182}\) from the label window. The crude start has exponent bounded by \(2B+.182+.5-.0528<1\) and \(1-2(.0528)<1\). The preload and the pivot increments fit since \(2B<.4685\) and \(P\ll N^{.4472}<J\). In the lattice average one has \(s\ll N^jV/m\), and both \(s\) and the nonzero first coordinates of absolute value at most \(P\) are smaller than \(p\). The four normalized terms and their exponents, using \(V\le N^{.22}\), are
\[
\begin{array}{c|l}
mS/P&-.0285\\
mSZ/N&-.217,\quad -.0213,\quad -.1295,\quad -.2905\\
mSZ/(PY)&-.075,\quad -.0975,\quad -.1485,\quad -.0465\\
mSLN^\alpha/|A|&-.0765 .
\end{array}
\]
Fixed factors and powers of \(L\) are absorbed by the gap to \(-.0212\).

For \(V<N^{.0528}\) use the two-component intervals of Lemma~\ref{aux:PW:positive}, with a dyadic number \(m\) of partners per denominator. The interval endpoints still fit since \(F_{\max}\ll J\), and after extending by the partners they provide an empty arc of length \(\gg mPJ\) in integer residue coordinates for the test set \(A\). The bounds for the discarded cases are \(O(N^{.192}+N^{4B})\) in the square, and \(O(N^{.270})\) plus the small-denominator factor \(N^{.01}\) in the extended box. The corner bound in the square uses \(dv>N-O(XN^{2B})\), and in the extended box the product restriction makes the corner exclusion unnecessary. These terms fit both stated bounds wherever applied.

Let \(S_b(n)=\sum_{x\in A}\exp(2\pi i n(x/b)/N)\). With \(T_f=\lceil4N^{1-\theta}\rceil\), Fejér summation over intervals of span \(N/T_f\) gives
\[
                \sum_{1\le n\le T_f}|S_b(kn)|^2
                    \ll T_f |A| N^{\alpha_1}
                    \qquad(k\text{ a unit}).
\]
A triangle fitting the empty arc, smoothed using the two probability kernels of widths \(p,q\) as in Section~\ref{aux:C}, has nonzero Fourier coefficients only at units. The support fits since \(PJ\gg p+q\). Its constant term is \(\gg mPJ/N\), and the sum of its nonnegative coefficients is at most one. As in Section~\ref{aux:RW}, Cauchy--Schwarz and the Fejér estimate bound the normalized partner count at a fixed \(m,P\) by
\[
      O\big(N^{\alpha_1-\theta+a+2j}V^3/m\big).
\]

For a second estimate, insert a Beurling--Selberg minorant on an inner arc of normalized length \(\ell\asymp mPJ/N\). Leave a margin of \(p+q\) in integer residue coordinates on each side and use degree \(K_0=\lceil3/\ell\rceil\). Average over translates by the same two probability kernels. The result is nonpositive at each test point, since each translate of the inner arc is still in the empty arc. The mean is at least \(2\ell/3\) and the nonconstant coefficients have modulus at most \(4\ell/3\). Thus for each eligible denominator \(d\),
\[
                    \sum_{1\le k\le K_0}|S_b(kd)|\gg |A|.
\]
As in Section~\ref{sec:count}, Cauchy--Schwarz with weights \(\tau(kd)\), followed by summation over \(d\), bounds the sum of \(1/\tau(d)\) over eligible denominators by \(O(K_0 L T_fN^{\alpha_1}/|A|)\). Indeed \(\sum_{k\le K_0}\tau(kd)\le \tau(d)K_0(1+\log K_0)\), each product occurs at most \(\tau(n)\) times, and \(K_0P\ll N/J<T_f\). Hölder and \(\sum_{d\le P}\tau(d)^2\ll PL^3\) give the normalized partner bound
\[
       O\big(L^{5/3}N^{2(\alpha_1-\theta+a+j)/3}V^{4/3}m^{1/3}\big).
\]
For dyadic \(m\), summing the lesser of \(C_1/m\) and \(C_2m^{1/3}\) costs \(O(C_1^{1/4}C_2^{3/4})\) by geometric summation. The resulting exponent over \(V<N^{.0528}\) is at most
\[
 \tfrac34(\alpha_1-\theta+a)+j+\tfrac74(.0528)=-.02295 .
\]
This proves the square bound. For \(v\ge p/2\) one has \(V\le2\sqrt R\), so the triangle estimate alone has exponent \(\alpha_1-\theta+a+2j+3(.021)/2=-.1013\). This also covers the extended box.

\subsubsection{Dense classes with a freely chosen unit chart}\label{aux:Aff:sub3}
Set \(m=N^{.436}\). A dense class modulo \(q\) has at least \(m\) labels. Their number is \(O(N^{.0955})\). Use \(K=\lceil N^{.29}\rceil\), \(T=\lfloor N^{.336}\rfloor\), and \(H=\lfloor J/3\rfloor\) for the two-class test. Fix distinct dense classes \(a,b'\). Choose \(g\) uniformly from the labels of class \(a\), and \(t\) from \(1,\ldots,p-1\). Use the unit chart \(t/g\). In class \(a\) its heights have base \(t\), and their offsets satisfy the affine congruence \(j=t x/(qg)-t/q\pmod p\). For unrestricted \(g\) nonzero modulo \(p\) these maps have an independent uniform nonzero slope and intercept. An affine image of a set of \(m_a\ge m\) points misses a prescribed target of \(u_0\) points with probability \(O(p/(m_a u_0))\), by the variance bound for sampling without replacement. Restricting \(g\) to the \(m_a\) actual labels costs at most \(p/m_a\).

Choose one prime offset \(j_1\in[N^{.15},2N^{.15}]\) and another prime offset \(j_2\in[N^{.282},2N^{.282}]\) from class \(a\). Their failure probabilities tend to zero, the first bounded by \(O(LN^{1-2(.436)-.15})\). The prime interval counts used here and below follow from the prime number theorem. In class \(b'\) use base \(r=[t b'/a]_q\) and a label at offset \(1\le j'\le U_0=\lfloor p/(8T)\rfloor\). For these affine maps a given intercept modulo \(p\) comes from at most \(1+R\) values of \(t\); for each such \(t\), the slope determines \(g\). Counting failures over all affine maps costs at most \(O((1+R)p^2/(m_a m_{b'} U_0))\) relative to the number of pairs \((g,t)\). This tends to zero since \(.021+1-2(.436)-.4895+.336=-.0045\). One chart therefore supplies all required labels.

Suppose \(ka+lb'=0\bmod q\) with \(K\le k\le H\), \(F_{\max}\le l\le T\). Use \(l\) copies of the chosen label of class \(b'\). The missing offset from the \(k\) positions of class \(a\) is \(c=(N-kt-l(r+j'q))/q\in[p/2,p)\). Preload \(F_{\max}\) coefficients at each of \(g\) and the two prime offsets. The remaining offset \(c-F_{\max}(j_1+j_2)>p/3\) by \(.282+.178<.4895\), and exceeds \(j_1 j_2\). Write it as \(j_1 u_1+j_2 u_2\) with \(0\le u_1<j_2\) by solving a congruence modulo \(j_2\). Then \(u_1+u_2=O(N^{.282}+N^{.218})=o(K)\). Fill the remaining coefficients at \(g\). All coefficients lie in \([F_{\max},H]\) for class \(a\), and the coefficient \(l\) fits the outside label. Their exact total is \(N\), impossible. Hence these negative complementary congruences are absent.

The two-direction Dirichlet argument of Lemma~\ref{aux:PW:virtual} now yields positive pair ratios with both coprime coordinates at most \(3q/H<N^{.0423}\). The exclusion of a negative pair uses \(.29+.0423<.336\) and \(.29-.0423>.178\). Clear denominators as in Section~\ref{aux:RW:sub3}. A first crossing of \(W>N^{.043}\) uses \(s=O(L)\) classes and has \(W\le N^{.086}\). The full simultaneous family would have \(s\le W\) when \(W\le N^{.043}\).

\subsubsection{Row completion with two independent congruences}\label{aux:Aff:sub4}
Consider a subfamily of primitive weights \(w_i\) with maximum \(W\le N^{.086}\) and \(s=O(N^{.0955})\) classes \(a_i=w_i a_*\bmod q\). A row is a unit lift \(z\) of \(a_*\). A label in class \(i\) has height \(w_i t+jq\) in the unit chart \(t/z\) when \(j\) is in the window \([Y_*,2Y_*]\) with \(Y_*=\lceil N^{.195}\rceil\) and \(p/4\le t\le p/2\). For nonzero independent uniformly chosen \(z,t\bmod p\) the offset maps in each class have independent uniform nonzero slope and intercept, as in Lemma~\ref{aux:PW:virtual}.

Choose a fixed dense class for adjusting offsets. For every prime factor \(r\) of any weight in the subfamily, partition the residues modulo \(r\) into two nonempty sets of sizes \(\lfloor r/2\rfloor,\lceil r/2\rceil\). The corresponding offset targets in \([Y_*,2Y_*]\) each have size \(\gg Y_*\), since \(r\le W=o(Y_*)\). Require a label in each target in the fixed class. Require also two prime offsets in that class and one offset in the window in each class. By the affine variance bound and the prime interval count, all these tests fail on at most \(O((s+1)L^2p^3/(mY_*))\) pairs \((t,z)\). A row with no suitable \(t\) in \([p/4,p/2]\) accounts for \(\gg p\) such pairs. Therefore the number of bad rows is at most
\[
                         O((s+1)L^2p^2/(mY_*)).
\]

Suppose a good row contains a label of weight \(w\) with \(wU_b\ge q\). Use a witnessing chart \(t/z\). Preassign \(F_{\max}\) copies on each of the distinct filler labels needed for this pivot, including the two prime offsets, representatives of each class, and the chosen targets for primes dividing \(w\). This uses \(O((s+L)F_{\max})\) copies. The filler copies on each label will be aggregated before using its coefficient interval. Since the weights have gcd one, at most \(w-1\) more copies of the chosen class representatives adjust the base weight to \(q\bmod w\). In the fixed class, the differences of its available offsets from a reference offset generate \(\mathbb Z/w\mathbb Z\): for each prime dividing \(w\), the two targets give a difference nonzero modulo that prime. Reach the desired offset correction modulo \(w\) in at most \(w-1\) difference steps. Implement these steps using exactly \(w\) copies in the fixed class, taking the reference for any unused steps. This adds zero to the base weight modulo \(w\). The current offset \(J_1\) is now \(p-t\bmod w\).

The preliminary offset satisfies \(J_1\ll((s+L)F_{\max}+w)Y_*=o(p)\) since \(.0955+.178+.195=.4685<.4895\). The positive integer \((p-t-J_1)/w\) exceeds \(4Y_*^2\) by \(.086+2(.195)<.4895\). Express it as a nonnegative combination of the two distinct prime offsets. Adding the corresponding multiples of \(w\) copies completes the total offset to exactly \(p-t\) while preserving the base weight modulo \(w\). The complete filler uses at most \(p/Y_*\) copies and has base weight \(E\le Wp/Y_*=o(q)\). All used filler labels have aggregate coefficient at least \(F_{\max}\) and less than \(H\), and are off the row. The row label supplies \((q-E)/w\) in its full coefficient interval. The resulting height sum is
\[
                     (q-E)t+Et+(p-t)q=N .
\]
This contradiction shows \(wU_b<q\) on good rows. Row uniqueness follows from positive separation, since two labels on the same row would have a positive ratio of height at most \(W\).

At the first denominator crossing the bad rows have exponent \(.369+o(1)<.436\) since \(s=O(L)\). A class of crossing weight \(>N^{.043}\) would require all its labels to be in bad rows, as \(U_b\ge J/2>q/N^{.043}\). Thus there is no crossing. In the full family \(s\le W\le N^{.043}\), giving at most \(N^{.42}\) bad rows by the same bound.

\subsubsection{Completing the near-diagonal estimate}\label{aux:Aff:sub5}
Apply the heavy-band and weighted surplus arguments of Section~\ref{aux:RW}. The heavy-band positive term is \(O(L^2N^{.9788})\), the small-relation term is \(O(LN^{.973})\), and the exceptional thin contribution from slopes with coordinate product at most \(R\) is \(O(L^2qmR)=O(L^2N^{.9675})\). The bad dense rows cost \(O(N^{.955})\). The width lost to the interval buffers in the signed lists is \(O(N^{1+2B-.4685})\), and the rounding loss is \(O(N^{.5315})\). Each of these is \(o(p^2)\). Row uniqueness and \(w_iU_b<q\) control the total weighted dense mass by \(N+o(p^2)\). The one-class bound Theorem~\ref{aux:F:spread} then gives the same surplus \(H_*>N+.10p^2\) in the list construction of Section~\ref{aux:RW}.

Short positive collisions cost \(O(L^2H_*N^{-.0212})\). In short negative collisions a failing coefficient is below \(F_{\max}\) and the other exceeds \(N^{.35}\). The prefix deletion from Section~\ref{aux:RW} costs at most \(O(N^{.5315+.178+.5105-.35})\). Tall collisions are counted by terminal label as in Section~\ref{aux:E} and Section~\ref{aux:RW}. The three relative losses after division by \(H_*/R\) are
\[
  O\!\left(L^4R^2N^{-.10}
           +L^2R N^{.438}/p
           +L^2 R^{5/2}N^{.436}/p\right)=o(1).
\]
For the last term the exponent is \(3(.021)+.436-.5=-.001\). Nonunit indices cost \(O(H_*/p+N^{.5315})\). This leaves more than \(N\) distinct list entries by the surplus, a contradiction. The lower bound follows from \(N-1\) copies of one generator.

\subsection{Stock bounds for lifts of a class}\label{aux:T}
The unit and nonunit positions of a sequence are counted with multiplicity. Every free sequence has at most $q-1$ terms of order $q$ and $p-1$ of order $p$, by dividing by the complementary prime, applying Theorem~\ref{th:main}, and lifting the multiplier. Zero is impossible. Thus a free sequence of length at least $N$ has at least $(p-1)(q-1)+1$ unit positions. We can normalize any nonzero class to $1$ by a unit multiplier.

We need the following two bounds. In a free sequence of length at least $N$, every individual unit stock is
\begin{equation}\label{aux:T:coarse}
             O(\max(q,N^{2/3}))=o(N)\qquad(p\to\infty).
\end{equation}
For clarity, apply the complete-interval argument of Section~\ref{app:coarse} to a length-$N$ subsequence retaining the tested stock (a unit cannot occur $N$ times). Maximize the total $D$ of a subsequence giving all sums in $[0,D]$. This dominates the unit stock. If $D\ge11\max(q,N^{2/3})$, the Farey order $k=\lfloor N/D\rfloor$ satisfies $k<p$ and $1024k^3\le N$; $kD<N$ since $D>q$ exceeds every proper divisor. Every nonzero height divided by $N$ has reduced denominator at least $p$. Thus none is a Farey endpoint. The denominators at most $k$ and their lcm's are units modulo $N$, and every label $dx-aN$ at a reduced endpoint $a/d$ is coprime to $d$. These are all primality checks in the proof: its discarded count is $E<2k^3+N/32$, and its final retained weight is both $<N+32k^3$ and $\ge 2(N-E)-D$ with $D<N/2$. This is a contradiction. This argument is the transfer of Section~\ref{aux:C} with the explicit additional cutoff $D>q$.

In one fixed class call a unit lift frequent if its stock is at least $p-1$. If there are $d\ge2$ frequent lifts, every lift in that class has stock at most $q-d$. Indeed, for each frequent $G$, the $d-1$ other frequent $H$ give distinct $v=[qG/(H-G)]_p$, computed in $\F_p$, with minimum at most $p-d+1$. The chart $v/G$ has heights $v,v+q$, and $q-p+v$ copies of the first and $p-v$ of the second give $N$.
\subsubsection{A relation for two abundant types}\label{aux:T:sub1}
Here $q>4p$, $X=\sqrt{N}$, and $H\ge X$. If $x,y$ are unit types of stock at least $H$, put $r=y/x\pmod N$.
\begin{lemma}\label{aux:T:pair}
Either $r$ has a positive reduced representation with both coordinates $<N/H$ modulo $N$, or its reduction modulo $q$ has a positive reduced representation with both coordinates $<q/H$.
\end{lemma}
\begin{proof}
The minimum circular gap among $0,r,\dots,\lfloor X\rfloor r$ modulo $N$ gives a signed relation with both coordinates $\le X$ and product $<N$. If both are units, cancel their gcd to obtain an exact primitive relation. Otherwise both are multiples of $p$ (both $<q$); divide by $p$ and reduce modulo $q$. This gives a primitive signed relation there with coordinates $\le X/p$ and product $<q/p$.

For an exact positive relation $D r=V$, with coprime unit coordinates $\le X$, use the chart $D/x$. If $V\ge N/H$, choose $1\le w\le V$ with $Dw\equiv N\pmod V$. Then $z=(N-Dw)/V$ is positive and at most $H$, and $w\le H$. The two stocks give $N$. Interchange roles to bound $D$ as well.
\par
For an exact negative relation $D r=-V$ with coprime unit coordinates and $DV<N$, choose $1\le k\le D$ with $Vk\equiv N\pmod D$, and $l=(N-Vk)/D>0$. We have $kr=l\pmod N$. If $k$ is a unit, the chart $k/x$ with $V,D$ copies gives $N$, provided $V,D\le H$. In the applications $D\le X$ and $V<q$. If $k$ is a nonunit then $p\mid k,l$. When $l>V$, replace $(k,l)$ by $(k+D,l-V)$, now legal since $k+D\le2X<q$. Thus failure forces $k\le D$, $l\le V$, both divisible by $p$. Applied to the original negative relation, this gives the positive quotient relation $r=(l/p)/(k/p)\pmod q$, with coordinates $\le X/p$ and product $<q/p$ after reduction.
\par
Consider a primitive negative quotient relation $A+Br=Tq$ as an ordinary equality for an integer representative of $r$, with $A,B\le X/p$ and $AB<q/p$. If $p\mid T$ it holds modulo $N$; both coordinates are units by coprimality. The exact negative argument succeeds, since $N>2AB$ ensures $l>V$ if the first chart fails. Otherwise $\gcd(T,pB)=1$, since $(A,B)=1$ and $q\nmid B$. Choose $1\le k\le pB$ with $Tk\equiv1\pmod{pB}$, and set $l=(q-Ak)/B$. It is a positive integer and $kr-l=q(Tk-1)/B$ is divisible by $N$. Here $k$ is a unit and $l<q$. The chart $k/x$ uses $pA,pB\le X$ copies to give $N$.
\par
For a positive quotient relation write $Br=A+Tq$ with the same size bounds; interchange $x,y$ to make $B\ge A$. If $p\mid T$ the exact positive argument applies. Otherwise, supposing $B\ge q/H$, take $1\le k<pB$ with $Tk\equiv-1\pmod{pB}$ and put $v=(q-Ak)/B$. Now $k\le X$ is a unit, $0<v<q/B\le H$, and $kr+v=q(Tk+1)/B$ is divisible by $N$. The inverse congruence modulo $pB$ is valid even when $p\mid B$; it directly proves the required exact relation. Since $\gcd(k,v)\mid q$ and $k<q$, the relation is primitive. Moreover $kv<N$ since $k<pB$ and $v<q/B$. Apply the exact negative argument with denominator $k$. If it fails, there are positive $k_0< B$ and $l_0<q/(pB)$, obtained by dividing its two failed chart heights by $p$, with $k_0r=l_0\pmod q$. Then $A k_0=B l_0$ as ordinary integers, since both sides are $<q$. This forces $B\mid k_0$, impossible. Hence $B<q/H$, proving the lemma.
\end{proof}
\begin{corollary}\label{aux:T:many}
Suppose one class contains more than $1+2(N/H)^2/q$ distinct unit lifts of stock at least $H$ and the other has one. A common multiplier modulo $q$ sends the two classes to distinct coprime positive heights $<q/H$.
\end{corollary}
Fix the latter lift and apply Lemma~\ref{aux:T:pair} to all the former. Distinct exact reduced fractions for them are distinct as rational numbers and have the same slope modulo $q$. Order them by real slope. The triangles from the origin to consecutive coordinate vectors have disjoint interiors in the square of side $N/H$, and each has area at least $q/2$ by its determinant. Thus at least one pair gives the short quotient ratio. The corresponding quotient multiplier is nonzero.

\subsection{Completion from a class with no small lift}\label{aux:Anc}
\begin{theorem}\label{aux:Anc:main}
Let $p<q$ be primes with $p$ sufficiently large. In a class $A\in\F_q^\times$ let $m$ be the smallest and $b$ the second largest of its $p-1$ unit multiplicities, counting ties and zeros. Suppose
\[
                       m\ge 10q/p+10,\qquad m+b\ge q .
\]
If these inequalities hold for a class of a free sequence of length $pq$, then $q\ge p^3+p$.
\end{theorem}

\subsubsection{Charts above one class}\label{aux:Anc:sub1}
Multiply by a unit to normalize $A$ to $1\bmod q$. Write $A_g$ for its lift of residue $g\in\F_p^\times$ and $a_g$ for its multiplicity. A \emph{row} $g$ means the multiplier $A_g^{-1}\bmod N$. The unit heights in the class of $1$ are $1+iq$, $0\le i<p$, with the unique offset giving a multiple of $p$ omitted. An exterior type of residue $h\ne0\bmod p$ and projected height $2\le s<q$ has height $s+jq$ in row $g$, where
\[
                         j\equiv(h/g-s)/q\pmod p,\qquad 0\le j<p.
\]
The offsets of each fixed type are distinct as $g$ varies. If $p\nmid s$, it is low (has height $s$) in exactly one row. If $p\mid s$, in row $g=h/q\bmod p$ it has height $q+s$. These facts concern actual positive representatives.
\par
Assume the hypotheses on $m,b$ of Theorem~\ref{aux:Anc:main}. The class $q-1$ contains no units of the sequence, since their opposite lifts of $1$ are present. Every other occurring exterior height satisfies
\begin{equation}\label{aux:Anc:height}
                         s\le q-1-b\le m-1 .
\end{equation}
Indeed fix its type. Among the two rows with largest lift multiplicities there is one with $J=p-1-j\ne1$. If $a_g\ge q-s$, take the exterior term and $q-s$ lifts of projected height one. For $J=0$ use only offset zero. For $J\ge2$ use one lift at offset $J$ if available. If $J$ is the single omitted offset, use offsets $1$ and $J-1$, taking two copies at offset $1$ when $J=2$. Use offset zero in the remaining places. The demand there is at most $q-s$. The sum is $N$. Thus $s<q-a_g\le q-b$, proving \eqref{aux:Anc:height}.
\par
In row $g$ let $V_g$ be the total ordinary weight of the low exterior unit positions and $L_g$ their count. Along with the $a_g$ ones, they realize the whole interval from $0$ to $W_g=a_g+V_g$: start with the ones and append each weight, using \eqref{aux:Anc:height}. Put all exterior units with $p\mid s$ and given residue $h$ in one multiset of heights $\mathcal B_h$. Write $n_h=|\mathcal B_h|$ and $h=qg\bmod p$ in row $g$. The total number $U$ of units then satisfies
\begin{equation}\label{aux:Anc:count}
                        U=\sum_g(a_g+L_g+n_{qg}).
\end{equation}
By Theorem~\ref{th:main}, a free sequence has at most $p-1$ positions of order $p$ and $q-1$ of order $q$. Indeed a multiplier for the sequence in either subgroup lifts to a unit modulo $N$. Zero itself gives an index-one singleton. Thus at length $N$ one has $U>(p-1)(q-1)$.

\subsubsection{The largest weights in one row}\label{aux:Anc:sub2}
Set $k=p-1$, $K=p-5$. In row $g$ order $\mathcal B_{qg}$ by nonincreasing height and let $B_t$ be the sum of its first $t$ entries ($B_0=0$). For $0\le t\le\min(K,n_{qg})$ we have
\begin{equation}\label{aux:Anc:partial}
                             W_g+B_t\le q-3 .
\end{equation}
In fact, when $B_t\le q-2$, reserve two lifts at positive offsets summing to $p-1-t\ge4$. Of the at least three ordered choices with both offsets positive at most two meet the omitted offset. Their stock suffices even at a repeated offset, and these lifts are disjoint from all low terms. The $t$ exterior positions of actual heights $q+s$ and the two lifts leave a target of $q-2-B_t$ for the low interval. Freeness gives \eqref{aux:Anc:partial}. This starts at zero; after any valid prefix, the next height is at most $m-1\le W_g-1$, so the next sum is still $\le q-2$. Induction proves the assertion.
\par
If $n_{qg}\ge k$, the next four entries after $K$ have size at most $B_K/K$. Consequently
\[
             B_k\le q-3-W_g+4q/(p-5)<q
\]
by the lower bound on $m$. The $k$ exterior positions alone leave target $q-B_k$ for the low interval. Hence
\begin{equation}\label{aux:Anc:full}
                              W_g+B_k\le q-1.
\end{equation}
If $n_{qg}<k$, the first $\min(K,n_{qg})$ entries already have weight at least $n_{qg}$ since each is a positive multiple of $p$ (also true for the empty multiset). In that case \eqref{aux:Anc:partial} directly gives $W_g+n_{qg}\le q-1$.

\begin{lemma}\label{aux:Anc:compress}
If a multiset of positive multiples of $p$ has $n\ge k$ entries and each value has multiplicity at most $pk$, the sum of its $k$ largest entries is at least $n$.
\end{lemma}
\begin{proof}
The sorted entries of the multiset dominate coordinatewise those obtained by filling the levels $p,2p,3p,\ldots$ in order to capacity $pk$. Write $n=a pk+r$ with $0\le r<pk$. For $a=0$ the largest $k$ already sum to $pk\ge n$. For $a\ge1$ the sum of the largest $k$ in the filled multiset is $a pk+p\min(r,k)\ge a pk+r$.
\end{proof}
Thus if every individual stock in each $\mathcal B_h$ is at most $pk$, then $a_g+L_g+n_{qg}\le W_g+n_{qg}\le q-1$ in every row. By \eqref{aux:Anc:count} this contradicts the lower bound on $U$. Notice that the bound is on one physical type at a time, since $h,s$ together specify a residue modulo $N$.

\subsubsection{Checking the individual capacities at the exact endpoint}\label{aux:Anc:sub3}
Suppose $q<p^3+p$. If a stock of height $s$ in $\mathcal B_h$ exceeds $p(p-1)$, its row has $B_K\ge Ks$. By \eqref{aux:Anc:partial},
\[
             (p-5)s\le q-3-m,\qquad ps<q,\qquad 2s<m .
\]
Indeed $5s\le5q/(p-5)<m$ for large $p$, and the same holds for $2s$. Write $M_0=\floor{q/s}$ and $u=q-sM_0$, with $0<u<s$. For any $1\le l\le p$ with $r=M_0+l$ nonzero modulo $p$, put $z=sl-u$ and choose $g=-rh/q\bmod p$. In the multiplier $r/A_g$ the actual heights of $A_g$ and the tested type are $r,z$: they agree at both primes, since $sr=q+z$ and $z\equiv-q\pmod p$. Both are positive and less than $q$ for sufficiently large $p$ ($s\ge p$ and $ps<q$). We have
\begin{equation}\label{aux:Anc:forward}
              (u+s(p-l))r+(M_0-p+l)z=pq .
\end{equation}
First use $l=p$ or $p-1$ with $p\nmid r$. The first coefficient is $<2s<m$, and the second is positive and at most $M_0$. Thus the tested stock is at most $M_0-1$. If $s\ge2p$ this is at most $p(p-1)$ by $q<p^3+p$. The same conclusion holds for $s=p$ if $M_0\le p(p-1)+1$.
\par
In the remaining case $s=p$ and $p(p-1)+2\le M_0\le p^2$. Now $m\ge10q/p+10>p^2$. Take $e=1$ if $p\mid M_0+1$, and $e=0$ otherwise. Use $l=1+e$ in \eqref{aux:Anc:forward}. The first coefficient is below $p^2$, so the tested stock is at most $M_0-p+e\le p^2-p$ (if $M_0=p^2$ then $e=0$). This rules out every stock exceeding $p(p-1)$. Lemma~\ref{aux:Anc:compress} and \eqref{aux:Anc:count} now prove necessity.
\par

\subsection{Exterior positions and the density of a union of classes}\label{aux:G}
\begin{theorem}\label{aux:G:main}
There exist absolute $c>0$ and $p_0$ such that for primes $p_0<p<q<p^3+p$, every free sequence of length $N=pq$ has more than $cN$ unit positions outside every nonzero class modulo $q$.
\end{theorem}
\begin{theorem}\label{aux:G:poly}
The conclusion of Theorem~\ref{aux:G:main} holds, with a possibly smaller absolute $c>0$, for the complement of any union of at most
\[
 D=\left\lfloor\min\{p^{1/14},(q/p)^{1/20}\}\right\rfloor
\]
classes. It also holds uniformly for any $\fl{p^{1/500}}$ classes, using the unrestricted range $q\le p^{1.04}$ from Section~\ref{aux:Aff}.
\end{theorem}

\subsubsection{Uniform bounds on exterior types}\label{aux:G:sub1}
If the conclusion fails we can take a sequence of exceptions with $p\to\infty$ and $o(N)$ units outside the specified class. Restriction to $q>p^{1.001}$ is valid by Theorem~\ref{aux:PW:main}. Throughout $q<p^3+p$. Theorem~\ref{th:main} on both proper subgroups gives at most $p+q-2$ nonunits and hence a unit count $U>(p-1)(q-1)$ (see Section~\ref{aux:T}). Normalize the specified class to $1$. It contains $(1-o(1))N$ unit positions. Its lift of residue $g\in\F_p^\times$ is written $A_g$, with stock $a_g$. All $a_g<q$: by Section~\ref{aux:T} a single unit stock is $o(N)$, so the class has at least two stocks $\ge p-1$ (as $p^2=o(N)$), and the same section gives the strict cap. In particular $\sum_g(q-a_g)=o(N)$. There exist $\epsilon_p\to0$ and a set of all but $o(p)$ residues $g$ with $a_g\ge(1-\epsilon_p)q$, by Markov's inequality. Call these rich. Let $K_0=1+$ the number of nonrich residues, so $K_0=o(p)$ and, in every chart, at most $K_0$ offsets in the distinguished class lack a rich type, including the nonunit lift. Every $J\in[0,p-1]$ with $J+1>2K_0$ is a sum of two rich offsets, by counting the choices $i,J-i$. If $J-1>2K_0$ they may both be positive. A repeated rich offset supplies two copies.
\par
Represent an exterior unit type $Y$ by $(s,h)$ where $s\in[2,q-1]$ is its residue modulo $q$ and $h\in\F_p^\times$ its residue modulo $p$. Write $m_Y$ for its stock. In row $g$, meaning multiplier $1/A_g$, it has height $s+jq$, where $j=(h/g-s)/q\bmod p$ in $[0,p-1]$. These offsets are distinct as $g$ varies. If $s=q-1$, choose a row with $j\le1$. Two copies of $Y$ and two rich lifts at offsets summing to $p-2-2j$ give $N$. Also the opposite lift must be absent. Each opposite type therefore costs at most one, chargeable to its missing lift, one per missing row.
\par
For every other occurring height, $s=o(q)$ uniformly. Choose a rich row with $j\le p/4$. If $a_g\ge q-s$, one exterior term, $q-s-2$ low ones, and two rich lifts of offset sum $p-1-j$ give $N$. Even if one is low, at most $q-s$ low copies are required. Hence $s<q-a_g\le\epsilon_p q$.
\begin{lemma}\label{aux:G:cap}
Uniformly over all exterior types with $2\le s\le q-2$ one has $m_Ys\le q$ eventually. For those with $m_Y\ge p/4$ one has $sp=o(q)$.
\end{lemma}
\begin{proof}
Choose $1\le v\le p/2$ such that $g=vh/(q+sv)\bmod p$ exists and is rich. Apart from a possible pole these $g$ are distinct since $qh\ne0$ in $\F_p$. In multiplier $v/A_g$ the two actual heights are $v,sv+q$: they agree at both primes and lie in $(0,N)$. Put $y=\min(m_Y,\fl{p/4},\fl{q/(2s)})$. If $a_g\ge q-sy$, take $q-sy-2$ lifts of height $v$, $y$ copies of $Y$ and two rich lifts with offsets summing to $p-v-y$. A lift has height $v+iq$ in this chart. The projected part sums to $vq$ and the offsets to $(p-v)q$. Thus $sy<q-a_g=o(q)$. Since $s=o(q)$, the alternative $y=\fl{q/(2s)}$ is impossible. If $m_Y<\fl{p/4}$ this proves the desired cap. Otherwise $sp=o(q)$.
\par
In the latter case put $M=\fl{q/s}$ and $u=q-sM$. For $1\le l\le p$ put $r=M+l$, $z=sl-u=sr-q$. The map $r\mapsto rh/(sr-q)\bmod p$ is injective off its pole, since $qh\ne0$. Avoid also $r=0\bmod p$ and choose an $l$ giving a rich $g$ by this formula. In multiplier $r/A_g$ the actual heights are $r,z$, both positive and less than $q$ since $s\ge2$, $q/p\to\infty$, and $sp=o(q)$. Now
\begin{equation}\label{aux:G:f}
               (u+s(p-l))r+(M-p+l)z=pq .
\end{equation}
The first coefficient is below $sp=o(q)$, the second positive and at most $M$. Freeness forces $m_Y<M$, proving the result. Both rational changes of variable also apply when $p\mid s$.
\end{proof}

\subsubsection{Exterior low terms in every row}\label{aux:G:sub2}
Let $L_g$ be the number of exterior positions low in row $g$, namely at height $s<q$ with $s\ne q-1$. Necessarily $p\nmid s$. Each physical type of this kind is low in exactly one row, and each weight $s$ comes from at most one type in that row.
\begin{lemma}\label{aux:G:tight}
For every fixed $\eta>0$ there is an integer $R(\eta)$, independent of $p,q,g$, such that, eventually, fewer than $\eta q$ positions counted by $L_g$ have weight $s>R(\eta)$.
\end{lemma}
\begin{proof}
In the bin $H=2^j\le s<2H$, let $X$ be the multiset of low weights, and $n=|X|$. We show that for all $j$ above a constant depending only on a fixed $0<\beta<1$, one has $n<\beta q/(j+1)^2$. Summing proves the assertion by choosing $\beta$ small. Suppose the inequality fails. We have $j=O(\log q)$, $n\le N$, and the maximum multiplicity $\mu\le q/H$ by Lemma~\ref{aux:G:cap}.
\par
Use \cite[Theorems 4.1--4.2]{BW}. The required density is $n^2\ge C_\delta\mu\max X$, with $C_\delta=O(\log^3(2N))$; this holds since $\mu\max X\le2q$ and $n\gg_\beta q/\log^2q$. Their reduction gives an integer $d\ge1$, $d\le4\mu\sum X/n^2\le 8q/n$. For $X'$ formed by taking all multiples of $d$ and dividing them by $d$, one has $|X'|\ge3n/4$ and both hypotheses of their interval theorem (density and the exclusion of almost divisors). In particular $\Sigma'=\sum X'\ge 3nH/(4d)$ and every integer from $\lambda'$ to $\Sigma'-\lambda'$ is a subset sum, where
\[
 \lambda'\ll\log(2N)\,\frac{\mu(2H/d)^2}{n}
           \ll_\beta H\log^3(2q)/d^2 .
\]
This follows by bounding the total of $X'$ by $|X'|\max X'$ in the formula for $\lambda'$. In using the two theorems one may use upper constants from the original multiset, as in their proof of Theorem 4.3. In particular $d=O_\beta((j+1)^2)=o(p)$.
\par
Choose $h_0$ with $h_0q\equiv2\pmod d$. For $H\le q/\log^6(2q)$ choose $1\le h_0\le d$. Then $(h_0q-2)/d$ lies between $(q-2)/d$ and $q$, and $\lambda'=o(q/d)$. Moreover $\Sigma'\gg\beta^2 q H/(j+1)^4>2q$ once $j$ is sufficiently large in terms of $\beta$. For $H>q/\log^6(2q)$ instead choose $p/4\le h_0\le p/2$ in the same congruence class. The target is then of order $pq/d$, whereas $\lambda'=o(pq/d)$ and $\Sigma'/(pq/d)\gg_\beta H/(p\log^2(2q))\to\infty$ since $q>p^{1.001}$. In both cases $d<q$ so the congruence is soluble. In the original row the selected low terms have weight $h_0q-2$. Two rich lifts with offsets summing to $p-h_0$ complete $N$, a contradiction.
\end{proof}
\begin{lemma}\label{aux:G:ext}
Uniformly in $g$, $L_g<5q/6$ eventually, even if $a_g=0$.
\end{lemma}
\begin{proof}
Apply Lemma~\ref{aux:G:tight} with $\eta=1/100$ and fix the resulting $R$. Discard weights above $R$, and also weights of stock less than $C=10(R+1)^3+10$ in the row. The latter cost at most $RC=o(q)$. If $L_g\ge5q/6$, the retained count exceeds $4q/5$. Divide its distinct weights by their gcd $d$. At most one divided weight equals one, with stock at most $q/2$ by Lemma~\ref{aux:G:cap}. Thus the divided total $W$ exceeds $2(4q/5)-q/2=11q/10$.
\par
These counts represent every integer in $[R^2,W-R^3]$. For a reference weight $a$, the other divided weights generate all residues modulo $a$. A shortest path to any residue uses at most $a-1$ additions. Reserve $a-1$ copies of each other weight; the resulting representative for each residue is at most $R^2$. The copies of $a$ then give a contiguous interval from $R^2$ through their total, of width at least $R$. Append all unreserved terms to extend this interval, losing at most $R^3$ of reserved weight. Now take $1\le h_0\le d$ with $h_0q\equiv2\pmod d$. The divided target $(h_0q-2)/d$ lies in that interval. Two rich lifts finish as above.
\end{proof}

\subsubsection{The positions invisible in the low rows}\label{aux:G:sub3}
For $h\in\F_p^\times$ collect in $\mathcal B_h$ the projected heights of all exterior positions of residue $h\bmod p$ with $p\mid s$, excluding $q-1$. Write $n_h=|\mathcal B_h|$. In row $g=h/q\bmod p$ all these heights become $s+q$. We first prove
\begin{equation}\label{aux:G:small}
                            \max_h n_h=o(q).
\end{equation}
For each $h$ choose $v=o(p)$, $v\ge1$, for which $g=vh/q$ is rich: the least available $v$ is at most $K_0+1$. In chart $v/A_g$ all these types have actual heights $sv+q$ (as $s=o(q)$ and $p\mid s$). Order the weights nonincreasingly. The sum of their first $\min(n_h,k)$ entries is $o(q)$ uniformly, where $k=\fl{p/2}$. Indeed, if a prefix first reaches $q-a_g$, its sum $B$ is at most $q-a_g+\max s=o(q)$. For prefix length $t\le k$ use its $t$ exterior terms, $q-B-2$ lifts at height $v$, and two rich lifts at offsets summing to $p-v-t$. The total is $vq+(p-v)q=N$ and the low stock suffices, a contradiction.
\par
We use the elementary inequality of Lemma~\ref{aux:Anc:compress}: if the multiplicity at each positive multiple of $p$ in a multiset is at most $pk$, the largest $\min(k,n)$ entries have sum at least its size $n$. For $n\ge k$ fill the smallest levels to capacity to minimize that sum. With $n=apk+r$, $0\le r<pk$, the sum is at least $a pk+p\min(r,k)\ge n$ when $a\ge1$, and at least $pk$ when $a=0$. The case $n<k$ is immediate. In $\mathcal B_h$ each multiplicity is $\le q/s\le p^2+1$ by Lemma~\ref{aux:G:cap}. Split each level among four multisets of capacity $pk$ per level, possible for large $p$. Apply the inequality in each: the combined bound is at most four times the top-$k$ sum just estimated. This proves \eqref{aux:G:small}.
\par
For the exact endpoint put $k_1=p-1$. In groups $\mathcal B_h$ every level $s\ge2p$ has stock $\le q/(2p)<p k_1$. At $s=p$ the stock is at most $\fl{q/p}\le p^2$, so deleting at most $p$ positions per group caps it at $pk_1$. The total number $D_*$ deleted is at most $p^2$ and is zero if $q<p(p^2-p+1)$. These deletions are for counting only.
\par
Call a row good if $a_g\ge q/20$. In such a row its lowest lift and its low exterior terms represent every integer from zero to $W_g$, their combined weight: after the initial ones every appended weight is $o(q)$. In particular $W_g\ge a_g+L_g$. In its group $\mathcal B_{qg}$ after deletion let $B_t$ denote the sum of the $t$ largest weights, and $n'$ the remaining count. Set $K=p-2K_0-5$. For $0\le t\le\min(K,n')$ we have $W_g+B_t\le q-3$. Indeed whenever $B_t\le q-2$, reserve two positive rich offsets in the distinguished class of sum $p-1-t$. The $t$ positions at heights $q+s$ leave target $q-2-B_t$ for the low interval after this reserve, proving the inequality. It holds initially, and each next weight is $o(q)<W_g$ so the induction stays below $q-2$.
\par
If $n'\ge k_1$, the next $k_1-K=o(p)$ weights after $K$ are at most $B_K/K$ each. Hence $B_{k_1}\le q-3-W_g+o(q)<q$. Exactly $p-1$ such positions leave $q-B_{k_1}$ for the low interval, so $W_g+B_{k_1}\le q-1$. By the preceding multiset inequality $B_{k_1}\ge n'$. If $n'<k_1$, the first $\min(K,n')$ entries already weigh at least $n'$ since each is at least $p$. Thus in either case $a_g+L_g+n'\le q-1$. Opposite terms are charged only to rows with missing lift.
\par
Assign to each row its $a_g$ lifts, its $L_g$ visible exterior positions, its group $\mathcal B_{qg}$ and its opposite charge. Every unit position is counted once. Good rows after the counting deletions contribute at most $q-1$ each. Every other row, even before deletion, contributes at most
\[
                      q/20+5q/6+o(q)+1<q-1-q/12
\]
for large $p$, by Lemma~\ref{aux:G:ext} and \eqref{aux:G:small}. If at least one such row exists, its saving pays for all $D_*$: when $D_*>0$ we have $q\ge p(p^2-p+1)$ and $p^2=o(q)$. Thus $U\le(p-1)(q-1)$, a contradiction.
\par
If all rows are good, the minimum stock is at least $q/20$ and the second largest is $(1-o(1))q$, so their sum is at least $q$ and the minimum exceeds $10q/p+10$. Theorem~\ref{aux:Anc:main} rules out this case directly. This completes the contradiction.
\subsubsection{A union carrying almost all positions}\label{aux:G:sub4}
We prove Theorem~\ref{aux:G:poly} by contradiction. A failure would give $p\to\infty$, $p^{1.001}<q<p^3+p$, with all but $o(N)$ unit positions in some union of at most $D$ classes. We track the $o(N)$ loss through the alignment of the retained classes. Write $Q=q/p$, $\tau=D^{-6}$, $H=\lceil\tau q/2\rceil$, $B=2D^6$, $R=5DB^2$ and $C=10(D+1)R^2+10$. We have $D\to\infty$, $p\ge D^{14}$ and $Q\ge D^{20}$.
\par
Keep only classes of mass at least $\tau N$. Each has two stocks at least $p-1$, since a single stock is $O(q+N^{2/3})$ by Section~\ref{aux:T} and $q+N^{2/3}+p^2=o(\tau N)$. Therefore all its stocks are $<q$, and it has at least $\tau p/2$ distinct unit types of stock $\ge H$. The pair estimate of Section~\ref{aux:T} applies: $H\ge\sqrt N$ and $1+2(N/H)^2/q=o(\tau p)$. All pairwise ratios of retained quotient classes are represented by positive reduced fractions of height at most $B$. Relative to a fixed retained class choose fractions $f_i$, including $1$. Every $f_i/f_k$ agrees as an ordinary rational with its short fraction, as the two cross-products are $\le B^3<q$. All these coordinates are prime to $p$.
\par
In row $t\in\F_p^\times$ assign to class $i$ its unit type with residue $tf_i\bmod p$. Remove stocks $<C$. Every kept position occurs in exactly one row, and the mass left uncounted is $o(N)$: the costs beyond the original exceptions are $O(p+q)+D\tau N+DpC$, with $DC/q=O(D^{28}/q)=o(1)$. Let $L$ be a row count. When $L\ge q/2$, choose a pivot class $k$ of stock at least $q/(2D)$. Successively include the active classes, starting with the pivot, until the lcm $m$ of the denominators of $f_i/f_k$ first exceeds $4D$, or until all are included. Always $m\le4DB$ and the integers $w_i=m f_i/f_k$ are distinct, at most $R$, and have gcd one. In fact any common divisor divides the pivot $m$, and a denominator realizing its maximal valuation at a prime of $m$ gives a weight prime to that prime. Choose a unit multiplier with residues $m/a_k\bmod q$ and $m/(tf_k)\bmod p$, where $a_k$ is the quotient class of the pivot. The actual heights on the row are precisely these $w_i$.
\par
The total weight $W$ of this subfamily is $<q+C$. Indeed the same bounded-weight argument as in Lemma~\ref{aux:G:ext} represents $[R^2,W-DR^2]$ because the stocks are at least $C$. Any included class has an alternative original stock $\ge p-1$ at a height $w_i+jq$, $j\ne0$. Take $1\le u<p$ with $uj\equiv1\bmod p$ and $l=p-u$. If $W\ge q+C$, the interval represents $q-lw_i$, since $pR=o(q)$ and $R^2=o(q)$. After multiplication by $u$, the selected terms together with $l$ copies of the alternative type give $u(q-lw_i)+l(uw_i+q)=N$, with each positive representative as displayed. Thus a stop at $m>4D$ is impossible: the pivot alone would contribute more than $2q$. We have bounded, distinct, gcd-one weights and $W<q+C$ for the full row whenever $L\ge q/2$.
\par
In fact $L<q$ everywhere, since $L\ge q$ would require at least two distinct weights and a weight $\ge2$ with stock at least $C$. Thus the sum of the nonnegative deficits $q-L$ over all rows is $o(N)$. All but $o(p)$ rows have $L=(1-o(1))q$, with a uniform error there (Markov). If $M_t$ is the largest stock in such a row then $2L-M_t\le W<q+C$, as at most one weight equals one. Hence $M_t=(1-o(1))q$ on every one of these rows.
\par
At threshold $\lceil q/2\rceil$, at most one class can have more than $1+8p^2/q$ distinct unit lifts at threshold. Two would contradict the pair estimate in Section~\ref{aux:T}, which would give a ratio of positive integers both strictly below two. All classes other than this possible exceptional one account together for at most $D(1+8p^2/q)=o(p)$ rows with a stock at threshold. Here $D/p\to0$ and $D/Q\to0$. Therefore one fixed class provides stocks $(1-o(1))q$ in $(1-o(1))p$ distinct rows. Its mass is $(1-o(1))N$, contradicting Theorem~\ref{aux:G:main}. This proves the density gap. When $Q>p^{1/25}$ one has $D\ge\fl{p^{1/500}}$; the remaining range is covered by Section~\ref{aux:Aff}.

\subsection{The mass in a single projected class}\label{aux:D}
Write $M_A$ for the number of unit positions above $A\in\mathbb F_q^\times$.
\begin{theorem}\label{aux:D:main}
Uniformly for sufficiently large primes $p<q<p^3+p$, every free sequence of length $N=pq$ satisfies
\[
 \max_A M_A\ll N (\log(2p))^2 D^{-1/3},\qquad
 D=\left\lfloor\min\{p^{1/14},(q/p)^{1/20}\}\right\rfloor .
\]
Throughout this range one may use $O(N(\log p)^2p^{-1/1500})$. The same bounds hold for the count of all positions in any residue class, including zero.
\end{theorem}

\subsubsection{From one populous class to fractions with small denominators}\label{aux:D:sub1}
Set $Q=q/p$, $L=\log(2p)$ and $B=D^{1/3}/L^2$. We may suppose $Q>p^{1/25}$. Then $D\gg p^{1/500}$, $B\to\infty$, $p\ge D^{14}$, $Q\ge D^{20}$, and $\log(2N)\asymp\log(2q)\asymp L$. All estimates below are uniform. Suppose some class $A$ has $M_A\ge N/B$.

We use three bounds. First, at most $p+q-2$ positions are nonunits, by applying the prime theorem to each proper subgroup as in Section~\ref{aux:T}. Second, a single unit has stock $O(q+N^{2/3})$, and in any class with at least two unit stocks $\ge p-1$ every unit stock is $<q$ (see Section~\ref{aux:T}). Third, for an absolute $c>0$, outside any $D$ classes there are at least $cN$ unit positions by Theorem~\ref{aux:G:poly}. We will contradict the third bound.

As $q+N^{2/3}+p^2=o(N/B)$, the class $A$ has two stocks $\ge p-1$, so its stocks are $<q$. Set $X=\lfloor q/(3B)\rfloor$. The stock below $X$ in this class totals at most $pX\le N/(3B)$. Hence the set $E\subset\F_p^\times$ of residues of its lifts of stock $\ge X$ satisfies $|E|\gg p/B$. We keep these stocks available as a reserve and use only other classes in the subset sums below.

Set $J=\lceil p B^3\rceil$. Removing from consideration unit types with stock $<J$ loses $o(N)$ positions by \hyperref[aux:capmain]{Part E, Lemma B.1}, since $J^2/N\ll B^6/Q\ll D^{-18}$. For a remaining type $y$ outside $A$ put $Y=\min(m_y,\lfloor q/4\rfloor)\ge J$. Then $XY>N$ and $2X,2Y<q$. Apply the alternatives in \hyperref[aux:pairmain]{Part E, Lemma D.1} for this $y$ to each of the $|E|$ rich lifts of $A$. Their slopes are distinct modulo $N$ but equal modulo $q$. At most $1+2N^2/(XYq)$ such slopes can be exact positive fractions from the lemma. Indeed their primitive vectors have distinct real slopes, and consecutive rays bound triangles of area at least $q/2$, with disjoint interiors in the rectangle with sides $N/X,N/Y$. Since
\[
 1+2N^2/(XYq)\ll 1+p^2B/Y\ll 1+p/B^2=o(|E|),
\]
we may choose for each such $y$ a positive fraction satisfying
\begin{equation}\label{aux:D:assign}
 y/A=s/a\pmod q,\qquad a\le4B,\qquad s<q/Y .
\end{equation}
All types with $m_y\ge\lfloor q/4\rfloor$ therefore belong to $O(B)$ classes, since then $s\le5$. Set these aside in our eventual union, with $A$. Each other remaining type has $m_y s<q$, $s<q/J$. Fix one assignment \eqref{aux:D:assign} per physical type.

\subsubsection{Many rows can use the rich lifts}\label{aux:D:sub2}
For a fixed denominator $a$ a row $t\in\F_p^\times$ is the chart with multiplier $a/A$ modulo $q$ and $t$ modulo $p$. A type assigned $(a,s)$ has least positive height $s$ in exactly one row if $p\nmid s$, and in none if $p\mid s$. In a fixed row at most one such physical type has height $s$. For $p\mid s$ all assigned types for this $a$ together cost at most
\[
 (p-1)\sum_{1\le i\le q/(pJ)} q/(pi)\ll q L
\]
positions, interpreted as zero for an empty sum. Hence the invisible positions over all denominators total $O(BqL)=o(N)$. The count of all visible positions in any single row for a fixed $a$ is at most $\sum_{s\le q/J}q/s\ll qL$.

Let $e_*=\lceil16B\log^2(2q)\rceil$. We call a row good for $a$ if for every integer $1\le e\le e_*$, putting $k=(a,e)$, there is an integer $\ell$ with
\begin{equation}\label{aux:D:good}
 1\le\ell\le p/(2k),\quad (\ell,k)=1,\quad
 \ell a\equiv kq\pmod e,\quad a-qk/\ell\in tE\pmod p .
\end{equation}
The last condition places a rich lift at height $a+jq$ in this row, with $j\equiv-k/\ell\pmod p$.

\begin{lemma}\label{aux:D:rows}
For each $a\le4B$ at most $O(Ba^2e_*^3 L^2)$ rows are not good.
\end{lemma}
\begin{proof}
Fix $e$ and $k=(a,e)$. Choose $\ell(a/k)\equiv q\pmod{e/k}$, and also $\ell\equiv1$ modulo every prime divisor of $k$ that does not divide $e/k$. By CRT these prescribe one progression of modulus at most $e$; every member is coprime to $k$ since $q>e$. In $[1,p/(2k)]$ it contains $\gg p/(ke)$ members, since $a e_*=o(p)$. Map them to $a-qk/\ell\pmod p$ and omit zero. The resulting set $C$ has cardinality $\gg p/(ae)$ by injectivity.

For any nonprincipal multiplicative character $\chi$ modulo $p$,
\begin{equation}\label{aux:D:weil}
 \left|\sum_{c\in C}\chi(c)\right|\ll\sqrt p\log(2p).
\end{equation}
Indeed, parametrize the progression by consecutive integers and complete its interval modulo $p$. Its length is $<p$ and the sum of the absolute Fourier coefficients of its indicator is $O(p\log(2p))$ in the unnormalized transform. Each complete sum with a nonzero additive frequency is $O(\sqrt p)$ by the mixed Weil bound \cite[(1.3)]{CPThree}: the fractional linear function has a distinct simple zero and pole and hence is not a power of order $\operatorname{ord}(\chi)$. Its additive phase is linear. The zero-frequency complete sum is $O(1)$ since a nonconstant fractional linear map permutes the projective line. Extend $\chi$ by zero at $0$ and omit its pole.

Averaging $|tE\cap C|$ over $t$ gives $|E||C|/(p-1)\gg |E|/(ae)$. By character orthogonality and Parseval, the sum over $t$ of the squared deviations from this mean is bounded by
\[
 \max_{\chi\ne1}\left|\sum_{c\in C}\chi(c)\right|^2
 \frac{1}{p-1}\sum_\chi\left|\sum_{x\in E}\chi(x)\right|^2
 \ll pL^2|E|.
\]
Thus $O(Ba^2e^2L^2)$ rows miss $C$ for this $e$, using $|E|\gg p/B$. Summing over $e\le e_*$ proves the result.
\end{proof}
Across all denominators the bad rows contain $O(B^7q L^9)=o(N)$ assigned positions, by their individual cap $O(qL)$ and $p\ge D^{14}$.

\subsubsection{Subset sums in a good row}\label{aux:D:sub3}
Put $R=B^2\log^3(2q)$. Retain in the eventual union all classes admitting an assignment with $s\le 2R$. Together with $A$ and the exceptional large-stock classes these number $O(B+B R)=O(D/L^3)=o(D)$. We prove that all remaining types together have $o(N)$ positions.

Fix $a$ and a good row. Group its assigned visible positions outside the union by $H\le s<2H$ for $H$ a power of two; every nonempty bin has $H>R$ and $H\le q/J$. Discard bins of count $n<q/(B\log^2(2q))$. Over $O(Bp)$ rows and denominators and $O(L)$ bins per row, their total count is $O(N/L)$. Suppose another bin exists. Its maximum multiplicity $\mu\le q/H$, its maximum weight is $<2H$, and $n\ge q/(B\log^2(2q))$. Thus $n^2\gg q\log^3(2N)$ with a ratio tending to infinity, since $q=pQ\ge D^{34}$. Apply \cite[Theorems 4.1--4.2]{BW} to this multiset of integers. In detail, the density needed for Theorem 4.1 can be taken as a sufficiently large constant times $\log^3(2N)$, with the almost-divisor parameter of order $\log(2N)$; choose the constants so the reduced set also meets Theorem 4.2. The divisor $e$ supplied by the reduction satisfies
\[
 e\le 4\mu\,\frac{\sum s}{n^2}\le 8q/n\le e_*.
\]
The reduced multiset of multiples of $e$, divided by $e$, has at least $3n/4$ positions and total weight $W'\ge3nH/(4e)$. It represents every integer between $\lambda'$ and $W'-\lambda'$, where
\[
 \lambda'\ll \frac{(q/H)(2H/e)(2nH/e)\log(2N)}{n^2}
 \ll \frac{B H\log^3(2q)}{e^2}
 =o(q/e).
\]
The last estimate uses $H\le q/J$ and $J\ge pB^3$. Also $W'/(aq/e)\to\infty$, since $H>R$, $n\ge q/(B\log^2(2q))$ and $a\le4B$.

Take $k,\ell,j$ from \eqref{aux:D:good} for this $e$. Then
\[
 Z=(kq-\ell a)/e\in\mathbb Z,\qquad q/(2e)\le Z\le aq/e,
\]
because $k\ge1$ and $\ell a=O(pB)=o(q)$. The bin therefore represents $kq-\ell a$ as an ordinary sum of its displayed low heights. To lift it to $N$, take $1\le u\le\ell$ with $uk\equiv p\pmod\ell$ (use $u=1$ when $\ell=1$). Put $z=(p-uk)/\ell$. Then $0<z<p$, $z\equiv uj\pmod p$, and $u$ is a unit modulo $N$. In the chart obtained by multiplying the row by $u$, each selected low term has its actual height $us<N$. The rich lift has actual height $ua+zq<N$, since $ua<q$. There are at least $X>p\ge\ell$ copies and their type is disjoint from the bin. The resulting sum is exactly
\[
             u(kq-\ell a)+\ell(ua+zq)=pq.
\]
This contradicts freeness and excludes every remaining bin. Hence all but $o(N)$ unit positions lie in our union of $o(D)$ classes, contradicting Theorem~\ref{aux:G:poly}. This proves Theorem~\ref{aux:D:main}.

\subsection{Deleting whole types from populous classes}\label{aux:Del}
Put $N=pq$.
\subsubsection{A bound for all populous classes}\label{aux:Del:sub1}
Write $m_x$ for the stock of a unit $x$ and $h=\max_x m_x$. For each $a\in\F_q^\times$ let $U_a$ be the number of unit positions above $a$. The following estimate makes no assumption on $|S|$.

\begin{lemma}\label{aux:Del:tail}
Fix $\sigma>1$, let $p<q\le p^\sigma$ be primes, and let $S$ be free with $1\le h<q/2$. After deleting $O_\sigma(p\sqrt{qh})$ unit positions, each class contains at most
\[
             O\big(p\max\{\sqrt{pq},q^{2/3}\}+h\big)
\]
unit positions. In particular the sum of the original unit counts on any $K$ classes is
\[
 O_\sigma\!\left(p\sqrt{qh}+K\big(p\max\{\sqrt{pq},q^{2/3}\}+h\big)\right).
\]
\end{lemma}
\begin{proof}
Set $Y_0=\lceil64\max(\sqrt{pq},q^{2/3})\rceil$. Types with stock $<Y_0$ cost at most $pY_0$ per class. Divide the other types into bands of stock $Y\le m_x<2Y$, where $Y=2^jY_0\le h$. At a given $Y$ call a class active if it has more than $1+2N^2/(qY^2)$ different unit types in that band. The mass of an inactive class at this scale is at most $2Y+4N^2/(qY)$. Sum over the bands where a given class is inactive. Since $\sum Y\le 2h$, $\sum 1/Y\le2/Y_0$, and $N^2/(qY_0)\le pY_0$, its total from inactive bands and the small stocks is $O(h+pY_0)$. If there are no bands this already suffices. We shall delete the contributions of all the active classes within their respective bands. It remains to bound their combined mass.

Fix a band with at least one active class, and retain only the types in that band above its active classes. In particular every retained type has an alternative retained lift of its class. For clarity, we recall the pair argument giving a small positive quotient for \emph{every} pair of active classes in this band. For two distinct unit types $x,y$ of stock at least $Y$, the alternatives in \hyperref[aux:pairmain]{Part E, Lemma D.1} gives reduced positive coordinates $(d,v)$ satisfying either $dy=vx\pmod N$ with $d,v<N/Y$, or $dy=vx\pmod q$ with $d,v<q/Y$. The coordinates in the first case are units modulo $N$. Its hypotheses $Y^2>N$ and $2Y<q$ hold. Fix $y$ in one class and vary $x$ over the retained lifts in a different class. All exact slopes $v/d$ reduce to the same ratio modulo $q$. Distinct lifts of $x$ realizing the exact alternative require distinct rational slopes, since $v$ is a unit. Consecutive primitive vectors in angle therefore have determinant at least $q$ in absolute value. Their triangles with the origin have disjoint interiors in the square of side $N/Y$, giving at most $1+2(N/Y)^2/q$ such slopes. Some $x$ supplies the second alternative.

Put $R=q/Y$. Normalize by a reference class $a_0$ and choose a positive reduced fraction $f_i$ for each $a_i/a_0$, with coordinates $<R$ (take $1$ for $a_0$). Each quotient $f_i/f_j$ over the rationals has its two reduced coordinates $<R$. Indeed the pair result supplies such a fraction modulo $q$ and the two sides after clearing denominators are positive integers $<R^3<q$. Partition the classes by $v_p(f_i)$. There are $O_\sigma(1)$ parts since both coordinates are $<q\le p^\sigma$. In each part divide all fractions by one reference fraction of that part. Their residues modulo $p$ are now defined and nonzero. This step permits $R>p$.

In a part, assign a retained type above $f_i$ with residue $g\bmod p$ to the row $t=g/f_i\bmod p$, using the renormalized fractions. Each type is counted once. Choose a pivot type $x$ in a nonempty row. For the types $y_i$ of that row write $f_i/f_x=v_i/d_i$ in lowest terms. The $v_i,d_i<R$ are prime to $pq$, and $d_i y_i=v_i x\pmod N$ by both CRT congruences. A second retained lift of the pivot class is available outside this row.

We give the denominator argument, as its independence of the number of classes is important. Order the nonpivot denominators in decreasing order. For a prefix let $D_i$ be its successive lcms, starting at $D_0=1$, let $D$ be its final lcm, and put $\gamma_i=D_i/D_{i-1}$. In the unit chart $D/x$ the pivot has height $D$ and the other selected types have heights $Dv_i/d_i$ whenever these integers are $<q$. Modulo $D$ the subgroup generated through the $i$th step has order $D_i$, by reducedness of the fractions. Working backwards in these successive cyclic quotients, any class mod $D$ can be represented using at most $\gamma_i-1$ copies of type $i$. The representative has weight at most
\[
                    DR\sum_i (\gamma_i-1)/d_i .
\]
Here $\gamma_i\le d_i<R<Y$, so the stocks suffice.

Suppose $D$ first exceeds $2R$. Just before this step the lcm was $A\le2R$. Denote the last denominator by $b$. Then $D\le Ab\le2R^2$. The earlier terms in the sum are at most $(A-1)/b$, since the denominators are $\ge b$ and $\sum(\gamma_i-1)\le\prod\gamma_i-1$. The last term is at most one. We obtain a representative of $q\bmod D$ of cost at most $AR(A-1+b)\le6R^3$. All low weights are $\le2R^3$. We have $R^3\le q/64^3$ and $pR^2\le q/64^2$.

In this chart the alternative pivot has height $D+jq$ with $1\le j<p$. Choose $1\le u<p$ with $uj=1\bmod p$ and put $\ell=p-u$. The target $T=q-\ell D$ is above $q/2$. The representative reaches the desired residue at cost below $T$, and the low pivot fills the difference because $D m_x\ge DY>2q$. Under multiplication by $u$ the selected low heights do not wrap and the alternative has height $uD+q$. Adding $\ell$ copies of it gives
\[
                         uT+\ell(uD+q)=pq .
\]
This contradicts freeness. The lcm of the entire row is therefore $D\le2R$.

In its final chart start with a nonpivot representative of $q\bmod D$ of cost at most $DR(D-1)\le4R^3<T$, using the same formula. The empty choice works for $D=1$. Reserve all pivot copies. As long as at least $D$ unused nonpivot terms remain, their partial sums modulo $D$ supply a nonempty packet of at most $D$ terms with sum divisible by $D$. Its weight is at most $D^2R\le Dm_x$ since $2R^2\le Y$. If the accumulated sum reaches $T-Dm_x$, the low pivot completes $T$ and the same alternative pivot gives a witness. This also applies if the initial representative was already large enough. Otherwise fewer than $D$ terms remain, of weight at most $D^2R$, so the entire row weight is less than $T+D^2R<2q$. If there are no nonpivot terms the argument gives the same bound directly.

Distinct types of this row have distinct positive integer heights. For $n$ positions, each height is repeated fewer than $2Y$ times, so the $i$th smallest height is at least $i/(2Y)$. The row weight is at least $n(n+1)/(4Y)$, giving $n\le\sqrt{8qY}$. There are fewer than $p$ rows per valuation part. The deleted mass at this scale is $O_\sigma(p\sqrt{qY})$. Summing the geometric series in $\sqrt Y$ gives $O_\sigma(p\sqrt{qh})$ for all active classes and all scales together.
\end{proof}

\subsection{Projected classes for balanced products of three primes}\label{aux:Bal}
Let $p,q$ be primes with $p/2<q<2p$. We allow $q=p$. Put
\[
 m=pq,\qquad N=pm,\qquad L=\log(2p),\qquad D=\lfloor p^{1/3}/L^2\rfloor .
\]
A sequence modulo $N$ is \emph{free} if no unit multiplier makes the least positive representatives of a nonempty subsequence sum to $N$. Counts are numbers of positions, with repetitions. The estimates are uniform for sufficiently large $p$.
\begin{theorem}\label{aux:Bal:main}
For any free sequence of length $N$ the following assertions hold.
\begin{enumerate}
\item More than $cN$ unit positions lie outside every union of $D$ residue classes modulo $pq$, for an absolute $c>0$.

\item Every class modulo $pq$ contains $O(Np^{-1/9}L^3)$ positions.
\end{enumerate}
\end{theorem}
\subsubsection{One class and the terms divisible by $p$}\label{aux:Bal:sub1}
The equalities $I_1(p)=p$, $I_1(p^2)=p^2$ and $I_1(pq)=pq$ for balanced distinct primes give at most $m-1$ multiples of $p$ and, for distinct primes, at most $p^2-1$ multiples of $q$ in a free sequence. Indeed divide by the prime and lift a unit multiplier from the smaller modulus. The subgroup of multiples of $m$ contributes at most $p-1$. We also use the complete-interval bound for individual stocks. For either ordering of distinct primes the cutoff used there is $11\max(N/\min(p,q),N^{2/3})=O(m)$: the Farey order is then below both primes and the complete-interval proof applies with the same constants. 
\begin{lemma}\label{aux:Bal:gap}
No class modulo $m$ contains $(1-o(1))N$ positions along a family of free length-$N$ sequences with $p\to\infty$.
\end{lemma}
\begin{proof}
Suppose such a family exists. Normalize its dominant unit class to $1\bmod m$. Its lifts are $A_s=1+sm$, $s\in\F_p$, with stocks $a_s$. There are at least three stocks $\ge p$, by the $O(m)$ bound. At any such lift $A_s$ take another $A_i$ with stock $\ge p$. In the multiplier $v/A_s$, where $1\le v<p$ and $v(i-s)=1\bmod p$, the two heights are $v,v+m$. Using $m-p+v,p-v$ copies gives $N$. At most one $v$ is forbidden (the multiple $q$ if $q<p$), and two alternatives give distinct $v$. Thus all $a_s<m$. Some $\epsilon=o(1)$ has $a_s\ge(1-\epsilon)m$ except for $o(p)$ indices, by averaging the deficits. Call these lifts rich. In every unit multiplier the $p$ offsets of the distinguished class are permuted. Every $J<p$ with $J\ge p/5$ is a sum of two positive rich offsets, because $J-1$ ordered positive pairs are possible and only $o(p)$ are disallowed. Coincident indices have sufficient stock.

Write each term not divisible by $p$ outside the distinguished class as $y=r+im$, $2\le r<m$, $p\nmid r$. In row $1/A_s$ its height is $r+jm$ with $j=i-rs\bmod p$ in $[0,p-1]$. For $r=m-1$, its opposite lift must be absent, and there is at most one copy: make $y$ low, take two copies and two rich lifts with offsets summing to $p-2$. Charge each such singleton to its absent opposite lift, at most one per absent row. For $2\le r\le m-2$, choose a rich row with $j\le p/4$. If it had $a_s\ge m-r$, one copy of $y$, $m-r-2$ terms of the lowest lift and two rich lifts of total offset $p-1-j$ would sum to $N$. Hence $r=o(m)$ uniformly.

\emph{Exterior stocks.} For each such $y$ of stock $b_y$ we have $r b_y\le m$. Here are the details because the kernel of the projection has order dividing $m$. Choose $1\le v\le p/2$ for which $s=(i-1/v)/r\bmod p$ is rich; the map is injective and $v<q$. In multiplier $v/A_s$ the heights are $v,rv+m$. Put $h=\min(b_y,\lfloor p/4\rfloor,\lfloor m/(2r)\rfloor)$. If $a_s\ge m-rh$, use $h$ exterior terms, $m-rh-2$ terms of the lowest lift and two rich lifts of total offset $p-v-h$. Thus $rh=o(m)$ uniformly. The last floor cannot bind, so either $rb_y=o(m)$ or $rp=o(m)$. In the latter case put $M=\lfloor m/r\rfloor$, $e=m-rM$. For $1\le l\le p$ put $t=M+l$ and take $s=(i+1/t)/r\bmod p$. Excluding the multiple of $p$ and at most two multiples of $q$ leaves a rich $s$, by injectivity. Multiplier $t/A_s$ gives heights $t,z=rt-m=rl-e$, both positive and below $m$. Now
\[
  (e+r(p-l))t+(M-p+l)z=N .
\]
The first stock required is $o(m)$ and the second is positive and at most $M$. Freeness forces $b_y<M$.

\emph{Counting each row.} Let $L_s$ count low exterior terms of projected heights $2,\ldots,m-2$ in row $1/A_s$. Uniformly $L_s<5m/6$. We record the interval argument. In a bin $H=2^j\le r<2H$ with $n\ge\beta m/(j+1)^2$ terms the maximum stock is $\mu\le m/H$. Thus $n^2\gg\mu(2H)L^3$ with a power margin. By \cite[Theorems 4.1--4.2]{BW} some $d\le4\mu\sum r/n^2\le8m/n$ gives at least $3n/4$ multiples of $d$, whose divided subset sums cover $[\lambda,W-\lambda]$, where
\[
     W\ge 3nH/(4d),\qquad
     \lambda\ll L\mu(2H/d)^2/n\ll_\beta HL^3/d^2 .
\]
Here $d\ll_\beta(j+1)^2<\min(p,q)$. For $H\le m/L^6$ choose $1\le t\le d$ with $tm\equiv2\pmod d$. For all $j$ larger than a constant depending on $\beta$, $(tm-2)/d$ lies in this interval: $\lambda=o(m/d)$ and $W/m\gg_\beta H/(j+1)^4$. For $H>m/L^6$ choose $p/4\le t\le p/2$ in the same congruence class. Now $\lambda=o(pm/d)$ and $W/(pm/d)\gg_\beta H/(pL^2)\to\infty$. In both cases add two rich lifts of total offset $p-t$ to the low sum $tm-2$. This contradicts freeness. Taking small fixed $\beta$, all but $m/100$ low exterior positions therefore have heights bounded by some absolute $R$. Discard the bounded heights of stock less than $10(R+1)^3+10$, losing $O_R(1)$. If $L_s\ge5m/6$, more than $4m/5$ remain. Divide their weights by their gcd $d\le R$. At most $m/2$ copies now have weight one, by $rb_y\le m$ and $r\ge2$. Their divided total $W$ exceeds $11m/10$. The divided subset sums cover $[R^2,W-O(R^3)]$: for a weight $a$ reserve $a-1$ copies of every other weight; shortest paths modulo $a$ give representatives of weight at most $R^2$. Copies of $a$ fill a common interval of width at least $R$, and all other unreserved terms extend it. Again use $(tm-2)/d$, $1\le t\le d$, and two rich lifts. This proves the row bound.

Write $P_0$ for the number of $p$-multiples and put $\Delta=\sum_s(m-a_s)$. A row with $a_s\ge m/20$ has its low subset sums covering $[0,W_s]$, since every appended exterior weight is $o(m)$. Two rich positive offsets in the distinguished class summing to $p-1$ imply $W_s\le m-3$. Since $W_s\ge a_s+2L_s$, its contribution $m-a_s-L_s$ is at least $(m-a_s)/2$. A row with $a_s<m/20$ has $m-a_s-L_s-1\ge m/12$ for large $p$, even paying for an opposite singleton. Every $p$-nonmultiple is now counted exactly once, using the assigned row for the singletons. Summing at length $pm$ gives
\begin{equation}\label{aux:Bal:def}
                  \Delta/12\le P_0\le m-1 .
\end{equation}
In particular more than $3p/4$ indices have $a_s\ge m-64q$. In any fixed unit base chart $v$ ($1\le v<m$), the lifts $v/A_s$ send $A_s$ to $v$ and $A_{s+j/v}$ to $v+jm$. For any prescribed offset $j$, we can make both these stocks at least $m-64q$ since the two sets of allowable indices intersect. All $p$-multiples keep the same height as $s$ varies.

\emph{Bounding $P_0$.} Apart from the subgroup $m\Z/N\Z$, write the $p$-multiples as $p t+i m$ with $1\le t\le q-1$ and $0\le i<p$. In the base chart $v=1$ take one such term and $b=m-pt\ge p$ lifts, raising one lift by $(p-1-i)m$. Whenever $pt\ge64q$ the guaranteed stocks suffice and the total is $N$. Thus $t<128$ for every occurring type.

Each individual type has stock less than $q$. If $p\mid t+iq$, its order is $q$ (when possible), so $q$ copies suffice after a unit chart sending it to $N/q$. Otherwise $B=t+iq$ is a unit modulo $m$. Let $1\le v<m$ represent $B^{-1}\bmod m$; write $v=kq+h$ with $1\le h<q$. The term now has height $p$. Take $p$ lifts at base height $v$, raising one by $(p-k-1)m$, and add $q-h$ copies of the term. Their sum is $N$, proving the stock bound.

Fix $i\ne0$ and let $1\le z<p$ satisfy $zi=-1\bmod p$. In base chart $v=p-z$ the terms of that label have actual heights $vpt+m$ for large $p$, provided $q\nmid v$. If a selection of $j\le z$ such terms has $128\le T=\sum t\le255$, then $b=m-pT$ is positive and at most $m-64q$. Take $b$ lifts and raise one by $(z-j)m$. The weight is
\[
              v(m-pT)+vpT+jm+(z-j)m=N .
\]
Thus if $z\ge128$ and $q\nmid p-z$, fewer than $128$ terms can have that label: take the first partial sum reaching $128$ among $128$ terms. The $O(1)$ smaller labels and the at most one forbidden $v=q$ contribute $O(q)$ in total since each has fewer than $128$ possible $t$ and each stock is $<q$. The same individual bound applies to $i=0$, and the subgroup of multiples of $m$ adds at most $p-1$. Consequently $P_0=O(p)$.

By \eqref{aux:Bal:def}, $\Delta=O(p)$. All $p$ lifts of the distinguished class now have at least $m-O(p)>p$ copies. In each row $1/A_s$ one can reserve $p-1$ occurrences of height $m+1$. The remaining target is $m-p+1$. Therefore $a_s\le m-p$ for every $s$, implying $\Delta\ge p^2$. This contradiction proves the lemma.
\end{proof}
\subsubsection{Two stocks and two projections}\label{aux:Bal:sub2}
\begin{lemma}\label{aux:Bal:pair}
Let $x,y$ be distinct units with stocks at least $X,Y$, where $XY>N$ and $X,Y\le\lceil m/2\rceil$. Put $r=y/x\bmod N$. In a free sequence at least one of the following holds, with positive reduced coordinates which are units for their indicated modulus.
\begin{enumerate}
\item $r=v/d\bmod N$ with $d<N/X$, $v<N/Y$.
\item $r=a/b\bmod m$ with $b<m/X$, $a<m/Y$.
\item $p\ne q$ and $r=\pm c/e\bmod p^2$ with $ce<2p^2/q$.
\end{enumerate}
\end{lemma}
\begin{proof}
For distinct primes, whenever $ur=\pm w\bmod N$, $q\mid u,w$ and $0<uw<2N$, division by $q$ gives the third alternative. The product of the divided coordinates is $<2p^2/q<4p$, so they cannot both be divisible by $p$. Congruence modulo $p^2$ then makes both units there, allowing reduction.

The least circular gap among $0,r,\ldots,Yr$ gives $dr=\pm v\bmod N$ with $1\le d\le Y$, $0<v\le N/(Y+1)<X$, $dv<N$. Apply the preceding observation whenever possible. If $p\mid d,v$, divide by $p$ and reduce to obtain a signed relation modulo $m$ of denominator $b\le Y/p$, numerator $a\le X/p$, and $ab<m/p$. The divided coordinates are at most $\lceil pq/2\rceil/p<\min(p,q)$ for large admissible odd primes (use $q\le2p-1$). Otherwise the original exact relation reduces to coprime unit coordinates.

For a positive exact relation $dr=v$ in the stated initial rectangle with $dv<N$, if $v\ge N/Y$ take $1\le w\le v$ with $dw=N\bmod v$. Height $d$ is used $w\le X$ times, and height $v$ is used $(N-dw)/v$ times, a positive integer at most $Y$. Reverse the roles for the other bound in alternative 1. For a negative exact relation choose $1\le k\le d$ with $vk=N\bmod d$, $l=(N-vk)/d>0$. Then $kr=l\bmod N$. A unit $k$ gives $N$ with $v,d$ copies at heights $k,l$, respectively. A forbidden $q$ gives alternative 3. In the remaining failure $p\mid k,l$. If $l>v$, replace the pair by $(k+d,l-v)$, obtaining a unit chart or alternative 3 since $(k+d)(l-v)<2N$. Hence the final failure gives $k\le d,l\le v$ both divisible by $p$. Division yields a positive relation modulo $m$ of the same small sizes and product $<m/p$ (use $kl<N$).

For a primitive negative projected relation $a+br=tm$, exactness gives the negative test with $b<\min(p,q)$, hence a witness. Otherwise choose $1\le k<pb$ with $ak=m\bmod b$, $tk=1\bmod p$. Then $l=(m-ak)/b>0$, $kr=l\bmod N$, and $kl<N$. A forbidden $q$ gives alternative 3; otherwise $pa,pb$ copies, available by the initial rectangle, give $N$. For a positive projected relation write $br=a+tm$. If exact, use the positive test. If $p\nmid t$ and $b\ge m/X$, choose $1\le k<pb$ with $ak=m\bmod b$, $tk=-1\bmod p$. Then $kr=-w\bmod N$, $w=(m-ak)/b>0$, $k\le Y$, $w<m/b\le X$ and $kw<N$. Unless alternative 3 applies, $k$ is a unit, and $(k,w)=1$ since a common divisor divides $m$. Apply the exact negative test. Its only remaining failure gives, after division by $p$, $k_0<b$, $l_0<m/(pb)$ and $k_0r=l_0\bmod m$. Thus $ak_0=bl_0$ as ordinary integers (both are below $m$), contradicting $b\nmid k_0$. Reversing the positive relation rules out $a\ge m/Y$ as well.
\end{proof}

Fix $y$ and a unit residue class $A\bmod m$. Among distinct lifts $x$ of $A$ the first and third alternatives together account for at most
\begin{equation}\label{aux:Bal:exceptions}
          1+2N^2/(XYm)+O(L)
\end{equation}
lifts at the indicated thresholds. In the first alternative the primitive vectors lie on a fixed slope modulo $m$. Consecutive real slopes bound disjoint triangles of area at least $m/2$ in a rectangle of area $N^2/(XY)$. An exact ratio determines $x$. In the third, fix a sign and a dyadic denominator $2^j\le e<2^{j+1}$. The rectangle has area $O(p)$ and the slope is fixed modulo $p$, so there are $O(1)$ fractions by the same determinant argument. A fraction determines $x\bmod p^2$, which together with $x\bmod pq$ determines $x\bmod N$ when $p\ne q$.

\subsubsection{A growing number of classes}\label{aux:Bal:sub3}
We give the row argument so that the conditioning on the two prime factors is explicit. Suppose $D$ classes cover $(1-o(1))N$ units. Set $\tau=1/(DL)$, $H=\lceil\tau m/2\rceil$, $B_0=2DL$, $R=\lceil5DB_0^2\rceil$. Retain classes with mass $\ge\tau N$, losing at most $N/L$. Each has three stocks at least $p$ by the $O(m)$ bound, hence all its stocks are $<m$ by the first paragraph of Lemma~\ref{aux:Bal:gap}. At least $\tau p/2$ stocks reach $H$. Since $H^2>N$ and $O(1+D^2L^2+L)=o(\tau p)$, \eqref{aux:Bal:exceptions} supplies a positive projected fraction with coordinates at most $B_0$ between any two retained classes. Relative to a fixed reference class $A$ write these fractions $f_i$. Their pairwise quotients agree with the short fractions over the rationals, since the cross-products are $\le B_0^3<m$. All coordinates are units modulo $N$.

For each of the $p$ lifts $z$ of $A$, assign to its row the type $f_i z\bmod N$ of class $i$. These rows partition all retained types, since multiplication by each $f_i$ permutes the kernel. Discard stocks $<2R+2$, losing $O(DpR)=o(N)$. We use the following bounded-weight fact. Positive weights of gcd one and maximum $a\le R$, each with stock at least $2R+2$, realize $[R^2,W-R^2]$ in subset sums, with $W$ their total. Indeed successive subgroup enlargements modulo $a$, of indices $h_i$, require $h_i-1$ reserved copies of the newly adjoined weight to represent all residues. At most $\sum(h_i-1)\le a-1$ copies are reserved. The largest weight then yields a common interval starting at $a^2$ of width at least $a$, which all unreserved terms extend through $W-a^2$.

In a row of count $T\ge m/2$, choose a pivot of stock $\ge m/(2D)$. Adjoin active classes until the least common denominator $b$ of the ratios to the pivot exceeds $4D$ or exhaustion. Always $b\le4DB_0$, and $w_i=b f_i/f_{\rm pivot}$ are distinct positive integers $\le R$ of gcd one (the pivot has weight $b$). The single unit multiplier $b/(f_{\rm pivot} z)$ makes all these the actual heights. For any participating class choose an alternative lift of stock $\ge H$ whose height is $w_i+jm$ with $j\ne0$ and $u=[j^{-1}]_p$ prime to $q$; at most one nonzero choice of $j$ is forbidden. Brackets denote the representative in $1,\ldots,p-1$. If $W\ge m+R^2$, the low terms represent $m-(p-u)w_i$, since $pR=o(m)$ and $R^2=o(m)$. After the further multiplier $u$, add $p-u$ copies of the alternative, now of actual height $u w_i+m$. The total is $N$. Therefore $W<m+R^2$. A stop at $b>4D$ would make the pivot contribution exceed $2m$. All active classes are thus included.

The row counts are at most $(1+o(1))m$. Since their sum is $(1-o(1))N$, all but $o(p)$ rows have $T=(1-o(1))m$ uniformly. As at most one divided weight is one, $W\ge2T-\max_i a_{i,z}$, so each such row has a stock $(1-o(1))m$. At threshold $X=Y=\lceil m/2\rceil$, \eqref{aux:Bal:exceptions} is $O(L)$, and a positive projected fraction in alternative 2 must be $1$. Hence at most one class can have more than $O(L)$ lifts at this threshold. The rest account for at most $O(DL)=o(p)$ of the near-full rows. One class contains $(1-o(1))N$ positions, contrary to Lemma~\ref{aux:Bal:gap}. This proves assertion 1.

\subsubsection{A power bound for the size of one class}\label{aux:Bal:sub4}
Write $B=p^{1/9}/L^3$. Suppose a class $A$ has $\ge N/B$ unit positions and normalize it to $1\bmod m$. Its stocks are below $m$, and some set $E\subset\F_p$ of size $\gg p/B$ has physical stocks $\ge X=\lfloor m/(3B)\rfloor$ at $1+im$, $i\in E$. Reserve all terms of this class. We use the unit-stock estimate proved below
\begin{equation}\label{aux:Bal:trim}
       \sum_y\min(c_y,J)\ll (NJ)^{2/3}L^{5/2},\qquad 1\le J\le\sqrt N .
\end{equation}
It uses only the size of $N$ and the fact that at most two prime heights are nonunits. Indeed at level $h$ set $V=\lceil(N^2/h)^{1/3}\rceil$, $t=\lceil C L^{3/2}V^2/N\rceil$. A chart containing $t$ distinct primes in $(V/2,V]$, each of stock $\ge h$, gives $N$ by \cite[Theorem 4.2]{BW} applied to $h$ copies each. The density parameter $ht^2/V\gg C^2 L^3$ suffices, each divisor misses at least $h(t-1)$ terms, and the interval has lower endpoint $O(L V^2/t)=o(N)$ and total $\gg L^{3/2}N$. Averaging over unit charts, using $\gg V/L$ prime heights, bounds the number of unit types by $O(L^{5/2}(N^2/h)^{1/3})$. Sum over $h\le J$ to get \eqref{aux:Bal:trim}.

Set $J=\lceil pB^3\rceil$. Stocks below $J$ cost $o(N)$ by \eqref{aux:Bal:trim}. For every remaining unit type $y$ outside $A$, put $Y=\min(c_y,\lfloor m/4\rfloor)\ge J$. Here $XY>N$ and the exceptions in \eqref{aux:Bal:exceptions} are $O(1+Bp^2/Y+L)=o(|E|)$. Thus some positive fraction gives
\[
        y=s/a\pmod m,\qquad a\le4B,\quad s<m/Y.
\]
Set aside the $O(B)$ classes with $c_y\ge\lfloor m/4\rfloor$, $s\le5$, and the distinguished class. Assign every other surviving type one such pair $(a,s)$; $sc_y<m$, $s<m/J<\min(p,q)$. For fixed $a$, the $p$ charts $a+hm$, $h\in\F_p$, put each assigned type at its small actual height $s$ exactly once, since the type is a unit modulo $p$. At any one height in a chart there is at most one type, so the total assigned low count in a row is $O(mL)$.

\paragraph{Available offsets.} In row $h$ the rich offsets of the reserved class are $h+aE$ in $\F_p$. Put $e_*=\lceil16BL^2\rceil$. Call the row good if for each $e\le e_*$, writing $k=(a,e)$, there exists $\ell$ with
\[
 1\le\ell\le p/(2k),\qquad (\ell,k)=1,\qquad
 \ell a=km\pmod e,\qquad -k/\ell\in h+aE\pmod p .
\]
Fix $a,e$. Impose $\ell(a/k)=m\bmod(e/k)$, and $\ell=1$ modulo the primes of $k$ not dividing $e/k$. These congruences give a progression of modulus at most $e$ whose entries are coprime to $k$, since $m$ is prime to $e$. It has $\gg p/(ke)$ entries in the indicated interval. Their images $-k/\ell$ form a set $C$ of the same size. Each nonzero additive Fourier coefficient (unnormalized) of $1_C$ is $O(\sqrt p L)$. Complete the interval on that progression modulo $p$. After a linear change of its variable every full twist is a classical Kloosterman sum $\sum_{x\ne0}\exp(2\pi i(ux+v/x)/p)$ with $v\ne0$, bounded by $2\sqrt p$ by \cite{Weil} (the zero linear twist has size one). The normalized Fourier coefficients of an interval have $\ell^1$ norm $O(L)$. Additive Parseval gives
\[
 \sum_h\left(|(h+aE)\cap C|-|C||E|/p\right)^2\ll pL^2 |E|.
\]
Consequently $O(Ba^2e^2L^2)$ rows miss $C$. Summing over $e$ and $a\le4B$, and using the $O(mL)$ row count, all bad rows together cost $O(B^7 L^9 m)=o(N)$.

\paragraph{Eliminating large numerators.} Select all classes arising with $s\le2B^2L^3$. Including those already set aside, their number is $O(B^3L^3+B)=o(D)$. In the remaining good rows group low terms in dyadic bins $H\le s<2H$ with $B^2L^3<H\le m/J$. Bins with $n<m/(BL^2)$ terms cost $O(N/L)$ in total over $O(BpL)$ bins. In a larger bin $\mu\le m/H$ bounds the maximum stock. Using \cite[Theorems 4.1--4.2]{BW} as in Section~\ref{aux:Bal:sub1}, some $e\le8m/n\le e_*$ gives divided subset sums containing $[\lambda,W'-\lambda]$ with
\[
   W'\ge 3nH/(4e),\qquad
   \lambda\ll L(m/H)(2H/e)^2/n\ll BH L^3/e^2=o(m/e).
\]
The density condition follows from $n^2\gg mL^3$; also $W'/(am/e)\to\infty$ by the lower bound on $H$. Choose the rich offset $j=-k/\ell\bmod p$ provided by goodness for this $e$. Then $(km-\ell a)/e$ is integral and lies between $m/(2e)$ and $am/e$, so the low terms realize $km-\ell a$. Choose $1\le u\le\ell$ with $uk=p\bmod\ell$ (take $u=1$ for $\ell=1$). We have $u\le p/2<q$, so $u$ is a unit. Now $z=(p-uk)/\ell$ satisfies $0<z<p$ and $z=uj\bmod p$. In the further multiplier $u$, the low weights scale without wraparound, the rich lift has actual height $ua+zm<N$, and its stock exceeds $\ell$. The sum is
\[
                   u(km-\ell a)+\ell(ua+zm)=N.
\]
Thus no larger bin survives. The selected $o(D)$ classes contain $(1-o(1))N$ units, contradicting assertion 1. This proves assertion 2, including the $O(m)$ nonunits.

\end{document}